\documentclass[11pt]{amsart}
\usepackage[margin=1.15in]{geometry}
\usepackage{amsmath,amssymb,amsthm,mathtools}
\usepackage{enumitem}
\usepackage{array}
\usepackage{url}
\usepackage{xurl}
\usepackage[colorlinks=true,linkcolor=blue,citecolor=blue,urlcolor=blue]{hyperref}
\hypersetup{pdftitle={Lower bounds for inner product and Kronecker powers: composite moduli, threshold gates, and linear circuits of every depth},pdfauthor={Tejasvi Singh Tomar}}
\providecommand{\N}{\mathbb{N}}
\providecommand{\Z}{\mathbb{Z}}
\providecommand{\R}{\mathbb{R}}
\providecommand{\C}{\mathbb{C}}
\providecommand{\F}{\mathbb{F}}
\providecommand{\kk}{\Bbbk}
\providecommand{\nnz}{\operatorname{nnz}}
\providecommand{\supp}{\operatorname{supp}}
\providecommand{\rank}{\operatorname{rank}}
\providecommand{\size}{\operatorname{size}}
\providecommand{\cost}{\operatorname{cost}}
\providecommand{\Size}{\operatorname{Size}}
\providecommand{\diag}{\operatorname{diag}}
\providecommand{\OSR}{\operatorname{OSR}}
\providecommand{\THR}{\mathsf{THR}}
\providecommand{\ETHR}{\mathsf{ETHR}}
\providecommand{\ReLU}{\mathsf{ReLU}}
\providecommand{\SUM}{\mathsf{SUM}}
\providecommand{\MOD}{\mathsf{MOD}}
\providecommand{\SYM}{\mathsf{SYM}}
\providecommand{\AND}{\mathsf{AND}}
\providecommand{\ACz}{\mathsf{AC}^0}
\providecommand{\ENP}{\mathsf{E}^{\mathsf{NP}}}
\providecommand{\NTIME}{\mathsf{NTIME}}
\providecommand{\Mphi}{M_\varphi}
\providecommand{\ip}[2]{\langle #1,#2\rangle}
\providecommand{\one}{\mathbf{1}}
\providecommand{\gam}{\beta}
\providecommand{\gamf}{\gamma}

\newtheorem{theorem}{Theorem}[section]
\newtheorem{lemma}[theorem]{Lemma}
\newtheorem{proposition}[theorem]{Proposition}
\newtheorem{corollary}[theorem]{Corollary}
\newtheorem*{theoremM}{Theorem M}
\newtheorem*{theoremA}{Theorem A}
\newtheorem*{theoremB}{Theorem B}
\newtheorem*{theoremC}{Theorem C}
\newtheorem*{theoremD}{Theorem D}
\newtheorem*{theoremE}{Theorem E}
\providecommand{\citedname}{}
\newtheorem*{citedthm}{\citedname}
\newenvironment{cited}[1]{\renewcommand{\citedname}{#1}\begin{citedthm}}{\end{citedthm}}
\theoremstyle{definition}
\newtheorem{definition}[theorem]{Definition}
\theoremstyle{remark}
\newtheorem{remark}[theorem]{Remark}

\title[Lower bounds for inner product and Kronecker powers]{Lower bounds for inner product and Kronecker powers:\\ composite moduli, threshold gates, and linear circuits of every depth}
\author{Tejasvi Singh Tomar}
\date{}

\begin{document}

\begin{abstract}
Superlinear lower bounds for explicit linear maps, and strong lower bounds against depth-two circuits with threshold or modular gates, are long-standing goals in circuit complexity. Using Theorem 1.2 of the OpenAI preprint ``Euclidean geometry in the asymptotic spectrum of tensors'' and a companion preprint on Fourier transforms, we show that every Kronecker product of order $N$ of invertible nonmonomial $q\times q$ matrices needs $\Omega_q(N\sqrt{\log N})$ gates over any field, which is tight up to a factor $(\log N)^{o(1)}$; for example, the Sierpi\'nski matrix needs that many XOR gates. Combining these results with the approach of Alman and Li, we show that Boolean inner product, which lies in $\mathsf{AC}^0$, needs $2^{\Omega(n)}$ gates in $\mathsf{SUM}\circ\mathsf{ETHR}$ circuits and in $\mathsf{MOD}_p\circ\mathsf{THR}$ circuits with arbitrary weights, for every fixed prime $p$. Adding a rigidity theorem of Williams, we show that inner product modulo $q$ needs $2^{\Omega(\sqrt n)}$ gates in $\mathsf{MOD}_6\circ\mathsf{THR}$ circuits whenever $q$ is coprime to $6$. In depth two, the same results show that Kronecker products of invertible $2\times2$ matrices with nonzero entries need $N^{(1+\sqrt2)/2}$ wires over any field. We also show that some language in $\mathsf E^{\mathsf{NP}}$ needs $2^{\varepsilon n}$ gates in $\mathsf{SUM}\circ\mathsf{ETHR}$ and exact $\mathsf{SUM}\circ\mathsf{THR}$ circuits, for each $\varepsilon<1/8$ and infinitely many $n$, and that inner product modulo a prime $q$ needs $2^{\Omega(n)}$ gates in depth-two circuits with a $\mathsf{MOD}_m$ top gate, for fixed $m$ coprime to $q$ such as $6$, and bottom gates that depend on a linear form with bounded integer weights. Further results concern linear circuits of bounded depth, shifting and multiplication under variable-count Weak ETH, and wire bounds against gates of large fan-in.
\end{abstract}

\maketitle

\section{Introduction}\label{sec:intro}

\subsection{Background}\label{subsec:problems}
Known lower-bound methods already run into their limits at depth two. For constant-depth circuits with modular gates, the polynomial method of Razborov and Smolensky~\cite{M-Razborov,M-Smolensky} handles a prime modulus, whereas a modulus with two distinct prime factors, such as $6$, is a long-standing obstacle, even when the top gate is a $\MOD_m$ gate and the bottom gates are simple. Exponential lower bounds for $\MOD_m\circ\SYM$ circuits whose top gate has accepting set $\Z_m\setminus\{0\}$ are known for functions whose communication matrices contain large identity or triangular submatrices, such as equality and disjointness~\cite{M-KW,M-MW}; with accepting set $\{0\}$, even $\AND$ has $\MOD_m\circ\SYM$ circuits of subexponential size for suitable $m$, such as $m=15$~\cite{M-IKK}. For a prime $q$, however, inner product modulo $q$ has no such submatrices of size larger than $(k+1)^{q-1}+2$ (Section~\ref{M:sec-prior}).

For depth-two linear circuits, Alman and Li~\cite{thr-AL} asked for superlinear lower bounds for Kronecker powers such as the $N\times N$ Walsh--Hadamard matrix $H_k$ and the disjointness matrix $R_k$, $N=2^k$. A depth-two linear circuit writes a matrix as $M=\sum_iU_iV_i^{\mathsf T}+Z$ and has size $\sum_i(\nnz U_i+\nnz V_i)+\nnz Z$. Table~\ref{tab:bounds} lists the known upper and lower bounds, together with the bounds proved here. The known upper bounds for these matrices are polynomially superlinear, whereas before~\cite{OAI:The-logarithmic-exponent-of-finite-Fourier-transforms-November-24-2026} the best lower bounds for explicit matrices in general depth-two linear circuits were $N^{1+o(1)}$. Alman and Li showed that the Orthogonal Vectors Conjecture implies that $H_k$ has no depth-two circuit of size $N^{1+o(1)}$, and that a lower bound $N^{1+\Omega(1)}$ for $R_k$ would give $2^{\Omega(n)}$ lower bounds for Boolean inner product against $\SUM\circ\ETHR$~\cite[Theorems~D.1--D.3]{thr-AL}. Section~\ref{subsec:related} recalls what is known for these threshold classes.

Without a bound on the depth, linear circuits are measured by their number of binary gates, each of which forms $au+bv$ from two earlier values. Yates's algorithm computes every Kronecker power of a $2\times2$ matrix with $N\log N$ gates, whereas before~\cite{OAI:The-logarithmic-exponent-of-finite-Fourier-transforms-November-24-2026} the best lower bounds in XOR circuits were $5N-o(N)$ for an explicit $N\times N$ matrix and $3N-o(N)$ for the Sierpi\'nski matrix $Z_k=\left(\begin{smallmatrix}1&0\\1&1\end{smallmatrix}\right)^{\otimes k}$ over $\F_2$~\cite{lin-JS13,unb-Ser25}. For $Z_k$, an unrefereed note claims $o(N\log N)$ XOR gates~\cite{unb-Mob26}. Character tables of abelian groups of order $N$ invertible in the field, with character values in the field, need $\Omega(N\sqrt{\log N})$ gates, and $N(\log N)^{1/2+o(1)}$ gates suffice~\cite[Theorem~1.1]{OAI:The-logarithmic-exponent-of-finite-Fourier-transforms-November-24-2026}. An example is $H_k$ in characteristic other than two.

\begin{table}[t]
\centering
\small
\begin{tabular}{@{}>{\raggedright\arraybackslash}p{0.22\textwidth}>{\raggedright\arraybackslash}p{0.06\textwidth}>{\raggedright\arraybackslash}p{0.30\textwidth}>{\raggedright\arraybackslash}p{0.32\textwidth}@{}}
\hline
Matrix & Depth & Upper bound & Lower bound\\
\hline
Every $2\times2$ Kronecker power & $2$ & $O(N^{3/2})$~\cite{lin-Yates}; $O(N^{1.446})$~\cite{lin-AGP23} & \\
$H_k$, characteristic $\ne2$ & $2$ & $O(N^{1.443})$~\cite{lin-Alm21,lin-AGP23}; $O(N^{1.378})$~\cite[Theorem~14.3]{ye26b} & $\Omega(N\log N)$~\cite{lin-AKW} (as stated in~\cite{thr-AL}); $N^{(1+\sqrt2)/2}$, \cite{lin-Xin26} and Theorem~A\\
$R_k$, $Z_k$, $Z_k^{-1}$ & $2$ & $O(N^{1.2449})$~\cite{lin-Ye26}; $O(N^{1.249424})$ over every field~\cite[Theorem~5.1]{thr-AL}; $O(N^{1.1989})$ over every field~\cite[Theorem~1.1 and Section~10.4]{lin-Ye26c} & $N^{(1+\sqrt{10})/4-o(1)}$, Theorem~C; $N^{\log_2\sqrt5}\ge N^{1.16}$ for $R_k$ without cancellation~\cite[Lemma~4.2]{lin-JS13}\\
$H_k$, characteristic $\ne2$ & $d$ & $O(dN^{1+1/d})$; $d^{O(1)}N^{1+O(1/d^2)}$~\cite[Theorem~14.1]{ye26b} & $N^{E_d}$ for layered circuits~\cite{lin-Obu26}; $N^{E_d-o(1)}$, Theorem~B\\
$R_k$, $Z_k$, $Z_k^{-1}$ & $d$ & $O(N^{1+0.498848/d})$ for even $d$~\cite[Corollary~5.2]{thr-AL}; $d^{O(1)}N^{1+O(1/d^2)}$~\cite[Theorem~14.2]{ye26b} & $N^{E_{2d}-o(1)}$, Theorem~C\\
Explicit matrices built from depth-two superconcentrators & $2$ & & $\Omega(N\log^2N/\log\log N)$~\cite{lin-RTS}\\
$H_k$, characteristic $\ne2$ & any & $N(\log N)^{1/2+o(1)}$~\cite[Theorem~1.1]{OAI:The-logarithmic-exponent-of-finite-Fourier-transforms-November-24-2026} & $\Omega(N\sqrt{\log N})$~\cite[Theorem~1.1]{OAI:The-logarithmic-exponent-of-finite-Fourier-transforms-November-24-2026}; $\Omega(N\log N)$ over $\R$ and $\C$ with scalars of modulus at most~$1$~\cite{unb-Mor73}\\
Invertible nonmonomial $A^{\otimes k}$, $A\in K^{q\times q}$, including $R_k$, $Z_k$, $Z_k^{-1}$ & any & $O(N\log N)$~\cite{lin-Yates}; $N(\log N)^{1/2+o(1)}$, Theorem~E & $\Omega(N\sqrt{\log N})$, Theorem~E, and for $Z_k$~\cite{unb-Zha26}; $3N-o(N)$ for $Z_k$ over $\F_2$~\cite{unb-Ser25}; $\Omega(N\sqrt{\log N})$ for $R_k$, $Z_k$, $Z_k^{-1}$ over $\R$ and $\C$ with scalars of modulus at most~$1$, Remark~\ref{unb:rem-bc}\\
\hline
\end{tabular}
\caption{Known bounds on the number of wires in depth $2$ and $d$ and on the number of binary gates in unbounded depth, and the bounds proved here. $E_d$ is defined in Section~\ref{subsec:results}.}\label{tab:bounds}
\end{table}

\subsection{Results}\label{subsec:results}
Write $\mathrm{IP}_q(x,y)=[\ip xy\equiv0\pmod q]$ for $x,y\in\{0,1\}^k$, where $\ip xy=\sum_ix_iy_i$.

\begin{theoremM}[Theorem~\ref{M:thm}]
Let $q\ge2$ be an integer, let $m\ge2$ be coprime to $q$, and let $w\ge1$. Let $D=\max_i(p_i^{e_i}-1)$, where the $p_i^{e_i}$ are the prime powers exactly dividing $m$, and let $\varepsilon=1/(2\cdot10^{7}(2w+1)^{8D}q)$. There is $k_1$, depending only on $q$, $m$ and $w$, such that for $k\ge k_1$ the following holds. Let a circuit consist of a $\MOD_m$ gate with integer multiplicities and accepting set $\{0\}$ or $\Z_m\setminus\{0\}$, over $s$ gates of the form $G(\ip ux+\ip vy)$ with $u,v\in\{-w,\dots,w\}^k$ and $G\colon\Z\to\{0,1\}$ arbitrary. If it computes $\mathrm{IP}_q$ or its negation, then $s+1\ge\exp(\varepsilon k/D)$.
\end{theoremM}

For prime-power $m$ the theorem follows from a rank argument over one field, so the theorem adds the case of moduli with at least two distinct prime factors. The bottom gates include symmetric gates, threshold gates with small integer weights, and $\MOD_{m'}$ gates, and the weights on the $y$-side may be arbitrary (Section~\ref{M:sec}). Theorem~M also holds, with the same $\varepsilon$, for every accepting set that is eliminable in the sense of Remark~\ref{M:rem-accept}, for example $\{0,3,4\}\subseteq\Z_6$ (Theorem~\ref{M:thm-elim}). For the accepting sets $\{0\}$ and $\Z_m\setminus\{0\}$, Corollary~\ref{Mw:cor-weights} extends Theorem~M to integer $x$-weights up to $k^{1/(4D)}/(\ln k)^{O(1)}$, with superpolynomial rather than exponential bounds, and, for square-free $m$, up to $k^{1/4}/(\ln k)^{O(1)}$. Section~\ref{Mo:sec} proves the one-party analogue: if $\gcd(q,mm')=1$, every $\MOD_m\circ\MOD_{m'}$ circuit with top accepting set $\{0\}$ or $\Z_m\setminus\{0\}$ that computes $\MOD_q$ on $n$ bits has size $2^{\Omega(n)}$ (Theorem~\ref{Mo:thm}), and Remark~\ref{Mo:rem-elim} sketches the extension to every eliminable top accepting set. For prime-power top moduli such bounds are due to Krause and Pudl\'ak and to Grolmusz and Tardos~\cite{M-KP,M-GT}. For $\MOD_6\circ\MOD_3$ circuits, Remark~\ref{M:rem-accept} gives $2^{\Omega(n)}$ for every top accepting set except the six cyclic intervals $\{a,a+1,a+2\}\subseteq\Z_6$, and Theorem~\ref{Mo:thm-cyclic} gives $2^{\Omega(\sqrt n)}$ for these six. Tanaka~\cite{Mo-Tan26} has since proved $2^{\Omega(n)}$ for all accepting sets, and more generally for $\MOD_{p^ar^b}\circ\MOD_{p^c}$ circuits with arbitrary accepting sets at the top and at the bottom gates, where $p\ne r$ are primes. Section~\ref{Mo:sec-and} gives stretched-exponential bounds for $\AND$ and $\mathsf{OR}$ against $\MOD_m\circ\MOD_{m'}$ circuits with arbitrary accepting sets when $m$ has exactly two prime factors and $m'$ is a power of one of them (Theorem~\ref{Mo:thm-and}). Section~\ref{Mo:sec-further} adds stretched-exponential bounds for $\MOD_q\circ\MOD_p\circ\AND_d$ circuits with few nonlinear middle gates, or whose quadratic parts span a space of small dimension (Theorems~\ref{Mo:thm-fewgates} and~\ref{Mo:thm-span}), and exponential bounds for $\MOD_6\circ\MOD_6$ circuits computing $\MOD_q$ whose bottom weights have bounded rank modulo~$2$ or modulo~$3$ (Theorem~\ref{Mo:thm-lowrank}).

Section~\ref{tp:sec} turns to threshold bottom gates with arbitrary real weights, for square-free $m$ coprime to $q$, and proves lower bounds that are polynomial in $k$ under assumptions on the gates. For instance, if the $x$-weights of every gate are flat, that is, none of them exceeds $Ck^{-1/2}$ times their $\ell_2$-norm in absolute value, then the number $N$ of gates satisfies $N\ge ck^{1.5}/\log k$, for every modulus and every accepting set (Theorem~\ref{nc:thm-DT}). Theorem~\ref{tp:thm-T}(a) gives the same bound when the $y$-weights, or all weights jointly, are flat. For gates with one arbitrary head coordinate on harmonic bodies the bound is $k^{5/3}$ up to logarithmic factors (Theorem~\ref{tp:thm-T}(f)). For a parity top and $q\ge3$, random gates with power-law weights need $k^2$ gates up to logarithmic factors (Corollary~\ref{tp:cor-hc}). Under the same assumptions, two further classes need $k^{2.5-o(1)}$ gates (Table~\ref{nc:tab-map}): for prime $k$, gates whose $x$-weights are close to cyclic ramps, with few slopes or with small $y$-weights; and, for every $k$, gates whose $x$-weights point in random Gaussian directions. For the random classes these bounds hold with high probability over the weights. The ramp bounds also hold for $\MOD_m$ tops, for every $m\ge2$, when the top gate accepts the nonzero residues. With such tops, for $q\ge3$ and at level one, at least $ck^{2.5}/(\ln k)^{1.5}$ gates with random Gaussian directions are needed with high probability; here $c$ does not depend on $m$, and the bound holds whatever additive gates are added. Both statements are proved in Section~\ref{ncm:sec}. Without additive gates, the random-direction bound also holds when the top gate accepts only~$0$ (Theorem~\ref{ncm:thm-RDeq}). All these bounds are asymptotic, with large thresholds on $k$, and the content of the results is in the exponents. For example, the bound of Theorem~\ref{tp:thm-T}(a) first exceeds $N=k$ at about $k=1.3\cdot10^{18}$ when $q=3$ and $m=2$; Remark~\ref{tp:rem-thresholds} collects the thresholds. For every eliminable accepting set (Remark~\ref{M:rem-accept}), in particular for products under the Chinese remainder theorem and their complements, Section~\ref{modm:sec} gives stretched-exponential lower bounds for arbitrary threshold gates whenever $q$ has a prime factor that does not divide~$m$, following Williams~\cite{thr-Wil26}, and, for complements of products such as $\Z_m\setminus\{0\}$, whenever $q$ is not a power of a prime dividing~$m$ (Theorem~\ref{modm:thm-compl}). For the other accepting sets, the bounds of Section~\ref{tp:sec} are the only ones known.

\paragraph{Dependencies.} The planar case of~\cite[Theorem~1.2]{OAI:Euclidean-geometry-in-the-asymptotic-spectrum-of-tensors-November-24-2026} gives, over every field, a two-dimensional spectral flat, that is, a Euclidean plane carrying compatible spectral prices in which every binary wire costs its length. It is proved in Parts~II and~III of~\cite{OAI:Euclidean-geometry-in-the-asymptotic-spectrum-of-tensors-November-24-2026}; Ye~\cite[Remark~17.2]{ye26b} pointed out its consequences for Theorems~A--C and~E(b). The lower bounds of Sections~\ref{lin:sec}, \ref{unb:sec}, \ref{thr:sec} and~\ref{modm:sec} use it, except those of Section~\ref{unb:sec-shift}, Theorem~\ref{thr:thm-enp} and the bounded-coefficient bound of Remark~\ref{unb:rem-bc}; they also use further results of~\cite{OAI:Euclidean-geometry-in-the-asymptotic-spectrum-of-tensors-November-24-2026} and of a companion preprint~\cite{OAI:The-logarithmic-exponent-of-finite-Fourier-transforms-November-24-2026}, which Section~\ref{lin:subsec-spectral} lists. Sections~\ref{thr:sec-modm-disj} and~\ref{modm:sec} also use theorems of Williams~\cite{thr-Wil26,thr-Wil26b} that depend on these prices. The upper bounds and algorithms of Section~\ref{unb:sec} use results of~\cite{OAI:The-logarithmic-exponent-of-finite-Fourier-transforms-November-24-2026} that do not depend on~\cite[Theorem~1.2]{OAI:Euclidean-geometry-in-the-asymptotic-spectrum-of-tensors-November-24-2026}. The lower bounds of Section~\ref{unb:sec-shift} use results of~\cite{OAI:The-logarithmic-exponent-of-integer-multiplication-on-tapes-November-24-2026} and~\cite{OAI:Circuit-lower-bounds-for-Hamiltonian-cycle-and-the-permanent-November-24-2026}, which rest in part on~\cite{OAI:Euclidean-geometry-in-the-asymptotic-spectrum-of-tensors-November-24-2026}, and assume variable-count Weak ETH, or that characteristic zero admits no ports; the dichotomy of Corollary~\ref{unb:thm-shiftdich} uses~\cite[Theorem~7.1]{OAI:The-logarithmic-exponent-of-integer-multiplication-on-tapes-November-24-2026} and a theorem of Cruz~\cite{unb-Cru26b} instead of this assumption, and Remark~\ref{unb:rem-shiftlookup} is unconditional and rests on~\cite{cn-139} instead of either assumption. The wire bounds of Section~\ref{sec:wp} use results of the Anthropic preprint~\cite{wp-Ant26}. Theorem~M, Theorems~\ref{M:thm-elim}, \ref{Mo:thm} and~\ref{Mo:thm-cyclic}, Remark~\ref{Mo:rem-elim}, the results of Section~\ref{tp:sec} and Theorem~\ref{thr:thm-enp} use none of these preprints. Sections~\ref{Mo:sec-and} and~\ref{Mo:sec-further} use none of these preprints; Theorem~\ref{Mo:thm-lowrank}(a) uses another preprint,~\cite{Mo-Tan26}.

Cao, Qi and Wang~\cite{cqw26} use the same prices for Walsh--Hadamard rigidity, and~\cite{Tom26ep} uses them for asymptotic rank and graph tensors. Results that use the planar spectral point answer the question of superpolynomial lower bounds against $\SUM\circ\ETHR$ for functions in $\mathsf P$~\cite{thr-ROS94,thr-Wil18}: Obuchi~\cite{lin-Obu26} observed a bound $2^{\Omega(k)}$ for inner product modulo~$2$, Theorem~D gives an exponential bound for Boolean inner product, an $\ACz$ function, and Williams~\cite{thr-Wil26b} gives exponential bounds for the same function against $\ETHR\circ\ETHR$, which contains $\SUM\circ\ETHR$.

Let
\[
  E_d=\frac{1+\sqrt{(d-1)^2+1}}{d}=1+\frac1{2d(d-1)}+O(d^{-3}),
\]
\[
  \gam=E_2-1=\frac{\sqrt2-1}2,\qquad\gamf=E_4-1=\frac{\sqrt{10}-3}4 .
\]
Numerically $\gam=0.2071\ldots$ and $\gamf=0.0405\ldots$.

\begin{theoremA}[Theorems~\ref{lin:thm-main} and~\ref{lin:thm-kron}]
Let $K$ be a field and let $M\in K^{N\times N}$ be the character table of an abelian group of order $N\in K^\times$ whose character values lie in $K$, or a Kronecker product of $2\times2$ matrices over $K$ with nonzero entries and nonzero determinant. Then every decomposition $M=\sum_iU_iV_i^{\mathsf T}+Z$ over $K$ satisfies $\sum_i\sqrt{\nnz U_i\cdot\nnz V_i}+\nnz Z\ge N^{(1+\sqrt2)/2}$. In particular every depth-two linear circuit for $M$ has at least $N^{(1+\sqrt2)/2}$ wires.
\end{theoremA}

This applies to $H_k$ over every field of characteristic other than two, and over $\F_2$ to explicit $0/1$ matrices obtained by descent from $\F_4$ (Corollary~\ref{lin:cor-F2}). The exponent $(1+\sqrt2)/2=1.2071\ldots$ lies below the best known upper bounds in Table~\ref{tab:bounds}, so a gap remains.

\begin{theoremB}[Theorem~\ref{lin:thm-depthd}]
For the matrices of Theorem~A and every $d\ge2$, every depth-$d$ linear circuit with $s$ wires satisfies $2ds(\log_2(ds)+1)^{2d-2}\ge N^{E_d}$.
\end{theoremB}

Thus depth-$d$ circuits need $N^{E_d-o(1)}$ wires, where $E_d=1+1/(2d^2)+O(1/d^3)$. Ye~\cite[Theorem~14.1]{ye26b} has since constructed depth-$d$ circuits for $H_k$ with $d^{O(1)}N^{1+O(1/d^2)}$ wires, so $E_d-1$ has the right order of magnitude. For abelian character tables, the depth-two bound $N^{(1+\sqrt2)/2}$ was noted earlier in the research note~\cite{lin-Xin26}, and the depth-$d$ exponent $E_d$, without logarithmic factors for layered circuits, in the note~\cite{lin-Obu26}; both notes use~\cite{OAI:The-logarithmic-exponent-of-finite-Fourier-transforms-November-24-2026}.

\begin{theoremC}[Theorems~\ref{lin:thm-disj} and~\ref{lin:thm-dichotomy}]
Over every field, every depth-two circuit for the disjointness matrix $R_k$, the zeta matrix $\left(\begin{smallmatrix}1&0\\1&1\end{smallmatrix}\right)^{\otimes k}$ or its inverse, the M\"obius matrix, has size $S$ with $8S(\log_2(4S)+1)^6\ge N^{1+\gamf}$. Depth-$d$ circuits for them need $N^{E_{2d}-o(1)}$ wires. A $2\times2$ Kronecker power $A^{\otimes k}$ needs depth-two size $N^{1+\Omega(1)}$ if and only if $A$ has rank two and is not monomial.
\end{theoremC}

\begin{theoremD}[Theorems~\ref{thr:thm-ip2}, \ref{thr:thm-rs}, \ref{thr:thm-ov} and Corollary~\ref{thr:cor-ac0}]
Boolean inner product $\bigvee_{i\le k}(x_i\wedge y_i)$ needs $2^{\gamf k-O(\log k)}$ gates in $\SUM\circ\ETHR$ and in exact $\SUM\circ\THR$ and $\SUM\circ\ReLU$, and $2^{\gamf k/(p-1)-O(\log k)}$ gates in $\MOD_p\circ\THR$ for every prime $p$, with arbitrary real weights. Hence $\ACz\not\subseteq\MOD_p\circ\THR[2^{o(n)}]$ for every fixed prime $p$. Inner product modulo $2$ needs $2^{\gam k}-1$ gates in $\SUM\circ\ETHR$. For a prime $p$ and a fixed integer $q\ge2$ coprime to $p$, the function $[\ip xy\equiv u\pmod q]$, where $u$ is read from $\lceil\log_2q\rceil$ further input bits, has a $\MOD_q\circ\AND_2$ circuit with $k+\lceil\log_2q\rceil$ bottom gates but needs $2^{\gam k/(p-1)-O(\log k)}$ gates in $\MOD_p\circ\THR$.
\end{theoremD}

The linear bounds for Kronecker powers are what yield the threshold bounds for inner product in Theorem~D, and Theorem~D complements Theorem~M. Theorem~M allows composite moduli, but only bottom gates of bounded weight. Theorem~D, by contrast, allows threshold gates with arbitrary weights, but only prime moduli or linear tops. The results of Section~\ref{tp:sec} lie in between: they allow composite moduli and arbitrary real weights, but they are polynomial bounds for restricted classes of threshold gates. Section~\ref{thr:sec-modm-disj} extends the $\ACz$ consequence of Theorem~D to moduli with two or more distinct prime factors, for accepting sets that are products under the Chinese remainder theorem or complements of such products, following Williams~\cite{thr-Wil26,thr-Wil26b}.

Finally, we drop the restriction on the depth. A binary linear circuit over $K$ is a sequence of gates, each of which forms $au+bv$ from two inputs or earlier gates, with $a,b\in K$, and $C_K(T)$ is the least number of gates of such a circuit that computes $T$ (Section~\ref{unb:sec-model}). Over $\F_2$ these are the XOR circuits.

\begin{theoremE}[Theorems~\ref{unb:thm-nondeg}, \ref{unb:thm-disj}, \ref{unb:thm-upper} and~\ref{unb:thm-q} and Corollaries~\ref{unb:cor-exact} and~\ref{unb:cor-kron}]
Let $K$ be a field, let $q\ge2$, let $N=q^k$, and let $A\in K^{q\times q}$.
\begin{enumerate}[label=(\alph*)]
\item For every $\varepsilon>0$, $C_K(A^{\otimes k})\le C_{q,\varepsilon}N(1+\log N)^{1/2+\varepsilon}$, where $C_{q,\varepsilon}$ depends only on $q$ and $\varepsilon$.
\item Let $A$ be invertible and not monomial. Then $C_K(A^{\otimes k})\ge\kappa_qN\sqrt{\log N}$, where $\kappa_q>0$ depends only on $q$.
\end{enumerate}
\end{theoremE}

The lower bound of Theorem~E(b) also holds for Kronecker products of $k$ invertible nonmonomial $q\times q$ matrices that may differ from factor to factor (Corollary~\ref{unb:cor-mixed}). For $q=2$ there is a dichotomy, since every other $A\in K^{2\times2}$ has rank at most one or is monomial, and then $C_K(A^{\otimes k})\le N$ (Theorem~\ref{unb:thm-dich}). Over $\F_2$ the invertible nonmonomial $2\times2$ matrices are the disjointness matrix $R_1$ up to permutations of rows and columns. So Theorem~E determines the XOR complexity of the Sierpi\'nski matrix $Z_k$ up to a factor $(\log N)^{o(1)}$. Zhao~\cite[Proposition~5.2]{unb-Zha26} had already derived the lower bound of Theorem~E(b) for $Z_k$ over every field from~\cite[Theorem~1.1]{OAI:The-logarithmic-exponent-of-finite-Fourier-transforms-November-24-2026}. For Kronecker products of $2\times2$ matrices with nonzero entries and nonzero determinant, which may differ from factor to factor, the lower bound is robust: it allows feedback, a low-rank error and a sparse error (Theorem~\ref{unb:thm-nondeg}). This gives rigidity lower bounds $(N^2/r)2^{\Omega(\sqrt{\log r})}$ at every rank $r$ up to a constant fraction of $N$, for these products and for explicit matrices over~$\F_2$ (Corollaries~\ref{unb:cor-rig} and~\ref{unb:cor-rig-all}). An explicit $\F_2$-linear map, obtained from the Fourier transform of $(\Z/3)^k$ by descent from $\F_4$, has XOR complexity $n(\log n)^{1/2\pm o(1)}$ (Corollary~\ref{unb:cor-Bk}). This map, these bounds and its rigidity at linear rank appeared earlier in the note~\cite{unb-Cru26}, and the lower bound and the rigidity also in~\cite{unb-Wei26}. The quadratic forms $y^{\mathsf T}Mx$ for $M=R_k$ and for these Kronecker products need $\Omega(N\sqrt{\log N})$ gates in arithmetic circuits (Corollary~\ref{unb:cor-quad}). Section~\ref{unb:sec} also gives an algorithm for subset convolution over $\F_2$ with $O_\varepsilon(2^nn^{1/2+\varepsilon})$ word operations (Proposition~\ref{unb:prop-sc2}), where the algorithm of Bj\"orklund, Husfeldt, Kaski and Koivisto~\cite{unb-BHKK07} with bit-packing uses $O(2^nn)$. Section~\ref{unb:sec-shift} leaves linear circuits. Assuming that characteristic zero admits no ports, which follows from variable-count Weak ETH by~\cite[Theorem~7.1]{OAI:The-logarithmic-exponent-of-integer-multiplication-on-tapes-November-24-2026}, it shows with results of~\cite{OAI:The-logarithmic-exponent-of-integer-multiplication-on-tapes-November-24-2026} that Boolean circuits for cyclic and non-cyclic shifts and for integer and polynomial multiplication over~$\F_2$ need $\Omega(n\sqrt{\log n})$ gates (Corollaries~\ref{unb:cor-shift} and~\ref{unb:cor-mult}). For the cyclic shift and integer multiplication, Weis~\cite{unb-Weis26} derived this bound from~\cite[Lemma~4.1]{OAI:The-matrix-multiplication-exponent-is-nine-fourths-November-24-2026} when some finite field has no ports. Combined with the upper bounds of Theorem~\ref{unb:thm-shiftupper}, these lower bounds show that all four problems have logarithmic exponent $1/2$ under variable-count Weak ETH (Corollary~\ref{unb:cor-weth}). For integer multiplication, Zhou~\cite[Proposition~3]{unb-Zho26K} obtained these upper bounds earlier in a slightly stronger form. Corollary~\ref{unb:thm-shiftdich}, a dichotomy, shows that either these lower bounds hold or some language in $\mathsf E^{\mathsf{NP}}$ needs circuits of size $n^{1+\varepsilon}$. Its case split appears in notes of Cruz~\cite{unb-Cru26c} and Weis~\cite{unb-Weis26}, and its second case follows from Cruz's inverse-rate theorem~\cite{unb-Cru26b}. Dong and Fan~\cite{unb-DF26} use the method of Section~\ref{unb:sec-shift} to show that the exact quantum Fourier transform on $n$ qubits needs $\Omega(n\sqrt{\log n})$ two-qubit gates under the variable-count form of Weak~\#ETH.

Section~\ref{sec:wp} considers circuits of unbounded depth whose gates compute arbitrary Boolean functions of large fan-in, such as threshold circuits with arbitrary weights: with~\cite[Lemma~8, Theorems~A(a),(b) and~B]{wp-Ant26}, a language in $\mathsf E^{\mathsf{NP}}$ needs, for infinitely many $N$, more than $cN\sqrt{\log K(N)}$ wires at fan-in $N/K(N)^8$ whenever $K(N)\to\infty$ and $K(N)\le N^{1/10}$ for $N\ge1$, and more than $CN$ wires at fan-in $\varepsilon_CN$ (Theorem~\ref{thm:wp-main}). At fan-ins $N^{1-\delta}$ and $N/(\log N)^a$ with $a>1$, Bhattacharjee~\cite{wp-Bha26} proved bounds of the same order for more gate types. Part~(a) for $K(N)\le(\log N)^{1/8}$ and part~(b) go beyond his results for $\mathsf E^{\mathsf{NP}}$.

\subsection{Related work}\label{subsec:related}
Superpolynomial lower bounds for $\SUM\circ\ETHR$ circuits computing a function in $\mathsf P$ have been open for decades~\cite{thr-ROS94,thr-Wil18}. For semi-explicit functions in $\mathsf{NQP}$, Williams~\cite{thr-Wil18} proved superpolynomial lower bounds for exact $\SUM\circ\THR$ and $\SUM\circ\ReLU$ circuits, and hence for $\SUM\circ\ETHR$.

Before this paper and the concurrent notes of Williams~\cite{thr-Wil26,thr-Wil26b}, to our knowledge no superpolynomial lower bound was known for $\MOD_p\circ\THR$ circuits with arbitrary weights computing a function in $\mathsf P$, and no exponential lower bound for exact $\SUM\circ\THR$ or $\SUM\circ\ETHR$ circuits computing a function in $\mathsf P$, except that, using~\cite{OAI:The-logarithmic-exponent-of-finite-Fourier-transforms-November-24-2026}, a bound $2^{\Omega(k)}$ for inner product modulo~$2$ in $\SUM\circ\ETHR$ was observed in~\cite{lin-Obu26}. Williams~\cite{thr-Wil26b} proves lower bounds $2^{\Omega(k)}$ for the complement of disjointness, that is, Boolean inner product, against $\ETHR\circ\ETHR$ and $\ETHR\circ\THR$ circuits, which overlaps the $\SUM\circ\ETHR$ bound of Theorem~D since $\SUM\circ\ETHR\subseteq\ETHR\circ\ETHR$, and, also overlapping Theorem~D, for disjointness and inner product modulo~$2$ against exact $\SUM\circ\THR$ and $\SUM\circ\ReLU$ circuits; these bounds come from lower bounds on the spiky rank~\cite{thr-HMRSS26} of $H_k$ and of every matrix that is nonzero exactly on the disjoint pairs. Williams~\cite[Theorem~4]{thr-Wil26} also proves lower bounds $2^{\Omega(k^{1/(2d)})}$ for inner product modulo~$2$ against depth-$d$ $\mathsf{AC}^0[p]\circ\THR$ circuits, for odd primes~$p$. For depth-two threshold circuits computing inner product modulo~$2$, exponential lower bounds are known when all weights are polynomially bounded~\cite{nc-HMPST93}, when only the top gate has polynomially bounded weights~\cite{nc-Nisan93}, and when only the bottom gates do~\cite{nc-FKLMSS01}; see also~\cite{thr-ROS94}. For $\THR\circ\THR$, which contains exact $\SUM\circ\THR$, the lower bounds known before~\cite{cn-146} are polynomial: $\Omega(n^{3/2}/\log^2n)$ gates and $\Omega(n^{5/2}/\log^{5/2}n)$ wires for a function in $\mathsf P$~\cite{tp-Rei26} (improving~\cite{lin-KW16}) and $n^{2.5-\varepsilon}$ gates for a function in $\mathsf E^{\mathsf{NP}}$, also against $\mathsf{SYM}\circ\THR$~\cite[Theorem~1.1]{lin-CTW26}. Building on~\cite{lin-CTW26}, \cite{thr-Nag26} gives near-cubic wire bounds against $\mathsf{SYM}\circ\THR$, which contains $\MOD_p\circ\THR$, and against $\THR\circ\THR$ for a function in $\mathsf E^{\mathsf{NP}}$. With arbitrary weights in both layers, \cite{cn-146} proves that $\THR\circ\THR$ circuits computing inner product modulo~$2$ of two $k$-bit strings need $2^{\Omega(k^{1/12})}$ gates, even to agree with the function on $51\%$ of the inputs. Superpolynomial lower bounds against $\mathsf{ACC}^0\circ\THR$ and against exact $\SUM\circ\THR$ and $\SUM\circ\ReLU$ are known for functions in classes such as $\mathsf{NEXP}$ and $\mathsf{NQP}$, which are not known to lie in $\mathsf P$~\cite{M-WilliamsTHR,M-MurrayWilliams,thr-Wil18}. For a language in $\ENP$, Theorem~\ref{thr:thm-enp} gives exponential lower bounds against exact $\SUM\circ\THR$ and $\SUM\circ\ETHR$ circuits at infinitely many input lengths, from a succinct reduction to 3SAT with projection structure (Ben-Sasson and Viola~\cite[Theorem~2.2]{thr-BSV14}) and algorithms of Williams~\cite{thr-Wil18}. Krause and Pudl\'ak proved exponential bounds for the reverse composition, threshold gates over modular gates~\cite{M-KP}. Hansen and Podolskii~\cite{M-HP} adapt the method of~\cite{M-KW} to an exact-threshold top over symmetric gates, and Chattopadhyay and Wigderson~\cite{M-CW} treat depth-three circuits with a majority top. These models differ from the ones studied here. Technical comparisons with prior work appear in Remark~\ref{lin:rem-volume}, Section~\ref{thr:sec-remarks} and Section~\ref{M:sec-prior}.

For composite moduli, lower bounds for $\mathrm{IP}_q$ and $\MOD_q$ against circuits with $\MOD_m$ gates have used bottom gates that are low-degree monomials, through degree and correlation bounds for polynomials over $\Z_m$~\cite{M-BBR,M-Green,tp-BGL06,tp-Cha07,tp-CGPT06}, or symmetric bottom gates, through rank methods~\cite{M-KW,M-MW,M-HP}. These methods do not apply to threshold gates with real weights. To our knowledge, Theorem~M is the first superpolynomial lower bound against $\MOD_m\circ\SYM$, for $m$ with at least two distinct prime factors, for an explicit stable function, namely $\mathrm{IP}_q$ for a prime $q$ (stability is defined in Section~\ref{M:sec-prior}), and Corollary~\ref{M:cor-cc0} is the first exponential lower bound against depth-two $\MOD_m\circ\MOD_{m'}$ circuits with such $m$ for an explicit stable function both of whose level sets have constant density ($\mathrm{IP}_q$ for a prime $q$).

To our knowledge, the state of the art for $\MOD_m\circ\THR$ circuits with arbitrary real weights was as follows. For $\mathrm{IP}_q$ only linear lower bounds were known, by a standard argument~\cite[proof of Theorem~4]{thr-ROS94} recalled in Section~\ref{tp:sec}, which needs correctness on all inputs. Superlinear gate lower bounds were known only for other functions: $n^{2.5-\varepsilon}$ for a function in $\mathsf E^{\mathsf{NP}}$ (proved in~\cite[Theorem~1.1]{lin-CTW26} for $\mathsf{SYM}\circ\THR$, which contains $\MOD_m\circ\THR$, improving $n^2/\mathrm{polylog}(n)$~\cite{tp-Tam16}; near-cubic gate bounds for $\mathsf{SYM}\circ\THR$ are claimed in unrefereed work~\cite{thr-Nag26b}), and $\Omega(n^{3/2}/\log^3n)$ for Andreev's function, by the proof of~\cite[Theorem~1.1]{lin-KW16} (Section~\ref{tp:sec}), the strongest such bound for a function in~$\mathsf P$; we have not checked whether the sharper bound $\Omega(n^{3/2}/\log^2n)$ of~\cite{tp-Rei26} for $\THR\circ\THR$ extends in the same way. Zhou and Li~\cite{ZL26} derive average-case gate lower bounds of logarithmic order for modulo-threshold circuits, and linear bounds for parity-of-threshold gates, from explicit rigidity over finite fields. No lower bounds were known for circuits whose threshold gates have random weights; random first layers appear in the random-features model of learning theory, where the lower bounds concern real-valued approximation by linear readouts~\cite{nc-YS19,nc-HSSV21}. So the bounds of Section~\ref{tp:sec} are the first superlinear lower bounds for $\mathrm{IP}_q$ against $\MOD_m\circ\THR$ that do not use the planar spectral point, for the restricted classes of gates considered there: the classes of Theorem~\ref{tp:thm-T}, ramp families with few slopes or small $y$-weights, and random gates. Theorem~\ref{thr:thm-ip2}(c), which uses the planar spectral point, gives exponential lower bounds for inner product modulo~$2$ and odd prime powers~$m$; for odd~$m$ with at least two prime factors, Williams~\cite[Theorem~8]{thr-Wil26} proved lower bounds $2^{\Omega(\sqrt k)}$ for inner product modulo~$2$ against $\MOD_m\circ\THR$ circuits with arbitrary weights, also for approximate computation; and Section~\ref{modm:sec} proves such bounds for exact computation of $\mathrm{IP}_q$, for every~$m$ and every eliminable accepting set, when $q$ has a prime factor that does not divide~$m$.

For linear circuits of unbounded depth, superlinear lower bounds for explicit matrices were known before~\cite{OAI:The-logarithmic-exponent-of-finite-Fourier-transforms-November-24-2026} only in restricted models. With scalars of bounded modulus over $\R$ and $\C$, Morgenstern's determinant method~\cite{unb-Mor73}, in the form of~\cite[Proposition~3.1]{unb-BL04}, gives $\Omega(N\log N)$ for Fourier transforms, including $H_k$, and $\Omega(N\sqrt{\log N})$ for the zeta transform (Remark~\ref{unb:rem-bc}). For cancellation-free XOR circuits, SUM circuits and OR circuits, the Sierpi\'nski matrix needs $\frac12N\log N$ gates, asymptotically in the OR case, and Yates's algorithm attains this bound~\cite{unb-BF15,unb-Sel13,lin-JS13}. Section~\ref{unb:sec-rig} compares our rigidity bounds with the known ones~\cite{unb-Fri93,unb-SSS97,unb-AL25,unb-Alm26}, and Section~\ref{unb:sec-alg} discusses subset convolution~\cite{unb-BHKK07,unb-Zha26}.

\subsection{Ideas and what is new}\label{subsec:dependence}
The bounds for linear circuits of depth two and~$d$ follow~\cite[Section~2]{OAI:The-logarithmic-exponent-of-finite-Fourier-transforms-November-24-2026}. Give an $N\times N$ matrix $M$ two copies of its row label and two copies of its column label, $C_M=\sum_{x,y}M_{xy}e_x\otimes e_y\otimes e_x\otimes e_y$, and place the copies at the corners of a rectangle, where a planar spectral point $\Phi$ evaluates $C_M$. For a rank-one term $U_iV_i^{\mathsf T}$ the tensor is a restriction of a product of two wires, one on the left side and one on the right side. Since the Euclidean price charges a wire exactly its length times the logarithm of its dimension, on the unit square a middle gate with $o$ outputs and $\iota$ inputs contributes at most $\sqrt{o\iota}$ to $\Phi$, and $\Phi$ is subadditive; Lemma~\ref{lin:lem-pricing} turns a depth-two decomposition into this price bound, and its wire pricing of sparse vectors adapts the proof of~\cite[Lemma~3.2]{OAI:The-logarithmic-exponent-of-finite-Fourier-transforms-November-24-2026}. On the other hand, a character table attains the largest possible value $N^{(1+\sqrt2)/2}$~\cite[Theorem~2.2]{OAI:The-logarithmic-exponent-of-finite-Fourier-transforms-November-24-2026}; together with the price bound, this gives the depth-two bound for character tables, as in~\cite{lin-Xin26}. To extend this value to Kronecker products, we degenerate two copies of a $2\times2$ factor with nonzero entries and nonzero determinant to a weighted swap by an explicit one-parameter subgroup (Proposition~\ref{lin:prop-degen}), which forces the same value by~\cite[Proposition~2.4]{OAI:The-logarithmic-exponent-of-finite-Fourier-transforms-November-24-2026}; this gives the maximal price for every such Kronecker product, over every field. Since zero entries admit no swap, we reach disjointness through $\left(\begin{smallmatrix}1&1\\1&\varphi\end{smallmatrix}\right)^{\otimes k}=D_1PR_kD_2R_k$, using the factorization of~\cite[Corollary~5.3]{thr-AL} in reverse, as a lower-bound tool, and two circuits for $R_k$ compose to a circuit of depth four for a matrix of maximal price; both the degeneration and this use of the factorization are new. In depth $d$, a degree-profile argument sorts paths by the degrees of their nodes and tests on a flat rectangle. Finally, the threshold results of Section~\ref{thr:sec} decompose the matrices of threshold gates, and of conjunctions of a few of them, into disjoint rectangles with few rectangles per row, which refines~\cite[Theorem~7]{M-HP} and~\cite[Proposition~3.1]{thr-AL} to rectangle partitions of multiplicity $k+2$, and they write a $\MOD_p$ gate as a polynomial of degree $p-1$ over $\F_p$, which extends these reductions to polynomial top gates.

The implication from depth-two bounds for $R_k$ to $\SUM\circ\ETHR$ is due to Alman and Li~\cite[Theorem~D.3]{thr-AL}, through equality rank~\cite{thr-Wil24}. Under the Orthogonal Vectors Conjecture the qualitative $\SUM\circ\ETHR$, $\SUM\circ\THR$ and $\SUM\circ\ReLU$ forms of Theorem~D follow from their work, with the reductions of Section~\ref{thr:sec-transfer}. Our proofs, by contrast, use no such conjecture and give explicit constants. The reductions of Section~\ref{thr:sec-transfer} extend the bounds to $\SUM\circ\THR$ (for which~\cite[Theorem~7]{M-HP} already gives the qualitative statement), $\SUM\circ\ReLU$ and $\MOD_p\circ\THR$.

Theorem~M uses a different route. A covering step turns a $\MOD_m$ circuit into polynomials over the prime fields $\F_{p_i}$ for the prime factors $p_i$ of $m$. A one-sided vanishing lemma for sums of few block-symmetric pieces, proved by a derivative recursion along exchanges of coordinates and a determinant that is a power of $q$, shows that each cover vanishes at almost every point. Yet together the covers must contain a level set of $\mathrm{IP}_q$, which has constant density.

In unbounded depth we follow the proof of the robust lower bound~\cite[Theorem~1.2]{OAI:The-logarithmic-exponent-of-finite-Fourier-transforms-November-24-2026}. A system with few states, repeated over a few time steps, is a low-rank matrix plus a sparse matrix~\cite[Lemma~3.3]{OAI:The-logarithmic-exponent-of-finite-Fourier-transforms-November-24-2026}, and the planar prices bound the list values of quotients of such a matrix~\cite[Lemma~3.2]{OAI:The-logarithmic-exponent-of-finite-Fourier-transforms-November-24-2026}. The required lower bound on the list value of $U=[\,I\ W\,]$ comes from pairing two copies of its list tensor at the center of a flat rectangle through a bilinear form $G$, which produces $C_{U^{\mathsf T}GU}$. For character tables,~\cite[Lemma~3.1]{OAI:The-logarithmic-exponent-of-finite-Fourier-transforms-November-24-2026} uses the standard form; this is the main step of the proof of~\cite[Theorem~1.2]{OAI:The-logarithmic-exponent-of-finite-Fourier-transforms-November-24-2026} that uses the group structure, and Lemma~\ref{unb:lem-test} replaces it. For a Kronecker product $W$ of $2\times2$ matrices with nonzero entries we take a diagonal $G$ for which $W^{\mathsf T}GW$ is diagonal. The off-diagonal blocks $GW$ and $WG$ are then again such Kronecker products, and they have maximal rectangle price by Theorem~\ref{lin:thm-kron}. Small orders need a different choice of rows. The disjointness, zeta and M\"obius matrices follow through the factorization of Lemma~\ref{lin:lem-factor}, explicit matrices over $\F_2$ through a descent from $\F_4$, and the rigidity bounds at every rank from those at linear rank by restriction to blocks. For invertible nonmonomial $q\times q$ matrices $A$, products of $q^2-q$ monomial transforms of $A$ are dense in all $q\times q$ matrices. Over $\C$ an exact form of this, with an unspecified number of factors, is the positive generation lemma~\cite[Lemma~2.2]{OAI:Finite-tensor-savings-and-exact-Fourier-circuits-September-25-2026}, which is used there for upper bounds; the same tangent-space argument, as in~\cite[Section~6.1]{OAI:The-logarithmic-exponent-of-finite-Fourier-transforms-November-24-2026}, together with a dimension count gives the density with $q^2-q$ factors over every algebraically closed field. Systems for $B_1^{\otimes k}$ and $B_2^{\otimes k}$ compose to one for $(B_1B_2)^{\otimes k}$, so this density reduces the bound for $A^{\otimes k}$ to one for a block sum of $2\times2$ matrices with nonzero entries and nonzero determinant and at most one $1\times1$ block (Section~\ref{unb:sec-q}). For the upper bounds, over rings in which $30$ is a unit and in characteristic two, explicit constructions (parts~(b) and~(c) of Theorem~\ref{unb:thm-upper}) reduce the zeta transform to Fourier transforms of $(\Z/2)^k$ or $(\Z/3)^r$, for which~\cite[Theorem~5.1]{OAI:The-logarithmic-exponent-of-finite-Fourier-transforms-November-24-2026} gives circuits with $N(\log N)^{1/2+o(1)}$ gates; over general fields, part~(a) is~\cite[Lemma~6.1]{OAI:The-logarithmic-exponent-of-finite-Fourier-transforms-November-24-2026}.

Section~\ref{tp:sec} keeps the covering step of Theorem~M, which gives an $\F_p$-linear combination $F$ of the gates that vanishes on one level set of $\ip xy\bmod q$ but is nonzero on a constant fraction of the inputs. The block structure and the one-sided lemma, which complete the proof of Theorem~M, do not apply to threshold gates with arbitrary real weights, and a swap-closure argument introduced here (Lemmas~\ref{tp:lem-swap} and~\ref{tp:lem-swap-grid}) takes their place. Exchanging $h$ elements of $x\cap y$ for $h$ coordinates outside $x\cup y$ moves an input from the level $r+h$ to the level $r$, where $F$ vanishes. Such an exchange changes only the gates that are close to their thresholds. If at a typical input only few gates are close to their thresholds, then the changes of $F$ under all exchanges follow one of few patterns, and a union bound over the patterns and a clique count in a Johnson graph show that $F$ vanishes on almost all of the neighbouring levels. The bounds for the various classes of gates come from estimates of the number of gates close to their thresholds, and, for random power-law gates, from a lemma on heavy cuts (Theorem~\ref{tp:thm-hc}). A compression argument (Theorem~\ref{nc:thm-DT}) gives the bound for flat $x$-weights for every modular top gate. For a parity top, the responses of the circuit to swaps at level one are given exactly by Lemma~\ref{tp:lem-m2} and Theorem~\ref{nc:thm-M2}, and the locality of ramp families or the randomness of the directions gives bounds beyond~$k^{1.5}$. We also introduce Lemma~\ref{unb:lem-test}, the heavy-cut lemma, the compression argument and the level-one formula.

\subsection{Organization}
Section~\ref{sec:prelim} fixes the circuit models of depth two and~$d$ and states the results of~\cite{OAI:Euclidean-geometry-in-the-asymptotic-spectrum-of-tensors-November-24-2026,OAI:The-logarithmic-exponent-of-finite-Fourier-transforms-November-24-2026} used for them. Section~\ref{M:sec} proves Theorem~M, which is independent of the rest of the paper and does not use the planar spectral point. Section~\ref{lin:sec} proves the bounds for linear circuits of depth two and~$d$. Section~\ref{unb:sec} treats linear circuits of unbounded depth: it proves Theorem~E, the robust and rigidity bounds, the upper bounds and algorithms, and, under variable-count Weak ETH, the bounds for shifting and multiplication in Boolean circuits. Section~\ref{thr:sec} proves the exponential threshold bounds of Theorem~D, and Theorem~\ref{thr:thm-enp} for $\ENP$; Appendix~\ref{app:bsv} proves the case of the reduction of Ben-Sasson and Viola~\cite[Theorem~2.2]{thr-BSV14} that this theorem uses. Section~\ref{thr:sec-modm-disj} extends the $\ACz$ consequence of Theorem~D to composite moduli, and Section~\ref{modm:sec} proves stretched-exponential lower bounds for inner product modulo~$q$ against $\MOD_m\circ\THR$ circuits with arbitrary threshold gates; both use results of Williams~\cite{thr-Wil26,thr-Wil26b}. Section~\ref{tp:sec} proves the polynomial bounds for $\MOD_m\circ\THR$ circuits; it builds on Section~\ref{M:sec}. Section~\ref{sec:wp} proves wire lower bounds for $\mathsf E^{\mathsf{NP}}$ against gates of large fan-in, using results of~\cite{wp-Ant26}. Section~\ref{sec:conclusion} discusses open problems, and Appendix~\ref{app:lean} summarizes the Lean formalization. Numerical values and finite case checks stated in the text were computed by short computer programs.

\section{Linear circuits and Euclidean prices}\label{sec:prelim}

Throughout, $K$ is a field and $\kk$ denotes an algebraically closed field containing $K$. Logarithms are to base two. For a vector or matrix $X$, $\nnz X$ is its number of nonzero entries and $\supp X$ its set of nonzero positions. We index the rows and columns of a Kronecker product of $k$ matrices of size $2\times2$ by $\{0,1\}^k$.

\subsection{Linear circuits}\label{lin:subsec-circuits}

\begin{definition}[Depth-two decompositions]\label{lin:def-depth2}
A \emph{depth-two decomposition} $D$ of $M\in K^{N\times N}$ over $K$ is an identity
\begin{equation}\label{lin:eq-depth2}
  M=\sum_{i=1}^{r}U_iV_i^{\mathsf T}+Z,\qquad U_i,V_i\in K^N,\ Z\in K^{N\times N}.
\end{equation} Its \emph{size} is $\size(D)=\sum_i(\nnz U_i+\nnz V_i)+\nnz Z$. For $0<\vartheta\le1/2$ its \emph{$\vartheta$-cost} is
\[
  \cost_\vartheta(D)=\sum_i(\nnz U_i\cdot\nnz V_i)^{\vartheta}+\nnz Z,
\]
and $\cost(D)=\cost_{1/2}(D)$. Since $\sqrt{o\iota}\le(o+\iota)/2$ for $o=\nnz U_i$ and $\iota=\nnz V_i$, we have $\cost(D)\le\size(D)$, and $\cost(D)\le\size(D)/2$ when $Z=0$.
\end{definition}

\begin{definition}[Depth-$d$ circuits]\label{lin:def-depthd}
A \emph{linear circuit of depth $d$} over $K$ computing $M\in K^{N\times N}$ is a directed acyclic graph with $N$ input nodes, which are the sources, and $N$ output nodes, which are sinks. Every wire carries a coefficient in $K$, and every non-input node computes the linear combination of its in-neighbours given by these coefficients. Every directed path has at most $d$ wires. Wires may skip layers. Output $y$ computes $\sum_xM_{yx}x$. The \emph{size} is the number of wires. The circuit is \emph{layered} if its nodes are partitioned into layers $V_0,\dots,V_d$, with $V_0$ the inputs and $V_d$ the outputs, and every wire goes from $V_{j-1}$ to $V_j$ for some $j$.
\end{definition}

In a layered circuit the entry $M_{yx}$ is the sum, over all directed paths from $x$ to $y$, of the product of the coefficients along the path. If outputs may also feed other nodes, one attaches a new sink with one wire of coefficient $1$ to each output. This adds $N$ wires and one to the depth, and all bounds below apply to the result.

\begin{lemma}\label{lin:lem-layer}
A depth-$d$ circuit with $s$ wires can be converted into a layered depth-$d$ circuit computing the same matrix with at most $ds$ wires. A depth-two decomposition $D$ gives a layered depth-two circuit with at most $\size(D)+\nnz Z\le2\size(D)$ wires.
\end{lemma}

\begin{proof}
First delete every non-input node that is not reachable from an input, and every non-output node from which no output is reachable. The former compute $0$ and the latter influence no output, so the matrix is unchanged and the number of wires does not grow. Afterwards every node $v$ that is neither an input nor an output satisfies $1\le\ell(v)\le d-1$, where $\ell(v)$ is the largest number of wires on a path from an input to $v$. Put each non-output node $v$ in layer $\ell(v)$, so that the inputs are in layer $0$, and put every output in layer $d$. For a wire $(u,v)$ we have $\ell(u)<\ell(v)$. Indeed $u$ is not an output, and if $v$ is not an output then $\ell(v)\ge\ell(u)+1$. If $v$ is an output then $\ell(u)\le d-1$, because a path to $u$ extends by the wire $(u,v)$. Replace each wire $(u,v)$ by a path of $\ell(v)-\ell(u)\le d$ wires through new nodes, with the original coefficient on the first wire and $1$ on the others. For a decomposition, put the middle gates in layer one and route each direct wire through its own new node of layer one.
\end{proof}

Conversely, a depth-two circuit with $s$ wires gives a decomposition $D$ with $\size(D)\le s$. A wire between two middle nodes lies on no input--output path, so it may be deleted. Each remaining middle node $w$ contributes $U_wV_w^{\mathsf T}$, where $V_w$ and $U_w$ hold the coefficients on its wires from inputs and to outputs, and the wires from inputs directly to outputs form $Z$.

\subsection{Spectral points and prices}\label{lin:subsec-spectral}
We recall the framework of~\cite{OAI:Euclidean-geometry-in-the-asymptotic-spectrum-of-tensors-November-24-2026,OAI:The-logarithmic-exponent-of-finite-Fourier-transforms-November-24-2026}, following~\cite[Section~2]{OAI:The-logarithmic-exponent-of-finite-Fourier-transforms-November-24-2026}. It is built on Strassen's asymptotic spectrum~\cite{lin-Strassen}. Sections~\ref{lin:sec} and~\ref{thr:sec} use three results of~\cite{OAI:The-logarithmic-exponent-of-finite-Fourier-transforms-November-24-2026}, together with Sections~2--5 of~\cite{OAI:Euclidean-geometry-in-the-asymptotic-spectrum-of-tensors-November-24-2026} for the first of them, and nothing else from~\cite{OAI:Euclidean-geometry-in-the-asymptotic-spectrum-of-tensors-November-24-2026,OAI:The-logarithmic-exponent-of-finite-Fourier-transforms-November-24-2026}. The first is Theorem~2.1 there, restated as Theorem~\ref{lin:bb-plane}. In~\cite{OAI:The-logarithmic-exponent-of-finite-Fourier-transforms-November-24-2026} it is derived from~\cite[Theorem~1.1]{OAI:Euclidean-geometry-in-the-asymptotic-spectrum-of-tensors-November-24-2026}, which uses flats of every dimension. We need only its planar part, which follows from a single two-dimensional flat through Sections~2--5 of~\cite{OAI:Euclidean-geometry-in-the-asymptotic-spectrum-of-tensors-November-24-2026}: closure of price sublevel sets (Lemma~2.1 there), joint convexity of placement (Proposition~3.3), homogeneous jointly convex prices (Lemma~5.1), the copying inequality (Proposition~5.2) and the mean-width law (Theorem~5.3 with $D=2$). The other two are Theorem~2.2 and Proposition~2.4 of~\cite{OAI:The-logarithmic-exponent-of-finite-Fourier-transforms-November-24-2026}, restated as Theorems~\ref{lin:bb-rect} and~\ref{lin:bb-swap}, which are proved there from Theorem~2.1. Section~\ref{modm:sec} uses Theorems~2.1 and~2.2 of~\cite{OAI:The-logarithmic-exponent-of-finite-Fourier-transforms-November-24-2026} through~\cite[Theorem~1]{thr-Wil26}, and Section~\ref{thr:sec-modm-disj} uses the rules of Theorem~\ref{lin:bb-plane} through~\cite{thr-Wil26b}. The lower bounds of Section~\ref{unb:sec}, except Remark~\ref{unb:rem-bc}, also use the second half of the proof of~\cite[Lemma~3.1]{OAI:The-logarithmic-exponent-of-finite-Fourier-transforms-November-24-2026} (the supplier estimate), Lemmas~3.2 and~3.3 of~\cite{OAI:The-logarithmic-exponent-of-finite-Fourier-transforms-November-24-2026}, the deduction in~\cite[Section~3.4]{OAI:The-logarithmic-exponent-of-finite-Fourier-transforms-November-24-2026} including its treatment of small orders, and, for character tables, Theorems~1.1 and~1.2 of~\cite{OAI:The-logarithmic-exponent-of-finite-Fourier-transforms-November-24-2026}. Lemma~3.3 there is purely algebraic, and Lemma~3.2 and the deduction use Theorem~2.1 of~\cite{OAI:The-logarithmic-exponent-of-finite-Fourier-transforms-November-24-2026} only at planar placements. The upper bounds of Section~\ref{unb:sec} use Theorem~5.1 and Lemma~6.1 of~\cite{OAI:The-logarithmic-exponent-of-finite-Fourier-transforms-November-24-2026}, which are proved in Parts~II and~III of~\cite{OAI:The-logarithmic-exponent-of-finite-Fourier-transforms-November-24-2026} without~\cite{OAI:Euclidean-geometry-in-the-asymptotic-spectrum-of-tensors-November-24-2026} and without Part~I of~\cite{OAI:The-logarithmic-exponent-of-finite-Fourier-transforms-November-24-2026}, so they do not use the planar spectral point. The upper bounds of Section~\ref{unb:sec-shift} use~\cite[Theorem~7.1]{OAI:The-logarithmic-exponent-of-finite-Fourier-transforms-November-24-2026}, which is likewise proved in Part~III of~\cite{OAI:The-logarithmic-exponent-of-finite-Fourier-transforms-November-24-2026} without~\cite{OAI:Euclidean-geometry-in-the-asymptotic-spectrum-of-tensors-November-24-2026} and without Part~I. Section~\ref{unb:sec-shift} uses the price comparison of Section~7.1 and Lemma~8.2 of~\cite{OAI:The-logarithmic-exponent-of-integer-multiplication-on-tapes-November-24-2026}, which rest on results of~\cite{OAI:Circuit-lower-bounds-for-Hamiltonian-cycle-and-the-permanent-November-24-2026,OAI:Euclidean-geometry-in-the-asymptotic-spectrum-of-tensors-November-24-2026}, and the construction of Section~\ref{sec:wp} follows the proof of~\cite[Corollary~1.4]{OAI:The-Exponential-Time-Hypothesis-is-False-October-25-2026}, which uses only~\cite{wp-Wil13,wp-JMV15,wp-Zak83}. Section~\ref{subsec:results} lists which results use which of these preprints. Fix a finite set $S$ of sites. A tensor on $S$ has one finite-dimensional vector space over $\kk$ at each site. Local linear maps, one at each site, turn a tensor $Y$ into a \emph{restriction} $X\le Y$. Tensor products group the corresponding factors at each site. Direct sums separate the summands into different blocks at every site. A \emph{spectral point} on $S$ is a map $\Phi$ from tensors to $\R_{\ge0}$ that is monotone under restriction, multiplicative under $\otimes$, additive under $\oplus$, and satisfies $\Phi(0)=0$ and $\Phi(1)=1$. An ordinary sum of tensors with the same local spaces is a restriction of their direct sum. Therefore
\begin{equation}\label{lin:eq-subadd}
  \Phi\Bigl(\sum_jT_j\Bigr)\le\sum_j\Phi(T_j),
\end{equation}
which is~\cite[(2.2)]{OAI:The-logarithmic-exponent-of-finite-Fourier-transforms-November-24-2026}. A nonzero tensor product of vectors and the unit tensor $1$ are restrictions of each other, so the former has $\Phi=1$. A \emph{$q$-wire} between two sites $X,Y$ is the tensor $\sum_{j=1}^qe_j\otimes e_j$ with legs at $X$ and $Y$ and one-dimensional spaces elsewhere. A \emph{common $q$-valued label} on a set $T\subseteq S$ is $\sum_{j=1}^q\bigotimes_{t\in T}e_j$.

\begin{theorem}[{Spectral plane, \cite[Theorem~2.1]{OAI:The-logarithmic-exponent-of-finite-Fourier-transforms-November-24-2026}, from \cite[Theorem~1.2]{OAI:Euclidean-geometry-in-the-asymptotic-spectrum-of-tensors-November-24-2026} in dimension two and \cite[Sections~2--5]{OAI:Euclidean-geometry-in-the-asymptotic-spectrum-of-tensors-November-24-2026}}]\label{lin:bb-plane}
Over an algebraically closed field $\kk$ of any characteristic there is a real price $H(T;x)$ for each nonzero tensor $T$ with legs at a finite list $x$ of positions in $\R^2$, with the following properties.
\begin{enumerate}[label=(\arabic*)]
\item A tensor with all legs at one site costs zero. For each finite $S\subset\R^2$ of positive diameter there is a spectral point $\Phi_S$ on $S$ with $H(T;x)=\delta(S)\log\Phi_S(T)$ for all tensors placed in $S$, where $\delta(S)$ is half the perimeter of the convex hull of $S$ (a segment has perimeter twice its length). Prices do not change when trivial legs are inserted.
\item A common $q$-valued label on a nonempty $T\subseteq S$ costs $\delta(T)\log q$. In particular a $q$-wire between $X$ and $Y$ costs $|X-Y|\log q$. Contracting indices placed at a common site is a local linear map.
\item The price of a fixed tensor is jointly convex and positively homogeneous in its positions, and invariant under simultaneous translation. At a fixed placement its sublevel sets, with $0$ adjoined, are Zariski closed in every finite tensor format.
\item (Copying.) If a basis label of width $q$ takes the same value on legs at $X$ and $Y$ throughout the support of $T$, then an additional copy of that label at $Z$ increases the price by at most $\tfrac12(|X-Z|+|Y-Z|-|X-Y|)\log q$.
\end{enumerate}
\end{theorem}

The function $\delta$ in~(1) and~(2), half the perimeter of the convex hull, is the planar case of the mean-width diversity; see~\cite{lin-BT12,lin-BT14} for diversities and~\cite[Example~4 and Theorem~5]{lin-BT24} for mean-width and Minkowski-linear diversities.

For $M\in\kk^{N\times N}$ let $C_M=\sum_{x,y}M_{xy}e_x\otimes e_y\otimes e_x\otimes e_y$, with legs at $A,B,A',B'$ in this order. The map $M\mapsto C_M$ is linear, $C_{M\otimes M'}=C_M\otimes C_{M'}$ after grouping legs, and $C_{D_1MD_2}$ is obtained from $C_M$ by applying the diagonal matrices $D_1$ at $A$ and $D_2$ at $B$. For $M\neq0$ write $P_M(A,B,A',B')=H(C_M;A,B,A',B')$. The \emph{rectangle} of height $L$ and width $W$ is $A=(-W/2,L/2)$, $B=(W/2,L/2)$, $A'=(-W/2,-L/2)$, $B'=(W/2,-L/2)$, and we write $P_M(L,W)$ for the price there. The row copies sit at distance $L$, and so do the column copies.

\begin{theorem}[{Rectangle price, \cite[Theorem~2.2]{OAI:The-logarithmic-exponent-of-finite-Fourier-transforms-November-24-2026}}]\label{lin:bb-rect}
For $N\ge1$ and $L,W\ge0$, every nonzero $M\in\kk^{N\times N}$ satisfies
\[
  P_M(L,W)\le\bigl(L+\sqrt{L^2+W^2}\bigr)\log N.
\]
Equality holds for the character table of every finite abelian group of order $N$ invertible in $\kk$.
\end{theorem}

We say that $M$ has \emph{maximal rectangle price} if equality holds for all $L,W\ge0$.

A \emph{weighted swap} on $\kk^N\otimes\kk^N$ sends $e_x\otimes e_y$ to $w_{xy}\,e_y\otimes e_x$, with all $w_{xy}\neq0$. View $C_M$ as an operator on $\kk^N\otimes\kk^N$ from the legs $A,B$ to the legs $A',B'$, so $C_M(e_x\otimes e_y)=M_{xy}\,e_x\otimes e_y$. A \emph{two-phase construction} with matrices $M$ and $D$ is an operator
\[
  (U_3\otimes V_3)\,C_D\,(U_2\otimes V_2)\,C_M\,(U_1\otimes V_1)
\]
with arbitrary $N\times N$ matrices $U_i,V_i$. Here $C_M$ acts first.

\begin{theorem}[{Price forced by a swap, \cite[Proposition~2.4]{OAI:The-logarithmic-exponent-of-finite-Fourier-transforms-November-24-2026}}]\label{lin:bb-swap}
Let $\mathcal A$ be a family of nonzero $N\times N$ matrices over $\kk$, $N\ge2$, and $m=\log N$. Suppose a fixed weighted swap lies in the Zariski closure of the two-phase constructions whose first matrix lies in $\mathcal A$ and whose second matrix is arbitrary. Then at all positions $A,B,A',B'$ in the plane,
\[
  \sup_{M\in\mathcal A}P_M(A,B,A',B')\ \ge\ \frac m2\bigl(|A-A'|+|B-B'|+|A-B'|+|B-A'|\bigr).
\]
\end{theorem}

On a rectangle the right-hand side equals $m\bigl(L+\sqrt{L^2+W^2}\bigr)$. For $S$ the rectangle of height $\lambda$ and width $1$ we have $\delta(S)=1+\lambda$. If $M$ has maximal rectangle price then
\begin{equation}\label{lin:eq-Phi}
  \Phi_S(C_M)=N^{e(\lambda)},\qquad e(\lambda)=\frac{\lambda+\sqrt{1+\lambda^2}}{1+\lambda}.
\end{equation}
Note that $e(1)=(1+\sqrt2)/2$ and $e(1/(d-1))=E_d$.

\providecommand{\Mcl}[1]{\mathsf{#1}}
\providecommand{\MIP}{\mathrm{IP}}
\providecommand{\MFF}{\mathbb{F}}
\providecommand{\MZZ}{\mathbb{Z}}
\providecommand{\MEx}{\mathbb{E}}
\providecommand{\Msupp}{\operatorname{supp}}
\providecommand{\Mct}{\operatorname{ct}}
\providecommand{\MJ}{\mathcal{J}}
\providecommand{\MT}{\mathcal{T}}
\providecommand{\MU}{\mathcal{U}}
\providecommand{\MW}{\mathcal{W}}
\providecommand{\Mgood}{\mathrm{G}}
\providecommand{\texorpdfstring}[2]{#1}

\section{Inner product modulo \texorpdfstring{$q$}{q} against
\texorpdfstring{$\Mcl{MOD}_m\circ\Mcl{SYM}$}{MOD-m o SYM} circuits}
\label{M:sec}

We
prove an exponential lower bound for inner product modulo an integer $q\ge2$
against depth-two circuits whose top gate is a $\Mcl{MOD}_m$ gate and whose bottom
gates are arbitrary Boolean functions of linear forms with small integer weights.
The modulus $m$ may be any integer coprime to $q$.

\subsection{Model and statement}\label{M:sec-statement}

We identify a vector $x\in\{0,1\}^k$ with its support $\{i:x_i=1\}\subseteq[k]$,
and we write $Y:=\Msupp(y)$. For a
statement $S$, $[S]\in\{0,1\}$ denotes its truth value.

\begin{definition}[Gates and circuits]\label{M:def-model}
Let $w\ge1$ and $m\ge2$ be integers.
\begin{enumerate}
\item A \emph{$\Mcl{SYM}_w$ gate} on $\{0,1\}^k\times\{0,1\}^k$ is a function
  $g(x,y)=G(\langle u,x\rangle+\langle v,y\rangle)$, where
  $u,v\in\{-w,\dots,w\}^k$ and $G\colon\MZZ\to\{0,1\}$ is arbitrary.
\item A \emph{$\Mcl{MOD}_m\circ\Mcl{SYM}_w$ circuit of size $s$} computes
  \[
    C(x,y)=\Bigl[\,\sum_{j=1}^{s}a_j\,g_j(x,y)\bmod m\in A\Bigr],
  \]
  where $a_1,\dots,a_s\in\MZZ$, each $g_j$ is a $\Mcl{SYM}_w$ gate, and the
  \emph{accepting set} is $A=\{0\}$ or $A=\MZZ_m\setminus\{0\}$.
\end{enumerate}
\end{definition}

The class $\Mcl{SYM}_1$ contains $\Mcl{AND}$, $\Mcl{OR}$, majority, literals,
constants, and every symmetric function of any subset of the inputs. The class
$\Mcl{SYM}_w$ contains threshold gates with integer weights in $[-w,w]$. It also
contains every $\Mcl{MOD}_{m'}$ gate
$[\langle u,x\rangle+\langle v,y\rangle\bmod m'\in B]$ with $m'\le w+1$ and an
arbitrary accepting set $B$, since we may reduce the coefficients into
$\{0,\dots,m'-1\}$.

\begin{definition}[Inner product modulo $q$]\label{M:def-ip}
Let $q\ge2$ be an integer. For $x,y\in\{0,1\}^k$ and $r\in\MZZ_q$ let
\[
  \MIP_q(x,y):=[\langle x,y\rangle\equiv0\pmod q],\qquad
  \mathcal{L}_r:=\{(x,y):\langle x,y\rangle\equiv r\pmod q\}.
\]
\end{definition}

For an integer $m\ge2$ write $m=\prod_{i=1}^{r_m}p_i^{e_i}$, where
$p_1,\dots,p_{r_m}$ are the distinct prime factors of $m$, and put
\[
  D=D(m):=\max_{i\le r_m}\bigl(p_i^{e_i}-1\bigr),\qquad c:=(2w+1)^{D}.
\]

\begin{theorem}[Theorem M]\label{M:thm}
Let $q\ge2$ be an integer, let $m\ge2$ satisfy $\gcd(m,q)=1$, and let $w\ge1$. Let $D$
and $c$ be as above. There are $\varepsilon=\varepsilon(c,q)>0$ and
$k_1=k_1(c,q,m)$ such that the following holds for every $k\ge k_1$. If a
$\Mcl{MOD}_m\circ\Mcl{SYM}_w$ circuit of size $s$ computes $\MIP_q$ or
$\neg\MIP_q$ on $\{0,1\}^k\times\{0,1\}^k$, then
\[
  s+1\;\ge\;\exp\bigl(\varepsilon k/D\bigr).
\]
One can take $\varepsilon(c,q)=1/(C_0c^{8}q)$ with the absolute constant
$C_0=2\cdot10^{7}$.
\end{theorem}

In particular, $s=2^{\Omega(k)}$ when $m$, $q$ and $w$ are fixed.

\begin{remark}\label{M:rem-accept}
A circuit with accepting set $\{b\}$ or $\MZZ_m\setminus\{b\}$ becomes one with
accepting set $\{0\}$ or $\MZZ_m\setminus\{0\}$ after we add the constant gate
$1$ with coefficient $-b$. Constants are $\Mcl{SYM}_w$ gates. So
Theorem~\ref{M:thm} gives $s+2\ge\exp(\varepsilon k/D)$ for these accepting
sets. More generally, Theorem~\ref{M:thm} and its proof hold for every accepting set $A$
that corresponds under the Chinese remainder theorem to a product
$A_1\times\dots\times A_{r_m}$ with $A_i\subseteq\MZZ_{p_i^{e_i}}$, and for the complement of such a set.
For a product, replace $P_i$ in Lemma~\ref{M:lem-crt} by the polynomial that equals
$[\,L(g)\bmod p_i^{e_i}\notin A_i\,]$ on $\{0,1\}^s$. Since $L(g)\bmod p_i^{e_i}$ is
determined by the digits $d_t(\bar L(g))$, $t<e_i$, and $Q_t(g)=d_t(\bar L(g))$ in
Lemma~\ref{M:lem-digit}, this polynomial is a polynomial in $Q_0,\dots,Q_{e_i-1}$ of degree
at most $p_i-1$ in each, so it has degree at most $p_i^{e_i}-1$ and, after
multilinearization, at most $(s+1)^{p_i^{e_i}-1}$ monomials, as in Lemma~\ref{M:lem-pp}.
Then $L(g)\bmod m\in A$ if and only if all these polynomials vanish, and the proof needs no
other property of~$A$. For the complement of a product, apply this to the negation of the
circuit. The same holds for Theorem~\ref{Mo:thm} with~$D$. Proposition~\ref{M:prop-digit} and the variant of
Theorem~\ref{Mo:thm} with~$D'$ use the digit polynomials of Lemma~\ref{M:lem-digit} themselves as covers,
and we state them only for the accepting sets $\{0\}$ and $\MZZ_m\setminus\{0\}$. The hypothesis $\gcd(m,q)=1$ can be weakened, and then the accepting set matters. Let $z_i=x_iy_i$; the
monomials $\prod_{i\in T}z_i$ are the $\Mcl{SYM}_1$ gates $[\sum_{i\in T}(x_i+y_i)=2|T|]$, and by
Lemma~\ref{M:lem-pp} applied to $\ip xy=\sum_iz_i$, for each prime power $p^f$ the indicator of
$\ip xy\not\equiv0\pmod{p^f}$ is an $\MFF_p$-polynomial in the $z_i$ of degree at most $p^f-1$.
\emph{(a)} If every prime factor of $q$ divides $m$, these polynomials, multiplied by $p^{e-1}$ where $p^e\,\|\,m$
and placed in the $p$-components of the top gate by the Chinese remainder theorem, give a
$\Mcl{MOD}_m\circ\Mcl{SYM}_1$ circuit for $\MIP_q$ with accepting set $\{0\}$ and at most $(k+1)^{P-1}$ gates, where
$P$ is the largest prime power dividing $q$.
\emph{(b)} Otherwise let $q_2>1$ be the largest divisor of $q$ coprime to $m$, and $q_1=q/q_2$. Repeating each
coordinate of $x$ and of $y$ $q_1$ times multiplies $\ip xy$ by $q_1$, maps $\MIP_q$ to $\MIP_{q_2}$, and turns
$\Mcl{SYM}_w$ gates into $\Mcl{SYM}_{q_1w}$ gates. So, for $k\ge q_1k_1$, Theorem~\ref{M:thm} gives $2^{\Omega(k)}$
for $\MIP_q$ with accepting set $\{0\}$, and for $\neg\MIP_q$ with accepting set $\MZZ_m\setminus\{0\}$.
\emph{(c)} For $\neg\MIP_q$ with accepting set $\{0\}$, equivalently $\MIP_q$ with accepting set
$\MZZ_m\setminus\{0\}$, polynomial size suffices if $q=p^f$ for a prime $p\mid m$: take
$S=(m/p)(1-\tilde T)$, where $\tilde T$ lifts the polynomial above to an integer combination of the gates. Otherwise,
for every prime $p\mid m$ the $p$-free part $q_p$ of $q$ is at least $2$. The cover $F_p$ of
Lemma~\ref{M:lem-crt} then vanishes on the residue class $\ip xy\equiv1\pmod{q_p}$, so
Theorem~\ref{M:thm-osl} with modulus $q_p$ and the density step of Section~\ref{M:sec-proofM} give
$2^{\Omega(k)}$. For example, with $m=q=6$, $\MIP_6$ has circuits of polynomial size with accepting set $\{0\}$
but needs $2^{\Omega(k)}$ gates with accepting set $\MZZ_6\setminus\{0\}$. All three statements hold for every class
of bottom gates between $\Mcl{AND}$ gates of bounded fan-in, together with the constant~$1$, and $\Mcl{SYM}_w$. The same repetition argument, after fixing some inputs to~$1$ (and the leftover inputs to~$0$), extends
Theorem~\ref{Mo:thm} to every $q$ that has a prime factor not dividing $mm'$ and every $R$ that is not a union of residue
classes modulo $q/q'$, where $q'$ is the largest divisor of $q$ coprime to $mm'$. For other $R$ it can fail: for $q=6$,
$m=5$, $m'=2$ and $R=\{0,2,4\}$, one gate suffices.

Call the Chinese-remainder pattern of $A$ \emph{eliminable} if repeatedly deleting slices of the current subgrid that
lie entirely inside or entirely outside $A$ empties some coordinate; for two prime-power factors these are the staircase-shaped
patterns. Products and their complements are eliminable, and so is $A=\{0,3,4\}\subseteq\MZZ_6$, which is neither. For
such sets Theorem~\ref{M:thm} holds as well (Theorem~\ref{M:thm-elim} in Section~\ref{M:sec-elim}), and so does
Theorem~\ref{Mo:thm} with~$D$ (Remark~\ref{Mo:rem-elim}). The slice polynomials, taken in the order of deletion, are
covers in one characteristic each, and the $t$-th of them vanishes on the relevant residue class only where the earlier
ones vanish, which may belong to other characteristics. A relative form of Theorem~\ref{M:thm-osl}
(Lemma~\ref{M:lem-rel}), which needs vanishing only near the points used in its proof, handles this. Every accepting
set that is not eliminable contains a \emph{mixed core}, that is, a subgrid in which every slice meets both $A$ and
its complement, such as $A=\{0,1\}\subseteq\MZZ_6$. For $\Mcl{AND}$ bottom gates, a $\Mcl{MOD}_m\circ\Mcl{AND}$ circuit is a polynomial over $\MZZ_m$ evaluated modulo $m$, and
the mixed-core case is essentially equivalent to a linear lower bound on the degree of polynomials $P$ over $\MZZ_m$ with
$\Mcl{MOD}_q(x)=[P(x)\bmod m\in A]$. Such a bound does not hold for every~$m$: if $m$ has $r_m\ge2$ distinct prime
factors and its prime-power factors are sufficiently large in terms of~$q$, Hansen~\cite{Mo-Han06} constructs symmetric
polynomials over $\MZZ_m$ of degree $O(n^{1/r_m})$ of this form for $\Mcl{MOD}_q=\Mcl{MOD}_q^{\{0\}}$ and a suitable
accepting set, and these give $\Mcl{MOD}_m\circ\Mcl{AND}$ circuits for $\Mcl{MOD}_q$ of size
$2^{O(n^{1/r_m}\log n)}$. We do not know the answer for $m=6$. The question is the analogue, for generalized representations with
accepting set~$A$, of the weak-degree problem that Tardos and Barrington~\cite{Mo-TB} call the most important open
problem on this measure: $n^{\Omega(1)}$ lower bounds on the weak degree of an explicit function modulo a number that is
not a prime power. For $\Mcl{OR}$ modulo~$6$ the best known weak-degree bound is their $\Omega(\log n)$. For
$\Mcl{MOD}_q$ with $A=\{0\}$ or $A=\MZZ_m\setminus\{0\}$, Green's theorem~\cite{M-Green} gives $\Omega(n)$, since such a
polynomial vanishes on one residue class of $|x|$ modulo~$q$ but not everywhere. For mixed cores modulo~$6$, a Ramsey
argument in the style of~\cite{M-BBR} shows that the degree tends to infinity with~$n$, and we know no better bound.

In the one-party setting of Theorem~\ref{Mo:thm}, write $S(x)=\sum_ja_jg_j(x)$ for the input of the top gate of a
$\Mcl{MOD}_m\circ\Mcl{MOD}_{m'}$ circuit of size $s$, as in Section~\ref{Mo:sec}. For $m=6$ and $\gcd(q,6)=1$, mixed
cores can be handled when the bottom modulus is $2$, and when it is $3$ except for six accepting sets, for which
Theorem~\ref{Mo:thm-cyclic} gives a weaker bound; for these six sets the bound $2^{\Omega(n)}$ is due to
Tanaka~\cite{Mo-Tan26}, see below. For $m'=2$ the
sum $S(x)\bmod2$ is a single parity, so for every accepting set the circuit
is a $\Mcl{MOD}_3\circ\Mcl{MOD}_2$ circuit with $O(s^2)$ gates, and~\cite{M-KP,M-GT} or Theorem~\ref{Mo:thm} apply.
For $m'=3$, $S(x)\bmod3$ is a polynomial of degree at most two over $\MFF_3$. For each residue $r$ whose slice lies
entirely inside or entirely outside $A$, the indicator of $S(x)\equiv r\pmod3$ has degree at most four and vanishes on
a residue class of $|x|$ modulo $q$, so it vanishes identically for large $n$ by Green's theorem~\cite{M-Green}. The slice
of each remaining residue $r$ meets $A$ in one element, of parity $\beta(r)$. If all three residues remain and $\beta$ is
constant, then $A=\{\beta,\beta+2,\beta+4\}$ and the circuit is the $\Mcl{MOD}_2\circ\Mcl{MOD}_3$ circuit
$[S(x)\equiv\beta\pmod2]$; the six nonconstant $\beta$ give the cyclic intervals $\{a,a+1,a+2\}$. If at most two
residues $r_1,r_2$ remain, then $Q'=[S(x)\equiv r_2\pmod3]$, an affine function of $S(x)\bmod3$, is a $\{0,1\}$-valued
polynomial of degree at most two, and the output is $[S(x)+(\beta(r_2)-\beta(r_1))Q'(x)\equiv\beta(r_1)\pmod2]$. By the
dichotomy of Fu and Fu~\cite[Lemma~11]{Mo-FuFu} (see also~\cite{Mo-Karam}), such a polynomial is a function of one
affine form or depends on at most eight variables; the lemma is stated for polynomials without zeros on
$\{-1,1\}^n\subseteq\MFF_3^n$ and applies to $2Q'-1$ after an affine substitution that maps $\{-1,1\}$ onto $\{0,1\}$. A
$\{0,1\}$-valued function of one affine form over $\MFF_3$ is a sum of at most two $\Mcl{MOD}_3$ gates, and a function of
eight variables is a combination modulo~$2$ of boundedly many $\Mcl{MOD}_3$ gates. So the circuit is a
$\Mcl{MOD}_2\circ\Mcl{MOD}_3$ circuit with
boundedly many further gates. Consequently $2^{\Omega(n)}$ gates are needed for every $A\subseteq\MZZ_6$ when $m'=2$,
and for every $A$ other than the six cyclic intervals $\{a,a+1,a+2\}$ when $m'=3$, in particular for $A=\{0,1\}$. For the
six cyclic intervals, Theorem~\ref{Mo:thm-cyclic} gives $2^{\Omega(\sqrt n)}$ gates by a short projection argument, and
Tanaka~\cite[Corollary~1.4]{Mo-Tan26} proves that $2^{\Omega(n)}$ gates are needed: every $\Mcl{MOD}_6\circ\Mcl{MOD}_3$
circuit with an arbitrary top accepting set and arbitrary bottom accepting sets that computes a nonconstant
$\Mcl{MOD}_q^R$, $\gcd(q,6)=1$, on $n\ge18590(k+2)+13q$ bits has at least $2^k$ gates. More generally,
\cite[Theorem~1.3]{Mo-Tan26} gives $2^{\Omega(n)}$ for $\Mcl{MOD}_{p^ar^b}\circ\Mcl{MOD}_{p^c}$ circuits with arbitrary
accepting sets, for distinct primes $p,r$ and $\gcd(q,pr)=1$; for $m=6$ this settles every accepting set for every bottom
modulus $2^c$ or $3^c$. The method needs a prime-power bottom modulus, and a top modulus with at most one prime factor that
does not divide it. More generally, for every odd prime $p$ and $\gcd(q,2p)=1$, every
$\Mcl{MOD}_{2p}\circ\Mcl{MOD}_2$ circuit computing $\Mcl{MOD}_q$, with any accepting set, has $2^{\Omega(n)}$ gates (for
$A=\{0\}$ this also follows from the discussion after Theorem~\ref{Mo:thm}),
since $S(x)\bmod2$ is a single parity and so the circuit is a $\Mcl{MOD}_p\circ\Mcl{MOD}_2$ circuit with $O_p(s^{p-1})$
gates. If
$m'$ is neither a power of $2$ nor a power of $3$, then $\Mcl{MOD}_{m'}$ gates express $\Mcl{AND}$ gates of fan-in $d$
modulo $2$ and modulo $3$ with $2^{O(d)}$ gates each. An exponential bound for a mixed core would then give degree
$\Omega(n/\log n)$ for every polynomial over $\MZZ_6$ that weakly represents $\Mcl{MOD}_q$ with accepting set~$A$.
For every two-prime $m=r^ap^b$ the bottom moduli split in the same way. If $m'$ is a power of $r$ or of $p$, Theorem~\ref{Mo:thm-and} applies to $\Mcl{AND}$ and $\Mcl{OR}$ for every accepting set. Otherwise $m'$ has a prime factor $s\notin\{r,p\}$, or $rp\mid m'$, and $\Mcl{MOD}_{m'}$ gates express $\Mcl{AND}_d$ modulo $m$ with at most $2m'2^d$ gates: over the ring $\MZZ_{\ell^e}[X]/(\Phi_s(X))$ with $\ell^e\in\{r^a,p^b\}$ and $s\ne\ell$ a prime dividing $m'$, the element $1-\zeta$ is a unit because $\prod_{j=1}^{s-1}(1-\zeta^j)=s$, so $x_i=(1-\zeta^{x_i})(1-\zeta)^{-1}$ for $x_i\in\{0,1\}$; expanding the product and applying the map $u\mapsto\operatorname{Tr}(s^{-1}(1-\zeta)u)$, which is the identity on $\MZZ_{\ell^e}$ because $\operatorname{Tr}(1-\zeta)=s$, writes $\Mcl{AND}_d$ as an integer combination of $s2^d$ gates $[\sum_{i\in U}x_i\equiv\beta\pmod s]$ modulo $\ell^e$, and the Chinese remainder theorem combines the two prime powers. Consequently a lower bound $2^{n^{\varepsilon}}$ for such bottoms and an accepting set $A$ would give a degree lower bound $n^{\varepsilon}/O(\log n)$ for polynomials $P$ over $\MZZ_m$ with $f(x)=[P(x)\bmod m\in A]$. This is an implication only. For some $m=2^a3^b$ with sufficiently large prime-power factors, symmetric representations of low degree in the sense of~\cite{Mo-Han06} give circuits that rule out such bounds for $f=\Mcl{MOD}_q$, certain accepting sets $A$ and $\varepsilon>1/2$.
\end{remark}

\begin{remark}\label{M:rem-yside}
Only the $x$-weights need to be bounded. The vectors $v$ may have
arbitrary integer entries. More generally, each bottom gate may be any function
$g(x,y)=G(\langle u,x\rangle,y)$ with $u\in\{-w,\dots,w\}^k$ and $G$ arbitrary.
Indeed, the two-sided vanishing lemma (Lemma~\ref{M:lem-twosided}) places no
condition on the dependence of the pieces on $y$.
\end{remark}

The special case of $\Mcl{MOD}_{m'}$ bottom gates is depth-two $\Mcl{CC}^0$.

\begin{corollary}[Depth-two $\Mcl{CC}^0$]\label{M:cor-cc0}
Let $q\ge2$ be an integer, $\gcd(m,q)=1$ and $m'\ge2$. Let $C$ be a circuit with a top
$\Mcl{MOD}_m$ gate with accepting set $\{0\}$ or $\MZZ_m\setminus\{0\}$, over $s$
gates $[\langle u,x\rangle+\langle v,y\rangle\bmod m'\in B]$ with
$u,v\in\MZZ^k$ and arbitrary accepting sets $B\subseteq\MZZ_{m'}$. If $C$
computes $\MIP_q$ or $\neg\MIP_q$, then $s+1\ge\exp(\varepsilon k/D)$ for
$k\ge k_1$, where $\varepsilon$ and $k_1$ are as in Theorem~\ref{M:thm} with
$c=(2m'-1)^{D}$.
\end{corollary}

\begin{proof}
Replacing each coefficient by its residue in $\{0,\dots,m'-1\}$ does not change
the gate. The gate is then $G(\langle u,x\rangle+\langle v,y\rangle)$ with
$G(z)=[z\bmod m'\in B]$ and weights in $[0,m'-1]$, so it is a
$\Mcl{SYM}_{m'-1}$ gate. Apply Theorem~\ref{M:thm} with $w=m'-1$.
\end{proof}

\subsection{Relation to prior work}\label{M:sec-prior}

\paragraph{Prime-power moduli.}
If $m=p^e$ is a prime power, Theorem~\ref{M:thm} adds nothing in substance. In
that case the covering step produces a single polynomial over $\MFF_p$ whose
support is exactly a level set of $\MIP_q$, and a rank argument over $\MFF_p$
applies (Remark~\ref{M:rem-primepower}). When $m$ has at least two distinct
prime factors, the covers coming from different primes live over different
fields. Together they cover a
level set of $\MIP_q$, but in general no single one of them has a level set as
its support, and rank arguments over a single field do not apply.

\paragraph{Unstable targets.}
Krause and Waack~\cite{M-KW} prove that $\Mcl{MOD}_m\circ\Mcl{SYM}$ circuits
whose top gate has accepting set $\MZZ_m\setminus\{0\}$ need size $2^{k/\log m}$
to compute equality on $k$-bit inputs, for every $m$ (see also the account
in~\cite[Section~1]{M-GT}). The accepting set matters: with accepting set $\{0\}$, even $\Mcl{AND}$ has
subexponential depth-two modular circuits~\cite{M-IKK}, and for circuits of $\Mcl{MOD}_m$ gates that are syntactically symmetric under all permutations of the inputs this size is optimal in every depth~\cite{M-Pag26}. Meinel and
Waack~\cite{M-MW} characterize modular communication complexity by a rigidity
function of the communication matrix. They obtain exponential lower bounds
against depth-two circuits with symmetric bottom gates and a $\Mcl{MOD}_m$ top
gate for set disjointness, comparability and graph connectivity. These methods
exploit large identity or triangular submatrices of the communication matrix
(see also the description of the method of~\cite{M-KW} in~\cite{M-HP}), whereas
for a prime $q$ the communication matrix of $\MIP_q$ has no large such submatrices. Indeed, over $\MFF_q$ we have
$[\langle x,y\rangle\not\equiv0]=\langle x,y\rangle^{q-1}$, and expanding the
power shows that the communication matrix of $\MIP_q$ has $\MFF_q$-rank at most
$\sum_{j<q}\binom{k}{j}+1\le(k+1)^{q-1}+1$. An identity or triangular submatrix
of size $h$ has rank at least $h-1$ over every field. Thus all such submatrices of
$\MIP_q$ have size polynomial in $k$. Formally, we call a sequence of functions
$f_k\colon\{0,1\}^k\times\{0,1\}^k\to\{0,1\}$ \emph{stable} if every identity
submatrix and every triangular submatrix (after permuting rows and columns: ones
on the diagonal and zeros on one side of it) of the communication matrices of
$f_k$ and $\neg f_k$ has size $k^{O(1)}$. The rank bound above shows that
$\MIP_q$ is stable for every prime $q$. This is a property of communication matrices and differs
from stability in the model-theoretic sense, under which equality is stable.

\paragraph{Bottom gates killed by restrictions.}
Let $\gcd(m,q)=1$. Green~\cite{M-Green} proves that a polynomial over $\MZZ_m$
that vanishes on every point of $\{0,1\}^n$ whose Hamming weight lies in one
fixed residue class modulo $q$, but does not vanish on all of $\{0,1\}^n$, has
degree $\Omega(n)$. See also Barrington, Beigel and Rudich~\cite{M-BBR}.
Together with a random restriction this gives $2^{\Omega(k)}$ lower bounds for $\MIP_q$ against
$\Mcl{MOD}_m\circ\Mcl{AND}$. Hence the case of
Theorem~\ref{M:thm} with $\Mcl{AND}$ bottom gates is already known. Symmetric
and small-weight threshold bottom gates, by contrast, survive random restrictions, and their degree over $\MFF_p$ is large.

\paragraph{Depth-two modular circuits.}
Exponential lower bounds for computing $\Mcl{AND}$ by depth-two circuits of
modular gates are classical when the top modulus is a prime~\cite{M-BST,M-GT}.
Caussinus~\cite{M-Caussinus} observed that the result of~\cite{M-BST} also gives
such a bound for $\Mcl{AND}$ when the top gate is a $\Mcl{MOD}_m$ gate with
accepting set $\MZZ_m\setminus\{0\}$ (see~\cite[Section~1]{M-GT}). With accepting set $\{0\}$ such a bound fails when $m$ has at least two
prime factors other than the bottom modulus $p$: Idziak, Kawa\l{}ek and
Krzaczkowski~\cite[Section~7]{M-IKK} observe that $\Mcl{MOD}_m\circ\Mcl{MOD}_p$
circuits compute $\Mcl{AND}$ in size $2^{O(n^{1/r}\log n)}$, where $r$ is the number of prime factors
of $m$ other than $p$. Krause and
Pudl\'ak~\cite{M-KP} prove that depth-two circuits with a $\Mcl{MOD}_{p^k}$ gate on
top and $\Mcl{MOD}_{m'}$ gates at the bottom, all with accepting set $\{0\}$,
need size $2^{\Omega(n)}$ to compute $\Mcl{MOD}_r$ on $n$ bits, for distinct
primes $p,r$, $k\ge1$ and $m'$ divisible by neither. This target is stable with level
sets of constant density, but the top modulus is a prime power. Theorem~\ref{Mo:thm} extends this bound to
all top moduli $m$, for $\Mcl{MOD}_q$ with $\gcd(q,mm')=1$. The function
$\Mcl{AND}$ is stable, but one of its level sets is a single point.

\paragraph{Non-explicit lower bounds.}
Williams~\cite{M-Williams}, Murray and Williams~\cite{M-MurrayWilliams}, and
Chen, Lyu and Williams~\cite{M-ChenLyuWilliams} prove lower bounds against
$\Mcl{ACC}^0$ circuits of every constant depth. Some of these results extend to
$\Mcl{ACC}^0\circ\Mcl{THR}$~\cite{M-WilliamsTHR}, a class that contains every
$\Mcl{MOD}_m\circ\Mcl{SYM}_w$ circuit of polynomial size: a $\Mcl{SYM}_w$ gate
$G(z)$ equals $\sum_t G(t)\bigl([z\ge t]-[z\ge t+1]\bigr)$, a sum of $O(wk)$
threshold gates. The hard functions of these results lie in classes such as
$\mathsf{NEXP}$ or $\mathsf{NQP}$ and are not known to lie in $\mathsf{P}$, and
the size bounds are subexponential. Theorem~\ref{M:thm} concerns a much smaller class,
but its hard function $\MIP_q$ lies in $\Mcl{MOD}_q\circ\Mcl{AND}_2$.

\subsection{Outline of the proof}\label{M:sec-outline}

The proof has three steps.
\begin{enumerate}
\item \emph{Covering.} By Lucas's theorem and the Chinese remainder theorem, the
  set where the top gate's sum is nonzero modulo $m$ is the union of the supports
  of $r_m$ polynomials $F_i$ over the fields $\MFF_{p_i}$, one per prime
  $p_i\mid m$. Each $F_i$ has degree at most $D$ in the bottom gates
  (Section~\ref{M:sec-cover}).
\item \emph{Block structure.} A product of at most $D$ gates of type
  $\Mcl{SYM}_w$ depends on $x$ only through the counts of $x$ on the blocks of a
  partition of $[k]$ into at most $c$ blocks. Hence each $F_i$ is a sum of at most
  $(s+1)^D$ such \emph{Young pieces}.
\item \emph{The one-sided lemma.} For each fixed $y$, a sum of $e^{\varepsilon k}$
  Young pieces that vanishes on the residue class
  $\{x:|x\cap Y|\equiv r\pmod q\}$ vanishes at every generic point $x$
  (Theorem~\ref{M:thm-osl}). Hence every $F_i$ vanishes almost everywhere, while
  the supports of the $F_i$ cover a level set of $\MIP_q$, which has constant
  density.
\end{enumerate}
The third step, the main part of the proof, is proved in
Section~\ref{M:sec-osl-proof} by a derivative recursion combined with an exact
algebraic identity. Along a line of exchanges, the restriction of the function
satisfies a linear difference equation of low order. It also vanishes on an
arithmetic progression of step $q$, and, as sketched in the introduction, a determinant that is a power of $q$
forces it to vanish identically.

\subsection{The covering reduction}\label{M:sec-cover}

Fix a circuit as in Definition~\ref{M:def-model} and write
$L(g):=\sum_{j=1}^{s}a_jg_j$ for $g\in\{0,1\}^s$. For a prime power $p^e$ and
an integer $n\ge0$, let $d_t(n)\in\{0,\dots,p-1\}$ denote the $t$-th digit of
$n$ in base $p$.

\begin{lemma}\label{M:lem-digit}
Let $p^e$ be a prime power, $a\in\MZZ^s$, and let $\bar a_j\in\{0,\dots,p^e-1\}$
satisfy $\bar a_j\equiv a_j\pmod{p^e}$. Put $\bar L(g):=\sum_j\bar a_jg_j$. For
each $0\le t<e$ there is a multilinear polynomial $Q_t\in\MFF_p[g_1,\dots,g_s]$
of degree at most $p^t$ such that $Q_t(g)=d_t(\bar L(g))\bmod p$ for all
$g\in\{0,1\}^s$.
\end{lemma}

\begin{proof}
By Lucas's theorem~\cite{M-Lucas}, $\binom{n}{p^t}\equiv d_t(n)\pmod p$ for every
integer $n\ge0$, since $p^t$ has a single nonzero digit, equal to $1$, in
position $t$. By Vandermonde's identity, for $g\in\{0,1\}^s$,
\[
  \binom{\bar L(g)}{p^t}
  =\sum_{t_1+\dots+t_s=p^t}\ \prod_{j=1}^{s}\binom{\bar a_jg_j}{t_j}
  =\sum_{t_1+\dots+t_s=p^t}\ \prod_{j:\,t_j\ge1}g_j\binom{\bar a_j}{t_j},
\]
because $\binom{\bar a_jg_j}{t_j}$ equals $1$ if $t_j=0$ and equals
$g_j\binom{\bar a_j}{t_j}$ if $t_j\ge1$ and $g_j\in\{0,1\}$. Each product on the
right is a monomial in at most $p^t$ distinct variables. Reducing the integer
coefficients modulo $p$ gives $Q_t$.
\end{proof}

\begin{lemma}\label{M:lem-pp}
Let $p^e$ be a prime power and $a\in\MZZ^s$. There is a multilinear polynomial
$P\in\MFF_p[g_1,\dots,g_s]$ of degree at most $p^e-1$, with at most
$(s+1)^{p^e-1}$ monomials, such that
$P(g)=[\,L(g)\not\equiv0\pmod{p^e}\,]$ for all $g\in\{0,1\}^s$.
\end{lemma}

\begin{proof}
We have $L(g)\equiv\bar L(g)\pmod{p^e}$, and $\bar L(g)\ge0$. So
$L(g)\equiv0\pmod{p^e}$ if and only if $d_t(\bar L(g))=0$ for all $t<e$. By
Fermat's little theorem, $z^{p-1}=[z\ne0]$ for $z\in\MFF_p$. Let $Q_t$ be as in
Lemma~\ref{M:lem-digit} and put
\[
  P:=1-\prod_{t=0}^{e-1}\bigl(1-Q_t^{\,p-1}\bigr).
\]
On $\{0,1\}^s$ this equals $[\exists t<e:\ d_t(\bar L(g))\ne0]
=[L(g)\not\equiv0\pmod{p^e}]$. Its degree is at most
$\sum_{t<e}(p-1)p^t=p^e-1$ (this is also Lemma~\ref{thr:lem-poly}(b)). Replacing every power $g_j^{\ell}$ with $\ell\ge1$
by $g_j$ preserves the values on $\{0,1\}^s$ and does not increase the degree. A
multilinear polynomial of degree at most $d$ in $s$ variables has at most
$\sum_{\ell\le d}\binom{s}{\ell}\le\sum_{\ell\le d}\binom{d}{\ell}s^{\ell}
=(s+1)^d$ monomials.
\end{proof}

\begin{lemma}\label{M:lem-crt}
Let $m=\prod_{i=1}^{r_m}p_i^{e_i}$, and let $P_i\in\MFF_{p_i}[g]$ be the
polynomial of Lemma~\ref{M:lem-pp} for the prime power $p_i^{e_i}$. Then for
every $g\in\{0,1\}^s$,
\[
  L(g)\equiv0\pmod m\iff P_i(g)=0\ \text{for all } i\le r_m.
\]
\end{lemma}

\begin{proof}
By the Chinese remainder theorem, $L(g)\equiv0\pmod m$ if and only if
$L(g)\equiv0\pmod{p_i^{e_i}}$ for every $i$. Apply Lemma~\ref{M:lem-pp}.
\end{proof}

The polynomials $P_i$ live over different fields (Section~\ref{M:sec-prior}), so they cannot be combined
into one polynomial. Lemma~\ref{M:lem-crt} only says that their supports cover
the set $\{L\not\equiv0\pmod m\}$.

Next we record the block structure of products of gates. A \emph{partition} of
$[k]$ is a set of nonempty, pairwise disjoint \emph{blocks} with union $[k]$.
For a partition $\Pi=\{B_1,\dots,B_{c'}\}$ (in a fixed order) and $u\subseteq[k]$
let $\Mct_\Pi(u):=(|u\cap B_1|,\dots,|u\cap B_{c'}|)$ be the \emph{count
vector} of $u$ on $\Pi$.

\begin{lemma}\label{M:lem-young}
Let $g_j(x,y)=G_j(\langle u_j,x\rangle+\langle v_j,y\rangle)$, $j\in S$, be
$\Mcl{SYM}_w$ gates. For $j\in S$ and $b\in\{-w,\dots,w\}$ let
$U_{j,b}:=\{i\in[k]:u_{j,i}=b\}$. Let $\Pi_S$ be the common refinement of the
partitions $\{U_{j,b}\}_{b}$ (empty parts removed) over $j\in S$ (for $S=\emptyset$,
$\Pi_\emptyset:=\{[k]\}$). Then $\Pi_S$
has at most $(2w+1)^{|S|}$ blocks, it depends only on $(u_j)_{j\in S}$, and
$\prod_{j\in S}g_j(x,y)$ is a function of $(\Mct_{\Pi_S}(x),y)$.
\end{lemma}

\begin{proof}
Each block of $\Pi_S$ is determined by the vector $(u_{j,i})_{j\in S}$ shared by
its elements $i$, which takes at most $(2w+1)^{|S|}$ values. Each $U_{j,b}$ is a
union of blocks of $\Pi_S$. Thus
$\langle u_j,x\rangle=\sum_b b\,|x\cap U_{j,b}|$ is a sum of entries of
$\Mct_{\Pi_S}(x)$ with integer coefficients.
\end{proof}

\begin{corollary}\label{M:cor-pieces}
For $i\le r_m$ let
\[
  F_i(x,y):=P_i\bigl(g_1(x,y),\dots,g_s(x,y)\bigr)\in\MFF_{p_i}.
\]
Then
\[
  F_i(x,y)=\sum_{S\in\mathcal S_i}\varphi_S\bigl(\Mct_{\Pi_S}(x),y\bigr),
\]
where $\mathcal S_i$ is the set of monomials of $P_i$, so that
$|\mathcal S_i|\le(s+1)^{D}$. Each $\Pi_S$ has at most $c=(2w+1)^D$ blocks and
does not depend on $y$, and each $\varphi_S$ is $\MFF_{p_i}$-valued.
\end{corollary}

\begin{proof}
Write $P_i=\sum_{S\in\mathcal S_i}\lambda_S\prod_{j\in S}g_j$ with
$\lambda_S\in\MFF_{p_i}$ and $|S|\le p_i^{e_i}-1\le D$. Apply
Lemma~\ref{M:lem-young} to each monomial and absorb $\lambda_S$ into
$\varphi_S$. The bound on $|\mathcal S_i|$ is Lemma~\ref{M:lem-pp}.
\end{proof}

\subsection{Young sums and the one-sided lemma}\label{M:sec-osl}

\begin{definition}[Young sums]\label{M:def-young}
Let $G\subseteq[k]$ be a ground set and $p$ a prime. A \emph{piece} $J$ on $G$
consists of a partition $\Pi_J$ of $G$ and a function $\varphi_J$ from count
vectors to $\MFF_p$. It defines the function
$u\mapsto\varphi_J(\Mct_{\Pi_J}(u))$ on subsets $u\subseteq G$. A \emph{Young
sum} over a finite family $\MJ$ of pieces is
\[
  F(u)=\sum_{J\in\MJ}\varphi_J\bigl(\Mct_{\Pi_J}(u)\bigr),\qquad u\subseteq G.
\]
The functions $\varphi_J$ are arbitrary, and distinct pieces may have the same
partition.
\end{definition}

For $Y\subseteq[k]$ and $r\in\MZZ_q$ let
$V_r(Y):=\{u\subseteq[k]:|u\cap Y|\equiv r\pmod q\}$, and write
$Y^{c}:=[k]\setminus Y$. For a family $\MJ$ of pieces on $[k]$ let
\[
  \MT(\MJ):=\{B\cap B':\ B\in\Pi_J,\ B'\in\Pi_{J'},\ J,J'\in\MJ\}
\]
be the set of pairwise intersections of blocks. Here $J=J'$ and $B=B'$ are
allowed.
If every partition has at most $c$ blocks, then
$|\MT(\MJ)|\le(c|\MJ|)^2$. We fix
\[
  \eta:=\frac1{100},\qquad L_0:=\frac{k}{400c^2}.
\]

\begin{definition}[Generic points]\label{M:def-generic}
Let $\MJ$ be a family of pieces on $[k]$, each with at most $c$ blocks. A pair
$(Y,x)$ of subsets of $[k]$ is \emph{generic for $\MJ$} if every
$T\in\MT(\MJ)$ satisfies
\begin{align*}
  &\text{(H)}\quad \bigl||T\cap Y|-\tfrac12|T|\bigr|\le\eta|T|+L_0,\\
  &\text{(B)}\quad \bigl||T\cap Y\cap x|-\tfrac12|T\cap Y|\bigr|\le\eta|T|+L_0
   \quad\text{and}\\
  &\phantom{\text{(B)}}\quad
   \bigl||T\cap Y^{c}\cap x|-\tfrac12|T\cap Y^{c}|\bigr|\le\eta|T|+L_0.
\end{align*}
\end{definition}

The following theorem is the core of the proof. We prove it in
Section~\ref{M:sec-osl-proof}.

\begin{theorem}[One-sided lemma]\label{M:thm-osl}
Let $q\ge2$ be an integer, $p$ a prime with $p\nmid q$, and $c\ge2$. Put
$\varepsilon_0=\varepsilon_0(c,q):=1/(C_0c^8q)$ with $C_0=2\cdot10^7$. There is
$k_0=k_0(c,q)$ such that the following holds for every $k\ge k_0$. Let $F$ be a
Young sum on $[k]$ over a family $\MJ$ of at most $e^{\varepsilon_0k}$ pieces, each
with at most $c$ blocks. Let $Y\subseteq[k]$ and $r\in\MZZ_q$, and assume
$F(u)=0$ for every $u\in V_r(Y)$. Then $F(x)=0$ for every $x\subseteq[k]$ such
that $(Y,x)$ is generic for $\MJ$.
\end{theorem}

The hypothesis is one-sided: $F$ vanishes on one residue class, and nothing is
assumed about $F$ elsewhere. Without the genericity condition the conclusion
fails. For example, $u\mapsto[\,|u\cap Y|\not\equiv r\pmod q\,]$ is a single
piece with the two blocks $Y$ and $Y^c$, and it vanishes exactly on $V_r(Y)$.
The larger of these two blocks violates (H).

\begin{lemma}\label{M:lem-generic}
Fix a nonempty family $\MJ$ of pieces on $[k]$, each with at most $c\ge1$ blocks.
Let $x,y\in\{0,1\}^k$ be independent and uniform, and $Y=\Msupp(y)$. Then
\[
  \Pr\bigl[(Y,x)\text{ is not generic for }\MJ\bigr]\le6(c|\MJ|)^2e^{-k/(5000c^2)}.
\]
\end{lemma}

\begin{proof}
We use Hoeffding's inequality: if $Z\sim\mathrm{Bin}(n,\frac12)$ with $n\ge1$,
then $\Pr[|Z-\frac n2|>\lambda]\le2e^{-2\lambda^2/n}$. Fix $T\in\MT(\MJ)$ with
$T\ne\emptyset$, since the conditions are trivial for $T=\emptyset$. The variable
$|T\cap Y|$ is $\mathrm{Bin}(|T|,\frac12)$. By $(a+b)^2\ge4ab$,
\[
  \frac{2(\eta|T|+L_0)^2}{|T|}\ge8\eta L_0=\frac{k}{5000c^2},
\]
so (H) fails for $T$ with probability at most $2e^{-k/(5000c^2)}$. Condition on
$y$. If $T\cap Y\ne\emptyset$, then $|T\cap Y\cap x|$ is
$\mathrm{Bin}(|T\cap Y|,\frac12)$, and since $|T|\ge|T\cap Y|$ the same
computation bounds the failure probability of the first half of (B) by
$2e^{-k/(5000c^2)}$. The second half is identical with $Y^c$ in place of $Y$.
A union bound over the at most $(c|\MJ|)^2$ sets $T$ and the three conditions gives
the claim.
\end{proof}

\subsection{Proof of Theorem~\ref{M:thm} from the one-sided lemma}
\label{M:sec-proofM}

A \emph{two-sided Young sum} is a function
\[
  F(x,y)=\sum_{J\in\MJ}\varphi_J\bigl(\Mct_{\Pi_J}(x),y\bigr)\in\MFF_p,
  \qquad x,y\subseteq[k],
\]
where each $\Pi_J$ is a partition of $[k]$ that does not depend on $y$, and the
functions $\varphi_J$ are arbitrary. Corollary~\ref{M:cor-pieces} says that each
cover $F_i$ is a two-sided Young sum over $\MFF_{p_i}$.

\begin{lemma}\label{M:lem-twosided}
Let $q\ge2$, let $p$ be a prime with $p\nmid q$, let $c\ge2$, and let
$k\ge k_0(c,q)$. Let $F$ be a two-sided Young sum over a family $\MJ$ of at most
$e^{\varepsilon_0k}$ pieces, each partition having at most $c$ blocks. If $F$ vanishes on $\mathcal{L}_r$ for
some $r\in\MZZ_q$, then
\[
  \Pr_{x,y}\bigl[F(x,y)\ne0\bigr]\le6(c|\MJ|)^2e^{-k/(5000c^2)}
\]
for independent uniform $x,y\in\{0,1\}^k$.
\end{lemma}

\begin{proof}
If $\MJ=\emptyset$ then $F\equiv0$, so let $\MJ\ne\emptyset$. Fix $y$ and let $F^{y}(x):=F(x,y)$. This is a Young sum in $x$ over the family
with partitions $\Pi_J$ and functions $\varphi_J(\cdot,y)$. The partitions, and
hence $\MT(\MJ)$ and the notion of genericity, do not depend on $y$. Since
$\langle x,y\rangle=|x\cap Y|$, the function $F^{y}$ vanishes on $V_r(Y)$. By
Theorem~\ref{M:thm-osl}, $F^{y}(x)=0$ whenever $(Y,x)$ is generic. Hence
$\{F\ne0\}\subseteq\{(Y,x)\text{ not generic}\}$, and
Lemma~\ref{M:lem-generic} bounds the probability of the latter.
\end{proof}

\begin{proof}[Proof of Theorem~\ref{M:thm}]
Let $\varepsilon:=\varepsilon_0(c,q)$ and let $k_0=k_0(c,q)$ be as in
Theorem~\ref{M:thm-osl}. Since $c\ge3$ and $C_0\ge10^4$ we have
$2\varepsilon\le1/(10^4c^2)$. Let $\omega:=e^{2\pi i/q}$ and
$\lambda_q:=|3+\omega|/4<1$. Let $k_1\ge k_0$ be least such that
\begin{equation}\label{M:eq-k1}
  6c^2e^{-k/(10^4c^2)}<\frac{1}{r_m}\Bigl(\frac1q-\lambda_q^{k}\Bigr)
  \qquad\text{for all }k\ge k_1 .
\end{equation}
It exists because the left side decreases to $0$ and the right side increases
to $1/(qr_m)$. Fix $k\ge k_1$ and a circuit of size $s$ computing
$f\in\{\MIP_q,\neg\MIP_q\}$, and suppose for a contradiction that
$(s+1)^D<e^{\varepsilon k}$.

We first express the circuit through its covers. Let $L(x,y):=\sum_ja_jg_j(x,y)$ and let $F_i$ be as in
Corollary~\ref{M:cor-pieces}. By Lemma~\ref{M:lem-crt},
\[
  \{(x,y):L(x,y)\not\equiv0\pmod m\}=\bigcup_{i\le r_m}\Msupp F_i .
\]
We claim that there are $r\in\{0,1\}$ and $Z\in\{\mathcal{L}_0,\mathcal{L}_0^{c}\}$ with
$\bigcup_i\Msupp F_i=Z$ and $Z\cap \mathcal{L}_r=\emptyset$. There are four cases.
\begin{itemize}
\item $A=\{0\}$ and $f=\MIP_q$. Then $L\equiv0$ exactly on $\mathcal{L}_0$. Take
  $Z=\mathcal{L}_0^{c}$ and $r=0$.
\item $A=\{0\}$ and $f=\neg\MIP_q$. Then $L\equiv0$ exactly on $\mathcal{L}_0^{c}$. Take
  $Z=\mathcal{L}_0$ and $r=1$. Note that $\mathcal{L}_1\cap \mathcal{L}_0=\emptyset$ as $q\ge2$.
\item $A=\MZZ_m\setminus\{0\}$ and $f=\MIP_q$. Then $L\not\equiv0$ exactly on
  $\mathcal{L}_0$. Take $Z=\mathcal{L}_0$ and $r=1$.
\item $A=\MZZ_m\setminus\{0\}$ and $f=\neg\MIP_q$. Then $L\not\equiv0$ exactly
  on $\mathcal{L}_0^{c}$. Take $Z=\mathcal{L}_0^{c}$ and $r=0$.
\end{itemize}
In each case every $F_i$ vanishes on $\mathcal{L}_r$, because $\Msupp F_i\subseteq Z$.

Next we show that some cover is often nonzero. For $b\in\MZZ_q$ and uniform $x,y$,
\[
  \Pr[(x,y)\in \mathcal{L}_b]=\frac1q\sum_{t\in\MZZ_q}\omega^{-tb}\,
  \MEx\bigl[\omega^{t\langle x,y\rangle}\bigr]
  =\frac1q\sum_{t\in\MZZ_q}\omega^{-tb}\Bigl(\frac{3+\omega^{t}}{4}\Bigr)^{k}.
\]
Since $|3+\omega^t|^2=10+6\cos(2\pi t/q)$, we have $|3+\omega^t|/4\le\lambda_q$
for $t\not\equiv0$. Hence $|\Pr[\mathcal{L}_b]-1/q|\le\lambda_q^k$, and
$\Pr[Z]\ge\min(\frac1q,1-\frac1q)-\lambda_q^k=\frac1q-\lambda_q^k$. So some
$i$ satisfies
\[
  \Pr[F_i\ne0]\ge\frac1{r_m}\Bigl(\frac1q-\lambda_q^{k}\Bigr).
\]

On the other hand, every cover is rarely nonzero. The cover $F_i$ is a two-sided Young sum over $\MFF_{p_i}$ with
$|\mathcal S_i|\le(s+1)^D<e^{\varepsilon k}$ pieces, each partition having at most $c$
blocks (Corollary~\ref{M:cor-pieces}). We have $p_i\nmid q$ because
$\gcd(m,q)=1$, and $k\ge k_0$. By Lemma~\ref{M:lem-twosided},
\[
  \Pr[F_i\ne0]\le6c^2|\mathcal S_i|^2e^{-k/(5000c^2)}
  \le6c^2e^{2\varepsilon k-k/(5000c^2)}\le6c^2e^{-k/(10^4c^2)} .
\]
This contradicts~\eqref{M:eq-k1}. Hence $(s+1)^D\ge e^{\varepsilon k}$.
\end{proof}

\subsection{Proof of the one-sided lemma}\label{M:sec-osl-proof}

We prove Theorem~\ref{M:thm-osl} with $k_0$ the constant of
Lemma~\ref{M:lem-params} below. Throughout this subsection we fix $q$, $p$,
$c$, $k\ge k_0$, the family $\MJ$ with
$|\MJ|\le e^{\varepsilon_0k}$, the Young sum $F$, the set $Y$, the residue
$r$, and a point $x$ such that $(Y,x)$ is generic for $\MJ$. We may assume
$\MJ\ne\emptyset$. Every block mentioned below is a block of the partition $\Pi_J$ of some
$J\in\MJ$. We call such blocks \emph{original blocks}. We set
\[
  \rho:=\frac1{5000c^4},\qquad
  \Delta:=\Bigl\lceil\frac{\ln|\MJ|}{\rho}\Bigr\rceil+1 .
\]

\begin{lemma}\label{M:lem-params}
There is $k_0=k_0(c,q)$ such that for all $k\ge k_0$ and
$|\MJ|\le e^{\varepsilon_0k}$ the following hold:
\begin{align*}
  &\text{(P1)}\quad \Delta\le k/(1000c);\qquad\qquad
  \text{(P2)}\quad \ln\bigl(4(c|\MJ|)^2\bigr)\le k/(2\cdot10^4c^8);\\
  &\text{(P3)}\quad 24c\rho k+10\Delta\le k/(96c^3);\qquad
  \text{(P4)}\quad q\bigl(4c\ln(2k|\MJ|)+1\bigr)\le k/(32c^2).
\end{align*}
\end{lemma}

\begin{proof}
Since $\varepsilon_0=1/(C_0c^8q)$ with $C_0=2\cdot10^7$, we have
$\Delta\le5000c^4\ln|\MJ|+2\le k/(4000c^4q)+2$. This gives (P1) once
$k\ge4000c$. For (P3), $24c\rho k=0.0048\,k/c^3$ and
$10\Delta\le k/(400c^4q)+20\le0.000625\,k/c^3+20$. Since
$1/96>0.0104$, (P3) holds once $k\ge5000c^3$. For (P2),
$\ln(4(c|\MJ|)^2)\le\ln4+2\ln c+2\varepsilon_0k$ and
$2\varepsilon_0k\le k/(4\cdot10^4c^8)$. So (P2) holds once
$\ln4+2\ln c\le k/(4\cdot10^4c^8)$. For (P4),
$q(4c\ln(2k|\MJ|)+1)\le4cq\varepsilon_0k+q(4c\ln(2k)+1)$ and
$4cq\varepsilon_0k\le k/(64c^2)$. So (P4) holds once
$q(4c\ln(2k)+1)\le k/(64c^2)$. Each of these conditions holds for all
sufficiently large $k$ in terms of $c$ and $q$.
\end{proof}

All the conditions on $k$ have the form $k\ge\mathrm{poly}(c,q)$. We use this in
Remark~\ref{M:rem-weights}.

\paragraph{The derivative tree.}
Count vectors are always taken with respect to original blocks. For $J\in\MJ$
and $u\subseteq[k]$ let $\Mct_J(u):=(|u\cap B|)_{B\in\Pi_J}$. A pair $(a,b)$ of
distinct elements of $[k]$ is \emph{transparent} to $J$ if $a$ and $b$ lie in
the same block of $\Pi_J$. In that case
$\Mct_J(w\cup\{a\})=\Mct_J(w\cup\{b\})$ for every $w$ avoiding $a$ and $b$.

The nodes of the tree are finite sequences of ordered pairs. Each node $v$
carries a ground set $G_v\subseteq[k]$, a set $Y_v\subseteq G_v$, a residue
$r_v\in\MZZ_q$, a subfamily $\MJ_v\subseteq\MJ$, and a function
$F_v\colon2^{G_v}\to\MFF_p$. The root is the empty sequence, with
$G_{\mathrm{root}}=[k]$, $Y_{\mathrm{root}}=Y$, $r_{\mathrm{root}}=r$, $\MJ_{\mathrm{root}}=\MJ$
and $F_{\mathrm{root}}=F$. Let $v$ be a node.
\begin{itemize}
\item A pair $(a,b)$ of distinct elements of $G_v$ is \emph{admissible} for $v$
  if $a,b\in Y_v$ or $a,b\in G_v\setminus Y_v$. An admissible pair is
  \emph{good} for $v$ if at least $\max(1,\rho|\MJ_v|)$ pieces of $\MJ_v$ are
  transparent to it.
\item Each good pair $(a,b)$ gives a child $v_{ab}$ of $v$ (the sequence $v$
  extended by $(a,b)$), with
  \begin{gather*}
    G_{v_{ab}}:=G_v\setminus\{a,b\},\quad
    Y_{v_{ab}}:=Y_v\setminus\{a,b\},\quad
    r_{v_{ab}}:=r_v-[a\in Y],\\
    \MJ_{v_{ab}}:=\{J\in\MJ_v:\ J\text{ is not transparent to }(a,b)\},\\
    F_{v_{ab}}(w):=F_v(w\cup\{a\})-F_v(w\cup\{b\})\qquad
    (w\subseteq G_v\setminus\{a,b\}).
  \end{gather*}
\end{itemize}

\begin{lemma}\label{M:lem-tree}
Let $v$ be a node at depth $j$.
\begin{enumerate}
\item $|G_v|=k-2j$ and $Y_v=Y\cap G_v$.
\item There are functions $\varphi^{v}_J$ such that
  $F_v(u)=\sum_{J\in\MJ_v}\varphi^v_J(\Mct_J(u))$ for all $u\subseteq G_v$.
\item $F_v(u)=0$ for every $u\subseteq G_v$ with
  $|u\cap Y_v|\equiv r_v\pmod q$.
\item $|\MJ_v|\le|\MJ|(1-\rho)^j$, and each child of $v$ has a smaller family than
  $v$. If $\MJ_v\ne\emptyset$, then $j\le\Delta-1$.
\item If $\MJ_v=\emptyset$, then $F_v\equiv0$ and $v$ has no children.
\end{enumerate}
\end{lemma}

\begin{proof}
Item~1 is clear. For item~2 we induct on $j$. At the root it is the
definition of $F$. Let $(a,b)$ be good for $v$ and let $b_J(a)$ and $b_J(b)$ be the
blocks of $\Pi_J$ containing $a$ and $b$. For $w\subseteq G_v\setminus\{a,b\}$
we have $\Mct_J(w\cup\{a\})=\Mct_J(w)+e_{b_J(a)}$, where $e_B$ denotes the
unit vector indexed by a block $B$. So
\[
  F_{v_{ab}}(w)=\sum_{J\in\MJ_v}\Bigl(\varphi^v_J\bigl(\Mct_J(w)+e_{b_J(a)}\bigr)
  -\varphi^v_J\bigl(\Mct_J(w)+e_{b_J(b)}\bigr)\Bigr).
\]
The term of $J$ vanishes identically if $b_J(a)=b_J(b)$, that is, if
$J$ is transparent to $(a,b)$. The remaining terms are indexed by
$\MJ_{v_{ab}}$, and each is a function of $\Mct_J(w)$.

For item~3 we also induct on $j$. At the root it is the hypothesis on $F$. Let
$w\subseteq G_v\setminus\{a,b\}$ with
$|w\cap Y_{v_{ab}}|\equiv r_v-[a\in Y]\pmod q$. The pair $(a,b)$ is admissible,
so $[a\in Y]=[b\in Y]$. Hence
$|(w\cup\{a\})\cap Y_v|=|(w\cup\{b\})\cap Y_v|=|w\cap Y_v|+[a\in Y]\equiv r_v$.
By induction both terms in the definition of $F_{v_{ab}}(w)$ vanish.

For item~4, a good pair is transparent to at least $\max(1,\rho|\MJ_v|)$ pieces,
and all of them are removed. Hence
$|\MJ_{v_{ab}}|\le\min\{|\MJ_v|-1,(1-\rho)|\MJ_v|\}$. If $\MJ_v\ne\emptyset$ then
$1\le|\MJ|(1-\rho)^j\le|\MJ|e^{-\rho j}$, so $j\le\ln|\MJ|/\rho<\Delta$. Item~5 holds
because an empty sum vanishes and no pair is transparent to at least one piece
of an empty family.
\end{proof}

In particular the tree is finite and has depth at most $\Delta$.

\paragraph{The global matching.}
Let $P_0:=Y\setminus x$ and $Q_0:=Y^c\cap x$. Let $\sigma$ be a uniformly random
maximum matching between $P_0$ and $Q_0$. Concretely, if $|P_0|\le|Q_0|$ then $\sigma$
is a uniformly random injection $P_0\to Q_0$, and otherwise a uniformly random
injection $Q_0\to P_0$. We regard $\sigma$ as a set of $\min(|P_0|,|Q_0|)$ pairwise
disjoint pairs $\pi=(i_\pi,j_\pi)$ with $i_\pi\in P_0$ and $j_\pi\in Q_0$. For
$A\subseteq\sigma$ let
\[
  x^{A}:=\bigl(x\cup\{i_\pi:\pi\in A\}\bigr)\setminus\{j_\pi:\pi\in A\}.
\]
We say that $x^A$ is obtained from $x$ by \emph{applying} the pairs of $A$.
Since $i_\pi\in Y\setminus x$ and $j_\pi\in Y^c\cap x$, we have
$|x^A\cap Y|=|x\cap Y|+|A|$, and $\pi\in A$ if and only if $i_\pi\in x^A$, if
and only if $j_\pi\notin x^A$.

For $T\subseteq[k]$ let $X_T:=|\{\pi\in\sigma:\pi\subseteq T\}|$. For an original
block $B$ and a piece $J\in\MJ$ let
\begin{align*}
  U^0(B)&:=X_B,\\
  T^0_J(B)&:=\sum_{B'\in\Pi_J}X_{B\cap B'}
  =\bigl|\{\pi\in\sigma:\ \pi\subseteq B,\
  \pi\text{ is transparent to }J\}\bigr|.
\end{align*}

\begin{lemma}\label{M:lem-sigma}
With probability at least $1/2$ over $\sigma$, every original block $B$ with
$|B|\ge k/(2c)$ and every $J\in\MJ$ satisfy
\[
  \text{($\Sigma$1)}\quad U^0(B)\ge\frac{|B|^2}{6k},\qquad\qquad
  \text{($\Sigma$2)}\quad T^0_J(B)\ge\frac{U^0(B)}{2c}.
\]
\end{lemma}

\begin{proof}
We first estimate the sizes of the sets involved. Let $T\in\MT(\MJ)$. By (B),
$|T\cap P_0|=|T\cap Y|-|T\cap Y\cap x|=\frac12|T\cap Y|\pm(\eta|T|+L_0)$, and by
(H), $\frac12|T\cap Y|=\frac14|T|\pm\frac12(\eta|T|+L_0)$. So
\begin{equation}\label{M:eq-sizes}
  \Bigl||T\cap P_0|-\tfrac14|T|\Bigr|\le\delta_T,\qquad
  \Bigl||T\cap Q_0|-\tfrac14|T|\Bigr|\le\delta_T,\qquad
  \delta_T:=\tfrac32(\eta|T|+L_0),
\end{equation}
where the bound for $Q_0$ follows in the same way from
$|T\cap Y^c|=|T|-|T\cap Y|$. Every original block $B$ equals $B\cap B$ and lies
in $\MT(\MJ)$. Summing~\eqref{M:eq-sizes} over the at most $c$ blocks of one
partition gives $\bigl||P_0|-\frac k4\bigr|,\bigl||Q_0|-\frac k4\bigr|
\le\frac32(\eta k+cL_0)\le0.017k$, since $cL_0\le k/800$. Hence
$n':=\max(|P_0|,|Q_0|)$ satisfies $0.233k\le n'\le0.267k$.

Next we identify the distribution of each $X_T$. Suppose $|P_0|\le|Q_0|$. Then $\sigma(T\cap P_0)$ is a uniformly
random subset of $Q_0$ of size $|T\cap P_0|$, and $X_T=|\sigma(T\cap P_0)\cap T|$. Thus
$X_T$ is hypergeometric: it counts the marked elements among $|T\cap P_0|$ draws
without replacement from a population of size $n'$ with $|T\cap Q_0|$ marked
elements. The case $|P_0|>|Q_0|$ is symmetric. In both cases
$\MEx X_T=|T\cap P_0|\,|T\cap Q_0|/n'$, the number of draws is at most $k$, and
Hoeffding's inequality for sampling without replacement~\cite[Section~6]{M-Hoeffding}
gives $\Pr[|X_T-\MEx X_T|\ge\tau]\le2e^{-2\tau^2/k}$. The bound is trivial when
there are no draws.

We now bound the means of these variables. Let $B$ be an original block with $|B|\ge k/(2c)$. Then
$L_0\le|B|/(200c)\le|B|/400$ and $\delta_B\le0.01875|B|$. So $|B\cap P_0|$ and
$|B\cap Q_0|$ lie in $[0.23125|B|,0.26875|B|]$, and
\begin{equation}\label{M:eq-U-mean}
  \frac{|B|^2}{5k}\le\MEx U^0(B)\le\frac{0.31|B|^2}{k}.
\end{equation}
Let $J\in\MJ$ and $T=B\cap B'$ with $B'\in\Pi_J$. Using
$((a-b)_+)^2\ge a^2-2ab$ for $a,b\ge0$ and~\eqref{M:eq-sizes},
\begin{align*}
  |T\cap P_0|\,|T\cap Q_0|&\ge\frac{|T|^2}{16}-\frac{|T|\delta_T}{2}
  =\Bigl(\frac1{16}-\frac{3\eta}4\Bigr)|T|^2-\frac34L_0|T|\\
  &=0.055|T|^2-0.75L_0|T|.
\end{align*}
The sets $B\cap B'$, $B'\in\Pi_J$, partition $B$ into at most $c$ parts. By
Cauchy--Schwarz $\sum_{B'}|B\cap B'|^2\ge|B|^2/c$, and
$\sum_{B'}|B\cap B'|=|B|$. With $L_0|B|\le|B|^2/(200c)$ we obtain
\begin{equation}\label{M:eq-T-mean}
  \MEx T^0_J(B)\ge\frac{(0.055-0.00375)|B|^2}{c\,n'}\ge\frac{0.19|B|^2}{ck}.
\end{equation}

Finally we prove concentration. Let $\tau:=k/(200c^4)$. There are at most $(c|\MJ|)^2$ sets
in $\MT(\MJ)$. By (P2), with probability at least
$1-2(c|\MJ|)^2e^{-2\tau^2/k}=1-2(c|\MJ|)^2e^{-k/(2\cdot10^4c^8)}\ge\frac12$, every $X_T$
with $T\in\MT(\MJ)$ is within $\tau$ of its mean. Assume this. Let $B$ be an
original block with $|B|\ge k/(2c)$, so that $|B|^2/k\ge k/(4c^2)$. Since
$\tau\le k/(120c^2)\le|B|^2/(30k)$, \eqref{M:eq-U-mean} gives
$U^0(B)\ge|B|^2/(5k)-\tau\ge|B|^2/(6k)$, which is ($\Sigma$1). Next,
$T^0_J(B)$ is a sum of at most $c$ variables $X_T$, so
by~\eqref{M:eq-U-mean} and~\eqref{M:eq-T-mean},
\[
  T^0_J(B)-\frac{U^0(B)}{2c}
  \ge\frac{0.19|B|^2}{ck}-c\tau-\frac{0.155|B|^2}{ck}-\frac{\tau}{2c}
  \ge\frac{0.035k}{4c^3}-\frac{1.125\,k}{200c^3}>0,
\]
using $c+1/(2c)\le1.125c$. This is ($\Sigma$2).
\end{proof}

We fix a matching $\sigma$ with properties ($\Sigma$1) and ($\Sigma$2) for the
rest of the proof. It does not depend on any node of the tree.

\paragraph{The invariant sets and the claim.}
For a node $v$ at depth $j$ let
\[
  \MW(v):=\bigl\{u\subseteq G_v:\ |u\,\triangle\,(x^{A}\cap G_v)|\le8j
  \text{ for some }A\subseteq\sigma\bigr\}.
\]
We prove the following claim for every node $v$:
\[
  \text{(E$_v$)}\qquad F_v(u)=0\quad\text{for every }u\in\MW(v).
\]
The root has depth $0$ and $x=x^{\emptyset}\in\MW(\mathrm{root})$, so
(E$_{\mathrm{root}}$) gives $F(x)=0$, which is Theorem~\ref{M:thm-osl}. We
prove (E$_v$) by downward induction on the depth. If $\MJ_v=\emptyset$, then
$F_v\equiv0$ by Lemma~\ref{M:lem-tree}, and (E$_v$) holds. This covers all nodes
of depth at least $\Delta$. Now fix a node $v$ at depth $j\le\Delta-1$ with
$\MJ_v\ne\emptyset$, and assume (E$_{v'}$) for every child $v'$ of $v$. Fix
$u\in\MW(v)$ and write
\[
  u=(x^{A}\cap G_v)\,\triangle\,E,\qquad A\subseteq\sigma,\quad E\subseteq G_v,
  \quad |E|\le8j.
\]
We show $F_v(u)=0$ through a sequence of lemmas. Let $\Gamma^{+}$ be the graph
on $Y_v$ and $\Gamma^{-}$ the graph on $G_v\setminus Y_v$ whose edges are the
unordered pairs $\{a,b\}$ such that $(a,b)$ is good for $v$. Goodness does not
depend on the order of $a$ and $b$.

\begin{lemma}\label{M:lem-anchor}
There are a piece $J^*\in\MJ_v$, a block $B^\circ\in\Pi_{J^*}$, a connected
component $K$ of $\Gamma^{+}$ and a connected component $K'$ of $\Gamma^{-}$
with the following properties. The set $B:=B^\circ\cap G_v$ satisfies
$|B|\ge k/(2c)$, and the \emph{misplaced set}
\[
  M:=\bigl((B\cap Y_v)\setminus K\bigr)\cup\bigl((B\setminus Y_v)\setminus K'\bigr)
\]
satisfies $|M|\le24c\rho k$.
\end{lemma}

\begin{proof}
A \emph{cross pair} of $\Gamma^{+}$ is a pair of vertices of $\Gamma^{+}$ in
different components. Let $X^{+}$ be the number of cross pairs, and for
$J\in\MJ_v$ let $\mu^{+}_J$ be the fraction of cross pairs that are transparent
to $J$ ($\mu^+_J:=0$ if $X^+=0$). Define $X^{-}$ and $\mu^{-}_J$ in the same way
for $\Gamma^{-}$. A cross pair is admissible but not good. So it is transparent
to fewer than $\max(1,\rho|\MJ_v|)$ pieces, hence to at most $\rho|\MJ_v|$
pieces. Averaging gives $\sum_{J\in\MJ_v}\mu^{\pm}_J\le\rho|\MJ_v|$. So some
$J^*\in\MJ_v$ has $\mu^{+}_{J^*}+\mu^{-}_{J^*}\le2\rho$.

Let $B^\circ$ be a block of $\Pi_{J^*}$ that maximizes $|B^\circ\cap G_v|$. By
item~1 of Lemma~\ref{M:lem-tree} and (P1), $|G_v|\ge k-2\Delta\ge k/2$. Hence
$|B|\ge|G_v|/c\ge k/(2c)$, and also $|B^\circ|\ge k/(2c)$. Since
$B^\circ\in\MT(\MJ)$, condition (H) and $L_0\le|B^\circ|/(200c)$ give
$|B^\circ\cap Y|\ge(\frac12-\eta)|B^\circ|-L_0\ge0.4875|B^\circ|$. At most
$2j\le2\Delta\le0.004|B^\circ|$ elements of $B^\circ$ lie outside $G_v$, by
(P1). Hence $\nu:=|B\cap Y_v|\ge|B^\circ|/3\ge k/(6c)$. In the same way
$|B\setminus Y_v|\ge k/(6c)$.

Let $K$ be a component of $\Gamma^{+}$ that maximizes $\nu_1:=|B\cap Y_v\cap K|$.
The components of $\Gamma^{+}$ partition $B\cap Y_v$ into parts of sizes
$\nu_1\ge\nu_2\ge\dots$. Two elements of $B\cap Y_v$ in different parts form a
cross pair, and this pair is transparent to $J^*$ because both elements lie in
the block $B^\circ$. The number of such pairs is
$\frac12(\nu^2-\sum_l\nu_l^2)\ge\frac12\nu(\nu-\nu_1)$. Hence
\[
  \tfrac12\nu(\nu-\nu_1)\le\mu^{+}_{J^*}X^{+}\le2\rho\binom{k}{2}<\rho k^2,
\]
and $|(B\cap Y_v)\setminus K|=\nu-\nu_1<2\rho k^2/\nu\le12c\rho k$. The same argument
in $\Gamma^{-}$ gives a component $K'$ with
$|(B\setminus Y_v)\setminus K'|\le12c\rho k$.
\end{proof}

\begin{lemma}\label{M:lem-usable}
Let $\MU:=\{\pi\in\sigma:\ \pi\subseteq B\setminus M,\ \pi\cap E=\emptyset\}$
and $U:=|\MU|$. For $J\in\MJ_v$ let $T_J$ be the number of pairs in $\MU$ that
are transparent to $J$. Then:
\begin{enumerate}
\item $U\ge k/(32c^2)$, and $T_J\ge U/(4c)$ for every $J\in\MJ_v$;
\item $i_\pi\in K$ and $j_\pi\in K'$ for every $\pi\in\MU$;
\item every $\pi\in\MU$ is either applied in $u$ ($i_\pi\in u$ and
  $j_\pi\notin u$, which happens if and only if $\pi\in A$) or unapplied in $u$
  ($i_\pi\notin u$ and $j_\pi\in u$, if and only if $\pi\notin A$).
\end{enumerate}
\end{lemma}

\begin{proof}
Let $U^0:=U^0(B^\circ)$. By ($\Sigma$1), $U^0\ge|B^\circ|^2/(6k)\ge k/(24c^2)$.
A pair $\pi\in\sigma$ with $\pi\subseteq B^\circ$ is not in $\MU$ only if it
meets $M$, $E$ or $[k]\setminus G_v$. The pairs of $\sigma$ are disjoint, so by
Lemma~\ref{M:lem-anchor} and (P3) at most
\[
  |M|+|E|+2j\le24c\rho k+10\Delta\le\frac{k}{96c^3}\le\frac{U^0}{4c}
\]
pairs are lost. Hence $U\ge(1-\frac1{4c})U^0\ge\frac78\cdot\frac{k}{24c^2}\ge
\frac{k}{32c^2}$. Every $J\in\MJ_v$ belongs to $\MJ$, so ($\Sigma$2) gives
$T_J\ge T^0_J(B^\circ)-U^0/(4c)\ge U^0/(2c)-U^0/(4c)\ge U/(4c)$. This proves
item~1.

For item~2, $i_\pi\in P_0\subseteq Y$ and $i_\pi\in B\setminus M$, so
$i_\pi\in(B\cap Y_v)\setminus M\subseteq K$. Likewise $j_\pi\in K'$. For
item~3, $\pi\cap E=\emptyset$, so $u$ agrees with $x^A$ on $\pi$. Now use the
description of $x^A$ on the coordinates of $\pi$.
\end{proof}

Let $m_0:=\lceil4c\ln(2U|\MJ|)\rceil$. Since $U\le k$, (P4) and item~1 of
Lemma~\ref{M:lem-usable} give $U\ge k/(32c^2)\ge q(4c\ln(2k|\MJ|)+1)\ge qm_0$.

\begin{lemma}\label{M:lem-order}
There is an ordering $\pi_1,\dots,\pi_U$ of $\MU$ such that for every
$0\le n\le U-m_0$ and every $J\in\MJ_v$, the window
$\mathcal{O}_n:=\{\pi_{n+1},\dots,\pi_{n+m_0}\}$ contains a pair transparent to $J$.
\end{lemma}

\begin{proof}
Take a uniformly random ordering. Each window $\mathcal{O}_n$ is then a uniformly
random $m_0$-subset of $\MU$. By Lemma~\ref{M:lem-usable}, the probability that
$\mathcal{O}_n$ contains no pair transparent to $J$ is
\[
  \binom{U-T_J}{m_0}\Big/\binom{U}{m_0}\le\Bigl(1-\frac{T_J}{U}\Bigr)^{m_0}
  \le\Bigl(1-\frac1{4c}\Bigr)^{m_0}\le e^{-m_0/(4c)}\le\frac1{2U|\MJ|}.
\]
A union bound over at most $U$ windows and at most $|\MJ|$ pieces shows that a
random ordering fails with probability at most $1/2$.
\end{proof}

The ordering depends on $v$ and $E$. It is used only in the present node
argument, so no union bound over the nodes of the tree is needed. The matching
$\sigma$, by contrast, is common to all nodes.

\paragraph{The canonical line.}
For $0\le t\le U$ let $A_t:=(A\setminus\MU)\cup\{\pi_1,\dots,\pi_t\}$,
$u_t:=(x^{A_t}\cap G_v)\triangle E$, and $\Psi(t):=F_v(u_t)$. Applying a pair
$\pi\in\MU$ adds $i_\pi\in Y_v$ and removes $j_\pi\notin Y_v$, and these
coordinates are not in $E$. Hence
\begin{equation}\label{M:eq-line}
  |u_t\cap Y_v|=|u_0\cap Y_v|+t\qquad(0\le t\le U).
\end{equation}

\begin{lemma}\label{M:lem-chip}
Let $\Gamma\in\{\Gamma^{+},\Gamma^{-}\}$, let $z\subseteq G_v$, and let $a\in z$
and $b\notin z$ be vertices in the same component of $\Gamma$. Then there is a
sequence $z=z_0,z_1,\dots,z_{h^*}=(z\setminus\{a\})\cup\{b\}$ such that each step
has the form $z_{h+1}=(z_h\setminus\{a_h\})\cup\{b_h\}$ for an edge
$\{a_h,b_h\}$ of $\Gamma$ with $a_h\in z_h$ and $b_h\notin z_h$, and
$|z_h\triangle z|\le4$ for every $h$.
\end{lemma}

\begin{proof}
Let $a=\gamma_0,\gamma_1,\dots,\gamma_\ell=b$ be a shortest path in
$\Gamma$. Its vertices are distinct. Let $0=t_f<t_{f-1}<\dots<t_1<\ell$ be the
indices $t<\ell$ with $\gamma_t\in z$, and put $t_0:=\ell$. We run $f$ phases.
In phase $h\in\{1,\dots,f\}$ the chip at $\gamma_{t_h}$ moves to
$\gamma_{t_{h-1}}$ through the steps
$\gamma_{t_h}\to\gamma_{t_h+1}\to\dots\to\gamma_{t_{h-1}}$. We claim that
before phase $h$ the current set is $z$ if $h=1$, and
$(z\setminus\{\gamma_{t_{h-1}}\})\cup\{\gamma_\ell\}$ if $h\ge2$. Indeed, the
vertices $\gamma_t$ with $t_h<t<t_{h-1}$ are not in $z$ and differ from
$\gamma_\ell$. The vertex $\gamma_{t_{h-1}}$ is not in the current set: for
$h=1$ because $\gamma_\ell=b\notin z$, and for $h\ge2$ because its chip left in
phase $h-1$. Thus every step moves a chip along an edge, from a vertex in the
current set to a vertex outside it. After phase $h$ the set is
$(z\setminus\{\gamma_{t_h}\})\cup\{\gamma_\ell\}$, and after phase $f$ it is
$(z\setminus\{a\})\cup\{b\}$. During phase $h$ the current set is
$(z\setminus\{\gamma_{t_{h-1}},\gamma_{t_h}\})\cup\{\gamma_\ell,\gamma_\theta\}$
for some $\theta$, with $\gamma_{t_{h-1}}$ and $\gamma_\ell$ omitted when
$h=1$. It differs from $z$ in at most $4$ elements.
\end{proof}

\begin{lemma}\label{M:lem-slide}
Let $A_1,A_1'\subseteq\sigma$ satisfy $A_1\setminus\MU=A_1'\setminus\MU$ and
$|A_1\cap\MU|=|A_1'\cap\MU|$. Then
\[
  F_v\bigl((x^{A_1}\cap G_v)\triangle E\bigr)
  =F_v\bigl((x^{A_1'}\cap G_v)\triangle E\bigr).
\]
\end{lemma}

\begin{proof}
The sets $A_1\setminus A_1'$ and $A_1'\setminus A_1$ lie in $\MU$ and have the
same size $h$. List them as $\{\kappa_1,\dots,\kappa_h\}$ and
$\{\kappa'_1,\dots,\kappa'_h\}$. Let $A^{(0)}:=A_1$ and
$A^{(g)}:=(A^{(g-1)}\setminus\{\kappa_g\})\cup\{\kappa'_g\}$, so that
$A^{(h)}=A_1'$, and put $z^{(g)}:=(x^{A^{(g)}}\cap G_v)\triangle E$. It suffices
to show $F_v(z^{(g-1)})=F_v(z^{(g)})$ for each $g$.

Fix $g$ and write $\kappa_g=(i,j)$ and $\kappa'_g=(i',j')$. By
Lemma~\ref{M:lem-usable}, $i,i'\in K$ and $j,j'\in K'$, and none of the four
lies in $E$. So $z^{(g-1)}$ agrees with $x^{A^{(g-1)}}$ on these four
coordinates. Since $\kappa_g\in A^{(g-1)}$ and $\kappa'_g\notin A^{(g-1)}$, we
get $i\in z^{(g-1)}$, $j\notin z^{(g-1)}$, $i'\notin z^{(g-1)}$ and
$j'\in z^{(g-1)}$. Moreover
$z^{(g)}=(z^{(g-1)}\setminus\{i,j'\})\cup\{i',j\}$. Apply
Lemma~\ref{M:lem-chip} in $\Gamma^{+}$ to move the chip from $i$ to $i'$. This
leads from $z^{(g-1)}$ to $z^{*}:=(z^{(g-1)}\setminus\{i\})\cup\{i'\}$. Then
apply Lemma~\ref{M:lem-chip} in $\Gamma^{-}$ to move the chip from $j'$ to $j$,
which leads from $z^{*}$ to $z^{(g)}$. Every set $z_h$ in the concatenated
sequence satisfies $|z_h\triangle z^{(g-1)}|\le4+2=6$.

Consider one step $z_{h+1}=(z_h\setminus\{a'\})\cup\{b'\}$, where $(a',b')$ is
a good pair, $a'\in z_h$ and $b'\notin z_h$. Let $v':=v_{a'b'}$ and
$w:=z_h\setminus\{a'\}\subseteq G_{v'}$. By the definition of $F_{v'}$,
\[
  F_v(z_h)-F_v(z_{h+1})=F_v(w\cup\{a'\})-F_v(w\cup\{b'\})=F_{v'}(w).
\]
Since $b'\notin z_h$, we have $w=z_h\cap G_{v'}$. So
\[
  w\,\triangle\,\bigl(x^{A^{(g-1)}}\cap G_{v'}\bigr)
  =\Bigl(E\,\triangle\,\bigl(z_h\triangle z^{(g-1)}\bigr)\Bigr)\cap G_{v'},
\]
which has at most $8j+6\le8(j+1)$ elements. Hence $w\in\MW(v')$. The node $v'$
is a child of $v$, so (E$_{v'}$) gives $F_{v'}(w)=0$. Thus every step preserves
the value of $F_v$, and $F_v(z^{(g-1)})=F_v(z^{(g)})$.
\end{proof}

\begin{lemma}\label{M:lem-diffeq}
For every $0\le n\le U-m_0$,
\[
  \sum_{i=0}^{m_0}(-1)^{i}\binom{m_0}{i}\Psi(n+i)=0.
\]
\end{lemma}

\begin{proof}
For $S\subseteq\mathcal{O}_n$ let $z_S:=(x^{A_n\cup S}\cap G_v)\triangle E$. Since
$(A_n\cup S)\setminus\MU=A\setminus\MU$ and $|(A_n\cup S)\cap\MU|=n+|S|$,
Lemma~\ref{M:lem-slide} gives $F_v(z_S)=F_v(u_{n+|S|})=\Psi(n+|S|)$. So it
suffices to show $\sum_{S\subseteq\mathcal{O}_n}(-1)^{|S|}F_v(z_S)=0$. By
Lemma~\ref{M:lem-tree}, $F_v=\sum_{J\in\MJ_v}\varphi^v_J\circ\Mct_J$. Fix
$J\in\MJ_v$. By Lemma~\ref{M:lem-order} some $\pi\in\mathcal{O}_n$ is transparent to
$J$. The sets $z_S$ and $z_{S\triangle\{\pi\}}$ differ exactly in $i_\pi$ and
$j_\pi$, one of which is added and the other removed. Both lie in the same
block of $\Pi_J$, so $\Mct_J(z_S)=\Mct_J(z_{S\triangle\{\pi\}})$. The map
$S\mapsto S\triangle\{\pi\}$ is an involution that reverses the sign
$(-1)^{|S|}$. Hence $\sum_S(-1)^{|S|}\varphi^v_J(\Mct_J(z_S))=0$, and summing
over $J$ proves the claim.
\end{proof}

\begin{lemma}\label{M:lem-newton}
Let $p$ be a prime with $p\nmid q$, let $m_0\ge1$ and $U\ge qm_0$, and let
$\Psi\colon\{0,\dots,U\}\to\MFF_p$ satisfy
$\sum_{i=0}^{m_0}(-1)^i\binom{m_0}{i}\Psi(n+i)=0$ for $0\le n\le U-m_0$. If
$\Psi(t)=0$ for every $t\in\{0,\dots,U\}$ with $t\equiv t_0\pmod q$, for some
$t_0\in\MZZ$, then $\Psi\equiv0$.
\end{lemma}

\begin{proof}
Let $(\partial\Psi)(t):=\Psi(t+1)-\Psi(t)$ be the forward difference. The
hypothesis says that $(\partial^{m_0}\Psi)(n)=0$ for $0\le n\le U-m_0$.
Newton's formula
\[
  \Psi(t)=\sum_{i=0}^{t}\binom{t}{i}(\partial^i\Psi)(0)\qquad(0\le t\le U)
\]
holds over any abelian group. For $m_0\le i\le U$, $(\partial^i\Psi)(0)$ is a linear
combination of the values $(\partial^{m_0}\Psi)(n)$ with $0\le n\le i-m_0$, all of which
vanish. Hence
\[
  \Psi(t)=\sum_{i=0}^{m_0-1}\alpha_i\binom{t}{i}\qquad(0\le t\le U),\qquad
  \alpha_i:=(\partial^i\Psi)(0)\in\MFF_p .
\]
Let $s_0\in\{0,\dots,q-1\}$ satisfy $s_0\equiv t_0\pmod q$. The points
$a_l:=s_0+lq$, $0\le l<m_0$, lie in $\{0,\dots,qm_0-1\}\subseteq\{0,\dots,U\}$, so
$\sum_{i<m_0}\alpha_i\binom{a_l}{i}=0$ for all $l<m_0$. The polynomial
$\binom{X}{i}$ has degree $i$ and leading coefficient $1/i!$. Hence the integer
matrix $\bigl(\binom{a_l}{i}\bigr)_{l,i<m_0}$ has determinant
\[
  \frac{\prod_{0\le l<l'<m_0}(a_{l'}-a_l)}{\prod_{i<m_0}i!}
  =\frac{q^{\binom{m_0}{2}}\prod_{0\le l<l'<m_0}(l'-l)}{\prod_{i<m_0}i!}=q^{\binom{m_0}{2}},
\]
because $\prod_{l<l'<m_0}(l'-l)=\prod_{l'<m_0}l'!$. Since $p\nmid q$, this
determinant is nonzero in $\MFF_p$. Hence all $\alpha_i=0$ and $\Psi\equiv0$.
\end{proof}

\paragraph{Conclusion of the node argument.}
By~\eqref{M:eq-line}, $|u_t\cap Y_v|\equiv r_v\pmod q$ if and only if
$t\equiv r_v-|u_0\cap Y_v|\pmod q$. For such $t$, item~3 of
Lemma~\ref{M:lem-tree} gives $\Psi(t)=F_v(u_t)=0$. Together with
Lemma~\ref{M:lem-diffeq}, $U\ge qm_0$ and Lemma~\ref{M:lem-newton}, this shows
$\Psi\equiv0$ on $\{0,\dots,U\}$. Finally let $t:=|A\cap\MU|$. The sets $A$ and
$A_t$ satisfy $A\setminus\MU=A_t\setminus\MU$ and $|A\cap\MU|=|A_t\cap\MU|$, so
Lemma~\ref{M:lem-slide} gives $F_v(u)=F_v(u_t)=\Psi(t)=0$. This proves
(E$_v$), completes the induction, and proves Theorem~\ref{M:thm-osl}.
\qed

\begin{remark}\label{M:rem-generic-use}
Genericity of $(Y,x)$ enters only through Lemma~\ref{M:lem-sigma} and the size
estimates in Lemma~\ref{M:lem-anchor}. No balance condition is needed for the
configurations $u$ at the nodes. All quantities that control the node argument
(the room $U$ and the transparency counts $T_J$) are defined by the fixed sets
$\sigma$, $B^\circ$, $M$ and $E$, and they are estimated against the root point
$x$.
\end{remark}

\subsection{A relative form of the one-sided lemma}\label{M:sec-elim}

The proof of Theorem~\ref{M:thm-osl} evaluates $F$ only near the points $x^A$, $A\subseteq\sigma$. We record the
resulting relative form and use it to extend Theorem~\ref{M:thm} to every eliminable accepting set.

Let $Y,x\subseteq[k]$ and let $\sigma$ be a set of pairwise disjoint pairs $\pi=(i_\pi,j_\pi)$ with
$i_\pi\in Y\setminus x$ and $j_\pi\in Y^c\cap x$. Define $x^A$ for $A\subseteq\sigma$ as in
Section~\ref{M:sec-osl-proof}, and for $\theta\ge0$ put
\[
  \mathcal N_\theta:=\bigl\{u\subseteq[k]:\ |u\triangle x^A|\le\theta\text{ for some }A\subseteq\sigma\bigr\}.
\]

\begin{lemma}[Relative one-sided lemma]\label{M:lem-rel}
Let $q$, $p$, $c$, $\varepsilon_0$ and $k\ge k_0(c,q)$ be as in Theorem~\ref{M:thm-osl}. Let $F$ be a Young sum on
$[k]$ over a nonempty family $\MJ$ of at most $e^{\varepsilon_0k}$ pieces, each with at most $c$ blocks, and let
$\rho$ and $\Delta$ be as in Section~\ref{M:sec-osl-proof}. Let $Y,x\subseteq[k]$ and $r\in\MZZ_q$, where $(Y,x)$ is
generic for $\MJ$, and let $\sigma$ be as above with properties ($\Sigma$1) and ($\Sigma$2) of
Lemma~\ref{M:lem-sigma} for every original block $B$ with $|B|\ge k/(2c)$ and every $J\in\MJ$. Let $\Lambda\ge0$ satisfy
\[
  \text{(P3$_\Lambda$)}\qquad 24c\rho k+10\Delta+\Lambda\le\frac{k}{96c^3}.
\]
If $F(u)=0$ for every $u\in V_r(Y)\cap\mathcal N_{\Lambda+10\Delta}$, then $F(u)=0$ for every $u\in\mathcal N_\Lambda$. In
particular $F(x)=0$.
\end{lemma}

\begin{proof}
We run the proof of Theorem~\ref{M:thm-osl} with the given $\sigma$ in place of the one from
Lemma~\ref{M:lem-sigma}. After Lemma~\ref{M:lem-sigma} the proof uses $\sigma$ only through ($\Sigma$1),
($\Sigma$2), disjointness and the positions of the endpoints, and it uses genericity only in
Lemma~\ref{M:lem-anchor} (Remark~\ref{M:rem-generic-use}). There are three changes.

First, replace $8j$ by $\Lambda+8j$ in the definition of $\MW(v)$. Then $\MW(\mathrm{root})=\mathcal N_\Lambda$, and nodes with
$\MJ_v=\emptyset$ are handled as before.

Second, apart from the third change below, the bound on $|E|$ is used only in Lemmas~\ref{M:lem-usable}
and~\ref{M:lem-slide}. In the proof of Lemma~\ref{M:lem-usable}, at most
$|M|+|E|+2j\le24c\rho k+10\Delta+\Lambda\le k/(96c^3)\le U^0/(4c)$ pairs are lost, by (P3$_\Lambda$). In the proof of
Lemma~\ref{M:lem-slide}, the set $w\triangle(x^{A^{(g-1)}}\cap G_{v'})$ has at most $\Lambda+8j+6\le\Lambda+8(j+1)$ elements,
so $w\in\MW(v')$.

Third, item~3 of Lemma~\ref{M:lem-tree} is used only in the conclusion of the node argument, at the points $u_t$
with $|u_t\cap Y_v|\equiv r_v\pmod q$. Let $(a_1,b_1),\dots,(a_j,b_j)$ be the pairs on the path from the root to
$v$, and put $a_l^{(0)}:=a_l$ and $a_l^{(1)}:=b_l$. Unrolling the definition of $F_v$ gives, for $w\subseteq G_v$,
\[
  F_v(w)=\sum_{\epsilon\in\{0,1\}^j}(-1)^{|\epsilon|}\,
  F\bigl(w\cup\{a_1^{(\epsilon_1)},\dots,a_j^{(\epsilon_j)}\}\bigr).
\]
Every pair is admissible and $r_v=r-\sum_l[a_l\in Y]$, so each set $u'$ on the right lies in $V_r(Y)$ when
$|w\cap Y_v|\equiv r_v$. For $w=u_t=(x^{A_t}\cap G_v)\triangle E$, the set $u'$ agrees with $x^{A_t}$ except on $E$
and on the $2j$ coordinates of the path. So $|u'\triangle x^{A_t}|\le|E|+2j\le\Lambda+10j<\Lambda+10\Delta$, and
$u'\in\mathcal N_{\Lambda+10\Delta}$. Hence $\Psi(t)=F_v(u_t)=0$ for these $t$, and the rest of the proof is unchanged.
\end{proof}

With $\Lambda=0$, $\MJ$ nonempty (the case $\MJ=\emptyset$ being trivial) and vanishing on all of $V_r(Y)$, Lemma~\ref{M:lem-rel} gives Theorem~\ref{M:thm-osl}, because
Lemma~\ref{M:lem-sigma} supplies $\sigma$.

\begin{theorem}\label{M:thm-elim}
Theorem~\ref{M:thm} holds, with the same $\varepsilon=\varepsilon_0(c,q)$, for $\Mcl{MOD}_m\circ\Mcl{SYM}_w$
circuits with an arbitrary eliminable accepting set $A\subseteq\MZZ_m$ (Remark~\ref{M:rem-accept}), with $k_1$
replaced by $k_1^{\mathrm{el}}:=\max\{k_1,\lceil3.3\cdot10^4(D+1)^2c^3\rceil\}$.
\end{theorem}

\begin{proof}
Write $m=\prod_im_i$ with $m_i:=p_i^{e_i}$, identify $\MZZ_m$ with the grid $\prod_i\MZZ_{m_i}$, and for $L\in\MZZ$
let $\xi(L):=(L\bmod m_i)_i$. Complements of eliminable sets are eliminable, with the same deletions, so we may
assume that the circuit computes $\MIP_q$.

Fix a deletion sequence for $A$. It consists of subgrids $G_1\supsetneq G_2\supsetneq\dots\supsetneq
G_{d+1}=\emptyset$, where $G_1$ is the whole grid and $G_{t+1}=\{\xi\in G_t:\ \xi_{i_t}\ne b_t\}$, such that each
slice $\Sigma_t:=G_t\setminus G_{t+1}$ is contained in $A$ or disjoint from $A$. Thus $\xi\in G_t$ if and only if
$\xi_{i_{t'}}\ne b_{t'}$ for all $t'<t$. Each step removes one value of one coordinate, and no coordinate is
empty before the last step. The $p_i$ are distinct primes at most $D+1$, so there are at most $D+1$ coordinates, and
$d\le\sum_i(m_i-1)+1\le(D+1)^2\le4\cdot3^D\le2cq$.

For $t\le d$, the polynomial over $\MFF_{p_{i_t}}$ that equals $[L(g)\equiv b_t\pmod{m_{i_t}}]$ on $\{0,1\}^s$
has degree at most $D$, as in Remark~\ref{M:rem-accept}. So by Lemma~\ref{M:lem-young}, as in
Corollary~\ref{M:cor-pieces}, $F_t(x,y):=[L(x,y)\equiv b_t\pmod{m_{i_t}}]$ is, for each $y$, a Young sum in $x$
over a family $\MJ_t(y)$. This family is indexed by at most $(s+1)^D$ sets $S\subseteq[s]$ with $|S|\le D$, and the
piece of $S$ has partition $\Pi_S$. Let $\MJ^*$ consist of the partitions $\Pi_S$, $|S|\le D$, with zero functions.
Genericity, ($\Sigma$1) and ($\Sigma$2) depend only on the partitions, so they pass from $\MJ^*$ to every $\MJ_t(y)$.

Suppose that $(s+1)^D<e^{\varepsilon k}$ and $k\ge k_1^{\mathrm{el}}$. By Lemma~\ref{M:lem-generic}, \eqref{M:eq-k1} and
$2\varepsilon\le1/(10^4c^2)$, there are $x$ and $y$ such that $(Y,x)$ is generic for $\MJ^*$. By
Lemma~\ref{M:lem-sigma} applied to $\MJ^*$, there is a matching $\sigma$ with ($\Sigma$1) and ($\Sigma$2) for
$\MJ^*$. Let $\Delta^*$ be the largest value of $\Delta$ over the nonempty families $\MJ_t(y)$ ($\Delta^*:=1$ if
there are none), so that $\Delta^*\le k/(4000c^4q)+2$, and put $\Lambda_t:=10(d-t)\Delta^*$. Since $d\le2cq$, every
$t\ge1$ satisfies $24c\rho k+10\Delta^*+\Lambda_t\le0.0098\,k/c^3+20d\le k/(96c^3)$, by $k\ge k_1^{\mathrm{el}}$ and
$d\le(D+1)^2$; this is (P3$_{\Lambda_t}$) for
$\MJ_t(y)$.

We show by induction on $t$ that $F_t(u,y)=0$ for all $u\in\mathcal N_{\Lambda_t}$. We may assume
$\MJ_t(y)\ne\emptyset$. Let $r:=0$ if $\Sigma_t\cap A=\emptyset$ and $r:=1$ if $\Sigma_t\subseteq A$, and let
$u\in V_r(Y)\cap\mathcal N_{\Lambda_t+10\Delta^*}$. Since $\mathcal N_{\Lambda_t+10\Delta^*}=\mathcal N_{\Lambda_{t-1}}
\subseteq\mathcal N_{\Lambda_{t'}}$ for $t'<t$, the induction hypothesis gives $\xi(L(u,y))_{i_{t'}}\ne b_{t'}$ for
all $t'<t$, that is, $\xi(L(u,y))\in G_t$. If $r=0$, then $\MIP_q(u,y)=1$, so $\xi(L(u,y))\in A$ and hence
$\xi(L(u,y))\notin\Sigma_t$. If $r=1$, then $\MIP_q(u,y)=0$ since $q\ge2$, so $\xi(L(u,y))\notin A\supseteq\Sigma_t$.
In both cases $F_t(u,y)=0$. Now Lemma~\ref{M:lem-rel}, with $p=p_{i_t}\nmid q$, $\Lambda=\Lambda_t$ and the family $\MJ_t(y)$,
whose $\Delta$ is at most $\Delta^*$, gives the claim for $t$.

Since $x\in\mathcal N_0=\mathcal N_{\Lambda_d}$, every $F_t(x,y)$ vanishes. So $\xi(L(x,y))\in G_{d+1}=\emptyset$, a
contradiction.
\end{proof}

The proof uses no density estimate. Slices disjoint from $A$ give vanishing where the circuit accepts, slices
inside $A$ give vanishing where it rejects, and Lemma~\ref{M:lem-rel} spreads each of these to the points
$x^A$. For $A=\{0\}$ this is a second proof of Theorem~\ref{M:thm}. Every accepting set that is not eliminable
contains a mixed core, and Theorem~\ref{M:thm-elim} says nothing about these sets.

\subsection{Complements}\label{M:sec-complements}

\begin{remark}\label{M:rem-primepower}
Let $m=p^e$. Then $r_m=1$, and in the proof of Theorem~\ref{M:thm} the single
cover $F_1=P(g)$ is $\{0,1\}$-valued with support exactly $Z\in\{\mathcal{L}_0,\mathcal{L}_0^c\}$.
In this case a rank argument suffices. Each monomial $\prod_{j\in S}g_j$ depends
on $x$ only through $(\langle u_j,x\rangle)_{j\in S}$, which takes at most
$(2wk+1)^{|S|}$ values. So the communication matrix of $F_1$ has $\MFF_p$-rank
at most $(s+1)^{D}(2wk+1)^{D}$. On the other hand, for $k'\ge1$ let
$I_b^{(k')}$ be the $0/1$ matrix of $\mathcal{L}_b$ on
$\{0,1\}^{k'}\times\{0,1\}^{k'}$. Let $\omega$ be a primitive $q$-th root of
unity in an extension field of $\MFF_p$, which exists because $p\nmid q$. Rank
does not change under field extension. We have
$\sum_{b\in\MZZ_q}\omega^{b}I_b^{(k')}=H^{\otimes k'}$ with
$H=\bigl(\begin{smallmatrix}1&1\\1&\omega\end{smallmatrix}\bigr)$, which is
invertible. So some $I_b^{(k')}$ has rank at least $2^{k'}/q$. Setting $q-1$
coordinates of $x$ and $y$ to suitable constants embeds $I_b^{(k-q+1)}$ into
$I_0^{(k)}$ as a submatrix, for each $b$. Hence, for $k\ge q+\log_2q$, the
matrices of $\MIP_q$ and $\neg\MIP_q$ have
$\MFF_p$-rank at least $2^{k-q+1}/q-1$, and
$(s+1)(2wk+1)\ge(2^{k-q+1}/q-1)^{1/D}$. For $m$ with two distinct prime factors
this argument breaks down. Each cover $F_i$ has low rank over $\MFF_{p_i}$, but
its support is in general only a part of $Z$.
\end{remark}

The covering step can be sharpened by using the digit polynomials of
Lemma~\ref{M:lem-digit} directly as covers.

\begin{proposition}\label{M:prop-digit}
Under the hypotheses of Theorem~\ref{M:thm}, put
\[
  D':=\max_{i\le r_m}p_i^{e_i-1},\qquad c':=(2w+1)^{D'},\qquad
  e(m):=\sum_{i\le r_m}e_i .
\]
Then
\[
  s+1\ge\exp\bigl(\varepsilon(c',q)\,k/D'\bigr)\qquad\text{for all }k\ge k_1',
\]
where $\varepsilon$ is as in Theorem~\ref{M:thm} and $k_1'$ is
defined like $k_1$ in~\eqref{M:eq-k1}, with $c'$ in place of $c$ and $e(m)$ in
place of $r_m$. In particular, for square-free $m$ we have $D'=1$, and
$s+1\ge\exp(\varepsilon(2w+1,q)\,k)$.
\end{proposition}

\begin{proof}
For $i\le r_m$ and $0\le t<e_i$ let $Q_{i,t}\in\MFF_{p_i}[g]$ be the polynomial
of Lemma~\ref{M:lem-digit} for the prime power $p_i^{e_i}$. Since
$Q_{i,t}(g)=d_t(\bar L_i(g))\bmod p_i$ and $0\le d_t(\bar L_i(g))<p_i$, we have
$Q_{i,t}(g)=0$ if and only if $d_t(\bar L_i(g))=0$. As in the proofs of
Lemmas~\ref{M:lem-pp} and~\ref{M:lem-crt}, $L(g)\equiv0\pmod m$ if and only if
$Q_{i,t}(g)=0$ for all $i$ and $t<e_i$. Each $Q_{i,t}$ is multilinear of degree
at most $p_i^{t}\le D'$, so it has at most $(s+1)^{D'}$ monomials. Hence
Corollary~\ref{M:cor-pieces} holds for the $e(m)$ covers
$F_{i,t}:=Q_{i,t}(g_1,\dots,g_s)$, with $D'$ and $c'$ in place of $D$ and $c$.
The proof of Theorem~\ref{M:thm} then goes through verbatim, with $r_m$
replaced by $e(m)$ in the density step and in~\eqref{M:eq-k1}.
\end{proof}

Since $p^{e-1}\le p^e-1$, with equality only for $p^e=2$, we have $D'\le D$,
and $D'<D$ unless $m=2$. For $m=6$ the proposition gives $D'=1$ and $c'=2w+1$, while
Theorem~\ref{M:thm} has $D=2$ and $c=(2w+1)^2$.

\begin{remark}\label{M:rem-weights}
Suppose the $x$-weights are integers of absolute value at most $W$, where $W$
may grow with $k$. Theorem~\ref{M:thm} applies with $w=W$ and $c=(2W+1)^D$. All
conditions on $k$ in Lemma~\ref{M:lem-params} have the form
$k\ge\mathrm{poly}(c,q)$, and so does~\eqref{M:eq-k1} for fixed $m$, since
$\lambda_q^k\le1/(2q)$ once $k\ge Cq^2\log q$. Hence
\[
  s+1\ge\exp\Bigl(\frac{k}{C_0(2W+1)^{8D}qD}\Bigr)
  \qquad\text{for }k\ge\mathrm{poly}(W),
\]
where the polynomial depends on $m$ and $q$. This bound is superpolynomial in
$k$ as long as $W\le k^{1/(8D)-\delta}$ for a constant $\delta>0$. By
Proposition~\ref{M:prop-digit}, $D$ may be replaced by $D'$ in both places.
\end{remark}

\subsection{Growing weights}\label{Mw:sec}

By Remark~\ref{M:rem-weights}, Theorem~\ref{M:thm} remains superpolynomial
for $x$-weights of absolute value up to $k^{1/(8D)-\delta}$. The exponent $8$
comes from the dependence $\varepsilon_0=1/(C_0c^8q)$ of the one-sided lemma
on the number $c$ of blocks. In this subsection we sharpen this dependence to
$1/(c^6+c^3q)$, and, at the price of a factor $\ln k$, to
$1/(c^4\ln k+c^3q)$. This doubles the range of weights.

Three changes to Section~\ref{M:sec-osl-proof} give the improvement. The
anchor block of Lemma~\ref{M:lem-anchor} is chosen among the blocks whose
misplaced part is small, rather than as the largest block
(Lemma~\ref{Mw:lem-anchor}). The transparency counts are concentrated with
relative rather than additive error, by a concentration inequality for
permutation statistics (Lemma~\ref{Mw:lem-conc}). Finally, for the
$c^4\ln k$ form, the misplaced set may be a constant fraction of the anchor
block. The transparency of every piece is then bounded in expectation from the
genericity of $(Y,x)$ alone, and concentrated at every node of the derivative
tree (Lemma~\ref{Mw:lem-node}).

\subsubsection{Statements}

\begin{theorem}[Sharper one-sided lemma]\label{Mw:thm-osl}
Let $q\ge2$ be an integer, $p$ a prime with $p\nmid q$, and $c\ge2$. Put
\[
  \varepsilon_1(c,q):=\frac{1}{4\cdot10^{6}\,(c^6+c^3q)},\qquad
  \varepsilon_2(c,q,k):=\frac{1}{5\cdot10^{6}\,(c^4\ln k+c^3q)}.
\]
There are an absolute constant $C_*$ and $k_0'=k_0'(c,q)$ such that every $k$ with
$k\ge C_*c^3q\ln k$ and $k\ge k_0(q)$ satisfies $k\ge k_0'$, where $k_0(q)$ is least such that
$\lambda_q^k\le1/(2q)$ for all $k\ge k_0(q)$, with $\lambda_q:=|3+e^{2\pi i/q}|/4<1$, and such that the
following holds for every $k\ge k_0'$. Let $F$ be a Young sum on $[k]$ over a
family $\MJ$ of pieces, each with at most $c$ blocks, such that
$|\MJ|\le e^{\varepsilon_1k}$ or $|\MJ|\le e^{\varepsilon_2k}$. Let
$Y\subseteq[k]$ and $r\in\MZZ_q$, and assume $F(u)=0$ for every
$u\in V_r(Y)$. Then $F(x)=0$ for every $x\subseteq[k]$ such that $(Y,x)$ is
generic for $\MJ$.
\end{theorem}

Theorem~\ref{M:thm-osl} is the case $|\MJ|\le e^{\varepsilon_0k}$ with
$\varepsilon_0=1/(C_0c^8q)$. We call the two cases of Theorem~\ref{Mw:thm-osl}
part~(a), $|\MJ|\le e^{\varepsilon_1k}$, and part~(b),
$|\MJ|\le e^{\varepsilon_2k}$.

\begin{corollary}[Theorem~M with growing weights]\label{Mw:cor-weights}
Let $q\ge2$, $m\ge2$ and $w\ge1$ be integers with $\gcd(m,q)=1$, where $w$ may
depend on $k$. Let $D=D(m)=\max_{i\le r_m}(p_i^{e_i}-1)$ and $c=(2w+1)^D$ be
as in Theorem~\ref{M:thm}. There are $C_*=C_*(m)$ and $k_2=k_2(c,q,m)$ such
that every $k$ with $k\ge C_*c^3q\ln k$ and $k\ge k_0(q)$ satisfies $k\ge k_2$,
and such that the following holds for every $k\ge k_2$. If a $\Mcl{MOD}_m\circ\Mcl{SYM}_w$ circuit of size $s$ computes
$\MIP_q$ or $\neg\MIP_q$ on $\{0,1\}^k\times\{0,1\}^k$, then
\[
  s+1\ \ge\ \exp\Bigl(\max\bigl(\varepsilon_1(c,q),\,\varepsilon_2(c,q,k)\bigr)\,
  \frac kD\Bigr).
\]
The same holds with $(D,c)$ replaced by $(D',c')=\bigl(\max_{i\le r_m}p_i^{e_i-1},\,(2w+1)^{D'}\bigr)$,
and with $r_m$ replaced by $e(m)=\sum_ie_i$ in the definition of $k_2$, as in
Proposition~\ref{M:prop-digit}.
\end{corollary}

We record what this gives for fixed $m$ and $q$. Both the bound and the
range of weights are stated for each of the two choices of $(D,c)$ in
Corollary~\ref{Mw:cor-weights}.
\begin{itemize}
\item For fixed $w$ the bound is
  \[
    s+1\ge\exp\Bigl(\frac{k}{4\cdot10^6D(c^6+c^3q)}\Bigr),
  \]
  compared with $\exp\bigl(k/(C_0Dc^8q)\bigr)$ in Theorem~\ref{M:thm}.
\item Let $g(k)\to\infty$. If $c\le\bigl(k/(g(k)\ln^2k)\bigr)^{1/4}$, then
  $\ln(s+1)\ge g(k)\ln k/(10^7D)$ for large $k$, which is superpolynomial. The
  condition $k\ge k_2$ holds for such $c$, since $c^3q\ln k\le qk^{3/4}\ln k$.
  With $c=(2w+1)^D$ this covers all $w\le k^{1/(4D)}/(\ln k)^{O(1)}$. With
  $c'=(2w+1)^{D'}$ it covers all $w\le k^{1/(4D')}/(\ln k)^{O(1)}$.
  Remark~\ref{M:rem-weights} gives $k^{1/(8D)-\delta}$, and $k^{1/(8D')-\delta}$
  with Proposition~\ref{M:prop-digit}.
\item For square-free $m$ we have $D'=1$. For example, for $m=6$ we have
  $D(6)=2$ and $D'(6)=1$. With $D'$ the bound is superpolynomial for all
  $w\le k^{1/4}/(\ln k)^{O(1)}$, and with $D$ for all
  $w\le k^{1/8}/(\ln k)^{O(1)}$.
\end{itemize}

Since the weights enter the proof only through the block structure of
Lemma~\ref{M:lem-young}, it also covers gates whose $x$-weights are
arbitrary reals taking few distinct values, and, with a weaker bound, gates
that in addition depend arbitrarily on a small set of coordinates of $x$.

\begin{definition}[Gates with few distinct $x$-weights]\label{Mw:def-gates}
Let $c_0\ge1$ and $h\ge0$ be integers. A \emph{$(c_0,h)$-gate} on
$\{0,1\}^k\times\{0,1\}^k$ is a function $g(x,y)=G(x\cap H,\langle u,x\rangle,y)$,
where $H\subseteq[k]$ satisfies $|H|\le h$, the vector $u\in\R^k$ vanishes on
$H$ and takes at most $c_0$ distinct values on $[k]\setminus H$, and $G$ is
arbitrary. The set $H$ is the \emph{head} of $g$.
\end{definition}

A $\Mcl{SYM}_w$ gate is a $(2w+1,0)$-gate. A threshold gate
$[\langle u,x\rangle+\langle v,y\rangle\ge t]$ with arbitrary real $v$ and $t$
is a $(c_0,0)$-gate if the entries of $u$ take at most $c_0$ distinct values,
whatever their magnitudes.

\begin{corollary}[Few distinct $x$-weights]\label{Mw:cor-distinct}
Let $q\ge2$ and $m\ge2$ be integers with $\gcd(m,q)=1$, let $c_0\ge2$, and let
$D=D(m)$ and $c:=c_0^{D}$. Consider circuits
$C(x,y)=[\sum_{j\le s}a_jg_j(x,y)\bmod m\in A]$ with $a_j\in\MZZ$, accepting set
$A=\{0\}$ or $A=\MZZ_m\setminus\{0\}$, and bottom gates $g_j$ as below. Suppose
$C$ computes $\MIP_q$ or $\neg\MIP_q$ on $\{0,1\}^k\times\{0,1\}^k$.
\begin{enumerate}
\item If every $g_j$ is a $(c_0,0)$-gate, then the conclusions of
  Theorem~\ref{M:thm} and of Corollary~\ref{Mw:cor-weights} hold with
  $c=c_0^D$, or with $c'=c_0^{D'}$ and $D'$.
\item If every $g_j$ is a $(c_0,h)$-gate with $h\le k/(4Dc)$, then for every
  $k\ge k_3(c,q,m)$, where every $k$ with $k\ge C_*c^3q\ln k$ and $k\ge k_0(q)$
  satisfies $k\ge k_3$, for some $C_*=C_*(m)$,
  \[
    s+1\ \ge\ \exp\Bigl(\frac{k}{4\cdot10^{7}D\,(c^4\ln k+c^3q)}\Bigr).
  \]
\end{enumerate}
\end{corollary}

\subsubsection{Concentration for permutation statistics}

Let $\sigma$ be the matching of Section~\ref{M:sec-osl-proof} between
$P_0=Y\setminus x$ and $Q_0=Y^c\cap x$, and let
$n'=\max(|P_0|,|Q_0|)$. For a set $R\subseteq P_0\times Q_0$ of potential
pairs let $X_R:=|\{\pi\in\sigma:\ (i_\pi,j_\pi)\in R\}|$. All counts used below
have this form. For instance $U^0(B)=X_R$ with $R=(B\cap P_0)\times(B\cap Q_0)$,
and $T^0_J(B)=X_R$ with $R=\bigcup_{B'\in\Pi_J}(B\cap B'\cap P_0)\times(B\cap B'\cap Q_0)$.

\begin{lemma}\label{Mw:lem-conc}
For every $R\subseteq P_0\times Q_0$ we have $\MEx X_R=|R|/n'$, and for every
$\delta\in(0,1]$,
\[
  \Pr\bigl[\,|X_R-\MEx X_R|\ge\delta\,\MEx X_R\,\bigr]\le
  2\exp\Bigl(-\frac{\delta^2\,\MEx X_R}{4+2\delta}\Bigr).
\]
\end{lemma}

\begin{proof}
Suppose $|P_0|\le|Q_0|$; the other case is symmetric. Then $\sigma$ is a
uniformly random injection $P_0\to Q_0$. Add $n'-|P_0|$ dummy elements to
$P_0$, and extend $\sigma$ to a uniformly random bijection $\bar\sigma$ from
the enlarged set onto $Q_0$; its restriction to $P_0$ is a uniformly random
injection. Put $a_{ij}:=[(i,j)\in R]$, with $a_{ij}:=0$ for dummy $i$. Then
$X_R=\sum_ia_{i\bar\sigma(i)}$ with $a_{ij}\in\{0,1\}$, and
$\Pr[\bar\sigma(i)=j]=1/n'$ gives $\MEx X_R=|R|/n'$. By a theorem of
Chatterjee~\cite[Proposition~1.1]{Mw-Chatterjee07}, every such statistic
satisfies $\Pr[|X-\MEx X|\ge t]\le2\exp(-t^2/(4\MEx X+2t))$ for $t\ge0$. Take
$t=\delta\MEx X_R$.
\end{proof}

The family of indicators $\{[\bar\sigma(i)=j]\}$ is not negatively associated:
for instance $[\bar\sigma(1)=1]$ and $[\bar\sigma(2)=2]$ are positively
correlated. This is why we use Lemma~\ref{Mw:lem-conc} rather than a Chernoff
bound for negatively associated variables. For a product set
$R=S_1\times S_2$ the variable $X_R$ is hypergeometric, as in the proof of
Lemma~\ref{M:lem-sigma}. The transparency counts are not of this form.

\begin{lemma}\label{Mw:lem-sigma}
Assume that $(Y,x)$ is generic for $\MJ$ and that
$\ln(c|\MJ|)\le k/(1.8\cdot10^4c^3)-3$. Then with probability at least $7/8$
over $\sigma$, every original block $B$ with $|B|\ge k/(2c)$ and every
$J\in\MJ$ satisfy
\[
  \frac{|B|^2}{6k}\le U^0(B)\le\frac{0.341\,|B|^2}{k},\qquad
  T^0_J(B)\ge\frac{U^0(B)}{2c}.
\]
In particular the conclusions ($\Sigma$1) and ($\Sigma$2) of
Lemma~\ref{M:lem-sigma} hold.
\end{lemma}

\begin{proof}
By~\eqref{M:eq-U-mean} and~\eqref{M:eq-T-mean} we have
$|B|^2/(5k)\le\MEx U^0(B)\le0.31|B|^2/k$ and $\MEx T^0_J(B)\ge0.19|B|^2/(ck)$.
Since $|B|\ge k/(2c)$, these means are at least $k/(20c^2)$ and
$0.0475k/c^3$. By Lemma~\ref{Mw:lem-conc} with $\delta=1/10$, each event
$U^0(B)\notin[0.9,1.1]\MEx U^0(B)$ or $T^0_J(B)<0.9\MEx T^0_J(B)$ has
probability at most $2e^{-k/(8900c^3)}$. There are at most $c|\MJ|$ original
blocks and at most $c|\MJ|^2$ pairs $(B,J)$, so the union bound and the
hypothesis bound the total failure probability by
$8c|\MJ|^2e^{-k/(8900c^3)}\le1/8$. On the complement,
$U^0(B)\ge0.18|B|^2/k\ge|B|^2/(6k)$, $U^0(B)\le0.341|B|^2/k$, and
$T^0_J(B)\ge0.171|B|^2/(ck)\ge U^0(B)/(2c)$.
\end{proof}

\subsubsection{A good anchor block}

Fix a node $v$ of the derivative tree at depth $j\le\Delta-1$ with
$\MJ_v\ne\emptyset$, and let $\Gamma^{+}$, $\Gamma^{-}$ and the cross pairs be
as in Lemma~\ref{M:lem-anchor}, for a parameter $\rho\in(0,1)$ in the
definition of good pairs. For a block $B^\circ$ of a piece of $\MJ_v$ put
$B:=B^\circ\cap G_v$. Let $K_B$ be a component of $\Gamma^{+}$ with
$|B\cap Y_v\cap K_B|$ maximal, and $K'_B$ a component of $\Gamma^{-}$ with
$|(B\setminus Y_v)\cap K'_B|$ maximal, with ties broken by a fixed rule. Put
\[
  M_B:=\bigl((B\cap Y_v)\setminus K_B\bigr)\cup\bigl((B\setminus Y_v)\setminus K'_B\bigr).
\]

\begin{lemma}\label{Mw:lem-anchor}
Assume that $(Y,x)$ is generic for $\MJ$ and that $\Delta\le k/(1000c)$. Let
$\vartheta\ge1$ and $\rho\le1/(14\vartheta c)$. Let $J^*\in\MJ_v$ have the fewest
transparent cross pairs. Then $\Pi_{J^*}$ has a block $B^\circ$ such that
$B=B^\circ\cap G_v$ satisfies $|B|\ge k/(2c)$ and $|M_B|\le|B|/\vartheta$.
\end{lemma}

\begin{proof}
Let $X^{\pm}$ be the numbers of cross pairs of $\Gamma^{\pm}$. A cross pair is
transparent to fewer than $\max(1,\rho|\MJ_v|)$ pieces, as in the proof of
Lemma~\ref{M:lem-anchor}. If $\rho|\MJ_v|<1$, no cross pair is transparent to
any piece, every $M_B$ is empty, and the largest block of $J^*$ in $G_v$ works,
as in Lemma~\ref{M:lem-anchor}. Otherwise averaging over $\MJ_v$ shows that
$J^*$ has at most $\rho(X^{+}+X^{-})$ transparent cross pairs. By (H)
summed over the blocks of one partition, $|Y|\le0.512k$ and
$|Y^c|\le0.512k$, so $X^{+}+X^{-}\le k^2/3$.

A pair of distinct elements of $G_v$ that are both in $Y_v$, or both outside
$Y_v$, is transparent to $J^*$ if and only if it lies in one block of
$\Pi_{J^*}$. So the transparent cross pairs of $J^*$ are exactly the cross
pairs inside the sets $B=B^\circ\cap G_v$, $B^\circ\in\Pi_{J^*}$. Let $s(B)$ be
the number of cross pairs inside $B$. Then $\sum_{B^\circ\in\Pi_{J^*}}s(B)\le\rho(X^++X^-)<\rho k^2/3$ when $X^++X^->0$,
and the sum is $0$ otherwise.

Fix $B^\circ\in\Pi_{J^*}$, put $\beta:=|B\cap Y_v|$, and let $\beta_1\ge\beta_2\ge\dots$
be the sizes of the intersections of $B\cap Y_v$ with the components of
$\Gamma^{+}$. The cross pairs inside $B\cap Y_v$ number
\[
  \tfrac12\Bigl(\beta^2-\sum_l\beta_l^2\Bigr)\ge\tfrac12(\beta^2-\beta_1\beta)
  =\tfrac12\beta\,|(B\cap Y_v)\setminus K_B|.
\]
With the same bound in $\Gamma^{-}$, where $\beta':=|B\setminus Y_v|$, we get
$s(B)\ge\frac12\min(\beta,\beta')\,|M_B|$.

Let $|B|\ge k/(4c)$. Then $|B^\circ|\ge k/(4c)$, so $L_0\le|B^\circ|/(100c)$, and (H)
gives $|B^\circ\cap Y|\ge0.485|B^\circ|$. At most $2\Delta\le k/(500c)\le0.008|B^\circ|$
elements of $B^\circ$ lie outside $G_v$. Hence $\beta\ge0.477|B^\circ|\ge|B|/3$, and
likewise $\beta'\ge|B|/3$. So a block with $|B|\ge k/(4c)$ and
$|M_B|>|B|/\vartheta$ satisfies $s(B)>|B|^2/(6\vartheta)$. Call such blocks \emph{bad},
and the other blocks with $|B|\ge k/(4c)$ \emph{good}. Then
\[
  \sum_{\text{bad}}|B|^2<6\vartheta\sum s(B)<2\vartheta\rho k^2\le\frac{k^2}{7c}.
\]
The sets $B$ partition $G_v$, which has at least $k-2\Delta\ge(1-\frac1{500c})k$
elements. Cauchy--Schwarz over at most $c$ blocks gives $\sum|B|^2\ge0.998k^2/c$.
Moreover $\sum_{|B|<k/(4c)}|B|^2\le\frac{k}{4c}\sum|B|\le\frac{k^2}{4c}$. Hence
$\sum_{\text{good}}|B|^2\ge(0.998-\frac14-\frac17)\frac{k^2}{c}\ge\frac{k^2}{2c}$.
Since $\sum_{\text{good}}|B|^2\le\max_{\text{good}}|B|\cdot k$, some good
block has $|B|\ge k/(2c)$.
\end{proof}

\subsubsection{Proof of part~(a)}

We follow Section~\ref{M:sec-osl-proof} with $|\MJ|\le e^{\varepsilon_1k}$ and
the following changes.
\begin{enumerate}
\item Set $\vartheta:=96c^2$ and $\rho:=1/(14\vartheta c)=1/(1344c^3)$, and define $\Delta$
  from $\rho$ as before.
\item Lemma~\ref{M:lem-params} is replaced by the following conditions, which
  hold for $k\ge k_0'$ because $|\MJ|\le e^{\varepsilon_1k}$:
  \begin{align*}
    &\text{(P1)}\quad \Delta\le\frac k{1000c};\qquad
    \text{(P2$'$)}\quad \ln(c|\MJ|)\le\frac{k}{1.8\cdot10^4c^3}-3;\\
    &\text{(P3$'$)}\quad \Delta\le\frac{k}{1920c^3};\qquad
    \text{(P4)}\quad \text{as in Lemma~\ref{M:lem-params}}.
  \end{align*}
  Indeed $\Delta\le1344c^3\ln|\MJ|+2\le1344c^3\varepsilon_1k+2$, and
  $1344\cdot1920<2.6\cdot10^6<4\cdot10^6$. Condition (P4) needs
  $\ln|\MJ|\le k/(128c^3q)-\ln(2k)-1$, and (P2$'$) needs
  $\varepsilon_1\le1/(1.8\cdot10^4c^3)$.
\item The matching $\sigma$ is chosen with the properties of
  Lemma~\ref{Mw:lem-sigma}, which uses (P2$'$) in place of (P2). These include
  ($\Sigma$1) and ($\Sigma$2).
\item Lemma~\ref{M:lem-anchor} is replaced by Lemma~\ref{Mw:lem-anchor} with
  $\vartheta=96c^2$. We take $J^*$ and $B^\circ$ from that lemma, $K:=K_B$,
  $K':=K'_B$ and $M:=M_B$. So $|B|\ge k/(2c)$ and $|M|\le|B|/(96c^2)$.
\item In the proof of Lemma~\ref{M:lem-usable}, the number of pairs lost is at
  most $|M|+|E|+2j\le|B|/(96c^2)+10\Delta$. Since $|B|\ge k/(2c)$ we have
  $|B|/(96c^2)\le|B|^2/(48ck)$, and (P3$'$) gives
  $10\Delta\le k/(192c^3)\le|B|^2/(48ck)$. So at most
  $|B|^2/(24ck)\le U^0/(4c)$ pairs are lost, by ($\Sigma$1) and
  $|B^\circ|\ge|B|$. The rest of the proof of Lemma~\ref{M:lem-usable} is
  unchanged. It gives $U\ge k/(32c^2)$ and $T_J\ge U/(4c)$.
\end{enumerate}
Lemmas~\ref{M:lem-order}--\ref{M:lem-newton} and the conclusion of the node
argument carry over unchanged, since they use only items~1--3 of Lemma~\ref{M:lem-usable} and $U\ge qm_0$,
which follows from (P4). \qed

\subsubsection{Node-level transparency}

For part~(b) we take $\vartheta:=10$ and $\rho:=1/(14\vartheta c)=1/(140c)$. At every node
$v$ with $\MJ_v\ne\emptyset$ we fix the anchor of Lemma~\ref{Mw:lem-anchor} by
a fixed rule. We take the least $J^*$ in a fixed order of $\MJ$ among the
pieces with the fewest transparent cross pairs. Among the blocks of $\Pi_{J^*}$
with $|B|\ge k/(2c)$ and $|M_B|\le|B|/10$, we take the one with $|B|$ maximal,
least in a fixed order. We write $B^\circ_v$, $B_v$ and $M_v$ for the chosen
block, its trace on $G_v$, and its misplaced set. The tree, the anchors and the
sets $M_v$ depend only on $Y$, $\MJ$ and $\rho$. They do not depend on $x$ or
on $\sigma$. For a node $v$ and $J\in\MJ_v$ let
\begin{align*}
  U_v&:=\bigl|\{\pi\in\sigma:\ \pi\subseteq B_v\setminus M_v\}\bigr|,\\
  T_{J,v}&:=\bigl|\{\pi\in\sigma:\ \pi\subseteq B_v\setminus M_v,\ \pi\text{ is transparent to }J\}\bigr|.
\end{align*}

\begin{lemma}\label{Mw:lem-node}
Assume that $(Y,x)$ is generic for $\MJ$ and that $\Delta\le k/(1000c)$. Then for
every node $v$ with $\MJ_v\ne\emptyset$ and every $J\in\MJ_v$:
\begin{enumerate}
\item $\MEx U_v\ge0.11|B^\circ_v|^2/k$ and $\MEx T_{J,v}\ge0.057|B^\circ_v|^2/(ck)$;
\item if $\ln(|\MJ|+1)+2\Delta\ln k+\ln16\le k/(8318c^3)$, then with probability at
  least $7/8$ over $\sigma$, every such $v$ and $J$ satisfy
  $U_v\ge0.9\,\MEx U_v$ and $T_{J,v}\ge0.8\,\MEx T_{J,v}$.
\end{enumerate}
\end{lemma}

\begin{proof}
Write $B^\circ:=B^\circ_v$, and let $B'$ range over $\Pi_J$. By~\eqref{M:eq-sizes}
applied to $T=B^\circ\cap B'\in\MT(\MJ)$,
\[
  a_{B'}:=|B^\circ\cap B'\cap P_0|\ge0.235|B^\circ\cap B'|-1.5L_0,
\]
and likewise for $b_{B'}:=|B^\circ\cap B'\cap Q_0|$. Since $|B^\circ|\ge k/(2c)$,
we have $1.5cL_0\le0.0075|B^\circ|$, so
$\sum_{B'}\min(a_{B'},b_{B'})\ge0.2275|B^\circ|$. The set
$B^\circ\setminus(B_v\setminus M_v)$ consists of $B^\circ\setminus G_v$, which has
at most $2\Delta\le0.004|B^\circ|$ elements, and of $M_v$, which has at most
$|B_v|/10\le0.1|B^\circ|$ elements. Let $\mu_{B'}$ be the number of these elements
in $B'$. Then $\sum_{B'}\mu_{B'}\le0.104|B^\circ|$. By Lemma~\ref{Mw:lem-conc} and
$n'\le0.267k$,
\[
  \MEx T_{J,v}\ge\frac1{n'}\sum_{B'}\bigl(\min(a_{B'},b_{B'})-\mu_{B'}\bigr)_+^2
  \ge\frac{\bigl(0.2275-0.104\bigr)^2|B^\circ|^2}{0.267\,c\,k}\ge\frac{0.057|B^\circ|^2}{ck},
\]
by Cauchy--Schwarz over at most $c$ blocks. In the same way, without splitting
by $J$, \eqref{M:eq-sizes} for $T=B^\circ$ gives $|B^\circ\cap P_0|,|B^\circ\cap Q_0|\ge0.23125|B^\circ|$.
So $\MEx U_v\ge0.23125(0.23125-0.104)|B^\circ|^2/(0.267k)\ge0.11|B^\circ|^2/k$.
This proves item~1.

For item~2 we use that the tree, the anchors and the sets $M_v$ are fixed
before $\sigma$ is drawn. So each of $U_v$ and $T_{J,v}$ is a statistic $X_R$ for a
set $R$ that does not depend on $\sigma$. By item~1 and $|B^\circ|\ge k/(2c)$,
$\MEx T_{J,v}\ge0.057k/(4c^3)$ and $\MEx U_v\ge0.11k/(4c^2)$.
Lemma~\ref{Mw:lem-conc} with $\delta=1/5$ for $T_{J,v}$ and $\delta=1/10$ for
$U_v$ bounds the failure probability of each event by $2e^{-k/(8318c^3)}$. There
are fewer than $k^{2\Delta}$ nodes, since every node is a sequence of at most
$\Delta-1$ pairs, and at most $|\MJ|+1$ events per node. The union bound and the
hypothesis give total failure probability at most $1/8$.
\end{proof}

\subsubsection{Proof of part~(b)}

We follow Section~\ref{M:sec-osl-proof} with $|\MJ|\le e^{\varepsilon_2k}$ and
the following changes.
\begin{enumerate}
\item Set $\vartheta:=10$ and $\rho:=1/(140c)$, and define $\Delta$ from $\rho$ as before.
  Since $\Delta\le140c\ln|\MJ|+2$ and $|\MJ|\le e^{\varepsilon_2k}$, the
  following hold for $k\ge k_0'$: (P1); the hypothesis of
  Lemma~\ref{Mw:lem-sigma}; the hypothesis of Lemma~\ref{Mw:lem-node}(2),
  because $280\cdot8318<2.4\cdot10^6$; and
  \[
    \text{(P3$''$)}\ \Delta\le\frac{k}{4572c^3},\qquad
    \text{(P4$''$)}\ q\bigl(10c\ln(2k|\MJ|)+1\bigr)\le\frac{0.0238\,k}{c^2},
  \]
  because $140\cdot4572<6.5\cdot10^5$ and $10/0.0238<720$.
\item The matching $\sigma$ is chosen with the properties of
  Lemmas~\ref{Mw:lem-sigma} and~\ref{Mw:lem-node}(2). Each holds with
  probability at least $7/8$.
\item At the node $v$, Lemma~\ref{M:lem-anchor} is replaced by the anchor fixed
  above. So $K:=K_{B_v}$, $K':=K'_{B_v}$, $M:=M_v$, $B=B_v$ and $B^\circ=B^\circ_v$.
\item Item~1 of Lemma~\ref{M:lem-usable} is replaced by
  \[
    U\ge0.0238\,k/c^2\qquad\text{and}\qquad T_J\ge U/(10c)\ \text{ for every }J\in\MJ_v.
  \]
  To see this, note that a pair of $\sigma$ counted by $U_v$ or $T_{J,v}$ fails to
  lie in $\MU$ only if it meets $E$. The pairs of $\sigma$ are disjoint, and
  (P3$''$) gives $|E|\le8\Delta\le0.007|B^\circ|^2/(ck)$. By
  Lemma~\ref{Mw:lem-node},
  $T_J\ge T_{J,v}-|E|\ge(0.8\cdot0.057-0.007)|B^\circ|^2/(ck)\ge0.0386|B^\circ|^2/(ck)$.
  Since $\MU\subseteq\{\pi\in\sigma:\pi\subseteq B^\circ\}$,
  Lemma~\ref{Mw:lem-sigma} gives $U\le U^0(B^\circ)\le0.341|B^\circ|^2/k$, hence
  $T_J\ge U/(10c)$. Finally,
  $U\ge U_v-|E|\ge(0.099-0.0035)|B^\circ|^2/k\ge0.0238k/c^2$. Items~2 and~3 of
  Lemma~\ref{M:lem-usable} hold as before. They use only $\pi\subseteq B\setminus M$
  and $\pi\cap E=\emptyset$.
\item Put $m_0:=\lceil10c\ln(2U|\MJ|)\rceil$. In the proof of
  Lemma~\ref{M:lem-order}, a window misses all pairs transparent to $J$ with
  probability at most $(1-\frac1{10c})^{m_0}\le1/(2U|\MJ|)$. By (P4$''$) and
  $U\le k$ we have $U\ge qm_0$.
\end{enumerate}
The chip and slide lemmas (Lemmas~\ref{M:lem-chip} and~\ref{M:lem-slide}) use
only that the endpoints of usable pairs lie in $K$ and $K'$. Their paths run
inside $K\subseteq Y_v$ and $K'\subseteq G_v\setminus Y_v$, and never meet $M$.
Lemmas~\ref{M:lem-diffeq} and~\ref{M:lem-newton} and the conclusion of the node
argument use only the window property and $U\ge qm_0$, so they carry over unchanged,
and so does the claim (E$_v$) with the invariant sets $\MW(v)$. \qed

\subsubsection{Proofs of the corollaries}

\begin{proof}[Proof of Corollary~\ref{Mw:cor-weights}]
Repeat the proof of Theorem~\ref{M:thm}, with Theorem~\ref{Mw:thm-osl} in
place of Theorem~\ref{M:thm-osl}, with $\varepsilon:=\max(\varepsilon_1,\varepsilon_2)$
and $k_2\ge k_0'$ chosen as in~\eqref{M:eq-k1}. Lemma~\ref{M:lem-twosided}
holds with the larger bound on $|\MJ|$, because its proof only applies the
one-sided lemma. The proof of Theorem~\ref{M:thm} uses
$2\varepsilon\le1/(10^4c^2)$, which holds here. Every condition on $k$ used in Theorem~\ref{Mw:thm-osl} has the form
$k\ge Cc^3q\ln k$, with $C$ absolute, or $k\ge k_0(q)$. This covers (P1), the
hypotheses of Lemmas~\ref{Mw:lem-sigma} and~\ref{Mw:lem-node}, (P3$'$), (P3$''$),
(P4) and (P4$''$). Condition~\eqref{M:eq-k1} and the genericity bound need
$k\ge10^4c^2\ln(12c^2q\,r_m)$ and $\lambda_q^k\le1/(2q)$.
For $(D',c')$, use the $e(m)$ digit covers of Proposition~\ref{M:prop-digit} in
place of Corollary~\ref{M:cor-pieces}. Each of them is a two-sided Young sum with at
most $(s+1)^{D'}$ pieces, and each piece has at most $c'$ blocks. Theorem~\ref{Mw:thm-osl} needs
nothing more, and the density step uses $e(m)$ covers.
\end{proof}

\begin{proof}[Proof of Corollary~\ref{Mw:cor-distinct}]
For part~1, replace $\{-w,\dots,w\}$ in Lemma~\ref{M:lem-young} by the set of at
most $c_0$ values taken by $u_j$, for each $j\in S$. The common refinement
$\Pi_S$ then has at most $c_0^{|S|}$ blocks. Each $\langle u_j,x\rangle$ is a linear
combination of the entries of $\Mct_{\Pi_S}(x)$, and the dependence on $y$ is
arbitrary, as in Remark~\ref{M:rem-yside}. The rest of the proofs of
Theorem~\ref{M:thm}, Proposition~\ref{M:prop-digit} and
Corollary~\ref{Mw:cor-weights} does not use the weights.

For part~2, a product of at most $D$ gates depends on $x$ only through
$x\cap H_S$ and the count vector of $x$ on a partition $\Pi_S$ of
$[k]\setminus H_S$ into at most $c$ \emph{main} blocks. Here $H_S$ is the union
of the heads, and $|H_S|\le Dh\le k/(4c)$. Call such a function a \emph{headed piece}.
A pair $(a,b)$ is transparent to a headed piece if $a$ and $b$ lie in one main
block. Then the piece takes the same value at $w\cup\{a\}$ and at
$w\cup\{b\}$, because both its head part and its count vector agree. We run
the proof of part~(b) of Theorem~\ref{Mw:thm-osl} for headed pieces, with the
following changes.
\begin{enumerate}
\item In Definition~\ref{M:def-generic}, $\MT(\MJ)$ consists of the pairwise
  intersections of main blocks together with $[k]$. So $|\MT(\MJ)|\le(c|\MJ|)^2+1$,
  and Lemma~\ref{M:lem-generic} holds with this count. The sizes of $Y$, $P_0$
  and $Q_0$ are estimated from the condition on $T=[k]$.
\item Lemma~\ref{M:lem-tree} holds for headed pieces with the same proof.
  The functions $\varphi^v_J$ depend on $(u\cap H_J,\Mct_J(u))$.
\item In Lemma~\ref{Mw:lem-anchor}, the main blocks of $J^*$ partition
  $G_v\setminus H_{J^*}$, which has at least $g_*:=k-2\Delta-k/(4c)$ elements. The
  counting gives a good main block with
  $|B|\ge(g_*-\frac k4-\frac{k^2}{7g_*})\frac1c\ge0.46\,\frac kc$, using $c\ge2$.
\item Take $\vartheta:=40$ and $\rho:=1/(560c)$. In Lemma~\ref{Mw:lem-node}, the
  transparent pairs of $J$ lie in the main blocks of $J$. These cover
  $B^\circ\setminus H_J$, and $|H_J|\le k/(4c)\le|B^\circ|/1.84$. So
  $\sum_{B'}\min(a_{B'},b_{B'})\ge0.235(1-\frac1{1.84})|B^\circ|-0.0082|B^\circ|\ge0.0991|B^\circ|$.
  Subtracting at most $0.0294|B^\circ|$, namely $|M_v|\le|B^\circ|/40$ and
  $2\Delta\le0.0044|B^\circ|$, gives $\MEx T_{J,v}\ge0.0182|B^\circ|^2/(ck)$.
  With the balance constant $0.2309$ for main blocks with $|B^\circ|\ge0.46k/c$,
  we also get $\MEx U_v\ge0.17|B^\circ|^2/k$.
\item With $8\Delta\le0.004|B^\circ|^2/(ck)$, the analogue of item~4 in the proof
  of part~(b) gives $T_J\ge0.0105|B^\circ|^2/(ck)\ge U/(33c)$ and $U\ge0.03k/c^2$.
  We take $m_0:=\lceil33c\ln(2U|\MJ|)\rceil$. Here we use Lemma~\ref{Mw:lem-sigma}
  for main blocks with $|B|\ge0.46k/c$. Its proof applies with $n'\ge0.234k$, from
  the condition on $T=[k]$, and with $\delta_B\le0.0191|B|$. These give
  $\MEx U^0(B)\le0.3095|B|^2/k$, and the tail exponent is
  $k/(9925c^2)\ge k/(8900c^3)$.
\item The constraints become
  $\Delta\le k/(9452c^3)$, the union bound of Lemma~\ref{Mw:lem-node}(2) with
  $k/(28563c^3)$ in place of $k/(8318c^3)$, and
  $q(33c\ln(2k|\MJ|)+1)\le0.03k/c^2$. With $\Delta\le560c\ln|\MJ|+2$, they hold
  for $k\ge\mathrm{poly}(c,q)$ when
  $|\MJ|\le\exp\bigl(k/(4\cdot10^7(c^4\ln k+c^3q))\bigr)$, because
  $560\cdot9452<6\cdot10^6$, $2\cdot560\cdot28563<3.3\cdot10^7$ and
  $33/0.03<1.2\cdot10^3$.
\end{enumerate}
The remaining steps are unchanged. In the cube relation of
Lemma~\ref{M:lem-diffeq}, a pair transparent to $J$ has both endpoints in one
main block, so $(z\cap H_J,\Mct_J(z))$ is unchanged. The covering step and the
proof of Theorem~\ref{M:thm} then give the bound.
\end{proof}

\begin{remark}\label{Mw:rem-ceiling}
With the accounting of this subsection, the method does not give more than
$x$-weights up to about $k^{1/(3D)}$, for the following heuristic reason. The usable pairs lie in one anchor block of about $k/c$
coordinates, so $U$ is at most about $k/c^2$. On the other hand, every piece
must be killed by every window, which forces $m_0\gtrsim c\ln|\MJ|$. The
condition $U\ge qm_0$ then limits $|\MJ|$ to $e^{O(k/(c^3q))}$. With the
accounting used here, the defect sets $E$ cost a further factor $c$, since the
depth is at least $\ln|\MJ|/\rho$ with $\rho\lesssim1/c$, and each level adds a bounded number of
defects. That accounting gives the exponent $4$ of part~(b). These limits
concern only this argument. Weights with many distinct values at the
resolution of the thresholds would need a different method.
\end{remark}

\providecommand{\Mcl}[1]{\mathsf{#1}}
\providecommand{\MFF}{\mathbb{F}}
\providecommand{\MZZ}{\mathbb{Z}}
\providecommand{\MEx}{\mathbb{E}}
\providecommand{\Msupp}{\operatorname{supp}}
\providecommand{\Mct}{\operatorname{ct}}
\providecommand{\MJ}{\mathcal{J}}
\providecommand{\MT}{\mathcal{T}}
\providecommand{\MU}{\mathcal{U}}
\providecommand{\MW}{\mathcal{W}}

\subsection{One-party lower bounds}\label{Mo:sec}

The covering step and a variant of the one-sided lemma also give exponential
lower bounds for a one-party function. For $R\subseteq\MZZ_q$ let
$\Mcl{MOD}_q^R(x):=[\,|x|\bmod q\in R\,]$ on $\{0,1\}^n$, so that
$\Mcl{MOD}_q=\Mcl{MOD}_q^{\{0\}}$. A \emph{$\Mcl{MOD}_m\circ\Mcl{MOD}_{m'}$
circuit} of size $s$ computes
\[
  C(x)=\Bigl[\sum_{j=1}^{s}a_jg_j(x)\bmod m\in A\Bigr],\qquad
  g_j(x)=\bigl[\langle w_j,x\rangle\bmod m'\in B_j\bigr],
\]
with $a_j\in\MZZ$, $A\subseteq\MZZ_m$, $w_j\in\MZZ^n$ and $B_j\subseteq\MZZ_{m'}$.

\begin{theorem}[One-party Theorem~M]\label{Mo:thm}
Let $q,m,m'\ge2$ be integers with $\gcd(q,mm')=1$, and let
$\emptyset\ne R\subsetneq\MZZ_q$. Let $D=D(m)$ be as in Theorem~\ref{M:thm}, and
put
\[
  c:=(m')^{D},\qquad
  \alpha:=\frac{0.24\cdot0.93^{m'}}{m'},\qquad
  \varepsilon:=\frac{\alpha^2}{10^4(m'+2)\,q\,4^{m'}c^{4m'}} .
\]
There is $n_0=n_0(m,m',q)$ such that the following holds for every $n\ge n_0$. If
a $\Mcl{MOD}_m\circ\Mcl{MOD}_{m'}$ circuit of size $s$ with accepting set
$A=\{0\}$ or $A=\MZZ_m\setminus\{0\}$ computes $\Mcl{MOD}_q^R$ on $\{0,1\}^n$, then
\[
  s+1\ \ge\ \exp(\varepsilon n/D).
\]
The same holds with $D$ replaced by $D'=\max_{i\le r_m}p_i^{e_i-1}$, $c$ by
$(m')^{D'}$ and $r_m$ by $e(m)$ in $n_0$.
\end{theorem}

For fixed $m,m',q$ the bound is $2^{\Omega(n)}$. For instance, depth-two circuits
of $\Mcl{MOD}_6$ gates with accepting set $\{0\}$ at the top need $2^{\Omega(n)}$
gates to compute $\Mcl{MOD}_5$. As in Remark~\ref{M:rem-accept}, the accepting
sets $\{b\}$ and $\MZZ_m\setminus\{b\}$ give $s+2\ge\exp(\varepsilon n/D)$. The
constant $\varepsilon$ is far from optimal. For $m'=2$, Remark~\ref{Mo:rem-parity}
gives the constant $\varepsilon_0(2^D,q)$ of Theorem~\ref{M:thm-osl}.

The proof follows that of Theorem~\ref{M:thm}. The covers vanish on a residue
class of $|x|$ modulo $q$, and they see the bottom gates only through counts
modulo $m'$. In the one-sided lemma the exchange of two coordinates is therefore
replaced by the addition of $m'$ coordinates of one block, which such pieces do
not see and which moves $|x|$ by $m'$, a unit modulo $q$.

\begin{definition}\label{Mo:def}
Let $\kappa\ge2$. A piece $J$ (Definition~\ref{M:def-young}) is
\emph{$\kappa$-periodic} if $\varphi_J(t)=\varphi_J(t')$ whenever
$t\equiv t'\pmod\kappa$ coordinatewise. Let $\MJ$ be a family of pieces on $[k]$,
each with at most $c$ blocks. A set $x\subseteq[k]$ is \emph{generic for $\MJ$}
if every $T\in\MT(\MJ)$ satisfies
$\bigl||T\cap x|-\frac12|T|\bigr|\le\eta|T|+L_0$, with $\eta$ and $L_0$ as in
Definition~\ref{M:def-generic}.
\end{definition}

\begin{lemma}[One-party one-sided lemma]\label{Mo:lem-osl}
Let $q\ge2$ and $\kappa\ge2$ be integers with $\gcd(\kappa,q)=1$, let $p$ be a
prime with $p\nmid q$, and let $c\ge2$. Put $h:=c^{\kappa-1}$,
$\alpha:=0.24\cdot0.93^{\kappa}/\kappa$ and
$\varepsilon_1:=\alpha^2/(10^4(\kappa+2)\,q\,4^{\kappa}c^{4\kappa})$. There is
$k_0=k_0(c,\kappa,q)$ such that the following holds for every $k\ge k_0$. Let $F$
be a Young sum on $[k]$ over a family $\MJ$ of at most $e^{\varepsilon_1k}$ pieces,
each $\kappa$-periodic and with at most $c$ blocks. Let $r\in\MZZ_q$, and assume
$F(u)=0$ for every $u\subseteq[k]$ with $|u|\equiv r\pmod q$. Then $F(x)=0$ for
every $x$ that is generic for $\MJ$.
\end{lemma}

\begin{proof}
We follow Section~\ref{M:sec-osl-proof} and list the changes. Put
\[
  \rho:=\frac{\alpha}{16hc(2c)^{\kappa}},\qquad
  \tau:=\frac{\alpha k}{4hc(2c)^{\kappa}},\qquad
  \beta:=2\kappa+2,\qquad
  \Delta:=\Bigl\lceil\frac{\ln|\MJ|}{\rho}\Bigr\rceil+1 .
\]
In place of Lemma~\ref{M:lem-params}, there is $k_0(c,\kappa,q)$ such that for
$k\ge k_0$ and $|\MJ|\le e^{\varepsilon_1k}$:
\begin{align*}
  &\text{(P1)}\quad \Delta\le\frac{k}{1000c},\qquad
  \text{(P2)}\quad \ln\bigl(4(c|\MJ|)^2\bigr)\le\frac{\tau^2}{256k},\\
  &\text{(P3)}\quad (\beta+2)\Delta\le\frac{\alpha k}{8h(2c)^{\kappa}},\qquad
  \text{(P4)}\quad q\bigl(4h\ln(2k|\MJ|)+1\bigr)\le\frac{7\alpha k}{8(2c)^{\kappa}}.
\end{align*}
Indeed $\Delta\le\varepsilon_1k/\rho+2$, where
$\varepsilon_1/\rho=16\alpha/(10^4(\kappa+2)hc(2c)^{\kappa}q)$, and
$h^2c^2(2c)^{2\kappa}=4^{\kappa}c^{4\kappa}$. So the terms of order $k$ on the left
sides of (P2)--(P4) are at most half of the right sides, and the remaining terms
are $O(\log k)$. (P1) follows from (P3).

\emph{The derivative tree.} The nodes carry $G_v$, $r_v$, $\MJ_v$ and $F_v$, but
no set $Y_v$. Every pair of distinct elements of $G_v$ is admissible, good pairs
are defined as before, and the child of a good pair $(a,b)$ has
$r_{v_{ab}}:=r_v-1$; the other data are as in Section~\ref{M:sec-osl-proof}.
Lemma~\ref{M:lem-tree} holds with item~1 replaced by $|G_v|=k-2j$ and item~3 by:
$F_v(u)=0$ for every $u\subseteq G_v$ with $|u|\equiv r_v\pmod q$. Indeed
$|w\cup\{a\}|=|w\cup\{b\}|=|w|+1$. The functions $\varphi^v_J$ of item~2 are
$\kappa$-periodic, since differences of shifts of $\kappa$-periodic functions are
$\kappa$-periodic.

\emph{Moves.} Let $Q:=[k]\setminus x$ and $N:=|Q|$. Summing the genericity
condition over the blocks of one partition gives $|N-k/2|\le\eta k+cL_0\le0.0125k$.
Order $Q$ uniformly at random, and let $\sigma$ be the set of the
$\lfloor N/\kappa\rfloor$ disjoint $\kappa$-subsets of consecutive elements, which
we call \emph{moves}. For $A\subseteq\sigma$ let
$x^A:=x\cup\bigcup_{\pi\in A}\pi$. Then $|x^A|=|x|+\kappa|A|$, and $\pi\subseteq x^A$
if $\pi\in A$, while $\pi\cap x^A=\emptyset$ otherwise. A move is
\emph{transparent} to $J$ if it lies in one block of $\Pi_J$. Adding or removing a
transparent move changes $\Mct_J$ by $\kappa$ in one coordinate, which a
$\kappa$-periodic function does not see. We define $X_T$, $U^0(B)$ and $T^0_J(B)$
as before Lemma~\ref{M:lem-sigma}, with moves in place of pairs.

\emph{Claim~1} (in place of Lemma~\ref{M:lem-sigma}). With probability at least
$1/2$ over $\sigma$, every original block $B$ with $|B|\ge k/(2c)$ and every
$J\in\MJ$ satisfy
\[
  (\Sigma1')\quad U^0(B)\ge\frac{\alpha|B|^{\kappa}}{k^{\kappa-1}},\qquad\qquad
  (\Sigma2')\quad T^0_J(B)\ge\frac{U^0(B)}{2h}.
\]
Each move is a uniformly random $\kappa$-subset of $Q$, so
$\MEx X_T=\lfloor N/\kappa\rfloor f(|T\cap Q|)/\binom N\kappa$, where
$f(t):=\binom t\kappa$ for $t\ge\kappa-1$ and $f(t):=0$ for $t<\kappa-1$. For a block
$B$ with $|B|\ge k/(2c)$, by genericity and $L_0\le|B|/400$,
$|B\cap Q|\in[0.4875|B|,0.5125|B|]$, and hence
$\MEx U^0(B)\ge\lfloor N/\kappa\rfloor\bigl((|B\cap Q|-\kappa)/N\bigr)^{\kappa}
\ge2\alpha|B|^{\kappa}/k^{\kappa-1}$ for large $k$. The function $f$ is convex, so by
Jensen's inequality over the at most $c$ sets $B\cap B'$, $B'\in\Pi_J$,
$\MEx T^0_J(B)\ge\lfloor N/\kappa\rfloor\,c\,f(|B\cap Q|/c)/\binom N\kappa
\ge0.9999\,\MEx U^0(B)/h$ for large $k$. Each $X_T$ is a function of a uniformly
random ordering of $Q$, and a transposition of two positions changes it by at most
$2$. Exposing the ordering one position at a time gives a martingale with
differences at most $2$, since swapping two candidate values of the next position is one
transposition, which changes at most two moves; so Azuma's inequality gives
$\Pr[|X_T-\MEx X_T|\ge\tau]\le2e^{-\tau^2/(8N)}\le2e^{-\tau^2/(256k)}$. By (P2) and a
union bound over the at most $(c|\MJ|)^2$ sets $T\in\MT(\MJ)$, with probability at
least $1/2$ every $X_T$ is within $\tau$ of its mean. Then ($\Sigma1'$) follows from
$\tau\le\alpha k/(2c)^{\kappa}\le\alpha|B|^{\kappa}/k^{\kappa-1}$. Since $T^0_J(B)$
is a sum of at most $c$ variables $X_T$,
\[
  T^0_J(B)-\frac{U^0(B)}{2h}\ge\Bigl(0.9999-\frac12\Bigr)\frac{\MEx U^0(B)}{h}
  -(c+1)\tau\ge0,
\]
because $\MEx U^0(B)\ge2\alpha k/(2c)^{\kappa}$ and
$(c+1)\tau\le\alpha k/(2h(2c)^{\kappa})$. This is ($\Sigma2'$). We fix such a
$\sigma$. It does not depend on any node of the tree.

\emph{The claim.} We define $\MW(v)$ and (E$_v$) as before, with $8j$ replaced by
$\beta j$, and we prove (E$_v$) by the same downward induction. Fix a node $v$ at
depth $j\le\Delta-1$ with $\MJ_v\ne\emptyset$ and
$u=(x^A\cap G_v)\triangle E$ with $A\subseteq\sigma$ and $|E|\le\beta j$. Let
$\Gamma$ be the graph on $G_v$ whose edges are the good pairs.

\emph{Claim~2} (in place of Lemma~\ref{M:lem-anchor}). There are $J^*\in\MJ_v$, a
block $B^\circ\in\Pi_{J^*}$ and a connected component $K$ of $\Gamma$ such that
$B:=B^\circ\cap G_v$ satisfies $|B|\ge k/(2c)$ and $M:=B\setminus K$ satisfies
$|M|\le2c\rho k$. Pairs of vertices in different components of $\Gamma$ are not
good. If $\rho|\MJ_v|<1$, no such pair is transparent to a piece of $\MJ_v$.
Otherwise each such pair is transparent to fewer than $\rho|\MJ_v|$ pieces, so by
averaging some $J^*\in\MJ_v$ is transparent to at most $\rho\binom k2$ of them.
Choose $B^\circ\in\Pi_{J^*}$ with $|B^\circ\cap G_v|$ maximal; by (P1),
$|B|\ge|G_v|/c\ge k/(2c)$. Let $K$ be a component with $|B\cap K|$ maximal. Every
pair inside $B$ is transparent to $J^*$, and each element of $B$ has at least
$|M|$ elements of $B$ outside its component. So $\frac12|B||M|\le\rho\binom k2$,
and $|M|\le\rho k^2/|B|\le2c\rho k$.

\emph{Claim~3} (in place of Lemma~\ref{M:lem-usable}). Let
$\MU:=\{\pi\in\sigma:\ \pi\subseteq B\setminus M,\ \pi\cap E=\emptyset\}$ and
$U:=|\MU|$, and for $J\in\MJ_v$ let $T_J$ be the number of moves in $\MU$ that are
transparent to $J$. Then $U\ge7\alpha k/(8(2c)^{\kappa})$, $T_J\ge U/(4h)$ for
every $J\in\MJ_v$, every $\pi\in\MU$ lies in $K$, and $\pi\subseteq u$ if
$\pi\in A$, while $\pi\cap u=\emptyset$ otherwise. Indeed, the moves are disjoint,
so at most
$|M|+|E|+|B^\circ\setminus G_v|\le2c\rho k+(\beta+2)\Delta
\le\alpha k/(4h(2c)^{\kappa})\le U^0(B^\circ)/(4h)$ of the moves inside $B^\circ$
are lost, by the choice of $\rho$, (P3) and ($\Sigma1'$). The bounds on $U$ and
$T_J$ follow from ($\Sigma1'$), ($\Sigma2'$) and $h\ge2$, and the last statement
from $\pi\cap E=\emptyset$.

\emph{Order and slide.} Put $m_0:=\lceil4h\ln(2U|\MJ|)\rceil$. The proof of
Lemma~\ref{M:lem-order}, with $c$ replaced by $h$, gives an ordering
$\pi_1,\dots,\pi_U$ of $\MU$ in which every window of $m_0$ consecutive moves
contains, for every $J\in\MJ_v$, a move transparent to $J$. By (P4), $U\ge qm_0$.
Lemma~\ref{M:lem-slide} holds as stated. To exchange an applied move
$\{a_1,\dots,a_\kappa\}$ for an unapplied move $\{b_1,\dots,b_\kappa\}$ of $\MU$, we
move the chips $a_l\to b_l$ one at a time by Lemma~\ref{M:lem-chip}, whose proof
applies to the graph $\Gamma$; all these vertices lie in $K$. During the $l$-th
chip move, every intermediate set differs from the set before the exchange in at
most $2(l-1)+4\le\beta$ elements. A step along a good pair $(a',b')$ changes $F_v$
by $F_{v_{a'b'}}(w)$ with $w\in\MW(v_{a'b'})$, because $\beta j+\beta=\beta(j+1)$,
and (E$_{v_{a'b'}}$) gives $F_{v_{a'b'}}(w)=0$.

\emph{The line.} Define $A_t$, $u_t$ and $\Psi(t)$ as before
Lemma~\ref{M:lem-chip}. Lemma~\ref{M:lem-diffeq} holds with the same proof: for a
move $\pi\in\mathcal O_n$ transparent to $J$, the sets $z_S$ and
$z_{S\triangle\{\pi\}}$ differ exactly in the $\kappa$ elements of $\pi$, which lie
in one block of $\Pi_J$, so $\varphi^v_J$ takes the same value at both by
$\kappa$-periodicity. In place of~\eqref{M:eq-line}, each applied move adds $\kappa$
elements that are not in $u_t$, so $|u_t|=|u_0|+\kappa t$ for $0\le t\le U$. Since
$\gcd(\kappa,q)=1$, we have $|u_t|\equiv r_v\pmod q$ if and only if
$t\equiv t_0:=\kappa^{-1}(r_v-|u_0|)\pmod q$, and for such $t$,
$\Psi(t)=0$ by item~3. By Lemma~\ref{M:lem-newton}, $\Psi\equiv0$, and then
$F_v(u)=\Psi(|A\cap\MU|)=0$ by Lemma~\ref{M:lem-slide}. This proves (E$_v$), and
$F(x)=0$ follows from (E$_{\mathrm{root}}$).
\end{proof}

\begin{proof}[Proof of Theorem~\ref{Mo:thm}]
Let $S(x):=\sum_ja_jg_j(x)$. Lemmas~\ref{M:lem-pp} and~\ref{M:lem-crt} concern only
integer combinations of values in $\{0,1\}$. They give polynomials
$P_i\in\MFF_{p_i}[z_1,\dots,z_s]$, $i\le r_m$, of degree at most $D$, each with at
most $(s+1)^D$ monomials, such that $S(x)\not\equiv0\pmod m$ if and only if
$F_i(x):=P_i(g_1(x),\dots,g_s(x))\ne0$ for some $i$. Let $Z:=C^{-1}(0)$ if
$A=\{0\}$, and $Z:=C^{-1}(1)$ if $A=\MZZ_m\setminus\{0\}$. Then
$Z=\bigcup_i\Msupp F_i$. Since $C$ computes $\Mcl{MOD}_q^R$ and
$\emptyset\ne R\ne\MZZ_q$, there are $r_0,r_1\in\MZZ_q$ such that $Z$ contains no
$x$ with $|x|\equiv r_0\pmod q$ and every $x$ with $|x|\equiv r_1\pmod q$.

The gate $g_j$ depends on $x$ only through the counts of $x$ modulo $m'$ on the
sets $\{i:\ w_{j,i}\equiv b\pmod{m'}\}$, $b\in\MZZ_{m'}$. So a monomial
$\prod_{j\in S'}g_j$ with $|S'|\le D$ is an $m'$-periodic piece on the common
refinement of these partitions, which has at most $c$ blocks. Hence each $F_i$ is
a Young sum over $\MFF_{p_i}$ of at most $(s+1)^D$ such pieces, and $F_i(x)=0$
whenever $|x|\equiv r_0\pmod q$. Suppose that $(s+1)^D\le e^{\varepsilon n}$ and
$n\ge k_0(c,m',q)$. Since $p_i\nmid q$ and $\gcd(m',q)=1$,
Lemma~\ref{Mo:lem-osl} with $\kappa=m'$ gives $F_i(x)=0$ for every $x$ that is
generic for the family of pieces of $F_i$. For uniform $x\in\{0,1\}^n$,
Hoeffding's inequality and a union bound over the sets $T$, as in the proof of
Lemma~\ref{M:lem-generic}, show that $x$ is not generic for this family with
probability at most $2(c(s+1)^D)^2e^{-n/(5000c^2)}$. Hence
\[
  \Pr[x\in Z]\le2r_mc^2e^{2\varepsilon n-n/(5000c^2)}\le2r_mc^2e^{-n/(10^4c^2)},
\]
since $2\varepsilon\le1/(10^4c^2)$. On the other hand, the discrete Fourier
transform on $\MZZ_q$ gives
$\Pr[x\in Z]\ge\Pr[|x|\equiv r_1\pmod q]\ge1/q-\cos(\pi/q)^n\ge1/(2q)$ for
$n\ge n_1(q)$. The two bounds are incompatible for $n\ge n_2(m,m',q)$. Hence
$(s+1)^D>e^{\varepsilon n}$ for $n\ge n_0:=\max(k_0,n_1,n_2)$. For $D'$, we use the
$e(m)$ covers $Q_{i,t}(g_1,\dots,g_s)$ of Lemma~\ref{M:lem-digit}, as in the
proof of Proposition~\ref{M:prop-digit}, which have degree at most $D'$.
\end{proof}

\begin{remark}[Eliminable accepting sets]\label{Mo:rem-elim}
We sketch why Theorem~\ref{Mo:thm}, with $D$, holds with the same $\varepsilon$ for every eliminable accepting set
$A\subseteq\MZZ_m$, for $n\ge n_0'$. Here, with $h:=c^{m'-1}$, $n_0'$ is the largest of
$k_0(c,m',q)$, $\lceil34(D+1)^2(m'+2)h(2c)^{m'}/\alpha\rceil$ and the least $n_g$ such that
$2c^2e^{-n/(10^4c^2)}<1$ for all $n\ge n_g$.

First, Lemma~\ref{Mo:lem-osl} has a relative form. Let $\kappa$, $k$, $c$, $h$, $\alpha$ and $F$, a Young sum over a nonempty family $\MJ$ of $\kappa$-periodic pieces, be
as in its statement, without its vanishing hypothesis, let $\rho$, $\beta$ and $\Delta$ be as in its proof, and let
$r\in\MZZ_q$ and $x\subseteq[k]$. Let $\sigma$ be a set of disjoint moves in $[k]\setminus x$ with
properties ($\Sigma1'$) and ($\Sigma2'$) for every original block $B$ with $|B|\ge k/(2c)$ and every $J\in\MJ$, and
put $\mathcal N^\circ_\theta:=\{u:\ |u\triangle x^A|\le\theta\text{ for some }A\subseteq\sigma\}$. If
$(\beta+2)\Delta+\Lambda\le\alpha k/(8h(2c)^{\kappa})$ and $F$ vanishes at every $u\in\mathcal N^\circ_{\Lambda+(\beta+2)\Delta}$
with $|u|\equiv r\pmod q$, then $F$ vanishes on $\mathcal N^\circ_\Lambda$. No genericity of $x$ is needed here: in the
proof of Lemma~\ref{Mo:lem-osl}, it enters only through Claim~1 and the bound on $N$ used there. The proof makes the
three changes of Lemma~\ref{M:lem-rel}:
\begin{itemize}
\item the radius in $\MW(v)$ becomes $\Lambda+\beta j$, and a step of the slide still leads into $\MW(v_{a'b'})$, since
  $\Lambda+\beta j+\beta=\Lambda+\beta(j+1)$;
\item at most $2c\rho k+(\beta+2)\Delta+\Lambda\le\alpha k/(4h(2c)^{\kappa})$ moves are lost in Claim~3;
\item item~3 of the one-party version of Lemma~\ref{M:lem-tree} is applied to the lifts $u'$ of $u_t$, which satisfy
  $|u'|=|u_t|+j$ and $|u'\triangle x^{A_t}|\le|E|+2j$.
\end{itemize}

Then the proof of Theorem~\ref{M:thm-elim} goes through, with this relative form for periodic pieces with period $m'$
in place of Lemma~\ref{M:lem-rel}, and with the following changes:
\begin{itemize}
\item $\mathcal N^\circ$ replaces $\mathcal N$;
\item slices disjoint from $A$ use a residue $r_{\mathrm{in}}\in R$, and slices inside $A$ use a residue
  $r_{\mathrm{out}}\notin R$;
\item for a deletion sequence of length $d\le(D+1)^2\le2cq$ (as in the proof of Theorem~\ref{M:thm-elim}), the radii are
  $\Lambda_t:=(d-t)(\beta+2)\Delta^*$;
\item Claim~1 is applied, at one generic $x$, to the family of all partitions $\Pi_{S'}$ with $|S'|\le D$.
\end{itemize}
Tanaka~\cite[Theorem~1.3]{Mo-Tan26}, recalled in Section~\ref{subsec:results}, gives $2^{\Omega(n)}$ for every accepting
set when $m=p^ar^b$ and the bottom modulus is a power of~$p$, and for prime-power $m$ every accepting set is a product. The remark therefore adds accepting sets only below
top moduli with at least two prime factors, and only in two cases: bottom moduli that are not prime powers, and
prime-power bottom moduli $p^c$ when $m$ has at least two prime factors other than~$p$. For example, it covers $A=\{0,3,4\}$ for
$\Mcl{MOD}_6\circ\Mcl{MOD}_5$ and $\Mcl{MOD}_6\circ\Mcl{MOD}_6$ circuits. The cyclic intervals of Theorem~\ref{Mo:thm-cyclic} are not eliminable.
\end{remark}

\begin{remark}[Parity bottom gates]\label{Mo:rem-parity}
For $m'=2$, and hence odd $q$, Theorem~\ref{M:thm-osl} applies directly and gives
$s+1\ge\exp(\varepsilon_0(c,q)n/D)$ with $c=2^D$. Fix $Y\subseteq[n]$ and put
$x=u\triangle Y^c$. Then $|x|=2|u\cap Y|-|u|+|Y^c|$ and
$\langle w_j,x\rangle\equiv\langle w_j,u\rangle+\langle w_j,\mathbf 1_{Y^c}\rangle
\pmod2$. So $g_j(u\triangle Y^c)$ depends on $u$ only through
$|u\cap W_j|\bmod2$, where $W_j:=\{i:\ w_{j,i}\text{ odd}\}$ does not depend on
$Y$, and $u\mapsto F_i(u\triangle Y^c)$ is a Young sum over at most $(s+1)^D$
pieces with at most $c$ blocks, whose partitions do not depend on $Y$. For
$t\in\MZZ_q$, the function $F_i(u\triangle Y^c)\cdot[\,|u|\equiv t\pmod q\,]$ is a
Young sum over the same partitions, since $|u|$ is the sum of the block counts,
and it vanishes on $V_{r(t)}(Y)$ with $r(t):=2^{-1}(r_0-|Y^c|+t)$. By
Theorem~\ref{M:thm-osl}, applied to each of these $q$ functions,
$F_i(u\triangle Y^c)=0$ whenever $(Y,u)$ is generic. Since $u\triangle Y^c$ is
uniform when $u$ is uniform, Lemma~\ref{M:lem-generic} and the density step above
complete the proof.
\end{remark}

\paragraph{Relation to prior work.}
For a prime-power top modulus $p^e$, exponential lower bounds of this kind are
due to Krause and Pudl\'ak~\cite{M-KP}, for a prime $q\ne p$ and a bottom modulus
divisible by neither $p$ nor $q$, and to Grolmusz and Tardos~\cite{M-GT}, who
allow arbitrary accepting sets. Theorem~\ref{Mo:thm} extends these bounds to
top moduli with at least two distinct prime factors, which Krause and Pudl\'ak list as open~\cite{M-KP}. For
$m'=2$ and
$m=2^ap^b$, which includes $m=6$, the bound also follows from these results:
the binary digits of $S(x)\bmod2^a$ are polynomials of degree at most $2^{a-1}$
over $\MFF_2$ in $x$, they vanish on a residue class of $|x|$ modulo $q$, and
hence they vanish identically for large $n$ by Green's theorem~\cite{M-Green}, so
that the circuit is a $\Mcl{MOD}_{p^b}\circ\Mcl{MOD}_2$ circuit. The same argument with $p$-adic digits over $\MFF_p$ removes the $p$-part of $m$
whenever $m'$ is a power of a prime $p\mid m$, since $\Mcl{MOD}_{p^c}$ gates have bounded degree over $\MFF_p$.
For such $m'=p^c$ and $m=p^ar^b$, Tanaka~\cite{Mo-Tan26} proves $2^{\Omega(n)}$ for every top accepting set, not only for
$\{0\}$ and $\MZZ_m\setminus\{0\}$.
To our knowledge, the theorem is new when $m$ has at least two distinct prime factors that do not divide $m'$;
for $m'=2$ these are the $m$ whose odd part has at least two distinct prime factors, for example $m=15$, $21$ or $30$. The analogous statement for $\Mcl{AND}$ fails when $m$ has
at least two prime factors other than the bottom modulus, by the construction of~\cite[Section~7]{M-IKK} recalled in
Section~\ref{M:sec-prior}: for example, $\Mcl{MOD}_{15}\circ\Mcl{MOD}_2$ circuits with accepting set $\{0\}$ compute
$\Mcl{AND}$ in subexponential size, while by
Theorem~\ref{Mo:thm} they need $2^{\Omega(n)}$ gates to compute $\Mcl{MOD}_7$.
With accepting set $\MZZ_m\setminus\{0\}$, exponential bounds for composite $m$
were known for $\Mcl{AND}$~\cite{M-Caussinus} and, with symmetric bottom gates,
for equality~\cite{M-KW}. The rank method of~\cite{M-KW} gives nothing for
$\Mcl{MOD}_q$, whose communication matrix has rank at most $q$ for every partition
of the inputs into two parts. For circuits of $\Mcl{MOD}_m$ gates of any constant
depth, $\Omega(n)$ gates are known to be necessary for
$\Mcl{MOD}_q$ with $\gcd(q,m)=1$~\cite{tp-CGPT06}, and in depth three every symmetric function has
circuits of $\Mcl{MOD}_m$ gates of subexponential size, for suitable
$m$~\cite{Mo-ChW}.

\subsection{Cyclic accepting sets for \texorpdfstring{$\Mcl{MOD}_6\circ\Mcl{MOD}_3$}{MOD-6 o MOD-3}}\label{Mo:sec-cyclic}

Remark~\ref{M:rem-accept} reduces every $\Mcl{MOD}_6\circ\Mcl{MOD}_3$ circuit for
$\Mcl{MOD}_q$, $\gcd(q,6)=1$, to Theorem~\ref{Mo:thm}, except when the accepting set
is one of the six cyclic intervals $\{a,a+1,a+2\}\subseteq\MZZ_6$. For these sets
Tanaka~\cite[Corollary~1.4]{Mo-Tan26} proves $2^{\Omega(n)}$ by a switching argument over $\MFF_3$ and $\overline{\MFF}_2$.
We include a shorter argument that gives $2^{\Omega(\sqrt n)}$ by a projection onto $\Theta(\sqrt n)$ new variables
and uses only Theorem~\ref{Mo:thm}.

\begin{theorem}[Cyclic intervals]\label{Mo:thm-cyclic}
Let $q\ge2$ be an integer with $\gcd(q,6)=1$ and let $\emptyset\ne R\subsetneq\MZZ_q$. Let
$\varepsilon=\varepsilon(2,3,q)$ be as in Theorem~\ref{Mo:thm} for $(m,m')=(2,3)$, and let
$n_0$ be the maximum of $1$ and of $n_0(2,3,q^*)$ over the divisors $q^*>1$ of $q$. If a $\Mcl{MOD}_6\circ\Mcl{MOD}_3$ circuit of size $s$ with accepting
set $A=\{a,a+1,a+2\}\subseteq\MZZ_6$ computes $\Mcl{MOD}_q^R$ on $\{0,1\}^n$ and
$\sqrt n\ge2(q-1)n_0+3$, then
\[
  s+2\ \ge\ \exp\Bigl(\frac{\varepsilon(\sqrt n-3)}{2(q-1)}\Bigr).
\]
\end{theorem}

Thus, for fixed $q$, $s=2^{\Omega(\sqrt n)}$. The proof uses signed sets of
coordinates. A \emph{signed set} is a vector $v\in\{0,\pm1\}^n$, that is, a
group $\Msupp v$ of coordinates with signs; its \emph{weight} is
$\operatorname{wt}(v):=\sum_iv_i\in\MZZ$. We identify $\MFF_3$ with $\{0,\pm1\}$,
so that a vector $c\in\MFF_3^U$ is a signed set on $U$, and we write $e_i$ for the
$i$-th unit vector. A \emph{dependency} of vectors
$b_i\in\MFF_3^k$, $i\in U$, is a nonzero $c\in\MFF_3^U$ with $\sum_ic_ib_i=0$.

\begin{lemma}[Visible dependencies]\label{Mo:lem-visible}
Let $q\ge2$ be an integer with $3\nmid q$, let $k\ge0$, and let $b_i\in\MFF_3^k$ for
$i$ in a set $U$ with $|U|\ge k(k+2)+1$. Then the $b_i$ have a dependency $c$ with
$|\Msupp c|\le2k+1$ and $\operatorname{wt}(c)\not\equiv0\pmod q$.
\end{lemma}

\begin{proof}
For $V\subseteq U$ let $L(V)$ be the span of $\{b_i:\ i\in V\}$. Put $U_0:=U$ and, for
$t\ge0$, choose $E_t\subseteq U_t$ such that $\{b_i:\ i\in E_t\}$ is a basis of $L(U_t)$,
and put $U_{t+1}:=U_t\setminus E_t$. The dimensions $d_t:=|E_t|\le k$ are nonincreasing,
so $d_{t+1}=d_t$ for some $t\le k$, and then $L(U_{t+1})=L(U_t)$ since
$L(U_{t+1})\subseteq L(U_t)$. The sets $E_0,\dots,E_{t+1}$ have at most
$(t+2)k\le k(k+2)<|U|$ elements in total, so there is $j\in U_{t+2}$. If $d_t=0$, then
$b_j=0$ and $c=e_j$ has weight $1$. Otherwise
$b_j\in L(U_{t+1})=L(U_t)$ is a combination of $\{b_i:\ i\in E_{t+1}\}$ and also of
$\{b_i:\ i\in E_t\}$, so there are dependencies $c$ and $c'$ with $c_j=c'_j=1$,
$\Msupp c\subseteq E_t\cup\{j\}$ and $\Msupp c'\subseteq E_{t+1}\cup\{j\}$. The sets
$E_t$, $E_{t+1}$ and $\{j\}$ are pairwise disjoint, so $c+c'$ is a dependency that agrees
with $c$ on $E_t$, with $c'$ on $E_{t+1}$, and has $(c+c')_j=2=-1$. Hence
$\operatorname{wt}(c+c')=\operatorname{wt}(c)+\operatorname{wt}(c')-3$. If $q$ divides
$\operatorname{wt}(c)$ and $\operatorname{wt}(c')$, then
$\operatorname{wt}(c+c')\equiv-3\not\equiv0\pmod q$, since $q\ge2$ and $3\nmid q$, so $q\nmid3$.
So one of $c$, $c'$, $c+c'$ has the required weight, and all three have support of size
at most $2d_t+1\le2k+1$.
\end{proof}

\begin{proof}[Proof of Theorem~\ref{Mo:thm-cyclic}]
Write $S(x)=\sum_{j=1}^sa_jg_j(x)$ with $g_j(x)=[\langle w_j,x\rangle\bmod3\in B_j]$, as
in Section~\ref{Mo:sec}. The periods of the indicator of $R$ on $\MZZ_q$ form a subgroup
$q^*\MZZ_q$ with $q^*\mid q$. Since $R$ is nonempty and proper, $q^*>1$, and
$\Mcl{MOD}_q^R=\Mcl{MOD}_{q^*}^{R^*}$ with $R^*:=R\bmod q^*\subseteq\MZZ_{q^*}$. Then
$\gcd(q^*,6)=1$, and the indicator of $R^*$ has no period $q'<q^*$, that is, for every
divisor $q'<q^*$ of $q^*$ the set $R^*$ is not a union of cosets of $q'\MZZ_{q^*}$.

\emph{Step 0: reformulation.} The set $A$ meets each residue class modulo $3$ in
exactly one element; let $\beta(r)\in\{0,1\}$ be the parity of the element in the class
of $r\in\MZZ_3$. Along $a,a+1,a+2$ the parities alternate, so $\beta$ equals $a\bmod2$
except at the single residue $r_0:=a+1\bmod3$. By the Chinese remainder theorem,
$S\bmod6\in A$ if and only if $S\equiv\beta(S\bmod3)\pmod2$, that is,
\[
  C(x)\equiv S(x)+\bigl[S(x)\equiv r_0\pmod3\bigr]+\theta_a\pmod2,\qquad \theta_a:=a+1\bmod2,
\]
or explicitly
\[
  (a,r_0,\theta_a)\in\{(0,1,1),(1,2,0),(2,0,1),(3,1,0),(4,2,1),(5,0,0)\}.
\]
Write $g_j(x)=G_j(\langle w_j,x\rangle\bmod3)$. By interpolation on $\MFF_3$,
$G_j(t)=\gamma_{j0}+\gamma_{j1}t+\gamma_{j2}t^2$ for all $t\in\MFF_3$. So
$S(x)\bmod3=\Phi(x)$ for $x\in\{0,1\}^n$, where
$\Phi:=\sum_ja_jG_j(\langle w_j,x\rangle)\in\MFF_3[x_1,\dots,x_n]$ is a polynomial of
degree at most two (not multilinearized) whose homogeneous quadratic part is $x^{T}Kx$
with the symmetric matrix $K:=\sum_ja_j\gamma_{j2}w_jw_j^{T}$ over $\MFF_3$.

\emph{Step 1: signed sets with affine restrictions.} Let $v_1,\dots,v_\ell$ be signed sets
with pairwise disjoint supports, let $u\in\{0,1\}^n$ satisfy $u_i=1$ if $v_{\rho,i}=-1$ and
$u_i=0$ if $v_{\rho,i}=1$ for some $\rho$, and put $x(z):=u+\sum_\rho z_\rho v_\rho$ for
$z\in\{0,1\}^\ell$. So $x_i(z)=z_\rho$ if $v_{\rho,i}=1$, $x_i(z)=1-z_\rho$ if
$v_{\rho,i}=-1$, and $x_i(z)=u_i$ off the supports; in particular $x(z)\in\{0,1\}^n$ and
$|x(z)|=|u|+\sum_\rho\operatorname{wt}(v_\rho)z_\rho$. Each
$\langle w_j,x(z)\rangle=\langle w_j,u\rangle+\langle w'_j,z\rangle$ with
$w'_j:=(\langle w_j,v_\rho\rangle)_{\rho\le\ell}\in\MZZ^\ell$, so
$g_j(x(z))=[\langle w'_j,z\rangle\bmod3\in B_j-\langle w_j,u\rangle]$ is a $\Mcl{MOD}_3$
gate on $\{0,1\}^\ell$, the constant being absorbed into the accepting set. In
$\Phi(x(z))$ the coefficient of $z_\rho z_\sigma$, $\rho\ne\sigma$, is
$2v_\rho^{T}Kv_\sigma$, and $z_\rho^2=z_\rho$ on $\{0,1\}^\ell$. Hence, if
$v_\rho^{T}Kv_\sigma=0$ in $\MFF_3$ for all $\rho\ne\sigma$, there are
$\lambda\in\MZZ^\ell$ and $\mu\in\MZZ$ with
$\Phi(x(z))\equiv\langle\lambda,z\rangle+\mu\pmod3$ on $\{0,1\}^\ell$, and
$[S(x(z))\equiv r_0\pmod3]=[\langle\lambda,z\rangle\bmod3\in\{r_0-\mu\}]$ is a
$\Mcl{MOD}_3$ gate. By Step~0, $z\mapsto C(x(z))$ is then computed by a
$\Mcl{MOD}_2\circ\Mcl{MOD}_3$ circuit of size $s+1$ with accepting set
$\{1+\theta_a\}=\{a\bmod2\}$, which is $\{0\}$ or $\MZZ_2\setminus\{0\}$.

\emph{Step 2: many signed sets of visible weight.} Let $\ell:=\lfloor(\sqrt n-1)/2\rfloor$.
We choose signed sets $v_1,\dots,v_\ell$ with pairwise disjoint supports,
$|\Msupp v_\rho|\le2\rho-1$, $\operatorname{wt}(v_\rho)\not\equiv0\pmod{q^*}$ and
$v_\rho^{T}Kv_\sigma=0$ for $\rho\ne\sigma$. Suppose that $v_1,\dots,v_k$ are chosen, $k<\ell$,
and let $U$ be the set of coordinates outside their supports. Then $|U|\ge n-k^2$, and
$n\ge(2k+1)^2\ge k^2+k(k+2)+1$ since $2k+1\le2\ell-1<\sqrt n$, so
$|U|\ge k(k+2)+1$. For $i\in U$ put $b_i:=(e_i^{T}Kv_\sigma)_{\sigma\le k}\in\MFF_3^k$. A vector
$c\in\MFF_3^U$, extended by zeros, satisfies $c^{T}Kv_\sigma=0$ for all $\sigma\le k$ if and
only if $\sum_ic_ib_i=0$. Lemma~\ref{Mo:lem-visible} with modulus $q^*$, which applies since
$3\nmid q^*$, gives a dependency $c$ with $|\Msupp c|\le2k+1$ and
$\operatorname{wt}(c)\not\equiv0\pmod{q^*}$; put $v_{k+1}:=c$. As $K$ is symmetric,
$v_{k+1}^{T}Kv_\sigma=v_\sigma^{T}Kv_{k+1}=0$ for $\sigma\le k$.

\emph{Step 3: pigeonhole and shift.} The $\ell$ weights lie in the $q^*-1$ nonzero residue
classes modulo~$q^*$, so there are a class $\omega\not\equiv0\pmod{q^*}$ and a set $I$ of
$n':=|I|\ge\ell/(q^*-1)\ge(\sqrt n-3)/(2(q-1))\ge n_0$ indices with
$\operatorname{wt}(v_\rho)\equiv\omega\pmod{q^*}$ for $\rho\in I$. Put
$\delta:=\gcd(\omega,q^*)<q^*$. As $\tau$ runs over $\MZZ_{q^*}$, $\omega\tau+\eta$ runs
over the coset $\eta+\delta\MZZ_{q^*}$, for each $\eta\in\MZZ_{q^*}$. Since $R^*$ is not a
union of cosets of $\delta\MZZ_{q^*}$, there is $\eta_0\in\MZZ_{q^*}$ such that
$R':=\{\tau\in\MZZ_{q^*}:\ \omega\tau+\eta_0\in R^*\}$ is nonempty and proper. At most
$\ell^2\le n/4$ coordinates lie in the supports of $v_1,\dots,v_\ell$, so at least
$3n/4\ge q^*-1$ lie outside, as $\sqrt n\ge2q+1$. Let $u$ be $1$ on the coordinates with
sign $-1$ and on $N$ coordinates outside the supports, and $0$ elsewhere, where
$N\in\{0,\dots,q^*-1\}$ is chosen with $|u|\equiv\eta_0\pmod{q^*}$. Apply Step~1 to all
$\ell$ signed sets with this $u$, and fix $z_\rho=0$ for $\rho\notin I$. For
$z'\in\{0,1\}^I$ this gives $|x|\equiv\eta_0+\omega|z'|\pmod{q^*}$, so the circuit computes
$\Mcl{MOD}_q^R(x)=\Mcl{MOD}_{q^*}^{R^*}(x)=\Mcl{MOD}_{q^*}^{R'}(z')$. Fixing variables keeps
$\Mcl{MOD}_3$ gates, so we obtain a
$\Mcl{MOD}_2\circ\Mcl{MOD}_3$ circuit of size $s+1$ with accepting set $\{0\}$ or
$\MZZ_2\setminus\{0\}$ that computes $\Mcl{MOD}_{q^*}^{R'}$ on $\{0,1\}^{n'}$. Since
$\gcd(q^*,6)=1$, $D(2)=1$ and $n'\ge n_0\ge n_0(2,3,q^*)$, Theorem~\ref{Mo:thm} gives
\[
  s+2\ \ge\ \exp\bigl(\varepsilon(2,3,q^*)\,n'\bigr)\ \ge\
  \exp\Bigl(\frac{\varepsilon(\sqrt n-3)}{2(q-1)}\Bigr),
\]
where the last step uses $\varepsilon(2,3,q^*)\ge\varepsilon(2,3,q)=\varepsilon$, which holds
because $\varepsilon(2,3,\cdot)$ is proportional to $1/q$ in Theorem~\ref{Mo:thm}, and
$n'\ge(\sqrt n-3)/(2(q-1))$.
\end{proof}

The argument uses only that the circuit becomes a $\Mcl{MOD}_2\circ\Mcl{MOD}_3$ circuit
after one indicator $[\Phi\equiv r_0\pmod3]$ of an $\MFF_3$-quadratic polynomial is made
affine. It does not give $2^{\Omega(n)}$, because the signed sets have unbounded size; the linear exponent is obtained
in~\cite{Mo-Tan26} by a different method.

\subsection{AND and OR for every accepting set}\label{Mo:sec-and}

For a bottom modulus that is a power of a prime dividing a two-prime top modulus, a projection as in the proof of Theorem~\ref{Mo:thm-cyclic} also gives lower bounds for $\Mcl{AND}$ and $\Mcl{OR}$, for every accepting set. Here the top gate counts modulo $m=r^ap^b$ with an arbitrary accepting set $A\subseteq\MZZ_m$ and the bottom gates are $[\langle w_j,x\rangle\bmod r^c\in B_j]$ with $w_j\in\MZZ^n$ and arbitrary $B_j$.

For a vector $v$ write $D_vf(x)=f(x+v)-f(x)$, and $D_{v_T}=\prod_{\tau\in T}D_{v_\tau}$.

\begin{lemma}\label{Mo:lem-affine}
Let $r$ be a prime, let $Q\in\MFF_r[x]$ have degree at most $d$, let $B_1,\dots,B_\ell\subseteq[n]$ be disjoint, $v_\rho:=\one_{B_\rho}$,
and let $u\in\{0,1\}^n$ vanish on $\bigcup_\rho B_\rho$. Then $z\mapsto Q(u+\sum_\rho z_\rho v_\rho)$ is affine on
$\{0,1\}^\ell$ if and only if $(D_{v_T}Q)(u)=0$ for every $T\subseteq[\ell]$ with $2\le|T|\le d$.
\end{lemma}

\begin{proof}
On $\{0,1\}^\ell$ the function is $\sum_Ta_Tz_T$ with $a_T=\sum_{S\subseteq T}(-1)^{|T\setminus S|}
Q(u+\sum_{\rho\in S}v_\rho)=(D_{v_T}Q)(u)$ by M\"obius inversion, and $a_T=0$ for $|T|>d$ since each $D_v$ lowers the
degree.
\end{proof}

\begin{lemma}[Boolean Chevalley--Warning]\label{Mo:lem-cw}
Let $r$ be a prime, and let $P_1,\dots,P_M\in\MFF_r[y_1,\dots,y_N]$ satisfy $P_i(0)=0$ and $\sum_i\deg P_i\le\Delta$. If $N>(r-1)\Delta$,
then some $y\in\{0,1\}^N\setminus\{0\}$ satisfies $P_i(y)=0$ for all~$i$.
\end{lemma}

\begin{proof}
On $\{0,1\}^N$, $F:=\prod_i(1-P_i^{r-1})$ is the indicator of the common zero set and has degree at most
$(r-1)\Delta<N$. If $0$ were the only common zero, $F$ would agree on the cube with $\prod_{j\le N}(1-y_j)$; since
multilinear representations are unique and multilinearization does not raise the degree, this is impossible.
\end{proof}

\begin{lemma}[Simultaneous restriction]\label{Mo:lem-blocks}
Let $r$ be a prime and $d\ge1$, let $Q_1,\dots,Q_t\in\MFF_r[x_1,\dots,x_n]$ have degree at most $d$, and let $\ell\ge1$ satisfy
$\ell+(r-1)(d-1)t\ell^d\le n$. Then there are disjoint nonempty $B_1,\dots,B_\ell\subseteq[n]$ such that
$z\mapsto Q_j(\sum_\rho z_\rho\one_{B_\rho})$ is affine on $\{0,1\}^\ell$ for every $j\le t$.
\end{lemma}

\begin{proof}
Put $N_k:=(r-1)(d-1)t((k+1)^{d-1}-1)+1$; then $\sum_{k<\ell}N_k\le\ell+(r-1)(d-1)t\ell^d\le n$. Suppose that
$B_1,\dots,B_k$ have been chosen, $k<\ell$, each inside a pool of $N_\kappa$ coordinates, $\kappa<k$, unused before
step $\kappa$, and let $U$ be a set of $N_k$ unused coordinates. For $y\in\{0,1\}^U$, extended by zero, $j\le t$ and
nonempty $T'\subseteq[k]$ with $|T'|\le d-1$, put $P_{T',j}(y):=(D_{v_{T'}}Q_j)(y)-(D_{v_{T'}}Q_j)(0)$. Then
$P_{T',j}(0)=0$, $\deg P_{T',j}\le d-1$, and $(D_{v_{T'\cup\{k+1\}}}Q_j)(0)=P_{T',j}(y)$ if $v_{k+1}:=y$. There are at
most $t((k+1)^{d-1}-1)$ pairs $(T',j)$, so Lemma~\ref{Mo:lem-cw} gives $y\ne0$ with all $P_{T',j}(y)=0$; put
$B_{k+1}:=\Msupp y$. Every $T$ with $2\le|T|\le d$ is treated when its largest element is added, and later steps do
not change $(D_{v_T}Q_j)(0)$. Lemma~\ref{Mo:lem-affine} with $u=0$ completes the proof. For $d=1$ there are no
conditions, $N_k=1$, and any $\ell$ singletons will do.
\end{proof}

\begin{theorem}\label{Mo:thm-and}
Let $r\ne p$ be primes, $a,b,c\ge1$, $m=r^ap^b$ and $D=r^{a-1}(r^c-1)$. There are $\kappa,n_0>0$, depending only on $r,p,a,b,c$, such that for $n\ge n_0$ every $\Mcl{MOD}_m\circ\Mcl{MOD}_{r^c}$ circuit with top accepting set~$A$ computing $\Mcl{AND}_n$ or $\Mcl{OR}_n$ has at least $2^{\kappa n^{1/D}}$ gates, for every $A\subseteq\MZZ_m$. For $a=c=1$ the exponent is $n^{1/(r-1)}$; for $m=6$ and bottom modulus~$3$ it is $\sqrt n$.
\end{theorem}

\begin{proof}
Replacing $x$ by $1-x$ and complementing $A$ if necessary (the substitution maps the bottom gates to gates of the same kind), we may assume that the circuit computes $\Mcl{OR}_n$. Write $S=\alpha_0+\sum_j\alpha_jg_j$ for the input of the top gate.

\emph{Low degree modulo $r$.} By Lucas's theorem, $y\bmod r^e$ is determined by the residues $\binom{y}{r^i}\bmod r$, $i<e$, and $\binom{\sum_iw_ix_i}{k}$ is an integer polynomial of degree at most $k$ on $\{0,1\}^n$. Hence each $g_j$ is, on the cube, a polynomial of degree at most $r^c-1$ over $\MFF_r$, and the digits $\Delta_i=\binom{S}{r^i}\bmod r$, $i<a$, which determine $S\bmod r^a$, are polynomials of degree at most $D$.

\emph{Restriction.} Apply Lemma~\ref{Mo:lem-blocks} to the $a$ digits $\Delta_0,\dots,\Delta_{a-1}$ (degree at most $D$ over $\MFF_r$): there are $\ell=\Omega(n^{1/D})$ disjoint blocks with $x(z)=\sum_\rho z_\rho\mathbf 1_{B_\rho}$ on which every $\Delta_i(x(z))$ is affine modulo $r$ (Lemmas~\ref{Mo:lem-affine} and~\ref{Mo:lem-cw}). Since the blocks are nonempty, $\Mcl{OR}_n(x(z))=\Mcl{OR}_\ell(z)$.

\emph{Reduction to a prime top gate.} On the restricted cube, $[S\bmod r^a=t]$ is a function of $a$ affine forms modulo $r$, and, by Lucas's theorem modulo $p$, $[S\bmod p^b\in A^t]$ (with $A^t$ the fiber of $A$ over $t$) is a polynomial of degree less than $p^b$ over $\MFF_p$ in the gate values $g_j(x(z))$, each a function of one form modulo $r^c$. By Fourier inversion over $K=\MFF_p(\zeta_{r^c})$ and the map $u\mapsto\operatorname{Tr}_{K/\MFF_p}(\theta u)$ with $\operatorname{Tr}_{K/\MFF_p}\theta=1$, a function of $e$ forms modulo $r^c$ is an $\MFF_p$-combination of $r^{c(e+1)}$ gates $[\langle t,z\rangle\equiv\beta\pmod{r^c}]$. So $\Mcl{OR}_\ell(z)\equiv F(z)\pmod p$ for an integer combination $F$ of $\mathrm{poly}(s)$ such gates, and $\Mcl{AND}_\ell(z)=1-\Mcl{OR}_\ell(1-z)=[F(1-z)\equiv0\pmod p]$ is computed by a $\Mcl{MOD}_p\circ\Mcl{MOD}_{r^c}$ circuit with top accepting set $\{0\}$ and $\mathrm{poly}(s)$ gates. The theorem of~\cite{M-BST} applies: the prime modulus is at the output, and the bottom gates may have any modulus $m'$ with $p\nmid m'$, multiple wires and arbitrary accepting sets (cf.~\cite[Section~1]{M-IKK}). Hence $\mathrm{poly}(s)\ge2^{\Omega(\ell)}$.
\end{proof}

When $m$ has at least two prime factors other than a prime bottom modulus, $\Mcl{AND}$ has depth-two circuits of size $2^{O(n^{1/2}\log n)}$~\cite[Section~7]{M-IKK}; for two-prime $m$ and $\Mcl{MOD}_{r^c}$ bottom gates we know no subexponential upper bound. Whether $2^{\Omega(n)}$ gates are needed for $\Mcl{AND}$ in Theorem~\ref{Mo:thm-and}, already for $\Mcl{MOD}_6\circ\Mcl{MOD}_3$, is open; for the $\Mcl{MOD}_q^R$ targets a linear exponent holds for every accepting set~\cite{Mo-Tan26}.

\subsection{Nonlinear and composite bottom gates}\label{Mo:sec-further}

We record consequences of Theorem~\ref{Mo:thm}, of~\cite{Mo-Tan26} and of the restriction lemmas of
Section~\ref{Mo:sec-and} for bottom gates that read polynomials of degree at least two, and for the composite bottom
modulus~$6$. For a prime $q$ and an integer $m'\ge2$ with $q\nmid m'$ we use the theorem of Barrington, Straubing and
Th\'erien~\cite{M-BST} in the following form (see also~\cite{Mo-ST06,M-GT}; the model with multiple wires
and arbitrary accepting sets is discussed in~\cite[Section~1]{M-IKK}), in which the prime modulus~$q$ is at the output gate and the
$\Mcl{MOD}_{m'}$ gates read the inputs: there are $c_0,\ell_0>0$, depending only on $q$ and $m'$, such that every
$\Mcl{MOD}_q\circ\Mcl{MOD}_{m'}$ circuit with integer multiplicities and arbitrary accepting sets that computes
$\Mcl{AND}_\ell$, $\ell\ge\ell_0$, has at least $2^{c_0\ell}$ gates. Below we use it with $m'=p$ prime. With a
composite modulus at the output such a bound can fail: see~\cite[Section~7]{M-IKK} and Section~\ref{M:sec-prior}. An
arbitrary top accepting set costs only a
polynomial factor here, since over $\MFF_q$ the indicator of $A\subseteq\MZZ_q$ is a polynomial of degree $q-1$ in the
input of the top gate. For a polynomial $P$ of degree at most two over $\MFF_p$ we write $\mu(P)$ for the least $r$
such that $P$ agrees on $\{0,1\}^n$ with $\sum_{k\le r}L_kL_k'+L_0$ for affine forms $L_k,L_k',L_0$ over $\MFF_p$.
Since $x_i^2=x_i$ on the cube, for odd $p$ the number $\mu(P)$ is at most the least rank of $K+\Delta$ over diagonal
matrices $\Delta$, where $K$ is the symmetric matrix with zero diagonal of the quadratic part of~$P$.

\begin{remark}[Few multiplications]\label{Mo:rem-ddl}
Let $p$ be a prime, and let $m,q\ge2$ satisfy $p\nmid m$ and $\gcd(q,mp)=1$. Let $C$ be a circuit as in
Theorem~\ref{Mo:thm} with accepting set $\{0\}$ or $\MZZ_m\setminus\{0\}$, except that its bottom gates are
$g_j(x)=[P_j(x)\bmod p\in B_j]$ with $P_j\in\MFF_p[x_1,\dots,x_n]$ of degree at most two and $\mu(P_j)\le r$. If $C$
computes $\Mcl{MOD}_q^R$ with $\emptyset\ne R\subsetneq\MZZ_q$ on $\{0,1\}^n$, $n\ge n_0(m,p,q)$, then
\[
  p^{2r}s+2\ \ge\ \exp(\varepsilon n/D),
\]
with $\varepsilon=\varepsilon(m,p,q)$ and $D=D(m)$ as in Theorem~\ref{Mo:thm}. The proof uses the identity
\begin{equation}\label{Mo:eq-ddl}
  \sum_{i\in X}\sum_{j\in\MZZ_p}\bigl[ix_2+x_3+j(x_1-i)\in B\bigr]=p\,\bigl[x_1x_2+x_3\in B\bigr]+(|X|-1)|B|,
\end{equation}
valid for $B\subseteq\MZZ_p$, $x_2,x_3\in\MZZ_p$, and either $X=\MZZ_p$ and $x_1\in\MZZ_p$, or $X=\{0,1\}$ and
$x_1\in\{0,1\}$: the term $i=x_1$ gives $p[x_1x_2+x_3\in B]$, and for $i\ne x_1$ the element $x_1-i$ is a unit, so
the inner sum is $|B|$. Write $P_j=\sum_{k\le r}L_{jk}L'_{jk}+L_{j0}$ on the cube. Since $p$ is a unit modulo $m$,
applying~\eqref{Mo:eq-ddl} with $X=\MZZ_p$, $x_1=L_{j1}(x)$ and $x_2=L'_{j1}(x)$, and repeating $r$ times, expresses
$g_j$ modulo $m$ as an integer combination of $p^{2r}$ gates $[\langle w,x\rangle\bmod p\in B']$ and a constant.
The constants change the accepting set to $\{b\}$ or $\MZZ_m\setminus\{b\}$, and Theorem~\ref{Mo:thm} with
Remark~\ref{M:rem-accept} gives the bound. This is the degree-decreasing lemma of Grolmusz~\cite{Mo-Gro01}, whose
Theorem~11, based on~\cite{M-KP}, is the case of a prime-power $m$, a prime $q$ and $R=\{0\}$. Theorem~\ref{Mo:thm}
extends it to all $m$ coprime to $p$, all $q$ coprime to $mp$, and all~$R$.
\end{remark}

\paragraph{Few nonlinear gates.}
Let $q\ne p$ be primes. We consider circuits
\[
  C(x)=\Bigl[\sum_{j=1}^sa_jg_j(x)\bmod q\in A\Bigr],\qquad g_j(x)=\bigl[P_j(x)\bmod p\in B_j\bigr],
\]
with $a_j\in\MZZ$, $A\subseteq\MZZ_q$, $B_j\subseteq\MZZ_p$, and $P_j\in\MFF_p[x_1,\dots,x_n]$ evaluated on
$\{0,1\}^n$. These are the $\Mcl{MOD}_q\circ\Mcl{MOD}_p\circ\Mcl{AND}_d$ circuits when $\deg P_j\le d$. The constant
degree hypothesis of Barrington, Straubing and Th\'erien~\cite{M-BST} asserts that for fixed $d$ they need
$2^{\Omega(n)}$ gates to compute $\Mcl{AND}_n$; it is open for every $d\ge2$. The case $d=1$ is the theorem
of~\cite{M-BST} recalled above. Grolmusz and Tardos~\cite{M-GT} prove it when few $\Mcl{AND}_d$ gates feed each
$\Mcl{MOD}_p$ gate, Grolmusz~\cite{Mo-Gro01} when each middle gate uses few multiplications, and
Kawa\l{}ek and Wei\ss~\cite{Mo-KW25} for symmetric circuits, that is, circuits on which every permutation of the inputs
extends to an automorphism of the whole circuit. We use the notation $D_v$ and Lemmas~\ref{Mo:lem-affine},
\ref{Mo:lem-cw} and~\ref{Mo:lem-blocks} of Section~\ref{Mo:sec-and}, applied with the prime~$p$ in place of~$r$.

\begin{theorem}[Few nonlinear gates]\label{Mo:thm-fewgates}
Let $q\ne p$ be primes, $d\ge2$ and $t\ge0$. Let $C$ be a circuit as above in which every $P_j$ has degree at most
$d$, and at most $t$ of them have degree at least two. If $C$ computes $\Mcl{AND}_n$ or $\Mcl{OR}_n$, and
$\ell:=\lfloor(n/((p-1)(d-1)t+1))^{1/d}\rfloor\ge\ell_0$, then $s\ge2^{c_0\ell}$. In particular $s\ge2^{\Omega(n^{\delta/d})}$
if $t\le n^{1-\delta}$, and the bound is superpolynomial if $t=o(n/\log^dn)$.
\end{theorem}

\begin{proof}
Replacing $x$ by $1-x$ preserves degrees, and $\Mcl{AND}_n(x)=1-\Mcl{OR}_n(1-x)$; complementing $A$ complements the
output. So we may assume that $C$ computes $\Mcl{OR}_n$. Lemma~\ref{Mo:lem-blocks}, applied to the at most $t$
nonlinear $P_j$, gives blocks $B_1,\dots,B_\ell$. Put $x(z):=\sum_\rho z_\rho\one_{B_\rho}$. Then
$\Mcl{OR}_n(x(z))=\Mcl{OR}_\ell(z)$, and every $P_j(x(z))$ is affine in $z$: for the nonlinear gates by the lemma,
for the others trivially. So each $g_j(x(z))$ is a $\Mcl{MOD}_p$ gate in $z$ or a constant, which we absorb into $A$.
Replacing $z$ by $1-z$ and complementing $A$ gives a $\Mcl{MOD}_q\circ\Mcl{MOD}_p$ circuit with at most $s$ gates for
$\Mcl{AND}_\ell$, and~\cite{M-BST} applies.
\end{proof}

Here Lemma~\ref{Mo:lem-blocks} is applied to the $t$ nonlinear bottom polynomials, rather than to the digits of the
top gate as in the proof of Theorem~\ref{Mo:thm-and}; the number $t$ enters only through~$\ell$. With
$d=2$ and $t=1$ the restriction is a variant of the projection in the proof of Theorem~\ref{Mo:thm-cyclic}, with
unsigned blocks and no weight condition. For $p=2$ a stronger bound follows from a result of Cohen and
Tal~\cite{Mo-CT15}, which gives, for $t$ polynomials of degree at most $d$ over $\MFF_2$ and every point $u_0$, an
affine subspace $u_0+U$ of dimension $\Omega((n/t)^{1/(d-1)})$ on which all of them are constant. With $u_0=\one$
and~\cite{M-BST} this gives $2^{\Omega((n/t)^{1/(d-1)})}$, in particular $2^{\Omega(n/t)}$ for $d=2$. That argument uses
that $\{0,1\}^n=\MFF_2^n$, and does not apply to odd~$p$, where the blocks above keep the inputs Boolean. Identifying variables so that coefficients vanish modulo the bottom modulus is the
random clustering of Grolmusz and Tardos~\cite{M-GT}, who apply it to linear bottom gates; their results, and the
degree-decreasing lemma~\cite{Mo-Gro01}, restrict the nonlinearity inside each gate rather than the number of nonlinear
gates. To our knowledge Theorem~\ref{Mo:thm-fewgates} is new for odd~$p$.

\paragraph{Span dimension in degree two.}
For $\deg P_j\le2$ write the quadratic part of $P_j$ as $\sum_{a<b}(M_j)_{ab}x_ax_b$, with $M_j$ a symmetric matrix
over $\MFF_p$ with zero diagonal.

\begin{theorem}[Span dimension]\label{Mo:thm-span}
Let $q\ne p$ be primes, and let $C$ be a circuit as above with $\deg P_j\le2$ for all~$j$. Suppose that there are a
subspace $V$ of dimension at most $D$ of symmetric matrices over $\MFF_p$ with zero diagonal and, for each~$j$, a
decomposition $M_j=R_j+E_j$ with $R_j\in V$ and $\mu(e_j)\le r$, where $e_j:=\sum_{a<b}(E_j)_{ab}x_ax_b$. If $C$
computes $\Mcl{AND}_n$ or $\Mcl{OR}_n$ and $\ell:=\lfloor\sqrt{2n/((p-1)D+2)}\rfloor\ge\ell_0$, then
$p^{2r}s\ge2^{c_0\ell}$. More generally, for $S\subseteq[n]$ the bound holds with $n$ replaced by $|S|$ and $D$ by the
dimension of the span of the $R_j[S,S]$.
\end{theorem}

\begin{proof}
As before we may assume that $C$ computes $\Mcl{AND}_n$: the substitution $x\mapsto1-x$ leaves every $M_j$
unchanged and changes only affine terms. Let $P$ be an integer polynomial of degree at most two, let $A_P$ be the
symmetric integer matrix with zero diagonal of its quadratic part, let $B_1,\dots,B_\ell$ be disjoint with
$v_\rho:=\one_{B_\rho}$, and let $u\in\{0,1\}^n$ vanish on $\bigcup_\rho B_\rho$. Expanding
$\frac12x^{\mathsf T}A_Px$ at $x=u+\sum_\rho z_\rho v_\rho$ and using $z_\rho^2=z_\rho$ gives, over~$\MZZ$ and for all
$z\in\{0,1\}^\ell$,
\[
  P\Bigl(u+\sum_\rho z_\rho v_\rho\Bigr)=P(u)+\sum_\rho\bigl(P(u+v_\rho)-P(u)\bigr)z_\rho
  +\sum_{\rho<\sigma}\bigl(v_\rho^{\mathsf T}A_Pv_\sigma\bigr)z_\rho z_\sigma .
\]
Let $\tilde M_1,\dots,\tilde M_D$ be integer lifts of a basis of~$V$. We choose $B_1,\dots,B_\ell$ greedily: given
$B_1,\dots,B_k$, take a set $U$ of $(p-1)Dk+1$ unused coordinates and, for $i\in U$, the vector
$b_i:=(e_i^{\mathsf T}\tilde M_\nu\one_{B_\sigma}\bmod p)_{\nu\le D,\sigma\le k}\in\MZZ_p^{Dk}$. By Olson's theorem
on the Davenport constant of $\MZZ_p^{Dk}$~\cite{Mo-Ols69}, some nonempty $T\subseteq U$ has $\sum_{i\in T}b_i=0$; put
$B_{k+1}:=T$. Since $\sum_{k<\ell}((p-1)Dk+1)\le((p-1)D+2)\ell^2/2\le n$, this gives $\ell$ blocks with
$\one_{B_\rho}^{\mathsf T}\tilde R\one_{B_\sigma}\equiv0\pmod p$ for $\rho\ne\sigma$ and every integer lift $\tilde R$ of
an element of~$V$. Let $u$ be $1$ outside the blocks and put $x(z):=u+\sum_\rho z_\rho\one_{B_\rho}$, so that
$\Mcl{AND}_n(x(z))=\Mcl{AND}_\ell(z)$. By the identity, the part of $P_j$ with quadratic part $R_j$ becomes affine in~$z$
modulo~$p$, and $e_j$ becomes a sum of at most $r$ products of affine forms in~$z$ and an affine form. By $r$
applications of~\eqref{Mo:eq-ddl} with $X=\MZZ_p$ (Remark~\ref{Mo:rem-ddl}), and since $p$ is a unit modulo~$q$, each
$g_j(x(z))$ is congruent modulo~$q$ to an integer combination of at most $p^{2r}$ gates $\Mcl{MOD}_p$ in~$z$ and a
constant. This gives a $\Mcl{MOD}_q\circ\Mcl{MOD}_p$ circuit with at most $p^{2r}s$ gates for $\Mcl{AND}_\ell$,
and~\cite{M-BST} applies. For general~$S$, first fix the coordinates outside $S$ to~$1$.
\end{proof}

Linear gates have $R_j=0$, so Theorem~\ref{Mo:thm-span} with $r=0$ and $D=t$ contains the case $d=2$ of
Theorem~\ref{Mo:thm-fewgates}: the number of nonlinear gates can be replaced by the dimension of the span of their
quadratic parts.

\paragraph{Sparse perturbations.}
The two mechanisms combine with the random restrictions of Grolmusz and Tardos~\cite{M-GT}. Put
$\kappa:=c_0/(8\log_2(2p))$ and $L_D(\ell):=(p-1)D\ell(\ell-1)/2+\ell$.

\begin{theorem}\label{Mo:thm-sparse}
Let $q\ne p$ be primes, and let $C$ be a circuit as above with $\deg P_j\le2$ for all $j$. Suppose that there are a
subspace $V$ as in Theorem~\ref{Mo:thm-span} and, for each~$j$, a decomposition $M_j=R_j+S_j+E_j$ with $R_j\in V$,
$\mu(e_j)\le r$, and $S_j$ having at most $X$ nonzero entries above the diagonal. Let $\ell\ge\ell_0$ and
$P\in(0,1]$ satisfy $Pn\ge\max(2L_D(\ell),6)$, $r\le\kappa\ell$ and $eXP^2\le\kappa\ell/2$. If $C$ computes
$\Mcl{AND}_n$ or $\Mcl{OR}_n$, then $s\ge2^{\kappa\ell-1}$.
\end{theorem}

\begin{proof}[Proof sketch]
Assume that $C$ computes $\Mcl{AND}_n$, as before. Keep each coordinate independently with probability~$P$, and let $K$
be the set of kept coordinates; $|K|\ge Pn/2$ with probability more than $1/2$. Let $G_j$ be the graph of the nonzero
entries of $S_j$, put $\mu:=\lceil\kappa\ell\rceil$, and let $\nu_j$ be the matching number of $G_j[K]$. A matching of
size $\mu$ survives with probability $P^{2\mu}$, so $\Pr[\nu_j\ge\mu]\le(eXP^2/\mu)^\mu\le2^{-\mu}$. Hence either
$s\ge2^{\mu-1}$, or some $K$ has $|K|\ge L_D(\ell)$ and $\nu_j<\mu$ for all~$j$. In the second case choose the blocks of
the proof of Theorem~\ref{Mo:thm-span} inside~$K$, and let $u$ be $1$ off the blocks. The parts $R_j$ and $E_j$ behave as
there. A monomial $z_\rho z_\sigma$, $\rho\ne\sigma$, coming from $S_j$ needs an edge of $G_j[K]$ between $B_\rho$ and
$B_\sigma$, which meets the vertex set of a maximal matching; so the blocks meeting that set, at most $2(\mu-1)$ of
them, cover all such monomials. By $r$ applications of~\eqref{Mo:eq-ddl} with $X=\MZZ_p$ and at most $2(\mu-1)$ with
$X=\{0,1\}$ and $x_1=z_\rho$ for a covering block~$\rho$, each $g_j(x(z))$ becomes, modulo~$q$, an integer combination of
at most $p^{2r}(2p)^{2\mu-2}\le2^{c_0\ell/2}$ gates $\Mcl{MOD}_p$ in~$z$ and a constant. Then~\cite{M-BST} gives
$s\ge2^{c_0\ell/2}\ge2^{\kappa\ell-1}$.
\end{proof}

With $P$ of order $pD\ell^2/n$, the theorem gives $s\ge2^{\Omega(\ell)}$ with
$\ell=\Theta(\min\{\sqrt{n/D},(n^2/(D^2X))^{1/3}\})$ for $D\ge1$, and $r=O(\ell)$ is allowed. For $D=0$ it recovers
the bound $2^{\Omega(n^2/X)}$ of~\cite{M-GT}. For $D=O(1)$ and $X\le n^{2-\delta}$, taking $P=an^{-1+2\delta/3}$ and
$\ell=\lfloor\sqrt{Pn/((p-1)D+2)}\rfloor$ with a small constant $a$ gives $s\ge2^{\Omega(n^{\delta/3})}$. For $p=2$ the
part of the hypothesis concerning~$V$ is also covered by~\cite{Mo-CT15}.

\paragraph{Composite bottom modulus.}
Consider $\Mcl{MOD}_6\circ\Mcl{MOD}_6$ circuits $C(x)=[S(x)\bmod6\in A]$ with $S=c_0+\sum_{j\le s}c_jg_j$ and
$g_j(x)=[\langle w_j,x\rangle\bmod6\in B_j]$, where $c_j\in\MZZ$, $w_j\in\MZZ^n$, and $A\subseteq\MZZ_6$ and
$B_j\subseteq\MZZ_6$ are arbitrary. Let $D_2$ be the rank over $\MFF_2$ of the vectors
$v_i:=(w_{j,i}\bmod2)_{j\le s}$, $i\le n$, and $D_3$ the rank over $\MFF_3$ of the vectors
$u_i:=(w_{j,i}\bmod3)_{j\le s}$. A gate whose accepting set is a union of classes modulo~$3$ is unchanged if $w_j$ is
replaced by $4w_j$, which vanishes modulo~$2$, and a gate whose accepting set is a union of classes modulo~$2$ is
unchanged if $w_j$ is replaced by $3w_j$; we take $D_2$ and $D_3$ minimal over these rewritings. So $D_2$ is at most
the number of gates that do not depend only on $\langle w_j,x\rangle\bmod3$, and $D_3$ at most the number of gates that
do not depend only on $\langle w_j,x\rangle\bmod2$. For $c\in\MFF_3^N$ let
$\lambda(c):=|\{i:c_i=1\}|-|\{i:c_i=2\}|\in\MZZ$.

\begin{lemma}[Signed zero sums]\label{Mo:lem-signed}
Let $D\ge0$, let $q_0\ne3$ be a prime, and let $u_1,\dots,u_N$ lie in an $\MFF_3$-vector space of dimension $D$, with
$N\ge2D+1$. Then some $c\in\MFF_3^N$ satisfies $\sum_ic_iu_i=0$ and $\lambda(c)\not\equiv0\pmod{q_0}$. This fails for
$N=2D$ when $u_1,\dots,u_{2D}$ is a basis listed twice.
\end{lemma}

\begin{proof}
The code $\mathcal C:=\{c:\sum_ic_iu_i=0\}$ has dimension $k\ge N-D$, so $2k>N$. Take a basis $a_1,\dots,a_k$ of
$\mathcal C$ in reduced echelon form with pivots $p_1,\dots,p_k$, put $\sigma(i):=(a_1(i),\dots,a_k(i))\in\MFF_3^k$, and
let $n_\tau$ be the number of $i$ with $\sigma(i)=\tau$; so $\sigma(p_j)=e_j$ and $n_{e_j}\ge1$. The codewords are
$c_t=\sum_jt_ja_j$, $t\in\MFF_3^k$, with $c_t(i)=\langle t,\sigma(i)\rangle$. Suppose that
$\lambda(c_t)\equiv0\pmod{q_0}$ for all~$t$. Let $\omega$ be a primitive cube root of unity in an extension $K$ of
$\MFF_{q_0}$; then $\omega^2\ne1$ since $q_0\ne3$. In $K$ we have $\iota(a)=(\omega^a-\omega^{-a})/(\omega-\omega^{-1})$
for $a\in\MFF_3$, where $\iota(0)=0$, $\iota(1)=1$, $\iota(2)=-1$, and therefore
\[
  0=(\omega-\omega^{-1})\lambda(c_t)=\sum_\tau(n_\tau-n_{-\tau})\,\omega^{\langle t,\tau\rangle}\qquad(t\in\MFF_3^k).
\]
The characters $t\mapsto\omega^{\langle t,\tau\rangle}$ are pairwise distinct, hence linearly independent over~$K$, so
$n_\tau\equiv n_{-\tau}\pmod{q_0}$ for all~$\tau$. For $\tau=e_j$ this gives $n_{e_j}+n_{-e_j}\ge2$: either
$n_{-e_j}\ge1$, or $q_0\mid n_{e_j}\ge1$. The $2k$ vectors $\pm e_j$ are distinct, so $N\ge2k>N$, a contradiction. For
the basis listed twice, every solution consists of pairs $(c_{2i-1},c_{2i})\in\{(0,0),(1,2),(2,1)\}$, so $\lambda=0$.
\end{proof}

\begin{theorem}[Low-rank composite bottoms]\label{Mo:thm-lowrank}
Let $C$ be a $\Mcl{MOD}_6\circ\Mcl{MOD}_6$ circuit of size $s$ as above, with an arbitrary accepting set $A$.
\begin{enumerate}[label=\textup{(\alph*)}]
\item Let $\gcd(q,6)=1$ and $\emptyset\ne R\subsetneq\MZZ_q$, and suppose that $C$ computes $\Mcl{MOD}_q^R$ on
$\{0,1\}^n$. Put $N_2:=\lceil\lfloor n/(D_2+1)\rfloor/2\rceil$ and
$N_3:=\lfloor\lfloor(n-q+1)/(2D_3+1)\rfloor/q\rfloor$. Then $s\ge2^k$ for every integer $k\ge0$ with
$18590(k+2)+13q\le N_2$, and for every integer $k\ge0$ with $50(k+2)+5q\le N_3$.
\item There are absolute constants $c,\ell_0>0$ such that, if $C$ computes $\Mcl{AND}_n$ or $\Mcl{OR}_n$, then
$s\ge2^{c\sqrt{N}}$ with $N=\lfloor n/(D_2+1)\rfloor$, and $s\ge2^{cN'}$ with $N'=\lfloor n/(2D_3+1)\rfloor$, whenever
$N\ge\ell_0$, respectively $N'\ge\ell_0$.
\end{enumerate}
\end{theorem}

\begin{proof}
(a), first bound. Split $[n]$ into $\lfloor n/(D_2+1)\rfloor$ disjoint groups of $D_2+1$ coordinates. Each group
contains a nonempty $B$ with $\sum_{i\in B}v_i=0$. Split $B=B^+\cup B^-$ with $\delta:=|B^+|-|B^-|$ equal to $1$ if $|B|$
is odd and to $2$ if $|B|$ is even, and keep $N_2$ blocks $B_1,\dots,B_{N_2}$ with a common~$\delta$. Put $x_i:=y_k$ on
$B_k^+$, $x_i:=1-y_k$ on $B_k^-$, and $x_i:=0$ elsewhere; every point is in $\{0,1\}^n$. Then $|x|=c'+\delta|y|$ for a
constant $c'$, and $\delta$ is a unit modulo~$q$. The coefficient of $y_k$ in $\langle w_j,x\rangle$ is
$\sum_{B_k^+}w_{j,i}-\sum_{B_k^-}w_{j,i}\equiv\sum_{i\in B_k}w_{j,i}\equiv0\pmod2$, so $\langle w_j,x\rangle\bmod2$ is
constant, and by the Chinese remainder theorem $g_j$ becomes a gate $[\langle w'_j,y\rangle\bmod3\in B'_j]$. We obtain a
$\Mcl{MOD}_6\circ\Mcl{MOD}_3$ circuit with at most $s$ gates and an arbitrary accepting set that computes a nonconstant
$\Mcl{MOD}_q^{R'}$ on $N_2$ bits, and~\cite[Corollary~1.4]{Mo-Tan26} gives the bound.

(a), second bound. Choose a prime $q_0\mid q$ such that $R$ is not invariant under the shift by $q/q_0$; it exists, since
these shifts generate~$\MZZ_q$. Reserve $q-1$ coordinates, and split the others into
$\lfloor(n-q+1)/(2D_3+1)\rfloor$ groups of $2D_3+1$. Lemma~\ref{Mo:lem-signed} gives, in each group, $c$ with
$\sum_ic_iu_i=0$ and $\delta:=\lambda(c)\not\equiv0\pmod{q_0}$; keep $N_3$ groups with a common $\delta\bmod q$. Put
$x_i:=y_k$ where $c_i=1$, $x_i:=1-y_k$ where $c_i=2$, and $x_i:=0$ on the rest of group~$k$. Since $2\equiv-1$, the
coefficient of $y_k$ in $\langle w_j,x\rangle$ is congruent modulo~$3$ to $\sum_ic_iw_{j,i}=0$, so every gate becomes a
gate $[\langle w''_j,y\rangle\bmod2\in B''_j]$. Now $|x|=c'+t+\delta|y|$, where $t\le q-1$ reserved coordinates are set
to~$1$. Let $g:=\gcd(\delta,q)$; as $q_0\nmid g$, $g$ divides $q/q_0$, and if $u\mapsto R(\eta+\delta u)$ were constant
for every $\eta$, then $R$ would be invariant under the shift by $g$, hence by $q/q_0$. So for a suitable $t$ the
circuit computes a nonconstant $\Mcl{MOD}_{q'}^{R'}$ on $N_3$ bits, with $q'=q/g$ coprime to~$6$. It is a
$\Mcl{MOD}_6\circ\Mcl{MOD}_2$ circuit with at most $s$ gates and an arbitrary accepting set, and
\cite[Theorem~1.3]{Mo-Tan26}, with $p=2$, $r=3$ and $a=b=c=1$, gives $s\ge2^k$ whenever $50(k+2)+5q'\le N_3$.

(b) By $x\mapsto1-x$, which maps $\Mcl{MOD}_6$ gates to $\Mcl{MOD}_6$ gates with the same ranks, it suffices to treat
$\Mcl{AND}_n$. In the first case take in each of $N$ groups of $D_2+1$ coordinates a nonempty $B_k$ with
$\sum_{i\in B_k}v_i=0$. In the second case take in each of $N'$ groups of $2D_3+1$ coordinates a nonempty $B_k$ with
$\sum_{i\in B_k}u_i=0$, which exists because the Davenport constant of $\MZZ_3^{D_3}$ is $2D_3+1$~\cite{Mo-Ols69}. Put
$x_i:=y_k$ on $B_k$ and $x_i:=1$ elsewhere, so that $\Mcl{AND}_n(x)=\Mcl{AND}(y)$. The gates become gates
$\Mcl{MOD}_3$, respectively $\Mcl{MOD}_2$, in~$y$. In the first case Theorem~\ref{Mo:thm-and}, with $r=3$, $p=2$ and
$a=b=c=1$, so that $D=2$, gives $2^{c\sqrt N}$. In the
second case Remark~\ref{M:rem-accept} turns the circuit into a $\Mcl{MOD}_3\circ\Mcl{MOD}_2$ circuit with accepting set
$\{0\}$ and $O(s^2)$ gates, and~\cite{M-BST} gives $2^{cN'}$.
\end{proof}

\begin{corollary}\label{Mo:cor-types}
Let $q\ge5$ with $\gcd(q,6)=1$ and $\emptyset\ne R\subsetneq\MZZ_q$ be fixed. Suppose that $s_2$ bottom gates of a
$\Mcl{MOD}_6\circ\Mcl{MOD}_6$ circuit for $\Mcl{MOD}_q^R$ on $\{0,1\}^n$ depend only on $\langle w_j,x\rangle\bmod2$, $s_3$ only on $\langle w_j,x\rangle\bmod3$, and $s_6$ on
neither. Then $s\ge2^{\Omega(n/(s_2+s_6+1))}$ and $s\ge2^{\Omega(n/(s_3+s_6+1))}$, for every accepting set. In particular
$s$ is exponential if $s_2+s_6=O(1)$, at least $2^{\Omega(n^\varepsilon)}$ if $s_2+s_6\le n^{1-\varepsilon}$, and
superpolynomial if $s_2+s_6=o(n/\log n)$; the same holds with $s_3$ in place of~$s_2$.
\end{corollary}

The corollary follows from Theorem~\ref{Mo:thm-lowrank}, since $D_2\le s_2+s_6$ and $D_3\le s_3+s_6$. It says nothing
for general circuits, in which $D_2$ and $D_3$ can be as large as~$n$.

\section{Linear circuits for Kronecker powers}\label{lin:sec}

We now prove the linear-circuit lower bounds. Throughout, $N=2^k$ for Kronecker products of $k$ matrices of size $2\times2$, whose rows and columns we index by $\{0,1\}^k$.

\subsection{Kronecker products of \texorpdfstring{$2\times2$}{2x2} matrices}\label{lin:sec-kron}

For $\varphi$ in a field write $\Mphi=\left(\begin{smallmatrix}1&1\\1&\varphi\end{smallmatrix}\right)$. A $2\times2$ matrix $A=(a_{ij})$ with nonzero entries satisfies
\begin{equation}\label{lin:eq-normal}
  A=\diag(a_{00},a_{10})\,\Mphi\,\diag(1,a_{01}/a_{00}),\qquad \varphi=\frac{a_{00}a_{11}}{a_{01}a_{10}},
\end{equation}
and $\det A\ne0$ if and only if $\varphi\ne1$. As an operator on $\kk^2\otimes\kk^2$, $C_{\Mphi}=\diag(1,1,1,\varphi)$ in the basis $e_0\otimes e_0,e_0\otimes e_1,e_1\otimes e_0,e_1\otimes e_1$. The first tensor factor is the row register (legs $A\to A'$) and the second is the column register (legs $B\to B'$).

\begin{proposition}\label{lin:prop-degen}
Let $\kk$ be a field and $\varphi\in\kk\setminus\{0,1\}$. Put
\[
  T_\varphi=C_{\Mphi}\,(\Mphi\otimes M_{1/\varphi})\,C_{\Mphi}=
  \begin{pmatrix}1&1&1&\varphi\\1&\varphi^{-1}&1&1\\1&1&\varphi&\varphi^2\\\varphi&1&\varphi^2&\varphi^2\end{pmatrix},
\]
a two-phase construction with matrix $\Mphi$ at both phases. Let
\[
  \Gamma_1=\begin{pmatrix}1&\varphi\\0&-1\end{pmatrix},\quad
  \Gamma_2=\begin{pmatrix}1&1\\0&-1\end{pmatrix},\quad
  \Omega_1=\begin{pmatrix}\varphi&-1\\0&1\end{pmatrix},\quad
  \Omega_2=\begin{pmatrix}1&-1\\0&1\end{pmatrix},
\]
which are invertible, and for $t\ne0$ let $\Delta_c(t)=\diag(t^c,t^{-c})$. Then
\begin{multline*}
  \bigl(\Delta_{-2}(t)\Omega_1\otimes\Delta_{-1}(t)\Omega_2\bigr)\,T_\varphi\,\bigl(\Gamma_1\Delta_1(t)\otimes\Gamma_2\Delta_2(t)\bigr)\\
  =\begin{pmatrix}\varphi-1&0&0&0\\0&0&\varphi(\varphi-1)&0\\(1-\varphi)t^4&1-\varphi&0&0\\\varphi t^6&(\varphi-1)t^2&0&\varphi(\varphi-1)\end{pmatrix}.
\end{multline*}
At $t=0$ the right-hand side is the weighted swap $S_w\colon e_x\otimes e_y\mapsto w_{xy}\,e_y\otimes e_x$ with
\[
  (w_{00},w_{01},w_{10},w_{11})=\bigl(\varphi-1,\ 1-\varphi,\ \varphi(\varphi-1),\ \varphi(\varphi-1)\bigr),
\]
and all four weights are nonzero. Consequently, if $\kk$ is algebraically closed, $S_w$ lies in the Zariski closure of the two-phase constructions with matrix $\Mphi$ at both phases.
\end{proposition}

\begin{proof}
The displayed form of $T_\varphi$ follows by multiplying out $\Mphi\otimes M_{1/\varphi}$ and scaling its last row and last column by $\varphi$. Write $T'=(\Omega_1\otimes\Omega_2)T_\varphi(\Gamma_1\otimes\Gamma_2)$. Its entry in row $(k,l)$ and column $(i,j)$ is $(\alpha_k\otimes\beta_l)\,T_\varphi\,(\gamma_i\otimes\eta_j)$, where $\gamma_i,\eta_j$ are the columns of $\Gamma_1,\Gamma_2$ and $\alpha_k,\beta_l$ are the rows of $\Omega_1,\Omega_2$. Multiplying out gives
\[
  (\Omega_1\otimes\Omega_2)\,T_\varphi=\begin{pmatrix}\varphi-1&\varphi-1&\varphi(\varphi-1)&\varphi(\varphi-1)\\0&0&\varphi(1-\varphi)&\varphi(1-\varphi)\\1-\varphi&0&\varphi(1-\varphi)&0\\\varphi&1&\varphi^2&\varphi^2\end{pmatrix},
\]
and multiplying this on the right by $\Gamma_1\otimes\Gamma_2$ gives
\begin{multline*}
  T'=\sum_{x,y\in\{0,1\}}w_{xy}\,(e_y\otimes e_x)(e_x\otimes e_y)^{\mathsf T}+(1-\varphi)(e_1\otimes e_0)(e_0\otimes e_0)^{\mathsf T}\\
  +\varphi\,(e_1\otimes e_1)(e_0\otimes e_0)^{\mathsf T}+(\varphi-1)(e_1\otimes e_1)(e_0\otimes e_1)^{\mathsf T},
\end{multline*}
which is the matrix in the statement at $t=1$. The diagonal factors multiply the entry in row $(k,l)$ and column $(i,j)$ by $t^{\sigma(i)+2\sigma(j)-2\sigma(k)-\sigma(l)}$, where $\sigma(0)=1$ and $\sigma(1)=-1$. This exponent is $4$, $6$ and $2$ at the three entries off the positions $(k,l)=(j,i)$, and $0$ at the four positions $(k,l)=(j,i)$. This gives the displayed matrix. Its value at $t=0$ is $S_w$, by reading off the entries at $(k,l)=(y,x)$, $(i,j)=(x,y)$. The weights vanish only for $\varphi\in\{0,1\}$.

For $t\ne0$ the left-hand side is a two-phase construction with matrix $\Mphi$ at both phases: the local maps before the first phase are $\Gamma_1\Delta_1(t)\otimes\Gamma_2\Delta_2(t)$, the local map between the phases is $\Mphi\otimes M_{1/\varphi}$, and the local maps after the second phase are $\Delta_{-2}(t)\Omega_1\otimes\Delta_{-1}(t)\Omega_2$. The right-hand side is a polynomial map $\kk\to\kk^{4\times4}$ in $t$. A polynomial function on $\kk^{4\times4}$ that vanishes on all two-phase constructions vanishes at this curve for all $t\ne0$. As $\kk$ is infinite, it vanishes identically in $t$, hence at $t=0$.
\end{proof}

The computation uses only the ring $\Z[\varphi,\varphi^{-1}]$, so it holds in every characteristic. In characteristic two with $\varphi=\omega\in\F_4$ the weights are $(\omega^2,\omega^2,1,1)$.

\begin{theorem}[Maximal rectangle price]\label{lin:thm-kron}
Let $\kk$ be algebraically closed of any characteristic. Let $A_1,\dots,A_k\in\kk^{2\times2}$ have nonzero entries and nonzero determinants, and let $M=A_1\otimes\dots\otimes A_k$, $N=2^k$. Then $M$ has maximal rectangle price:
\[
  P_M(L,W)=\bigl(L+\sqrt{L^2+W^2}\bigr)\log N\qquad\text{for all }L,W\ge0.
\]
\end{theorem}

\begin{proof}
By~\eqref{lin:eq-normal}, $A_i=D_i\,M_{\varphi_i}D_i'$ with invertible diagonal $D_i,D_i'$ and $\varphi_i\notin\{0,1\}$. Then $C_{A_i}$ and $C_{M_{\varphi_i}}$ are restrictions of each other by diagonal maps at $A$ and $B$, so they have the same price at every placement. Fix $i$. By Proposition~\ref{lin:prop-degen} the one-element family $\mathcal A=\{M_{\varphi_i}\}$ satisfies the hypothesis of Theorem~\ref{lin:bb-swap} with $N=2$ and $m=1$. On the rectangle this gives $P_{A_i}(L,W)\ge L+\sqrt{L^2+W^2}$, and Theorem~\ref{lin:bb-rect} gives the reverse inequality. Since $C_M=C_{A_1}\otimes\dots\otimes C_{A_k}$ after grouping legs, and prices add under tensor products by Theorem~\ref{lin:bb-plane}(1), $P_M(L,W)=\sum_iP_{A_i}(L,W)=k\bigl(L+\sqrt{L^2+W^2}\bigr)$.
\end{proof}

In particular $(c^{\ip xy})_{x,y\in\{0,1\}^k}=M_c^{\otimes k}$ has maximal rectangle price for every $c\in\kk\setminus\{0,1\}$. For $c=-1$ this is the character table of $(\Z/2)^k$, already covered by Theorem~\ref{lin:bb-rect}.

The hypotheses of Theorem~\ref{lin:thm-kron} cannot be weakened within this method. For an operator $T$ on $\kk^N\otimes\kk^N$ let $\OSR(T)$ be its operator Schmidt rank, the least $r$ with $T=\sum_{j\le r}X_j\otimes Y_j$. It equals the rank of the realigned matrix $R(T)$ with entries $R(T)_{(a',a),(b',b)}=T_{(a',b'),(a,b)}$, so the condition $\OSR(T)\le r$ is Zariski closed. Moreover $\OSR(ST)\le\OSR(S)\OSR(T)$ and $\OSR(U\otimes V)=1$.

\begin{proposition}\label{lin:prop-sharp}
Let $\kk$ be algebraically closed, $N\ge2$, and $M\in\kk^{N\times N}$. If $M$ has a zero entry or $\det M=0$, then no weighted swap lies in the Zariski closure of the two-phase constructions whose first matrix is $M$ and whose second matrix is arbitrary.
\end{proposition}

\begin{proof}
If $M_{xy}=0$ for some $x,y$, then $C_M=\diag(M_{xy})$ is singular, and so is every two-phase construction through $C_M$. Singular operators form a Zariski-closed set, and a weighted swap is invertible.

Suppose $\rank M=\rho<N$. Write $C_M=\sum_xE_{xx}\otimes\diag(M_{x,\cdot})$ with $E_{xx}=e_xe_x^{\mathsf T}$. The $E_{xx}$ are linearly independent, so $\OSR(C_M)=\dim\operatorname{span}\{\diag(M_{x,\cdot})\}=\rho$. Every $C_D$ has $\OSR(C_D)\le N$, so every two-phase construction has $\OSR\le\rho N<N^2$, and so does every point of the Zariski closure. A weighted swap $S_w=\sum_{x,y}w_{xy}E_{yx}\otimes E_{xy}$ has realigned matrix $R(S_w)_{(a',a),(b',b)}=w_{ab}[a'=b][b'=a]$, a permutation matrix with nonzero weights. Hence $\OSR(S_w)=N^2$.
\end{proof}

For a $2\times2$ matrix with cross-ratio $\varphi=a_{00}a_{11}/(a_{01}a_{10})$, Theorem~\ref{lin:thm-kron} and Proposition~\ref{lin:prop-sharp} together show that the swap method applies exactly when all entries are nonzero and $\varphi\ne1$. The disjointness matrix $R_1=\left(\begin{smallmatrix}1&1\\1&0\end{smallmatrix}\right)$ is the natural excluded case. Section~\ref{lin:sec-disj} treats it by a different route.

\subsection{Depth two}\label{lin:sec-depth2}

\begin{lemma}\label{lin:lem-pricing}
Let $\kk$ be algebraically closed, $0<\lambda\le1$, $\vartheta=\lambda/(1+\lambda)$, and let $S$ be the rectangle of height $\lambda$ and width $1$, with $\Phi=\Phi_S$ as in Theorem~\ref{lin:bb-plane}. For every $M\in\kk^{N\times N}$ and every depth-two decomposition $D$ of $M$ over $\kk$,
\[
  \Phi(C_M)\le\cost_\vartheta(D)=\sum_i(\nnz U_i\cdot\nnz V_i)^{\vartheta}+\nnz Z.
\]
\end{lemma}

\begin{proof}
By linearity of $M\mapsto C_M$,
\[
  C_M=\sum_iC_{U_iV_i^{\mathsf T}}+\sum_{(x,y)\in\supp Z}Z_{xy}\,C_{e_xe_y^{\mathsf T}},
\]
and~\eqref{lin:eq-subadd} bounds $\Phi(C_M)$ by the sum of the values of the terms. The tensor $C_{e_xe_y^{\mathsf T}}=e_x\otimes e_y\otimes e_x\otimes e_y$ is a nonzero tensor product of vectors, so its value is $1$.

Fix $i$ with $U_i\ne0\ne V_i$ and put $o=\nnz U_i$ and $\iota=\nnz V_i$. After grouping legs,
\[
  C_{U_iV_i^{\mathsf T}}=\Bigl(\sum_xU_{i,x}\,e_x\otimes e_x\Bigr)\otimes\Bigl(\sum_yV_{i,y}\,e_y\otimes e_y\Bigr),
\]
where the first factor has legs at $A,A'$ and the second has legs at $B,B'$. The first factor is the image of an $o$-wire between $A$ and $A'$ under a local map at $A$ that sends the $j$th basis vector to $U_{i,x_j}e_{x_j}$ and a local map at $A'$ that sends it to $e_{x_j}$, where $x_1,\dots,x_o$ list $\supp U_i$. The $o$-wire has price $\lambda\log o$ by Theorem~\ref{lin:bb-plane}(2), hence value $o^{\lambda/\delta(S)}=o^{\vartheta}$. Likewise the second factor is a restriction of an $\iota$-wire between $B$ and $B'$, of value $\iota^{\vartheta}$. Multiplicativity and monotonicity give $\Phi(C_{U_iV_i^{\mathsf T}})\le(o\iota)^{\vartheta}$. Terms with $U_i=0$ or $V_i=0$ vanish.
\end{proof}

\begin{theorem}[Depth two]\label{lin:thm-main}
Let $K$ be a field and let $M\in K^{N\times N}$ have maximal rectangle price over $\kk=\bar K$. Then every depth-two decomposition $D$ of $M$ over $K$ satisfies
\[
  \cost(D)=\sum_i\sqrt{\nnz U_i\cdot\nnz V_i}+\nnz Z\ \ge\ N^{(1+\sqrt2)/2}.
\]
Hence $\size(D)\ge N^{(1+\sqrt2)/2}$, and $\Size(M)\ge2N^{(1+\sqrt2)/2}$ in the convention of~\cite{thr-AL}. The hypothesis holds for:
\begin{enumerate}[label=(\alph*)]
\item the character table of a finite abelian group $G$ of order $N$, if $N\in K^\times$ and $K$ contains all character values of $G$;
\item every Kronecker product $A_1\otimes\dots\otimes A_k$ of $2\times2$ matrices over $K$ with nonzero entries and nonzero determinants.
\end{enumerate}
In particular it holds for $H_k$ over every field of characteristic other than two.
\end{theorem}

\begin{proof}
A decomposition over $K$ is one over $\kk$. Apply Lemma~\ref{lin:lem-pricing} with $\lambda=1$ and use~\eqref{lin:eq-Phi}: $\Phi_S(C_M)=N^{e(1)}=N^{(1+\sqrt2)/2}$. The bounds on $\size(D)$ and $\Size(M)$ follow from Definition~\ref{lin:def-depth2}. Case~(a) is Theorem~\ref{lin:bb-rect}, and case~(b) is Theorem~\ref{lin:thm-kron}.
\end{proof}

Over $\F_2$ no $2\times2$ matrix has nonzero entries and nonzero determinant, and the character table of $(\Z/2)^k$ collapses to the all-ones matrix. Explicit $0/1$ matrices over $\F_2$ are obtained through $\F_4=\{0,1,\omega,\omega^2\}$. Let $Q=\left(\begin{smallmatrix}0&1\\1&1\end{smallmatrix}\right)$ over $\F_2$, so $Q^3=I$. Define the $0/1$ matrices
\begin{align*}
  B'_k[(x,i),(y,j)]&=\bigl(Q^{\ip xy}\bigr)_{ij}&&(x,y\in\{0,1\}^k),\\
  B_k[(g,i),(h,j)]&=\bigl(Q^{\ip gh\bmod3}\bigr)_{ij}&&(g,h\in(\Z/3)^k),
\end{align*}
with $i,j\in\{0,1\}$. They have orders $2^{k+1}$ and $2\cdot3^k$.

\begin{corollary}\label{lin:cor-F2}
Every depth-two decomposition of $B'_k$ over $\F_2$ has cost at least $2^{k(1+\sqrt2)/2}$, and every depth-two decomposition of $B_k$ over $\F_2$ has cost at least $3^{k(1+\sqrt2)/2}$.
\end{corollary}

\begin{proof}
Work over $\kk=\bar\F_2\supset\F_4$. Apply the covector $(\omega^2,1)$ to the $i$-index at $A$, $(1,1)$ at $A'$, $(1,0)$ to the $j$-index at $B$, and $(1,1)$ at $B'$. Since the label $i$ appears at both $A$ and $A'$, and $j$ at both $B$ and $B'$, the image of $C_{B'_k}$ is $\sum_{x,y}c_{\ip xy}\,e_x\otimes e_y\otimes e_x\otimes e_y$ with $c_e=(\omega^2,1)\,Q^e\,(1,0)^{\mathsf T}$. The vectors $Q^e(1,0)^{\mathsf T}$ for $e=0,1,2$ are $(1,0),(0,1),(1,1)$, so $c_e=\omega^2,1,\omega$, that is, $c_e=\omega^{2+e}$. The image is therefore $\omega^2C_{W}$ with $W=(\omega^{\ip xy})=M_\omega^{\otimes k}$. Restriction does not increase $\Phi$, so $\Phi(C_{B'_k})\ge\Phi(C_W)=2^{k(1+\sqrt2)/2}$ by Theorem~\ref{lin:thm-kron} and~\eqref{lin:eq-Phi}. Lemma~\ref{lin:lem-pricing} applies to decompositions over $\F_2\subset\kk$. For $B_k$ the same covectors give $\omega^2$ times the character table $(\omega^{\ip gh})$ of $(\Z/3)^k$, and Theorem~\ref{lin:bb-rect} applies since $3^k$ is invertible in $\F_4$.
\end{proof}

\begin{remark}\label{lin:rem-batch}
If $M=M_1\oplus\dots\oplus M_J$ is block diagonal, then $C_M$ is the direct sum of the $C_{M_j}$, with separate blocks at every site, and $\Phi$ is additive. If each $M_j$ has maximal rectangle price and order $N$, every depth-two decomposition of $M$ has cost at least $JN^{(1+\sqrt2)/2}$, even when middle gates mix the blocks.
\end{remark}

\begin{remark}\label{lin:rem-volume}
For decompositions without $Z$, $\cost(D)$ is the volume $\sum_i\nnz(U_i)^{1/2}\nnz(V_i)^{1/2}$ that Alman and Li use at $\alpha=1/2$~\cite[Section~4]{thr-AL}. Over a field of characteristic other than two, Theorem~\ref{lin:thm-main} gives $\sigma_{1/2}(H)\ge2^{(1+\sqrt2)/2}$, hence $\sigma(H)\ge2^{1.2071}$ by~\cite[Lemma~4.4]{thr-AL}, to be compared with the upper bound for $H_k$ in Table~\ref{tab:bounds}. The rebalancing constructions of~\cite{lin-JS13,lin-AGP23} start from a decomposition of a fixed power $A^{\otimes k_0}$ and, under an imbalance condition, achieve size $(\sum_i\sqrt{\nnz U_i\nnz V_i})^{k/k_0+o(k)}$. In general the achievable exponent is $\sup_\alpha$ of the asymptotic $\alpha$-volumes~\cite[Theorem~4.1]{thr-AL}, which is at least the value at $\alpha=1/2$. By Theorem~\ref{lin:thm-main} neither drops below $(1+\sqrt2)/2$ for the matrices covered there.
\end{remark}

\begin{remark}\label{lin:rem-known}
Let $\Phi$ be any spectral point on the four sites, and put $\Phi(\text{$q$-wire between }A,A')=q^a$ and $\Phi(\text{$q$-wire between }B,B')=q^b$. The proof of Lemma~\ref{lin:lem-pricing} gives $\sum_i(\nnz U_i)^a(\nnz V_i)^b+\nnz Z\ge\Phi(C_M)$, which yields a superlinear bound only if $\Phi(C_M)>N^{\max(1,a+b)}$. Flattening ranks, Strassen's support functionals and the quantum functionals of~\cite{lin-CVZ} never achieve this. Each of them is monotone and submultiplicative and is bounded by $\prod_jr_j^{\theta_j}$. Here $r_j$ is the local rank (the rank of the flattening of part $j$ against the rest) at part $j$ of a grouping of the sites, and $\sum_j\theta_j=1$. A wire crossing parts $j\ne j'$ has value $q^{\theta_j+\theta_{j'}}$. For $C_M$, a part holding only row copies, only column copies, or three of the four sites has local rank at most $N$, and every part has local rank at most $N^2$. On two parts both local ranks equal the flattening rank. It is $|\supp M|\le N^2$ for the cuts $\{A,B\}|\{A',B'\}$ and $\{A,B'\}|\{A',B\}$, where $a=b=1$, it is $\rank M\le N$ for the cut $\{A,A'\}|\{B,B'\}$, where $a=b=0$, and it is at most $N$ when one site is cut from the other three, where $a+b=1$. On three or four parts at most one part holds two sites. If that part holds a row copy and a column copy, then $\Phi(C_M)\le N^{1+\theta}$ with $\theta$ the weight of that part, while $a+b=1+\theta$. Otherwise $\Phi(C_M)\le N$, while $a+b\le1$. We do not know whether the edge functionals of Alman, Li and Pratt~\cite{lin-ALP26} behave in the same way. The Euclidean point has $a=b=1/2$ on the unit square and $\Phi(C_{H_1})=2^{(1+\sqrt2)/2}>2$.
\end{remark}

\subsection{Constant depth}\label{lin:sec-depthd}

\begin{theorem}[Depth $d$]\label{lin:thm-depthd}
Let $d\ge2$, let $K$ be a field, and let $M\in K^{N\times N}$ have maximal rectangle price over $\bar K$. Every layered depth-$d$ circuit over $K$ computing $M$ with $s'$ wires satisfies
\[
  2s'\,(\log s'+1)^{2d-2}\ \ge\ N^{E_d},\qquad E_d=\frac{1+\sqrt{(d-1)^2+1}}{d}.
\]
Consequently every depth-$d$ circuit with $s$ wires satisfies $2ds\,(\log(ds)+1)^{2d-2}\ge N^{E_d}$.
\end{theorem}

The second statement follows from the first and Lemma~\ref{lin:lem-layer}. The bound is superlinear as long as $d^3\le c\log N/\log\log N$ for a small absolute $c>0$, since $E_d-1\ge1/(2d^2)$ and the logarithmic factor is $N^{O(d\log\log N/\log N)}$. For comparison, Table~\ref{tab:bounds} lists the known upper bounds in depth $d$.

\begin{proof}
Put $\lambda=1/(d-1)$ and $\vartheta=\lambda/(1+\lambda)=1/d$, and let $S$ be the rectangle of height $\lambda$ and width $1$. By~\eqref{lin:eq-Phi}, $\Phi_S(C_M)=N^{e(\lambda)}=N^{E_d}$.

Every middle node $w$ on an input--output path has $1\le\deg^-(w),\deg^+(w)\le s'$, and only such nodes occur below. Give $w$ the \emph{class} $c(w)=(\lfloor\log\deg^-(w)\rfloor,\lfloor\log\deg^+(w)\rfloor)$. The \emph{profile} of a path $x=v_0,v_1,\dots,v_d=y$ is the sequence $(c(v_1),\dots,c(v_{d-1}))$. There are at most $(\log s'+1)^{2(d-1)}$ profiles, and they partition the paths. Write $M=\sum_pM_p$, where $M_p$ collects the paths of profile $p$.

Fix a profile $p=((a_1,b_1),\dots,(a_{d-1},b_{d-1}))$. Let $D^*=\max_j\max(2^{a_j+1},2^{b_j+1})$ and let $m^*$ be a layer where the maximum is attained. Every node $v$ in layer $j$ on a path of profile $p$ has $\deg^-(v)<2^{a_j+1}\le D^*$ and $\deg^+(v)<2^{b_j+1}\le D^*$. Grouping the paths of profile $p$ by their node $w$ in layer $m^*$ gives
\[
  M_p=\sum_{w}\beta_w\gamma_w^{\mathsf T}.
\]
Here $\gamma_w(x)$ sums the weights of the partial paths from $x$ to $w$ whose nodes in layers $1,\dots,m^*$ have the classes prescribed by $p$, and $\beta_w(y)$ sums the weights of the partial paths from $w$ to $y$ whose nodes in layers $m^*,\dots,d-1$ have the prescribed classes. Tracing a partial path backwards from $w$ to the inputs takes $m^*$ steps, and each step chooses among fewer than $D^*$ in-neighbours. Hence $\nnz\gamma_w\le(D^*)^{m^*}$, and likewise $\nnz\beta_w\le(D^*)^{d-m^*}$. Every $w$ that occurs has class $(a_{m^*},b_{m^*})$, so its in-degree or its out-degree is at least $D^*/2$. As in-degrees and out-degrees each sum to at most $s'$, at most $2s'/D^*$ nodes $w$ occur. Lemma~\ref{lin:lem-pricing} with $Z=0$ gives
\[
  \Phi_S(C_{M_p})\le\sum_w(\nnz\beta_w\cdot\nnz\gamma_w)^{1/d}\le\frac{2s'}{D^*}\bigl((D^*)^d\bigr)^{1/d}=2s'.
\]
Summing over profiles with~\eqref{lin:eq-subadd} gives $N^{E_d}=\Phi_S(C_M)\le2s'(\log s'+1)^{2d-2}$.
\end{proof}

For example $E_3=(1+\sqrt5)/3=1.0786\ldots$ and $E_4=(1+\sqrt{10})/4=1.0405\ldots$, and $E_d-1=1/(2d(d-1))+O(d^{-3})$. The flat rectangle is needed: on the unit square, where $\vartheta=1/2$, the same argument bounds a profile only by $2s'(D^*)^{d/2-1}$, which is useless for $d\ge3$. The choice $\lambda=1/(d-1)$ makes every profile cost at most $2s'$, whatever its degree sequence.

Theorem~\ref{lin:thm-depthd} applies to the matrices of Theorem~\ref{lin:thm-main}, to $B'_k$ and $B_k$ over $\F_2$ with $N=2^k$ and $N=3^k$ by the restriction in the proof of Corollary~\ref{lin:cor-F2}, and to batches as in Remark~\ref{lin:rem-batch}.

\subsection{Disjointness, zeta and M\"obius}\label{lin:sec-disj}

Let $R_1=\left(\begin{smallmatrix}1&1\\1&0\end{smallmatrix}\right)$ and $Z_1=\left(\begin{smallmatrix}1&0\\1&1\end{smallmatrix}\right)$. Then $R_k=R_1^{\otimes k}$ is the disjointness matrix, $R_k(x,y)=[x\wedge y=0]$, and $Z_k=Z_1^{\otimes k}$ is the zeta (Sierpi\'nski) matrix of the subset lattice, $Z_k(x,z)=[z\subseteq x]$. Its inverse $Z_k^{-1}=\left(\begin{smallmatrix}1&0\\-1&1\end{smallmatrix}\right)^{\otimes k}$ is the M\"obius matrix. Let $P$ be the permutation matrix of $x\mapsto\bar x$ (complement). Then $Z_k=PR_k$, since $[z\subseteq x]=[\bar x\wedge z=0]$.

\begin{lemma}\label{lin:lem-factor}
For $\varphi\notin\{0,1\}$,
\[
  \Mphi=L_\varphi R_1,\qquad L_\varphi=\begin{pmatrix}1&0\\\varphi&1-\varphi\end{pmatrix}=\diag(1,\varphi)\,Z_1\,\diag\bigl(1,(1-\varphi)/\varphi\bigr).
\]
Hence $\Mphi^{\otimes k}=D_1\,P\,R_k\,D_2\,R_k$ with $D_1=\diag(1,\varphi)^{\otimes k}$ and $D_2=\diag(1,(1-\varphi)/\varphi)^{\otimes k}$, both invertible.
\end{lemma}

\begin{proof}
Multiply out, then take Kronecker powers with the mixed-product rule and use $Z_k=PR_k$.
\end{proof}

For $\varphi=-1$ this writes the Walsh--Hadamard matrix as a M\"obius-type matrix times a diagonal matrix times the disjointness matrix. This is a case of~\cite[Corollary~5.3]{thr-AL}, where such factorizations of the matrices $M_f[x,y]=f(x\vee y)$ give upper bounds; here the same factorization gives a lower bound.

\begin{theorem}[Disjointness, zeta and M\"obius at every constant depth]\label{lin:thm-disj}
Let $K$ be any field and let $M_k$ be one of $R_k$, $Z_k$, $Z_k^{-1}$, or a Kronecker product of $k$ matrices of size $2\times2$ over $K$, each of rank two with exactly one zero entry. Let $N=2^k$.
\begin{enumerate}[label=(\alph*)]
\item Every layered depth-$d$ circuit over $K$ for $M_k$ with $s'$ wires satisfies $4s'(\log(2s')+1)^{4d-2}\ge N^{E_{2d}}$. For a depth-$d$ circuit with $s$ wires this holds with $s'=ds$.
\item Every depth-two decomposition $D$ of $M_k$ over $K$ satisfies
\[
  8\size(D)\,\bigl(\log(4\size(D))+1\bigr)^6\ \ge\ N^{E_4}=N^{(1+\sqrt{10})/4}.
\]
In particular $\size(D)\ge N^{1.0405-o(1)}$.
\end{enumerate}
\end{theorem}

\begin{proof}
First we reduce to $R_k$. A circuit for $Z_k=PR_k$ becomes a circuit for $R_k$ by relabelling outputs. A circuit for $Z_k^{-1}=\Delta Z_k\Delta$, with $\Delta=\diag((-1)^{|x|})$, becomes one for $Z_k$ by scaling the coefficients of the wires that leave the inputs and of the wires that enter the outputs. A $2\times2$ matrix of rank two with exactly one zero entry has the form $\Pi D\,R_1D'\Pi'$ with permutation matrices $\Pi,\Pi'$ and invertible diagonal $D,D'$, so a Kronecker product of such matrices has the form $\Pi DR_kD'\Pi'$. None of these steps changes the number of wires, the depth, or the layering.

Let $\kk=\bar K$, and let $\varphi=-1$ if $\operatorname{char}K\ne2$ and $\varphi=\omega\in\F_4$ if $\operatorname{char}K=2$. Take a layered depth-$d$ circuit $\Gamma$ for $R_k$ over $K$ with $s'$ wires, and let $\Gamma'$ be a second copy whose outputs are relabelled by $P$. Identify the outputs of $\Gamma$ with the inputs of $\Gamma'$. Multiply the coefficient of every wire leaving input $z$ of $\Gamma'$ by $(D_2)_{zz}$, and the coefficient of every wire entering output $y$ by $(D_1)_{yy}$. By Lemma~\ref{lin:lem-factor} the result is a layered depth-$2d$ circuit over $\kk$ for $\Mphi^{\otimes k}$ with $2s'$ wires. This matrix has maximal rectangle price by Theorem~\ref{lin:thm-kron}, so Theorem~\ref{lin:thm-depthd} in depth $2d$ gives~(a). For~(b), Lemma~\ref{lin:lem-layer} turns $D$ into a layered depth-two circuit with $s'\le2\size(D)$ wires, and~(a) with $d=2$ gives $4s'(\log(2s')+1)^6\ge N^{E_4}$.
\end{proof}

Theorem~\ref{lin:thm-disj} applies to arbitrary linear circuits, whereas the stronger bound for $R_k$ in Table~\ref{tab:bounds} holds only for depth-two circuits without cancellation, which cover or partition the ones of $R_k$ (see~\cite[Section~5]{thr-AL}).

Table~\ref{tab:bounds} lists the known upper bounds for $R_k$. By~\cite[Corollary~5.3]{thr-AL}, whose proof uses the same factorization as Lemma~\ref{lin:lem-factor}, $\Mphi^{\otimes k}$ (a permuted matrix $f(x\vee y)$) has depth-$2d$ circuits of size $O(N^{1+0.498848/d})$ for even $d$.

\begin{theorem}[Depth-two dichotomy for $2\times2$ Kronecker powers]\label{lin:thm-dichotomy}
Let $A\in K^{2\times2}$ and $N=2^k$.
\begin{enumerate}[label=(\alph*)]
\item If $\rank A\le1$, or $A$ is monomial, then $A^{\otimes k}$ has a depth-two decomposition of size at most $2N$.
\item If $A$ has rank two and no zero entry, every depth-two decomposition of $A^{\otimes k}$ has cost at least $N^{(1+\sqrt2)/2}$.
\item If $A$ has rank two and exactly one zero entry, every depth-two decomposition of $A^{\otimes k}$ has size at least $N^{1.0405-o(1)}$.
\end{enumerate}
These cases are exhaustive. Thus depth-two circuits for $A^{\otimes k}$ need $N^{1+\Omega(1)}$ wires if and only if $A$ has rank two and is not monomial.
\end{theorem}

\begin{proof}
In case~(a), $A^{\otimes k}$ is either $uv^{\mathsf T}$, with one middle gate and at most $2N$ wires, or a scaled permutation matrix, with $N$ direct wires. Cases~(b) and~(c) are Theorems~\ref{lin:thm-main} and~\ref{lin:thm-disj}. A rank-two matrix with two zero entries has them in a permutation pattern and is monomial, and a matrix with three or four zero entries has rank at most one.
\end{proof}

All matrices in Theorem~\ref{lin:thm-dichotomy} have depth-two circuits of size $O(N^{3/2})$ by Yates's algorithm (Table~\ref{tab:bounds}). In case~(c) the better upper bounds for $R_k$ in Table~\ref{tab:bounds} apply, through the reduction to $R_k$ at the start of the proof of Theorem~\ref{lin:thm-disj}, and for $A=H_1$ in case~(b) so does the bound for $H_k$ listed there.

\section{Linear and Boolean circuits of unbounded depth}\label{unb:sec}

We now drop the restriction on the depth. The lower bounds in this section follow the proof of the robust Fourier lower bound~\cite[Theorem~1.2]{OAI:The-logarithmic-exponent-of-finite-Fourier-transforms-November-24-2026}, with the steps that are specific to character tables replaced, the main one by an argument based on Theorem~\ref{lin:thm-kron}. The upper bounds come from the Fourier upper bound of~\cite{OAI:The-logarithmic-exponent-of-finite-Fourier-transforms-November-24-2026}.

\subsection{Binary linear circuits and the list test}\label{unb:sec-model}

We use the circuit model of~\cite{OAI:The-logarithmic-exponent-of-finite-Fourier-transforms-November-24-2026}. Let $R$ be a commutative ring. A \emph{binary linear circuit} over $R$ on inputs $x_1,\dots,x_h$ is a sequence of gates, each of which forms $au+bv$ from two inputs or earlier gates $u,v$, with $a,b\in R$. Thus every gate computes a linear form in $x$ with coefficients in $R$. Each output selects and scales a single input or gate value, or returns zero. The circuit computes $T\in R^{h'\times h}$ if its outputs are the rows of $T$. We write $C_R(T)$ for the least number of gates of such a circuit. Permuting the inputs or the outputs costs nothing, and neither does scaling them by units of $R$: a scaling of the inputs is absorbed into the coefficients of the gates and outputs that read them, and a scaling of the outputs into the readouts. In particular $C_R(T_2\Lambda T_1)\le C_R(T_1)+C_R(T_2)$ for every diagonal matrix $\Lambda$: the second circuit reads the outputs of the first, and a zero entry of $\Lambda$ replaces an input of the second circuit by $0$.

Over a field $K$ we also use the feedback systems of~\cite[Section~1.1]{OAI:The-logarithmic-exponent-of-finite-Fourier-transforms-November-24-2026}. A system with $s$ states specifies each state as a linear combination of at most two inputs or states, has a unique solution for every input, and is read out as above. We write $\mathcal C_s(h)$ for the set of $h\times h$ matrices that systems with at most $s$ states compute. An acyclic circuit with $s$ gates is such a system. The \emph{rigidity} $\mathcal R_M(r)$ of a matrix $M$ over $K$ is the least number of nonzero entries of a matrix $Z$ over $K$ with $\rank(M-Z)\le r$.

The list test of~\cite[Section~3.1]{OAI:The-logarithmic-exponent-of-finite-Fourier-transforms-November-24-2026} works over $\kk=\bar K$ on the rectangle $S$ of height $L$ and width $1$ of Section~\ref{lin:subsec-spectral}, with corners $A,A',B,B'$ and center $O$. For a matrix $U$ with columns $u_1,\dots,u_q$ its \emph{list tensor} is $D(U)=\sum_ju_j\otimes e_j\otimes e_j$. Place the vector leg at $O$ and the two label legs at $A$ and $A'$. Write $V_-(U)$ for the value of the spectral point $\Phi_{T_-}$ of Theorem~\ref{lin:bb-plane} on the triangle $T_-=\{A,A',O\}$ at $D(U)$, and put $V_-(0)=0$. Define $V_+$ in the same way on $T_+=\{B,B',O\}$. The semiperimeters of $T_\pm$ and of $S$ are
\[
  \delta=\tfrac12\bigl(L+\sqrt{1+L^2}\bigr),\qquad\Delta=1+L.
\]
For matrices of order $N=2^m$ we take $L=3/\sqrt m$ and put $p=L/\delta$. A common label of size $q$ on $T_-$, followed by a local map at $O$, supplies $D(U)$, so $V_\pm(U)\le q$.

The proof of~\cite[Theorem~1.2]{OAI:The-logarithmic-exponent-of-finite-Fourier-transforms-November-24-2026} combines three lemmas. Lemma~3.1 there bounds the list value of a projected character table from below, and, together with the symmetry $H_j^{\mathsf T}=H_j$ and the choice of full-rank rows for small orders in~\cite[Section~3.4]{OAI:The-logarithmic-exponent-of-finite-Fourier-transforms-November-24-2026}, it is the only place where the proof uses the structure of the matrix. The other two hold for arbitrary matrices. We restate them for $V=V_-$.

\begin{lemma}[{\cite[Lemma~3.2]{OAI:The-logarithmic-exponent-of-finite-Fourier-transforms-November-24-2026}}]\label{unb:bb-quotient}
Let $\mathcal A=\bigoplus_iU_i$ have $h$ rows, in blocks of sizes $n_i$. Suppose $\mathcal A$ is in the Zariski closure of sums of a matrix of rank at most $r<h$ and a matrix with at most $t$ nonzero entries. Then there are $n_i\times n_i$ matrices $Q_i$ such that
\[
  \sum_i(n_i-\rank Q_i)\le r,\qquad\sum_iV(Q_iU_i)\le h(t/h)^p.
\]
\end{lemma}

\begin{lemma}[{\cite[Lemma~3.3]{OAI:The-logarithmic-exponent-of-finite-Fourier-transforms-November-24-2026}}]\label{unb:bb-time}
Let $M\in\mathcal C_s(h)$ and $d\ge1$. Then $I_d\otimes M$ belongs to the Zariski closure of sums of a matrix of rank at most $s$ and a matrix with at most $d2^{d-1}$ nonzero entries per row.
\end{lemma}

\subsection{Nondegenerate Kronecker products}\label{unb:sec-nondeg}

The following lemma replaces~\cite[Lemma~3.1]{OAI:The-logarithmic-exponent-of-finite-Fourier-transforms-November-24-2026}. Its statement is that of~\cite[Lemma~3.1]{OAI:The-logarithmic-exponent-of-finite-Fourier-transforms-November-24-2026} with the character table replaced by a Kronecker product of matrices $\Mphi$, and its proof changes only the first step: we pair the two lists through a diagonal bilinear form instead of the standard one.

\begin{lemma}\label{unb:lem-test}
There is an absolute $N_0$ with the following property. Let $\varphi_1,\dots,\varphi_k\in\kk\setminus\{0,1\}$ and $W=M_{\varphi_1}\otimes\dots\otimes M_{\varphi_k}$, with $N=2^k\ge N_0$. Put $U=[\,I_N\ W\,]$ and $\varepsilon=2^{-100}$. Every linear map $Q$ on the vector leg of rank at least $(1-\varepsilon)N$ satisfies $V_-(QU)\ge1.8N$.
\end{lemma}

\begin{proof}
Put $m=k$, so that $L=3/\sqrt k$. Let $G=\diag(-\varphi_1,1)\otimes\dots\otimes\diag(-\varphi_k,1)$, an invertible diagonal matrix. Since $\Mphi^{\mathsf T}=\Mphi$ and
\[
  \Mphi^{\mathsf T}\diag(-\varphi,1)\,\Mphi=\diag\bigl(1-\varphi,\ \varphi^2-\varphi\bigr),
\]
the matrix $W$ is symmetric and $W^{\mathsf T}GW$ is diagonal and invertible. Hence
\[
  U^{\mathsf T}GU=\begin{pmatrix}G&GW\\WG&W^{\mathsf T}GW\end{pmatrix}.
\]

Put one copy of $D(U)$ on $T_-$ and one on $T_+$, apply $G$ to the vector leg of the second copy, and contract the two vector legs at $O$ by the standard pairing. Applying $G$ is a local map at $O$, and since $G$ is invertible, $V_+(GU)=V_+(U)$. The resulting tensor on the corners is
\[
  \sum_{j,j'}\bigl(U^{\mathsf T}GU\bigr)_{jj'}\,e_j\otimes e_{j'}\otimes e_j\otimes e_{j'}=C_{U^{\mathsf T}GU},
\]
with legs at $A,B,A',B'$ in this order. As in the proof of~\cite[Lemma~3.1]{OAI:The-logarithmic-exponent-of-finite-Fourier-transforms-November-24-2026}, the price of the contraction is at most the sum of the prices of the two triangle tensors, since prices do not change when trivial legs are inserted, they add on tensor products at a fixed placement, and they do not increase under local maps. With $H=\delta\log\Phi$ on the triangles and $H=\Delta\log\Phi_S$ on $S$ this reads
\begin{equation}\label{unb:eq-triangles}
  \bigl(V_-(U)\,V_+(U)\bigr)^{\delta/\Delta}\ \ge\ \Phi_S\bigl(C_{U^{\mathsf T}GU}\bigr).
\end{equation}

The two diagonal blocks $G$ and $W^{\mathsf T}GW$ together give $C_{\diag(G,W^{\mathsf T}GW)}$, a common label of size $2N$ on the four corners up to an invertible local diagonal map, so their value is $2N$. The two off-diagonal blocks give $C_{GW}\oplus C_{WG}$, a direct sum because at every corner they use complementary halves of the index set. Both $GW=\bigotimes_i\diag(-\varphi_i,1)M_{\varphi_i}$ and $WG$ are Kronecker products of $2\times2$ matrices with nonzero entries and nonzero determinants. By Theorem~\ref{lin:thm-kron} each of them therefore has price $(L+\sqrt{L^2+1})\log N=2\delta m$ on $S$, that is, value $2^{2\delta m/\Delta}$. Since $\Phi_S$ is additive on direct sums and subadditive~\eqref{lin:eq-subadd},
\[
  \Phi_S\bigl(C_{U^{\mathsf T}GU}\bigr)\ \ge\ 2\cdot2^{2\delta m/\Delta}-2N.
\]

From here the proof of~\cite[Lemma~3.1]{OAI:The-logarithmic-exponent-of-finite-Fourier-transforms-November-24-2026} applies verbatim. Put $a=m(2\delta-\Delta)/\Delta$, so that $2^{2\delta m/\Delta}=N2^a$. Since $V_+(U)\le2N$, \eqref{unb:eq-triangles} gives
\[
  \frac{V_-(U)}{N}\ \ge\ \frac12\bigl(2(1-2^{-a})\bigr)^{\Delta/\delta}.
\]
As $k\to\infty$ we have $\Delta/\delta\to2$ and $a\to9/2$, so the right-hand side tends to $2(1-2^{-9/2})^2>1.82$. The second part of the proof of~\cite[Lemma~3.1]{OAI:The-logarithmic-exponent-of-finite-Fourier-transforms-November-24-2026} (the supplier halfway between $O$ and the midpoint of the left side) uses only that $U$ has $2N$ columns and that $\rank Q\ge(1-\varepsilon)N$. It gives $V_-(U)\le V_-(QU)+0.01N$ for all large $N$. Together these give $V_-(QU)\ge1.8N$ for $N\ge N_0$.
\end{proof}

\begin{theorem}[Nondegenerate Kronecker products in unbounded depth]\label{unb:thm-nondeg}
There are absolute constants $c_0,\beta_0,\eta_0>0$ with the following property. Let $K$ be a field, $J,k\ge1$, $N=2^k$ and $h=JN$. Let $T=T_1\oplus\dots\oplus T_J$, where each $T_j$ is a Kronecker product of $k$ matrices of size $2\times2$ over $K$ with nonzero entries and nonzero determinant; the factors may differ within and between the blocks. If $T$ lies in the Zariski closure over $K$ of all sums $M+B+Z$ with
\[
  M\in\mathcal C_s(h),\qquad\rank B\le\beta_0h,\qquad|\supp Z|\le\eta_0h\,2^{\sqrt{\log N}/8},
\]
then $s\ge c_0h\sqrt{\log N}$. In particular $C_K(T)\ge c_0JN\sqrt{\log N}$.
\end{theorem}

\begin{proof}
By~\eqref{lin:eq-normal} each $T_j$ equals $\Lambda_jW_j\Lambda'_j$ with invertible diagonal $\Lambda_j,\Lambda'_j$ and $W_j=\bigotimes_iM_{\varphi_{j,i}}$, where $\varphi_{j,i}\in K\setminus\{0,1\}$. Multiplying the target on both sides by invertible diagonal matrices preserves all three budgets: it rescales the inputs and readouts of a system and the two corrections. So we may assume $T_j=W_j$, which is symmetric. In particular the reduction of inverse blocks to forward blocks in~\cite[Section~3.4]{OAI:The-logarithmic-exponent-of-finite-Fourier-transforms-November-24-2026} is not needed: the inverse of a Kronecker product of $2\times2$ matrices with nonzero entries and nonzero determinant is again such a product, and the diagonal normalization replaces the symmetric character coordinates.

Now follow the proof of~\cite[Theorem~1.2]{OAI:The-logarithmic-exponent-of-finite-Fourier-transforms-November-24-2026} in~\cite[Section~3.4]{OAI:The-logarithmic-exponent-of-finite-Fourier-transforms-November-24-2026}, with $W_j$ in place of the forward transforms $H_j$, with $m=k$, $d=\lceil\sqrt m/8\rceil$, $h_d=dh$, $\beta_0=\varepsilon/400$ and $\eta_0\le1$. For an actual sum, Lemma~\ref{unb:bb-time} is applied to $M$, the corrections are repeated on the $d$ time coordinates, the result is transposed, and $I_{h_d}$ is adjoined as input columns. Because $W_j^{\mathsf T}=W_j$, the list at the target is, up to permutations, the direct sum of $d$ copies of each $[\,I_N\ W_j\,]$; this is the only place in the large-order argument, besides Lemma~3.1, where~\cite{OAI:The-logarithmic-exponent-of-finite-Fourier-transforms-November-24-2026} uses a property of $H_j$, namely $H_j^{\mathsf T}=H_j$. Lemma~\ref{unb:bb-quotient} then gives one quotient per block. If $s\le\varepsilon h_d/400$, at least a fraction $199/200$ of the $Jd$ blocks keep rank at least $(1-\varepsilon)N$, and Lemma~\ref{unb:lem-test} gives each of them list value at least $1.8N$ when $N\ge N_0$. The resulting contradiction is the one in~\cite[Section~3.4]{OAI:The-logarithmic-exponent-of-finite-Fourier-transforms-November-24-2026}, and it gives $s>\varepsilon h\sqrt m/3200$ for $N\ge N_0$, uniformly in $J$ and the field.

For the finitely many orders $N<N_0$, the argument of~\cite{OAI:The-logarithmic-exponent-of-finite-Fourier-transforms-November-24-2026} needs a common set of at least $h/3$ rows that has full row rank on each of two disjoint sets of columns. Write $W_j=M_{\varphi_{j,1}}\otimes W'_j$. The rows indexed by $\{0\}\times\{0,1\}^{k-1}$, restricted to the columns $\{0\}\times\{0,1\}^{k-1}$ or to the columns $\{1\}\times\{0,1\}^{k-1}$, give the matrix $W'_j$ in both cases, because the first row of $M_{\varphi_{j,1}}$ is $(1,1)$. The matrix $W'_j$ is invertible. Taking these rows and column sets in every block gives $h/2$ rows of full row rank on each of two disjoint column sets. The rest of the argument of~\cite{OAI:The-logarithmic-exponent-of-finite-Fourier-transforms-November-24-2026} is unchanged and gives $s\ge h/12$ after $\eta_0$ is decreased once for these orders. Decreasing $c_0$ covers all orders. The last assertion is the case $B=Z=0$.
\end{proof}

For $\varphi_1=\dots=\varphi_k=-1$ and $\operatorname{char}K\ne2$, Theorem~\ref{unb:thm-nondeg} is~\cite[Theorem~1.2]{OAI:The-logarithmic-exponent-of-finite-Fourier-transforms-November-24-2026} for the Walsh--Hadamard matrix. Beyond that case, the theorem covers matrices without a group structure and the characteristic-two field $\F_4$ with $\varphi=\omega$.

\subsection{Disjointness, zeta and M\"obius over every field}\label{unb:sec-disj}

\begin{theorem}[Disjointness, zeta and M\"obius in unbounded depth]\label{unb:thm-disj}
There is an absolute $c_1>0$ such that, for every field $K$ and $N=2^k$, $C_K(M_k)\ge c_1N\sqrt{\log N}$ when $M_k$ is one of $R_k$, $Z_k$, $Z_k^{-1}$, or a Kronecker product of $k$ matrices of size $2\times2$ over $K$, each of rank two with exactly one zero entry. In particular, every XOR circuit computing the zeta (Sierpi\'nski) matrix $Z_k$ over $\F_2$ has at least $c_1N\sqrt{\log N}$ gates.
\end{theorem}

\begin{proof}
As in the proof of Theorem~\ref{lin:thm-disj}, each of these matrices is $\Pi\Lambda R_k\Lambda'\Pi'$ with permutation matrices $\Pi,\Pi'$ and invertible diagonal $\Lambda,\Lambda'$, so it suffices to treat $R_k$. Let $\kk=\bar K$, and let $\varphi=-1$ if $\operatorname{char}K\ne2$ and $\varphi=\omega\in\F_4$ if $\operatorname{char}K=2$. A circuit over $K$ is a circuit over $\kk$. By Lemma~\ref{lin:lem-factor}, $\Mphi^{\otimes k}=\Lambda_1PR_k\Lambda_2R_k$, so $C_\kk(\Mphi^{\otimes k})\le2C_K(R_k)$. Theorem~\ref{unb:thm-nondeg} with $J=1$ gives $C_\kk(\Mphi^{\otimes k})\ge c_0N\sqrt{\log N}$, so $c_1=c_0/2$ works. When $\varphi=-1$ one can use~\cite[Theorem~1.1]{OAI:The-logarithmic-exponent-of-finite-Fourier-transforms-November-24-2026} for the Walsh--Hadamard matrix instead.
\end{proof}

Zhao~\cite[Proposition~5.2]{unb-Zha26} proved the bound of Theorem~\ref{unb:thm-disj} for $Z_k$, which gives the other cases in the same way, from~\cite[Theorem~1.1]{OAI:The-logarithmic-exponent-of-finite-Fourier-transforms-November-24-2026}; in characteristic two Zhao passes through the Fourier transform of $(\Z/3)^n$, whereas our proof uses Theorem~\ref{unb:thm-nondeg} for $M_\omega^{\otimes k}$. Yates's algorithm computes all these matrices with at most $N\log N$ gates. Theorem~\ref{unb:thm-upper} below gives $N(\log N)^{1/2+o(1)}$.

\begin{remark}[Bounded coefficients]\label{unb:rem-bc}
A bound of the same order, which does not use the planar spectral point, holds over $\R$ and $\C$ for circuits whose scalars, in gates and readouts, have modulus at most~$1$: every such circuit for $Z_k$, $Z_k^{-1}$, $Z_k^{\mathsf T}$ or $R_k$ has at least
\[
  \log\varphi\cdot k\tbinom{k-1}{\lfloor(k-1)/2\rfloor}-\tfrac N2\ \ge\ 0.245\,N\sqrt{\log N}-\tfrac N2
\]
gates, where $\varphi=(1+\sqrt5)/2$; the first term is $(0.2769\ldots+o(1))N\sqrt{\log N}$. Indeed, a gate $au+bv$ with $|a|,|b|\le1$ at most doubles the largest volume of $r$ computed forms, so the proof of~\cite[Proposition~3.1]{unb-BL04}, which extends the determinant bound of~\cite{unb-Mor73}, gives $s\ge\sum_{i\le r}\log\sigma_i(A)-N/2$ for every circuit with $s$ gates computing $A\in\C^{N\times N}$ and every $r$. The singular values of $Z_1$ are $\varphi^{\pm1}$, so those of $Z_k$, and of $Z_k^{-1}$, $Z_k^{\mathsf T}$ and $R_k=PZ_k$, are $\varphi^{k-2j}$ with multiplicity $\binom kj$. Take $r=\#\{i:\sigma_i\ge1\}$ and use $\sum_{j<k/2}\binom kj(k-2j)=k\binom{k-1}{\lfloor(k-1)/2\rfloor}\ge2^{k-1}\sqrt{k/2}$. Another fixed bound on the scalars changes only the constants. Such determinant arguments give no more for these matrices, since every square submatrix has $|\det|\le\prod_{\sigma_i>1}\sigma_i$, whereas Yates's algorithm uses $\frac12N\log N$ gates with coefficients~$\pm1$. Theorem~\ref{unb:thm-disj} needs no bound on the scalars and holds over every field, including~$\F_2$.
\end{remark}

\begin{theorem}[Dichotomy for $2\times2$ Kronecker powers]\label{unb:thm-dich}
Let $K$ be a field, $A\in K^{2\times2}$ and $N=2^k$.
\begin{enumerate}[label=(\alph*)]
\item If $\rank A\le1$ or $A$ is monomial, then $C_K(A^{\otimes k})\le N$.
\item If $A$ has rank two and is not monomial, then $c_1N\sqrt{\log N}\le C_K(A^{\otimes k})\le N\log N$.
\end{enumerate}
\end{theorem}

\begin{proof}
(a) If $A$ is monomial, $A^{\otimes k}$ is a scaled permutation matrix and needs no gates. If $\rank A=1$, then $A^{\otimes k}=uv^{\mathsf T}$, and $N-1$ gates compute $v^{\mathsf T}x$, which every output scales. (b) A rank-two matrix with two zero entries is monomial, so $A$ has at most one zero entry. With no zero entry, Theorem~\ref{unb:thm-nondeg} applies, and $c_0\ge c_1$. With one zero entry, Theorem~\ref{unb:thm-disj} applies. For the upper bound, apply $A$ along one coordinate at a time, with two gates for each of the $N/2$ pairs of coordinates.
\end{proof}

Over $\F_2$ the rank-two nonmonomial $2\times2$ matrices are $R_1$ up to row and column permutations. So the XOR complexity of $A^{\otimes k}$ is superlinear exactly when $A^{\otimes k}$ is the disjointness matrix up to permutations, and it is linear otherwise.

The $\F_2$ matrices $B_k$ and $B'_k$ of Section~\ref{lin:sec-depth2} are reached through $\F_4$. The matrix $Q=\left(\begin{smallmatrix}0&1\\1&1\end{smallmatrix}\right)$ satisfies $Q=\Sigma\,\diag(\omega,\omega^2)\,\Sigma^{-1}$ over $\F_4$ with $\Sigma=\left(\begin{smallmatrix}1&1\\\omega&\omega^2\end{smallmatrix}\right)$. Hence $Q^e=\Sigma\diag(\omega^e,\omega^{2e})\Sigma^{-1}$, and after reordering the coordinates $(x,i)\mapsto(i,x)$,
\begin{equation}\label{unb:eq-descent}
  (I\otimes\Sigma^{-1})\,B'_k\,(I\otimes\Sigma)\cong W\oplus W^{(2)},\qquad(I\otimes\Sigma^{-1})\,B_k\,(I\otimes\Sigma)\cong\mathcal F_k\oplus\mathcal F_k^{-1}.
\end{equation}
Here $W=(\omega^{\ip xy})=M_\omega^{\otimes k}$ and $W^{(2)}=(\omega^{2\ip xy})=M_{\omega^2}^{\otimes k}$. The matrix $\mathcal F_k=(\omega^{\ip gh})$ is the character table of $(\Z/3)^k$ over $\F_4$, and the second block for $B_k$ is $(\omega^{2\ip gh})=(\omega^{-\ip gh})$, which is $\mathcal F_k$ with its columns permuted by $h\mapsto-h$ and equals $\mathcal F_k^{-1}$ because $3^k=1$ in $\F_4$. Each of the two conjugations in~\eqref{unb:eq-descent} costs at most $n$ gates, one per output of a $2\times2$ block, where $n$ is the order of $B'_k$ or $B_k$.

Conversely, an $\F_4$-circuit computing a matrix with entries in $\F_2$ gives an XOR circuit. Write each element of $\F_4$ as $u_0+u_1\omega$ with $u_0,u_1\in\F_2$. Multiplication by a fixed element of $\F_4$ is $\F_2$-linear on $(u_0,u_1)$ and costs at most one XOR gate, and an addition costs two. So a gate $au+bv$ costs at most four XOR gates, and an output scaling at most one. On inputs with zero $\omega$-part the outputs have zero $\omega$-part, so
\begin{equation}\label{unb:eq-F4F2}
  C_{\F_2}(T)\le4C_{\F_4}(T)+h'\qquad\text{for every }T\in\F_2^{h'\times h}.
\end{equation}

\begin{corollary}\label{unb:cor-Bk}
Let $k\ge1$ and $n=2\cdot3^k$.
\begin{enumerate}[label=(\alph*)]
\item For every $\alpha>1/2$ there is $C_\alpha$ with $C_{\F_2}(B_k)\le C_\alpha\,n(\log n)^\alpha$.
\item There is an absolute $c_2>0$ with $C_{\F_2}(B_k)\ge c_2\,n\sqrt{\log n}$.
\end{enumerate}
\end{corollary}

\begin{proof}
(b) An XOR circuit for $B_k$ is a circuit over $\F_4$, so~\eqref{unb:eq-descent} gives $C_{\F_4}(\mathcal F_k\oplus\mathcal F_k^{-1})\le C_{\F_2}(B_k)+2n$. Here $3^k$ is invertible in $\F_4$ and $\omega$ is a primitive cube root of unity. So~\cite[Theorem~1.1]{OAI:The-logarithmic-exponent-of-finite-Fourier-transforms-November-24-2026}, applied with one forward and one inverse block, gives $C_{\F_4}(\mathcal F_k\oplus\mathcal F_k^{-1})\ge c\,n\sqrt{\log(n/2)}$. Hence $C_{\F_2}(B_k)\ge c\,n\sqrt{\log(n/2)}-2n\ge\frac c2\,n\sqrt{\log n}$ for $k$ larger than an absolute constant. For the finitely many smaller $k\ge1$, $C_{\F_2}(B_k)\ge1$ because $B_k$ is not monomial, so a smaller absolute $c_2$ covers all $k\ge1$. (a)~By~\cite[Theorem~5.1]{OAI:The-logarithmic-exponent-of-finite-Fourier-transforms-November-24-2026} with $\ell=3$ there are $\Z[1/3,\zeta_3]$-linear circuits of size $O_\alpha(3^k(1+k)^\alpha)$ for the Fourier matrix of $(\Z/3)^k$. They specialize to $\F_4$ along $\zeta_3\mapsto\omega$, since $3=1$ is a unit in $\F_4$. Together with~\eqref{unb:eq-descent} and~\eqref{unb:eq-F4F2} this gives the upper bound.
\end{proof}

Both bounds in Corollary~\ref{unb:cor-Bk} are those of~\cite{OAI:The-logarithmic-exponent-of-finite-Fourier-transforms-November-24-2026} for the Fourier transform of $(\Z/3)^k$, transported to $\F_2$ by the $\F_4$ descent. This descent and both bounds appear in~\cite{unb-Cru26}, and the lower bound also appears in~\cite{unb-Wei26}. Thus $B_k$ is an explicit $\F_2$-linear map whose XOR complexity is $n(\log n)^{1/2\pm o(1)}$. Theorems~\ref{unb:thm-disj} and~\ref{unb:thm-upper} give the same for the zeta matrix, which is not a Fourier transform.

\subsection{Upper bounds}\label{unb:sec-upper}

\begin{theorem}[Zeta and M\"obius transforms]\label{unb:thm-upper}
For every $\varepsilon>0$ there is $C_\varepsilon$ such that
\[
  C_R(Z_k)\le C_\varepsilon\,2^k(1+k)^{1/2+\varepsilon}
\]
when $R$ is
\begin{enumerate}[label=(\alph*)]
\item a field;
\item a commutative ring in which $30$ is a unit; or
\item a commutative ring of characteristic two.
\end{enumerate}
The same holds for $Z_k^{-1}$, $Z_k^{\mathsf T}$ and $R_k$.
\end{theorem}

Part~(a) is~\cite[Lemma~6.1]{OAI:The-logarithmic-exponent-of-finite-Fourier-transforms-November-24-2026}, which concerns $\left(\begin{smallmatrix}1&0\\1&1\end{smallmatrix}\right)^{\otimes k}$ and obtains a word for it from a generation argument for $GL_4$ over an algebraic closure. Parts~(b) and~(c) give explicit words, and they also cover every field of characteristic other than $3$ and $5$.

\begin{proof}
Since $Z_k^{\mathsf T}=PZ_kP$ and $R_k=PZ_k$ for the complement permutation $P$, it suffices to treat $Z_k$ and $Z_k^{-1}$.

(b) Let $H=\left(\begin{smallmatrix}1&1\\1&-1\end{smallmatrix}\right)$. For $u,v$ such that $2$, $u$, $v$, $u\pm v$ and $u^2+v^2$ are units, multiplying out gives
\[
  Z_1=\Lambda_0H\Lambda_1H\Lambda_2H\Lambda_3,
\]
\begin{align*}
  \Lambda_0&=\diag\Bigl(\frac1{2uv},\frac1{u^2+v^2}\Bigr),&\Lambda_1&=\diag\Bigl(\frac{u+v}2,\frac{u-v}2\Bigr),\\
  \Lambda_2&=\diag(v,u),&\Lambda_3&=\diag\Bigl(1,\frac{u^2+v^2}{v^2-u^2}\Bigr).
\end{align*}
With $u=1$ and $v=2$ the required units are $2$, $3$ and $5$, and $\Lambda_0=\diag(1/4,1/5)$, $\Lambda_1=\diag(3/2,-1/2)$, $\Lambda_2=\diag(2,1)$, $\Lambda_3=\diag(1,5/3)$. By the mixed-product rule,
\[
  Z_k=\Lambda_0^{\otimes k}H_k\Lambda_1^{\otimes k}H_k\Lambda_2^{\otimes k}H_k\Lambda_3^{\otimes k},\qquad H_k=H^{\otimes k}.
\]
The matrix $H_k$ is the Fourier matrix of~\cite[Theorem~5.1]{OAI:The-logarithmic-exponent-of-finite-Fourier-transforms-November-24-2026} for $\ell=2$, which gives $\Z[1/2]$-linear circuits for it of size $O_\varepsilon(2^k(1+k)^{1/2+\varepsilon})$ whose coefficient identities specialize to every $\Z[1/2]$-algebra. The diagonal factors are absorbed, so $C_R(Z_k)\le3C_R(H_k)$. For $Z_k^{-1}$ use the reversed word, with $H^{-1}=H/2$.

(c) It suffices to build an XOR circuit over $\F_2$ for $Z_k$: its coefficients are $1$, so it computes $Z_k$ over every commutative ring of characteristic two, where also $Z_k^{-1}=Z_k$. We construct a circuit over $\F_4$ and then apply~\eqref{unb:eq-F4F2}.

We first treat one block. Index $\F_4^4$ by $t\in\{0,1,2,3\}$, identified with subsets of a two-element set through binary digits, and let $(Z_2^{\mathsf T}f)_s=\sum_{t\supseteq s}f_t$. For $f\in\F_4^4$ put $P_f(y)=\sum_tf_ty^t$. By Lucas's theorem $\binom ts$ is odd exactly when $s\subseteq t$, so $P_f(y+1)=P_{Z_2^{\mathsf T}f}(y)$. Let $\mathrm{Ev}$ evaluate $P_f$ at the four elements of $\F_4$, and let $T_1$ be the permutation matrix of $a\mapsto a+1$ on these points. Then $\mathrm{Ev}\,Z_2^{\mathsf T}=T_1\mathrm{Ev}$, and $\mathrm{Ev}$ is an invertible Vandermonde matrix, so $Z_2^{\mathsf T}=\mathrm{Ev}^{-1}T_1\mathrm{Ev}$. Since $\omega^3=1$, $P_f(0)=f_0$ and $P_f(\omega^i)=(f_0+f_3)+f_1\omega^i+f_2\omega^{2i}$ for $i=0,1,2$. Hence $\mathrm{Ev}=K\Pi E$, where $E=I+e_3e_0^{\mathsf T}$ adds $f_0$ to $f_3$, $\Pi$ is a permutation matrix, and $K=(1)\oplus D_3$ with $D_3=(\omega^{ij})_{0\le i,j\le2}$. In characteristic two $E^2=I$, so $Z_2^{\mathsf T}=E\Pi^{-1}K^{-1}T_1K\Pi E$, and by the mixed-product rule
\[
  Z_{2j}^{\mathsf T}=E^{\otimes j}\,\Pi^{-\otimes j}\,K^{-\otimes j}\,T_1^{\otimes j}\,K^{\otimes j}\,\Pi^{\otimes j}\,E^{\otimes j}.
\]

Up to permutations of coordinates, $K^{\otimes j}=\bigoplus_{S\subseteq[j]}D_3^{\otimes|S|}$. The matrix $E$ acts as $Z_1$ on the coordinates $\{0,3\}$ and as the identity on $\{1,2\}$, so $E^{\otimes j}=\bigoplus_{S\subseteq[j]}Z_{|S|}^{\oplus2^{j-|S|}}$ up to permutations. Since $3=1$ in $\F_4$, $D_3^{-1}$ is $D_3$ followed by a permutation, so $K^{-\otimes j}$ has the same structure as $K^{\otimes j}$. Permutations cost nothing.

Let $c(k)=C_{\F_4}(Z_k)/2^k$ and $\kappa(r)=C_{\F_4}(D_3^{\otimes r})/3^r$, and note $C_{\F_4}(Z_k^{\mathsf T})=C_{\F_4}(Z_k)$. Counting the sectors gives
\[
  c(2j)\ \le\ 2\,\mathbb E\,c(R')+2\,\mathbb E\,\kappa(R),\qquad R'\sim\mathrm{Bin}(j,\tfrac12),\quad R\sim\mathrm{Bin}(j,\tfrac34),
\]
because $\sum_r\binom jr2^{j-r}C(Z_r)=4^j\,\mathbb E\,c(R')$ and $\sum_r\binom jrC(D_3^{\otimes r})=4^j\,\mathbb E\,\kappa(R)$. For odd $k$, $Z_k=Z_1\otimes Z_{k-1}$ gives $c(k)\le c(k-1)+1/2$.

Fix $\varepsilon\in(0,1/2)$ and put $\beta=1/2+\varepsilon$. By~\cite[Theorem~5.1]{OAI:The-logarithmic-exponent-of-finite-Fourier-transforms-November-24-2026} with $\ell=3$, specialized to $\F_4$ as in the proof of Corollary~\ref{unb:cor-Bk}, $\kappa(r)\le C_1(1+r)^\beta$ with $C_1$ depending only on $\varepsilon$. We prove $c(k)\le C(1+k)^\beta+1/2$ by induction on $k$. Let $k=2j$. Since $t\mapsto(1+t)^\beta$ is concave, Jensen's inequality gives $\mathbb E(1+R)^\beta\le(1+k)^\beta$ and $\mathbb E(1+R')^\beta\le(1+k/4)^\beta$, so
\[
  c(k)\ \le\ 2C_1(1+k)^\beta+2C(1+k/4)^\beta+1.
\]
Now $2(1+k/4)^\beta=2^{-2\varepsilon}(4+k)^\beta\le2^{-\varepsilon}(1+k)^\beta$ for $k\ge k_0(\varepsilon)$. Hence $c(k)\le C(1+k)^\beta$ for even $k\ge k_0$ as soon as $C\ge(2C_1+1)/(1-2^{-\varepsilon})$. For $k<k_0$, Yates's algorithm gives $c(k)\le k/2$, which is at most $C(1+k)^\beta$ when $C\ge k_0$. The odd case follows from $c(k)\le c(k-1)+1/2$. By~\eqref{unb:eq-F4F2}, $C_{\F_2}(Z_k)\le4C_{\F_4}(Z_k)+2^k$.
\end{proof}

\begin{corollary}[The exponent of $2\times2$ Kronecker powers]\label{unb:cor-exact}
Let $K$ be a field, let $A\in GL_2(K)$ be nonmonomial, and let $N=2^k$.
\begin{enumerate}[label=(\alph*)]
\item For every $\varepsilon>0$, $C_K(A^{\otimes k})\le C_\varepsilon N(1+\log N)^{1/2+\varepsilon}$.
\item Then $C_K(A^{\otimes k})\ge c_1N\sqrt{\log N}$.
\end{enumerate}
\end{corollary}

\begin{proof}
(a) If $A$ has a zero entry, it has exactly one, and $A=\Pi\Lambda Z_1\Lambda'\Pi'$ with permutation matrices $\Pi,\Pi'$ and invertible diagonal $\Lambda,\Lambda'$; Theorem~\ref{unb:thm-upper}(a) applies. Otherwise $A=\Lambda\Mphi\Lambda'$ by~\eqref{lin:eq-normal}, with $\varphi\notin\{0,1\}$. Since $\varphi^{|x\wedge y|}=\sum_{T\subseteq x\wedge y}(\varphi-1)^{|T|}$,
\[
  \Mphi^{\otimes k}=Z_k\,\diag\bigl((\varphi-1)^{|T|}\bigr)_T\,Z_k^{\mathsf T},
\]
so $C_K(\Mphi^{\otimes k})\le2C_K(Z_k)$. (b) is Theorem~\ref{unb:thm-dich}(b).
\end{proof}

Thus Theorem~\ref{unb:thm-dich} is sharp in the exponent of $\log N$. Corollary~\ref{unb:cor-kron} below shows the same for Theorems~\ref{unb:thm-nondeg} and~\ref{unb:thm-disj}.

\begin{remark}\label{unb:rem-alman}
Over fields of characteristic zero the factor $(1+\log N)^{\varepsilon}$ in Corollary~\ref{unb:cor-exact}(a) can be removed. Alman~\cite{unb-Alm26c} gives circuits of size $O(N\sqrt{\log N})$ for $H_k$ with rational coefficients, and over~$\mathbb C$ for the Fourier transform of every finite abelian group of order $N$. Since
\[
  H_1\diag(3,1)\,H_1\diag(1,2)\,H_1=\begin{pmatrix}8&0\\10&-6\end{pmatrix},
\]
$Z_1$ equals $\Lambda H_1\diag(3,1)H_1\diag(1,2)H_1\Lambda'$ for invertible diagonal $\Lambda,\Lambda'$, so $C_K(Z_k)\le3C_K(H_k)$, diagonal scalings being free. With the proof of Corollary~\ref{unb:cor-exact}(a) and with Corollary~\ref{unb:cor-exact}(b) this gives $C_K(A^{\otimes k})=\Theta(N\sqrt{\log N})$ for every nonmonomial $A\in GL_2(K)$, in particular for $R_k$ and $Z_k$. For Kronecker products of nonmonomial matrices in $GL_2(K)$ that differ from factor to factor, each factor is a word with three or six copies of $H_1$ between diagonal matrices and permutations; padding the shorter words with $H_1\diag(\tfrac12,\tfrac12)H_1=I$ gives the upper bound $6C_K(H_k)$, and Corollary~\ref{unb:cor-mixed} gives the matching lower bound.
\end{remark} 

\begin{corollary}[Fixed-size Kronecker products]\label{unb:cor-kron}
Let $K$ be a field and $q\ge1$. For every $\varepsilon>0$ there is $C_{q,\varepsilon}$ such that every Kronecker product of $k$ matrices $M_1,\dots,M_k\in K^{q\times q}$ satisfies
\[
  C_K(M_1\otimes\dots\otimes M_k)\le C_{q,\varepsilon}\,q^k(1+k)^{1/2+\varepsilon}.
\]
\end{corollary}

\begin{proof}
Write $M_i=P_i(I_{\rho_i}\oplus0)Q_i$ with $P_i,Q_i$ invertible. The Kronecker product of the middle factors is a coordinate projection and costs nothing, so it suffices to treat invertible factors. Each invertible $M_i$ has a decomposition $M_i=L_i\Pi_i\Delta_iU_i$ with $L_i$ lower and $U_i$ upper unitriangular, $\Pi_i$ a permutation matrix and $\Delta_i$ diagonal. A unitriangular matrix is a product of elementary matrices $I+cE_{ab}$ taken in a fixed order of the positions $(a,b)$, with $c=0$ allowed. So all $M_i$ are products in one common pattern of at most $q(q-1)$ elementary slots and one monomial slot, and by the mixed-product rule $M_1\otimes\dots\otimes M_k$ is the product, slot by slot, of the Kronecker products of the slot entries.

The monomial slot gives a monomial matrix and costs nothing. Consider an elementary slot with entries $I+c_iE_{ab}$, and let $I_0=\{i:c_i\ne0\}$. Order the coordinates $[q]^k$ by the set $S=\{i\in I_0:t_i\in\{a,b\}\}$ and by the values $t_i$ for $i\notin S$, where $t_i\notin\{a,b\}$ for $i\in I_0\setminus S$. On each such class the slot acts as $\bigotimes_{i\in S}(I+c_iE_{ab})$ on $\{a,b\}^S$, which is a diagonal rescaling of $Z_{|S|}$ or $Z_{|S|}^{\mathsf T}$, because $I+cE_{ab}$ is diagonally conjugate to $Z_1$ or $Z_1^{\mathsf T}$. There are $\binom{|I_0|}r(q-2)^{|I_0|-r}q^{k-|I_0|}$ classes with $|S|=r$, so by Theorem~\ref{unb:thm-upper}(a) the slot costs at most
\[
  \sum_r\binom{|I_0|}r(q-2)^{|I_0|-r}q^{k-|I_0|}\,C_\varepsilon2^r(1+r)^{1/2+\varepsilon}\ \le\ C_\varepsilon q^k(1+k)^{1/2+\varepsilon}.
\]
There are $O(q^2)$ slots. Applying this to $\bigotimes_iP_i$ and $\bigotimes_iQ_i$ gives $C_{q,\varepsilon}=O(q^2)\,C_\varepsilon$.
\end{proof}

Corollary~\ref{unb:cor-kron} states as a corollary the mechanism of~\cite[Section~6.1]{OAI:The-logarithmic-exponent-of-finite-Fourier-transforms-November-24-2026}, where Gaussian elimination writes an operation of fixed size as a bounded word in monomial matrices and elementary shears and words on different axes are synchronized. The exponent $1/2$ is optimal for Kronecker products of $k$ invertible nonmonomial $2\times2$ factors that all have nonzero entries, or that all have exactly one zero entry (Theorems~\ref{unb:thm-nondeg} and~\ref{unb:thm-disj}), and for character tables~\cite[Theorem~1.1]{OAI:The-logarithmic-exponent-of-finite-Fourier-transforms-November-24-2026}. Section~\ref{unb:sec-q} shows that it is also optimal for invertible nonmonomial factors, both when the two kinds of factor occur together and for $q\times q$ factors with $q\ge3$ (Theorem~\ref{unb:thm-q} and Corollary~\ref{unb:cor-mixed}).

Over fields of characteristic zero, the explicit bound of Silva Ortiz~\cite[Theorem~1.1]{unb-Sil26}, $C_K(H_r)\le g(r)$ with $g(r)=2^r\sqrt{r+1}\,2^{400\sqrt{(n_r+2)\log_2(n_r+2)}}$ and $n_r=\lfloor\log_2(r+1)\rfloor$, carries over in the same way. The proof of Theorem~\ref{unb:thm-upper}(b) gives $C_K(Z_r)\le3C_K(H_r)\le3g(r)$, and $g(r)/2^r$ is nondecreasing in $r$, so the proof of Corollary~\ref{unb:cor-kron} gives $C_K(M_1\otimes\dots\otimes M_k)\le C_q\,q^k\sqrt{k+1}\,2^{400\sqrt{(n_k+2)\log_2(n_k+2)}}$ for all $M_1,\dots,M_k\in K^{q\times q}$, with $C_q$ depending only on~$q$.

\subsection{Rigidity and quadratic forms}\label{unb:sec-rig}

With no circuit states, the robust bounds become rigidity bounds. For character tables this consequence is stated in~\cite[Section~1.2]{OAI:The-logarithmic-exponent-of-finite-Fourier-transforms-November-24-2026}.

\begin{corollary}[Explicit $\F_2$ rigidity at linear rank]\label{unb:cor-rig}
There are absolute $\beta_1,\eta_1>0$ such that over $\F_2$
\[
  \mathcal R_{B'_k}(\beta_1n)\ >\ \eta_1\,n\,2^{\sqrt{\log(n/2)}/8}\qquad(n=2^{k+1}),
\]
and the same holds for $B_k$ with $n=2\cdot3^k$.
\end{corollary}

\begin{proof}
Let $B'_k=L+Z$ over $\F_2$ with $\rank L\le\beta_0n$. By~\eqref{unb:eq-descent}, over $\F_4$ the matrix $W\oplus W^{(2)}$ is a conjugate of $L+Z$ by block-diagonal matrices with $2\times2$ blocks, up to permutations. The conjugate of $L$ has the same rank, and the conjugate of $Z$ has at most $4|\supp Z|$ nonzero entries. Theorem~\ref{unb:thm-nondeg} with $J=2$, $N=n/2$ and $s=0$, with zero system part, shows that $W\oplus W^{(2)}$ is not of the form $B+Z'$ with $\rank B\le\beta_0n$ and $|\supp Z'|\le\eta_0n2^{\sqrt{\log N}/8}$. Hence $4|\supp Z|>\eta_0n2^{\sqrt{\log N}/8}$. For $B_k$ use~\cite[Theorem~1.2]{OAI:The-logarithmic-exponent-of-finite-Fourier-transforms-November-24-2026} for $\mathcal F_k\oplus\mathcal F_k^{-1}$ in the same way. Take $\beta_1$ and $\eta_1$ to be the smaller of the two pairs of constants, with $\eta_1$ divided by $4$.
\end{proof}

\begin{corollary}[Explicit rigidity at every rank]\label{unb:cor-rig-all}
There is an absolute $c_3>0$ with the following property.
\begin{enumerate}[label=(\alph*)]
\item Over $\F_2$, $\mathcal R_{B'_k}(r)\ge c_3\,(n^2/r)\,2^{\sqrt{\log r}/8}$ for $n=2^{k+1}$ and $1\le r\le\beta_1n/2$.
\item Let $K$ be a field and $M$ a Kronecker product of $k$ matrices of size $2\times2$ over $K$ with nonzero entries and nonzero determinant, for instance $H_k$ when $\operatorname{char}K\ne2$. Then $\mathcal R_M(r)\ge c_3\,(N^2/r)\,2^{\sqrt{\log r}/8}$ for $N=2^k$ and $1\le r\le\beta_0N/2$.
\end{enumerate}
\end{corollary}

\begin{proof}
(b) Write $M=M^{(1)}\otimes M^{(2)}$ with $M^{(1)}$ the product of the first $k_1$ factors, $N_1=2^{k_1}$. Every entry of $M^{(2)}$ is nonzero, so the $(N/N_1)^2$ submatrices of $M$ with fixed coordinates in the last $k-k_1$ positions are nonzero multiples of $M^{(1)}$ and partition $M$. A decomposition $M=L+Z$ with $\rank L\le r$ restricts to each of them with rank at most $r$, so $|\supp Z|\ge(N/N_1)^2\mathcal R_{M^{(1)}}(r)$. Let $N_1$ be the least power of two with $\beta_0N_1\ge r$. Then $r/\beta_0\le N_1<2r/\beta_0\le N$, and Theorem~\ref{unb:thm-nondeg} with $J=1$ and $s=0$, with zero system part, gives $\mathcal R_{M^{(1)}}(r)\ge\mathcal R_{M^{(1)}}(\beta_0N_1)>\eta_0N_12^{\sqrt{\log N_1}/8}$. Hence
\[
  \mathcal R_M(r)\ >\ \eta_0\frac{N^2}{N_1}2^{\sqrt{\log N_1}/8}\ \ge\ \frac{\eta_0\beta_0}2\cdot\frac{N^2}r\,2^{\sqrt{\log r}/8},
\]
using $N_1<2r/\beta_0$ and $N_1\ge r$.

(a) Write $x=(x_1,x_2)$ with $x_1\in\{0,1\}^{k_1}$, and similarly $y$. Since $Q^{\ip xy}=Q^{\ip{x_1}{y_1}}Q^{\ip{x_2}{y_2}}$, the submatrix of $B'_k$ with $(x_2,y_2)$ fixed is $B'_{k_1}(I\otimes Q^{e})$ with $e=\ip{x_2}{y_2}$. These $(n/n_1)^2$ submatrices partition $B'_k$, where $n_1=2^{k_1+1}$. Multiplying the sparse part of a block on the right by $I\otimes Q^{-e}$ at most doubles its number of nonzero entries, so $|\supp Z|\ge(n/n_1)^2\mathcal R_{B'_{k_1}}(r)/2$ for every decomposition $B'_k=L+Z$ with $\rank L\le r$. Let $n_1$ be the least power of two with $\beta_1n_1\ge r$. Then $r/\beta_1\le n_1<2r/\beta_1\le n$, and $n_1\ge4$ since $\beta_1\le1/4$. Corollary~\ref{unb:cor-rig} gives $\mathcal R_{B'_{k_1}}(r)\ge\mathcal R_{B'_{k_1}}(\beta_1n_1)>\eta_1n_12^{\sqrt{\log(n_1/2)}/8}$. Since $n_1/2\ge r/(2\beta_1)\ge r$,
\[
  \mathcal R_{B'_k}(r)\ >\ \frac{\eta_1}2\cdot\frac{n^2}{n_1}\,2^{\sqrt{\log(n_1/2)}/8}\ \ge\ \frac{\eta_1\beta_1}4\cdot\frac{n^2}r\,2^{\sqrt{\log r}/8}.
\]
Thus $c_3=\min(\eta_0\beta_0/2,\ \eta_1\beta_1/4)$ works.
\end{proof}

Among bounds that do not use the planar spectral point, the best rigidity lower bounds for matrices constructible in deterministic polynomial time over a finite field are of the form $\Omega((n^2/r)\log(n/r))$, due to Friedman~\cite{unb-Fri93} and, for totally regular matrices over any field, to Shokrollahi, Spielman and Stemann~\cite{unb-SSS97} (see~\cite{unb-Lok09,unb-Ram20}). At ranks $r=O(\log n)$ over finite fields, and up to $r=(\log n)^2/80$ over $\F_3$, they have been raised to a constant fraction of the entries for Walsh--Hadamard matrices~\cite{unb-AL25,unb-Alm26}. Corollary~\ref{unb:cor-rig-all} is larger as soon as $2^{\sqrt{\log r}/8}$ exceeds a large multiple of $\log(n/r)$, which holds for $2^{C(\log\log n)^2}\le r\le\beta_1n/2$. For character tables over fields that contain the required roots of unity, the case $r=\beta N$ is stated in~\cite[Section~1.2]{OAI:The-logarithmic-exponent-of-finite-Fourier-transforms-November-24-2026}, and for $B_k$ over $\F_2$ it appears in~\cite{unb-Cru26,unb-Wei26}. Corollaries~\ref{unb:cor-rig} and~\ref{unb:cor-rig-all} extend this to every rank, to Kronecker products without group structure, and to the matrices $B'_k$ over $\F_2$. For Walsh--Hadamard matrices over fields of characteristic other than two, Cao, Qi and Wang~\cite{cqw26} prove stronger bounds with the planar spectral point: reducing the rank to $N^\alpha$, for fixed $0<\alpha<1$, requires $N^{1+\sqrt{1-\alpha^2}-o(1)}$ changes, where Corollary~\ref{unb:cor-rig-all} gives $N^{2-\alpha+o(1)}$; reducing it to $2^{\sqrt k}$ requires changing a constant fraction of the entries, which gives $\mathrm{IP}\notin\mathsf{PH}^{\mathrm{cc}}$; and over $\F_3$, reducing it to $N2^{-d}$ costs $N2^{\Theta(\sqrt{kd})}$ changes for $2\le d\le k$. Williams~\cite[Theorem~1]{thr-Wil26} proves that the character table of every finite abelian group of order $N\ge2^{16}$, over a field in which $N$ is invertible and that contains the required roots of unity, cannot be brought to rank $2^{\sqrt{\log N}/2}$ by changing at most $2^{-16}N^2$ entries, and derives $\mathrm{IP}\notin\mathsf{PH}^{\mathrm{cc}}$ as well~\cite[Theorem~3]{thr-Wil26}. Matrices constructed with an NP oracle are much more rigid at smaller ranks: $\Omega(n^2)$ for $r\le2^{(\log n)^{1/4-\varepsilon}}$ and for $r\le2^{\log n/\Omega(\log\log n)}$, for infinitely many $n$~\cite{unb-AC19,unb-BHPT20}, and $(\frac12-o(1))n^2$ for $r\le2^{(\log n)^{1-\varepsilon}}$ and all large $n$~\cite{unb-CL21}. Random Toeplitz matrices have rigidity $\Omega(n^3/(r^2\log n))$ for $r\ge\sqrt n$ with high probability~\cite{unb-GT18}. The bounds of Corollary~\ref{unb:cor-rig-all} are consistent with the non-rigidity of Walsh--Hadamard matrices and character tables~\cite{unb-AW17,unb-DL20}: at $r=N^{1-\delta}$ they give $N^{1+\delta+o(1)}$. Valiant's criterion~\cite{unb-Val77} for superlinear lower bounds for circuits of logarithmic depth asks for $\mathcal R(\varepsilon n)\ge n^{1+\delta}$, which is out of reach of Corollary~\ref{unb:cor-rig}.

\begin{corollary}[Quadratic forms]\label{unb:cor-quad}
Let $K$ be a field and let $M$ be $R_k$, a Kronecker product of $k$ matrices of size $2\times2$ over $K$ with nonzero entries and nonzero determinant, or $H_k$ when $\operatorname{char}K\ne2$. Every arithmetic circuit over $K$ with binary additions, subtractions and multiplications and scalar multiplications that computes the polynomial $y^{\mathsf T}Mx\in K[x,y]$ formally has at least $c_4N\sqrt{\log N}$ gates, for an absolute $c_4>0$.
\end{corollary}

\begin{proof}
By the theorem of Baur and Strassen~\cite{unb-BS83}, a circuit of size $s$ for $y^{\mathsf T}Mx$ gives a circuit of size $O(s)$ that computes all partial derivatives $\partial/\partial y_i$, that is, the entries of $Mx$, formally. Replace every gate of that circuit by its constant and linear parts, as in~\cite[Section~1]{OAI:The-logarithmic-exponent-of-finite-Fourier-transforms-November-24-2026}: a product $uv$ has linear part $u_0v_1+v_0u_1$, where the subscripts denote the constant and linear parts. Setting the $y$-inputs to zero gives a binary linear circuit with $O(s)$ gates whose outputs are the linear parts of the entries of $Mx$, which are the entries themselves. Hence $s=\Omega(C_K(M))$, and the corollary follows from Theorems~\ref{unb:thm-nondeg} and~\ref{unb:thm-disj}.
\end{proof}

For $M=R_k$ the form in Corollary~\ref{unb:cor-quad} is the disjoint-pairs form $\sum_{S\cap T=\emptyset}X_SY_T$. The reduction from quadratic forms to linear circuits is classical, and the lower bounds come from Theorems~\ref{unb:thm-nondeg} and~\ref{unb:thm-disj}. Here too, setting the planar spectral point aside, the best lower bound known for an explicit polynomial of degree $d$ in general arithmetic circuits is $\Omega(n\log d)$~\cite{unb-Str73,unb-BS83} (see~\cite{unb-SY10}), which is linear for quadratic forms. For $J$ independent formal polynomial products,~\cite[Corollary~8.2]{OAI:The-logarithmic-exponent-of-finite-Fourier-transforms-November-24-2026} gives $\Omega(Jn\sqrt{\log n})$. Formal computation matters over finite fields, where computing $y^{\mathsf T}Mx$ as a function is weaker.

\subsection{Algorithms: subset convolution}\label{unb:sec-alg}

The subset convolution of $f,g\colon2^{[n]}\to R$ is $(f*g)(X)=\sum_{T\subseteq X}f(T)g(X\setminus T)$. Bj\"orklund, Husfeldt, Kaski and Koivisto~\cite{unb-BHKK07} compute it with $O(2^nn^2)$ ring operations. In this subsection $Z^{\mathsf T}$ denotes the superset-sum transform $(Z^{\mathsf T}f)(X)=\sum_{T\supseteq X}f(T)$ on $2^{[n]}$, a permuted copy of $Z_n$.

\begin{proposition}[Characteristic two]\label{unb:prop-sc2}
For $f,g\colon2^{[n]}\to\F_2$, the subset convolution $f*g$ can be computed with $O_\varepsilon(2^nn^{1/2+\varepsilon})$ operations on a word RAM with words of $\Theta(n)$ bits, for every $\varepsilon>0$.
\end{proposition}

\begin{proof}
The map $x_i\mapsto1+\sigma_i$ is an isomorphism from $\F_2[x_1,\dots,x_n]/(x_1^2,\dots,x_n^2)$ to the group algebra $\F_2[(\Z/2)^n]$ with generators $\sigma_i$. Multiplication in the first algebra is subset convolution, and in the second it is XOR convolution $\circledast$. The isomorphism sends $\sum_Tf(T)x^T$ to $\sum_U(Z^{\mathsf T}f)(U)\sigma^U$, and $(Z^{\mathsf T})^{-1}=Z^{\mathsf T}$ over $\F_2$, so
\[
  f*g=Z^{\mathsf T}\bigl((Z^{\mathsf T}f)\circledast(Z^{\mathsf T}g)\bigr).
\]
Lift the two arguments of $\circledast$ to $0/1$ integers $a,b$. Their integer XOR convolution has entries in $[0,2^n]$ and equals $2^{-n}H_n\bigl((H_na)\circ(H_nb)\bigr)$. Compute it modulo a prime $p\in(2^{n+1},2^{n+2})$, found by a sieve with $O(2^n\log n)$ operations; this is exact. Reduce modulo $2$. The three superset-sum transforms cost $O_\varepsilon(2^nn^{1/2+\varepsilon})$ bit operations by Theorem~\ref{unb:thm-upper}(c). The circuits of Theorem~\ref{unb:thm-upper}(c) are uniform: the transforms of~\cite[Theorem~5.1]{OAI:The-logarithmic-exponent-of-finite-Fourier-transforms-November-24-2026} charge their indexing, and the sector recursion has depth $O(\log n)$, with $O(2^n)$ word operations per level for the permutations. Hence they run in the same number of word operations. The three transforms $H_n$ over $\F_p$ cost $O_\varepsilon(2^nn^{1/2+\varepsilon})$ word operations by~\cite[Theorem~5.1]{OAI:The-logarithmic-exponent-of-finite-Fourier-transforms-November-24-2026} with $\ell=2$, specialized to $\F_p$.
\end{proof}

Koutis~\cite{unb-Kou08} uses the isomorphism in characteristic two, and Williams~\cite{unb-Wil09} uses the lift to characteristic zero followed by Walsh--Hadamard transforms. On a word RAM, the method of~\cite{unb-BHKK07} over $\F_2$ with bit-packed polynomials already takes $O(n2^n)$ word operations, so the gain is a factor $n^{1/2-\varepsilon}$, coming from the transforms of~\cite{OAI:The-logarithmic-exponent-of-finite-Fourier-transforms-November-24-2026}. We make no optimality claim: in the bilinear-circuit model over $\F_2$, fixing $g\equiv1$ gives the zeta transform and hence the lower bound of Theorem~\ref{unb:thm-disj}, as in~\cite[Proposition~5.2]{unb-Zha26}, but the algorithm leaves that model by computing over $\F_p$, and on a word RAM bit-packed Yates computes the case $g\equiv1$ with $O(2^n)$ word operations.

\begin{proposition}[Rings in which $30$ is a unit]\label{unb:prop-sc}
Let $R$ be a commutative ring in which $30$ is a unit. For $f,g\colon2^{[n]}\to R$, the subset convolution $f*g$ can be computed with $O_\varepsilon(2^nn^{3/2+\varepsilon})$ ring operations, for every $\varepsilon>0$.
\end{proposition}

\begin{proof}
Use the ranked transform $\hat f(j,X)=\sum_{T\subseteq X,\ |T|=j}f(T)$ of~\cite{unb-BHKK07}. Computing $\hat f$ and $\hat g$ takes $2(n+1)$ zeta transforms, which cost $O_\varepsilon(2^nn^{3/2+\varepsilon})$ by Theorem~\ref{unb:thm-upper}(b). For each $X$, multiply the polynomials $\sum_j\hat f(j,X)z^j$ and $\sum_j\hat g(j,X)z^j$ of degree at most $n$ with $O(n\log n\log\log n)$ ring operations, by the algorithm of Cantor and Kaltofen~\cite{unb-CK91}. Recover $f*g$ from the coefficients of $z^{|X|}$ by $n+1$ M\"obius transforms, as in~\cite{unb-BHKK07}, again by Theorem~\ref{unb:thm-upper}(b).
\end{proof}

Over every field, Zhao~\cite[Theorem~5.1]{unb-Zha26} computes subset convolution with $O_\varepsilon(2^nn^{1+\varepsilon})$ arithmetic operations, which is stronger, and with $O(2^nn^{3/2}\,\mathrm{polylog}\,n)$ from classical transforms alone; Proposition~\ref{unb:prop-sc} is the version for rings in which $30$ is a unit. Proposition~\ref{unb:prop-sc2} counts word operations on words of $\Theta(n)$ bits, a different model. Over $\Z$, Proposition~\ref{unb:prop-sc} applies over $\mathbb Q$ at unit cost per operation, or modulo primes $p\ge7$ combined by the Chinese remainder theorem. The covering product of~\cite{unb-BHKK07}, $(f*_cg)(S)=\sum_{U\cup V=S}f(U)g(V)$, and the intersecting product $\sum_{U\cap V=S}f(U)g(V)$, which is the covering product conjugated by complementation, need only zeta and M\"obius transforms besides pointwise products. So over the rings of Theorem~\ref{unb:thm-upper} they improve in the same way from $O(n2^n)$ to $O_\varepsilon(2^nn^{1/2+\varepsilon})$ operations.

\subsection{Kronecker powers of every size}\label{unb:sec-q}

We now extend the lower bound of Theorem~\ref{unb:thm-nondeg}, in its form without corrections, to Kronecker powers of every invertible nonmonomial $q\times q$ matrix $A$. Products of $q^2-q$ monomial transforms of $A$ are dense in the space of all $q\times q$ matrices (Lemma~\ref{unb:lem-dense}), and the bound passes to Zariski closures of such products (Lemma~\ref{unb:lem-prod}). So it suffices to treat one matrix for each $q$: for even $q$ a block sum of $2\times2$ matrices with nonzero entries, which Theorem~\ref{unb:thm-nondeg} covers, and for odd $q$ such a block sum with one further block of size $1\times1$, which Proposition~\ref{unb:prop-blocks} covers. The reduction uses only products without inverses and Zariski closures, so it needs no circuit for $A^{-1}$, and the bounds are in closure form. Over $\C$, the positive generation lemma~\cite[Lemma~2.2]{OAI:Finite-tensor-savings-and-exact-Fourier-circuits-September-25-2026} even writes every invertible matrix as a product of monomial transforms of $A$ of a fixed length, and~\cite[Proposition~3.4]{OAI:Finite-tensor-savings-and-exact-Fourier-circuits-September-25-2026} uses these products for upper bounds. A special case of the transfer in the lower-bound direction, for the shear, appears in the proof of~\cite[Proposition~5.2]{unb-Zha26}.

Throughout this subsection $K$ is a field and $\kk=\bar K$. We write $\mathcal C_s(h)$ for the set of $h\times h$ matrices over $\kk$ computed by systems over $\kk$ with at most $s$ states, and $\overline X$ for the Zariski closure of a set $X$ of matrices over $\kk$. A system over $K$ is a system over $\kk$, and the Zariski closure over $K$ of a set of matrices over $K$ lies in its Zariski closure over $\kk$, as one sees by writing a polynomial over $\kk$ in a basis of $\kk$ over $K$. So the bounds below imply the corresponding bounds over $K$, and in particular bounds for $C_K$. Let $\mathcal N\subseteq GL_q(\kk)$ be the group of invertible monomial matrices and $\mathcal D\subseteq\mathcal N$ the group of invertible diagonal matrices, and identify the symmetric group $S_q$ with the group of permutation matrices.

\begin{lemma}[Products]\label{unb:lem-prod}
Let $h\ge1$ and $s,s_1,s_2\ge0$.
\begin{enumerate}[label=(\alph*)]
\item If $X\in\overline{\mathcal C_s(h)}$ and $P,Q$ are invertible monomial $h\times h$ matrices, then $PXQ\in\overline{\mathcal C_s(h)}$.
\item If $X_1\in\overline{\mathcal C_{s_1}(h)}$ and $X_2\in\overline{\mathcal C_{s_2}(h)}$, then $X_1X_2\in\overline{\mathcal C_{s_1+s_2}(h)}$.
\item Let $q,k\ge1$ with $h=q^k$, and put $\mathcal K_s=\{B\in\kk^{q\times q}:B^{\otimes k}\in\overline{\mathcal C_s(h)}\}$. Then $\mathcal K_s$ is Zariski closed, $P\mathcal K_sQ\subseteq\mathcal K_s$ for all $P,Q\in\mathcal N$, and $\mathcal K_{s_1}\mathcal K_{s_2}\subseteq\mathcal K_{s_1+s_2}$. In particular, if $A\in\mathcal K_s$, then $\overline{(\mathcal NA\mathcal N)^r}\subseteq\mathcal K_{rs}$ for every $r\ge1$.
\end{enumerate}
\end{lemma}

\begin{proof}
(a) Permuting and scaling the inputs and the outputs of a system costs nothing, as for circuits (Section~\ref{unb:sec-model}), so $P\,\mathcal C_s(h)\,Q=\mathcal C_s(h)$. The map $X\mapsto PXQ$ is a linear automorphism of $\kk^{h\times h}$, hence a homeomorphism in the Zariski topology, so it maps $\overline{\mathcal C_s(h)}$ onto itself.

(b) Let systems with $s_1$ and $s_2$ states compute $X_1$ and $X_2$. As for circuits (Section~\ref{unb:sec-model}), replace each input of the system for $X_1$, in its state equations and readouts, by the corresponding output of the system for $X_2$, which is a scaled state or input of that system, or zero. Every state still combines at most two inputs or states. The equations of the composite system are block triangular, with the equations of the two given systems as diagonal blocks, so it has a unique solution for every input; it computes $X_1X_2$ with $s_1+s_2$ states. Hence $\mathcal C_{s_1}(h)\,\mathcal C_{s_2}(h)\subseteq\mathcal C_{s_1+s_2}(h)$. For sets $Y_1,Y_2$ of matrices, $\overline{Y_1}\times\overline{Y_2}\subseteq\overline{Y_1\times Y_2}$: for fixed $y\in Y_2$ the map $x\mapsto(x,y)$ is continuous, so $\overline{Y_1}\times\{y\}\subseteq\overline{Y_1\times Y_2}$, and the same argument in the second coordinate, for fixed $x\in\overline{Y_1}$, gives the claim. Matrix multiplication is a polynomial map, hence continuous, so $\overline{Y_1}\,\overline{Y_2}\subseteq\overline{Y_1Y_2}$, and (b) follows.

(c) The map $B\mapsto B^{\otimes k}$ is polynomial, so $\mathcal K_s$ is the preimage of a closed set and is closed. For $P,Q\in\mathcal N$ we have $(PBQ)^{\otimes k}=P^{\otimes k}B^{\otimes k}Q^{\otimes k}$, where $P^{\otimes k}$ and $Q^{\otimes k}$ are invertible monomial matrices, so (a) gives $P\mathcal K_sQ\subseteq\mathcal K_s$. Since $(B_1B_2)^{\otimes k}=B_1^{\otimes k}B_2^{\otimes k}$, (b) gives $\mathcal K_{s_1}\mathcal K_{s_2}\subseteq\mathcal K_{s_1+s_2}$. Finally, if $A\in\mathcal K_s$, then $\mathcal NA\mathcal N\subseteq\mathcal K_s$, so $(\mathcal NA\mathcal N)^r\subseteq\mathcal K_{rs}$, and $\mathcal K_{rs}$ is closed.
\end{proof}

Over $\C$, \cite[Lemma~2.2]{OAI:Finite-tensor-savings-and-exact-Fourier-circuits-September-25-2026} gives an exact form of the last assertion of Lemma~\ref{unb:lem-dense} with an unspecified number of factors: every invertible matrix is a product $P_0AP_1A\cdots AP_h$ with $P_0,\dots,P_h\in\mathcal N$, for some fixed $h$. We include a proof that works over every algebraically closed field and gives the number $q^2-q$ of factors, which is sharp.

\begin{lemma}[Density]\label{unb:lem-dense}
Let $q\ge2$ and let $A\in GL_q(\kk)$ be nonmonomial. For $r\ge0$ let $\mathcal X_r$ be the Zariski closure of
\[
  (\mathcal NA\mathcal N)^r=\{P_0AP_1A\cdots AP_r:P_0,\dots,P_r\in\mathcal N\},
\]
where $(\mathcal NA\mathcal N)^0=\mathcal N$. Then $\dim\mathcal X_r\ge\min(q+r,q^2)$ for every $r\ge0$. In particular $\mathcal X_r=\kk^{q\times q}$ for every $r\ge q^2-q$.
\end{lemma}

\begin{proof}
Apart from the definition of dimension, we use only partial derivatives of polynomials. Write $\mathfrak t$ for the space of diagonal matrices and $E_{ab}$ for the matrix units.

\emph{Step 1: a Jacobian criterion.} Let $\Phi=(\Phi_1,\dots,\Phi_n)$ with $\Phi_i\in\kk[t_1,\dots,t_m]$, and suppose that the Jacobian matrix $J=(\partial\Phi_i/\partial t_j)$ has rank $n$ at some point $t^0\in\kk^m$. We show that $f(\Phi)=0$ implies $f=0$ for $f\in\kk[x_1,\dots,x_n]$. Choose $R\in\kk^{m\times n}$ with $J(t^0)R=I_n$ and put $M=JR$ and $\delta=\det M\in\kk[t]$; then $\delta(t^0)=1$, so $\delta\neq0$. We argue by induction on the total degree of $f$. By the chain rule, $f(\Phi)=0$ gives $\sum_i(\partial_if)(\Phi)\,\partial\Phi_i/\partial t_j=0$ for every $j$, that is, $uJ=0$ for the row vector $u=((\partial_if)(\Phi))_i$. Then $uM=0$, so $\delta u=uM\operatorname{adj}(M)=0$ and $u=0$: every $\partial_if$ also vanishes on $\Phi$. If $f$ is constant, then $f=f(\Phi)=0$. Otherwise every $\partial_if$ has smaller degree, so $\partial_if=0$ for all $i$ by induction. In characteristic zero this makes $f$ constant, and $f=0$. In characteristic $p$ it makes $p$ divide every exponent of every monomial of $f$, so $f=g^p$ for some $g$ of smaller degree, since $\kk$ is perfect. Then $g(\Phi)^p=f(\Phi)=0$, so $g(\Phi)=0$, and $g=0$ by induction.

Suppose now that the Jacobian of a polynomial map $\Phi\colon\kk^m\to\kk^N$ has rank $\rho$ at some point $t^0$, and that $\Phi(t)\in S$ for every $t\in(\kk^\times)^m$. Then $\dim\overline S\ge\rho$. Choose $\rho$ coordinates whose rows of $J(t^0)$ are linearly independent, and let $\pi\colon\kk^N\to\kk^\rho$ be the projection onto them. If $f\in\kk[x_1,\dots,x_\rho]$ vanishes on $\pi(S)$, then $f(\pi\Phi)\,t_1\cdots t_m$ vanishes on $\kk^m$, so it is zero because $\kk$ is infinite. Hence $f(\pi\Phi)=0$, and $f=0$ by the criterion. So $\pi(\overline S)$ is dense in $\kk^\rho$, and $\dim\overline S\ge\rho$. If $\rho=N$, this says directly that no nonzero polynomial vanishes on $S$, that is, $\overline S=\kk^N$.

\emph{Step 2: a parametrization.} Fix $N_0,\dots,N_r\in\mathcal N$, put $M_k=N_kA$ for $k<r$ and $M_r=N_r$, and let
\[
  \Phi(t)=D_0(t)M_0\,D_1(t)M_1\cdots D_r(t)M_r,\qquad D_k(t)=\diag(t_{k1},\dots,t_{kq}),
\]
a polynomial map $\kk^{(r+1)q}\to\kk^{q\times q}$. For $t$ in the torus, $D_k(t)N_k\in\mathcal N$, so $\Phi(t)\in(\mathcal NA\mathcal N)^r$. Only the $k$-th factor depends on $t_{k1},\dots,t_{kq}$, and it depends linearly. So by the Leibniz rule $\partial\Phi/\partial t_{ka}$ at $t=1$ equals $\mathrm{pre}_k\,E_{aa}\,\mathrm{suf}_k$, where $\mathrm{pre}_k=M_0\cdots M_{k-1}$ and $\mathrm{suf}_k=M_k\cdots M_r$. The rank of $J(1)$ is therefore the dimension of
\[
  C(M_0,\dots,M_r)=\operatorname{span}\{\mathrm{pre}_kE_{aa}\mathrm{suf}_k:0\le k\le r,\ 1\le a\le q\}.
\]
By Step 1 it suffices to choose $N_0,\dots,N_r$ with $\dim C\ge\min(q+r,q^2)$.

\emph{Step 3: properties of $C$.} For a matrix $M$ and a list $L$ with product $\Pi L$, splitting off the terms with $k=0$ gives
\[
  C(M,L)=\mathfrak tM\,\Pi L+M\,C(L),
\]
and so $\mathfrak t\,\Pi(M,L)\subseteq C(M,L)$. For $n=\sum_ad_aE_{a\sigma(a)}\in\mathcal N$ we have $E_{aa}n=nE_{\sigma(a)\sigma(a)}$, so $\mathfrak tn=n\mathfrak t$ and $C(nM,L)=n\,C(M,L)$. Finally $C(N)=\mathfrak tN$ has dimension $q$.

\emph{Step 4: two facts on diagonal conjugation.} (a) Let $X=\diag(x_1,\dots,x_q)$ with distinct $x_i$. Then $Y=A^{-1}XA$ has a nonzero entry off the diagonal. Otherwise $XA=AY$ with $Y=\diag(y)$, so $x_aA_{ab}=A_{ab}y_b$. Then each column of $A$ has at most one nonzero entry, hence exactly one, and these entries lie in distinct rows; so $A$ would be monomial. (b) Let $V\supseteq\mathfrak t$ be a subspace that contains $n^{-1}Yn$ for every $n\in\mathcal N$, where $Y_{ij}\neq0$ for some $i\neq j$. Then $V=\kk^{q\times q}$. Indeed, fix $a\neq b$ and conjugate by a permutation matrix to get $Z$ with $Z_{ab}\neq0$ all of whose diagonal conjugates lie in $V$. Let $D_\lambda$ be diagonal with $\lambda$ at $a$ and $1$ elsewhere. Then $D_\lambda^{-1}ZD_\lambda=Z^\circ+\lambda^{-1}R+\lambda K$, where $R$ and $K$ are the off-diagonal parts of row $a$ and of column $a$. Two values $\lambda\notin\{0,1\}$ isolate $R$ in the span of these conjugates. Then conjugating $R$ by $\diag$ with $\kappa\notin\{0,1\}$ at $b$ isolates $Z_{ab}E_{ab}$. So $V$ contains every $E_{ab}$ with $a\neq b$, as well as $\mathfrak t$.

\emph{Step 5: induction.} We show by induction on $r$ that there are $N_0,\dots,N_r\in\mathcal N$ with $\dim C\ge\min(q+r,q^2)$. For $r=0$ take $N_0=I$. Given $L=(M_0,\dots,M_r)$, let $g=\Pi L$. If $C(L)=\kk^{q\times q}$, then $C(A,L)\supseteq A\,C(L)$ is everything. Otherwise, for $n\in\mathcal N$ consider $L'_n=(A,nM_0,M_1,\dots,M_r)$, which has the required form with $N'_0=I$ and $N'_1=nN_0$. By Step 3,
\[
  C(L'_n)=\mathfrak tAng+An\,C(L).
\]
If $\mathfrak tAng\not\subseteq An\,C(L)$ for some $n$, then $\dim C(L'_n)>\dim C(L)$, and we are done. If $\mathfrak tAng\subseteq An\,C(L)$ for all $n\in\mathcal N$, then $V=C(L)g^{-1}$ contains $\mathfrak t$ by Step 3, and it contains $(An)^{-1}X(An)=n^{-1}Yn$ for all $n\in\mathcal N$, with $X$ and $Y$ as in Step 4(a). By Step 4(b) $V=\kk^{q\times q}$, so $C(L)=Vg$ is everything, a contradiction. This proves the lemma.
\end{proof}

The bound $q^2-q$ in Lemma~\ref{unb:lem-dense} is attained by transvections. For $A=I+E_{12}$, every element of $\mathcal NA\mathcal N$ has the form $M(I+cE)$ with $M\in\mathcal N$, $c\in\kk$ and $E$ a matrix unit, so each further factor adds at most one parameter, and $\dim\mathcal X_r\le q+r$.

The next lemma is Lemma~\ref{unb:lem-test} for blocks whose orders differ, tested at one common height.

\begin{lemma}[List test at a common height]\label{unb:lem-test-common}
There is an absolute $m_0$ with the following property. Let $m\ge m_0$, and define $V_-$ with the height $L=3/\sqrt m$. Let $j$ be an integer with $0.98m\le j\le m$, let $\varphi_1,\dots,\varphi_j\in\kk\setminus\{0,1\}$ and $W=M_{\varphi_1}\otimes\dots\otimes M_{\varphi_j}$, and put $n=2^j$, $U=[\,I_n\ W\,]$ and $\varepsilon=2^{-100}$. Every linear map $Q$ on the vector leg of rank at least $(1-\varepsilon)n$ satisfies $V_-(QU)\ge1.8n$.
\end{lemma}

\begin{proof}
We follow the proof of Lemma~\ref{unb:lem-test} at this height. Let $G=\diag(-\varphi_1,1)\otimes\dots\otimes\diag(-\varphi_j,1)$. As there, $W$ is symmetric, $W^{\mathsf T}GW$ is diagonal and invertible, and $GW$ and $WG$ are Kronecker products of $j$ matrices of size $2\times2$ with nonzero entries and nonzero determinant. Since Theorem~\ref{lin:thm-kron} holds at every height, each of $GW$ and $WG$ has price $2\delta j$ on $S$, that is, value $n2^a$ with $a=j(2\delta-\Delta)/\Delta$, and the proof of Lemma~\ref{unb:lem-test} gives
\[
  \frac{V_-(U)}{n}\ \ge\ \frac12\bigl(2(1-2^{-a})\bigr)^{\Delta/\delta}.
\]
Here
\[
  \frac{m(2\delta-\Delta)}{\Delta}=\frac9{\bigl(\sqrt{1+9/m}+1\bigr)\bigl(1+3/\sqrt m\bigr)}
\]
increases to $9/2$ as $m\to\infty$, and $\Delta/\delta$ increases to $2$. Since $a\ge0.98\,m(2\delta-\Delta)/\Delta$ and $2(1-2^{-0.98\cdot9/2})^2>1.81$, the right-hand side is at least $1.81$ for all large $m$, uniformly in $j$; numerically this holds for all $m\ge99000$.

For the second part, the proof of~\cite[Lemma~3.1]{OAI:The-logarithmic-exponent-of-finite-Fourier-transforms-November-24-2026} chooses a linear map $E$ such that $EQ$ projects onto a complement of $\ker Q$, and puts $U'=(I-EQ)U$, whose rank is at most $n-\rank Q\le\varepsilon n$. If $U'\ne0$, a supplier halfway between $O$ and the midpoint of the left side gives
\[
  \delta\log V_-(U')\ \le\ \tau(j+1)+\tfrac14(j-100),\qquad\tau=\tfrac L2+\sqrt{\tfrac1{16}+\tfrac{L^2}4},
\]
where $\tau$ is the semiperimeter of the triangle formed by the supplier and the two left corners. The function $g(L)=L^2/2-(\tau+1/4-\delta)$ satisfies $g(0)=0$ and
\[
  g'(L)=L-\frac{L/4}{\sqrt{1/16+L^2/4}}+\frac{L/2}{\sqrt{1+L^2}}\ \ge\ 0,
\]
because $\sqrt{1/16+L^2/4}\ge1/4$. So $\tau+1/4-\delta\le L^2/2$, and since $j\le m$ and $L^2=9/m$,
\[
  \delta\log V_-(U')\ \le\ \delta j+\tfrac92+\tau-25.
\]
Hence $V_-(U')\le n2^{(\tau-20.5)/\delta}<10^{-11}n$ for $m\ge10^3$. Since $U=EQU+U'$, subadditivity and restriction at $O$ give $V_-(U)\le V_-(QU)+V_-(U')$, and so $V_-(QU)\ge1.8n$ for all large $m$; by the numerical bound above, one can take $m_0=99000$.
\end{proof}

\begin{proposition}[Block sums of $2\times2$ cores]\label{unb:prop-blocks}
Let $q\ge2$, and let $B\in GL_q(\kk)$ be a block sum of $r\ge1$ matrices of size $2\times2$ with nonzero entries and nonzero determinant and of $q-2r$ matrices of size $1\times1$. Let $m_0$ be the constant of Lemma~\ref{unb:lem-test-common}, put $m_1=\max(m_0,112897)$, which is numerically about $1.13\cdot10^5$, and let $k\ge k_0(q)=\max(2451q^2,\lceil qm_1/2\rceil)$. If $B^{\otimes k}\in\overline{\mathcal C_s(q^k)}$, then
\[
  s\ \ge\ c\,q^k\sqrt k,\qquad c=\frac{2^{-100}\cdot0.72}{1600}\sqrt{\frac2q}.
\]
\end{proposition}

For even $q$ and $r=q/2$, the proposition follows from Theorem~\ref{unb:thm-nondeg} directly, for every $k\ge1$ and with the constant $c_0$: after a permutation, $B^{\otimes k}$ is the direct sum of $r^k$ Kronecker products of $k$ matrices of size $2\times2$ with nonzero entries and nonzero determinant. In general the blocks of $B^{\otimes k}$ have different orders, and we test them at one common height.

\begin{proof}
Write $[q]=I_1\sqcup\dots\sqcup I_r\sqcup I_0$, where $|I_a|=2$ and $B$ acts on $I_a$ as a $2\times2$ matrix $B_a$ with nonzero entries and nonzero determinant for $1\le a\le r$, and where $B$ acts on $I_0$, of size $q_0=q-2r$, as an invertible diagonal matrix $\diag(\lambda_z)_{z\in I_0}$.

\emph{Step 1: the blocks.} After a permutation of rows and columns, $B^{\otimes k}$ is block diagonal. Its blocks are indexed by triples $(S,\gamma,z)$ with $S\subseteq[k]$, $\gamma\colon S\to[r]$ and $z\in I_0^{[k]\setminus S}$. The block $(S,\gamma,z)$ has the row and column set $\{x\in[q]^k:x_i\in I_{\gamma(i)}\text{ for }i\in S,\ x_i=z_i\text{ for }i\notin S\}$, and it equals $\prod_{i\notin S}\lambda_{z_i}\cdot\bigotimes_{i\in S}B_{\gamma(i)}$. Indeed, if the entry of $B^{\otimes k}$ at $(x,y)$ is nonzero, then for each $i$ either $x_i$ and $y_i$ lie in a common $I_a$ with $a\ge1$, or $x_i=y_i\in I_0$. We say that the block $(S,\gamma,z)$ has level $|S|$. The blocks of level $j$ have total size $\binom kj(2r)^jq_0^{k-j}=q^k\Pr[X=j]$, where $X\sim\mathrm{Bin}(k,2r/q)$.

\emph{Step 2: the window.} Put $j_0=2rk/q$, $\mathcal W=\{j\in\{0,\dots,k\}:|j-j_0|\le\sqrt k\}$ and $J^*=\max\mathcal W$. By Hoeffding's inequality~\cite{M-Hoeffding}, the blocks with level in $\mathcal W$ have total size $h\ge(1-2e^{-2})q^k>0.72\,q^k$. Since $\lceil j_0\rceil\in\mathcal W$, we have $j_0\le J^*\le j_0+\sqrt k$. Every $j\in\mathcal W$ satisfies $j/J^*\ge(j_0-\sqrt k)/(j_0+\sqrt k)$, which is at least $0.98$ when $j_0\ge99\sqrt k$; this holds for $k\ge2451q^2$, because $j_0\ge2k/q$.

\emph{Step 3: restriction and normalization.} Restricting a system to a set of inputs and a set of outputs does not increase its number of states, since setting the other inputs to zero keeps the state equations uniquely solvable. Restriction is a linear map, so it maps closures into closures. With Lemma~\ref{unb:lem-prod}(a) for the permutation of Step~1, restricting $B^{\otimes k}$ to the rows and columns of the blocks with level in $\mathcal W$ therefore gives a block diagonal matrix $\bigoplus_bT_b\in\overline{\mathcal C_s(h)}$. By~\eqref{lin:eq-normal}, each $T_b$ equals $\Lambda_bW_b\Lambda'_b$ with invertible diagonal $\Lambda_b,\Lambda'_b$ and $W_b=\bigotimes_{i\le j_b}M_{\varphi_{b,i}}$, where $\varphi_{b,i}\in\kk\setminus\{0,1\}$ and $j_b$ is the level of the block. By Lemma~\ref{unb:lem-prod}(a), $\mathcal T=\bigoplus_bW_b\in\overline{\mathcal C_s(h)}$. Each $W_b$ is symmetric, and $0.98J^*\le j_b\le J^*$ when $k\ge2451q^2$.

\emph{Step 4: lists.} Put $L=3/\sqrt{J^*}$, $p=L/\delta$, $d=\lceil\sqrt{J^*}/8\rceil$ and $h_d=dh$. The map $M\mapsto[\,I_{h_d}\ (I_d\otimes M)^{\mathsf T}\,]$ is affine, hence continuous. By Lemma~\ref{unb:bb-time} it maps $\mathcal C_s(h)$, and hence $\overline{\mathcal C_s(h)}$, into the closure of the sums of a matrix of rank at most $s$ and a matrix with at most $t=h_d(1+d2^{d-1})$ nonzero entries: transposition preserves the number of nonzero entries, and the identity adds $h_d$ of them. At $M=\mathcal T$ its value is, up to a permutation of the columns, the direct sum of $d$ copies of each $U_b=[\,I\ W_b\,]$; the permutation is a local map on the label legs and preserves list values. Lemma~\ref{unb:bb-quotient} and its proof hold verbatim at every fixed height $L>0$, with $p=L/\delta\in(0,1)$: the proof uses the height only through the price $L\log t_i$ of a wire between the two label sites and through the concavity of $t\mapsto t^p$, and the orders of the blocks, which may differ, play no role. If $s<h_d$, the lemma at the height $L=3/\sqrt{J^*}$ gives matrices $Q_b$, one for each of the $d$ copies of each block, with
\[
  \sum_b\bigl(2^{j_b}-\rank Q_b\bigr)\ \le\ s,\qquad\sum_bV_-(Q_bU_b)\ \le\ h_d(t/h_d)^p,
\]
where the sums run over all copies.

\emph{Step 5: the contradiction.} Suppose that $s\le\varepsilon h_d/200$, where $\varepsilon=2^{-100}$; then $s<h_d$. The copies with $\rank Q_b<(1-\varepsilon)2^{j_b}$ have total size less than $h_d/200$, since $\varepsilon$ times their total size is less than the sum of the rank deficits, which is at most $s$. Since $k\ge k_0(q)$, we have $J^*\ge j_0\ge2k/q\ge m_1$, and Lemma~\ref{unb:lem-test-common} with $m=J^*$ gives $V_-(Q_bU_b)\ge1.8\cdot2^{j_b}$ for every other copy. So the total list value is at least $1.8\cdot\frac{199}{200}h_d>1.79h_d$. On the other hand, $(t/h_d)^p=(1+d2^{d-1})^p\to2^{3/4}<1.79$ as $J^*\to\infty$, since $p\sqrt{J^*}\to6$ and hence $p(d-1+\log d)\to3/4$. Numerically the bound is below $1.79$ for all $J^*\ge112897$ (the ceiling in $d$ makes the bound non-monotone: it is $1.7932$ at $J^*=102401$). This contradiction shows that $s>\varepsilon h_d/200$.

\emph{Step 6: conclusion.} Hence $s>\varepsilon dh/200\ge0.72\,\varepsilon\,q^k\sqrt{J^*}/1600$, and $J^*\ge j_0\ge2k/q$ gives $s\ge c\,q^k\sqrt k$.
\end{proof}

\begin{theorem}[Kronecker powers of every size]\label{unb:thm-q}
Let $K$ be a field, let $q\ge2$, and let $A\in GL_q(K)$ be nonmonomial. There is $c_q>0$, depending only on $q$, such that $A^{\otimes k}\in\overline{\mathcal C_s(q^k)}$ implies $s\ge c_q\,q^k\sqrt k$, for every $k\ge1$ if $q$ is even and for every $k\ge k_0(q)$ if $q$ is odd, with $k_0(q)$ as in Proposition~\ref{unb:prop-blocks}. In particular there is $c'_q>0$, depending only on $q$, such that $C_K(A^{\otimes k})\ge c'_q\,q^k\sqrt k$ for every $k\ge1$.
\end{theorem}

\begin{proof}
Put $R=q^2-q$ and suppose that $A^{\otimes k}\in\overline{\mathcal C_s(q^k)}$, so that $A\in\mathcal K_s$ in the notation of Lemma~\ref{unb:lem-prod}(c). By Lemma~\ref{unb:lem-prod}(c) and Lemma~\ref{unb:lem-dense} with $r=R$,
\[
  \kk^{q\times q}=\overline{(\mathcal NA\mathcal N)^R}\subseteq\mathcal K_{Rs},
\]
that is, $B^{\otimes k}\in\overline{\mathcal C_{Rs}(q^k)}$ for every $B\in\kk^{q\times q}$. Fix $\varphi\in\kk\setminus\{0,1\}$.

If $q$ is even, let $B_0=I_{q/2}\otimes M_\varphi$. A permutation of the coordinates carries $B_0^{\otimes k}$ to $I_{(q/2)^k}\otimes M_\varphi^{\otimes k}$, the direct sum of $J=(q/2)^k$ copies of $M_\varphi^{\otimes k}$, and by Lemma~\ref{unb:lem-prod}(a) this direct sum lies in $\overline{\mathcal C_{Rs}(q^k)}$. Theorem~\ref{unb:thm-nondeg} over the field $\kk$, with this $J$, with $N=2^k$ and with zero corrections, gives $Rs\ge c_0J2^k\sqrt k=c_0q^k\sqrt k$.

If $q$ is odd, let $B_0=(I_{(q-1)/2}\otimes M_\varphi)\oplus(1)$, a block sum of $(q-1)/2\ge1$ matrices of size $2\times2$ with nonzero entries and nonzero determinant and of one matrix of size $1\times1$. Proposition~\ref{unb:prop-blocks} gives $Rs\ge c\,q^k\sqrt k$ for $k\ge k_0(q)$.

So $c_q=c_0/R$ for even $q$ and $c_q=c/R$ for odd $q$, with $c$ the constant of Proposition~\ref{unb:prop-blocks}, have the stated property. For odd $q$ and $1\le k<k_0(q)$ we use $s\ge1$: the set $\mathcal C_0(q^k)$ consists of the matrices with at most one nonzero entry in each row, so it is a finite union of linear subspaces and hence closed, and it contains no invertible nonmonomial matrix such as $A^{\otimes k}$. Hence $s\ge c'_q\,q^k\sqrt k$ for every $k\ge1$, with $c'_q=c_q$ for even $q$ and $c'_q=\min(c_q,q^{-k_0(q)}k_0(q)^{-1/2})$ for odd $q$. A circuit over $K$ with $s$ gates is a system over $\kk$ with $s$ states, which gives the bound for $C_K$.
\end{proof}

Together with Corollary~\ref{unb:cor-kron}, Theorem~\ref{unb:thm-q} gives $C_K(A^{\otimes k})=q^k k^{1/2\pm o(1)}$ for every field $K$ and every invertible nonmonomial $A\in K^{q\times q}$. The factors of the Kronecker product may also differ.

\begin{corollary}[Mixed products]\label{unb:cor-mixed}
Let $K$ be a field, let $q\ge2$, and let $A_1,\dots,A_k\in GL_q(K)$ be nonmonomial. Then Theorem~\ref{unb:thm-q} holds for $A_1\otimes\dots\otimes A_k$ in place of $A^{\otimes k}$, with the same constants.
\end{corollary}

\begin{proof}
Let $R=q^2-q$. For $s\ge0$ let $\mathcal K'_s$ be the set of tuples $(B_1,\dots,B_k)\in(\kk^{q\times q})^k$ with $B_1\otimes\dots\otimes B_k\in\overline{\mathcal C_s(q^k)}$. The proof of Lemma~\ref{unb:lem-prod}(c) shows that $\mathcal K'_s$ is closed and invariant under multiplication by tuples in $\mathcal N^k$, factor by factor and on both sides, and that the factorwise product of a tuple in $\mathcal K'_{s_1}$ and a tuple in $\mathcal K'_{s_2}$ lies in $\mathcal K'_{s_1+s_2}$. If $(A_1,\dots,A_k)\in\mathcal K'_s$, then $\mathcal K'_{Rs}$ therefore contains $\prod_i(\mathcal NA_i\mathcal N)^R$ and its closure. By the argument for $\overline{Y_1}\times\overline{Y_2}\subseteq\overline{Y_1\times Y_2}$ in the proof of Lemma~\ref{unb:lem-prod}(b) and by Lemma~\ref{unb:lem-dense}, this closure contains $\prod_i\overline{(\mathcal NA_i\mathcal N)^R}=(\kk^{q\times q})^k$. Take every $B_i$ equal to the matrix $B_0$ of the proof of Theorem~\ref{unb:thm-q} and conclude as there; for small $k$, note that $A_1\otimes\dots\otimes A_k$ is invertible and not monomial.
\end{proof}

For even $q$, monomial factors may also be mixed in. Suppose that exactly $k'\ge1$ of the factors $A_1,\dots,A_k\in GL_q(K)$ are nonmonomial and that the others are monomial. Then $A_1\otimes\dots\otimes A_k\in\overline{\mathcal C_s(q^k)}$ implies $s\ge(c_0/(q^2-q))\,q^k\sqrt{k'}$. Indeed, $(\mathcal NA_i\mathcal N)^R=\mathcal N$ contains $A_i$ when $A_i$ is monomial, so the argument above allows $B_i=A_i$ for the monomial factors and $B_i=I_{q/2}\otimes M_\varphi$ for the others. After a permutation, $B_1\otimes\dots\otimes B_k$ is $P\otimes I_{(q/2)^{k'}}\otimes M_\varphi^{\otimes k'}$ with $P$ monomial of order $q^{k-k'}$. Since $P\otimes Y=(P\otimes I)(I\otimes Y)$, Lemma~\ref{unb:lem-prod}(a) removes $P$, and what remains is the direct sum of $J=q^{k-k'}(q/2)^{k'}$ copies of $M_\varphi^{\otimes k'}$. Theorem~\ref{unb:thm-nondeg} with $k'$ in place of $k$ gives $(q^2-q)s\ge c_0J2^{k'}\sqrt{k'}=c_0q^k\sqrt{k'}$.

For $q=2$, the factorization of Lemma~\ref{lin:lem-factor} is an explicit, exact instance of Lemma~\ref{unb:lem-dense}, with $A=R_1$ and $r=2=q^2-q$: it writes $\Mphi$ itself, and not only a dense set of matrices, as a product of two monomial transforms of $R_1$. For $q=2$ the constant $c_0/2$ of Theorem~\ref{unb:thm-q} is the constant $c_1$ of Theorem~\ref{unb:thm-disj}, which is obtained there through this factorization, and Corollary~\ref{unb:cor-mixed} covers Kronecker products that mix $2\times2$ factors with and without a zero entry.

We do not claim robust forms of Theorem~\ref{unb:thm-q} and Corollary~\ref{unb:cor-mixed}: the product of two matrices with low-rank and sparse corrections is not such a matrix with comparable parameters, so the corrections of Theorem~\ref{unb:thm-nondeg}, and with them the rigidity bounds of Section~\ref{unb:sec-rig}, do not carry over. These results cover neither singular $A$, for which the bound can fail (if $A$ has rank one, then $C_K(A^{\otimes k})<q^k$), nor Kronecker products of factors of different sizes. For $2\times2$ factors with nonzero entries, Theorem~\ref{unb:thm-nondeg} keeps its absolute constants and its robust form.

\subsection{Shifting and multiplication}\label{unb:sec-shift}

Afshani, Freksen, Kamma and Larsen~\cite{unb-AFKL19} proved that if network coding gives no advantage over multicommodity flow in undirected graphs, as conjectured by Li and Li~\cite{unb-LL04}, then Boolean circuits of bounded fan-in and bounded fan-out need $\Omega(n\log n)$ gates to shift an $n$-bit string by an amount given as input, and hence to multiply two $n$-bit integers. The conjecture has since been refuted~\cite{unb-BH26,unb-ZLL26}. For fields without ports, \cite[Lemma~4.1]{OAI:The-matrix-multiplication-exponent-is-nine-fourths-November-24-2026} is a routing bound of the same kind that allows arbitrary coding, with $\sqrt{\log q}$ in place of $\log q$. Weis~\cite{unb-Weis26} observed that if some finite field has no ports, this lemma gives $\Omega(r\sqrt{\log r})$ gates for the cyclic shift of $r$ bits, and by the reduction of~\cite{unb-AFKL19} also for integer multiplication. For XOR circuits and one fixed operand, Cruz~\cite{unb-Cru26} derives from~\cite[Theorems~1.1 and~1.2]{OAI:The-logarithmic-exponent-of-finite-Fourier-transforms-November-24-2026} that multiplication by a suitable fixed polynomial over~$\F_2$, modulo $X^m$ or $X^m-1$, needs $\Omega(m\sqrt{\log m})$ gates. The tape lower bound of~\cite{OAI:The-logarithmic-exponent-of-integer-multiplication-on-tapes-November-24-2026} does not give circuit bounds of this size, since simulating a circuit by a tape machine loses more than the factor at stake.

In this subsection we prove these bounds when characteristic zero admits no ports, and hence under the variable-count Weak Exponential Time Hypothesis, in the form stated in~\cite{OAI:The-logarithmic-exponent-of-integer-multiplication-on-tapes-November-24-2026}. The proof uses only the results of~\cite{OAI:The-logarithmic-exponent-of-integer-multiplication-on-tapes-November-24-2026} quoted below and allows networks of any bounded degree (Theorem~\ref{unb:thm-netshift}). We extend the bounds to the non-cyclic shift and to multiplication over~$\F_2$ (Corollaries~\ref{unb:cor-shift} and~\ref{unb:cor-mult}). Together with the formal multiplication algorithm of~\cite{OAI:The-logarithmic-exponent-of-finite-Fourier-transforms-November-24-2026}, or for integer multiplication with the circuits of Zhou~\cite{unb-Zho26K}, they determine the logarithmic exponent of all four problems in the Boolean circuit model: it is exactly $1/2$ (Corollary~\ref{unb:cor-weth}). If characteristic zero admits ports, the algorithm of~\cite[Theorem~7.1]{OAI:The-logarithmic-exponent-of-integer-multiplication-on-tapes-November-24-2026} gives instead a superlinear polynomial circuit lower bound for $\mathsf E^{\mathsf{NP}}$ (Corollary~\ref{unb:thm-shiftdich}).

In this subsection, circuits are Boolean circuits: they have fan-in at most two, arbitrary binary gates and unbounded fan-out, and size counts gates. For a problem $f=(f_n)$ we write $s_f(n)$ for the minimum size of a circuit computing $f_n$.

\subsubsection{Problems, networks and imported results}\label{unb:sec-shift-prelim}

The four problems are as follows.
\begin{itemize}
\item The \emph{cyclic shift} $\mathrm{SHIFT}_n$ takes $x\in\{0,1\}^n$ and $s\in\{0,\dots,n-1\}$, given in binary on $\lceil\log_2n\rceil$ inputs, and outputs $y\in\{0,1\}^n$ with $y_k=x_{(k-s)\bmod n}$. Inputs that encode a value $s\ge n$ are don't-cares.
\item The \emph{non-cyclic shift} has the same inputs and $2n$ outputs: $y_k=x_{k-s}$ for $s\le k<s+n$ and $y_k=0$ otherwise. This is the shifting problem of~\cite[Theorem~2]{unb-AFKL19}.
\item \emph{Multiplication over $\F_2$} takes two polynomials of degree less than $n$ over $\F_2$ and returns the $2n-1$ coefficients of their product.
\item \emph{Integer multiplication} takes two $n$-bit integers and returns their $2n$-bit product.
\end{itemize}

We use rational tensor networks in the sense of~\cite[Section~7.1]{OAI:The-logarithmic-exponent-of-integer-multiplication-on-tapes-November-24-2026}. A network is a multigraph whose edges carry bit strings; here every edge has width one. Each vertex carries a \emph{vertex table}, a rational coefficient for each tuple of incident strings and external indices. To contract, fix the external indices, multiply the table entries and sum over all internal strings. For two external one-bit labels $a$ and $t$, the \emph{equality wire} $\mathrm{EQ}(a,t)$ is the tensor with entries $1$ at $(0,0)$ and $(1,1)$ and $0$ elsewhere.

Prices come from Strassen's asymptotic spectrum, through the Euclidean geometry of~\cite{OAI:Euclidean-geometry-in-the-asymptotic-spectrum-of-tensors-November-24-2026}. A placement puts the vertices of a network in a metric space of the class $\mathcal{X}$ of~\cite{OAI:The-logarithmic-exponent-of-integer-multiplication-on-tapes-November-24-2026}, in which a one-bit wire between two sites costs their distance. We quote the definitions and results we use. In quotations, some citation markers of the original are omitted without notice, and $[\dots]$ marks other omissions.

\begin{cited}{\cite[Section~7.1]{OAI:The-logarithmic-exponent-of-integer-multiplication-on-tapes-November-24-2026}}
``A spectral point in Strassen's asymptotic spectrum takes nonnegative real values, preserves zero, one, direct sums and tensor products, and is monotone under a linear map at each site. Its base-two logarithm, with a positive normalization, is a price. The prices of one-bit wires give a pseudometric on the sites. Thus a $q$-bit wire between two sites at distance $d$ costs $qd$.

We use the class $\mathcal{X}$ of complete CAT(0) spaces carrying compatible spectral prices for rational tensors on all finite subsets, with their distances given by the wire prices.''
\end{cited}

\begin{lemma}[Price comparison {\cite[Section~7.1]{OAI:The-logarithmic-exponent-of-integer-multiplication-on-tapes-November-24-2026}}]\label{unb:lem-price}
``Place each vertex $u$ at $x_u$ in a member of $\mathcal{X}$. Applying the vertex tables as local maps to the product of the edge wires gives the contraction. Tables at coincident sites can be applied jointly. It follows by monotonicity and additivity of the price that any product of equality wires obtained in this way costs at most $\sum_{e=uv}q_e\,d(x_u,x_v)$.''
\end{lemma}

\begin{cited}{Ports \cite[Section~7.1]{OAI:The-logarithmic-exponent-of-integer-multiplication-on-tapes-November-24-2026}}
``Characteristic zero admits ports when there are symmetric regular multigraphs of arbitrarily large order, with a common bound on their degrees, and a constant $C$ such that $\mathbb{E}\,d(x_U,x_V)^2\le C\,\mathbb{E}\,d(x_I,x_J)^2$ for every placement of every such graph in $\mathcal{X}$. Here $U,V$ are independent uniform vertices and $(I,J)$ is a uniform directed arc, with a diagonal arc counted once in the degree.''
\end{cited}

\begin{cited}{Variable-count Weak ETH \cite[Section~1]{OAI:The-logarithmic-exponent-of-integer-multiplication-on-tapes-November-24-2026}}
``It says that for no fixed $0<\delta<1$ can a deterministic algorithm decide $3$-SAT on $v$ variables in time $2^{O(v^{1-\delta})}$ times a polynomial in the input length.''
\end{cited}
The algorithm of~\cite{OAI:The-Exponential-Time-Hypothesis-is-False-October-25-2026} that refutes the Exponential Time Hypothesis runs, up to polynomial factors, in time $2^{v/(\log v)^{1/2+o(1)}}$. This, and even any running time $2^{O(v/\log v)}$, is compatible with Weak ETH. The paper~\cite{OAI:The-logarithmic-exponent-of-integer-multiplication-on-tapes-November-24-2026} credits the hypothesis to~\cite{unb-MIT26,unb-SH90} and notes that it is equivalent to the Stearns--Hunt hypothesis for CNF satisfiability~\cite[Theorem~2.4]{unb-MIT26}.

\begin{theorem}[{\cite[Theorem~7.1]{OAI:The-logarithmic-exponent-of-integer-multiplication-on-tapes-November-24-2026}}]\label{unb:thm-int71}
``If characteristic zero admits ports, then for some $\delta>0$ a deterministic algorithm decides $3$-SAT on $v$ variables in $2^{O(v^{1-\delta})}$ bit operations times a polynomial in the input length. In particular, under variable-count Weak ETH, characteristic zero does not admit ports.''
\end{theorem}

\begin{lemma}[Short edges and distant terminals {\cite[Lemma~8.2]{OAI:The-logarithmic-exponent-of-integer-multiplication-on-tapes-November-24-2026}}]\label{unb:lem-place}
``Assume Weak ETH. Let a multigraph have $P_0$ vertices, maximum degree $D$, and edge widths at most $Db$. For all sufficiently large $P_0$ there is a placement in some $X\in\mathcal{X}$ and a point $o\in X$ with the following properties. Write $P$ for the least power of two at least $P_0$. All constants below depend only on $D$.
\[
\begin{aligned}
S&\le C_DbP/\sqrt{\log P},&&\text{(8.2)}\\
\mathbb{E}_{a\in A,\,t\in B}\bigl(d(x_a,x_t)-1\bigr)^2&\le C_DP/(N\log P),&&\text{(8.3)}
\end{aligned}
\]
[\dots] Here $A,B$ are any two lists of $N$ vertices distinct within each list, the draws from the two lists are independent and uniform [\dots]. These bounds are uniform over the lists [\dots]''
\end{lemma}
Here ``Weak ETH'' is the variable-count form, and (8.2) and (8.3) are the equation numbers of~\cite{OAI:The-logarithmic-exponent-of-integer-multiplication-on-tapes-November-24-2026}. The quantity $S=\sum_e q_e\,d(x_u,x_v)$ is the total wire length of the placement, where $q_e$ is the width of the edge $e=uv$. The omitted bound (8.4), on distances to the point $o$, is not used. The placement depends on the multigraph only, not on any vertex tables.

\begin{theorem}[{\cite[Theorem~7.1]{OAI:The-logarithmic-exponent-of-finite-Fourier-transforms-November-24-2026}}]\label{unb:thm-dft71}
``For every $\alpha>1/2$, a division-free circuit over $K$ computes the $2n-1$ coefficients of the product of two length-$n$ polynomials in $O_\alpha(n(1+\log n)^\alpha)$ binary additions, subtractions and multiplications. The count includes multiplication by prescribed scalars and the implied constant is uniform over all fields $K$.''
\end{theorem}

Lemma~\ref{unb:lem-place} needs Weak ETH only for Theorem~\ref{unb:thm-int71}.

\begin{lemma}\label{unb:lem-noports}
If characteristic zero admits no ports, the conclusions of Lemma~\ref{unb:lem-place} hold.
\end{lemma}

\begin{proof}
The proof of~\cite[Lemma~8.2]{OAI:The-logarithmic-exponent-of-integer-multiplication-on-tapes-November-24-2026} uses its hypothesis once: ``Under Weak ETH (Theorem~7.1), the logarithmic obstruction [49, Theorem~4.2] [\dots] applies to $\mathcal{X}$ (a class of Hadamard spaces without ports).'' Here [49] is~\cite{OAI:Circuit-lower-bounds-for-Hamiltonian-cycle-and-the-permanent-November-24-2026}, whose Theorem~4.2 reads: ``Let $P$ be the walk on a $d$-regular multigraph with $n\ge2$ vertices, $d\ge1$, and uniform stationary law $\pi$. Suppose that $V_\pi(x)\le\beta E_P(x)$ for every placement $x$ in every member of a class of Hadamard spaces without ports. Then $\beta\ge c\log n/\log(d+1)$ for an absolute constant $c>0$.''

So Weak ETH is used only to know, through Theorem~\ref{unb:thm-int71}, that the members of $\mathcal{X}$ form a class of Hadamard spaces without ports. The members of $\mathcal{X}$ are complete CAT(0) spaces, and the notion of ports in~\cite{OAI:The-logarithmic-exponent-of-integer-multiplication-on-tapes-November-24-2026} is that of~\cite{OAI:Circuit-lower-bounds-for-Hamiltonian-cycle-and-the-permanent-November-24-2026} and~\cite[Definition~11.1]{OAI:Euclidean-geometry-in-the-asymptotic-spectrum-of-tensors-November-24-2026}: a single-degree family of port graphs has bounded degree, and conversely a bounded-degree family can be made regular of a single degree by adding holding arcs. Hence the assumption that characteristic zero admits no ports gives the same conclusion. The remaining steps of the proof of~\cite[Lemma~8.2]{OAI:The-logarithmic-exponent-of-integer-multiplication-on-tapes-November-24-2026} superimpose an expander on the multigraph, rescale the placement, and apply the Cauchy--Schwarz inequality, the scalar Poincar\'e inequality of the expander and the density of the lists. None of them uses a hypothesis.
\end{proof}

\subsubsection{Networks that realize every cyclic shift}\label{unb:sec-shift-networks}

A network that realizes one fixed permutation of its terminals gives no lower bound: wiring each input terminal directly to its target makes every demanded distance zero. A network for shifting, however, realizes all $n$ cyclic shifts with one graph, and over all shifts the demanded pairs $(j,j+s)$ cover every pair of terminals exactly once. Lemma~\ref{unb:lem-place} gives a placement, depending on the graph only, in which the wires are short in total and the terminals are typically far apart. The price comparison turns this into a lower bound on the number of vertices.

\begin{theorem}[Networks realizing every cyclic shift]\label{unb:thm-netshift}
Assume that characteristic zero admits no ports. For every $D$ there are $c_D>0$ and $n_D$ with the following property for every $n\ge n_D$. Let $G$ be a multigraph of maximum degree at most $D$ containing $2n$ pairwise distinct vertices $a_0,\dots,a_{n-1}$ and $t_0,\dots,t_{n-1}$, the terminals. Suppose that for every $s\in\Z/n$ there are rational vertex tables on $G$, with one-bit edges and one external bit at each terminal, whose contraction equals
\[
  \sum_{w\in\{0,1\}^n} e_w\otimes e_{\mathrm{shift}_s(w)},\qquad \mathrm{shift}_s(w)_k=w_{(k-s)\bmod n},
\]
where $e_w$ is the basis vector of the external bits at $a_0,\dots,a_{n-1}$ and $e_{\mathrm{shift}_s(w)}$ that at $t_0,\dots,t_{n-1}$. The tables may depend on $s$; the graph may not. Then $G$ has at least $c_D\,n\sqrt{\log n}$ vertices.
\end{theorem}

\begin{proof}
By Lemma~\ref{unb:lem-noports}, Lemma~\ref{unb:lem-place} applies; let $C_D$ be its constant and put $\theta=1/(8C_D)$. Let $P_0$ be the number of vertices of $G$ and $P$ the least power of two with $P\ge P_0$. Since the terminals are distinct, $P_0\ge 2n$.

\emph{Placement.} Apply Lemma~\ref{unb:lem-place} to $G$ with $b=1$ and $N=n$, and with the lists $A=(a_0,\dots,a_{n-1})$ and $B=(t_0,\dots,t_{n-1})$, each of $n$ distinct vertices. For $n\ge n_D$, with $n_D$ large enough for the lemma, this gives a placement $u\mapsto x_u$ in a space of the class $\mathcal{X}$, built from the graph alone and therefore independent of $s$, with
\[
  S=\sum_{e=uv}d(x_u,x_v)\le C_D\frac{P}{\sqrt{\log P}},\qquad
  \mathop{\mathbb{E}}_{j,k}\bigl(d(x_{a_j},x_{t_k})-1\bigr)^2\le C_D\frac{P}{n\log P},
\]
where $j,k$ are independent and uniform in $\Z/n$.

\emph{One shift.} Fix $s$ and its tables. The edges are one-bit wires, so the product of the edge wires has price $S$, and by Lemma~\ref{unb:lem-price} the contraction has price at most $S$. The contraction $\sum_w e_w\otimes e_{\mathrm{shift}_s(w)}$ has entry one exactly when the bit at $t_{j+s}$ equals the bit at $a_j$ for every $j$, and zero otherwise. It is therefore the product $\bigotimes_j \mathrm{EQ}(a_j,t_{j+s})$ of $n$ equality wires. By additivity and the normalization of a one-bit wire, its price is $\sum_j d(x_{a_j},x_{t_{j+s}})$; this holds also when sites coincide or wires share sites. Hence
\[
  \sum_{j\in\Z/n} d(x_{a_j},x_{t_{j+s}})\le S\qquad\text{for every }s\in\Z/n.
\]

\emph{All shifts.} Average this inequality over $s$ uniform in $\Z/n$. For $j$ and $s$ independent and uniform, the pair $(j,j+s)$ is uniform on $(\Z/n)^2$, because the $n$ matchings $\{(j,j+s):j\in\Z/n\}$ tile $(\Z/n)^2$. Therefore
\[
  n\,\mathop{\mathbb{E}}_{j,k}d(x_{a_j},x_{t_k})\le S\le C_D\frac{P}{\sqrt{\log P}}.
\]
On the other hand, by the second bound of the placement and the Cauchy--Schwarz inequality,
\[
  \mathop{\mathbb{E}}_{j,k}d(x_{a_j},x_{t_k})\ \ge\ 1-\mathop{\mathbb{E}}_{j,k}\bigl\lvert d(x_{a_j},x_{t_k})-1\bigr\rvert\ \ge\ 1-\Bigl(C_D\frac{P}{n\log P}\Bigr)^{1/2}.
\]

\emph{Conclusion.} Suppose $P_0\le\theta\,n\sqrt{\log n}$. Then $n\le P_0\le P\le 2P_0$, so $\log P\ge\log n$, hence $P/\sqrt{\log P}\le 2\theta n$ and $P/(n\log P)\le 2\theta/\sqrt{\log n}$. Since $2C_D\theta=1/4$, the two displays give
\[
  n\Bigl(1-\tfrac12(\log n)^{-1/4}\Bigr)\le \tfrac14\,n,
\]
which is false for $n\ge2$. So $P_0>\theta\,n\sqrt{\log n}$, and the theorem holds with $c_D=\theta$.
\end{proof}

\begin{remark}\label{unb:rem-omega}
Over a field without ports and for trivalent networks, Theorem~\ref{unb:thm-netshift} is a case of~\cite[Lemma~4.1]{OAI:The-matrix-multiplication-exponent-is-nine-fourths-November-24-2026}: take the uniform distribution on the cyclic shifts, so that each input has a uniform destination among $q=n$ outputs. Weis~\cite{unb-Weis26} derived from that lemma the Boolean consequences for the cyclic shift and integer multiplication when some finite field has no ports. Weak ETH applies to the proof above through Theorem~\ref{unb:thm-int71}, and any bounded degree is allowed.
\end{remark}

\begin{remark}\label{unb:rem-coding}
The inequality $\sum_jd(x_{a_j},x_{t_{j+s}})\le S$ in the proof of Theorem~\ref{unb:thm-netshift} holds for arbitrary rational vertex tables, that is, for arbitrary local coding. It plays the role of the hypothesis that coding gives no advantage over routing in the argument of~\cite{unb-AFKL19}. The loss from $\log n$ to $\sqrt{\log n}$ is the gap between graph distances and the Euclidean prices of~\cite{OAI:Euclidean-geometry-in-the-asymptotic-spectrum-of-tensors-November-24-2026,OAI:The-logarithmic-exponent-of-integer-multiplication-on-tapes-November-24-2026}.
\end{remark}

\subsubsection{Circuits}\label{unb:sec-shift-circuits}

\begin{corollary}[Shifting]\label{unb:cor-shift}
Assume that characteristic zero admits no ports. There are $c>0$ and $n_0$ such that for all $n\ge n_0$:
\begin{enumerate}[label=\textup{(\alph*)}]
\item every Boolean circuit computing $\mathrm{SHIFT}_n$ has at least $c\,n\sqrt{\log n}$ gates;
\item the same holds for the non-cyclic shift;
\item the same holds for every circuit topology of fan-in at most two, with $n$ data inputs and $n$ outputs, that computes $\mathrm{shift}_s$ for every $s$ once gate functions depending on $s$ are chosen.
\end{enumerate}
\end{corollary}

\begin{proof}
(a) and (c). Let $C$ be a fan-in-two circuit with $g$ gates. Build a multigraph $G$ with one vertex per gate, per input bit $x_j$, per shift bit (none in case (c)), per constant source used (at most two), and per output $y_k$, the output vertex being joined by an edge to the node computing $y_k$. Replace every fan-out by a binary tree of copy vertices. There are at most as many copy vertices as consumer slots, and at most $2g+n$ consumer slots, so $G$ has $P_0\le 3g+3n+\lceil\log_2 n\rceil+2$ vertices and maximum degree $3$, counting external bits. The input and output terminals are $2n$ distinct vertices, also when an output is wired directly to an input.

For a shift $s$, assign tables as follows:
\begin{itemize}
\item a gate gets the $0/1$ indicator that every outgoing wire equals the gate function of the incoming wires (a gate with fan-out zero gets the constant table $1$);
\item a copy vertex gets equality;
\item the vertex of $x_j$ gets equality of its external bit with its outgoing wire, and the vertex of $y_k$ equality of its external bit with its incoming wire;
\item a constant source gets $e_0$ or $e_1$;
\item a shift-bit vertex gets the constant $e_{\sigma}$, where $\sigma$ is the corresponding bit of $s$. In case (c) the gate tables are those of the gate functions chosen for $s$.
\end{itemize}
Fix $s$ and an external assignment $(w,y)$. If $y=C(w,s)$ there is exactly one consistent internal labelling, the evaluation of $C$ on $(w,s)$; otherwise there is none. So the contraction is $\sum_w e_w\otimes e_{C(w,s)}=\sum_w e_w\otimes e_{\mathrm{shift}_s(w)}$, with coefficient one. Theorem~\ref{unb:thm-netshift} with $D=3$ gives $3g+3n+\lceil\log_2n\rceil+2\ge c_3\,n\sqrt{\log n}$, hence $g=\Omega(n\sqrt{\log n})$.

(b) A circuit for the non-cyclic shift outputs $y_0,\dots,y_{2n-1}$. Adding the $n$ gates $z_k=y_k\vee y_{k+n}$ gives a circuit for the cyclic shift, because at most one of the two positions carries a bit of $x$ and that position carries $x_{(k-s)\bmod n}$. So (b) follows from (a) at the cost of $n$ gates.
\end{proof}

Part~(c) fixes only the topology, as~\cite[Lemma~4.1]{OAI:The-matrix-multiplication-exponent-is-nine-fourths-November-24-2026} and the translation in~\cite{unb-Weis26} do.

\begin{remark}\label{unb:rem-fanin}
The same proof works for networks of maximum degree $D$ and wires of width $b$, with constants depending on $D$ and $b$. A gate of fan-in $f$ expands into $O(2^f)$ fan-in-two gates, so the lower bounds of Corollaries~\ref{unb:cor-shift} and~\ref{unb:cor-mult} also hold, under the same assumption and with constants depending on $f$, for circuits of any constant fan-in, the model of~\cite{unb-AFKL19}.
\end{remark}

Multiplying by a power of two shifts the bits of a number. Afshani, Freksen, Kamma and Larsen used this to transfer lower bounds from shifting to multiplication~\cite{unb-AFKL19}, and Weis used the same reduction~\cite{unb-Weis26}. A fold of $n$ gates turns the non-cyclic shift computed by the product into the cyclic shift.

\begin{corollary}[Multiplication]\label{unb:cor-mult}
Assume that characteristic zero admits no ports. There are $c>0$ and $n_0$ such that for $n\ge n_0$, every Boolean circuit for integer multiplication of two $n$-bit numbers, and every Boolean circuit for multiplication of two polynomials of degree less than $n$ over $\F_2$, has at least $c\,n\sqrt{\log n}$ gates. This holds even if the second operand is promised to be a power of $2$, respectively a monomial $z^s$.
\end{corollary}

\begin{proof}
Let $M$ be a circuit for the product. Given $x\in\{0,1\}^n$ and $s\in\{0,\dots,n-1\}$ on $\lceil\log_2n\rceil$ wires, compute the one-hot vector $u=e_s$ with a decoder of $2n+o(n)$ gates: decode the two halves of the bits of $s$ recursively and take the conjunctions of all pairs.

\emph{Integers.} Feed $x$ and $u$, the binary expansion of $2^s$, to $M$. The product bits are $c_k=x_{k-s}$ for $s\le k<s+n$ and $c_k=0$ otherwise; there are no carries. Output $y_k=c_k\vee c_{k+n}$ for $0\le k<n$. The two supports are disjoint, so $y_k=x_{(k-s)\bmod n}$.

\emph{Polynomials over $\F_2$.} Feed $x(z)$ and $u(z)=z^s$ to $M$ and output $y_k=c_k\oplus c_{k+n}$, with $c_{2n-1}:=0$.

In both cases a multiplication circuit of size $M(n)$ yields a circuit for $\mathrm{SHIFT}_n$ of size $M(n)+3n+o(n)$, and Corollary~\ref{unb:cor-shift}(a) applies.
\end{proof}

\subsubsection{Upper bounds and the logarithmic exponent}\label{unb:sec-shift-upper}

All these upper bounds follow from Theorem~\ref{unb:thm-dft71}, and the constructions use only $\mathsf{XOR}$ and $\mathsf{AND}$ gates and the constants $0,1$; any complete basis of binary gates changes size by a constant factor.

\begin{theorem}[Upper bounds]\label{unb:thm-shiftupper}
For every $\alpha>1/2$:
\begin{enumerate}[label=\textup{(\roman*)}]
\item multiplication of two polynomials of degree less than $n$ over $\F_2$, the cyclic shift and the non-cyclic shift have Boolean circuits of size $O_\alpha(n(1+\log n)^\alpha)$;
\item for $n\ge4$, there are Boolean circuits of size $O_\alpha(n(\log n)^\alpha(\log\log n)^2)$ for the multiplication of two $n$-bit integers.
\end{enumerate}
\end{theorem}

\begin{proof}
(i) \emph{Polynomials over $\F_2$.} Take $K=\F_2$ in Theorem~\ref{unb:thm-dft71}. A division-free circuit over $\F_2$ is a Boolean circuit: addition and subtraction are $\mathsf{XOR}$, multiplication is $\mathsf{AND}$, and multiplication by a prescribed scalar of $\F_2$ is the identity or the constant $0$. Scalars of extension fields are carried in base-field coordinates, as in~\cite{OAI:The-logarithmic-exponent-of-finite-Fourier-transforms-November-24-2026}, so every operation stays over $\F_2$. A circuit that computes the product formally also computes the right Boolean functions.

\emph{Shifts.} Compute the one-hot vector $u=e_s$ with $2n+o(n)$ gates as in the proof of Corollary~\ref{unb:cor-mult}, then $c(z)=x(z)\,u(z)$ over $\F_2$ with the circuit just described; here $u(z)=z^s$. For the non-cyclic shift output $c_0,\dots,c_{2n-1}$ with $c_{2n-1}:=0$. For the cyclic shift output $y_k=c_k\oplus c_{k+n}$ for $0\le k<n$. Since $c(z)=z^sx(z)$, we have $c_k=x_{k-s}$ for $s\le k\le s+n-1$ and $c_k=0$ otherwise, so $y_k=x_{(k-s)\bmod n}$. Both operands of the product vary, which is why the two-operand Theorem~\ref{unb:thm-dft71} is needed rather than an algorithm for a fixed convolution.

(ii) Let $b=\lceil\log_2n\rceil$ and $m=\lceil n/b\rceil$, and write the inputs as $a=\sum_i a_i2^{bi}$ and $a'=\sum_j a'_j2^{bj}$ with $0\le a_i,a'_j<2^b$. The integer convolution $c_k=\sum_{i+j=k}a_ia'_j$ satisfies $0\le c_k<m\,2^{2b}\le2^{3b}$. Hard-wire a prime $p$ with $2^{3b}<p<2^{3b+1}$; then $c_k\bmod p=c_k$. Apply Theorem~\ref{unb:thm-dft71} with $K=\mathbb{F}_p$ to the length-$m$ polynomials. This takes $O_\alpha(m(1+\log m)^\alpha)$ operations in $\mathbb{F}_p$, with a constant independent of $p$, which matters because $p$ grows with $n$. With $L=3b+1$, an addition or subtraction with one conditional correction costs $O(L)$ gates. A multiplication costs $O(L\log L\log\log L)$ gates with Sch\"onhage--Strassen circuits~\cite{unb-SS71,unb-Weg87} and Barrett reduction modulo the fixed $p$. So each operation costs $O(\log n\cdot\log\log n\cdot\log\log\log n)$ gates. Finally each $c_k$ has at most $3b$ bits; group the terms by $k\bmod3$ into three integers with disjoint bit supports and add them with two ripple-carry adders, at cost $O(n)$. The total is
\[
  O_\alpha\Bigl(\frac{n}{\log n}(\log n)^\alpha\log n\,(\log\log n)^2\Bigr)+O(n)=O_\alpha\bigl(n(\log n)^\alpha(\log\log n)^2\bigr).\qedhere
\]
\end{proof}

For integer multiplication, Zhou~\cite[Proposition~3]{unb-Zho26K} had already obtained, for every $\delta>0$, polynomial-time uniform Boolean circuits of bounded fan-in and size $O_\delta(n(\log n)^{1/2+\delta})$, by implementing the algorithm of~\cite[Theorem~5.1]{OAI:The-logarithmic-exponent-of-integer-multiplication-on-tapes-November-24-2026} directly. This is slightly stronger than part~(ii), which reaches the same exponents by a different route, from Theorem~\ref{unb:thm-dft71}, with an extra factor $(\log\log n)^2$.

\begin{definition}\label{unb:def-exponent}
A problem $f$ has \emph{logarithmic exponent} $\lambda$ if $s_f(n)=n(\log n)^{\lambda+o(1)}$, that is, if $\log(s_f(n)/n)/\log\log n\to\lambda$ as $n\to\infty$.
\end{definition}

\begin{corollary}[Weak ETH]\label{unb:cor-weth}
Assume variable-count Weak ETH. There is $c>0$ such that for all large $n$, every Boolean circuit for the cyclic shift, the non-cyclic shift, multiplication over $\F_2$ or integer multiplication has at least $c\,n\sqrt{\log n}$ gates. Each of the four problems has logarithmic exponent exactly $1/2$ in the Boolean circuit model.
\end{corollary}

\begin{proof}
Under Weak ETH, Lemma~\ref{unb:lem-place} applies as stated. The proofs of Theorem~\ref{unb:thm-netshift} and Corollaries~\ref{unb:cor-shift} and~\ref{unb:cor-mult}, with it in place of Lemma~\ref{unb:lem-noports}, give the lower bound. Theorem~\ref{unb:thm-shiftupper} gives $s_f(n)\le n(\log n)^{1/2+\varepsilon}$ for every $\varepsilon>0$ and all large $n$.
\end{proof}

In particular, under Weak ETH no family of circuits computes the cyclic shift with $O(n)$ gates, at any depth. This proves conditionally, in a strong form, what Valiant set out to show for shifting~\cite{unb-Val77,unb-AFKL19}: that size $O(n)$ and depth $O(\log n)$ cannot be achieved together.

\begin{remark}\label{unb:rem-shiftopen}
Whether $s_f(n)=\Theta(n\sqrt{\log n})$ is open, as it is for formal convolution~\cite{OAI:The-logarithmic-exponent-of-finite-Fourier-transforms-November-24-2026}, and so is whether size $n(\log n)^{1/2+o(1)}$ can be achieved together with depth $O(\log n)$. For formal convolution, \cite[Corollary~8.2]{OAI:The-logarithmic-exponent-of-finite-Fourier-transforms-November-24-2026} determines the exponent $1/2$ over every field, without any hypothesis. Its lower-bound proof needs formal correctness and does not apply to Boolean circuits, which compute the product only as a function on $\{0,1\}^{2n}$. The simulation of Pippenger and Fischer~\cite{unb-PF79} turns time $T$ into circuits of size $O(T\log T)$, so applied to the tape algorithm of~\cite[Theorem~1.1]{OAI:The-logarithmic-exponent-of-integer-multiplication-on-tapes-November-24-2026} it loses a factor $\log n$. Zhou~\cite[Proposition~3]{unb-Zho26K} avoids this loss for integer multiplication by implementing the algorithm of~\cite[Theorem~5.1]{OAI:The-logarithmic-exponent-of-integer-multiplication-on-tapes-November-24-2026} directly with gates of bounded fan-in, as noted after Theorem~\ref{unb:thm-shiftupper}.
\end{remark}

\subsubsection{Without Weak ETH}\label{unb:sec-shift-dich}

\begin{corollary}[Dichotomy]\label{unb:thm-shiftdich}
At least one of the following holds.
\begin{enumerate}[label=\textup{(\roman*)}]
\item There is $c>0$ such that for all large $n$, every Boolean circuit for the cyclic shift, the non-cyclic shift, multiplication over $\F_2$ or integer multiplication has at least $c\,n\sqrt{\log n}$ gates.
\item There are $\varepsilon>0$, $c>0$ and a language $W\in\mathsf E^{\mathsf{NP}}$ such that for every sufficiently large $n$, every fan-in-two Boolean circuit deciding $W$ on inputs of length $n$ has at least $c\,n^{1+\varepsilon}$ gates.
\end{enumerate}
\end{corollary}

\begin{proof}
If characteristic zero admits no ports, (i) holds by Corollaries~\ref{unb:cor-shift} and~\ref{unb:cor-mult}.

Suppose characteristic zero admits ports. By Theorem~\ref{unb:thm-int71} there are $\delta>0$ and a deterministic algorithm that decides $3$-SAT on $v$ variables in $2^{O(v^{1-\delta})}$ bit operations times a polynomial in the input length; decreasing $\delta$, we may assume $\delta<1$. A width-three formula with $V$ declared variables and at most $5V$ clauses has at most $V$ variables and input length $O(V\log V)$, and a deterministic multitape machine simulates the algorithm with polynomial overhead. So a single deterministic machine decides such formulas in time $V^{O(1)}2^{O(V^{1-\delta})}$. The inverse sparse-SAT rate theorem of Cruz~\cite[Section~5]{unb-Cru26b}, applied with $\alpha=1-\delta$, gives $W\in\mathsf E^{\mathsf{NP}}$ and $c>0$ such that fan-in-two circuits for $W$ need at least $c\,n^{1/(1-\delta)}$ gates at every sufficiently large length. This is (ii) with $\varepsilon=\delta/(1-\delta)$.
\end{proof}

\begin{remark}\label{unb:rem-shiftdich}
The same case split appears in a corollary of Cruz~\cite{unb-Cru26c}, with a tape lower bound for a transpose language in place of~(i) and with the second case obtained from a sparse $3$-SAT algorithm and the same inverse-rate theorem. Weis~\cite{unb-Weis26} states a dichotomy over finite fields whose second case gives a superlinear circuit lower bound for $\oplus\mathsf P$. By the proof of Corollary~\ref{unb:thm-shiftdich}, if for every $c>0$ one of the four problems had circuits with fewer than $c\,n\sqrt{\log n}$ gates at infinitely many lengths, then characteristic zero would admit ports. Then $3$-SAT on $v$ variables would be decidable in time $2^{O(v^{1-\delta})}$ for some $\delta>0$, and~(ii) would hold.
\end{remark}

\begin{remark}\label{unb:rem-shiftlookup}
Without any assumption on ports, the method of~\cite{cn-139} gives a weaker dichotomy, which we sketch; the details are those of~\cite{cn-139}, with one step of~\cite[Lemma~13.1]{cn-139} modified. Its main step~\cite[Theorem~7.8]{cn-139} shows that translations of arrays over $\F_2^p$ by an input offset and batched look-ups in a shared table cannot both be cheap, and translations enter its proof only through the transposition in~\cite[Lemma~13.1]{cn-139}. Replacing, in the proof of that lemma, the offsets of the translations by the corresponding offsets modulo $2^p$ keeps every pair on exactly one cyclic diagonal and keeps the gate count of the lemma, so cyclic shifts can take the place of translations. Let $\delta_0>0$ be the absolute constant of~\cite[Section~15.3]{cn-139}. At least one of the following holds.
\begin{enumerate}[label=\textup{(\alph*)}]
\item There is $c>0$ such that for all large $n$, every Boolean circuit for the cyclic shift, the non-cyclic shift, multiplication over $\F_2$ or integer multiplication has at least $c\,n(\log n)^{\delta_0}$ gates.
\item There is $q\ge1$ such that for all large multiples $p$ of $129$ and all $m\ge p$, every Boolean circuit that computes the look-up $\prod_{i\in\F_2^m}f(a_i)$ of a table $f\colon\F_2^p\to\{0,\pm1\}$ at $2^m$ addresses $a_i\in\F_2^p$ has more than $p^{1+1/q}2^m$ gates.
\end{enumerate}
A single circuit for the cyclic shift of $S2^p$ bits, for some integer $S\ge1$, with at most $(p^{\delta_0}-3)S2^p$ gates, at one sufficiently large multiple $p$ of $129$, already implies~(b). The look-up is computable in polynomial time, and~(a) is consistent with Theorem~\ref{unb:thm-shiftupper} since $\delta_0\le1/2$~\cite[Section~15.3]{cn-139}.
\end{remark}

\section{Exponential lower bounds for depth-two circuits with threshold bottom gates}\label{thr:sec}
\providecommand{\thrcl}[1]{\mathsf{#1}}
\providecommand{\thrcost}{\operatorname{cost}}
\providecommand{\thrwires}{\operatorname{wires}}
\providecommand{\thrnnz}{\operatorname{nnz}}
\providecommand{\thrIP}{\mathrm{BIP}}
\providecommand{\thrIPt}{\mathrm{IP}^{\oplus}}
\providecommand{\throne}{\mathbf{1}}

We prove exponential lower bounds for depth-two circuits
whose bottom gates are threshold gates with arbitrary real weights and whose top
gate is not a threshold gate. The top gate is a real
linear combination, a $\thrcl{MOD}_p$ gate, or more generally a polynomial of low
degree over a field. The hard functions are inner product modulo $2$, its
analogues modulo $q$, and Boolean inner product
$\thrIP_k(x,y)=\bigvee_{i=1}^k(x_i\wedge y_i)$, whose zeros are the orthogonal
pairs (the OV problem). The method turns a small circuit into a cheap depth-two linear
circuit for a Kronecker power of a $2\times2$ matrix, and the lower bounds of
Section~\ref{lin:sec} for such Kronecker powers then give a contradiction.

Throughout, $k\ge1$ and $N=2^k$, and $\beta=(\sqrt2-1)/2$ and
$\gamma=(\sqrt{10}-3)/4$ are as in Section~\ref{sec:intro}. The main results are
Theorems~\ref{thr:thm-ip2}, \ref{thr:thm-rs} and~\ref{thr:thm-ov}, summarized in
Theorem~D, and Corollary~\ref{thr:cor-ac0}. Section~\ref{thr:sec-enp} uses the algorithmic method instead of the reduction to depth-two linear circuits, for a language in $\ENP$ (Theorem~\ref{thr:thm-enp}).

\subsection{Circuits, communication matrices and depth-two costs}\label{thr:sec-setup}

\paragraph{Gates.}
The inputs are $x,y\in\{0,1\}^k$, and in one place a few extra bits $u$. A
\emph{threshold gate} computes $[\langle a,x\rangle+\langle b,y\rangle\ge\theta]$
and an \emph{exact threshold gate} computes
$[\langle a,x\rangle+\langle b,y\rangle=\theta]$, with $a,b\in\mathbb{R}^k$ and
$\theta\in\mathbb{R}$. A \emph{ReLU gate} computes
$\max(0,\langle a,x\rangle+\langle b,y\rangle-\theta)$. No bound is placed on the
weights. For an integer $m\ge2$, a \emph{$\thrcl{MOD}_m$ gate} with
multiplicities $a_1,\dots,a_s\in\mathbb{Z}$ and accepting set
$A\subseteq\mathbb{Z}_m$ maps $z\in\{0,1\}^s$ to
$[\sum_j a_jz_j \bmod m\in A]$. This covers both the ``$\equiv0$'' and the
``$\not\equiv0$'' conventions.

\paragraph{Circuits.}
A $\thrcl{SUM}\circ\thrcl{G}$ circuit of size $s$ computes
$c_0+\sum_{j=1}^s c_jg_j$ with real $c_j$ and gates $g_j$ of type $\thrcl{G}$.
It computes $f$ if this identity holds on every input. All
$\thrcl{SUM}\circ\thrcl{G}$ circuits below are exact in this sense. A
$\thrcl{MOD}_m\circ\thrcl{THR}$ circuit of size $s$ is a $\thrcl{MOD}_m$ gate
applied to $s$ threshold gates. Let $\mathbb{F}$ be a field and $D\ge1$. A
\emph{degree-$D$ $\mathbb{F}$-polynomial of $s$ threshold gates} is
$P(g_1,\dots,g_s)$ with $P\in\mathbb{F}[z_1,\dots,z_s]$ of total degree at most
$D$ and threshold gates $g_j$. It computes $f$ if
$f=P(g_1,\dots,g_s)$ in $\mathbb{F}$ on every input. A
$\thrcl{CC}^0[p]\circ\thrcl{THR}$ circuit of depth $\Delta$ and size $s$ is a
circuit of $\thrcl{MOD}_p$ gates of depth $\Delta$ whose inputs are $s$ threshold
gates. Its $\thrcl{MOD}_p$ gates are not counted. For a class $\mathcal{C}$,
$\mathcal{C}[S]$ is the set of functions with $\mathcal{C}$ circuits of size at
most $S$.

\paragraph{Matrices.}
For $g\colon\{0,1\}^k\times\{0,1\}^k\to\mathbb{R}$ the communication matrix is
$M_g=(g(x,y))_{x,y}$, an $N\times N$ matrix. We identify $x\in\{0,1\}^k$ with
its support. Let $J$ be the all-ones matrix, $H_k=((-1)^{\langle x,y\rangle})$
the Walsh--Hadamard matrix, and $R_k=([x\cap y=\emptyset])$ the disjointness
matrix. With $\thrIPt_k(x,y)=\sum_ix_iy_i\bmod 2$,
\begin{equation}\label{thr:eq-HR}
  H_k=J-2M_{\thrIPt_k},\qquad R_k=J-M_{\thrIP_k}.
\end{equation}
Both identities hold entrywise over $\mathbb{Z}$, hence over every field.

\paragraph{Depth-two linear circuits.}
Let $K$ be a field. We use the depth-two decompositions of
Definition~\ref{lin:def-depth2} and write $\thrwires_K(M)$ and $\thrcost_K(M)$
for the least size and the least cost of a decomposition of $M$ over $K$.
Then $\thrcost_K(M)\le\thrwires_K(M)$. Both quantities are subadditive, since
decompositions can be concatenated, and they do not change when $M$ is
multiplied by a nonzero scalar.

\paragraph{The spectral input.}
The next proposition collects what this section uses from
Section~\ref{lin:sec}.

\begin{proposition}\label{thr:prop-input}
Let $K$ be a field.
\begin{enumerate}
\item[(a)] If $A_1,\dots,A_k\in K^{2\times2}$ have four nonzero entries and
  nonzero determinant each, then
  $\thrcost_K(A_1\otimes\cdots\otimes A_k)\ge N^{1+\beta}=N^{(1+\sqrt2)/2}$.
\item[(b)] Every depth-two linear circuit over $K$ computing $R_k$ with $S$
  wires satisfies
  \[
    8S\,\bigl(\log_2(4S)+1\bigr)^{6}\ \ge\ N^{1+\gamma},
    \qquad 1+\gamma=\frac{1+\sqrt{10}}{4}.
  \]
\end{enumerate}
\end{proposition}

\begin{proof}
Part (a) combines Theorem~\ref{lin:thm-kron}, which gives
$A_1\otimes\cdots\otimes A_k$ the maximal rectangle price, with the depth-two
bound of Theorem~\ref{lin:thm-main} in its cost form. For $H_k$ over a field of
characteristic different from $2$, Theorem~\ref{lin:thm-main} applies directly,
because $H_k$ is the character table of $(\mathbb{Z}/2)^k$. Part (b) is the
depth-two case of Theorem~\ref{lin:thm-disj}, which rests on the reverse use of
the factorization described after Lemma~\ref{lin:lem-factor}.
\end{proof}

\subsection{From threshold circuits to depth-two linear circuits}\label{thr:sec-transfer}

\begin{definition}\label{thr:def-partition}
Let $X,Y$ be finite sets and $T\in\{0,1\}^{X\times Y}$. A \emph{rectangle
partition} of $T$ is a finite family of pairs $(R_\rho,C_\rho)$ with
$R_\rho\subseteq X$ and $C_\rho\subseteq Y$ such that
$T=\sum_\rho\throne_{R_\rho}\throne_{C_\rho}^{\mathsf T}$ as integer matrices.
Its \emph{multiplicity} is the largest number of sets $R_\rho$ containing a
fixed $x\in X$, or of sets $C_\rho$ containing a fixed $y\in Y$. We write
$\mu(T)$ for the least multiplicity of a rectangle partition of $T$.
\end{definition}

Because the identity holds over $\mathbb{Z}$, a rectangle partition is a valid
decomposition over every field.

\begin{lemma}\label{thr:lem-gates}
Let $g,g'$ be gates on $(x,y)\in\{0,1\}^k\times\{0,1\}^k$.
\begin{enumerate}
\item[(a)] If $g$ is an exact threshold gate, then $\mu(M_g)\le1$.
\item[(b)] If $g$ is a threshold gate, then $\mu(M_g)\le k+2$.
\item[(c)] If $g,g'$ are $\{0,1\}$-valued, then
  $\mu(M_{g\wedge g'})\le\mu(M_g)\,\mu(M_{g'})$.
\item[(d)] Let $T\in\{0,1\}^{N\times N}$ satisfy $\mu(T)\le m$, let $K$ be a field, and let $D,D'$ be diagonal
  matrices over $K$. Then
  \[
    \thrcost_K(DTD')\le mN,\qquad \thrwires_K(DTD')\le 2mN.
  \]
\item[(e)] If $g$ is a ReLU gate, then $\thrcost_{\mathbb{R}}(M_g)\le2(k+2)N$ and
  $\thrwires_{\mathbb{R}}(M_g)\le4(k+2)N$.
\end{enumerate}
\end{lemma}

\begin{proof}
(a) Write $g(x,y)=[f(x)=h(y)]$ with $f(x)=\langle a,x\rangle$ and
$h(y)=\theta-\langle b,y\rangle$. Then
$M_g=\sum_v\throne_{f^{-1}(v)}\throne_{h^{-1}(v)}^{\mathsf T}$, where $v$ runs
over the common values of $f$ and $h$. Every $x$ lies in at most one set
$f^{-1}(v)$.

(b) Write $g(x,y)=[f(x)\ge h(y)]$ with $f,h$ as in (a). List the distinct
elements of $f(\{0,1\}^k)\cup h(\{0,1\}^k)$ as $v_0<v_1<\dots<v_{m-1}$. Then
$m\le2N=2^{k+1}$. Define $r(x),c(y)\in\{0,\dots,2^{k+1}-1\}$ by
$f(x)=v_{r(x)}$ and $h(y)=v_{c(y)}$, so that
\[
  g(x,y)=[r(x)=c(y)]+[r(x)>c(y)].
\]
For integers $0\le i,j<2^{k+1}$ we have $i>j$ if and only if there is an
$\ell\in\{0,\dots,k\}$ such that $\lfloor i/2^{\ell+1}\rfloor=\lfloor
j/2^{\ell+1}\rfloor$, bit $\ell$ of $i$ is $1$ and bit $\ell$ of $j$ is $0$.
Such an $\ell$ is unique: it is the highest bit in which $i$ and $j$ differ.
For $\ell\in\{0,\dots,k\}$, $t\ge0$ and $b\in\{0,1\}$ let $I_{\ell,t,b}$ be the
set of integers $i$ with $\lfloor i/2^{\ell+1}\rfloor=t$ and bit $\ell$ equal to
$b$. Then
\[
  g(x,y)=\sum_v[r(x)=v]\,[c(y)=v]
  +\sum_{\ell=0}^{k}\sum_{t\ge0}[r(x)\in I_{\ell,t,1}]\,[c(y)\in I_{\ell,t,0}].
\]
This is a rectangle partition of $M_g$. For each fixed $\ell$ the sets
$I_{\ell,t,1}$, $t\ge0$, are disjoint, so $x$ lies in at most one row set per
level $\ell$, and in exactly one row set of the equality part. Hence each row,
and likewise each column, lies in at most $k+2$ rectangles.

(c) Let $(R_\rho,C_\rho)$ and $(R'_\sigma,C'_\sigma)$ be rectangle partitions of
$M_g$ and $M_{g'}$ of multiplicities $m$ and $m'$. Multiplying the two integer
identities entrywise gives
$M_{g\wedge g'}=\sum_{\rho,\sigma}\throne_{R_\rho\cap R'_\sigma}
\throne_{C_\rho\cap C'_\sigma}^{\mathsf T}$. A fixed $x$ lies in
$R_\rho\cap R'_\sigma$ for at most $mm'$ pairs $(\rho,\sigma)$, and similarly
for columns.

(d) Take a rectangle partition of $T$ of multiplicity $m$. Then
$DTD'=\sum_\rho(D\throne_{R_\rho})(D'\throne_{C_\rho})^{\mathsf T}$, and
$D\throne_{R_\rho}$ has at most $|R_\rho|$ nonzero entries. Counting incidences,
$\sum_\rho|R_\rho|\le mN$ and $\sum_\rho|C_\rho|\le mN$. Hence the decomposition
has at most $2mN$ wires, and its cost is at most
$\sum_\rho\sqrt{|R_\rho||C_\rho|}\le\sum_\rho(|R_\rho|+|C_\rho|)/2\le mN$.

(e) Let $g(x,y)=\max(0,\langle a,x\rangle+\langle b,y\rangle-\theta)$ and put
$f(x)=\langle a,x\rangle$, $h(y)=\theta-\langle b,y\rangle$ and
$T=([f(x)\ge h(y)])_{x,y}$. Then $g(x,y)=(f(x)-h(y))\,[f(x)\ge h(y)]$, that is,
$M_g=\operatorname{diag}(f)\,T-T\operatorname{diag}(h)$. By (b) and (d) each of
the two terms has cost at most $(k+2)N$ and at most $2(k+2)N$ wires.
The claim follows by subadditivity.
\end{proof}

\begin{remark}
Parts~(a), (d) (with $m=1$) and~(b) are closely related to, respectively, the
observation behind~\cite[Theorem~2]{thr-Wil24}, \cite[Proposition~3.1]{thr-AL},
and the theorem of Hansen and Podolskii~\cite[Theorem~7]{M-HP} that every
threshold gate is a disjoint OR of polynomially many exact threshold gates. In particular
$\thrcl{SUM}\circ\thrcl{THR}$ and $\thrcl{SUM}\circ\thrcl{ETHR}$ coincide up to a
polynomial factor in size. Part~(b) gives the factor $k+2$ directly for
communication matrices, and part~(c) extends it to conjunctions, which the
polynomial top gates of Lemma~\ref{thr:lem-poly} require.
\end{remark}

\begin{lemma}\label{thr:lem-poly}
\leavevmode
\begin{enumerate}
\item[(a)] Let $\mathbb{F}$ be a field, let $g_1,\dots,g_s$ be
  $\{0,1\}$-valued functions on $\{0,1\}^k\times\{0,1\}^k$, and let
  $P\in\mathbb{F}[z_1,\dots,z_s]$ have degree at most $D$. If
  $f=P(g_1,\dots,g_s)$ pointwise, then over $\mathbb{F}$
  \[
    M_f=\sum_{I\subseteq[s],\,|I|\le D}\lambda_I\,M_{g_I},
    \qquad g_I=\bigwedge_{j\in I}g_j\quad(g_\emptyset=1),
  \]
  for some $\lambda_I\in\mathbb{F}$, and there are at most $(s+1)^D$ sets $I$
  in the sum.
\item[(b)] Let $p$ be prime and $r\ge1$. Every $\thrcl{MOD}_{p^r}$ gate agrees on
  $\{0,1\}^s$ with a polynomial over $\mathbb{F}_p$ of degree at most $p^r-1$.
\item[(c)] A $\thrcl{CC}^0[p]\circ\thrcl{THR}$ circuit of depth $\Delta$ with
  threshold gates $g_1,\dots,g_s$ computes $P(g_1,\dots,g_s)$ for some
  $P\in\mathbb{F}_p[z_1,\dots,z_s]$ of degree at most $(p-1)^{\Delta}$.
\end{enumerate}
\end{lemma}

\begin{proof}
(a) On $\{0,1\}^s$ we have $z_j^e=z_j$ for $e\ge1$. Replacing every power
$z_j^e$ in $P$ by $z_j$ gives a multilinear polynomial $\tilde P$ of degree at
most $D$ that agrees with $P$ on $\{0,1\}^s$. Its monomial $\prod_{j\in I}z_j$
evaluates to $g_I$. The number of sets $I$ with $|I|\le D$ is
$\sum_{i=0}^{D}\binom si\le\sum_{i=0}^{D}\binom Di s^i=(s+1)^D$.

(b) Replace each multiplicity $a_j$ by its residue in $\{0,\dots,p^r-1\}$, and
let $w_1,\dots,w_L$ list the variables, with $z_j$ repeated $a_j$ times. Then
$Y=\sum_ja_jz_j=\sum_tw_t$. Let $Y_i$ be the $i$-th base-$p$ digit of $Y$. By
Lucas's theorem $Y_i\equiv\binom{Y}{p^i}\pmod p$. On $0/1$ inputs
$\binom{Y}{p^i}$ is the elementary symmetric polynomial $e_{p^i}(w_1,\dots,w_L)$,
which has degree $p^i$. By Fermat's little theorem,
$[Y_i=\alpha_i]=1-(Y_i-\alpha_i)^{p-1}$ in $\mathbb{F}_p$. Hence
\[
  [\,Y\bmod p^r\in A\,]
  =\sum_{\alpha\in A}\prod_{i=0}^{r-1}\Bigl(1-\bigl(e_{p^i}(w)-\alpha_i\bigr)^{p-1}\Bigr),
\]
where $\alpha_0,\dots,\alpha_{r-1}$ are the base-$p$ digits of $\alpha$. The
degree is at most $\sum_{i<r}(p-1)p^i=p^r-1$. For $r=1$ this is
$\sum_{\alpha\in A}\bigl(1-(Y-\alpha)^{p-1}\bigr)$.

(c) Induct on the height of a gate. A threshold gate $g_j$ is the polynomial
$z_j$, of degree $1=(p-1)^0$. A $\thrcl{MOD}_p$ gate whose inputs are polynomials
$P_1,P_2,\dots$ of degree at most $(p-1)^{h-1}$ computes, by (b) with $r=1$, a
polynomial of degree at most $p-1$ in them, hence of degree at most $(p-1)^h$.
\end{proof}

\begin{lemma}\label{thr:lem-transfer}
Let $\mathbb{F}$ be a field and $D\ge1$. Suppose a degree-$D$
$\mathbb{F}$-polynomial of $s$ threshold gates computes
$f\colon\{0,1\}^k\times\{0,1\}^k\to\{0,1\}$. Then for all
$\lambda,\lambda'\in\mathbb{F}$ the matrix $M=\lambda J+\lambda'M_f$ satisfies
\[
  \thrcost_{\mathbb{F}}(M)\le N\bigl((s+1)(k+2)\bigr)^{D},
  \qquad
  \thrwires_{\mathbb{F}}(M)\le 2N\bigl((s+1)(k+2)\bigr)^{D}.
\]
If the gates are exact threshold gates, the factor $(k+2)^D$ can be dropped. The
same bounds hold over every extension field of $\mathbb{F}$.
\end{lemma}

\begin{proof}
By Lemma~\ref{thr:lem-poly}(a), $M=\lambda J+\lambda'\sum_I\lambda_IM_{g_I}$.
Since $M_{g_\emptyset}=J$, the term $\lambda J$ merges with the term $I=\emptyset$,
so $M$ is a combination of at most $(s+1)^D$ matrices $M_{g_I}$ with
$|I|\le D$. By Lemma~\ref{thr:lem-gates}(b),(c) each has $\mu(M_{g_I})\le
(k+2)^{|I|}\le(k+2)^D$, and $\mu(J)=1$. By Lemma~\ref{thr:lem-gates}(d) each
term has cost at most $N(k+2)^D$ and at most $2N(k+2)^D$ wires. Subadditivity
gives the claim. For exact threshold gates use Lemma~\ref{thr:lem-gates}(a)
instead of (b). A decomposition over $\mathbb{F}$ is also one over every
extension.
\end{proof}

\begin{lemma}\label{thr:lem-sum}
Let $K\in\{\mathbb{R},\mathbb{C}\}$. Suppose a $\thrcl{SUM}\circ\thrcl{G}$ circuit
of size $s$ computes $f\colon\{0,1\}^k\times\{0,1\}^k\to\{0,1\}$, and let
$M=\lambda J+\lambda'M_f$ with $\lambda,\lambda'\in K$. Put $\kappa=1$ if all
gates are exact threshold gates, $\kappa=k+2$ if they are threshold or exact
threshold gates, and $\kappa=2(k+2)$ if ReLU gates also occur. Then
\begin{align*}
  \thrcost_K(M)&\le N(1+\kappa s)\le N\kappa(s+1),\\
  \thrwires_K(M)&\le 2N(1+\kappa s)\le 2N\kappa(s+1).
\end{align*}
\end{lemma}

\begin{proof}
We have $M=(\lambda+\lambda'c_0)J+\lambda'\sum_jc_jM_{g_j}$. The matrix $J$ has
cost $N$ and $2N$ wires. Each $M_{g_j}$ has cost at most $\kappa N$ and at most
$2\kappa N$ wires, by Lemma~\ref{thr:lem-gates}(a),(b),(d) and~(e). Subadditivity
gives the first inequalities, and $1+\kappa s\le\kappa(s+1)$ since $\kappa\ge1$.
\end{proof}

\subsection{Inner product modulo two}\label{thr:sec-ip2}

\begin{theorem}[Inner product modulo two]\label{thr:thm-ip2}
\begin{enumerate}
\item[(a)] Every $\thrcl{SUM}\circ\thrcl{ETHR}$ circuit for $\thrIPt_k$ has at
  least $2^{\beta k}-1$ gates. Every $\thrcl{SUM}\circ\thrcl{THR}$ circuit for
  $\thrIPt_k$ has at least $(2^{\beta k}-1)/(k+2)$ gates. Every exact real
  linear combination of $s$ threshold, exact threshold and ReLU gates that
  computes $\thrIPt_k$ has $s\ge(2^{\beta k}-1)/(2(k+2))$.
\item[(b)] Let $\mathbb{F}$ be a field of characteristic different from $2$, and
  let $D\ge1$. If a degree-$D$ $\mathbb{F}$-polynomial of $s$ threshold gates
  computes $\thrIPt_k$, then $\bigl((s+1)(k+2)\bigr)^D\ge2^{\beta k}$. With exact
  threshold gates, $(s+1)^D\ge2^{\beta k}$.
\item[(c)] Let $p$ be an odd prime. Every $\thrcl{MOD}_p\circ\thrcl{THR}$ circuit
  for $\thrIPt_k$ has size $s$ with $s+1\ge2^{\beta k/(p-1)}/(k+2)$. The same
  holds with $p-1$ replaced by $p^r-1$ for $\thrcl{MOD}_{p^r}\circ\thrcl{THR}$
  circuits, and by $(p-1)^\Delta$ for $\thrcl{CC}^0[p]\circ\thrcl{THR}$ circuits
  of depth $\Delta$.
\end{enumerate}
\end{theorem}

\begin{proof}
Let $A=\left(\begin{smallmatrix}1&1\\1&-1\end{smallmatrix}\right)$, so that
$H_k=A^{\otimes k}$. Over a field of characteristic different from $2$ the
entries of $A$ are nonzero and $\det A=-2\neq0$. So
Proposition~\ref{thr:prop-input}(a) gives $\thrcost_K(H_k)\ge N^{1+\beta}$ for
every such field $K$.

(a) By~\eqref{thr:eq-HR}, $H_k=J-2M_{\thrIPt_k}$ over $\mathbb{R}$. Thus, by
Lemma~\ref{thr:lem-sum},
\[
  N^{1+\beta}\le\thrcost_{\mathbb{R}}(H_k)\le N(1+\kappa s).
\]
Hence $\kappa s\ge2^{\beta k}-1$, with $\kappa=1$, $k+2$ and $2(k+2)$ in the
three cases.

(b) Applying Lemma~\ref{thr:lem-transfer} to $H_k=J-2M_{\thrIPt_k}$ over
$\mathbb{F}$, we obtain
$N^{1+\beta}\le\thrcost_{\mathbb{F}}(H_k)\le N\bigl((s+1)(k+2)\bigr)^D$, and
$N^{1+\beta}\le N(s+1)^D$ for exact threshold gates.

(c) Each of these circuits is a degree-$D$ $\mathbb{F}_p$-polynomial of its
$s$ threshold gates, with $D=p-1$, $p^r-1$ or $(p-1)^\Delta$, by
Lemma~\ref{thr:lem-poly}(b) and~(c). Since $p$ is odd, part (b) applies over
$\mathbb{F}_p$. It gives $(s+1)(k+2)\ge2^{\beta k/D}$.
\end{proof}

The prime $2$ has to be excluded: the function $\thrIPt_k$ is a
$\thrcl{MOD}_2$ gate over the $k$ threshold gates
$x_i\wedge y_i=[x_i+y_i\ge2]$, and in characteristic $2$ the identity
\eqref{thr:eq-HR} degenerates to $H_k=J$. Theorems~\ref{thr:thm-rs}
and~\ref{thr:thm-ov} give exponential lower bounds against
$\thrcl{MOD}_2\circ\thrcl{THR}$ for other explicit functions.

\begin{remark}\label{thr:rem-depth}
Theorem~\ref{thr:thm-ip2}(a) separates one hidden layer from two in exact
networks with a linear output unit. This is the model of exact depth-two
networks studied by Williams~\cite{thr-Wil18}.
A network with one hidden layer of $s$
threshold or ReLU units and a linear output computing $\thrIPt_k$ needs
$s\ge(2^{\beta k}-1)/(2(k+2))=2^{\Omega(k)}$. Two hidden layers with $2k$ units
suffice for either activation. For ReLU, the first layer computes
$z_i=\max(0,x_i+y_i-1)=x_i\wedge y_i$ and the second computes
$\max(0,\sigma-t)$ for $t=0,\dots,k-1$, where $\sigma=\sum_iz_i$. The parity of
$\sigma\in\{0,\dots,k\}$ equals $\sum_tc_t\max(0,\sigma-t)$ for suitable reals
$c_t$, namely the piecewise-linear interpolation of parity at the integers. For
thresholds, take $z_i=[x_i+y_i\ge2]$ and
$\sigma\bmod2=\sum_{t=1}^{k}(-1)^{t+1}[\sigma\ge t]$. With a threshold output
unit the network becomes a $\thrcl{THR}\circ\thrcl{THR}$ circuit, which the
method does not reach. For inner product modulo two, a lower bound $2^{\Omega(k^{1/12})}$ against
$\thrcl{THR}\circ\thrcl{THR}$ is proved by a different method in~\cite{cn-146}.
\end{remark}

\subsection{A threshold analogue of the Razborov--Smolensky theorem}\label{thr:sec-rs}

For distinct primes $p$ and $q$, the theorem of Razborov and Smolensky states
that the function $\thrcl{MOD}_q$ is not in
$\thrcl{AC}^0[p]$~\cite{M-Razborov,M-Smolensky}.
The next theorem is an analogue in which the bottom level consists of threshold
gates of arbitrary weight and the hard function has inner-product type.

\begin{theorem}[A threshold Razborov--Smolensky theorem]\label{thr:thm-rs}
Let $p$ be prime and let $q\ge2$ be an integer coprime to $p$.
For $c\in\mathbb{Z}_q$ let
$g_c(x,y)=[\langle x,y\rangle\equiv c\pmod q]$ on
$\{0,1\}^k\times\{0,1\}^k$, and let $s_c$ be the least size of a
$\thrcl{MOD}_p\circ\thrcl{THR}$ circuit computing $g_c$.
\begin{enumerate}
\item[(a)] For every $c^*\in\mathbb{Z}_q$,
  \[
    \sum_{c\neq c^*}\bigl((s_c+1)(k+2)\bigr)^{p-1}\ \ge\ 2^{\beta k}-1 .
  \]
  Consequently, at least two residues $c$ satisfy
  $(q-1)\bigl((s_c+1)(k+2)\bigr)^{p-1}\ge2^{\beta k}-1$, and at least one of
  them is nonzero.
\item[(b)] Let $\ell=\lceil\log_2q\rceil$ and
  $G_q(x,y,u)=[\langle x,y\rangle\equiv u\pmod q]$, where $u\in\{0,1\}^\ell$ is
  read as an integer in binary. Every $\thrcl{MOD}_p\circ\thrcl{THR}$ circuit for
  $G_q$ has size $s$ with
  $(q-1)\bigl((s+1)(k+2)\bigr)^{p-1}\ge2^{\beta k}-1$.
\item[(c)] Let $s_c$ instead be the least size of a
  $\thrcl{CC}^0[p]\circ\thrcl{THR}$ circuit of depth $\Delta$ for $g_c$. Then
  (a) and (b) hold with $p-1$ replaced by $(p-1)^\Delta$. Let $s_c$ instead be
  the least size of a $\thrcl{SUM}\circ\thrcl{THR}$ circuit for $g_c$. Then (a)
  and (b) hold for every $q\ge2$, with $\bigl((s_c+1)(k+2)\bigr)^{p-1}$ replaced
  by $(s_c+1)(k+2)$. For $\thrcl{SUM}\circ\thrcl{ETHR}$ the replacement is
  $s_c+1$, and for exact linear combinations of threshold, exact threshold and
  ReLU gates it is $2(s_c+1)(k+2)$.
\item[(d)] $G_q$ is computed by a $\thrcl{MOD}_q$ gate over $k+\ell$ gates, each
  an $\thrcl{AND}$ of at most two input bits. In particular
  $G_q\in\thrcl{MOD}_q\circ\thrcl{THR}[k+\ell]$.
\end{enumerate}
\end{theorem}

\begin{proof}
We first fix a field and a root of unity. In parts (a) and (b), and in part (c) for
$\thrcl{CC}^0[p]\circ\thrcl{THR}$ circuits, let $r$ be the multiplicative order of
$p$ modulo $q$, which exists because $\gcd(p,q)=1$. Put
$K=\mathbb{F}_{p^r}$. Since $q$ divides $p^r-1$, the cyclic group
$K^\times$ contains an element $\omega$ of order $q$. In part (c) for
$\thrcl{SUM}$ circuits, put $K=\mathbb{C}$ and $\omega=e^{2\pi i/q}$.

Next we define the hard matrix. Let
$A_\omega=\left(\begin{smallmatrix}1&1\\1&\omega\end{smallmatrix}\right)$ and
$W=A_\omega^{\otimes k}$, so that
\[
  W(x,y)=\prod_{i=1}^k\omega^{x_iy_i}=\omega^{\langle x,y\rangle}.
\]
The entries of $A_\omega$ are nonzero, and $\det A_\omega=\omega-1$ is nonzero
because $q\ge2$. Proposition~\ref{thr:prop-input}(a) gives
$\thrcost_K(W)\ge N^{1+\beta}$.

We now decompose $W$. For each $(x,y)$ exactly one $c\in\mathbb{Z}_q$ has
$g_c(x,y)=1$, namely $c\equiv\langle x,y\rangle$, and $\omega^q=1$. Hence
$W=\sum_c\omega^cM_{g_c}$ and $\sum_cM_{g_c}=J$. Eliminating $M_{g_{c^*}}$
gives
\begin{equation}\label{thr:eq-W}
  W=\omega^{c^*}J+\sum_{c\neq c^*}(\omega^c-\omega^{c^*})\,M_{g_c}.
\end{equation}

(a) For $c\neq c^*$, a $\thrcl{MOD}_p\circ\thrcl{THR}$ circuit of size $s_c$ for
$g_c$ is a degree-$(p-1)$ $\mathbb{F}_p$-polynomial of $s_c$ threshold gates, by
Lemma~\ref{thr:lem-poly}(b). By Lemma~\ref{thr:lem-transfer} over the extension
$K$, $\thrcost_K(M_{g_c})\le N\bigl((s_c+1)(k+2)\bigr)^{p-1}$. Applying
subadditivity to~\eqref{thr:eq-W},
\[
  N^{1+\beta}\le\thrcost_K(W)\le N+\sum_{c\neq c^*}N\bigl((s_c+1)(k+2)\bigr)^{p-1}.
\]
Dividing by $N$ gives the inequality. For the consequence, call $c$ hard if
$(q-1)\bigl((s_c+1)(k+2)\bigr)^{p-1}\ge2^{\beta k}-1$. Suppose that at most one
residue is hard. Choose $c^*$ to be that residue, or any residue if there is
none. Then each of the $q-1$ terms of the sum is smaller than
$(2^{\beta k}-1)/(q-1)$, contrary to what was just proved. Two distinct residues
cannot both be $0$.

(b) Let $c\in\{0,\dots,q-1\}$. Since $q\le2^\ell$, we may substitute the binary
expansion of $c$ for $u$. This turns every threshold gate on $(x,y,u)$ into a
threshold gate on $(x,y)$ with a shifted threshold. Hence a circuit of size $s$ for
$G_q$ yields circuits of size at most $s$ for every $g_c$, that is, $s_c\le s$.
Part (a) with any $c^*$ bounds the sum by
$(q-1)\bigl((s+1)(k+2)\bigr)^{p-1}$.

(c) For $\thrcl{CC}^0[p]\circ\thrcl{THR}$ use Lemma~\ref{thr:lem-poly}(c) in
place of Lemma~\ref{thr:lem-poly}(b). For $\thrcl{SUM}$ circuits use
Lemma~\ref{thr:lem-sum} over $K=\mathbb{C}$, which gives
$\thrcost_{\mathbb{C}}(M_{g_c})\le N\kappa(s_c+1)$, with $\kappa$ as in that
lemma. Here $\gcd(p,q)$ plays no role.

(d) We have
\[
  G_q(x,y,u)=\Bigl[\ \sum_{i=1}^k(x_i\wedge y_i)-\sum_{b=0}^{\ell-1}2^bu_b
  \equiv0\pmod q\Bigr].
\]
This is a $\thrcl{MOD}_q$ gate with accepting set $\{0\}$, multiplicity $1$ on
each $x_i\wedge y_i=[x_i+y_i\ge2]$ and multiplicity $-2^b$ on each
$u_b=[u_b\ge1]$.
\end{proof}

For $q=2$, part (a) contains Theorem~\ref{thr:thm-ip2}(c) up to constants, since
$g_1=\thrIPt_k$ and $g_0=1-\thrIPt_k$. For $(p,q)=(2,3)$ it says that ``the inner
product modulo $3$ equals $u$'' is exponentially hard for
$\thrcl{MOD}_2\circ\thrcl{THR}$, although it is a $\thrcl{MOD}_3$ gate over $k+2$
$\thrcl{AND}$ gates.

An inner-product-type function is needed here, because the function $\thrcl{MOD}_q$ itself
lies in $\thrcl{MOD}_p\circ\thrcl{THR}[n]$ on $n$ input bits. Indeed, put
$z_t=[\sum_ix_i\ge t]$ for $1\le t\le n+1$ and $z_0=1$, and note that
$z_{n+1}=0$. Then
$\sum_{0\le t\le n,\ q\mid t}(z_t-z_{t+1})=[\,q\mid\sum_ix_i\,]\in\{0,1\}$. A
$\thrcl{MOD}_p$ gate over $z_1,\dots,z_n$ outputs this sum, after the
constant contribution of $z_0$ is absorbed into its accepting set.

\subsection{Boolean inner product and orthogonal vectors}\label{thr:sec-ov}

The zeros of Boolean inner product
$\thrIP_k(x,y)=\bigvee_{i=1}^k(x_i\wedge y_i)$ are the orthogonal pairs (the OV
problem).
It is a read-once depth-two formula, so it lies in $\thrcl{AC}^0$. By~\eqref{thr:eq-HR}
its communication matrix is $J-R_k$. Alman and Li~\cite[Theorem~D.3]{thr-AL}
showed that if $R_k$ has no depth-two linear circuits of size $N^{1+o(1)}$, then
$\thrIP_k$ has no $\thrcl{SUM}\circ\thrcl{ETHR}$ circuits of size $2^{o(k)}$.
Theorem~\ref{thr:thm-ov} below makes this quantitative and extends it to the
other classes.

\begin{lemma}\label{thr:lem-R}
Let $K$ be a field and let $\tau\ge1$ be a real
number. If $\thrwires_K(R_k)\le2N\tau$, then
\[
  \tau\ \ge\ \frac{2^{\gamma k}}{16\,(2k+4)^6}.
\]
\end{lemma}

\begin{proof}
If $\tau>N$, then $\tau>2^{\gamma k}$. Otherwise
$S=\thrwires_K(R_k)\le2N^2$, so $\log_2(4S)+1\le2k+4$.
Proposition~\ref{thr:prop-input}(b) gives
\[
  2N\tau\ \ge\ S\ \ge\ \frac{N^{1+\gamma}}{8\,(\log_2(4S)+1)^6}
  \ \ge\ \frac{N^{1+\gamma}}{8\,(2k+4)^6}.
\]
Divide by $2N$.
\end{proof}

\begin{theorem}[Boolean inner product]\label{thr:thm-ov}
\begin{enumerate}
\item[(a)] Every $\thrcl{SUM}\circ\thrcl{ETHR}$ circuit for $\thrIP_k$ with $s$
  gates satisfies $s+1\ge2^{\gamma k}/\bigl(16(2k+4)^6\bigr)$.
\item[(b)] Every exact real linear combination of $s$ threshold, exact threshold
  and ReLU gates that computes $\thrIP_k$ satisfies
  $2(s+1)(k+2)\ge2^{\gamma k}/\bigl(16(2k+4)^6\bigr)$. Without ReLU gates,
  $(s+1)(k+2)\ge2^{\gamma k}/\bigl(16(2k+4)^6\bigr)$.
\item[(c)] Let $\mathbb{F}$ be any field and $D\ge1$. If a degree-$D$
  $\mathbb{F}$-polynomial of $s$ threshold gates computes $\thrIP_k$, then
  \[
    \bigl((s+1)(k+2)\bigr)^D\ \ge\ \frac{2^{\gamma k}}{16\,(2k+4)^6}.
  \]
  With exact threshold gates, the same bound holds for $(s+1)^D$.
\item[(d)] Let $p$ be any prime, including $p=2$. Every
  $\thrcl{MOD}_p\circ\thrcl{THR}$ circuit for $\thrIP_k$ has size $s$ with
  \[
    \bigl((s+1)(k+2)\bigr)^{p-1}\ \ge\ \frac{2^{\gamma k}}{16\,(2k+4)^6}.
  \]
  For $\thrcl{MOD}_{p^r}\circ\thrcl{THR}$ circuits and for
  $\thrcl{CC}^0[p]\circ\thrcl{THR}$ circuits of depth $\Delta$, part (c) applies
  with $D=p^r-1$ and $D=(p-1)^\Delta$, respectively.
\end{enumerate}
For fixed $p$, $r$ and $\Delta$ all these bounds are $2^{\gamma k/D-O(\log k)}$,
with $D=1$ in (a) and (b).
\end{theorem}

\begin{proof}
(a) By~\eqref{thr:eq-HR}, $R_k=J-M_{\thrIP_k}$. Lemma~\ref{thr:lem-sum} with
$\kappa=1$ gives $\thrwires_{\mathbb{R}}(R_k)\le2N(s+1)$. Apply
Lemma~\ref{thr:lem-R} with $K=\mathbb{R}$ and $\tau=s+1$.

(b) Lemma~\ref{thr:lem-sum} gives $\thrwires_{\mathbb{R}}(R_k)\le2N\kappa(s+1)$
with $\kappa=2(k+2)$, or $\kappa=k+2$ without ReLU gates. Apply
Lemma~\ref{thr:lem-R} with $\tau=\kappa(s+1)$.

(c) Lemma~\ref{thr:lem-transfer} applied to $R_k=J-M_{\thrIP_k}$ gives
$\thrwires_{\mathbb{F}}(R_k)\le2N\bigl((s+1)(k+2)\bigr)^D$. Apply
Lemma~\ref{thr:lem-R} with $K=\mathbb{F}$ and $\tau=\bigl((s+1)(k+2)\bigr)^D$,
or $\tau=(s+1)^D$ for exact threshold gates.

(d) By Lemma~\ref{thr:lem-poly}(b),(c) these circuits are degree-$D$
$\mathbb{F}_p$-polynomials of their threshold gates, with $D=p-1$, $p^r-1$ or
$(p-1)^\Delta$. Apply (c) with $\mathbb{F}=\mathbb{F}_p$. For $p=2$ the field is
$\mathbb{F}_2$. This is allowed because Proposition~\ref{thr:prop-input}(b)
holds over every field.
\end{proof}

\begin{corollary}[$\thrcl{AC}^0$ against $\thrcl{MOD}_p\circ\thrcl{THR}$]\label{thr:cor-ac0}
Let $n$ be the number of input bits.
\begin{enumerate}
\item[(a)] For every fixed prime $p$,
  $\thrcl{AC}^0\not\subseteq\thrcl{MOD}_p\circ\thrcl{THR}[2^{o(n)}]$. The same
  holds for $\thrcl{CC}^0[p]\circ\thrcl{THR}$ of any fixed depth.
\item[(b)] $\thrcl{AC}^0\not\subseteq\thrcl{SUM}\circ\thrcl{ETHR}[2^{o(n)}]$,
  $\thrcl{AC}^0\not\subseteq\thrcl{SUM}\circ\thrcl{THR}[2^{o(n)}]$ and
  $\thrcl{AC}^0\not\subseteq\thrcl{SUM}\circ\thrcl{ReLU}[2^{o(n)}]$.
\item[(c)] For every fixed prime $p$ and every fixed $q\ge2$ coprime to $p$,
  $\thrcl{MOD}_q\circ\thrcl{AND}_2[n]\not\subseteq
  \thrcl{MOD}_p\circ\thrcl{THR}[2^{o(n)}]$.
\end{enumerate}
\end{corollary}

\begin{proof}
For (a) and (b) the witness is $\thrIP_k\in\thrcl{AC}^0$ with $n=2k$.
Theorem~\ref{thr:thm-ov} gives size lower bounds $2^{\gamma k/D-O(\log k)}$ with
$D$ fixed, which is $2^{\Omega(n)}$. For (c) the witness is $G_q$ with
$n=2k+\lceil\log_2q\rceil$. By Theorem~\ref{thr:thm-rs}(d) it has a
$\thrcl{MOD}_q\circ\thrcl{AND}_2$ circuit with at most $n$ bottom gates. By
Theorem~\ref{thr:thm-rs}(b) every $\thrcl{MOD}_p\circ\thrcl{THR}$ circuit for it
has size at least $\bigl((2^{\beta k}-1)/(q-1)\bigr)^{1/(p-1)}/(k+2)-1
=2^{\Omega(n)}$.
\end{proof}

\subsection{Composite moduli above threshold gates: disjointness}\label{thr:sec-modm-disj}

Exponential lower bounds below a composite modulus are classical for symmetric bottom gates. Krause and Waack~\cite{M-KW} prove that $\MOD_m\circ\SYM$ circuits whose top gate has accepting set $\Z_m\setminus\{0\}$ need $2^{k/\log m}$ gates to compute equality, for every~$m$, and Meinel and Waack~\cite{M-MW} obtain exponential lower bounds for depth-two circuits with symmetric bottom gates and a $\MOD_m$ top gate computing set disjointness. Hansen and Podolskii~\cite{M-HP} prove the analogue for an exact threshold top above symmetric gates, and Williams~\cite{thr-Wil26b} extends it, for the complement of disjointness, to bottom gates with arbitrary real weights. For prime powers, Corollary~\ref{thr:cor-ac0} and Theorem~\ref{thr:thm-ov}(d) give exponential bounds for threshold bottom gates with arbitrary weights. Our contribution is to extend the disjointness bound of~\cite{M-MW} to threshold and exact threshold bottom gates with arbitrary real weights, for moduli with at least two distinct prime factors. The equality bound of~\cite{M-KW} does not extend, since two threshold gates compute equality. Unlike Theorem~M, which extends to every eliminable accepting set (Theorem~\ref{M:thm-elim}), and Section~\ref{modm:sec}, which holds for every eliminable accepting set, our proof needs the accepting set to be a product under the Chinese remainder theorem or the complement of one, since the support-based lower bound below needs tests that vanish exactly on one side; it holds for one polarity of each type, which cannot be avoided (Remark~\ref{thr:rem-modm-disj}). The proof combines one-sided tests for single prime powers, as in the splitting of~\cite[Theorem~8]{thr-Wil26}, with a lower bound of Williams that depends only on the support of a matrix~\cite{thr-Wil26b}.

A matrix $M$ over a field $K$ is \emph{spiky} if $M(x,y)=u(x)v(y)[a(x)=b(y)]$ for functions $u,v$ into $K$ and label maps $a,b$, and the spiky rank $\mathrm{spr}_K(M)$ is the least number of spiky matrices with sum~$M$~\cite{thr-HMRSS26,thr-Wil26b}. Entrywise products of spiky matrices are spiky, since $u(x)v(y)[a(x)=b(y)]\cdot u'(x)v'(y)[a'(x)=b'(y)]=(uu')(x)(vv')(y)[(a,a')(x)=(b,b')(y)]$.

\begin{theorem}\label{thr:thm-modm-disj}
Let $m=\prod_{i=1}^{r_m}p_i^{e_i}$ with $r_m\ge2$ distinct primes, and put $D=\max_ip_i^{e_i}-1$. There is $c_m>0$ such that for all large $k$:
\begin{enumerate}[label=(\alph*)]
\item if $A\subseteq\Z_m$ is a product under the Chinese remainder theorem, every $\MOD_m^A\circ\THR$ circuit computing $\neg\mathrm{DISJ}_k=\bigvee_{i\le k}(x_i\wedge y_i)$ has at least $2^{c_mk}$ gates;
\item if $A$ is the complement of such a product, every $\MOD_m^A\circ\THR$ circuit computing $\mathrm{DISJ}_k$ has at least $2^{c_mk}$ gates.
\end{enumerate}
The threshold gates may have arbitrary real weights, and the bottom layer may also contain exact threshold gates, conjunctions of affine parity constraints and rectangles.
\end{theorem}

Parts~(a) and~(b) are equivalent, since replacing $A$ by its complement turns a circuit for $\neg\mathrm{DISJ}_k$ into one for $\mathrm{DISJ}_k$ with the same gates.

\begin{corollary}\label{thr:cor-modm-ac0}
Let $F_k(x,y,x',y')=\mathrm{DISJ}_k(x,y)\wedge\neg\mathrm{DISJ}_k(x',y')$, where $(x,x')$ and $(y,y')$ are the two halves of the input. For every fixed $m\ge2$ and every accepting set $A\subseteq\Z_m$ that is a product under the Chinese remainder theorem or the complement of one, every $\MOD_m^A\circ\THR$ circuit computing $F_k$ has $2^{\Omega_m(k)}$ gates. In particular $\ACz\not\subseteq\MOD_m^A\circ\THR[2^{o(n)}]$ for every fixed~$m$ and both accepting sets $\{0\}$ and $\Z_m\setminus\{0\}$.
\end{corollary}

\begin{proof}
Fixing $(x',y')$ to an intersecting pair turns a circuit for $F_k$ into one for $\mathrm{DISJ}_k$, and fixing $(x,y)$ to a disjoint pair turns it into one for $\neg\mathrm{DISJ}_k$, with gates of the same types and the same accepting set. Apply Theorem~\ref{thr:thm-modm-disj}(b) or~(a) according to the type of~$A$, or Theorem~\ref{thr:thm-ov}(d) if $m$ is a prime power.
\end{proof}

For symmetric bottom gates in place of threshold gates, the corresponding consequence for $\ACz$ already follows from~\cite{M-KW,M-MW}.

The inputs from~\cite{thr-Wil26b} are the following; they use only the price rules of Theorem~\ref{lin:bb-plane} and~\eqref{lin:eq-subadd}, over algebraically closed fields of any characteristic. We write $P_M(1,1)$ for the rectangle price of Theorem~\ref{lin:bb-rect} at $L=W=1$; this is also the normalization of~\cite{thr-Wil26b}.

\begin{cited}{\cite[Lemma~3.1, Lemma~3.2 and the proof of Theorem~2]{thr-Wil26b}}
There are constants $U_0$ and $K_0=2^{256}$ such that for every $\nu\ge1$ there are a bipartite graph $G$ on $N=K_0^\nu$ vertices per side and maps $\varphi,\psi$ into $\{0,1\}^{\nu U_0}$ with $(x,z)\in E(G)$ if and only if $\mathrm{DISJ}_{\nu U_0}(\varphi(x),\psi(z))=1$, with the following properties. Put $m_0=\log_2N=256\nu$. Then $|E(G)|\ge2^{-h}N^2$ with $h\le36\nu$, and $E(G)$ is partitioned into $C$ induced matchings with $\log_2(C/N)\le16\nu$. Moreover, for every field $K$ and every matrix $M$ over $K$ whose support is a nonempty bipartite graph $G'$ with $|E(G')|=2^{-h'}N^2$, partitioned into $C'$ induced matchings,
\[
  P_M(1,1)\ \ge\ 2m_0+m_0(\sqrt2-1)-2h'-\log_2(C'/N),
\]
and every nonzero $N\times N$ matrix $M$ over $K$ satisfies $P_M(1,1)\le2m_0+2\log_2\mathrm{spr}_K(M)$, where prices are computed over the algebraic closure of~$K$. Here $U_0=\sum_{u=2}^{64}u^{16}\approx2^{98.1}$; this is~\cite[Lemma~3.2]{thr-Wil26b} with $s=16$, combined with~\cite[Lemma~3.1]{thr-Wil26b} at $w=1$, where $W=2$ and $X(1)=\sqrt2-1$.
\end{cited}

\begin{proof}[Proof of Theorem~\ref{thr:thm-modm-disj}]
Let $L=\sum_ja_jg_j$ be the input of the output gate, and put $B_i=[L\bmod p_i^{e_i}\notin A_i]$.

\emph{The disjoint side.} In case~(a) the output is $\prod_i[L\bmod p_i^{e_i}\in A_i]=\neg\mathrm{DISJ}_k$, so $\mathrm{DISJ}_k=\bigvee_iB_i$. In case~(b) the output is $\bigvee_iB_i=\mathrm{DISJ}_k$. In both cases every $B_i$ vanishes on intersecting pairs, and on each disjoint pair some $B_i$ equals~$1$.

\emph{One prime power.} Let $\nu=\lfloor k/U_0\rfloor$, take $G$, $\varphi$ and $\psi$ as above, padding the images with zeros to $k$ bits, and put $T_i(x,z)=B_i(\varphi(x),\psi(z))$. Each $T_i$ vanishes off $E(G)$, and each edge has some $T_i=1$. So for some $i$ the support $G'$ of $T_i$ contains at least $|E(G)|/r_m$ edges. Each induced matching of $G$ meets $G'$ in a matching that is induced in $G'$, because $G'\subseteq G$; let $C'\le C$ be the number of nonempty ones. With $|E(G')|=2^{-h'}N^2$ we have $h'\le h+\log_2r_m$. Put $p=p_i$. Over $\F_p$ the cited lower bound gives
\[
  P_{T_i}(1,1)\ \ge\ 2m_0+\nu\bigl(256(\sqrt2-1)-72-16\bigr)-2\log_2r_m\ >\ 2m_0+18\nu-2\log_2r_m .
\]

\emph{Spiky rank.} By Lemma~\ref{thr:lem-poly}(b) and~(a), $B_i$ is a linear combination over $\F_p$ of at most $(S+1)^D$ products of at most $D$ bottom gates. A threshold gate pulled back along $(\varphi,\psi)$ has the form $[f(x)\ge f'(z)]$ for real functions $f$ and~$f'$. Replace the at most $2N$ values of $f$ and $f'$ by their ranks, $f$ by odd and $f'$ by even integers below $4N$, so that $[f(x)\ge f'(z)]=[\alpha(x)>\beta(z)]$. With $m_0+2$ bits, written most significant first,
\[
  [\alpha>\beta]=\sum_{t=1}^{m_0+2}[\alpha_{<t}=\beta_{<t}]\,\alpha_t(1-\beta_t),
\]
a sum of $m_0+2$ spiky matrices, as in Lemma~\ref{thr:lem-gates}(b),~\cite{thr-HMRSS26} and~\cite[Section~3.3]{thr-Wil26b}. Exact threshold gates, conjunctions of affine parity constraints and rectangles pull back to single spiky matrices. Since products of spiky matrices are spiky, $\mathrm{spr}_{\F_p}(T_i)\le\bigl((S+1)(m_0+2)\bigr)^{D}$.

\emph{Conclusion.} The cited upper bound gives $P_{T_i}(1,1)\le2m_0+2D\log_2((S+1)(m_0+2))$. Hence $D\log_2((S+1)(m_0+2))>9\nu-\log_2r_m$, and $\log_2S\ge9k/(DU_0)-O(\log k)$. Any $c_m<9/(DU_0)$ works for large~$k$.
\end{proof}

\begin{remark}\label{thr:rem-modm-disj}
The proof also covers symmetric bottom gates with polynomially bounded multiplicities, but for those the results of~\cite{M-KW,M-MW} are classical. In the other polarity the tests fire on intersecting pairs, where support-based bounds fail: over $\overline{\F}_p$, the matrix $\sum_i\lambda_ix_iy_i$ with $\lambda_1,\dots,\lambda_k$ linearly independent over $\F_p$ is nonzero exactly on intersecting pairs and has spiky rank at most~$k$. This polarity cannot be avoided. By the construction of Barrington, Beigel and Rudich~\cite{M-BBR}, compare~\cite[Section~7]{M-IKK}, there is a symmetric polynomial $P$ of degree $O(k^{1/r_m})$ with $P(z)\equiv0\pmod m$ exactly when $z=0$, so $\mathrm{DISJ}_k=[P(x_1y_1,\dots,x_ky_k)\equiv0\pmod m]$ has a $\MOD_m^{\{0\}}\circ\AND$ circuit with $2^{O(k^{1/r_m}\log k)}$ gates. This and Theorem~\ref{thr:thm-modm-disj}(a) show that for moduli with at least two distinct prime factors subexponential $\MOD_m^{\{0\}}\circ\THR$ circuits are not closed under complement; for prime powers no such gap occurs for disjointness, by Theorem~\ref{thr:thm-ov}(d). Layers of $\AND$ and $\mathrm{OR}$ gates below the output leave the tests $B_i$ exact, but low-degree representations of them need error, and support-based bounds for probabilistic representations of $\mathrm{DISJ}_k$ require pointwise error $2^{-\Omega(k)}$~\cite{thr-Wil26b}; for such circuits Section~\ref{modm:sec} gives stretched-exponential bounds for inner product modulo~$q$ instead. The constant $c_m$ inherits $U_0\approx2^{98.1}$ from~\cite[Lemma~3.2]{thr-Wil26b}. The isolation of one prime power follows~\cite[Section~9]{thr-Wil26}.
\end{remark}

\subsection{Remarks}\label{thr:sec-remarks}

\paragraph{The modulus must be fixed.}
The bounds in Theorem~\ref{thr:thm-ov}(d) weaken as $p$ grows, and this is unavoidable.
If $p>k$ is prime, then $0\le\sum_ix_iy_i<p$, so
$\thrIP_k(x,y)=[\sum_i(x_i\wedge y_i)\not\equiv0\pmod p]$ is a $\thrcl{MOD}_p$
gate over $k$ threshold gates. Accordingly, for $p>k$ the bound of
Theorem~\ref{thr:thm-ov}(d) is already satisfied by $s=k$.

\paragraph{Bounded weights.}
If every threshold
gate has integer weights of absolute value at most $w$, then its matrix has at
most $2kw+1$ distinct rows, hence rank at most $2kw+1$. Then
Lemma~\ref{thr:lem-poly}(a) bounds the rank of the matrix of a degree-$D$
polynomial of $s$ such gates by $\bigl((s+1)(2kw+1)\bigr)^D$. The matrices $H_k$
(in characteristic $\neq2$) and $R_k$ (in every characteristic) have full rank
$N$, which gives exponential lower bounds directly. The theorems above allow
arbitrary weights, and this matters because a single threshold gate with
arbitrary weights can have full rank, for example
$[\sum_i2^{i}x_i\ge\sum_i2^{i}y_i]$.

\paragraph{Relation to the work of Alman and Li.}
Building on Williams~\cite{thr-Wil24}, Alman and
Li~\cite[Theorems~D.3 and~D.4]{thr-AL} showed that depth-two lower bounds of the
form $N^{1+\Omega(1)}$ for $R_k$ and $H_k$ would give $2^{\Omega(n)}$ lower
bounds against $\thrcl{SUM}\circ\thrcl{ETHR}$ for Boolean inner product and
inner product modulo $2$. They also showed that the Orthogonal Vectors
Conjecture implies that $R_k$ has no depth-two circuit whose input and output
layers have degree $N^{o(1)}$~\cite[Theorem~D.2]{thr-AL}. Since the
decompositions of Lemmas~\ref{thr:lem-sum} and~\ref{thr:lem-transfer} give
every input and output node degree at most $\kappa(s+1)$, respectively
$((s+1)(k+2))^D$, combining them with~\cite[Theorem~D.2]{thr-AL}, and
with~\cite[Theorem~D.1]{thr-AL} for $H_k$, yields under that conjecture the
qualitative forms of the bounds over the reals in Theorems~\ref{thr:thm-ip2}
and~\ref{thr:thm-ov}. The results here replace the conjecture by the planar spectral point (Section~\ref{subsec:dependence}),
give explicit bounds, and apply equally to decompositions over finite fields,
which give the $\thrcl{MOD}_p\circ\thrcl{THR}$ bounds. For inner product
modulo~$2$, this route to a $2^{\Omega(k)}$ bound in $\thrcl{SUM}\circ\thrcl{ETHR}$
was observed in~\cite{lin-Obu26}, using~\cite{OAI:The-logarithmic-exponent-of-finite-Fourier-transforms-November-24-2026}.

\paragraph{Range of validity.}
The bounds of Theorem~\ref{thr:thm-ov} lose a factor $(\log N)^6$, inherited from
Proposition~\ref{thr:prop-input}(b), so the resulting lower bounds on $s+1$
exceed $1$ only for large $k$ ($k\ge1853$ for part (a)). The bounds of
Theorems~\ref{thr:thm-ip2} and~\ref{thr:thm-rs}, by contrast, lose only a factor
$k+2$ per gate. For instance, the $\thrcl{SUM}\circ\thrcl{THR}$ bound of
Theorem~\ref{thr:thm-ip2}(a) exceeds $1$ for $k\ge23$ and exceeds $2$, the
trivial bound, for $k\ge29$. Direct evaluation of the same inequalities gives
$k\ge2158$ for part (b) of Theorem~\ref{thr:thm-ov} with threshold gates and for
part (d) with $p=2$, and $k\ge2470$ for part (d) with $p=3$. In
logarithmic form each difference between the two sides increases from $k=283$ on
for the bounds of Theorem~\ref{thr:thm-ov} and from $k=5$ on for those of
Theorem~\ref{thr:thm-ip2}(a), so each inequality holds for all $k$ from its stated
value on.

\paragraph{What the method does not reach.}
The open cases are collected in Section~\ref{sec:conclusion}. Here we only
indicate where the method of this section stops. Boolean inner product is an
$\thrcl{OR}$ of $k$ $\thrcl{AND}$ gates, hence a single threshold gate over $k$
threshold gates. Thus a threshold top gate is
exponentially stronger than a $\thrcl{SUM}$ or $\thrcl{MOD}_p$ top gate here.
Lower bounds for $\thrcl{THR}\circ\thrcl{THR}$ concern sign patterns rather
than exact values, and the matrix method above does not apply to them. For
inner product modulo two of two $k$-bit strings, the note~\cite{cn-146} proves
that $\thrcl{THR}\circ\thrcl{THR}$ circuits need $2^{\Omega(k^{1/12})}$ gates,
even to agree with the function on $51\%$ of the inputs, through the rigidity of the
Walsh--Hadamard matrix over the reals. A
$\thrcl{MOD}_6$ gate is not a low-degree polynomial over any field, so
Lemma~\ref{thr:lem-poly} fails for composite moduli. Finally, an $\thrcl{ETHR}\circ\thrcl{ETHR}$ circuit for $f$ gives a combination of
few equality matrices whose zero pattern is prescribed by $f$, while its nonzero
entries are arbitrary. A lower bound would therefore have to hold for every
matrix with that zero pattern, whereas the depth-two bounds of
Section~\ref{lin:sec} concern specific matrices such as $R_k$ and so do not
apply.

\subsection{An exponential lower bound for \texorpdfstring{$\ENP$}{E-NP}}\label{thr:sec-enp}

The lower bounds of Theorem~D are for explicit functions and use the planar spectral point. For a language in $\ENP$, the algorithmic method gives exponential lower bounds against exact $\SUM\circ\THR$ and $\SUM\circ\ETHR$ circuits without it, and with a larger exponent. The proof uses a succinct reduction to 3SAT with projection structure due to Ben-Sasson and Viola~\cite[Theorem~2.2]{thr-BSV14}, whose proof in the full version (ECCC TR14-017) is a sketch; Appendix~\ref{app:bsv} proves the case used here (Theorem~\ref{app:thm-P}). We use the circuits of Section~\ref{thr:sec-setup} on inputs in $\{0,1\}^m$: a $\SUM\circ\THR$ circuit with $s$ gates computes $c_0+\sum_{t=1}^{s}c_tg_t$ with real $c_t$ and threshold gates $g_t$ of the $m$ input bits, and it computes $f\colon\{0,1\}^m\to\{0,1\}$ if this identity holds on every input; similarly for $\SUM\circ\ETHR$. Since $c_0=c_0[0\cdot z\ge0]=c_0[0\cdot z=0]$, such a circuit is a linear combination of at most $s+1$ threshold (respectively exact threshold) functions.

\begin{theorem}\label{thr:thm-enp}
There is a language $L\in\ENP$ such that, for every $\varepsilon<1/8$, there are infinitely many $m$ for which no $\SUM\circ\ETHR$ circuit and no exact $\SUM\circ\THR$ circuit with at most $2^{\varepsilon m}$ gates computes $L$ on $\{0,1\}^m$.
\end{theorem}

\begin{proof}
We use four results. All running times are for multitape Turing machines.
\begin{itemize}
\item \emph{A succinct reduction to 3SAT with projection structure} (Theorem~\ref{app:thm-P}, the multitape case of~\cite[Theorem~2.2]{thr-BSV14}). Let $M$ be a multitape Turing machine in the model of Appendix~\ref{app:bsv}, running in time $T$ on inputs $(x,y)$ with $|x|=n$, and let $\ell_1=\log T$. For some $\ell_2=O(\log\log T)+O(\log n)$, given $x$ one can compute in time $\mathrm{poly}(n,\log T)$ circuits $S_i\colon\{0,1\}^{\ell_2}\to\{0,1\}^{\ell_1+\ell_2}$ and $b_i\colon\{0,1\}^{\ell_2}\to\{0,1\}$, $i=1,2,3$, with the following property. Let $\varphi_x$ be the 3CNF with $2^{\ell_1+\ell_2}$ variables and clauses whose clause $(\xi,\eta)\in\{0,1\}^{\ell_1}\times\{0,1\}^{\ell_2}$ has the variables $V_i=(\xi,\eta)\oplus S_i(\eta)$ and the sign bits $b_i(\eta)$. Then $\varphi_x$ is satisfiable if and only if $M(x,y)$ accepts for some $y\in\{0,1\}^T$. We use the sign convention of the proof of~\cite[Theorem~1.5]{thr-BSV14}: under an assignment $Y$, literal $i$ of clause $(\xi,\eta)$ is false if and only if $(1-Y(V_i))\oplus b_i(\eta)=1$, which is the convention of Theorem~\ref{app:thm-P}. (Lemma~\ref{lem:wp-construction} uses the opposite convention.)
\item \emph{Rational coefficients}~\cite[Proposition~8 and its proof]{thr-Wil18}. If $\sum_{t\le s}c_tg_t$ takes values in $\{0,1\}$, then it equals $\sum_{t\in I}(j_t/j_0)g_t$ for a set $I$ of at most $s$ indices and integers $j_t$ and $j_0\ne0$ of absolute value at most $s^{s/2}$. This is Cramer's rule for a nonsingular Boolean system of size $|I|$.
\item \emph{Integer weights} (see~\cite{wp-Mur71}). Every threshold function $f$ on $h$ variables equals $[w\cdot z\ge\theta]$ for integers $w_1,\dots,w_h,\theta$ of absolute value at most $B(h)=(h+1)^{(h+1)/2}$. Indeed, the polyhedron of all $(w,\theta)\in\mathbb R^{h+1}$ with $(2f(z)-1)(w\cdot z-\theta)\ge1$ for all $z\in\{0,1\}^h$ is nonempty, because $\theta$ can be lowered until $w\cdot z\ne\theta$ on $\{0,1\}^h$ and then $(w,\theta)$ rescaled, and it contains no line, because the vectors $(z,-1)$, $z\in\{0,1\}^h$, span $\mathbb R^{h+1}$. So it has a vertex. Cramer's rule and Hadamard's inequality, applied to the defining $(h+1)\times(h+1)$ system with entries in $\{0,\pm1\}$, show that a positive integer multiple of that vertex has all entries bounded by $B(h)$, and this multiple still represents $f$.
\item \emph{Sum-Products}~\cite[Theorem~24]{thr-Wil18}. For threshold functions $f_1,\dots,f_r$ on $h$ variables with weights in $[-h^h,h^h]$, the sum $\sum_{x\in\{0,1\}^h}\prod_{i=1}^rf_i(x)$ can be computed in time $2^{h/2}h^{O(r)}$. The algorithm is a meet-in-the-middle count whose sorting steps stay within this bound on multitape Turing machines.
\end{itemize}

Let $L_0$ be a unary language in $\NTIME(2^n)\setminus\NTIME(2^n/n)$ for multitape Turing machines~\cite{thr-SFM78,wp-Zak83}, and let $M$ be the machine of Lemma~\ref{app:lem-verifier} for $L_0$, which runs in time $T=2^{n+c}$. The reduction above gives $\ell_1=n+c$ and $\ell_2=O(\log n)$; let $\nu=\ell_1+\ell_2$. Let $m(n)=n+C\lceil\log_2(n+2)\rceil$, with a constant $C$ so large that $m(n)$ is at least $\nu$ plus the length of $n$ in binary. On an input of length $m(n)$ consisting of $n$ in binary, a variable label $z\in\{0,1\}^\nu$ of $\varphi_{1^n}$ and padding, the algorithm for $L$ computes $\varphi_{1^n}$, finds its lexicographically first satisfying assignment $y$ bit by bit with $\mathsf{NP}$-oracle queries of length $2^n\mathrm{poly}(n)$, and accepts if and only if $y(z)=1$. It rejects if $\varphi_{1^n}$ is unsatisfiable, and on all inputs of other forms. So $L\in\ENP$, and $L$ does not depend on $\varepsilon$.

The statement for $\varepsilon$ implies the statement for every smaller $\varepsilon$, so we may assume that $\varepsilon$ is rational and $0<\varepsilon<1/8$; let $\delta=1/4-2\varepsilon>0$. Suppose that for all large $n$ some exact $\SUM\circ\THR$ circuit with at most $2^{\varepsilon m(n)}$ gates computes $L$ on $\{0,1\}^{m(n)}$. We show that then $L_0\in\NTIME(2^{(1-\delta)n})$, a contradiction. Since $m(n)$ is strictly increasing, this gives infinitely many lengths $m$.

Fix a large $n$ with $1^n\in L_0$, and let $y$ be the first satisfying assignment of $\varphi_{1^n}$. Fixing all input bits other than $z$ turns every threshold function into a threshold function of $z$. By the second and third results above, $y=\sum_{t\le s}(j_t/j_0)g_t$ on $\{0,1\}^\nu$ with $s\le2^{\varepsilon m(n)}+1\le2^{\varepsilon n}n^{O(1)}$, integers $|j_t|,|j_0|\le s^{s/2}$, $j_0\ne0$, and threshold functions $g_t$ with integer weights and thresholds of absolute value at most $B(\nu)$. Call such a description admissible; it has $2^{2\varepsilon n}n^{O(1)}$ bits. On input $1^n$, our nondeterministic algorithm guesses an admissible description of a function $Y$, rejects any guess that violates these bounds, and accepts if and only if (a) $Y$ takes values in $\{0,1\}$ on $\{0,1\}^\nu$ and (b) the assignment $Y$ satisfies $\varphi_{1^n}$. If (a) and (b) hold, then $1^n\in L_0$; conversely, the description of $y$ passes for all large $n$.

\emph{Checking (a).} As in the proof of~\cite[Theorem~17]{thr-Wil18}, (a) holds if and only if $\sum_{z}Y(z)^2(1-Y(z))^2=0$. After multiplying by $j_0^4$ and expanding, this sum consists of at most $s^2+s^3+s^4$ terms, each an integer multiple of a Sum-Product of at most four of the $g_t$ on $\nu$ variables. Since $B(\nu)\le\nu^\nu$, each Sum-Product takes time $2^{\nu/2}\nu^{O(1)}=2^{n/2}n^{O(1)}$, so the Sum-Products of (a) take time $(s^2+s^3+s^4)2^{n/2}n^{O(1)}=2^{(1/2+4\varepsilon)n}n^{O(1)}$. Each multiplier is a product of at most four integers of $O(s\log s)$ bits and one of $O(n)$ bits, so even with schoolbook multiplication the arithmetic takes time $O(s^4(s\log s+n)^2)=2^{6\varepsilon n}n^{O(1)}$.

\emph{Checking (b).} For each of the $2^{\ell_2}=n^{O(1)}$ values of $\eta$, the sign bits $b_i(\eta)$ are constants, the first $\ell_1$ coordinates of $V_i(\xi,\eta)$ are $\xi_j$ or $1-\xi_j$ for distinct indices $j$, and the other coordinates are constants. So each $g_t(V_i(\xi,\eta))$ is a threshold function of $\xi\in\{0,1\}^{\ell_1}$ whose weights and threshold have absolute value at most $(\nu+1)B(\nu)\le\ell_1^{\ell_1}$ for large $n$. Let $u_i=Y\circ V_i$ if $b_i(\eta)=1$ and $u_i=1-Y\circ V_i$ if $b_i(\eta)=0$. Given (a), clause $(\xi,\eta)$ is false if and only if $u_1(\xi)u_2(\xi)u_3(\xi)=1$, so (b) holds if and only if $\sum_\eta\sum_\xi u_1u_2u_3=0$. After multiplying by $j_0^3$ and expanding, this sum consists of at most $n^{O(1)}(s+1)^3$ integer multiples of Sum-Products of at most three threshold functions on $\ell_1$ variables. It is computed in time $2^{(1/2+3\varepsilon)n}n^{O(1)}$, plus $2^{5\varepsilon n}n^{O(1)}$ for the arithmetic.

The guess takes time $2^{2\varepsilon n}n^{O(1)}$, so the total time is at most $2^{(1/2+4\varepsilon)n}n^{O(1)}+2^{6\varepsilon n}n^{O(1)}\le2^{(1-\delta)n}$ for large $n$, because $1/2+4\varepsilon=1-2\delta$ and $6\varepsilon<3/4<1-\delta$. This proves the statement for exact $\SUM\circ\THR$.

For $\SUM\circ\ETHR$, note that $[w\cdot z=\theta]=[w\cdot z\ge\theta]-[w\cdot z\ge\theta']$ on $\{0,1\}^m$, where $\theta'$ is the least value of $w\cdot z$ above $\theta$; if there is none, the second term is omitted. So a $\SUM\circ\ETHR$ circuit with $s$ gates and constant $c_0$ yields an exact $\SUM\circ\THR$ circuit with at most $2s$ gates and the same constant. Given $\varepsilon<1/8$, choose $\varepsilon'$ with $\varepsilon<\varepsilon'<1/8$; then $2\cdot2^{\varepsilon m}\le2^{\varepsilon'm}$ for large $m$. So at each sufficiently large $m$ given by the statement for exact $\SUM\circ\THR$ with $\varepsilon'$, neither an exact $\SUM\circ\THR$ circuit nor a $\SUM\circ\ETHR$ circuit with at most $2^{\varepsilon m}$ gates computes $L$.
\end{proof}

Theorem~\ref{thr:thm-enp} combines the projection form~\cite[Theorem~1.5]{thr-BSV14} of the connection between satisfiability algorithms and lower bounds for $\ENP$ with the Sum-Product algorithm and the Boolean-validity test of Williams~\cite[Theorems~24 and~17]{thr-Wil18}. Williams' connection for $\ENP$~\cite[Theorem~21]{thr-Wil18} needs closure under $\mathsf{NC}^0$ maps, which threshold functions lack, and he stated the resulting bound of sparsity $2^{\Omega(n)}$ for $\SUM\circ\MOD_p\circ\AND_d$ circuits~\cite[Theorem~5]{thr-Wil18}. The constant $1/8$ comes from the $s^4$ terms in the test of~(a). The hard language lies in $\ENP$. For functions in $\mathsf P$, the problem of superpolynomial lower bounds against $\SUM\circ\ETHR$~\cite{thr-ROS94,thr-Wil18} is answered by the results listed in Section~\ref{subsec:results}. An exact $\SUM\circ\THR$ circuit with $s$ gates is a $\THR\circ\THR$ circuit with $s$ bottom gates, and a $\SUM\circ\ETHR$ circuit is an $\ETHR\circ\ETHR$ circuit. So Theorem~\ref{thr:thm-enp} does not improve the lower bounds for $\THR\circ\THR$~\cite{lin-CTW26,thr-Nag26,cn-146}, and it does not show that $\ENP$ lacks polynomial-size $\ETHR\circ\ETHR$ circuits~\cite{thr-Wil24}; that follows from the $2^{\Omega(k)}$ lower bounds of~\cite[Theorem~2]{thr-Wil26b} against $\ETHR\circ\ETHR$ for the complement of disjointness, a function in~$\mathsf P$, which use the planar spectral point.

\section{Composite moduli above threshold gates}\label{modm:sec}

Does inner product modulo~$q$ need a superlinear number of gates in $\MOD_6\circ\THR$ circuits with general threshold gates? For the standard accepting set $\{0\}$, this section answers the question for every $q$ except the integers $2^a3^b$ outside $\{1,2,3,6\}$. For every $q$ with a prime factor other than $2$ and~$3$, in particular for every $q$ coprime to~$6$, such circuits need $2^{\Omega(\sqrt k)}$ gates for every eliminable accepting set (Corollary~\ref{modm:cor-ip}). With accepting set $\{0\}$, polynomial size suffices for the other $q$, and linear size for $q\in\{2,3,6\}$ (Proposition~\ref{modm:prop-upper} and Remark~\ref{modm:rem}). With accepting set $\Z_6\setminus\{0\}$, by contrast, every $q$ that is not a power of $2$ or of~$3$ needs $2^{\Omega(\sqrt k)}$ gates (Theorem~\ref{modm:thm-compl}).

The lower bound follows the method of Williams~\cite[Theorem~8]{thr-Wil26}, who proves bounds of this kind for inner product modulo two and odd moduli. By the Chinese remainder theorem, the output gate yields a test for a single prime power; this test is approximated by a matrix of low rank over a prime field~\cite[Lemmas~5.1 and~6.1]{thr-Wil26} and amplified by random shifts and interpolation~\cite[Lemma~3.1]{thr-Wil26}, as in the remark on unions of tests after~\cite[Theorem~8]{thr-Wil26}; the result contradicts the rigidity of a character table~\cite[Theorem~1]{thr-Wil26}, which Williams derives from the rectangle prices of~\cite{OAI:The-logarithmic-exponent-of-finite-Fourier-transforms-November-24-2026} (Theorems~\ref{lin:bb-plane} and~\ref{lin:bb-rect}); see also~\cite[Theorem~3.1]{cqw26}. Williams' argument needs a witness that is rigid in every characteristic dividing the modulus, and rigid on every part on which a single-prime test can be correct. Inner product modulo two is not rigid in characteristic two, and the witness of~\cite[Theorem~7]{thr-Wil26}, which is rigid over every prime field, is a block sum whose single-prime tests may each be correct on one block only; so the argument does not reach even moduli. We add the witness $f_r$ defined below, for a prime $r\nmid m$, whose rigidity comes from~\cite[Theorem~1]{thr-Wil26} for the character table of $\Z_r^h$ and which makes the argument work for every modulus that misses some prime factor of~$q$, in particular for even moduli; the choice of the test along an elimination order, which covers every eliminable accepting set; a decoding step over $\Z_r$ with unit scaling, which the standard accepting set $\{0\}$ requires; and the projection to inner product modulo~$q$.

\paragraph{Circuits.} A $\MOD_m^A\circ\ACz_d\circ\mathcal G$ circuit consists of one output gate $[\sum_ja_jz_j\bmod m\in A]$, with integer multiplicities $a_j$, above $d\ge0$ layers of $\AND$ and $\mathrm{OR}$ gates (negations free), above a bottom layer of gates from the family~$\mathcal G$ of~\cite[Section~6]{thr-Wil26}: threshold and exact threshold gates with arbitrary real weights, symmetric gates in which each literal occurs at most $(n+S)^{c_0}$ times, for a fixed $c_0$, conjunctions of affine parity constraints and their negations, and rectangles. The accepting set $A\subseteq\Z_m$ is eliminable in the sense of Remark~\ref{M:rem-accept}: under the Chinese remainder theorem $\Z_m\cong\prod_i\Z_{p_i^{e_i}}$, over the maximal prime powers $p_i^{e_i}\,\|\,m$, repeatedly deleting a slice $\{\xi:\xi_i=a\}$ of the current subgrid that lies entirely inside or entirely outside $A$ eventually empties a coordinate. Products $\prod_iA_i$, their complements, $A=\{0\}$ and $A=\Z_m\setminus\{0\}$ are eliminable, and the complement of an eliminable set is eliminable. The size~$S$ counts all gates.

\paragraph{The witness.} For a prime $r$ and $x,y\in\Z_r^h$, given in binary with $b=\lceil\log_2r\rceil$ bits per coordinate, so that $n=bh$ bits go to each party, let $f_r(x,y)=[\ip xy\equiv0\pmod r]$. Correctness is required only on valid encodings.

\begin{theorem}\label{modm:thm-main}
Let $r$ be a prime, $m\ge2$ an integer with $r\nmid m$, and $d\ge0$. There are $c>0$ and $n_0$, depending only on $r$, $m$, $d$ and $c_0$, such that for $n\ge n_0$ every $\MOD_m^A\circ\ACz_d\circ\mathcal G$ circuit computing $f_r$ has at least $2^{c\,n^{1/(2d+2)}}$ gates.
\end{theorem}

\begin{corollary}\label{modm:cor-ip}
Let $m\ge2$, let $q\ge2$ have a prime factor that does not divide $m$, and let $d\ge0$. There are $c>0$ and $k_0$, depending only on $q$, $m$, $d$ and $c_0$, such that for $k\ge k_0$ every $\MOD_m^A\circ\ACz_d\circ\mathcal G$ circuit computing $\MIP_q$ or its negation on $\{0,1\}^k\times\{0,1\}^k$ has at least $2^{c\,k^{1/(2d+2)}}$ gates. In particular, for every $q$ coprime to~$6$, every $\MOD_6^A\circ\THR$ circuit for $\MIP_q$ with an eliminable accepting set~$A$, for example $A=\{0\}$, and arbitrary real weights has $2^{\Omega(\sqrt k)}$ gates.
\end{corollary}

\begin{proposition}\label{modm:prop-upper}
Let $m\ge2$, and let every prime factor of $q$ divide $m$. Then $\MIP_q$ is computed by a $\MOD_m^A$ gate, with $A$ a product under the Chinese remainder theorem, above at most $(k+1)^{q-1}+1$ $\AND$ gates of fan-in at most $2(q-1)$. If $q\mid m$, the $k$ gates $x_i\wedge y_i$ suffice.
\end{proposition}

So, for fixed $m$ and $q$, inner product modulo~$q$ has $\MOD_m\circ\AND$ circuits of polynomial size, with a suitable accepting set that is a product under the Chinese remainder theorem, when every prime factor of $q$ divides~$m$, and otherwise needs stretched-exponential size for every eliminable accepting set, even in $\MOD_m\circ\ACz_d\circ\THR$.

The rigidity input is the following.

\begin{cited}{\cite[Theorem~1]{thr-Wil26}}
Let $G$ be a finite abelian group of order $N$ with $\log_2N\ge16$. Let $K$ be a field in which $N$ is invertible and which contains a primitive root of unity whose order is the exponent of~$G$. If the character table $F_G$ of $G$ over $K$ is $B+E$ with $|\supp E|\le2^{-A}N^2$ and $16\le A\le\log_2N$, then $\log_2\rank_KB>\frac17\sqrt{A\log_2N}$.
\end{cited}

\begin{proof}[Proof of Theorem~\ref{modm:thm-main}]
Write $m=\prod_{i=1}^{r_m}p_i^{e_i}$ with $r_m$ distinct primes, let $L=\sum_ja_jg_j$ be the input of the output gate, and put $u=\ip xy\bmod r$.

\emph{A single-prime test.} Write $\xi=(L\bmod p_i^{e_i})_{i\le r_m}$ for the point of the grid
$\prod_i\Z_{p_i^{e_i}}$ determined by an input. Fix a sequence of deleted slices $\Sigma_1,\dots,\Sigma_R$ for $A$ that empties a coordinate, where
$\Sigma_t$ is the slice $\{\xi:\xi_{i_t}=\kappa_t\}$ of the current subgrid, and let $o_t=1$ if $\Sigma_t\subseteq A$
and $o_t=0$ otherwise. The slices partition the grid, and a point lies in $\Sigma_t$ exactly when $t$ is the least
index with $\xi_{i_t}=\kappa_t$. So for each valid input there is a least $t_0$ with $D_{t_0}=1$, where
$D_t=[L\bmod p_{i_t}^{e_{i_t}}=\kappa_t]$, and the output is $o_{t_0}$. For uniform valid inputs let
$\pi_t=\Pr[t_0=t]$ and $Q_t=\pi_1+\dots+\pi_t$, and let $t^*$ be the least $t$ with $Q_t\ge(2r+1)^{t-R}$; it exists
because $Q_R=1$. If $t^*=1$ then $\pi_{t^*}=Q_1\ge(2r+1)^{1-R}$ and $Q_0=0$. If $t^*>1$ then
$Q_{t^*-1}<(2r+1)^{t^*-1-R}\le Q_{t^*}(2r+1)^{-1}$, so $\pi_{t^*}>2r(2r+1)^{t^*-1-R}$. In both cases
$\pi_{t^*}\ge(2r+1)^{1-R}$ and $Q_{t^*-1}\le\pi_{t^*}/(2r)$. Put $C=D_{t^*}$, and let $Y=f_r$ if $o_{t^*}=1$ and
$Y=\neg f_r$ if $o_{t^*}=0$. On $\{t_0=t^*\}$ the output is $o_{t^*}$, so $C=Y=1$ there, and $C=1$, $Y=0$ forces
$t_0<t^*$. Hence
\[
  \sigma:=\Pr[C=1,\ Y=1]\ \ge\ \sigma_0:=(2r+1)^{1-R},\qquad \nu:=\Pr[C=1,\ Y=0]\ \le\ \sigma/(2r).
\]
This refines the splitting of~\cite[Theorem~8]{thr-Wil26}. Put $p=p_{i_{t^*}}$ and $e=e_{i_{t^*}}$. Note that $p\ne r$.
Since $R\le\sum_ip_i^{e_i}$ and $\Z_m$ has finitely many subsets, all constants below depend only on $r$, $m$, $d$
and~$c_0$.

\emph{Low rank over $\F_p$.} By Lemma~\ref{thr:lem-poly}(b), $C$ is a polynomial of degree at most $p^e-1$ over $\F_p$ in the $g_j$. By~\cite[Lemma~6.1]{thr-Wil26}, each bottom gate has a random $\F_p$-matrix with $0/1$ entries, pointwise error at most $\varepsilon'$ and $\log_2$-rank $O_p(\log((n+S+2)/\varepsilon'))$. By~\cite[Lemma~5.1]{thr-Wil26}, each $\AND$ or $\mathrm{OR}$ layer multiplies the $\log_2$-rank by $O_p(L_0)$, where $L_0=\log_2(n+S+2)$. Give every gate below the output the error $\varepsilon'=\varepsilon/S$, with $\varepsilon=\sigma_0/(8r)$, and fix the coins by averaging. The result is a matrix $\tilde C$ on valid rows and columns that differs from $C$ in at most $\varepsilon N^2$ entries, where $N=r^h$, and has $\log_2\rank\tilde C=O_{r,m,d,c_0}(L_0^{d+1})$. It is $0/1$-valued, because the approximations have $0/1$ values and the polynomial of Lemma~\ref{thr:lem-poly}(b) agrees with a Boolean function.

\emph{Amplification over $\Z_r^h$.} Let $\omega\in\overline{\F}_p$ be a primitive $r$-th root of unity. Take $T$ independent copies with uniform $\alpha_c,\beta_c\in\Z_r^h$ and $\lambda_c\in\Z_r^\times$, and put $z_c=\lambda_cx+\alpha_c$ and $w_c=y+\beta_c$. Then $\ip{z_c}{w_c}=\lambda_cu+s_c$ with $s_c=\lambda_c\ip x{\beta_c}+\ip{\alpha_c}y+\ip{\alpha_c}{\beta_c}$. Put $v_c=-s_c/\lambda_c$, so that $v_c=u-\ip{z_c}{w_c}/\lambda_c$. As a function of $(x,y)$, $v_c$ is a function of $x$ plus a function of $y$, so the matrix $([v_c=v])_{x,y}$ has rank at most $r$. The matrix $(\tilde C(z_c,w_c))_{x,y}$ is $\tilde C$ with permuted rows and columns. So $B_{c,v}=\tilde C(z_c,w_c)\,[v_c=v]$ has rank at most $r\rank\tilde C$.

Fix $(x,y)$. The pair $(z_c,w_c)$ is uniform and independent of $\lambda_c$. A copy with $\tilde C(z_c,w_c)=1$ and $\ip{z_c}{w_c}\ne0$ marks a uniformly random value $v_c\ne u$. A copy with $\tilde C(z_c,w_c)=1$ and $\ip{z_c}{w_c}=0$ marks $u$. Then:
\begin{itemize}
\item If $Y=f_r$, the true value is marked with probability at least $\sigma-\varepsilon$ and each wrong value with
probability at most $(\nu+\varepsilon)/(r-1)$.
\item If $Y=\neg f_r$, the true value is marked with probability at most $\nu+\varepsilon$ and each wrong value with
probability at least $(\sigma-\varepsilon)/(r-1)$. This case needs the scaling by $\lambda_c$.
\end{itemize}
Since $\nu\le\sigma/(2r)$ and $\varepsilon=\sigma_0/(8r)$, in both cases the two rates differ by at least
$\sigma_0/(4r)$. Let $V_v=\sum_cB_{c,v}$, and let $\tau$ be $T$ times the midpoint of the two rates (the exact marking
probabilities of the fixed matrix $\tilde C$, which the construction may use). With $T=O(r^2\sigma_0^{-2}\log r)$ copies, Hoeffding's inequality and a union bound over $v$ show that, except with probability $2^{-16}$ at each entry, every $V_v$ lies on the correct side of~$\tau$: the count of the true value lies above $\tau$ if $Y=f_r$ and below it if $Y=\neg f_r$, and the counts of the wrong values lie on the other side. Let $g\colon\{0,\dots,T\}\to\{0,1\}$ be the indicator of the side of the true value, written in the binomial basis as in~\cite[Lemma~3.1]{thr-Wil26}, so that $g(V_v)$ is a polynomial of degree at most $T$ in the $0/1$ marks $B_{1,v},\dots,B_{T,v}$, without division in $\F_p$. Then
\[
  \tilde F=\sum_{v\in\Z_r}\omega^v\,g(V_v)
\]
equals $\omega^u$ except with probability $2^{-16}$ at each entry, and $\rank\tilde F\le r(1+r\rank\tilde C)^T$. Fixing the copies by averaging leaves at most $2^{-16}N^2$ entries in which $\tilde F$ differs from the character table $(\omega^{\ip xy})_{x,y}$ of $\Z_r^h$.

\emph{Conclusion.} The cited theorem applies over $\overline{\F}_p$, because $p\ne r$. With $A=16$ it gives $\frac47\sqrt{h\log_2r}<\log_2\rank\tilde F=O_{r,m,d,c_0}(L_0^{d+1})$. For $S\le n$ this is impossible once $n$ is large. Otherwise $L_0=O(\log S)$, and $\log S\ge c\,n^{1/(2d+2)}$.
\end{proof}

\begin{proof}[Proof of Corollary~\ref{modm:cor-ip}]
Let $r\mid q$ be a prime with $r\nmid m$, and put $s=q/r$ and $c_j=2^j\bmod r\in\{1,\dots,r-1\}$. For $x\in\Z_r^h$ with binary digits $x_{i,t}$, let $X(x)$ list, for each coordinate $i$ and each pair $(t,t')$ of digit positions, the bit $x_{i,t}$ with multiplicity $s\,c_{t+t'}$, and let $Y(y)$ list $y_{i,t'}$ in the same positions. Then
\[
  \ip{X(x)}{Y(y)}=s\sum_{i,t,t'}c_{t+t'}\,x_{i,t}\,y_{i,t'}\equiv s\,\ip xy\pmod q,
\]
so $\MIP_q(X(x),Y(y))=f_r(x,y)$, with $k=hk_1$ and $k_1=s\sum_{t,t'}c_{t+t'}\le s(r-1)b^2$. For other $k$, take $h=\lfloor k/k_1\rfloor$ and fix the remaining coordinates to~$0$. Substituting $X(x)$ and $Y(y)$ into a circuit for $\MIP_q$ gives a circuit for $f_r$ of the same size and depth with gates of the same types: threshold and exact threshold gates on repeated or constant bits are such gates on the original bits, literal repetitions in symmetric gates grow by a factor $O_q(1)$, affine parity constraints stay affine, and rectangles stay rectangles. A circuit for the negation of $\MIP_q$ is covered by complementing the accepting set. Theorem~\ref{modm:thm-main} applies, since $n=bh=\Theta_q(k)$.
\end{proof}

\begin{proof}[Proof of Proposition~\ref{modm:prop-upper}]
The construction is the standard one by Lucas's theorem and the Chinese remainder theorem, as in~\cite{M-BBR}. Let $w=\sum_iz_i$ with $z_i=x_i\wedge y_i$. If $q\mid m$, then $[\,(m/q)w\bmod m\in\{0\}\,]=\MIP_q$. In general, let $p^a\,\|\,q$. By Lucas's theorem, as in the proof of Lemma~\ref{thr:lem-poly}(b), $[w\equiv0\pmod{p^a}]=\prod_{t<a}(1-e_{p^t}(z)^{p-1})$ over $\F_p$, a polynomial of degree $p^a-1\le q-1$ in~$z$. After multilinearization its monomials are $\AND$s of at most $2(q-1)$ input bits, and at most $(k+1)^{q-1}$ monomials occur for all $p\mid q$ together. Let $P_p$ be an integer lift of this polynomial, and choose integers $M_i\equiv1\pmod{p_i^{e_i}}$ with $M_i\equiv0\pmod{m/p_i^{e_i}}$. Put $L=\sum_{i:\,p_i\mid q}M_iP_{p_i}(z)$. Then $L\bmod p_i^{e_i}$ is congruent modulo $p_i$ to $[w\equiv0\pmod{p_i^{a_i}}]$ for every $p_i\mid q$, where $p_i^{a_i}\,\|\,q$. So $A=\prod_iA_i$, with $A_i=\{\alpha:\alpha\equiv1\pmod{p_i}\}$ if $p_i\mid q$ and $A_i=\Z_{p_i^{e_i}}$ otherwise, accepts exactly when $w\equiv0\pmod q$, since every prime factor of $q$ divides~$m$. The constant term of $L$ is a constant gate, or a shift of $A$, which is again a product.
\end{proof}

\begin{remark}\label{modm:rem}
If $r\mid m$, then $f_r$ has a $\MOD_m\circ\AND_2$ circuit of linear size, so Theorem~\ref{modm:thm-main} needs $r\nmid m$; Proposition~\ref{modm:prop-upper} shows that the hypothesis of Corollary~\ref{modm:cor-ip} is needed as well. For $q=2^a3^b\notin\{1,2,3,6\}$ we do not know whether $\MOD_6\circ\THR$ circuits with accepting set $\{0\}$ for $\MIP_q$ need superlinear size. In Proposition~\ref{modm:prop-upper} the accepting set can be $\{0\}$: if $q\mid m$, give each gate the multiplicity $m/q$, and in general use Remark~\ref{M:rem-accept}(a). With accepting set $\Z_m\setminus\{0\}$, polynomial size suffices when $q=p_i^a$ is a power of a prime $p_i$ dividing~$m$: with $P$ an integer lift of the Lucas polynomial for $[w\equiv0\pmod{p_i^a}]$ and $M_i$ as in the proof of Proposition~\ref{modm:prop-upper}, the input $M_ip_i^{e_i-1}P(z)$ is nonzero modulo $m$ exactly when $w\equiv0\pmod{p_i^a}$. And for the other $q$ whose prime factors all divide~$m$, Theorem~\ref{modm:thm-compl} gives $2^{\Omega(k^{1/(2d+2)})}$ for threshold gates of arbitrary weight, and Remark~\ref{M:rem-accept}(c) gives $2^{\Omega(k)}$ when the bottom gates have bounded weight. The lower bounds of Theorem~\ref{modm:thm-main} and Corollary~\ref{modm:cor-ip} hold for every eliminable accepting set, since the decoding tolerates the small one-sided error of a test chosen along an elimination order. Theorem~M holds for every eliminable accepting set as well (Theorem~\ref{M:thm-elim}). Accepting sets with a mixed core, such as $m=6$ and $A=\{0,1\}$, are open here, since every test above involves a single prime. The results are stated for exact computation; for odd $m$ and inner product modulo two, \cite[Theorem~8]{thr-Wil26} also allows agreement $1-1/(2r_m)+\delta$.
\end{remark}

\begin{theorem}\label{modm:thm-compl}
Let $m\ge2$ and $d\ge0$, and let $q\ge2$ be an integer that is not a power of a prime dividing~$m$. Let
$A\subseteq\Z_m$ correspond under the Chinese remainder theorem to the complement of a product $\prod_iB_i$ with
$B_i\subseteq\Z_{p_i^{e_i}}$, for example $A=\Z_m\setminus\{0\}$. There are $c>0$ and $k_0$, depending only on $q$,
$m$, $d$ and $c_0$, such that for $k\ge k_0$ every $\MOD_m^A\circ\ACz_d\circ\mathcal G$ circuit computing $\MIP_q$
has at least $2^{c\,k^{1/(2d+2)}}$ gates. The same holds for circuits computing $\neg\MIP_q$ when $A$ is a product,
for example $A=\{0\}$.
\end{theorem}

\begin{proof}
The second statement follows from the first by complementing $A$. We use the projection in the proof of
Corollary~\ref{modm:cor-ip}, with $s=1$, with $r$ replaced by $q$, and with multiplicities $c_j\in\{0,\dots,q-1\}$, $c_j\equiv2^j\pmod q$.
It turns a circuit for $\MIP_q$ into a circuit of the same size and type that computes
$f_q(x,y)=[\ip xy\equiv0\pmod q]$ for $x,y\in\Z_q^h$ given in binary.

Let $L$ be the input of the output gate and $T_i=[L\bmod p_i^{e_i}\notin B_i]$. The circuit accepts exactly when some
$T_i=1$, so $T_i\le f_q$ for every $i$. Since $\Pr[f_q=1]\ge1/q$, some $T=T_i$ has
$\Pr[T=1]\ge\sigma_0:=1/(qr_m)$. Put $p=p_i$ and $e=e_i$. By Lemma~\ref{thr:lem-poly}(b), $T$ is a polynomial of
degree at most $p^e-1$ over $\F_p$ in the gates.

Since $q$ is not a power of $p$, some prime $\ell\ne p$ divides $q$; write $q=\ell^aq'$ with $\ell\nmid q'$. The
Chinese remainder theorem, applied coordinatewise, identifies $x\in\Z_q^h$ with a pair
$(\hat x,x')\in\Z_{\ell^a}^h\times\Z_{q'}^h$, and $f_q(x,y)=f_{\ell^a}(\hat x,\hat y)\,f_{q'}(x',y')$. For fixed
$(x',y')$, the entries with these components form a combinatorial rectangle. On it $T\le f_{\ell^a}(\hat x,\hat y)$,
and $T\equiv0$ unless $f_{q'}(x',y')=1$.

Construct the low-rank approximation $\tilde C$ of $T$ as in the proof of Theorem~\ref{modm:thm-main}, with
$\varepsilon=\sigma_0^2/(128q')$. The rectangles with $f_{q'}(x',y')=1$ have total measure at least $1/q'$. Averaging
over them gives one, $\mathfrak B$, on which $T$ has density at least $\sigma_0/2$ and $\tilde C$ errs in at most a
$\sigma_0/32$ fraction of the entries.

On $\mathfrak B$ we run the amplification of that proof over $G=\Z_{\ell^a}^h$, with a primitive $\ell^a$-th root of
unity $\omega\in\overline{\F}_p$, which exists since $\ell\ne p$. Since $T\le f_{\ell^a}$ on $\mathfrak B$, a copy
marks a wrong value only where $\tilde C$ errs. So the true value is marked with probability at least
$15\sigma_0/32$, and each wrong value with probability at most $\sigma_0/32$. The threshold $\tau=T'\sigma_0/4$ and
$T'=\lceil11\sigma_0^{-2}(\ln\ell^a+12)\rceil$ copies separate them except with probability $2^{-16}$ at each entry.
This is the case $Y=f_r$ of that proof, except that each wrong value is bounded by the total error of $\tilde C$ on $\mathfrak B$ rather than by $(\nu+\varepsilon)/(r-1)$; so the primality of $r$, which that bound uses, is not needed here, and the scaling $\lambda_c$ may be taken to be $1$.

The result agrees with the character table of $G$ in all but $2^{-16}|G|^2$ entries and has $\log_2$-rank
$O_{q,m,d,c_0}(L_0^{d+1})$. The cited theorem, applied over $\overline{\F}_p$, in which $|G|=\ell^{ah}$ is invertible,
gives the bound as before.
\end{proof}

\begin{remark}\label{modm:rem-compl}
With Proposition~\ref{modm:prop-upper} and Remark~\ref{modm:rem}, this decides, for the two standard accepting sets and
fixed $m$ and $q$, whether $\MIP_q$ has polynomial-size circuits:
\begin{itemize}
\item With accepting set $\{0\}$, $\MIP_q$ has polynomial-size $\MOD_m\circ\AND$ circuits if every prime factor of
  $q$ divides $m$. Otherwise it needs $2^{\Omega(k^{1/(2d+2)})}$ gates in $\MOD_m\circ\ACz_d\circ\mathcal G$
  (Corollary~\ref{modm:cor-ip}).
\item With accepting set $\Z_m\setminus\{0\}$, polynomial size suffices if $q$ is a power of a prime dividing $m$.
  Otherwise $2^{\Omega(k^{1/(2d+2)})}$ gates are needed (Corollary~\ref{modm:cor-ip} and
  Theorem~\ref{modm:thm-compl}).
\end{itemize}
For $m=6$ and threshold gates of arbitrary weight, $\MIP_q$ with accepting set $\Z_6\setminus\{0\}$ therefore needs
$2^{\Omega(\sqrt k)}$ gates for every $q$ that is not a power of $2$ or of $3$. With accepting set $\{0\}$, by contrast,
it has polynomial-size circuits for every $q=2^a3^b$.

The proof uses that, for the complement of a product, each single-prime test is exactly one-sided. For a product
the tests are one-sided for the negation instead, and a test in characteristic $p$ may then be the low-rank function
$[\ip xy\not\equiv0\pmod{p^a}]$.
\end{remark}

\section{Polynomial lower bounds for \texorpdfstring{$\MOD_m\circ\THR$}{MOD-m o THR} circuits}\label{tp:sec}
\providecommand{\tpIP}{\mathrm{IP}}
\providecommand{\tpL}{\mathcal{L}}
\providecommand{\tpG}{\mathcal{G}}
\providecommand{\tpP}{\mathcal{P}}
\providecommand{\tpE}{\mathbb{E}}
\providecommand{\tpcut}{d}
\providecommand{\tpgated}{H_{\mathrm{gt}}}

Throughout this section, $N$ denotes the number of gates of a
circuit; in Sections~\ref{sec:prelim}--\ref{thr:sec} it denotes the order of a matrix,
such as $N=2^k$. We study depth-two circuits that compute
$\tpIP_q(x,y)=[\ip xy\equiv0\pmod q]$ with a $\MOD_m$ gate on top of linear
threshold gates whose weights are arbitrary real numbers. Here $m$ is square-free and
coprime to $q$ unless stated otherwise. Theorem~\ref{M:thm} gives exponential lower bounds when every
bottom gate depends on $x$ through a linear form with small integer weights. For
threshold gates with real weights we prove polynomial lower bounds when the gates are
regular, consist of regular gates and juntas on matched pairs, have bounded or sparse
heads, share a light set, or have heads on power-law bodies (Theorem~\ref{tp:thm-T}),
and, for parity tops, when they have random power-law weights
(Corollary~\ref{tp:cor-hc}). The strongest bounds go past $k^{1.5}$, for instance
$k^{5/3}$ for gates with one arbitrary head coordinate on harmonic bodies, and, for
$q\ge3$, $k^{2}$ for random gates with power-law weights, up to logarithmic factors.

A standard argument~\cite[proof of Theorem~4]{thr-ROS94} shows that an arbitrary top
gate over $N$ threshold gates needs $N\ge k\log_2\sec(\pi/(2q))-\log_2(q-1)$ to compute
$\tpIP_q$, and in particular $N\ge k/2$ for $q=2$ (for threshold circuits of any depth
computing $\tpIP_2$ this bound is due to Gr\"oger and Tur\'an~\cite{tp-GT91}). Indeed, the communication
matrix of a threshold gate contains, inside each of its submatrices, a monochromatic
rectangle of at least a quarter of the size of that submatrix, so all $N$ gates are
constant on a rectangle of measure at least $4^{-N}$. But every rectangle on which
$\tpIP_q$ is constant has measure at most $(q-1)^2\cos^{2k}(\pi/(2q))$, by the
spectral norm of
$(\omega^{j\ip xy})_{x,y}=\bigl(\begin{smallmatrix}1&1\\1&\omega^j\end{smallmatrix}\bigr)^{\otimes k}$
for $\omega=e^{2\pi i/q}$ and $j\not\equiv0\pmod q$. The argument applies to every
gate of the form $[a(x)\ge b(y)]$, including the $x$-threshold gates of
Definition~\ref{tp:def-gates}, but it needs the circuit to be correct on all inputs,
whereas Corollary~\ref{tp:cor-hc} and the bounds of
Sections~\ref{nc:sec}--\ref{nc:sec-G} need correctness only on a swap-closed set.
For Andreev's function, the proof of~\cite[Theorem~1.1]{lin-KW16}
gives $\Omega(n^{3/2}/\log^3n)$ gates also with a $\MOD_m$ top gate for every
$m=o(n)$, or with a symmetric top gate, although this is not stated there. The proof
uses the top gate only through the number of functions computed by a top gate over $t$
threshold gates on $\log n$ variables, which is $2^{O(t\log^2n)}$ in these cases too.

The proofs reuse the covering step of the proof of Theorem~\ref{M:thm} without change:
for square-free $m$ it replaces the circuit by $\F_p$-linear combinations of its gates,
one for each prime $p\mid m$ (Section~\ref{tp:sec-frame}). A \emph{swap-closure}
argument (Section~\ref{tp:sec-swap}) then shows that a linear combination of few gates
that vanishes on one level set of $\ip xy\bmod q$ vanishes almost everywhere. Its flat
case is Theorem~\ref{nc:thm-SC}.

Sections~\ref{tp:sec-frame}--\ref{tp:sec-random} treat square-free moduli $m$.
Sections~\ref{nc:sec}--\ref{nc:sec-G} treat parity tops, $m=2$, by methods that
use the parity top directly. They contain the compression bound
(Theorem~\ref{nc:thm-DT}), which holds for every modular top gate and already covers
the $x$-regular case of Theorem~\ref{tp:thm-T}(a) (Remark~\ref{tp:rem-DT}), and the
bounds for ramp families and random flat directions collected in Table~\ref{nc:tab-map}. Remark~\ref{tp:rem-thresholds} records the implied
thresholds on $k$.

\subsection{The model and the reduction to linear covers}\label{tp:sec-frame}

We keep the conventions of Section~\ref{M:sec}. Vectors $x,y\in\{0,1\}^k$ are
identified with their supports, $Y:=\supp(y)$, and $\tpL_r$ is the level set
$\{(x,y):\ip xy\equiv r\pmod q\}$ of Definition~\ref{M:def-ip}. The
\emph{level} of $(x,y)$ is $|x\cap Y|\bmod q$.

\begin{definition}[Gates]\label{tp:def-gates}
\leavevmode
\begin{enumerate}[label=(\alph*)]
\item A \emph{threshold gate} is a function
  $g(x,y)=[\ip wx+\ip vy\ge\theta]$ with $w,v\in\R^k$ and $\theta\in\R$. We call
  $w$ its \emph{$x$-weights} and $v$ its \emph{$y$-weights}.
\item More generally, an \emph{$x$-threshold gate} is a function
  $g(x,y)=[\ip wx\ge t(y)]$ with $w\in\R^k$ and an arbitrary function
  $t\colon\{0,1\}^k\to\R$. Its \emph{cut} at $(x,y)$ is
  $\tpcut(x,y):=t(y)-\ip wx$. A threshold gate is an $x$-threshold gate with
  $t(y)=\theta-\ip vy$.
\item The \emph{flatness} of a nonzero vector $u$ is
  $\tau(u):=\|u\|_\infty/\|u\|_2$. A gate is \emph{$x$-regular} with parameter
  $\tau$ if $w\ne0$ and $\tau(w)\le\tau$. A threshold gate is \emph{$y$-regular}
  if $v\ne0$ and $\tau(v)\le\tau$, and \emph{jointly regular} if $(w,v)\ne0$ and
  $\tau((w,v))\le\tau$, where $(w,v)\in\R^{2k}$.
\end{enumerate}
\end{definition}

Typical flat vectors have $\tau=\Theta(k^{-1/2})$. Most regularity hypotheses
below are of the form $\tau\le Ck^{-1/2}$ for a constant $C$; Theorem~\ref{tp:thm-kh} also allows $\tau\le k^{-c}$.

A $\MOD_m\circ\THR$ circuit with $N$ gates computes
$C(x,y)=[\sum_{j=1}^{N}a_jg_j(x,y)\bmod m\in A]$, where $a_j\in\Z$, the $g_j$ are
threshold gates, and $A=\{0\}$ or $A=\Z_m\setminus\{0\}$. This is
Definition~\ref{M:def-model} with threshold gates in place of $\SYM_w$ gates.
Accepting sets $\{b\}$ and $\Z_m\setminus\{b\}$ cost one constant gate, as in
Remark~\ref{M:rem-accept}.

\begin{lemma}[Linear covers]\label{tp:lem-linear}
Let $m=p_1\cdots p_{r_m}$ be square-free, let $g_1,\dots,g_N$ be
$\{0,1\}$-valued functions on a set $X$, and let $a\in\Z^N$. For $i\le r_m$ let
$\bar a_{ij}\in\F_{p_i}$ be the residue of $a_j$, and put
$F_i:=\sum_{j=1}^{N}\bar a_{ij}g_j$, a function from $X$ to $\F_{p_i}$. Then for
every $z\in X$,
\[
  \sum_{j=1}^{N}a_jg_j(z)\equiv0\pmod m
  \iff F_i(z)=0\ \text{for all } i\le r_m .
\]
\end{lemma}

\begin{proof}
By the Chinese remainder theorem the left side holds if and only if
$\sum_ja_jg_j(z)\equiv0\pmod{p_i}$ for every $i$, and modulo $p_i$ this sum equals
$F_i(z)$.
\end{proof}

Lemma~\ref{tp:lem-linear} is the case $e=1$ of the covering step
(Lemmas~\ref{M:lem-digit} and~\ref{M:lem-crt}): for a prime $p$ the digit
polynomial $Q_0$ is the sum itself, which is linear in the gates. For a prime
power $p^e$ with $e\ge2$ the covers contain products of up to $p^{e-1}$ gates,
and the arguments below do not apply to them. This is why $m$ is square-free in
Sections~\ref{tp:sec-frame}--\ref{tp:sec-random}.

\begin{definition}[Vanishing property]\label{tp:def-vanishing}
Let $p$ be a prime, let $\mathfrak g=(g_1,\dots,g_N)$ be a family of functions
$\{0,1\}^k\times\{0,1\}^k\to\{0,1\}$, and let $\delta\ge0$. The family has the
\emph{$\delta$-vanishing property over $\F_p$} if every $F=\sum_{l=1}^{N}c_lg_l$
with $c\in\F_p^{N}$ that vanishes on some level set $\tpL_r$ satisfies
$\Pr_{x,y}[F(x,y)\ne0]\le\delta$ for independent uniform $x,y\in\{0,1\}^k$.
\end{definition}

For $q\ge2$ let $\lambda_q:=|3+e^{2\pi i/q}|/4<1$, as in the proof of
Theorem~\ref{M:thm}. For uniform $(x,y)$ and every $b\in\Z_q$ we have
$|\Pr[\tpL_b]-1/q|\le\lambda_q^k$ (Section~\ref{M:sec-proofM}). We use this in the
form $\Pr[\tpL_b]\ge1/(2q)$ for $k\ge k_0(q)$. Here and below $k_0(q)$ and
$g_0(q)$ denote constants that depend only on $q$; each statement in which they
appear holds once they are large enough.

\begin{proposition}[Reduction]\label{tp:prop-reduction}
Let $q\ge2$, let $m=p_1\cdots p_{r_m}$ be square-free, and let
$\mathfrak g=(g_1,\dots,g_N)$ be a family of functions
$\{0,1\}^k\times\{0,1\}^k\to\{0,1\}$. Suppose that for every $i\le r_m$ the
family has the $\delta$-vanishing property over $\F_{p_i}$, where
$\delta<(1/q-\lambda_q^k)/r_m$. Then no circuit
$[\sum_{j=1}^{N}a_jg_j\bmod m\in A]$ with $a\in\Z^N$ and $A\in\{\{0\},\Z_m\setminus\{0\}\}$
computes $\tpIP_q$ or $\neg\tpIP_q$.
\end{proposition}

\begin{proof}
Suppose such a circuit computes $f\in\{\tpIP_q,\neg\tpIP_q\}$, and let $F_i$ be the
linear covers of Lemma~\ref{tp:lem-linear}. Then
$\{(x,y):\sum_ja_jg_j\not\equiv0\pmod m\}=\bigcup_i\supp F_i$. The case analysis
in the proof of Theorem~\ref{M:thm} uses only this identity. It gives
$r\in\{0,1\}$ and $Z\in\{\tpL_0,\tpL_0^{c}\}$ with $\bigcup_i\supp F_i=Z$ and
$Z\cap\tpL_r=\emptyset$, and it shows $\Pr[Z]\ge1/q-\lambda_q^k$. So every $F_i$
vanishes on $\tpL_r$, and some $i$ has
$\Pr[F_i\ne0]\ge(1/q-\lambda_q^k)/r_m>\delta$. But $F_i$ is an
$\F_{p_i}$-linear combination of $g_1,\dots,g_N$, so this contradicts the
$\delta$-vanishing property.
\end{proof}

\begin{remark}[Comparison with Theorem~\ref{M:thm}]\label{tp:rem-compare}
\leavevmode
\begin{enumerate}[label=(\alph*)]
\item Proposition~\ref{tp:prop-reduction} takes the place of
  Lemma~\ref{M:lem-twosided} and the end of the proof of Theorem~\ref{M:thm}.
  There, each cover is a Young sum, and the one-sided lemma
  (Theorem~\ref{M:thm-osl}) shows that it vanishes at every generic point. A
  threshold gate whose $x$-weights take many distinct values has no block
  structure in the sense of Lemma~\ref{M:lem-young}, so the one-sided lemma does
  not apply. The vanishing property is proved instead by swap closure.
\item The vanishing property is a statement about families of gates, not about
  single gates. Some of our hypotheses are joint conditions on all gates of a
  circuit, for instance a common light set (Theorem~\ref{tp:thm-lo}) or the common
  set $B$ of condition (B2) in Definition~\ref{tp:def-P}. The
  property is applied to the family of gates of one circuit, since every cover is a
  combination of that circuit's gates.
\item The one-sided lemma needs $p\nmid q$. The swap-closure argument for gates
  without junta structure does not use this hypothesis, and for $p=q$ it is sharp
  up to a logarithmic factor (Remark~\ref{tp:rem-pq}). The arguments for
  junta layers use $p\nmid q$ in exactly one step (Step~4 of the proof of
  Lemma~\ref{tp:lem-swap-junta}), and there it is necessary.
\end{enumerate}
\end{remark}

\subsection{Swap closure}\label{tp:sec-swap}

Throughout this subsection $q\ge2$ and a prime $p$ are fixed, and
$h_0:=\lfloor q/2\rfloor$. Every level $b\ne r$ is of the form $r+h$ or $r-h$
with $1\le h\le h_0$.

\begin{definition}[Moves]\label{tp:def-moves}
Let $1\le h\le h_0$. An \emph{$h$-move} is a pair $\omega=(I,J)$ of disjoint
$h$-element subsets of $[k]$. Its \emph{coordinates} are the elements of $I\cup J$.
It lies \emph{inside} $G\subseteq[k]$ if $I\cup J\subseteq G$, and it
\emph{avoids} $V$ if $(I\cup J)\cap V=\emptyset$. It is \emph{applicable} at
$x$ if $I\cap x=\emptyset$ and $J\subseteq x$, and then
$x^{\omega}:=(x\setminus J)\cup I$. The \emph{reverse} move
$\omega^{-1}:=(J,I)$ is applicable at $x^{\omega}$ and leads back to $x$. A move
applicable at $x$ is
\begin{itemize}
\item \emph{descending} at $(x,y)$ if $I\cap Y=\emptyset$ and $J\subseteq Y$, so
  that $|x^{\omega}\cap Y|=|x\cap Y|-h$;
\item \emph{ascending} at $(x,y)$ if $I\subseteq Y$ and $J\cap Y=\emptyset$, so
  that $|x^{\omega}\cap Y|=|x\cap Y|+h$;
\item \emph{level-preserving inside $Y$} if $I\cup J\subseteq Y$.
\end{itemize}
\end{definition}

Moves change $x$ only. Let $\omega$ be a fixed $h$-move, and let $(x,y)$ be
random such that the pairs $(x_i,y_i)$, for $i\in I\cup J$, are independent and
uniform on $\{0,1\}^2$. Then $\omega$ is descending at $(x,y)$ with probability
exactly $4^{-2h}$, since this requires $(x_i,y_i)=(0,0)$ for $i\in I$ and
$(x_j,y_j)=(1,1)$ for $j\in J$. The same holds for ascending moves. The events
for pairwise coordinate-disjoint moves are independent.

\begin{lemma}\label{tp:lem-level}
Let $F$ vanish on $\tpL_r$. If $(x,y)\in\tpL_{r+h}$, then $F(x^{\omega},y)=0$ for
every $h$-move $\omega$ that is descending at $(x,y)$. If $(x,y)\in\tpL_{r-h}$, then
$F(x^{\omega},y)=0$ for every ascending $h$-move $\omega$.
\end{lemma}

\begin{proof}
A descending $h$-move lowers $|x\cap Y|$ by exactly $h$, and an ascending one
raises it by $h$. In both cases $(x^{\omega},y)\in\tpL_r$.
\end{proof}

\begin{definition}[Jumps, cells and activity]\label{tp:def-jumps}
Let $w\in\R^k$, let $G\subseteq[k]$ with $|G|\ge2$, and let $1\le h\le h_0$.
\begin{enumerate}[label=(\alph*)]
\item For an $h$-move $\omega=(I,J)$ put
  $\delta_w(\omega):=\sum_{i\in I}w_i-\sum_{j\in J}w_j$. For $d\in\R$ the
  \emph{jump function} is
  $T_{w,d}(\omega):=[\delta_w(\omega)\ge d]-[0\ge d]$, defined for all
  $h$-moves.
\item Let $\Delta_G(w):=\{\delta_w(\omega):\omega\text{ an $h$-move inside }G\}\cup\{0\}$.
  A \emph{cell} is a point of $\Delta_G(w)$ or a connected component of
  $\R\setminus\Delta_G(w)$. There are at most $2|\Delta_G(w)|+1\le3|G|^{2h}$
  cells, and for $d$ in a fixed cell the restriction of $T_{w,d}$ to the moves
  inside $G$ does not depend on $d$.
\item The \emph{range} of $w$ on $G$ is
  \[
    \rho_G(w):=\max_{i\in G}w_i-\min_{i\in G}w_i .
  \]
  An $x$-threshold gate with $x$-weights $w$ is \emph{$G$-active} at $(x,y)$ (for
  $h$-moves) if its cut satisfies $\tpcut(x,y)\in(-h\rho_G(w),h\rho_G(w)]$.
\end{enumerate}
\end{definition}

If an $h$-move $\omega$ is applicable at $x$, then
$\ip w{x^{\omega}}=\ip wx+\delta_w(\omega)$. Hence every $x$-threshold gate
$g=[\ip wx\ge t(y)]$ satisfies
\begin{equation}\label{tp:eq-jump}
  g(x^{\omega},y)-g(x,y)=T_{w,\tpcut(x,y)}(\omega).
\end{equation}
For an $h$-move inside $G$ we have $|\delta_w(\omega)|\le h\rho_G(w)$, by pairing
the elements of $I$ with those of $J$. So if the gate is not $G$-active at $(x,y)$,
then $T_{w,\tpcut(x,y)}$ vanishes on all $h$-moves inside $G$: either
$\tpcut>h\rho_G(w)\ge\max(\delta_w(\omega),0)$ and both indicators are $0$, or
$\tpcut\le-h\rho_G(w)\le\min(\delta_w(\omega),0)$ and both are $1$. We use only this
implication; for $h\ge2$ its converse can fail. The count of cells holds
because there are at most $|G|^{2h}$ moves inside $G$, and
$2(|G|^{2h}+1)+1\le3|G|^{2h}$ for $|G|\ge2$.

The next lemma is the probabilistic core of the method. It isolates the union
bound of the swap-closure argument, in a form that allows a fixed target, a
sub-grid and an excluded set.

\begin{lemma}[Closure]\label{tp:lem-swap}
Let $1\le h\le h_0$, let $E\subseteq G\subseteq[k]$ with $|G\setminus E|\ge2$, and let $\mu$
be a probability measure on $\{0,1\}^k\times\{0,1\}^k$ under which the pairs
$(x_i,y_i)$, $i\in G$, are independent and uniform on $\{0,1\}^2$, and
independent of $(x_i,y_i)_{i\notin G}$. Let $\kappa$ be an $\F_p$-valued function
on the $h$-moves inside $G\setminus E$. Let $w_1,\dots,w_N\in\R^k$ and
$c\in\F_p^N$, and let $d_1,\dots,d_N$ and $f$ be functions on
$\{0,1\}^k\times\{0,1\}^k$ with values in $\R$ and in $\F_p$, respectively. For
$(x,y)$ let
\[
  A(x,y):=\bigl\{l:\ c_l\ne0,\ d_l(x,y)\in(-h\rho_{G\setminus E}(w_l),h\rho_{G\setminus E}(w_l)]\bigr\},
\]
and for $h$-moves $\omega$ inside $G\setminus E$ let
\[
  M_{x,y}(\omega):=\sum_{l\in A(x,y)}c_l\,T_{w_l,d_l(x,y)}(\omega).
\]
Let $a\ge0$ and $m'\ge1$ be integers, and let $\mathcal B$ be the set of $(x,y)$ such that
\begin{enumerate}[label=(\roman*)]
\item $|A(x,y)|\le a$;
\item $M_{x,y}(\omega)=-f(x,y)-\kappa(\omega)$ for every $h$-move $\omega$ inside
  $G\setminus E$ that is descending at $(x,y)$;
\item there is no $V\subseteq G$ with $|V|\le2h(m'-1)$ such that
  $M_{x,y}(\omega)=-f(x,y)-\kappa(\omega)$ for every $h$-move $\omega$ inside
  $G\setminus(E\cup V)$.
\end{enumerate}
Then
\[
  \mu(\mathcal B)\le p\,\bigl(1+3|G|^{2h}N\bigr)^{a}\,\bigl(1-4^{-2h}\bigr)^{m'}.
\]
The same holds with ascending moves in place of descending moves in~(ii).
\end{lemma}

\begin{proof}
A \emph{configuration} is a triple $\theta=(A,(\gamma_l)_{l\in A},\varphi)$, where
$A\subseteq\{l:c_l\ne0\}$ has $|A|\le a$, each $\gamma_l$ is a cell of
$\Delta_{G\setminus E}(w_l)$, and $\varphi\in\F_p$. There are at most
$p\sum_{j\le a}\binom Nj(3|G|^{2h})^{j}\le p(1+3|G|^{2h}N)^a$ configurations.
For $\theta$ let $M_\theta(\omega):=\sum_{l\in A}c_lT_{w_l,d}(\omega)$ with
$d\in\gamma_l$ in the $l$-th term, and let
\[
  Z_\theta:=\{\omega\text{ inside }G\setminus E:\ M_\theta(\omega)=-\varphi-\kappa(\omega)\}.
\]
Let $Z_\theta^{c}$ be the set of the remaining moves inside $G\setminus E$. These
objects depend only on $\theta$ and on the fixed data
$(w_l,c_l)_l$, $\kappa$, $G$ and $E$. The configuration of $(x,y)$ is
$\theta(x,y):=(A(x,y),(\gamma_l(x,y))_l,f(x,y))$, where $\gamma_l(x,y)$ is the
cell containing $d_l(x,y)$. Then $M_{x,y}=M_{\theta(x,y)}$ on the moves inside $G\setminus E$.

Fix $\theta$. Suppose first that $Z_\theta^{c}$ contains $m'$ pairwise
coordinate-disjoint moves $\omega_1,\dots,\omega_{m'}$. If
$(x,y)\in\mathcal B$ and $\theta(x,y)=\theta$, then by~(ii) no $\omega_s$ is
descending at $(x,y)$. Each $\omega_s$ is descending with $\mu$-probability
$4^{-2h}$, independently, because the $\omega_s$ have disjoint coordinates in $G$.
So this case contributes at most $(1-4^{-2h})^{m'}$. Suppose next that
$Z_\theta^{c}$ contains no $m'$ pairwise coordinate-disjoint moves. Choose a
maximal family of pairwise coordinate-disjoint moves in $Z_\theta^{c}$, and let
$V$ be the set of their coordinates. Then $|V|\le2h(m'-1)$, and by maximality
every move in $Z_\theta^{c}$ meets $V$. So every move inside $G\setminus(E\cup V)$
lies in $Z_\theta$, and no $(x,y)$ with $\theta(x,y)=\theta$ satisfies~(iii).
Summing over $\theta$ gives the bound. The ascending case is identical.
\end{proof}

The second ingredient is a clique count in the Johnson graph of a slice.

\begin{lemma}[Cliques]\label{tp:lem-clique}
Fix $y$, a set $Y'\subseteq Y$, a set $W\subseteq[k]\setminus Y'$, and integers
$1\le h\le s\le|Y'|$. Let $\Sigma:=\{x:|x\cap Y'|=s,\ x\setminus Y'=W\}$ and
$n':=|Y'|-s+h$. Let $\mathcal E\subseteq\Sigma$, and suppose that every
$x\in\mathcal E$ has a set $V(x)\subseteq[k]$ with $|V(x)|\le v$, where $vh<s$,
such that $x^{\omega}\notin\mathcal E$ for every $h$-move $\omega=(I,J)$ with
$I\subseteq Y'\setminus x$, $J\subseteq x\cap Y'$ and $\omega$ avoiding $V(x)$.
Then
\[
  \frac{|\mathcal E|}{|\Sigma|}\le
  \Bigl(\frac1{\binom{n'}{h}}+\frac{(v+h)h}{n'}\Bigr)\Big/\Bigl(1-\frac{vh}s\Bigr).
\]
In particular, if $s\ge g/8$, $|Y'|-s\ge g/8$ and $vh\le s/2$ for some $g\ge1$,
then $|\mathcal E|/|\Sigma|\le32h(v+h)/g$.
\end{lemma}

\begin{proof}
For an $(s-h)$-subset $B\subseteq Y'$ consider the \emph{clique}
$K(B):=\{B\cup Q\cup W:\ Q\subseteq Y'\setminus B,\ |Q|=h\}$. It has
$\binom{n'}{h}$ members. If $x=B\cup Q\cup W$ and $x'=B\cup Q'\cup W$ with
$Q\cap Q'=\emptyset$, then $x'=x^{\omega}$ for the move $\omega=(Q',Q)$, which has
$Q'\subseteq Y'\setminus x$ and $Q\subseteq x\cap Y'$. Each $x\in\Sigma$ lies in
exactly $\binom sh$ cliques, one for each $h$-subset $Q$ of $x\cap Y'$.

Call $x=B\cup Q\cup W\in\mathcal E$ \emph{exempt in $K(B)$} if $Q$ meets $V(x)$,
and let $\mathrm{ex}(B)$ be the number of exempt members of $\mathcal E$ in
$K(B)$. Suppose some $x=B\cup Q\cup W\in\mathcal E\cap K(B)$ is not exempt. Every
other member $x'=B\cup Q'\cup W$ of $\mathcal E\cap K(B)$ has $Q'$ meeting
$Q\cup V(x)$, since otherwise $\omega=(Q',Q)$ avoids $V(x)$ and $x^{\omega}=x'$,
which is excluded. At most $(v+h)\binom{n'-1}{h-1}$ sets $Q'\subseteq Y'\setminus B$
meet a fixed set of size at most $v+h$. Hence in all cases
\[
  |\mathcal E\cap K(B)|\le1+(v+h)\binom{n'-1}{h-1}+\mathrm{ex}(B).
\]
Sum over all $B$. The left sides add up to $\binom sh|\mathcal E|$. The number of
cliques is $\binom{|Y'|}{s-h}=|\Sigma|\binom sh/\binom{n'}{h}$, by counting the pairs
$(B,Q)$ in two ways. Finally, $\sum_B\mathrm{ex}(B)$ counts the pairs $(x,Q)$
with $x\in\mathcal E$ and $Q$ an $h$-subset of $x\cap Y'$ meeting $V(x)$, so it
is at most $|\mathcal E|\,v\binom{s-1}{h-1}$. Dividing by $\binom sh$ and using
$\binom{n'-1}{h-1}/\binom{n'}{h}=h/n'$ and $\binom{s-1}{h-1}/\binom sh=h/s$ gives
the first claim. For the second, $n'\ge g/8$, so the bracket is at most
$8(1+(v+h)h)/g\le16(v+h)h/g$, and the denominator is at least $1/2$.
\end{proof}

The third ingredient bounds the expected number of active gates. We use
Esseen's inequality~\cite{tp-Esseen}, in the following form: every real random
variable $S$ with characteristic function $\phi_S$ satisfies
\begin{equation}\label{tp:eq-esseen}
  \sup_{z\in\R}\Pr\bigl[|S-z|\le\lambda\bigr]\le2\Bigl(\frac{96}{95}\Bigr)^2\lambda
  \int_{|t|\le1/(2\lambda)}|\phi_S(t)|\,dt\qquad(\lambda>0).
\end{equation}
For completeness we recall the proof. The function
$\psi(y):=\bigl(\sin(y/2)/(y/2)\bigr)^2=\int_{-1}^{1}(1-|s|)e^{isy}\,ds$ is
nonnegative, and $\psi(y)\ge(1-1/96)^2=(95/96)^2$ for $|y|\le1/2$, since
$\sin x/x\ge1-x^2/6$. Hence, for every $z$,
\[
  \Bigl(\frac{95}{96}\Bigr)^2\Pr\bigl[|S-z|\le\lambda\bigr]
  \le\tpE\,\psi\Bigl(\frac{S-z}{2\lambda}\Bigr)
  =2\lambda\int_{|t|\le1/(2\lambda)}(1-2\lambda|t|)\,\phi_S(t)\,e^{-itz}\,dt ,
\]
and the right-hand side is at most $2\lambda\int_{|t|\le1/(2\lambda)}|\phi_S(t)|\,dt$.

\begin{lemma}[Small balls and activity]\label{tp:lem-act}
Let $C_{\mathrm E}:=(96/95)^2\sqrt{8\pi}<5.12$ and $h\ge1$.
\begin{enumerate}[label=(\alph*)]
\item Let $u\in\R^m\setminus\{0\}$, let $X_1,\dots,X_m$ be independent and
  uniform on $\{0,1\}$, and let $S=\sum_ju_jX_j$. Then for every
  $\lambda\ge\|u\|_\infty/(2\pi)$,
  $\sup_z\Pr[|S-z|\le\lambda]\le2C_{\mathrm E}\lambda/\|u\|_2$.
\item Let $w\in\R^k$, $H\subseteq[k]$ and $G\subseteq[k]\setminus H$ with $|G|\ge2$. Suppose the
  vector $w^\circ$ obtained from $w$ by setting the coordinates in $H$ to $0$ is
  nonzero and satisfies $\tau(w^\circ)\le\tau$. Let $x$ be uniform and let $Z$ be a
  real random variable such that $(Z,(x_i)_{i\in H})$ is independent of
  $(x_i)_{i\notin H}$. Then
  \[
    \Pr\bigl[Z-\ip wx\in(-h\rho_G(w),h\rho_G(w)]\bigr]\le20.5\,h\tau .
  \]
\item Let $g=[\ip wx+\ip vy\ge\theta]$ be a threshold gate with $(w,v)\ne0$ and
  $\tau((w,v))\le\tau$. Then for uniform $(x,y)$ and every $G\subseteq[k]$ with $|G|\ge2$,
  \[
    \Pr\bigl[\theta-\ip wx-\ip vy\in(-h\rho_G(w),h\rho_G(w)]\bigr]\le20.5\,h\tau .
  \]
\end{enumerate}
\end{lemma}

\begin{proof}
(a) We have $|\phi_S(t)|=\prod_j|\cos(u_jt/2)|$. For $|t|\le1/(2\lambda)$ every
factor has $|u_jt/2|\le\|u\|_\infty/(4\lambda)\le\pi/2$, and $|\cos z|\le e^{-z^2/2}$
for $|z|\le\pi/2$. So $|\phi_S(t)|\le e^{-\|u\|_2^2t^2/8}$, whose integral over $\R$
is $\sqrt{8\pi}/\|u\|_2$. Now apply~\eqref{tp:eq-esseen}.

(b) Condition on $Z$ and on $(x_i)_{i\in H}$. Then $Z-\ip wx=Z'-S$ with $Z'$
fixed and $S=\sum_{i\notin H}w_ix_i$. Since $G\cap H=\emptyset$,
$h\rho_G(w)\le2h\|w^\circ\|_\infty$. Apply~(a) with $u=w^\circ$ and
$\lambda=2h\|w^\circ\|_\infty$, which is at least $\|w^\circ\|_\infty/(2\pi)$. The
bound is $4C_{\mathrm E}h\,\tau(w^\circ)\le20.5\,h\tau$.

(c) Apply~(a) to the $2k$ independent summands $w_ix_i$ and $v_iy_i$, with
$u=(w,v)$ and $\lambda=2h\|(w,v)\|_\infty$, since
$h\rho_G(w)\le2h\|w\|_\infty\le2h\|(w,v)\|_\infty$. The bound is
$4C_{\mathrm E}h\,\tau((w,v))\le20.5\,h\tau$.
\end{proof}

For $h=1$ and flat directions, Lemma~\ref{nc:lem-activity} gives the smaller constant $4.4$
through the Berry--Esseen theorem, at the price of an additive error term in the
small-ball bound.

We now combine the three lemmas. The result is the basic vanishing statement
for families without junta structure.

\begin{lemma}[Vanishing on a sub-grid]\label{tp:lem-swap-grid}
Let $F=\sum_{l=1}^{N}c_lg_l$ with $c\in\F_p^N$ and $x$-threshold gates
$g_l=[\ip{w_l}x\ge t_l(y)]$ with cuts $d_l$, and suppose $F$ vanishes on $\tpL_r$.
Let $G\subseteq[k]$ be a fixed set with $|G|\ge2$, and put
\[
  a_G:=\sum_{l=1}^{N}\Pr_{x,y}\bigl[d_l(x,y)\in(-h_0\rho_G(w_l),h_0\rho_G(w_l)]\bigr].
\]
For $\varepsilon\in(0,1)$ let $a:=\lceil2qa_G/\varepsilon\rceil$ and
$m':=\lceil16^{h_0}\bigl(a\ln(1+3|G|^{2h_0}N)+\ln(2qp/\varepsilon)\bigr)\rceil$.
Then for $k\ge k_0(q)$,
\[
  \Pr_{x,y}[F(x,y)\ne0]\le2\varepsilon+\frac{64h_0^2m'}{|G|}+4qe^{-|G|/32}.
\]
In particular, for fixed $p$ and $q$ and $N\ge1$,
$\Pr[F\ne0]\le2\varepsilon+C_{p,q}\bigl((a_G/\varepsilon+1)\ln(N|G|/\varepsilon)/|G|\bigr)+4qe^{-|G|/32}$.
\end{lemma}

\begin{proof}
If $2h_0^2m'>|G|/16$, the bound exceeds $1$. So assume $2h_0^2m'\le|G|/16$. Since
$F=0$ on $\tpL_r$ and every other level is $r\pm h$ for some $1\le h\le h_0$, it
suffices to bound $\Pr[F\ne0\mid\tpL_{r+h}]$ and $\Pr[F\ne0\mid\tpL_{r-h}]$. We
treat $\tpL_{r+h}$. The case $\tpL_{r-h}$ is the same with ascending moves. For
$k\ge k_0(q)$ we have $\Pr[\tpL_{r+h}]\ge1/(2q)$, so conditioning on the level
multiplies probabilities by at most $2q$.

Apply Lemma~\ref{tp:lem-swap} with $\mu$ uniform, $E=\emptyset$,
$\kappa\equiv0$, the cuts $d_l$ and $f=F$. By~\eqref{tp:eq-jump}, and since gates
that are not $G$-active do not jump on moves inside $G$, every $h$-move $\omega$
inside $G$ applicable at $x$ satisfies $F(x^{\omega},y)-F(x,y)=M_{x,y}(\omega)$.
On $\tpL_{r+h}$, Lemma~\ref{tp:lem-level} therefore gives property~(ii) with
$f=F$. Hence, given $\tpL_{r+h}$, outside the set $\mathcal B$ and outside
$\{|A|>a\}$ there is $V(x,y)\subseteq G$ with $|V|\le v:=2h(m'-1)$ such that
$M_{x,y}(\omega)=-F(x,y)$ for every $h$-move $\omega$ inside $G\setminus V$. For
the moves that are applicable at $x$ this gives
$F(x^{\omega},y)=F(x,y)+M_{x,y}(\omega)=0$, that is,
\begin{equation}\label{tp:eq-star}
  F(x^{\omega},y)=0\quad\text{for every $h$-move $\omega$ inside $G\setminus V$ applicable at $x$.}
\end{equation}
Since $(1-4^{-2h})^{m'}\le e^{-m'/16^{h_0}}$ and $h\le h_0$, the choice of $m'$
gives $\Pr[\mathcal B\mid\tpL_{r+h}]\le2qp(1+3|G|^{2h_0}N)^ae^{-m'/16^{h_0}}\le\varepsilon$.
A gate that is $G$-active for $h$-moves is $G$-active for $h_0$-moves, so
$\tpE|A|\le a_G$, and Markov's inequality gives
$\Pr[|A|>a\mid\tpL_{r+h}]\le2qa_G/a\le\varepsilon$.

Now fix $y$ and a slice $\Sigma=\{x:|x\cap Y\cap G|=s,\ x\setminus(Y\cap G)=W\}$
contained in the level $r+h$. Given the slice, $x$ is uniform on $\Sigma$. Let
$\mathcal E$ be the set of $x\in\Sigma$ with $F(x,y)\ne0$ at which~\eqref{tp:eq-star}
holds. A level-preserving move inside $Y\cap G$ maps $\Sigma$ to itself, so
by~\eqref{tp:eq-star} the hypothesis of Lemma~\ref{tp:lem-clique} holds with
$Y'=Y\cap G$. If $s\ge|G|/8$ and $|Y\cap G|-s\ge|G|/8$, then $vh\le2h_0^2m'\le s/2$,
and Lemma~\ref{tp:lem-clique} with $g=|G|$ gives density at most
$32h(v+h)/|G|\le64h_0^2m'/|G|$. The variables $s$ and $|Y\cap G|-s$ are
$\mathrm{Bin}(|G|,\frac14)$ under the uniform measure. By Hoeffding's
inequality~\cite{M-Hoeffding} each is below $|G|/8$ with probability at most
$e^{-|G|/32}$, so atypical slices have probability at most $4qe^{-|G|/32}$ given
the level. Adding the four contributions gives the bound. The last statement
follows from $\ln(1+3|G|^{2h_0}N)\le2h_0\ln|G|+\ln N+2$.
\end{proof}

\begin{remark}\label{tp:rem-sg}
For $G=[k]$ and $x$-regular gates with parameter $\tau$, Lemma~\ref{tp:lem-act}(b)
with $H=\emptyset$ gives $a_{[k]}\le20.5h_0\tau N$. Then
Lemma~\ref{tp:lem-swap-grid} is, up to constants, the swap-closure theorem for flat
gates (Theorem~\ref{nc:thm-SC}): $\Pr[F\ne0]=o(1)$ whenever
$\tau N\log(Nk)=o(k)$. That theorem is stated for each level $r\pm h$, and ours for
uniform $(x,y)$. The two forms are equivalent up to the factor $2q$. The proof of Lemma~\ref{tp:lem-swap-grid} does not need
$p\nmid q$. A sub-grid $G$ and a general activity
bound are what Sections~\ref{tp:sec-flat}--\ref{tp:sec-ht} need. The bound on $\Pr[F\ne0]$ depends on the gates
only through the expected number $a_G$ of active gates, so any $o(|G|/\log(N|G|))$
gates with no condition at all may be added to a family with small $a_G$.
\end{remark}

\subsection{Gates with few active members: regular gates, sparse heads, light sets}\label{tp:sec-flat}

In this subsection the vanishing property follows directly from
Lemma~\ref{tp:lem-swap-grid}, by bounding the expected number of active gates on a
suitable grid. The first result uses the symmetry $\ip xy=\ip yx$ to measure
activity on either side.

\begin{theorem}[Activity on either side]\label{tp:thm-scpm}
Let $F=\sum_{l=1}^{N}c_lg_l$ over $\F_p$, with threshold gates
$g_l=[\ip{w_l}x+\ip{v_l}y\ge\theta_l]$, vanish on $\tpL_r$. Put
$d_l:=\theta_l-\ip{w_l}x-\ip{v_l}y$ and
\begin{align*}
  \alpha^x_l&:=\Pr\bigl[d_l\in(-h_0\rho_{[k]}(w_l),h_0\rho_{[k]}(w_l)]\bigr],\\
  \alpha^y_l&:=\Pr\bigl[d_l\in(-h_0\rho_{[k]}(v_l),h_0\rho_{[k]}(v_l)]\bigr].
\end{align*}
Then the conclusion of Lemma~\ref{tp:lem-swap-grid} holds with $G=[k]$ and with
$a_G$ replaced by
\[
  \min\Bigl(\sum_l\alpha^x_l,\ \sum_l\alpha^y_l\Bigr).
\]
Moreover
\[
  \alpha^x_l\le20.5h_0\min\bigl(\tau(w_l),\tau((w_l,v_l))\bigr),\qquad
  \alpha^y_l\le20.5h_0\min\bigl(\tau(v_l),\tau((w_l,v_l))\bigr),
\]
where a flatness is read as $+\infty$ if the vector is $0$. In particular, if
$\tau\le Ck^{-1/2}$ and all gates are $x$-regular, or all are $y$-regular, or all
are jointly regular with parameter $\tau$, then for fixed $p,q,C$ and every
$\varepsilon\in(0,1)$,
\[
  \Pr[F\ne0]\le2\varepsilon+C'_{p,q,C}\Bigl(\frac{N}{\varepsilon\sqrt k}+1\Bigr)\frac{\ln(Nk/\varepsilon)}{k}+4qe^{-k/32}.
\]
In the $x$-regular case the thresholds $\theta_l-\ip{v_l}y$ may be replaced by
arbitrary functions $t_l(y)$, and in the $y$-regular case the thresholds
$\theta_l-\ip{w_l}x$ by arbitrary functions $s_l(x)$.
\end{theorem}

\begin{proof}
With $\sum_l\alpha^x_l$ this is Lemma~\ref{tp:lem-swap-grid} with $G=[k]$, since
$a_{[k]}=\sum_l\alpha^x_l$. For the other sum let $\tilde F(x,y):=F(y,x)$. Then
\[
  \tilde F(x,y)=\sum_lc_l\bigl[\ip{v_l}x\ge\theta_l-\ip{w_l}y\bigr]
\]
is an $\F_p$-combination of $x$-threshold gates with $x$-weights $v_l$, and its
cuts are $\tilde d_l(x,y)=d_l(y,x)$. It vanishes on $\tpL_r$ because
$\ip yx=\ip xy$. The map $(x,y)\mapsto(y,x)$ preserves the uniform measure, so
$\Pr[F\ne0]=\Pr[\tilde F\ne0]$, and the quantity $a_{[k]}$ of $\tilde F$ equals
$\sum_l\alpha^y_l$. Lemma~\ref{tp:lem-swap-grid} applied to $\tilde F$ gives the
claim. For the bounds on $\alpha^x_l$, apply Lemma~\ref{tp:lem-act}(b) with
$H=\emptyset$ and $Z=\theta_l-\ip{v_l}y$, and Lemma~\ref{tp:lem-act}(c). The bounds
on $\alpha^y_l$ follow by the same exchange of $x$ and $y$. In the three regular
cases, $\min(\sum_l\alpha^x_l,\sum_l\alpha^y_l)\le20.5h_0CNk^{-1/2}$, and
the last display follows from Lemma~\ref{tp:lem-swap-grid}. The final sentence
holds because Lemma~\ref{tp:lem-swap-grid} and Lemma~\ref{tp:lem-act}(b) allow
arbitrary thresholds.
\end{proof}

The theorem shows that the obstruction to swap closure is \emph{two-sided}. A
family is covered when its activity is small on one side, whichever side that is.
For example, gates with harmonic $x$-weights in arbitrary orders and flat
$y$-weights have large $x$-activity but $y$-activity $O(k^{-1/2})$, so they are
covered up to $N=o(k^{1.5}/\log k)$. Each application must use one move type for
all gates. So a family that mixes gates with large $x$-activity and gates with
large $y$-activity is not covered by Theorem~\ref{tp:thm-scpm}.

For power-law weights we use Esseen's inequality~\eqref{tp:eq-esseen} again. Now
the characteristic function decays only like $\exp(-c|t|^{1/\alpha})$.

\begin{lemma}[Power-law sums]\label{tp:lem-es}
Let $\alpha>1/2$, $0<c_0\le c_1$, $s>0$ and $n_1\ge4$. Let $u\in\R^k$, and let
$i_1,\dots,i_{n_1}$ be distinct coordinates with
$c_0sn^{-\alpha}\le|u_{i_n}|\le c_1sn^{-\alpha}$ for $n\le n_1$. Let $x$ be
uniform on $\{0,1\}^k$, put $I:=\{i_1,\dots,i_{n_1}\}$, and let $Z$ be a real
random variable such that $(Z,(x_i)_{i\notin I})$ is independent of $(x_i)_{i\in I}$.
Then for every $\varepsilon\ge(c_1/\pi)(4/n_1)^{\alpha}s$,
\[
  \Pr\bigl[|\ip ux-Z|\le\varepsilon\bigr]\le C_{\mathrm{ES}}\,\frac{\varepsilon}{s},
\]
where $C_{\mathrm{ES}}$ depends only on $\alpha$, $c_0$ and $c_1$.
\end{lemma}

\begin{proof}
Dividing $u$, $Z$ and $\varepsilon$ by $s$ we may assume $s=1$. Condition on $Z$
and on all $x_i$ with $i\notin I$. It suffices to bound
$\sup_z\Pr[|S-z|\le\varepsilon]$ for $S=\sum_{n\le n_1}u_{i_n}x_{i_n}$, whose
characteristic function satisfies $|\phi_S(t)|=\prod_{n\le n_1}|\cos(u_{i_n}t/2)|$.

Fix $t$ with $|t|\le1/\varepsilon$, and let $n_0:=\max\bigl(1,\lceil(c_1|t|/\pi)^{1/\alpha}\rceil\bigr)$.
By the range of $\varepsilon$, $(c_1|t|/\pi)^{1/\alpha}\le n_1/4$, so
$n_0\le n_1/4+1\le n_1/2$. For $n\ge n_0$ we have
$|u_{i_n}t/2|\le c_1n_0^{-\alpha}|t|/2\le\pi/2$, and $|\cos z|\le e^{-z^2/2}$ for
$|z|\le\pi/2$. Hence
\[
  |\phi_S(t)|\le\exp\Bigl(-\frac{t^2}8\sum_{n_0\le n\le n_1}u_{i_n}^2\Bigr)
  \le\exp\Bigl(-\frac{c_0^2t^2}{8}\sum_{n=n_0}^{2n_0}n^{-2\alpha}\Bigr)
  \le\exp\Bigl(-\frac{c_0^2t^2}{8}2^{-2\alpha}n_0^{1-2\alpha}\Bigr),
\]
where we used $2n_0\le n_1$. If $|t|\le\pi/c_1$ then $n_0=1$ and the exponent is at least
$c_0^2t^2/8^{\alpha+1}$. Otherwise $n_0\le2(c_1|t|/\pi)^{1/\alpha}$, and since
$1-2\alpha<0$ the exponent is at least $c|t|^{2+(1-2\alpha)/\alpha}=c|t|^{1/\alpha}$
for some $c=c(\alpha,c_0,c_1)>0$. In both cases $|\phi_S|$ is bounded by an
integrable function of $t$ that depends only on $(\alpha,c_0,c_1)$. Now apply
\eqref{tp:eq-esseen} with $\lambda=\varepsilon$.
\end{proof}

The next theorem asks for a \emph{common light set}: a set of coordinates on which
every gate has small weights.

\begin{theorem}[Common light set]\label{tp:thm-lo}
Let $F=\sum_{l=1}^{N}c_lg_l$ over $\F_p$, with $x$-threshold gates
$g_l=[\ip{w_l}x\ge t_l(y)]$, vanish on $\tpL_r$. Let $\varepsilon_0\in(0,1]$ and
$L\subseteq[k]$ with $|L|\ge\varepsilon_0k$. Suppose every gate is of one of the
following two kinds.
\begin{itemize}
\item[(flat)] There is a set $H_l\subseteq[k]\setminus L$ such that the vector
  $w_l^\circ$, obtained from $w_l$ by setting the coordinates in $H_l$ to $0$, is
  nonzero and satisfies $\tau(w_l^\circ)\le\tau$.
\item[(light)] There are an order $\pi_l$ of $[k]$ and a scale $s_l>0$ such that
  $c_0s_ln^{-\alpha}\le|w_l(\pi_l(n))|\le c_1s_ln^{-\alpha}$ for all $n\le k$, and
  every $i\in L$ has $\pi_l$-rank at least $\varepsilon_0k$. Here $\alpha>1/2$
  and $0<c_0\le c_1$ are the same for all gates of this kind.
\end{itemize}
Let $N_{\mathrm{f}}$ and $N_{\mathrm{l}}$ be the numbers of gates of the two kinds. Then
\[
  a_L\le20.5h_0\,\tau N_{\mathrm f}+C_{\mathrm{L}}\,(\varepsilon_0k)^{-\alpha}N_{\mathrm l},
\]
with $C_{\mathrm L}$ depending only on $(\alpha,c_0,c_1,h_0)$, and
Lemma~\ref{tp:lem-swap-grid} applies with $G=L$. In particular, for fixed
$p,q,\alpha,c_0,c_1$, we have $\Pr[F\ne0]=o(1)$ whenever $\varepsilon_0k/\log(Nk)\to\infty$
and $(\tau N_{\mathrm f}+(\varepsilon_0k)^{-\alpha}N_{\mathrm l})\log(Nk)=o(\varepsilon_0k)$.
For $\tau\le Ck^{-1/2}$ this holds for $N_{\mathrm f}=o(\varepsilon_0k^{1.5}/\log k)$
and $N_{\mathrm l}=o(\varepsilon_0^{1+\alpha}k^{1+\alpha}/\log k)$, provided
$\varepsilon_0k/\log k\to\infty$, for instance for fixed $\varepsilon_0$.
\end{theorem}

\begin{proof}
For a gate of the first kind, $L\cap H_l=\emptyset$. Lemma~\ref{tp:lem-act}(b) with
$H=H_l$, $G=L$ and $Z=t_l(y)$ bounds its $L$-activity by $20.5h_0\tau$.
For a gate of the second kind, every $i\in L$ has rank at least $\varepsilon_0k$,
so $\rho_L(w_l)\le2\max_{i\in L}|w_l(i)|\le2c_1s_l(\varepsilon_0k)^{-\alpha}$.
Its cut $t_l(y)-\ip{w_l}x$ is $L$-active only if
$|t_l(y)-\ip{w_l}x|\le\varepsilon':=2h_0c_1s_l(\varepsilon_0k)^{-\alpha}$. Apply
Lemma~\ref{tp:lem-es} with $n_1=k$, the coordinates $\pi_l(1),\dots,\pi_l(k)$ and
$Z=t_l(y)$, at the scale
$\max\bigl(\varepsilon',(c_1/\pi)(4/k)^{\alpha}s_l\bigr)$. This gives activity at
most $C_{\mathrm L}(\varepsilon_0k)^{-\alpha}$ (for $k\le3$ the bound is trivial once $C_{\mathrm L}\ge3^\alpha$). The remaining statements follow from
Lemma~\ref{tp:lem-swap-grid} with $|G|=|L|\ge\varepsilon_0k$.
\end{proof}

The $y$-dependence of every gate in Theorem~\ref{tp:thm-lo} is arbitrary, and the
two kinds may be mixed. Exchanging $x$ and $y$ as in
Theorem~\ref{tp:thm-scpm} gives the same statement with a common light set on the
$y$-side. Two consequences are worth stating.
\begin{itemize}
\item \emph{Two-sided mixtures.} Take $x$-regular gates with arbitrary
  $y$-dependence, including power-law $y$-weights, together with gates whose
  $x$-weights are power laws with a common light set $L$. The bound holds for
  $N_{\mathrm f}=o(k^{1.5}/\log k)$ and $N_{\mathrm l}=o(k^{1+\alpha}/\log k)$.
\item \emph{Doubly power-law gates.} Gates
  $[\sum_nx_{\pi_l(n)}a_l(n)+\sum_ny_{\varrho_l(n)}b_l(n)\ge\theta_l]$ with
  power-law $a_l$, arbitrary $b_l$, and a common light set for the orders $\pi_l$,
  are covered for $N=o(k^{1+\alpha}/\log k)$.
\end{itemize}
The hypothesis is a common light set, not a common order. A common order of the
bulk is neither necessary nor sufficient: in the family of
Proposition~\ref{tp:prop-witness} all bodies share one order, but every coordinate is
the top coordinate of three gates, so there is no light set at all.

The special case in which every gate is of the first kind is the case of sparse
heads.

\begin{corollary}[Sparse heads]\label{tp:cor-ls}
Let $F=\sum_{l=1}^{N}c_lg_l$ over $\F_p$, with $x$-threshold gates
$g_l=[\ip{w_l}x\ge t_l(y)]$, vanish on $\tpL_r$. Suppose each gate has a head set
$H_l\subseteq[k]$ of any size such that $w_l$ with the coordinates in $H_l$ set to
$0$ is zero or $\tau$-regular, where $\tau\ge0$, and that
$L:=[k]\setminus\bigcup_lH_l$ has $|L|\ge\varepsilon_0k$. Then
Lemma~\ref{tp:lem-swap-grid} applies with $G=L$ and $a_L\le20.5h_0\tau N$.
In particular, for $\tau\le Ck^{-1/2}$ and fixed $p,q,C$, $\Pr[F\ne0]=o(1)$ for
$N=o(\varepsilon_0k^{1.5}/\log k)$, provided $\varepsilon_0k/\log k\to\infty$, for
instance for fixed $\varepsilon_0$. The head weights and the dependence on $y$ are
arbitrary.
\end{corollary}

\begin{proof}
A gate whose weight vector is nonzero outside $H_l$ is of the first kind in
Theorem~\ref{tp:thm-lo}, with the same $L$. A gate whose weights vanish outside $H_l$
has $\rho_L(w_l)=0$, so it is never $L$-active and does not contribute to $a_L$. The
proof of Theorem~\ref{tp:thm-lo} therefore applies to the whole family.
\end{proof}

\subsection{Exact juntas on matched pairs}\label{tp:sec-and}

We now allow, besides gates with few active members, an arbitrary number of gates
that depend only on one matched pair $(x_i,y_i)$, for instance
$x_i\wedge y_i$, $x_i\vee y_i$ and literals. Their total contribution to a cover is
$\sum_i\ell_i(x_i,y_i)$ with fixed functions $\ell_i\colon\{0,1\}^2\to\F_p$. Every
such function can be written as
\begin{equation}\label{tp:eq-junta}
  \ell_i(a,b)=a_ia+b_ib+c_iab+d_i,\qquad a_i,b_i,c_i,d_i\in\F_p .
\end{equation}
The coefficient $c_i$ is the \emph{interaction} at coordinate $i$. The core of the
argument is the following lemma. It is stated on a grid $G$ with an excluded set
$E$, so that it also serves Sections~\ref{tp:sec-kh} and~\ref{tp:sec-ht}.

For $(x,y)$ and $G'\subseteq[k]$ the \emph{quarters} of $G'$ are
$Q_{ab}:=\{i\in G':x_i=a,\ y_i=b\}$ for $a,b\in\{0,1\}$. A \emph{crossing move}
at $x$ is an $h_0$-move $(I,J)$ inside $G'$ with $I=\{i_1\}\cup I'$, where
$i_1\in Q_{01}$, $I'\subseteq Q_{00}$, $|I'|=h_0-1$, and $J\subseteq Q_{10}$. It is
applicable at $x$ and raises $|x\cap Y|$ by exactly $1$.

\begin{lemma}[Level transfer]\label{tp:lem-shift}
Let $G'\subseteq[k]$ with $|G'|=g'$, fix $(x,y)$ outside $G'$, and let
$(x_{G'},y_{G'})$ be uniform conditioned on the level $b$. Let $\omega$ be a
uniformly random crossing move at $x$ (if none exists let $x^{\omega}:=x$). Then
the law of $(x^{\omega},y)$ is within total variation distance $19q/\sqrt{g'}$ of
the uniform law on the level $b+1$ (with the same outside), for
$g'\ge g_0(q)$.
\end{lemma}

\begin{proof}
Let $n=(n_{11},n_{10},n_{01},n_{00})$ be the sizes of the quarters of $G'$, and
let $P$ be the multinomial law $\mathrm{Mult}(g';\frac14,\frac14,\frac14,\frac14)$
of $n$ under the unconditioned uniform measure. The level is $n_{11}$ plus a
constant, so the conditioned law of $n$ is $P(\cdot\mid n_{11}\equiv b')$ for
some $b'$, and given $n$ the point is uniform among the points with quarter sizes
$n$. A crossing move changes $n$ by $e:=(1,-1,-1,1)$. The symmetric group of $G'$
acts transitively on the points with given quarter sizes and commutes with
crossing moves, so the bipartite graph of crossing moves between quarter sizes $n$
and $n+e$ is biregular. Hence, given the source sizes $n$, the landing point is
uniform among the points with sizes $n+e$. It remains to compare the law of $n+e$
under $P(\cdot\mid n_{11}\equiv b')$ with $P(\cdot\mid n_{11}\equiv b'+1)$, and to
account for points with no crossing move.

Write $P(L_c):=P(n_{11}\equiv c)$, so that $|P(L_c)-1/q|\le\lambda_q^{g'}$. For $n'$
with $n'_{11}\equiv b'+1$ the two laws give $P(n'-e)/P(L_{b'})$ and
$P(n')/P(L_{b'+1})$, so twice the distance is at most
\[
  2q\sum_{n}|P(n-e)-P(n)|+8q^2\lambda_q^{g'} .
\]
Let $T_0$ be the event $|n_{ab}-g'/4|\le g'/8$ for all $a,b$, and split the sum
according to whether $n\in T_0$. Every $n\in T_0$ lies in the support of $P$, so
$\sum_{n\in T_0}|P(n-e)-P(n)|=\tpE_P[|R-1|;T_0]$ with
$R(n)=P(n-e)/P(n)=n_{11}n_{00}/((n_{10}+1)(n_{01}+1))$. On $T_0$ the denominator is at least
$(g'/8)^2$, and with $n_{ab}=g'/4+\Delta_{ab}$,
\[
  |n_{11}n_{00}-(n_{10}+1)(n_{01}+1)|\le\frac{g'}4|\Delta_{11}+\Delta_{00}-\Delta_{10}-\Delta_{01}|
  +|\Delta_{11}\Delta_{00}|+|\Delta_{10}\Delta_{01}|+g'+1 .
\]
The variable $\Delta_{11}+\Delta_{00}-\Delta_{10}-\Delta_{01}$ is a sum of $g'$
independent signs, so its mean absolute value is at most $\sqrt{g'}$, and
$\tpE|\Delta_{ab}\Delta_{a'b'}|\le\operatorname{Var}(n_{11})=3g'/16$. Hence
$\tpE[|R-1|;T_0]\le16/\sqrt{g'}+100/g'$. Off $T_0$ we use
\[
  \sum_{n\notin T_0}|P(n-e)-P(n)|\le P(T_0^c)+P(n+e\notin T_0)\le P(T_0^c)+P(n\notin T_0'),
\]
where $T_0'$ is the event with $g'/8$ replaced by $g'/8-1$. By Hoeffding's inequality
both terms are at most $8e^{-g'/40}$ for $g'\ge100$. Points with no crossing move have some quarter
smaller than $h_0$, which has probability at most $8qe^{-g'/32}$ given the level.
Altogether the distance is at most
$17q/\sqrt{g'}+4q^2\lambda_q^{g'}+8qe^{-g'/32}+16qe^{-g'/40}\le19q/\sqrt{g'}$ for
$g'\ge g_0(q)$.
\end{proof}

\begin{lemma}[Junta layers]\label{tp:lem-swap-junta}
Let $p$ be a prime with $p\nmid q$. Let $E\subseteq G\subseteq[k]$ with $|G|=g$ and
$|E|\le g/2$, fix $(x,y)$ outside $G$, and let $\mu$ be the uniform measure on
$(x_G,y_G)$. Let $F\colon\{0,1\}^k\times\{0,1\}^k\to\F_p$ vanish on the points of
$\tpL_r$ in the support of $\mu$. Let $w_1,\dots,w_N\in\R^k$, $c\in\F_p^N$, let
$d_1,\dots,d_N$ be real functions, let $(a_i,c_i)\in\F_p^2$ for
$i\in G\setminus E$, and let $\mathcal X$ be an event. Suppose:
\begin{enumerate}[label=(J)]
\item for every $(x,y)$ in the support of $\mu$ outside $\mathcal X$, every
  $1\le h\le h_0$ and every $h$-move $\omega=(I,J)$ inside $G\setminus E$ applicable at $x$,
  \[
    F(x^{\omega},y)-F(x,y)=\sum_{l:\,c_l\ne0}c_lT_{w_l,d_l(x,y)}(\omega)
    +\sum_{i\in I}(a_i+c_iy_i)-\sum_{j\in J}(a_j+c_jy_j).
  \]
\end{enumerate}
Let $A(x,y)$ be as in Lemma~\ref{tp:lem-swap} with $h=h_0$. For $h\le h_0$ the
corresponding set for $h$-moves is contained in $A(x,y)$, and the gates of $A(x,y)$
outside it do not jump on $h$-moves inside $G\setminus E$. So
Lemma~\ref{tp:lem-swap} and its proof apply to $h$-moves with this $A$. Let
$\varepsilon\in(0,1)$, let $a\ge0$ and $m'\ge1$ be integers with
$2qp(1+3g^{2h_0}N)^ae^{-m'/16^{h_0}}\le\varepsilon$, and put $v:=2h_0m'$. Suppose
that $\mu(|A|>a\mid\tpL_b)\le\varepsilon$ and $\mu(\mathcal X\mid\tpL_b)\le\varepsilon$
for every level $b\ne r$. Then for $g\ge g_0(q)$,
\[
  \mu(F\ne0)\le C_q\Bigl(\varepsilon+\frac{v+\ln p}{g}+g^{-1/2}\Bigr).
\]
Moreover there is $c_q>0$ such that, if the bracket is at most $c_q$, then
$c_i=0$ for all $i\in G\setminus E$ outside a set $S_0$ of size at most
$C_q(\varepsilon g+v+\ln p)$.
\end{lemma}

\begin{proof}
Put $G':=G\setminus E$ and $g':=|G'|\ge g/2$. If the bracket exceeds $c_q$, the
first claim holds with $C_q\ge1/c_q$. So we assume the bracket is at most a small
constant $c_q\le1$, and prove both claims. In particular $C_q\ge1$. Quarters are those of $G'$. A point is
\emph{typical} if all four quarters have at least $g'/8\ge g/16$ elements. Under
$\mu$ each quarter size is $\mathrm{Bin}(g',\frac14)$, and $\mu(\tpL_b)\ge1/(2q)$
for every $b$ when $g\ge g_0(q)$. So atypical points have conditional probability
at most $8qe^{-g/64}$ given any level. For an $h$-move $\omega=(I,J)$ write
$\psi_y(\omega):=\sum_{i\in I}(a_i+c_iy_i)-\sum_{j\in J}(a_j+c_jy_j)$, and put
\[
  \kappa_+(\omega):=\sum_{i\in I}a_i-\sum_{j\in J}(a_j+c_j),\qquad
  \kappa_-(\omega):=\sum_{i\in I}(a_i+c_i)-\sum_{j\in J}a_j .
\]
These are the values of $\psi_y(\omega)$ for descending and for ascending moves,
respectively, and they do not depend on $(x,y)$.

\emph{Step 1: closure.} Let $1\le h\le h_0$ and $\sigma\in\{+,-\}$. Call
$(x,y)\in\tpL_{r+\sigma h}$ \emph{$(h,\sigma)$-good} if $(x,y)\notin\mathcal X$,
$|A(x,y)|\le a$, and there is $V=V(x,y)\subseteq G$ with $|V|\le v$ such that
$M_{x,y}(\omega)=-F(x,y)-\kappa_\sigma(\omega)$ for every $h$-move $\omega$
inside $G'\setminus V$. Here $M_{x,y}$ is as in Lemma~\ref{tp:lem-swap}. Gates
that are not $G'$-active have zero jump on moves inside $G'$, so (J) reads
$F(x^{\omega},y)-F(x,y)=M_{x,y}(\omega)+\psi_y(\omega)$. If $\sigma=+$ and $\omega$
is descending, then $F(x^{\omega},y)=0$ by Lemma~\ref{tp:lem-level} and
$\psi_y(\omega)=\kappa_+(\omega)$. So property~(ii) of
Lemma~\ref{tp:lem-swap} holds with $f=F$ and $\kappa=\kappa_+$ at every point of
$\tpL_{r+h}$ outside $\mathcal X$. The case $\sigma=-$ is the same with ascending
moves. By Lemma~\ref{tp:lem-swap}, the hypotheses and $\mu(\tpL_b)\ge1/(2q)$,
\[
  \mu\bigl((x,y)\text{ is not $(h,\sigma)$-good}\bigm|\tpL_{r+\sigma h}\bigr)\le3\varepsilon .
\]
At a good point, every $h$-move $\omega=(I,J)$ inside $G'\setminus V$ applicable at
$x$ satisfies $F(x^{\omega},y)=F(x,y)+M_{x,y}(\omega)+\psi_y(\omega)
=\psi_y(\omega)-\kappa_\sigma(\omega)$. Hence
\begin{equation}\label{tp:eq-starJ}
  F(x^{\omega},y)=
  \begin{cases}
    \sum_{i\in I}c_iy_i+\sum_{j\in J}c_j(1-y_j) & \text{if $(x,y)$ is $(h,+)$-good},\\[2pt]
    -\sum_{i\in I}c_i(1-y_i)-\sum_{j\in J}c_jy_j & \text{if $(x,y)$ is $(h,-)$-good}.
  \end{cases}
\end{equation}

\emph{Step 2: the reverse-move coupling.} Fix $h$ and $\sigma$. Draw $(x,y)$ from
$\mu(\cdot\mid\tpL_{r+\sigma h})$, then an $h$-move $\omega=(I,J)$ with $I$ a
uniform $h$-subset of $Q_{01}=(Y\cap G')\setminus x$ and $J$ a uniform $h$-subset of
$Q_{11}=Y\cap G'\cap x$, and put
$x':=x^{\omega}$. Fix $y$ and the slice $\{x:|x\cap Y\cap G'|=s,\
x\setminus(Y\cap G')=W\}$. Every point of the slice has the same number of such
moves, and $(x,\omega)\mapsto(x^{\omega},\omega^{-1})$ is an involution on the
pairs. So $(x',\omega^{-1})$ has the same law as $(x,\omega)$: the point $x'$ has
law $\mu(\cdot\mid\tpL_{r+\sigma h})$, and $\omega^{-1}=(J,I)$ is a uniform move of
the same kind at $x'$. Let $\mathcal E_1$ be the event that the slice is typical,
$x$ and $x'$ are $(h,\sigma)$-good, $\omega$ avoids $V(x,y)$ and $\omega^{-1}$
avoids $V(x',y)$. On a typical slice, $I$ and $J$ are uniform $h$-subsets of sets
of size at least $g/16$, so $\omega$ meets a fixed set of size $v$ with
probability at most $32hv/g$. Hence
\[
  \Pr[\mathcal E_1^c]\le\eta:=6\varepsilon+\frac{64h_0v}{g}+8qe^{-g/64}.
\]
On $\mathcal E_1$, \eqref{tp:eq-starJ} at $x'$ for the move $\omega^{-1}$, which
adds $J\subseteq Y$ and removes $I\subseteq Y$, gives
\begin{equation}\label{tp:eq-reverse}
  F(x,y)=\sum_{j\in J}c_j\ \ (\sigma=+),\qquad F(x,y)=-\sum_{i\in I}c_i\ \ (\sigma=-).
\end{equation}

\emph{Step 3: the interactions are almost constant.} Take $h=1$ and $\sigma=+$.
Let $\beta(x):=\Pr[\mathcal E_1^c\mid x]$, so $\tpE\beta\le\eta$ and
$\Pr[\beta(x)\le2\eta]\ge1/2$. If $\beta(x)\le2\eta$, then by~\eqref{tp:eq-reverse}
at most $2\eta|Q_{11}|\le2\eta g$ elements $j\in Q_{11}$ have $c_j\ne F(x,y)$.
Let $\gamma$ be a most frequent value of $(c_i)_{i\in G'}$ and
$S_0:=\{i\in G':c_i\ne\gamma\}$. For every $\beta\in\F_p$ the set
$D_\beta:=\{i\in G':c_i\ne\beta\}$ has $|D_\beta|\ge|S_0|$. Under $\mu$ the set
$Q_{11}$ contains each element of $G'$ independently with probability $1/4$, so
$|Q_{11}\cap D_\beta|\le|D_\beta|/8$ has probability at most $e^{-|S_0|/32}$, and at
most $2qe^{-|S_0|/32}$ given the level. If $|S_0|\ge32\ln(8qp)$, then with
probability at least $1/2-2qpe^{-|S_0|/32}\ge1/4$ we have both $\beta(x)\le2\eta$ and
$|Q_{11}\cap D_\beta|>|S_0|/8$ for all $\beta$. Taking $\beta=F(x,y)$ gives
$|S_0|/8<2\eta g$. Hence
\[
  |S_0|\le s_0:=\max\bigl(16\eta g,\ 32\ln(8qp)\bigr).
\]
Now let $1\le h\le h_0$ and $\sigma\in\{+,-\}$ again. On $\mathcal E_1$, if the set
$J$ (for $\sigma=+$) or $I$ (for $\sigma=-$) avoids $S_0$,
then~\eqref{tp:eq-reverse} gives $F(x,y)=\sigma h\gamma$. On a typical slice this
set meets $S_0$ with probability at most $16hs_0/g\le1/2$. So $F(x,y)=\sigma h\gamma$
unless $\Pr[\mathcal E_1^c\mid x]\ge1/2$, and by Markov's inequality
\begin{equation}\label{tp:eq-Fconst}
  \mu\bigl(F\ne\sigma h\gamma\bigm|\tpL_{r+\sigma h}\bigr)\le2\eta .
\end{equation}

\emph{Step 4: $\gamma=0$.} If $q$ is even, then $h_0=q/2$ and
$\tpL_{r+h_0}=\tpL_{r-h_0}$. By~\eqref{tp:eq-Fconst} for $(h_0,+)$ and $(h_0,-)$,
some point of this level has $F=h_0\gamma$ and $F=-h_0\gamma$, since $4\eta<1$. So
$q\gamma=0$. If $q$ is odd, then $q\ge3$ and $h_0=(q-1)/2\ge1$. Draw $(x,y)$ from
$\mu(\cdot\mid\tpL_{r+h_0})$ and a uniform crossing move $\omega=(I,J)$ at $x$. It
lands in $\tpL_{r+h_0+1}=\tpL_{r-h_0}$. If $x$ is $(h_0,+)$-good and $\omega$
avoids $V(x,y)\cup S_0$, then~\eqref{tp:eq-starJ} gives
$F(x^{\omega},y)=c_{i_1}+\sum_{j\in J}c_j=(h_0+1)\gamma$, because $y_{i_1}=1$ and
$y_{i'}=y_j=0$ for $i'\in I'$ and $j\in J$. This fails with probability at most
$3\varepsilon+32h_0(v+s_0)/g+8qe^{-g/64}$. Condition further on
$(x_E,y_E)$. Lemma~\ref{tp:lem-shift} on $G'$ shows that the law of
$(x^{\omega},y)$ is within $19q/\sqrt{g'}$ of $\mu(\cdot\mid\tpL_{r-h_0},x_E,y_E)$.
The conditional laws of $(x_E,y_E)$ given the two levels differ by a factor of at
most $2$ for $g\ge g_0(q)$. Hence, by~\eqref{tp:eq-Fconst} for $(h_0,-)$,
$F(x^{\omega},y)\ne-h_0\gamma$ with probability at most $4\eta+19q\sqrt2/\sqrt g$.
For a small enough $c_q$ the two failure probabilities add up to less than $1$, so
$(h_0+1)\gamma=-h_0\gamma$, that is, $q\gamma=0$. In both cases $\gamma=0$,
because $p\nmid q$; no other step of the proof needs this hypothesis.

\emph{Step 5: conclusion.} Now $c_i=0$ for $i\in G'\setminus S_0$, and
$|S_0|\le s_0\le16\eta g+32\ln(8qp)\le C_q(\varepsilon g+v+\ln p)$, which is the
second claim. Fix $h$ and $\sigma$. At an $(h,\sigma)$-good point,
\eqref{tp:eq-starJ} gives $F(x^{\omega},y)=0$ for every $h$-move inside
$G'\setminus(V\cup S_0)$ applicable at $x$. Apply Lemma~\ref{tp:lem-clique} with
$Y'=Y\cap G'$ on the slices $\{x:|x\cap Y\cap G'|=s,\ x\setminus(Y\cap G')=W\}$, to
the good points with $F\ne0$, with exempt sets $V(x,y)\cup S_0$ of size at most
$v+s_0$. On typical slices $s\ge g/16$, and $(v+s_0)h_0\le s/2$ holds for small
$c_q$. The density is at most $32h_0(v+s_0+h_0)/g'$. So
\[
  \mu(F\ne0\mid\tpL_{r+\sigma h})\le3\varepsilon+\frac{64h_0(v+s_0+h_0)}{g}+8qe^{-g/64}.
\]
Since $F$ vanishes on $\tpL_r$, the same bound holds for $\mu(F\ne0)$. Inserting
$s_0\le16\eta g+32\ln(8qp)$ gives the first claim.
\end{proof}

\begin{theorem}[Exact juntas on matched pairs]\label{tp:thm-and}
Let $p$ be a prime with $p\nmid q$. Let
\[
  F(x,y)=\sum_{l=1}^{N}c_lg_l(x,y)+\sum_{i=1}^{k}\ell_i(x_i,y_i)
\]
over $\F_p$. Here the $g_l=[\ip{w_l}x\ge t_l(y)]$ are $x$-threshold gates with
$w_l=0$ or $\tau(w_l)\le\tau$, where $\tau\ge0$, and the functions $\ell_1,\dots,\ell_k$ from
$\{0,1\}^2$ to $\F_p$ are arbitrary.
Suppose $F$ vanishes on $\tpL_r$. For $\varepsilon\in(0,1)$ let
\[
  a:=\Bigl\lceil\frac{2q\cdot20.5h_0\tau N}{\varepsilon}\Bigr\rceil,\quad
  m':=\Bigl\lceil16^{h_0}\Bigl(a\ln(1+3k^{2h_0}N)+\ln\frac{2qp}{\varepsilon}\Bigr)\Bigr\rceil,\quad
  v:=2h_0m'.
\]
Then for $k\ge k_0(q)$,
\[
  \Pr[F\ne0]\le C_q\Bigl(\varepsilon+\frac{v+\ln p}{k}+k^{-1/2}\Bigr).
\]
In particular, for $\tau\le Ck^{-1/2}$ and fixed $p,q,C$, $\Pr[F\ne0]=o(1)$ when
$N=o(k^{1.5}/\log k)$, whatever the number of junta gates.
\end{theorem}

\begin{proof}
Apply Lemma~\ref{tp:lem-swap-junta} with $G=[k]$, $E=\emptyset$,
$\mathcal X=\emptyset$, the cuts $d_l$ of the $g_l$, and the junta data of the
$\ell_i$ in the form~\eqref{tp:eq-junta}. Condition (J) holds
by~\eqref{tp:eq-jump}, since a move changes $\ell_i(x_i,y_i)$ by $a_i+c_iy_i$ when
it adds $i$ and by $-(a_i+c_iy_i)$ when it removes $i$. Gates with $w_l=0$ have
range $0$ and are never active. By Lemma~\ref{tp:lem-act}(b) with $H=\emptyset$ for
the others, $\tpE|A|\le20.5h_0\tau N$. If some $w_l\ne0$, then $\tau>0$ and $N\ge1$, so $a\ge1$ and
$\mu(|A|>a\mid\tpL_b)\le2q\tpE|A|/a\le\varepsilon$. If all $w_l=0$, or $N=0$, then $A=\emptyset$.
The choice of $m'$ makes the remaining hypothesis hold. For the last statement,
$v=O_{p,q,C}\bigl((N/(\varepsilon\sqrt k)+1)\log(kN/\varepsilon)\bigr)$, and
$\varepsilon$ may tend to $0$ slowly.
\end{proof}

The proof shows more: a cover that vanishes on a level set has essentially no
interaction layer. Step~3 forces the interactions to be constant, $c_i\equiv\gamma$,
so that locally the layer looks like $\gamma(\ip xy-r)$. Step~4 shows that this cannot
close up modulo $q$ in characteristic $p$.

\subsection{Bounded heads in any regime}\label{tp:sec-kh}

Now the heads may be noisy: a gate may have a few coordinates with large weights,
in any regime, and a regular tail. We combine a random restriction with
Lemma~\ref{tp:lem-swap-junta}. On a small random set $T$ of live coordinates, a gate whose
head falls into $T$ is, given the outside, an exact junta of its head pair with high
probability. The rare exceptions are known once the outside is exposed, and they
are removed from the grid.

\begin{definition}[Bounded heads]\label{tp:def-GKt}
Let $K\ge1$ and $\tau\in(0,1]$. The class $\tpG(K,\tau)$ consists of the threshold
gates $g=[\ip wx+\ip vy\ge\theta]$ for which there are \emph{head sets}
$H_x(g),H_y(g)\subseteq[k]$ of size at most $K$ with the following property. Let
$w^\circ$ and $v^\circ$ be obtained from $w$ and $v$ by setting the coordinates in
$H_x(g)$ and in $H_y(g)$, respectively, to $0$. Then
\begin{itemize}
\item[(R1)] $w^\circ=0$ or $\tau(w^\circ)\le\tau$;
\item[(R2)] if $H_x(g)\ne\emptyset$, then $(w^\circ,v^\circ)=0$ or
  $\tau((w^\circ,v^\circ))\le\tau$.
\end{itemize}
Fix $C\ge1$. A gate with $H_x(g)\ne\emptyset$ is \emph{globally fixed-regime} if
$(w^\circ,v^\circ)=0$, or if for every assignment of its head variables
$(x_{H_x(g)},y_{H_y(g)})$ the effective threshold
$\theta-\sum_{h\in H_x(g)}w_hx_h-\sum_{h\in H_y(g)}v_hy_h$ differs from
$\tpE[\ip{w^\circ}x+\ip{v^\circ}y]$ by more than
$2C\sqrt{\ln k}\,\|(w^\circ,v^\circ)\|_2$. Let $N_{\mathrm{nz}}$ be the number of
gates with $H_x(g)\ne\emptyset$ that are not globally fixed-regime.
\end{definition}

Gates with $H_x(g)=\emptyset$ are $x$-regular, and their $y$-weights are arbitrary.
Exact juntas such as $x_h\wedge y_{h'}=[x_h+y_{h'}\ge2]$ belong to $\tpG(1,\tau)$ for
all $h,h'$. A head may be shared by many gates, so the heads may cover all of $[k]$.

\begin{theorem}[Bounded heads]\label{tp:thm-kh}
Let $p$ be a prime with $p\nmid q$, and let $F=\sum_{l=1}^{N}c_lg_l$ over $\F_p$ with
$g_l\in\tpG(K,\tau)$ vanish on $\tpL_r$. Let $C\ge1$, $\varepsilon\in(0,1)$, and let
$t$ be an integer with $2g_0(q)\le t\le k/4$ and $t\ge128h_0^2\tau^2k/(C^2\ln k)$. Let
$a:=\lceil4q^2\cdot20.5h_0\tau N/\varepsilon^2\rceil$,
$m':=\lceil16^{h_0}(a\ln(1+3(2t)^{2h_0}N)+\ln(2qp/\varepsilon))\rceil$ and
$v:=2h_0m'$. Then
\[
\begin{aligned}
  \Pr[F\ne0]\le{}&2C_q\Bigl(\varepsilon+\frac{v+\ln p}{t}+t^{-1/2}\Bigr)
  +\frac{4q^2Nk^{-C^2/2}}{\varepsilon}
  +328C\,N_{\mathrm{nz}}K\frac{\sqrt{t\ln k}}{k^{3/2}}\\
  &+\frac{8NK^3t}{k^2}+\frac{8NK}{k^{2C^2}}+\frac{8NK}{t}e^{-t/(19k\tau^2)}+2e^{-t/12} ,
\end{aligned}
\]
where $C_q$ is the constant of Lemma~\ref{tp:lem-swap-junta}. Consequently, fix $p$,
$q$, $c\in(0,\frac12]$ and $C_1\ge1$, and suppose that $(2k)^{-1/2}\le\tau\le k^{-c}$,
$N\le k^{C_1}$ and $K=o(\tau^{-1/5})$. If
$N=o\bigl(k\tau^{-1/3}K^{-2/3}(\ln k)^{-2/3}\bigr)$, then $\Pr[F\ne0]=o(1)$. The class
$\tpG(K,\tau)$ grows with $\tau$, so for smaller $\tau$ this applies with
$\tau=(2k)^{-1/2}$. In particular the conclusion holds for $\tau\le C'k^{-1/2}$,
$K=o(k^{1/10})$ and $N=o(k^{7/6}K^{-2/3}(\ln k)^{-2/3})$.
\end{theorem}

The rest of this subsection proves Theorem~\ref{tp:thm-kh}. Choose a random set
$T\subseteq[k]$ that contains each coordinate independently with probability $t/k$,
expose $(x,y)$ on $[k]\setminus T$ (the \emph{outside}), and let
$\mu_{T,\mathrm{out}}$ be the uniform measure on $(x_T,y_T)$. Then
$\Pr[F\ne0]=\tpE_{T,\mathrm{out}}\,\mu_{T,\mathrm{out}}(F\ne0)$. By Chernoff's bound~\cite{tp-BLM},
$t/2\le|T|\le2t$ outside an event of probability at most $2e^{-t/12}$.

\emph{Typical restrictions.} For a gate with $H_x(g)\ne\emptyset$ and
$(w^\circ,v^\circ)=0$ every $T$ is \emph{typical}. If $H_x(g)\ne\emptyset$ and
$(w^\circ,v^\circ)\ne0$, call $T$ \emph{typical} if
\begin{equation}\label{tp:eq-typT}
  \frac t{2k}\|(w^\circ,v^\circ)\|_2^2\le\|(w^\circ,v^\circ)|_T\|_2^2\le\frac{2t}k\|(w^\circ,v^\circ)\|_2^2 .
\end{equation}
Put $z_i:=(w^\circ_i)^2+(v^\circ_i)^2$ and $Z:=\sum_iz_i$. By (R2), $z_i\le2\tau^2Z$
for all $i$. The sum $\sum_{i\in T}z_i$ has independent terms, mean $tZ/k$, and
variance at most $(t/k)\sum_iz_i^2\le2t\tau^2Z^2/k$. By Bernstein's
inequality~\cite{tp-BLM},
\eqref{tp:eq-typT} fails with probability at most
$2\exp\bigl(-(tZ/2k)^2/((14/3)\,t\tau^2Z^2/k)\bigr)\le2e^{-t/(19k\tau^2)}$. For
typical $T$ we also have $\|(w^\circ,v^\circ)|_{[k]\setminus T}\|_2^2\ge\frac12\|(w^\circ,v^\circ)\|_2^2$,
since $t\le k/4$.

\emph{Classification.} Fix $(T,\mathrm{out})$. A gate is \emph{light} if
$H_x(g)\cap T=\emptyset$. A gate with $H_x(g)\cap T\ne\emptyset$ is
\emph{excluded} if $T$ is not typical for it, or $|H_x(g)\cap T|\ge2$, or
$H_x(g)\cap T=\{h\}$ and $H_y(g)\cap T\not\subseteq\{h\}$. Every other gate has
$H_x(g)\cap T=\{h\}$ and $H_y(g)\cap T\subseteq\{h\}$, and on the inner problem it
reads
\[
  g=\bigl[Mx_h+M'y_h+s_T(x,y)\ge\theta_{\mathrm{out}}\bigr],\qquad
  s_T:=\ip{w^\circ|_T}{x}+\ip{v^\circ|_T}{y},
\]
with $M:=w_h$, $M':=v_h$ if $h\in H_y(g)$ and $M':=0$ otherwise, and
$\theta_{\mathrm{out}}$ determined by the outside. Let
$\sigma_T:=\|(w^\circ,v^\circ)|_T\|_2$. If $\sigma_T=0$, the gate is
\emph{fixed-regime}. Otherwise, a head configuration $(a,b)\in\{0,1\}^2$ is
\emph{far} if $|\theta_{\mathrm{out}}-aM-bM'-\tpE s_T|>C\sqrt{\ln k}\,\sigma_T$, and
the gate is fixed-regime if all four configurations are far and \emph{gated}
otherwise. Let $\tpgated$ be the union of the sets $H_x(g)\cap T$ over the excluded
and the gated gates. It is determined by $(T,\mathrm{out})$.

\begin{lemma}\label{tp:lem-kh-fixed}
Let $g$ be fixed-regime with head $h\in T$, and put
$\ell_g(a,b):=[aM+bM'+\tpE s_T\ge\theta_{\mathrm{out}}]$. Outside an event
$\mathcal X_g$ with $\mu_{T,\mathrm{out}}(\mathcal X_g)\le2k^{-C^2/2}$, we have
$g(x^{\omega},y)=\ell_g(x^{\omega}_h,y_h)$ for $\omega$ empty and for every
$h'$-move $\omega$ inside $T$ applicable at $x$, $1\le h'\le h_0$.
\end{lemma}

\begin{proof}
If $\sigma_T=0$ then $s_T\equiv0$ and there is nothing to prove. Otherwise
$s_T$ is a sum of independent terms $w^\circ_ix_i$ and $v^\circ_iy_i$, $i\in T$, with
ranges $|w^\circ_i|$ and $|v^\circ_i|$. By Hoeffding's inequality,
$|s_T-\tpE s_T|\le\frac C2\sqrt{\ln k}\,\sigma_T$ outside an event of probability
at most $2k^{-C^2/2}$. An $h'$-move changes at most $2h'$ coordinates of $x$, and
$w^\circ_h=0$, so it changes $s_T$ by at most
$2h_0\|w^\circ\|_\infty\le2h_0\tau\|(w^\circ,v^\circ)\|_2$ by (R2). By~\eqref{tp:eq-typT}
and the lower bound on $t$, this is at most $\frac C4\sqrt{\ln k}\,\sigma_T$. So
$|s_T-\tpE s_T|<C\sqrt{\ln k}\,\sigma_T$ at $x$ and at every $x^{\omega}$, and every
configuration keeps its side of its threshold:
$[aM+bM'+s_T\ge\theta_{\mathrm{out}}]=[aM+bM'+\tpE s_T\ge\theta_{\mathrm{out}}]$ for
all $(a,b)$.
\end{proof}

\begin{lemma}\label{tp:lem-kh-gated}
Let $g$ have $H_x(g)\ne\emptyset$ and $(w^\circ,v^\circ)\ne0$, and let $T$ be
typical for $g$ with $|H_x(g)\cap T|=1$, and let $1\le t\le k/4$ satisfy $t\ge128h_0^2\tau^2k/(C^2\ln k)$.
Over the outside, $\Pr[g\text{ gated}]\le82C\sqrt{t\ln k/k}$. If $g$ is globally
fixed-regime, then $\Pr[g\text{ gated}]\le2k^{-2C^2}$.
\end{lemma}

\begin{proof}
Write $\theta_{\mathrm{out}}=\Theta'-S_{\mathrm{out}}$, where
$S_{\mathrm{out}}:=\ip{w^\circ|_{[k]\setminus T}}x+\ip{v^\circ|_{[k]\setminus T}}y$
and $\Theta'$ depends only on the head variables outside $T$. These do not enter
$S_{\mathrm{out}}$, so we may condition on them. The gate is gated only if
$S_{\mathrm{out}}$ lies in one of four intervals of length
\[
  2C\sqrt{\ln k}\,\sigma_T\le2C\sqrt{\ln k}\sqrt{2t/k}\,\|(w^\circ,v^\circ)\|_2 .
\]
Here $S_{\mathrm{out}}=\sum_ju_jX_j$ for independent uniform bits $X_j$, with the
coefficient vector $u:=(w^\circ,v^\circ)|_{[k]\setminus T}$. By typicality we have
$\|u\|_2\ge\|(w^\circ,v^\circ)\|_2/\sqrt2$, and by (R2) we have
$\|u\|_\infty\le\tau\|(w^\circ,v^\circ)\|_2$. By~\eqref{tp:eq-typT} and the lower
bound on $t$, the half-length $\lambda:=C\sqrt{\ln k}\,\sigma_T$ of each interval
satisfies
\[
  \lambda\ge C\sqrt{\ln k}\sqrt{t/(2k)}\,\|(w^\circ,v^\circ)\|_2
  \ge8h_0\tau\|(w^\circ,v^\circ)\|_2\ge\|u\|_\infty/(2\pi).
\]
So Lemma~\ref{tp:lem-act}(a) bounds
the probability of each interval by
$2C_{\mathrm E}\lambda/\|u\|_2\le4C_{\mathrm E}C\sqrt{t\ln k/k}$, and four intervals give
the first claim. For the second, let $s:=s_T+S_{\mathrm{out}}$, so
$\theta_{\mathrm{out}}-aM-bM'-\tpE s_T$ equals an effective threshold minus
$\tpE s$, plus $\tpE S_{\mathrm{out}}-S_{\mathrm{out}}$. If
$|S_{\mathrm{out}}-\tpE S_{\mathrm{out}}|\le C\sqrt{\ln k}\,\|(w^\circ,v^\circ)\|_2$,
every configuration is therefore far, since $\sigma_T\le\|(w^\circ,v^\circ)\|_2$. By
Hoeffding's inequality the opposite has probability at most $2k^{-2C^2}$.
\end{proof}

\begin{proof}[Proof of Theorem~\ref{tp:thm-kh}]
\emph{The excluded set.} A gate with $H_x(g)\ne\emptyset$ contributes to
$\tpgated$ at most $|H_x(g)\cap T|\le K$ coordinates, and only on the following
events. It is atypical, with probability at most $2e^{-t/(19k\tau^2)}$. Two of its
at most $2K$ head coordinates lie in $T$, with probability at most $2K^2(t/k)^2$.
Its head lies in $T$, which has probability at most $Kt/k$, and it is gated, with the
probabilities of Lemma~\ref{tp:lem-kh-gated}. Hence
\[
  \tpE|\tpgated|\le82C\,N_{\mathrm{nz}}K\frac tk\sqrt{\frac{t\ln k}k}
  +\frac{2NK^3t^2}{k^2}+\frac{2NKt}{k^{1+2C^2}}+2NKe^{-t/(19k\tau^2)} .
\]

\emph{The inner problem.} Fix $(T,\mathrm{out})$ with $t/2\le|T|\le2t$ and
$|\tpgated|\le t/4$, so that $|\tpgated|\le|T|/2$. We check the hypotheses of
Lemma~\ref{tp:lem-swap-junta} with $G=T$, $E=\tpgated$, the
measure $\mu_{T,\mathrm{out}}$, and $\mathcal X:=\bigcup_g\mathcal X_g$ over the
fixed-regime gates. The term $\sum c_lT_{w_l,d_l}$ runs over the light, excluded
and gated gates, with their actual cuts. The junta data at $h\in T\setminus\tpgated$
are those of $\ell_h:=\sum c_g\ell_g$, the sum over the fixed-regime gates with head
$h$, written in the form~\eqref{tp:eq-junta}. These are fixed given
$(T,\mathrm{out})$.

A light gate has no $x$-head in $T$, so~\eqref{tp:eq-jump} gives its jump on every
move inside $T$. An excluded or gated gate has all its $x$-heads in $T$ inside
$\tpgated$, which moves inside $T\setminus\tpgated$ avoid. Its $x$-heads
outside $T$ do not move either, so~\eqref{tp:eq-jump} again gives its jump. A
fixed-regime gate has jump $\ell_g(x^{\omega}_h,y_h)-\ell_g(x_h,y_h)$ outside
$\mathcal X_g$, by Lemma~\ref{tp:lem-kh-fixed}. If $h\notin\tpgated$, this is the
junta increment of $\ell_g$. If $h\in\tpgated$, the move does not touch $h$ and the
jump is $0$. So (J) holds outside $\mathcal X$.

For a light, excluded or gated gate the moves inside $T\setminus\tpgated$ avoid its
$x$-heads, so $\rho_{T\setminus\tpgated}(w)\le2\|w^\circ\|_\infty\le2\tau\|w^\circ\|_2$
by (R1). Such a gate lies in $A(x,y)$ only if its cut lies in the fixed interval
$(-2h_0\tau\|w^\circ\|_2,2h_0\tau\|w^\circ\|_2]$. By the proof of
Lemma~\ref{tp:lem-act}(b), with $H=H_x(g)$ and $Z=\theta-\ip vy$, this has probability
at most $20.5h_0\tau$ under the uniform measure on all of $(x,y)$. Hence
$\tpE_{T,\mathrm{out}}\,\tpE_{\mu_{T,\mathrm{out}}}|A|\le\bar a:=20.5h_0\tau N$.

\emph{Averaging.} Let $\mathcal S$ be the event $t/2\le|T|\le2t$, which fails with
probability at most $2e^{-t/12}$. On $\mathcal S$ we have $|T|\ge g_0(q)$, so every
level has $\mu_{T,\mathrm{out}}$-probability at least $1/(2q)$, and
\[
  \tpE_{T,\mathrm{out}}\bigl[\mu_{T,\mathrm{out}}(|A|>a\mid\tpL_b);\mathcal S\bigr]
  \le2q\bar a/a\le\varepsilon^2/(2q).
\]
Markov's inequality with a union bound over the levels shows that the first
hypothesis of Lemma~\ref{tp:lem-swap-junta} fails on $\mathcal S$ with probability
at most $\varepsilon/2$ over $(T,\mathrm{out})$. Likewise the expectation of
$\mu_{T,\mathrm{out}}(\mathcal X\mid\tpL_b)$ on $\mathcal S$ is at most
$4qNk^{-C^2/2}$, so the second hypothesis fails on $\mathcal S$ with probability at
most $4q^2Nk^{-C^2/2}/\varepsilon$. Finally $\Pr[|\tpgated|>t/4]\le4\tpE|\tpgated|/t$.
On the remaining $(T,\mathrm{out})$ we apply Lemma~\ref{tp:lem-swap-junta} with
$g=|T|\in[t/2,2t]$. The choice of $m'$ satisfies its hypothesis, since $g\le2t$,
and the lemma gives
$\mu_{T,\mathrm{out}}(F\ne0)\le C_q(\varepsilon+2(v+\ln p)/t+\sqrt2\,t^{-1/2})$.
Adding the four exceptional probabilities (the term $\varepsilon/2$ is absorbed,
since $C_q\ge1$), and inserting the bound on $\tpE|\tpgated|$, gives the displayed
bound.

\emph{Parameters.} Let $t:=\lceil\tau^{2/3}k(\ln k)^{1/3}K^{-2/3}\rceil$. Since
$(2k)^{-1/2}\le\tau\le k^{-c}$ and $K=o(\tau^{-1/5})=o(k^{1/10})$, we have
$t\ge2^{-1/3}k^{2/3}(\ln k)^{1/3}K^{-2/3}\to\infty$, $t\le k/4$,
$t/(k\tau^2)\ge\tau^{-6/5}(\ln k)^{1/3}\ge k^{6c/5}$, and the lower bound on $t$ holds.
Take $C$ with $C^2\ge2C_1+4$, so that the terms with $k^{-C^2/2}$ and $k^{-2C^2}$
tend to $0$, and so do the terms with $e^{-t/(19k\tau^2)}$ and $e^{-t/12}$. With
$N=o(k\tau^{-1/3}K^{-2/3}(\ln k)^{-2/3})$ and $\ln(Nk)=O(\ln k)$ we get
\[
  \frac{\tau N\ln(Nk)}{t}\to0,\qquad
  \frac{NK\sqrt{t\ln k}}{k^{3/2}}=\frac{NK^{2/3}\tau^{1/3}(\ln k)^{2/3}}{k}\to0,
\]
and also $NK^3t/k^2\le K^{5/3}\tau^{1/3}(\ln k)^{-1/3}\to0$. Since
\[
  \frac vt=O_{p,q}\Bigl(\frac{\tau N\ln(Nt)}{\varepsilon^2t}\Bigr)+O_{p,q}\Bigl(\frac{\ln(1/\varepsilon)}t\Bigr),
\]
letting $\varepsilon\to0$ slowly makes every term $o(1)$. For
$(2k)^{-1/2}\le\tau\le C'k^{-1/2}$ we have $k\tau^{-1/3}\ge C'^{-1/3}k^{7/6}$ and
$\tau^{-1/5}\ge C'^{-1/5}k^{1/10}$. Smaller $\tau$ reduce to $\tau=(2k)^{-1/2}$, since
$\tpG(K,\tau)\subseteq\tpG(K,(2k)^{-1/2})$.
\end{proof}

\begin{remark}\label{tp:rem-kh}
\leavevmode
\begin{enumerate}[label=(\alph*)]
\item Only the gates counted by $N_{\mathrm{nz}}$ pay the gated term. In particular
  exact juntas, and more generally globally fixed-regime gates, cost only their
  activity and the multi-head term.
\item The exponent $7/6$ comes from the balance between the active count, which does
  not shrink under the restriction, and the density of gated heads, which shrinks
  only like $\sqrt{t/k}$. Suppose every gate with $H_x(g)\ne\emptyset$ has
  $|H_x(g)|=1$ and $H_y(g)\subseteq H_x(g)$, and is globally fixed-regime. Then the
  bound is $k^{1.5}$ up to the logarithm. Indeed, take $T=[k]$. Then
  \eqref{tp:eq-typT} holds trivially, and no gate is excluded. No gate is gated
  either: with no outside, $\theta_{\mathrm{out}}-aM-bM'-\tpE s_T$ is an effective
  threshold minus $\tpE[\ip{w^\circ}x+\ip{v^\circ}y]$, so its absolute value exceeds
  $2C\sqrt{\ln k}\,\|(w^\circ,v^\circ)\|_2\ge C\sqrt{\ln k}\,\sigma_T$.
  Lemma~\ref{tp:lem-kh-fixed} applies with $t=k$ for $k\ge k_0$.
  Lemma~\ref{tp:lem-swap-junta} with $G=[k]$, $E=\emptyset$ and
  $\mathcal X=\bigcup_g\mathcal X_g$, with $a$, $m'$ and $v$ as in
  Theorem~\ref{tp:thm-and}, then gives
  $\Pr[F\ne0]\le C_q(\varepsilon+(v+\ln p)/k+k^{-1/2})$ whenever
  $4qNk^{-C^2/2}\le\varepsilon$. Hence $\Pr[F\ne0]=o(1)$ for $\tau\le C'k^{-1/2}$ and
  $N=o(k^{1.5}/\ln k)$, provided $C\ge2$. With $K\ge2$, or with a $y$-head different
  from the $x$-head, every such gate is multi at $t=k$, and the bound of
  Theorem~\ref{tp:thm-kh} then gives at best $N$ of order $k^{5/4}K^{-3/2}(\ln k)^{-1/2}$
  (for $\tau\asymp k^{-1/2}$): the active term needs $t\gg\tau N\ln k$, and the
  multi-head term needs $NK^3t\ll k^2$.
\item By the symmetry of Theorem~\ref{tp:thm-scpm}, the theorem also holds for the
  mirror class $\tpG^{T}(K,\tau)$, in which the roles of $x$ and $y$ are exchanged.
  It covers families contained in $\tpG(K,\tau)$ or in $\tpG^{T}(K,\tau)$. It does
  not cover a family in which some gates have bounded heads on the $x$-side and
  others on the $y$-side. Nor does it cover every gate with a bounded head on one
  side only. Consider $[Mx_h+\ip{w^\circ}x+\ip vy\ge\theta]$ with flat $w^\circ$,
  $\|w^\circ\|_2=\Theta(1)$, a genuine head $|M|\gg k^{-1/2}$, and
  $v(\varrho(n))=n^{-\alpha}$ for an order $\varrho$ and $\alpha\in(\frac12,1]$. After any
  $K$ coordinates are removed, the joint tail has flatness at least
  $2^{-1/2}(K+1)^{-\alpha}\bigl(\|w^\circ\|_2^2+\sum_{n\ge1}n^{-2\alpha}\bigr)^{-1/2}$,
  and the $y$-tail at least $(1+(K+1)/(2\alpha-1))^{-1/2}$. Both are far above
  $k^{-1/2}$ for $K\le k^{1/10}$, so for $\tau=O(k^{-1/2})$ the gate lies in neither
  class.
\end{enumerate}
\end{remark}

\subsection{One arbitrary head on power-law bodies}\label{tp:sec-ht}

In the classes so far, either every gate is light on a common set, or the tails are
polynomially regular. We now treat gates whose tails are power laws, so not regular,
and which carry one head coordinate with arbitrary weights. Heads may be dense and
spread over all coordinates. For harmonic bodies the bound is $k^{5/3}$ up to
logarithms, past $k^{1.5}$.

\begin{definition}[Power-law bodies]\label{tp:def-P}
Let $\alpha,\beta>1/2$, $0<c_0\le c_1$ and $\varepsilon_0\in(0,1]$. A family of
threshold gates $g=[\ip{w_g}x+\ip{v_g}y\ge\theta_g]$ belongs to
$\tpP=\tpP(\alpha,\beta,c_0,c_1,\varepsilon_0)$ if every gate has a \emph{head}
$h(g)\in[k]\cup\{\mathrm{none}\}$ with the following properties. Let $w^\circ_g$ and
$v^\circ_g$, the \emph{bodies}, be obtained from $w_g$ and $v_g$ by setting the
coordinate $h(g)$ to $0$.
\begin{itemize}
\item[(B1)] Each body is either $0$ or a two-sided power law. For $w^\circ_g\ne0$
  this means that there are an order $\pi_g$ of $[k]$ and a scale $s^x_g>0$ with
  $c_0s^x_gn^{-\alpha}\le|w^\circ_g(\pi_g(n))|\le c_1s^x_gn^{-\alpha}$ for every $n$
  with $\pi_g(n)\ne h(g)$, and similarly for $v^\circ_g$ with an order $\varrho_g$,
  a scale $s^y_g$ and the exponent $\beta$. An absent body has scale $0$.
\item[(B2)] There is a set $B\subseteq[k]$ with $|B|\ge\varepsilon_0k$, the same
  for all gates, such that every $i\in B\setminus\{h(g)\}$ has $\pi_g$-rank and
  $\varrho_g$-rank at least $\varepsilon_0k$ (for the bodies that are present).
\end{itemize}
The head weights $w_g(h(g))$ and $v_g(h(g))$ are arbitrary. Condition (B2) is a
joint condition, so $\tpP$ is a class of families.
\end{definition}

If all bodies use two common orders, then (B2) holds with $\varepsilon_0=1/4$ and
$B$ the set of coordinates of rank more than $k/4$ in both orders. By (B1) and (B2),
for every gate and every $i\in B\setminus\{h(g)\}$,
\begin{equation}\label{tp:eq-W}
  c_0s^x_gk^{-\alpha}\le|w^\circ_g(i)|\le c_1\varepsilon_0^{-\alpha}s^x_gk^{-\alpha},\qquad
  c_0s^y_gk^{-\beta}\le|v^\circ_g(i)|\le c_1\varepsilon_0^{-\beta}s^y_gk^{-\beta}.
\end{equation}

\begin{theorem}[Spread heads on power-law bodies]\label{tp:thm-ht}
Let $p$ be a prime with $p\nmid q$. Fix the parameters
$\alpha,\beta,c_0,c_1,\varepsilon_0$ and $C_1\ge1$, and put
$\alpha^*:=\min(\alpha,\beta)$. Let $F=\sum_{l=1}^{N}c_lg_l$ over
$\F_p$, where $(g_l)$ is a family in $\tpP(\alpha,\beta,c_0,c_1,\varepsilon_0)$ and
$N\le k^{C_1}$, vanish on $\tpL_r$. If
\[
  N=o\Bigl(\min\Bigl\{\frac{k^{(2+\alpha+2\alpha^*)/3}}{(\ln k)^{2/3}},\ \frac{k^{1+\alpha^*}}{\ln k}\Bigr\}\Bigr),
\]
then $\Pr[F\ne0]=o(1)$. The same holds with $\alpha$ and $\beta$ exchanged. For
$\alpha=\beta$ the condition reads $N=o(k^{\alpha+2/3}(\ln k)^{-2/3})$, which is
$k^{5/3}(\ln k)^{-2/3}$ for harmonic bodies.
\end{theorem}

The first term of the minimum is the smaller one exactly when $\alpha<1+\alpha^*$,
and it exceeds $k^{1.5}$ when $\alpha=\beta>5/6$. For the proof we restrict to a
uniformly random set $T\subseteq B$ with $|T|=t\le|B|/2$, expose the outside, and write
$\mu_{T,\mathrm{out}}$ for the uniform measure on $(x_T,y_T)$. For a gate put
$s_T(g):=\ip{w^\circ_g|_T}x+\ip{v^\circ_g|_T}y$ and
$\sigma_T(g):=\|(w^\circ_g,v^\circ_g)|_T\|_2$. By~\eqref{tp:eq-W}, deterministically,
\begin{equation}\label{tp:eq-sigmaT}
  \sqrt{t-1}\,c_0\max(s^x_gk^{-\alpha},s^y_gk^{-\beta})\le\sigma_T(g)\le
  \sqrt t\,c_1\bigl(\varepsilon_0^{-\alpha}s^x_gk^{-\alpha}+\varepsilon_0^{-\beta}s^y_gk^{-\beta}\bigr).
\end{equation}
So $\sigma_T(g)>0$ for $t\ge2$ unless both bodies are absent, in which case the gate
is an exact junta of $(x_{h(g)},y_{h(g)})$.

Given $(T,\mathrm{out})$, a gate is \emph{light} if $h(g)\notin T$ (this includes
$h(g)=\mathrm{none}$). If $h=h(g)\in T$, the inner gate reads
$[Mx_h+M'y_h+s_T(g)\ge\theta_{\mathrm{out}}]$ with the head weights $M,M'$ and with
$\theta_{\mathrm{out}}$ determined by the outside. Exactly as in
Section~\ref{tp:sec-kh}, the gate is \emph{fixed-regime} if $\sigma_T(g)=0$ or if all
four configurations $(a,b)$ satisfy
$|\theta_{\mathrm{out}}-aM-bM'-\tpE s_T(g)|>C\sqrt{\ln k}\,\sigma_T(g)$, and
\emph{gated} otherwise. Let $\tpgated:=\{h(g):g\text{ gated}\}$.

\begin{lemma}\label{tp:lem-ht-light}
For every gate $g$,
$\rho_{T\setminus\{h(g)\}}(w_g)\le2c_1\varepsilon_0^{-\alpha}s^x_gk^{-\alpha}$. If
$w^\circ_g=0$, this range is $0$. If $w^\circ_g\ne0$, then
\[
  \Pr_{x,y}\Bigl[|d_g|\le2h_0c_1\varepsilon_0^{-\alpha}s^x_gk^{-\alpha}\Bigr]\le C_{\mathrm A}k^{-\alpha},
\]
where $d_g=\theta_g-\ip{w_g}x-\ip{v_g}y$ is the cut and $C_{\mathrm A}$ depends only
on $(\alpha,c_0,c_1,\varepsilon_0,h_0)$.
\end{lemma}

\begin{proof}
The bound on the range follows from~\eqref{tp:eq-W}, since $T\subseteq B$, and the
range vanishes if $w^\circ_g=0$. Now let $w^\circ_g\ne0$ and write
$d_g=Z-\ip{w^\circ_g}x$ with $Z:=\theta_g-w_g(h(g))x_{h(g)}-\ip{v_g}y$, which is
independent of the body coordinates. List the coordinates of the $x$-body in
$\pi_g$-order, skipping $h(g)$. The $m$-th of them has absolute weight between
$c_02^{-\alpha}s^x_gm^{-\alpha}$ and $c_1s^x_gm^{-\alpha}$. Apply
Lemma~\ref{tp:lem-es} with $n_1=k-1$ at the scale
$\max\bigl(2h_0c_1\varepsilon_0^{-\alpha}s^x_gk^{-\alpha},\,(c_1/\pi)(4/(k-1))^{\alpha}s^x_g\bigr)$ (for $k\ge5$; for
$k\le4$ the claim holds once $C_{\mathrm A}\ge4^\alpha$).
\end{proof}

\begin{lemma}\label{tp:lem-ht-fixed}
Let $g$ be fixed-regime with head $h\in T$, and put
$\ell_g(a,b):=[aM+bM'+\tpE s_T(g)\ge\theta_{\mathrm{out}}]$. Let $t\ge2$ and
$k\ge k_0(\alpha,c_0,c_1,\varepsilon_0,h_0,C)$. Outside an event $\mathcal X_g$ with
$\mu_{T,\mathrm{out}}(\mathcal X_g)\le2k^{-C^2/2}$, we have
$g(x^{\omega},y)=\ell_g(x^{\omega}_h,y_h)$ for $\omega$ empty and for every
$h'$-move $\omega$ inside $T$ applicable at $x$, including moves that touch $h$.
\end{lemma}

\begin{proof}
If $\sigma_T(g)=0$ the claim is trivial. Otherwise Hoeffding's inequality gives
$|s_T-\tpE s_T|\le\frac C2\sqrt{\ln k}\,\sigma_T$ outside an event of probability
$2k^{-C^2/2}$. A move changes at most $2h_0$ coordinates of $x$, and the body
vanishes at $h$, so it changes $s_T$ by at most
$2h_0c_1\varepsilon_0^{-\alpha}s^x_gk^{-\alpha}$ by~\eqref{tp:eq-W}. By the lower bound
in~\eqref{tp:eq-sigmaT} this is at most $\frac C4\sqrt{\ln k}\,\sigma_T$ as soon as
$(t-1)\ln k\ge(8h_0c_1\varepsilon_0^{-\alpha}/(c_0C))^2$, which holds for $t\ge2$ and
$k\ge k_0$. Then every configuration keeps its side of its threshold along the
moves, as in Lemma~\ref{tp:lem-kh-fixed}.
\end{proof}

\begin{lemma}\label{tp:lem-ht-gated}
For a gate with $h(g)\in T$ and $t\ge2$,
$\Pr_{\mathrm{out}}[g\text{ gated}]\le C_{\mathrm C}\sqrt{t\ln k}\,k^{-\alpha^*}$ for
$k\ge k_0$, where $C_{\mathrm C}$ depends only on
$(\alpha,\beta,c_0,c_1,\varepsilon_0,C)$.
\end{lemma}

\begin{proof}
If both bodies are absent, the gate is fixed-regime. Otherwise the gate is gated
only if the outside body sum
$S_{\mathrm{out}}:=\ip{w^\circ_g|_{[k]\setminus T}}x+\ip{v^\circ_g|_{[k]\setminus T}}y$
lies in one of four intervals of length $2C\sqrt{\ln k}\,\sigma_T(g)$, the other
terms being fixed by the head variables outside $T$. Suppose the $x$-body is
present. Since $T\subseteq B$, the outside contains every coordinate of
$\pi_g$-rank below $\varepsilon_0k$ except possibly $h(g)$. Listed in $\pi_g$-order and
skipping $h(g)$, the first $n_1:=\lfloor\varepsilon_0k\rfloor-2$ of them have absolute
weights between $c_02^{-\alpha}s^x_gm^{-\alpha}$ and $c_1s^x_gm^{-\alpha}$. The other
terms of $S_{\mathrm{out}}$ are independent of these coordinates. By the lower bound
in~\eqref{tp:eq-sigmaT}, the half-length $C\sqrt{\ln k}\,\sigma_T$ exceeds
$(c_1/\pi)(4/n_1)^{\alpha}s^x_g$ for $k\ge k_0$, so Lemma~\ref{tp:lem-es} bounds the
probability of each interval by $C_{\mathrm{ES}}C\sqrt{\ln k}\,\sigma_T/s^x_g$. The
same holds with the $y$-body and $s^y_g$. Using the larger of the scales of the
present bodies and the upper bound in~\eqref{tp:eq-sigmaT},
\[
  \frac{\sigma_T}{\max(s^x_g,s^y_g)}\le\sqrt t\,c_1\bigl(\varepsilon_0^{-\alpha}k^{-\alpha}
  +\varepsilon_0^{-\beta}k^{-\beta}\bigr)\le2c_1\varepsilon_0^{-\max(\alpha,\beta)}\sqrt t\,k^{-\alpha^*}.
\]
Multiplying by four intervals gives the claim.
\end{proof}

\begin{proof}[Proof of Theorem~\ref{tp:thm-ht}]
Fix $(T,\mathrm{out})$ with $|\tpgated|\le t/2$, and apply
Lemma~\ref{tp:lem-swap-junta} with $G=T$, $E=\tpgated$, the measure
$\mu_{T,\mathrm{out}}$ and $\mathcal X:=\bigcup_g\mathcal X_g$ over the fixed-regime
gates. The term $\sum c_lT_{w_l,d_l}$ runs over the light and the gated gates, and
the junta data at $h\in T\setminus\tpgated$ come from
$\ell_h:=\sum c_g\ell_g$, the sum over the fixed-regime gates with head $h$. Moves
inside $T\setminus\tpgated$ never touch the head of a light or gated gate,
so~\eqref{tp:eq-jump} gives their jumps. Lemma~\ref{tp:lem-ht-fixed} gives the jumps
of the fixed-regime gates outside $\mathcal X$: the junta increment if
$h\notin\tpgated$, and $0$ if $h\in\tpgated$. So (J) holds.

For a light or a gated gate, $T\setminus\tpgated\subseteq T\setminus\{h(g)\}$, so
by Lemma~\ref{tp:lem-ht-light} it lies in $A(x,y)$ only if $w^\circ_g\ne0$ and
$|d_g|\le2h_0c_1\varepsilon_0^{-\alpha}s^x_gk^{-\alpha}$. Hence
$\tpE_{T,\mathrm{out}}\tpE_{\mu_{T,\mathrm{out}}}|A|\le\bar a:=C_{\mathrm A}Nk^{-\alpha}$.
A gate contributes to $\tpgated$ only if $h(g)\in B$, which puts $h(g)$ into $T$
with probability $t/|B|\le t/(\varepsilon_0k)$. By Lemma~\ref{tp:lem-ht-gated},
\[
  \tpE|\tpgated|\le\frac{C_{\mathrm C}}{\varepsilon_0}\,N\,t\sqrt{t\ln k}\,k^{-1-\alpha^*}.
\]
The averaging step of the proof of Theorem~\ref{tp:thm-kh} applies with $|T|=t$
fixed, so that the event $\mathcal S$ always holds, with $g=t$, and with the
condition $|\tpgated|\le t/2$ in place of $|\tpgated|\le t/4$. With
$a:=\lceil4q^2\bar a/\varepsilon^2\rceil$,
$m':=\lceil16^{h_0}(a\ln(1+3t^{2h_0}N)+\ln(2qp/\varepsilon))\rceil$ and
$v:=2h_0m'$ it gives
\[
  \Pr[F\ne0]\le2C_q\Bigl(\varepsilon+\frac{v+\ln p}{t}+t^{-1/2}\Bigr)
  +\frac{4q^2Nk^{-C^2/2}}{\varepsilon}
  +\frac{2C_{\mathrm C}}{\varepsilon_0}N\sqrt{t\ln k}\,k^{-1-\alpha^*}.
\]
Here $v/t=O_{p,q}(Nk^{-\alpha}\ln(Nt)/(\varepsilon^2t))+O_{p,q}(\ln(Nt/\varepsilon)/t)$,
where the second term comes from the rounding in $a$ and from $\ln(2qp/\varepsilon)$.

Choose $C$ with $C^2\ge2C_1+4$, and let $\lambda=\lambda(k)$ tend to infinity
slowly. Put
\[
  t:=\bigl\lceil\lambda\max(Nk^{-\alpha}\ln k,\ \ln k)\bigr\rceil .
\]
Then $t\to\infty$, and both $Nk^{-\alpha}\ln(Nk)/t$ and $\ln(Nk)/t$ tend to $0$, since
$\ln(Nk)=O(\ln k)$ and $t\ge\lambda\ln k$. If
$t=\lceil\lambda Nk^{-\alpha}\ln k\rceil$, the last term is of order
$\lambda^{1/2}N^{3/2}k^{-\alpha/2-1-\alpha^*}\ln k$, which tends to $0$ when
$N=o(k^{(2+\alpha+2\alpha^*)/3}(\ln k)^{-2/3})$ and $\lambda$ grows slowly enough.
If $t=\lceil\lambda\ln k\rceil$, the last term is of order
$\lambda^{1/2}Nk^{-1-\alpha^*}\ln k$, which tends to $0$ when
$N=o(k^{1+\alpha^*}/\ln k)$. In both cases
$t\le k^{2/3+o(1)}\le|B|/2$, since $(2+\alpha+2\alpha^*)/3-\alpha\le2/3$. Letting
$\varepsilon\to0$ slowly finishes the proof. The family class $\tpP$ is symmetric in
$x$ and $y$, so applying this to $\tilde F(x,y)=F(y,x)$, as in
Theorem~\ref{tp:thm-scpm}, gives the statement with $\alpha$ and $\beta$ exchanged.
\end{proof}

\begin{remark}\label{tp:rem-ht}
\leavevmode
\begin{enumerate}[label=(\alph*)]
\item The bound beats Theorem~\ref{tp:thm-kh} because of the size of the bodies on
  $T$. In Theorem~\ref{tp:thm-kh} a gated head sees a $T$-tail of relative size
  $\sqrt{t/k}$, so the gated probability is about $\sqrt{t/k}$. Here the $T$-part of
  a body consists of bottom weights of order $k^{-\alpha}$, while the outside sum
  is anti-concentrated at every scale above $k^{-\alpha}$
  (Lemma~\ref{tp:lem-es}). So the gated probability is about $\sqrt t\,k^{-\alpha}$,
  and a light gate is active with probability only about $k^{-\alpha}$.
\item We do not treat gates with several head coordinates. A gate with two heads in
  $T$ would have to be excluded, and we expect the resulting multi-head term to limit
  the method to exponents near $1.5$ when $\alpha=1$.
\item Theorem~\ref{tp:thm-ht} (in its first form) remains true if $N_{\mathrm r}$ $x$-threshold gates
  $[\ip wx\ge\theta(y)]$ with $\tau(w)\le C'k^{-1/2}$ and arbitrary $\theta$ are added, provided
  $N_{\mathrm r}=o(k^{3/2}/\ln k)$ and
  $N^2N_{\mathrm r}=o(k^{5/2+2\alpha^*}(\ln k)^{-2})$. Indeed, these gates are light. By
  Lemma~\ref{tp:lem-act}(b) with $H=\emptyset$ and $G=[k]$, since $\rho_{T\setminus\tpgated}(w)\le\rho_{[k]}(w)$, their activity on $T\setminus\tpgated$ is at most
  $20.5h_0\tau$ under the full measure, so $\bar a$ becomes
  $C_{\mathrm A}Nk^{-\alpha}+20.5h_0\tau N_{\mathrm r}$. With
  $t:=\lceil\lambda\max(\bar a\ln k,\ln k)\rceil$ the proof goes through. When the
  second summand of $\bar a$ dominates, the gated term is
  \[
    O\bigl(\lambda^{1/2}N(\tau N_{\mathrm r})^{1/2}k^{-1-\alpha^*}\ln k\bigr),
  \]
  and $t\le|B|/2$. For harmonic bodies at the
  top of the range, $N\approx k^{5/3}$, this allows
  $N_{\mathrm r}=o(k^{7/6}/\mathrm{polylog}\,k)$.
\end{enumerate}
\end{remark}

\begin{proposition}\label{tp:prop-witness}
Let $\alpha,\beta>1/2$, let $p=q$ be prime, and let
$U:=\ip wx+\ip vy$ with $w_i=i^{-\alpha}$ and $v_i=i^{-\beta}$. Put
$\gamma_0:=2\sqrt{\operatorname{Var}U}$ and $t_0:=\tpE U+\gamma_0$, and for
$h\in[k]$ consider the gates
\begin{gather*}
  G^1_h:=[U+\gamma_0x_h+\gamma_0y_h\ge t_0],\qquad G^2_h:=[U+\gamma_0x_h\ge t_0],\\
  G^3_h:=[U+\gamma_0y_h\ge t_0],\qquad G^4:=[U\ge t_0].
\end{gather*}
The $3k+1$ gates form a family in $\tpP(\alpha,\beta,1,1,\frac14)$,
and
\[
  F:=\sum_{h=1}^{k}\bigl(G^1_h-G^2_h-G^3_h\bigr)+k\,G^4\ \in\F_p
\]
vanishes on $\tpL_0$ but satisfies $\Pr[F\ne0]\ge1/5$ for $k\ge k_0(p)$.
\end{proposition}

\begin{proof}
Fix $h$. If $(x_h,y_h)\ne(1,1)$, the four terms $G^1_h-G^2_h-G^3_h+G^4$ cancel:
for $(0,0)$ all four equal $[U\ge t_0]$, and for $(1,0)$ or $(0,1)$ they cancel in
pairs. If $x_h=y_h=1$, the sum is
$\psi(U):=[U+2\gamma_0\ge t_0]-2[U+\gamma_0\ge t_0]+[U\ge t_0]$. Hence, over $\Z$,
\[
  \sum_{h=1}^{k}\bigl(G^1_h-G^2_h-G^3_h+G^4\bigr)=|x\cap Y|\cdot\psi(U).
\]
The function $\psi$ equals $-1$ on $[t_0-\gamma_0,t_0)$, $1$ on
$[t_0-2\gamma_0,t_0-\gamma_0)$, and $0$ elsewhere. So $F\equiv|x\cap Y|\,\psi(U)$
modulo $p$ vanishes on $\tpL_0$, where $|x\cap Y|\equiv0\pmod p$. On the other hand,
$\psi(U)\ne0$ whenever $|U-\tpE U|<\gamma_0$, which by Chebyshev's inequality has
probability at least $3/4$, and $\Pr[\tpL_0]\le1/p+\lambda_p^k$. So
$\Pr[F\ne0]\ge3/4-1/2-\lambda_p^k\ge1/5$ for large $k$.

For membership in $\tpP$, give $G^1_h,G^2_h,G^3_h$ the head $h$ and $G^4$ no head.
The bodies are $w$ and $v$ with the coordinate $h$ set to $0$, so (B1) holds with
the identity order, scale $1$ and $c_0=c_1=1$. The set $B$ of coordinates larger
than $k/4$ satisfies (B2) with $\varepsilon_0=1/4$.
\end{proof}

\begin{remark}[Families vanishing on a level set when $p\mid q$]\label{tp:rem-pq}
Each of the following families satisfies the hypotheses of one of the results above
except $p\nmid q$, vanishes on $\tpL_0$ when $p=q$, and has $\Pr[F\ne0]$ bounded below.
\begin{enumerate}[label=(\alph*)]
\item \emph{Flat gates} (sharpness of Lemma~\ref{tp:lem-swap-grid} at $p=q$). For a
  window $W$ of $w_0$ consecutive integers near $k/2$ and $M>k+1$, take the gates
  $[\,|x|+x_i+My_i\ge t+M]$ with coefficient $+1$ and $[\,|x|+My_i\ge t+M]$ with
  coefficient $-1$, for $i\in[k]$ and $t\in W$. Their $x$-weights $\one+e_i$ and
  $\one$ are regular. For $y_i=0$ both gates are off, and for $y_i=1$ their
  difference summed over $t\in W$ is $x_i[\,|x|+1\in W]$. So the cover is
  $|x\cap Y|\cdot[\,|x|+1\in W]$ with $N=2kw_0$ gates. For $w_0\approx2\sqrt k$ we get
  $N\approx4k^{1.5}$ and a bad set of constant density. Hence the range
  $N=o(k^{1.5}/\log k)$ is sharp up to the logarithm for arguments that do not
  use $p\nmid q$.
\item \emph{Exact juntas} (Theorem~\ref{tp:thm-and}). $F=\sum_ix_iy_i-r$ with no
  threshold gates, for any $p\mid q$.
\item \emph{Noisy matched heads} (Theorem~\ref{tp:thm-kh}). For $M>k$ and
  $\theta\approx k/2$, the $k$ gates $g_h=[Mx_h+My_h+\sum_{i\ne h}x_i\ge2M+\theta]$ lie in
  $\tpG(1,(k-1)^{-1/2})$ with $H_x=H_y=\{h\}$, and $\sum_hg_h=|x\cap Y|\cdot[\,|x|-1\ge\theta]$.
\item \emph{Spread heads on power-law bodies} (Theorem~\ref{tp:thm-ht}).
  Proposition~\ref{tp:prop-witness}, with $N=3k+1$.
\end{enumerate}
In (c) and (d) the families have $N=O(k)$, so for these classes no bound beyond
$N=O(k)$ holds without $p\nmid q$.
\end{remark}

\subsection{Summary for circuits}\label{tp:sec-T}

We now translate the vanishing statements into lower bounds for circuits.

\begin{theorem}[Restricted classes of gates]\label{tp:thm-T}
Let $q\ge2$, let $m\ge2$ be square-free with $\gcd(m,q)=1$, and let $C\ge1$.
Consider $\MOD_m\circ\THR$ circuits with $N$ gates and accepting set $\{0\}$ or
$\Z_m\setminus\{0\}$ that compute $\tpIP_q$ or $\neg\tpIP_q$ on
$\{0,1\}^k\times\{0,1\}^k$. In each item below there are $c>0$ and $k_0$ such that every
such circuit with $k\ge k_0$ satisfies the stated bound. Here $c$ depends only on $m$,
$q$, $C$ and the parameters named in the item, and in (d) and (e) it does not depend
on $\varepsilon_0$. The threshold $k_0$ may depend on all of them.
\begin{enumerate}[label=(\alph*)]
\item \emph{Regular gates.} If all gates are $x$-regular with parameter
  $\tau\le Ck^{-1/2}$, or all are $y$-regular, or all are jointly regular, then
  $N\ge ck^{1.5}/\ln k$. In the $x$-regular case the gates may be $x$-threshold gates
  with arbitrary thresholds $t(y)$.
\item \emph{Matched juntas.} If the circuit consists of $N$ gates as in~(a)
  ($x$-regular) together with any number of gates each of which depends only on one
  pair $(x_i,y_i)$, then $N\ge ck^{1.5}/\ln k$.
\item \emph{Bounded heads.} Let $K=K(k)$ with $K=o(k^{1/10})$. If all gates lie in
  $\tpG(K,Ck^{-1/2})$, or all lie in the mirror class $\tpG^{T}(K,Ck^{-1/2})$, then
  $N\ge ck^{7/6}K^{-2/3}(\ln k)^{-2/3}$. Here $c$ and $k_0$ also depend on the
  function $K$.
\item \emph{Sparse heads.} Let $\varepsilon_0\in(0,1]$. If every gate has a head set
  outside of which its $x$-weights are $\tau$-regular with $\tau\le Ck^{-1/2}$, and
  the union of the head sets misses at least $\varepsilon_0k$ coordinates, then
  $N\ge c\varepsilon_0k^{1.5}/\ln k$.
\item \emph{Common light set.} Let $\varepsilon_0\in(0,1]$, $\alpha>1/2$ and
  $0<c_0\le c_1$. If the gates satisfy the hypotheses of Theorem~\ref{tp:thm-lo}
  with $\tau\le Ck^{-1/2}$, then $N_{\mathrm f}\ge c\varepsilon_0k^{1.5}/\ln k$ or
  $N_{\mathrm l}\ge c\varepsilon_0^{1+\alpha}k^{1+\alpha}/\ln k$.
\item \emph{Spread heads on power-law bodies.} If the gates form a family in
  $\tpP(\alpha,\beta,c_0,c_1,\varepsilon_0)$, then with $\alpha^*=\min(\alpha,\beta)$,
  \[
    N\ge c\max_{\gamma\in\{\alpha,\beta\}}\min\Bigl\{\frac{k^{(2+\gamma+2\alpha^*)/3}}{(\ln k)^{2/3}},\
    \frac{k^{1+\alpha^*}}{\ln k}\Bigr\}.
  \]
  For $\alpha=\beta$ this is $N\ge ck^{\alpha+2/3}(\ln k)^{-2/3}$, and
  $N\ge ck^{5/3}(\ln k)^{-2/3}$ for harmonic bodies.
\end{enumerate}
The bounds in (a), (d) and (e) do not use $\gcd(m,q)=1$, and they hold for every
square-free $m\ge2$. Those in (b), (c) and (f) use $p\nmid q$ for every prime $p\mid m$, and
Remark~\ref{tp:rem-pq} shows that this is necessary.
\end{theorem}

\begin{proof}
Let $\delta_k:=(1/q-\lambda_q^k)/r_m$, where $r_m$ is the number of primes dividing
$m$, and note $\delta_k\ge1/(2qr_m)$ for large $k$. By the proof of
Proposition~\ref{tp:prop-reduction}, a circuit computing $\tpIP_q$ or
$\neg\tpIP_q$ has, for some prime $p\mid m$, an $\F_p$-linear combination $F$ of its
gates that vanishes on some $\tpL_r$ and has $\Pr[F\ne0]\ge\delta_k$. For a circuit
as in~(b), the combination of the junta gates on the pair $(x_i,y_i)$ is a fixed
function $\ell_i(x_i,y_i)$, so $F$ has the form of Theorem~\ref{tp:thm-and}.

Suppose, say, that~(c) fails. Then for every $j$ there are $k_j\ge j$ and a circuit
with $N_j\le k_j^{7/6}K(k_j)^{-2/3}(\ln k_j)^{-2/3}/j$ gates computing $\tpIP_q$ or
$\neg\tpIP_q$. Passing to a subsequence we may take the same prime $p$ for all $j$,
and obtain covers $F_j$ over $\F_p$ with $\Pr[F_j\ne0]\ge1/(2qr_m)$. Since
$N_j=o(k_j^{7/6}K^{-2/3}(\ln k_j)^{-2/3})$, Theorem~\ref{tp:thm-kh} (applied to $F_j$, or to
$\tilde F_j(x,y)=F_j(y,x)$ for the mirror class) gives $\Pr[F_j\ne0]\to0$, a
contradiction. The
other items follow in the same way from Theorem~\ref{tp:thm-scpm} for~(a),
Theorem~\ref{tp:thm-and} for~(b), Corollary~\ref{tp:cor-ls} for~(d),
Theorem~\ref{tp:thm-lo} for~(e), and Theorem~\ref{tp:thm-ht} for~(f).

For (d) and (e) a direct estimate shows that $c$ does not depend on $\varepsilon_0$.
Put $\varepsilon:=1/(8qr_m)$, and let $L$ be the light set, so $|L|\ge\varepsilon_0k$.
In~(e) suppose $N_{\mathrm f}\le c\varepsilon_0k^{1.5}/\ln k$ and
$N_{\mathrm l}\le c\varepsilon_0^{1+\alpha}k^{1+\alpha}/\ln k$. Then
Theorem~\ref{tp:thm-lo} gives
$a_L\le(20.5h_0C+C_{\mathrm L})\,c\,\varepsilon_0k/\ln k$, and
$\ln(N|L|/\varepsilon)\le(3+\alpha)\ln k$ for large $k$. So the term
$C_{p,q}(a_L/\varepsilon)\ln(N|L|/\varepsilon)/|L|$ of Lemma~\ref{tp:lem-swap-grid} is
at most $8qr_m(3+\alpha)(20.5h_0C+C_{\mathrm L})C_{p,q}\,c$, uniformly in
$\varepsilon_0$, and it is below $1/(16qr_m)$ for small $c$. The remaining terms
$2\varepsilon$, $C_{p,q}\ln(N|L|/\varepsilon)/|L|$ and $4qe^{-|L|/32}$ add up to less
than $3/(8qr_m)$ once $k\ge k_0(\varepsilon_0)$. Hence $\Pr[F\ne0]<1/(2qr_m)\le\delta_k$,
a contradiction. Case~(d) is the case $N_{\mathrm l}=0$.
\end{proof}

\begin{remark}[Flat $x$-weights]\label{tp:rem-DT}
For $x$-regular gates, Theorem~\ref{nc:thm-DT} below already gives the bound of
Theorem~\ref{tp:thm-T}(a), for every modulus $m\ge2$ and every accepting set, and with
much better constants (compare items (a) and (d) of Remark~\ref{tp:rem-thresholds}). Theorem~\ref{tp:thm-T}(a)
therefore adds the case of $y$-regular and of jointly regular gates.
\end{remark}

\begin{remark}[How large $k$ must be]\label{tp:rem-thresholds}
The constants in this section are far from optimal, and the implied thresholds on $k$
are as follows.
\begin{enumerate}[label=(\alph*)]
\item For $\tau=k^{-1/2}$, with the constants of Lemma~\ref{tp:lem-swap-grid} and
  the best choice of $\varepsilon$, the bound of Theorem~\ref{tp:thm-T}(a) reaches
  $N=k$ only at $k\approx1.3\cdot10^{18}$ for $q=3$ and $m=2$, and at
  $k\approx4\cdot10^{25}$ for $q=5$ and $m=6$. At $k=10^{32}$ it allows
  $N\approx k^{1.21}$ and $N\approx k^{1.10}$, respectively. For $\tau=Ck^{-1/2}$ the
  thresholds grow with $C$. The factor $16^{h_0}$ in $m'$ makes larger $q$ more expensive, and
  Lemma~\ref{tp:lem-clique} is far from tight for $h\ge2$.
\item For bounded heads the gain over the trivial range comes from the gated term of
  Theorem~\ref{tp:thm-kh}. With $N=k$, $K=1$, $C=\sqrt6$ and $t=k^{2/3}$, this term
  alone, $328C\,NK\sqrt{t\ln k}/k^{3/2}$, falls below $0.1$ only at $k\approx10^{28.9}$
  (at $k=10^{14}$ the factor $\sqrt{t\ln k/k}$ is still about $0.026$), and with the
  choice $t=k^{2/3}(\ln k)^{1/3}$ of the proof only at $k\approx10^{30.8}$. The
  remaining terms involve the constant $C_q$ of Lemma~\ref{tp:lem-swap-junta}, which we
  do not make explicit. The same applies to Theorem~\ref{tp:thm-ht}.
\item For random gates (Section~\ref{tp:sec-random}) the logarithmic loss is
  $\Lambda=2^{24}C_0(C_1+C_2+2)^2(\ln k)^3$, about $6$--$8\cdot10^{10}(\ln k)^3$ for
  $C_1=4$ (Remark~\ref{tp:rem-hc}(c)). The bound $|A|\ge k^2/\Lambda$ of
  Theorem~\ref{tp:thm-hc}, and with it the bound $N\ge k^2/\Lambda$ of
  Corollary~\ref{tp:cor-hc}, passes $k^{1.5}$ only at $k\approx10^{32.8}$ for
  $\alpha=\frac12$ and $k\approx10^{33.1}$ for $\alpha=1$.
\item For the bounds of Sections~\ref{nc:sec}--\ref{nc:sec-G}, with $\tau=k^{-1/2}$
  and $c^0_W\approx1/q$ (as in Theorem~\ref{nc:thm-RD}), the bound of
  Theorem~\ref{nc:thm-DT} exceeds $N=k$ only for $k\gtrsim10^{7}$, and only for
  $k\gtrsim4\cdot10^{8}$ when $\tau\approx\sqrt{2\ln k/k}$. The proofs of
  Theorems~\ref{nc:thm-FS}--\ref{nc:thm-FL} lose further constant factors. The proofs of
  Theorem~\ref{nc:thm-RD} and Corollary~\ref{nc:cor-MIX} are effective only for
  astronomically large $k$: the smoothing step in Section~\ref{nc:sec-G} needs
  $k\gtrsim10^{114}$, and Lemma~\ref{nc:lem-T} as written needs $n\gtrsim10^{302}$.
  The same applies to Theorems~\ref{ncm:thm-RD} and~\ref{ncm:thm-RDeq} for $m=2$, and their thresholds grow
  polynomially in $m$.
\end{enumerate}
\end{remark}

\subsection{Random gates with power-law weights}\label{tp:sec-random}

We now leave adversarial families and consider gates with random positive weights
and adversarial thresholds, under a parity top gate. For $q\ge3$ we prove a lower
bound of order $k^2$ up to logarithmic factors for every exponent $\alpha>0$, and of
order $k^{2.5-\alpha}/q$ up to logarithmic factors for $\alpha<\frac12$. For $q=2$ and
$\alpha>\frac12$ no such bound holds (Remark~\ref{tp:rem-q2}).

\begin{definition}[Random power-law families]\label{tp:def-random}
Let $\alpha>0$ and $N\ge1$. A \emph{random power-law family} consists of $N$ gates
$g_l=[\ip{u_l}x\ge t_l(y)]$, $l\le N$, with $x$-weights
$u_l(i):=(kU_{l,i})^{-\alpha}$, where the $U_{l,i}$ ($l\le N$, $i\le k$) are
independent and uniform on $(0,1)$. The threshold functions $t_l$ are arbitrary
and may be chosen after the weights. In particular this includes threshold gates
with arbitrary $y$-weights. A circuit over the family is
$\mathcal C=[\sum_{l\in S}g_l\equiv a\pmod2]$ with $S\subseteq[N]$ and $a\in\F_2$.
\end{definition}

The weights are i.i.d.\ copies of one heavy-tailed positive variable. The
results below use this independence, both between gates and between the
coordinates of a gate. They do not apply to families with fixed or structured
weights.

\emph{Notation at a point.} Fix $x$ with $n:=|x|$ and $n':=k-n$ in
$[k/3,2k/3]$. The \emph{rows} are $R:=[k]\setminus x$ and the \emph{columns} are
$C:=x$. For $i\in R$ and $i'\in C$ write $x^{ii'}:=(x\setminus\{i'\})\cup\{i\}$,
and let $W[i,i']:=\mathcal C(x^{ii'},y)-\mathcal C(x,y)\in\F_2$ be the \emph{swap response}. For
$b\in\{0,1\}$ put $R^b:=\{i\in R:y_i=b\}$ and $C^b:=\{i'\in C:y_{i'}=b\}$. The
input $(x,y)$ is \emph{balanced} if $n,n'\in[k/3,2k/3]$ and
$|R^b|,|C^b|\ge k/9$ for $b=0,1$. Let $\pi_q$ be the probability that a uniform
$(x,y)$ is balanced and lies in $\tpL_1$. Unbalanced inputs have probability
$e^{-\Omega(k)}$. With $\zeta:=e^{2\pi i/q}$,
\[
  \Bigl|\Pr[\tpL_1]-\frac1q\Bigr|\le\frac1q\sum_{j=1}^{q-1}\Bigl|\frac{3+\zeta^j}4\Bigr|^k
  \le\frac2q\sum_{m\ge1}\exp\Bigl(-\frac{3km^2}{2q^2}\Bigr),
\]
since $|(3+\zeta^j)/4|^2=1-\frac34\sin^2(\pi j/q)$ and $\sin(\pi m/q)\ge2m/q$ for
$m\le q/2$. The right-hand side is $o(1/q)$ when $q=o(\sqrt k)$. Hence
$\pi_q\ge1/(2q)$ for $q=o(\sqrt k)$ and large $k$, and $\pi_q\to1/q$ for fixed $q$.
As in Section~\ref{nc:sec-results}, a set $\mathcal W$ of inputs is \emph{swap-closed} if
$(x,y)\in\mathcal W$ implies $(x^{ii'},y)\in\mathcal W$ for all $i\notin x$ and $i'\in x$.

\begin{lemma}[Level-one responses]\label{tp:lem-m2}
Let $q\ge3$, let $\mathcal C=[\sum_{l\in S}g_l\equiv a]$ be a circuit, and let
$(x,y)\in\tpL_1$. Suppose that $\mathcal C$ agrees with $\tpIP_q$ at $(x,y)$ and at
every $(x^{ii'},y)$ with $i\in R$ and $i'\in C$, or agrees with $\neg\tpIP_q$ at all
these inputs. Then $W[i,i']=(1+y_i)y_{i'}$ in $\F_2$ for all $i\in R$ and $i'\in C$.
\end{lemma}

\begin{proof}
The swap moves $(x,y)$ to the level $1+y_i-y_{i'}\in\{0,1,2\}$, and since $q\ge3$
this is $0$ modulo $q$ exactly when $y_i=0$ and $y_{i'}=1$. So $\tpIP_q$ changes
its value exactly when $y_i=0$ and $y_{i'}=1$, and so does $\neg\tpIP_q$. Hence
$W[i,i']=[y_i=0][y_{i'}=1]=(1+y_i)y_{i'}$.
\end{proof}

The proof does not use $n,n'\in[k/3,2k/3]$, so Lemma~\ref{tp:lem-m2} holds for every
$x$, with $R=[k]\setminus x$ and $C=x$.
Theorem~\ref{nc:thm-M2}(a) in Section~\ref{nc:sec-jump} restates this lemma for
parity tops. There the swap response records the change of $\sum_lg_l\bmod2$ rather
than of the output, and the two agree modulo $2$. If $\mathcal C$ agrees with $\tpIP_q$, or with $\neg\tpIP_q$, on a
swap-closed set $\mathcal W$, then the hypothesis of Lemma~\ref{tp:lem-m2} holds at
every $(x,y)\in\mathcal W\cap\tpL_1$. For $q=2$ the responses are $y_i+y_{i'}$, an
additive pattern, and the argument below fails.

\emph{Staircases.} Let $d_l:=t_l(y)-\ip{u_l}x$ be the cut of $g_l$. By
\eqref{tp:eq-jump}, $g_l(x^{ii'},y)-g_l(x,y)=[u_l(i)-u_l(i')\ge d_l]-[0\ge d_l]$.
If $d_l>0$ we call the gate \emph{off}, and this jump is
$[u_l(i)-u_l(i')\ge d_l]$. If $d_l\le0$ the gate is \emph{on}, and the jump is
$-[u_l(i')-u_l(i)>-d_l]$. Modulo $2$ the sign is irrelevant, so
$W=\sum_{l\in S}T_l\bmod2$, where $T_l$ is the $0/1$ \emph{staircase} of the gate on
$R\times C$. In this subsection a gate is \emph{active} at $(x,y)$ if $T_l\ne0$. An
active gate is also active in the sense of Definition~\ref{tp:def-jumps} for $h=1$ and
$G=[k]$, but not conversely. An off gate \emph{arms} the
rows $i$ with $T_l[i,\cdot]\ne0$, and on such a row its pattern is the
\emph{prefix} $\{i'\in C:u_l(i')\le u_l(i)-d_l\}$. For an on gate the pattern of
row $i$ is the \emph{suffix} $\{i'\in C:u_l(i')-u_l(i)>-d_l\}$.

\begin{lemma}[Rounding the cuts]\label{tp:lem-grid}
Let $N\le k^{C_1}$, $\eta:=k^{-(C_1+6+\alpha)}$, $H:=k^{\alpha(C_1+2)}$ and
$\Gamma:=\eta\Z\cap[0,H]$, so that $|\Gamma|\le k^{C_2}$ for $k\ge2$, with
$C_2:=(\alpha+1)(C_1+3)+6$. With probability $1-O(k^{-2})$ over the weights, all
weights are below $H$, and for every gate the numbers $u_l(i)-u_l(i')$, $i\ne i'$,
are pairwise at least $\eta$ apart. On this event, for every $x$, every gate and
every real cut, the staircase of an off gate equals $[u_l(i)-u_l(i')\ge\gamma]$,
and that of an on gate equals $[u_l(i')-u_l(i)\ge\gamma]$, for some
$\gamma\in\Gamma$ or is $0$.
\end{lemma}

\begin{proof}
Two distinct ordered pairs give increments whose difference has a coordinate with
coefficient in $\{\pm1,\pm2\}$. Conditioned on the other weights, this difference
has density at most the maximal density of one weight, which is $k^\alpha/\alpha$.
So two increments of one gate are within $\eta$ of each other with probability at
most $2\eta k^\alpha/\alpha$. A union bound over at most $k^4$ pairs of increments
and $N\le k^{C_1}$ gates gives $2k^{-2}/\alpha$. Also
$\Pr[(kU)^{-\alpha}\ge H]=k^{-C_1-3}$, and there are $Nk\le k^{C_1+1}$ weights.

For the rounding, let $d\ge0$ and $\gamma:=\eta\lfloor d/\eta\rfloor$. The interval
$[\gamma,\gamma+\eta)$ contains at most one increment $v$. For an off gate, if
there is no increment in $[\gamma,d)$, then $[\mathrm{inc}\ge d]=[\mathrm{inc}\ge\gamma]$.
Otherwise $v\in[\gamma,d)$, every increment at least $d$ exceeds $v$ by at least
$\eta$, and $[\mathrm{inc}\ge d]=[\mathrm{inc}\ge\gamma+\eta]$. For an on gate with
$d':=-d_l\ge0$, the same case analysis gives $[\mathrm{inc}>d']=[\mathrm{inc}\ge\gamma]$
if the interval contains no increment in $[\gamma,d']$, and
$[\mathrm{inc}>d']=[\mathrm{inc}\ge\gamma+\eta]$ otherwise. Cuts at least $H$ give the
zero staircase.
\end{proof}

A \emph{configuration} is $\theta=(A^R,A^C,(\gamma_l)_{l\in A})$, where $A^R$ and
$A^C$ are disjoint subsets of $[N]$, $A:=A^R\cup A^C$, and $\gamma_l\in\Gamma$. Let
$W_\theta:=\sum_{l\in A}T_{l,\gamma_l}\bmod2$ with the staircases of
Lemma~\ref{tp:lem-grid}. On the event of that lemma, the circuit at $(x,y)$ has the
configuration $\theta(x,y)$ in which $A^R$ and $A^C$ are the sets of active off and
active on gates of $S$, and then $W=W_{\theta(x,y)}$. There are at most
$(2N|\Gamma|)^a$ configurations with $|A|=a$.

The target forces the active gates to arm many rows or many columns. For a gate $l$
put $\mathrm{Arm}^R_l:=\{i\in R:T_l[i,\cdot]\ne0\}$ and
$\mathrm{Arm}^C_l:=\{i'\in C:T_l[\cdot,i']\ne0\}$.

\begin{lemma}[Covering]\label{tp:lem-cv}
Let $q\ge3$, let $\mathcal C=[\sum_{l\in S}g_l\equiv a]$ be a circuit, let
$(x,y)\in\tpL_1$ satisfy the hypothesis of Lemma~\ref{tp:lem-m2}, and let
$A^R\sqcup A^C$ be any partition of the set of active gates in $S$. Then
\[
  R^0\subseteq\bigcup_{l\in A^R}\mathrm{Arm}^R_l\qquad\text{or}\qquad
  C^1\subseteq\bigcup_{l\in A^C}\mathrm{Arm}^C_l .
\]
In particular $|R^0|\le|A^R|\max_l|\mathrm{Arm}^R_l|$ or
$|C^1|\le|A^C|\max_l|\mathrm{Arm}^C_l|$.
\end{lemma}

\begin{proof}
By Lemma~\ref{tp:lem-m2}, $W[i,i']=1$ for all $i\in R^0$ and $i'\in C^1$. Suppose
that $i\in R^0$ and $i'\in C^1$ lie in neither union. Then $T_l[i,i']=0$ for
$l\in A^R$, since $i\notin\mathrm{Arm}^R_l$, and for $l\in A^C$, since
$i'\notin\mathrm{Arm}^C_l$. Inactive gates have $T_l=0$. So
$W[i,i']=\sum_{l\in S}T_l[i,i']=0$, a contradiction.
\end{proof}

The natural partition is into the active off gates and the active on gates. The
proof of Theorem~\ref{tp:thm-hc} below does not use Lemma~\ref{tp:lem-cv}.

\emph{Prefix laws and typicality.} A \emph{fresh} value is a random variable
$z=(kU)^{-\alpha}$ with $U$ uniform and independent of everything else. For an off
gate $l$ at a grid cut $\gamma$ let
$\nu_l(c):=\Pr_z[\#\{i'\in C:u_l(i')\le z-\gamma\}=c]$ for $0\le c\le n$, the law of
the prefix length of a fresh row. Put $f_l:=1-\nu_l(0)$, the probability that a
fresh row is armed. Let $\delta:=1/8$, fix $C_0:=C_1+3$, and put
$L_0:=16C_0\ln^2n/\delta^2$. The gate is \emph{bulk} if $nf_l\ge L_0$, and
$F^R(\theta):=\sum f_l$ over the bulk gates in $A^R$. For on gates we use the same
definitions with rows and columns exchanged ($f^{T}_l$, $L_0'$ with $n'$, and
$F^C(\theta)$). These quantities depend only on the column (respectively row)
values of the gates and on $\theta$. A gate is \emph{column-typical} at $x$ if the
uniforms $(U_{l,i'})_{i'\in C}$ have all $n+1$ spacings in $[0,1]$ at most
$C_0\ln n/n$, \emph{row-typical} if $(U_{l,i})_{i\in R}$ have all $n'+1$ spacings at
most $C_0\ln n'/n'$, and \emph{typical} if both hold. Column-typicality depends only on
the multiset of column values of the gate, and row-typicality only on that of its
row values.
Since the largest of the $n+1$ spacings of $n$ uniforms exceeds $s$ with probability at
most $(n+1)(1-s)^n$, a gate fails to be typical with probability at most
$2(k+1)(k/3)^{-C_0}$.

\begin{lemma}\label{tp:lem-s5}
Let $\nu$ be a probability distribution on $\{0,1,\dots,n\}$, $f:=1-\nu(0)$ and
$m:=\max_{c\ge1}\nu(c)$. Let $\delta\in(0,\frac12)$, $\delta n\le s\le(1-\delta)n$,
let $Z$ be a uniformly random $s$-subset of $[n]$, and put
$\phi:=\sum_{c=0}^{n}\nu(c)(-1)^{|Z\cap[c]|}$. Then for every $\lambda>0$ (if $f=0$ there is nothing to prove),
\[
  \Pr\bigl[|\phi-\nu(0)|\ge\lambda+m/(2\delta)\bigr]\le2\sqrt{2n}\exp\bigl(-2\delta^2\lambda^2/(mf)\bigr).
\]
Consequently, if $n\ge32$, $n/2\le n'\le2n$, $m\le C_0\ln n/n$ and
$nf\ge16C_0\ln^2n/\delta^2$, then $(\tpE|\phi|^{n'})^{1/n'}\le1-\delta^2f/(64C_0\ln n)$.
\end{lemma}

\begin{proof}
Let $\rho:=1-2s/n$, so $|\rho|\le1-2\delta$, and let $\epsilon_1,\dots,\epsilon_n$ be
i.i.d.\ signs with $\Pr[\epsilon_p=-1]=s/n$. Conditioned on
$\#\{p:\epsilon_p=-1\}=s$, the set $\{p:\epsilon_p=-1\}$ is a uniform $s$-subset,
so $\phi-\nu(0)$ has the conditional law of
$B:=\sum_{c\ge1}\nu(c)\prod_{p\le c}\epsilon_p$. The conditioning event has
probability $\binom ns(s/n)^s(1-s/n)^{n-s}\ge(2n)^{-1/2}$, by the bound
$\binom ns\ge\sqrt{n/(8s(n-s))}\,2^{nH(s/n)}$, so it multiplies tail probabilities
by at most $\sqrt{2n}$.

Let $M_t:=\tpE[B\mid\epsilon_1,\dots,\epsilon_t]$. Since
$\tpE[\prod_{p\le c}\epsilon_p\mid\epsilon_{\le t}]=\prod_{p\le\min(c,t)}\epsilon_p\,\rho^{(c-t)_+}$,
the increments are
$M_t-M_{t-1}=(\prod_{p<t}\epsilon_p)(\epsilon_t-\rho)w_t$ with
$w_t:=\sum_{c\ge t}\nu(c)\rho^{c-t}$. Given $\epsilon_{<t}$ the increment takes two
values at distance $2|w_t|$. With $\hat w_t:=\sum_{c\ge t}\nu(c)|\rho|^{c-t}$ we have
$\hat w_t\le m/(1-|\rho|)\le m/(2\delta)$ and
$\sum_t\hat w_t=\sum_{c\ge1}\nu(c)\sum_{t\le c}|\rho|^{c-t}\le f/(2\delta)$, so
$\sum_t\hat w_t^2\le mf/(4\delta^2)$. The Azuma--Hoeffding inequality gives
$\Pr[|B-\tpE B|\ge\lambda]\le2\exp(-2\delta^2\lambda^2/(mf))$, and
$|\tpE B|=|\sum_{c\ge1}\nu(c)\rho^c|\le m|\rho|/(1-|\rho|)\le m/(2\delta)$. This
proves the tail bound.

For the consequence take $\lambda=f/4$. Then $m/(2\delta)\le f/4$, so off the bad
event $|\phi|\le\nu(0)+f/2=1-f/2$, and
$\tpE|\phi|^{n'}\le(1-f/2)^{n'}+2\sqrt{2n}\exp(-\delta^2f/(8m))$. Put
$\xi:=\delta^2f/(64C_0\ln n)\le1/64$, so that $(1-\xi)^{n'}\ge e^{-2\xi n'}$.
The first term is at most $e^{-fn'/2}\le\frac12e^{-2\xi n'}$, because
$2\xi\le f/4$ and $fn'/4\ge\ln2$. For the second, $\delta^2f/(8m)\ge\delta^2fn/(8C_0\ln n)$
and $2\xi n'\le\delta^2fn/(16C_0\ln n)$, and
$\delta^2fn/(16C_0\ln n)\ge\ln n\ge\ln(4\sqrt{2n})$ since $nf\ge16C_0\ln^2n/\delta^2$ and
$n\ge32$. So the second term is also at most $\frac12e^{-2\xi n'}$.
\end{proof}

\begin{lemma}\label{tp:lem-s5pl}
For an off gate $l$ at any cut $\gamma\ge0$ and every $c\ge1$,
$\nu_l(c)\le U^{(c)}-U^{(c+1)}$, where $U^{(1)}>\dots>U^{(n)}$ are the uniforms
$(U_{l,i'})_{i'\in C}$ in decreasing order and $U^{(n+1)}:=0$. In particular,
$\max_{c\ge1}\nu_l(c)\le C_0\ln n/n$ at every cut if the gate is column-typical at $x$.
\end{lemma}

\begin{proof}
The tail function $G(t):=\Pr[z\ge t]=\min(1,t^{-1/\alpha}/k)$ is convex and
decreasing on $[k^{-\alpha},\infty)$, which contains all weights. Let
$a_{(1)}\le\dots\le a_{(n)}$ be the column values in increasing order and
$a_{(n+1)}:=\infty$. Then $\nu_l(c)=G(\gamma+a_{(c)})-G(\gamma+a_{(c+1)})$. For convex
$G$ and $s<t$, the map $h\mapsto G(h+s)-G(h+t)$ is non-increasing in $h\ge0$, so
$\nu_l(c)\le G(a_{(c)})-G(a_{(c+1)})=U^{(c)}-U^{(c+1)}$, because
$G((kU)^{-\alpha})=U$.
\end{proof}

\begin{lemma}\label{tp:lem-ma2pl}
Fix $x$ with $n,n'\in[k/3,2k/3]$ and $n\ge32$, a configuration $\theta$, and a matrix
$M\in\F_2^{R\times C}$. Condition on the multiset of column values of every gate,
and suppose every off gate of $\theta$ is column-typical. Then, over the row values and the
assignment of the column values to the columns,
\[
  \Pr[W_\theta=M]\le\Bigl[2^{1-(1-H(\delta))n}+\exp\Bigl(-\frac{\delta^2F^R(\theta)}{64C_0\ln n}\Bigr)\Bigr]^{n'} .
\]
The same holds with rows and columns exchanged, with row-typical on gates, $F^C(\theta)$, $n'$ and $n$ (so $n'\ge32$).
\end{lemma}

\begin{proof}
Given the column data, the rows are independent, and within a row the values of
different gates are independent. For $Z\subseteq C$ and a gate $l$ let
$\phi_l(Z):=\tpE[(-1)^{|Z\cap P_l|}]$, where $P_l$ is the pattern of a fresh row
of gate $l$. By Fourier inversion over $\F_2^{C}$, every row $i$ satisfies
$\Pr[W_\theta[i,\cdot]=M[i,\cdot]]\le X:=2^{-n}\sum_{Z\subseteq C}\prod_{l\in A}|\phi_l(Z)|$,
and $X$ does not depend on $i$. So $\Pr[W_\theta=M]\le X^{n'}$ given the column
data. Given the multisets, the assignment of each gate's column values to the
columns is a uniformly random bijection, independently over the gates. Hence, for
an off gate and a fixed $Z$ of size $s$, the coefficient $\phi_l(Z)$ has the law of
$\phi$ in Lemma~\ref{tp:lem-s5}, with $\nu=\nu_l$. By Minkowski's inequality in
$L^{n'}$ and independence over gates,
$\tpE X^{n'}\le\bigl(2^{-n}\sum_Z\prod_lM_l(Z)\bigr)^{n'}$ with
$M_l(Z):=(\tpE|\phi_l(Z)|^{n'})^{1/n'}\le1$. At most $2\cdot2^{H(\delta)n}$ sets $Z$
have $|Z|\notin[\delta n,(1-\delta)n]$, and they contribute at most
$2^{1-(1-H(\delta))n}$. For the other $Z$, every bulk column-typical off gate has
$M_l(Z)\le\exp(-\delta^2f_l/(64C_0\ln n))$ by Lemmas~\ref{tp:lem-s5}
and~\ref{tp:lem-s5pl}, and all other gates have $M_l(Z)\le1$.
\end{proof}

\begin{theorem}[Dichotomy]\label{tp:thm-dich}
Let $q\ge3$, $N\le k^{C_1}$, $\Phi(a):=2^{15}C_0\ln k\,(k+a\ln(2N|\Gamma|))$ and
$c_5:=\ln2/(30(C_1+C_2+2))$. With probability $1-o(1)$ over the weights, the
following holds for all $x$ outside a set of probability $o(1)$: every gate is
typical at $x$, the event of Lemma~\ref{tp:lem-grid} holds, and for every $y$ and
every configuration $\theta$ with $W_\theta=((1+y_i)y_{i'})_{i\in R,i'\in C}$,
\[
  |A|\ge c_5k^2/\ln k\qquad\text{or}\qquad\max\bigl(n'F^R(\theta),\,nF^C(\theta)\bigr)<\Phi(|A|).
\]
\end{theorem}

\begin{proof}
Fix $x$ with $n,n'\in[k/3,2k/3]$, a target $M_y$, and $\theta$ with $|A|=a<c_5k^2/\ln k$.
Let $\mathcal T_\theta$ be the event that every off gate of $\theta$ is column-typical.
The events $\mathcal T_\theta$ and $n'F^R(\theta)\ge\Phi(a)$ depend only on the column
multisets, so Lemma~\ref{tp:lem-ma2pl} gives
\[
  \Pr\bigl[W_\theta=M_y,\ n'F^R(\theta)\ge\Phi(a),\ \mathcal T_\theta\bigr]
  \le2^{2n'-0.45nn'}+2^{n'}e^{-8k-8a\ln(2N|\Gamma|)},
\]
using $[u+v]^{n'}\le2^{n'}(u^{n'}+v^{n'})$, $1-H(1/8)\ge0.45$ and
$\delta^2\Phi(a)/(64C_0n'\ln n)\ge8(k+a\ln(2N|\Gamma|))/n'$. Since $nn'\ge2k^2/9$,
the first term is at most $2^{2n'-k^2/10}$. Sum over the $2^k$ targets and the at
most $(4N|\Gamma|)^a$ configurations with $|A|=a$. The second term contributes at
most $2^{2k}e^{-8k}\le e^{-6k}$. The first contributes at most
$2^{3k+a\log_2(4N|\Gamma|)-k^2/10}\le2^{-k}$ for large $k$, since
$a\log_2(4N|\Gamma|)\le a(C_1+C_2+2)\log_2k<k^2/30$. The column orientation is the
same, with the on gates row-typical. Summing over $a\le k^{C_1}$, the probability over the weights that some bad
$(y,\theta)$ exists at this $x$, together with typicality, is
$O(k^{C_1}(e^{-6k}+2^{-k}))$. Atypical gates and the failure of
Lemma~\ref{tp:lem-grid} have probability $O(k^{-2})$. Markov's inequality over $x$
gives the claim.
\end{proof}

\begin{lemma}[Off-gate incidences]\label{tp:lem-I}
For a configuration $\theta$ let $I_i(\theta)$ be the number of gates in $A^R$ that arm
row $i$, and put $\Psi(a):=2\Phi(a)+4L_0a$. With probability $1-o(1)$ over the
weights, for all $x$ outside a set of probability $o(1)$, every configuration $\theta$
with $\max(n'F^R(\theta),nF^C(\theta))<\Phi(|A|)$ satisfies
$\sum_{i\in R}I_i(\theta)\le\Psi(|A|)$.
\end{lemma}

\begin{proof}
Fix $x$, and condition on the column values. For a gate and a grid cut, viewed as an
off gate, each row is armed independently with probability $f_l$. If $nf_l\ge L_0$,
then $n'f_l\ge L_0/2$, and by Chernoff's bound more than $2n'f_l$ rows are armed
with probability at most $e^{-n'f_l/3}\le e^{-L_0/6}$. If $nf_l<L_0$, the mean is
below $2L_0$, and more than $4L_0$ rows are armed with probability at most
$e^{-2L_0/3}$. A union bound over the at most $2N|\Gamma|$ pairs of a gate and a cut
shows that, with probability $1-O(N|\Gamma|e^{-L_0/6})$, every gate at every grid cut
arms at most $\max(2n'f_l,4L_0)$ rows. Then every configuration has
$\sum_iI_i(\theta)\le2n'F^R(\theta)+4L_0|A^R|$, which is less than $\Psi(|A|)$ when
$n'F^R(\theta)<\Phi(|A|)$. The lemma follows by Markov's inequality over $x$.
\end{proof}

\emph{On-gate cells.} Let $l\in A^C$ have grid cut $\gamma$, and for $z>0$ put
$X_l(z):=\{i'\in C:u_l(i')-z\ge\gamma\}$, the suffix of a row with value $z$. As $z$
grows, $X_l(z)$ loses one column at a time, since the column values are distinct
almost surely. Let $X_{l,0}\supsetneq X_{l,1}\supsetneq\dots\supsetneq X_{l,J_l}$ be
the values taken for $z$ in the support of a fresh value, let $c_{l,j}$ be the
column with $X_{l,j-1}\setminus X_{l,j}=\{c_{l,j}\}$, and let
$p_{l,j}:=\Pr_z[X_l(z)=X_{l,j}]$ for a fresh $z$. These \emph{row cells} (not to be
confused with the cells of Definition~\ref{tp:def-jumps}) and their masses depend only
on the column values of the gate and on $\gamma$. For $b<j$ let
$g_{l,bj}:=X_{l,b}\setminus X_{l,j}=\{c_{l,b+1},\dots,c_{l,j}\}$, viewed as a vector in
$\F_2^{C}$. For a vector $g\in\F_2^C$ put
\[
  W_g:=\sum_{l\in A^C}\ \sum_{b<j:\ g_{l,bj}=g}p_{l,b}\,p_{l,j},\qquad t_g:=1-e^{-2W_g},
\]
let $K$ be the random set that contains each $g$ independently with probability
$t_g$, and let $\mu(\theta):=\tpE\operatorname{rank}K$, where $\operatorname{rank}$ is the
dimension of the span over $\F_2$. All of this is determined by the column values
and $\theta$. We use two facts about self-bounding functions~\cite{tp-BLM}. The function
$\operatorname{rank}K$ of the independent inclusion indicators changes by at most
$1$ when one indicator is switched off, and the total of these changes is the number
of coloops, which is at most $\operatorname{rank}K$. Hence, with $\mu=\tpE\operatorname{rank}K$,
\begin{equation}\label{tp:eq-selfbound}
  \Pr[\operatorname{rank}K\le\mu-\lambda]\le e^{-\lambda^2/(2\mu)},\qquad
  \Pr[\operatorname{rank}K\ge\mu+\lambda]\le e^{-\lambda^2/(2\mu+2\lambda/3)}\qquad(\lambda>0).
\end{equation}

\begin{lemma}\label{tp:lem-pw}
For $l\in A^C$ and $Z\subseteq C$ let $\phi_l(Z):=\tpE_z[(-1)^{|Z\cap X_l(z)|}]$ for a
fresh $z$. Then
$|\phi_l(Z)|\le\exp\bigl(-2\sum_{b<j}p_{l,b}p_{l,j}[\,|Z\cap g_{l,bj}|\text{ odd}]\bigr)$.
\end{lemma}

\begin{proof}
Since $X_{l,j}=X_{l,0}\setminus\{c_{l,1},\dots,c_{l,j}\}$, we have
$(-1)^{|Z\cap X_{l,j}|}=(-1)^{|Z\cap X_{l,0}|}\sigma_j$ with
$\sigma_j:=\prod_{i\le j}(-1)^{[c_{l,i}\in Z]}$. So $\phi_l(Z)=\pm(M_+-M_-)$, where
$M_\pm$ is the total mass of the cells with $\sigma_j=\pm1$ and $M_++M_-=1$. Hence
$|\phi_l(Z)|=\sqrt{1-4M_+M_-}\le1-2M_+M_-$. Moreover
$2M_+M_-=2\sum_{b<j}p_{l,b}p_{l,j}[\sigma_b\ne\sigma_j]$, and $\sigma_b\ne\sigma_j$
exactly when $|Z\cap g_{l,bj}|$ is odd. Finally $1-u\le e^{-u}$.
\end{proof}

\begin{lemma}\label{tp:lem-fp}
Let a row have independent fresh values $(z_l)_{l\in A^C}$, and let
$X:=\sum_{l\in A^C}X_l(z_l)\in\F_2^C$ be its on-part. Then for every $v\in\F_2^C$,
\[
  \Pr[X=v]\le\tpE_Z\prod_{l\in A^C}|\phi_l(Z)|\le\tpE\,2^{-\operatorname{rank}K}\le2e^{-\mu(\theta)/8},
\]
where $Z$ is a uniformly random subset of $C$.
\end{lemma}

\begin{proof}
By Fourier inversion and independence,
\[
  \Pr[X=v]=\tpE_Z(-1)^{|Z\cap v|}\prod_l\phi_l(Z)\le\tpE_Z\prod_l|\phi_l(Z)|.
\]
Multiplying Lemma~\ref{tp:lem-pw} over $l$ and grouping the terms with equal
vectors gives
\[
  \prod_l|\phi_l(Z)|\le\prod_g\exp\bigl(-2W_g[\,|Z\cap g|\text{ odd}]\bigr)
  =\prod_g\bigl(1-t_g[\,|Z\cap g|\text{ odd}]\bigr).
\]
For every $\{0,1\}$-valued $u=(u_g)_g$ we have
$\prod_g(1-t_gu_g)=\tpE_K\prod_{g\in K}(1-u_g)$, so the product equals
$\tpE_K\prod_{g\in K}[\,|Z\cap g|\text{ even}]$. Averaging over $Z$ gives
$\tpE_K\Pr_Z[Z\perp\operatorname{span}K]=\tpE_K2^{-\operatorname{rank}K}$. Finally, by
\eqref{tp:eq-selfbound} with $\lambda=\mu/2$,
$\tpE2^{-\operatorname{rank}K}\le e^{-\mu/8}+2^{-\mu/2}\le2e^{-\mu/8}$.
\end{proof}

For two rows $i_0,i_1$ and $l\in A^C$, let $j_l(i)$ be the cell of row $i$ and let
the \emph{pair interval} be $g_{l,j_l(i_0)j_l(i_1)}$ with the smaller index first, or
$0$ if $j_l(i_0)=j_l(i_1)$. Let $D_\theta(i_0,i_1)$ be the set of nonzero pair
intervals, $l\in A^C$. It depends on $\theta$ through $A^C$ and the cuts.

\begin{lemma}\label{tp:lem-cd}
Let the rows $i_0,i_1$ have independent fresh values, and let
$c^*:=\lceil\max(2\ln(k+1),2)\rceil$. Then $\operatorname{rank}D_\theta(i_0,i_1)$ is
stochastically dominated by $\operatorname{rank}K_1+\dots+\operatorname{rank}K_{c^*}$,
where $K_1,\dots,K_{c^*}$ are independent copies of $K$. In particular, for
$\lambda\ge\mu(\theta)$,
\[
  \Pr\bigl[\operatorname{rank}D_\theta(i_0,i_1)\ge c^*(\mu(\theta)+\lambda)\bigr]\le c^*e^{-3\lambda/8}.
\]
\end{lemma}

\begin{proof}
Fix $l\in A^C$. Its pair interval equals $g_{l,bj}$ with probability $2p_{l,b}p_{l,j}$
for $b<j$, and these probabilities add up to $s_l:=1-\sum_jp_{l,j}^2$. For each
$b<j$ take an independent Poisson variable $N_{l,bj}$ with mean $2c^*p_{l,b}p_{l,j}$, and
put $\Pi_l:=\sum_{b<j}N_{l,bj}$. Since $\sum_jp_{l,j}^2\ge1/(J_l+1)$, we have
$s_l\le1-1/(J_l+1)$. The function $\sigma\mapsto\ln(1/(1-\sigma))/\sigma$ is increasing, so
$\ln(1/(1-s_l))/s_l\le(J_l+1)\ln(J_l+1)/J_l\le2\ln(k+1)\le c^*$, and hence
$\Pr[\Pi_l\ge1]=1-e^{-c^*s_l}\ge s_l$. Given $\Pi_l\ge1$, pick one of the $\Pi_l$
points uniformly at random. Its label $\{b,j\}$ has law proportional to
$p_{l,b}p_{l,j}$. With an independent coin of bias $s_l/(1-e^{-c^*s_l})\le1$, declare the
pair interval to be $g_{l,bj}$, and otherwise declare it $0$. This reproduces the law
of the pair interval, independently over $l$. Every nonzero pair interval is the
label of a point, so $D_\theta(i_0,i_1)\subseteq K''':=\{g:\ N_{l,bj}\ge1$ for some $(l,b,j)$
with $g_{l,bj}=g\}$. The events $\{g\in K'''\}$ involve disjoint sets of independent
Poisson variables, so they are independent, with probabilities
$1-e^{-2c^*W_g}=1-(1-t_g)^{c^*}$. Hence $K'''$ has the law of
$K_1\cup\dots\cup K_{c^*}$, and the rank is monotone and subadditive. For the tail,
\eqref{tp:eq-selfbound} gives $\Pr[\operatorname{rank}K_1\ge\mu+\lambda]\le e^{-3\lambda/8}$
for $\lambda\ge\mu$, and a union bound over the $c^*$ copies finishes the proof.
\end{proof}

\begin{lemma}[Description by rank]\label{tp:lem-pfp}
Fix the weights, $x$ with $n,n'\in[k/3,2k/3]$, and $y_R$, let $t\ge1$, and put $b_1:=\log_2(4N|\Gamma|)$. Let
$\mathcal Y$ be the set of $y_C\in\{0,1\}^C$ such that $(x,y)$ with
$y=(y_R,y_C)$ lies in $\tpL_1$, and some configuration $\theta$ with
$W_\theta=((1+y_i)y_{i'})$ has rows $i_0\in R^0$ and $i_1\in R^1$ with
\[
  \bigl(I_{i_0}(\theta)+I_{i_1}(\theta)\bigr)b_1+\operatorname{rank}D_\theta(i_0,i_1)\,\bigl(b_1+2\log_2(k+1)+1\bigr)\le n-t-6\log_2k .
\]
Then $|\mathcal Y|\le2^{n-t+1}$ for $k\ge k_0$.
\end{lemma}

\begin{proof}
Let $y_C\in\mathcal Y$ with $\theta,i_0,i_1$ as above. Rows of $W_\theta$ are the
targets, so $W_\theta[i_0,\cdot]=y_C$ and $W_\theta[i_1,\cdot]=0$, and
$y_C=W_\theta[i_0,\cdot]+W_\theta[i_1,\cdot]$. An off gate contributes its prefixes at
$i_0$ and $i_1$, which are empty unless it arms the row, and an on gate contributes
$X_l(u_l(i_0))+X_l(u_l(i_1))$, which is its pair interval. So $y_C$ is the sum of
the prefixes of the off gates of $\theta$ that arm $i_0$ or $i_1$, and of a vector in
$\operatorname{span}D_\theta(i_0,i_1)$. Let $J'\le I_{i_0}(\theta)+I_{i_1}(\theta)$ be
the number of these off gates, each counted once, and let
$r:=\operatorname{rank}D_\theta(i_0,i_1)$. Describe $y_C$ by the following data.
\begin{itemize}
\item The pair $(i_0,i_1)$, and the numbers $J'+1$ and $r+1$ in Elias's gamma code.
\item The $J'$ off gates with their grid cuts. Each pair $(l,\gamma_l)$ is written as
  one integer below $N|\Gamma|$, with $\lceil\log_2(N|\Gamma|)\rceil\le b_1-1$ bits.
\item $r$ elements of $D_\theta(i_0,i_1)$ forming a basis of its span. Each is written
  as the integer of its pair $(l,\gamma_l)$, followed by its pair of cell indices
  $b<j$, written as one integer below $\binom{J_l+1}2\le(k+1)^2/2$ with at most
  $2\log_2(k+1)$ bits. Then come the $r$ coefficients of the on-part in this basis.
\end{itemize}
Both $J'$ and $r$ are at most $n$ when the inequality holds. So the pair and the two
counts take at most $\log_2(k^2/9)+1+2(2\log_2(k+1)+1)\le6\log_2k$ bits for
$k\ge k_0$, the off gates take at most $J'(b_1-1)\le(I_{i_0}(\theta)+I_{i_1}(\theta))b_1$
bits, and each basis element with its coefficient takes at most $b_1+2\log_2(k+1)$
bits. Hence the whole description has at most $n-t$ bits. Given the weights and $x$
it can be decoded: the row cells of a gate at a cut, and hence the range of the
cell indices, are computed from the weights, and so are prefixes and pair intervals.
So the description determines $y_C$. There are fewer than $2^{n-t+1}$ binary strings
of length at most $n-t$.
\end{proof}

\begin{theorem}[Heavy cuts]\label{tp:thm-hc}
Let $q\ge3$, let $\alpha>0$, $C_1\ge1$ and $N\le k^{C_1}$, and put
\[
  \Lambda:=2^{24}C_0(C_1+C_2+2)^2(\ln k)^3,
\]
with $C_0=C_1+3$ and $C_2=(\alpha+1)(C_1+3)+6$ as above. With probability $1-o(1)$
over the weights of a random power-law family the following holds for
$k\ge k_0(\alpha,C_1)$. There is a set $\mathcal O\subseteq\{0,1\}^k\times\{0,1\}^k$ of
inputs with $\Pr[\mathcal O]\le2k^{-3/2}$ for uniform $(x,y)$, which is determined by
the weights alone (it does not depend on the threshold functions or on any circuit),
such that for every circuit $\mathcal C$ over the family and every balanced
$(x,y)\in\tpL_1\setminus\mathcal O$ at which $\mathcal C$ satisfies the hypothesis of
Lemma~\ref{tp:lem-m2},
\[
  |A(x,y)|\ge k^2/\Lambda .
\]
In particular this holds at every balanced $(x,y)\in(\mathcal W\cap\tpL_1)\setminus\mathcal O$
if $\mathcal C$ agrees with $\tpIP_q$, or with $\neg\tpIP_q$, on a swap-closed set
$\mathcal W$.
\end{theorem}

\begin{proof}
Call $x$ \emph{good} if $n,n'\in[k/3,2k/3]$, the conclusions of
Theorem~\ref{tp:thm-dich} and Lemma~\ref{tp:lem-I} hold at $x$, and the two bad events
of Cases~A and~B below do not occur at $x$. Each of these bad events has probability
$O(k^{C_1}e^{-(3-\ln2)k})$ over the weights. For each $x$ with $n,n'\in[k/3,2k/3]$,
the proofs of those results bound the probability over the weights that $x$ is not
good by $O(k^{-2})$, and the other $x$ have total probability $e^{-\Omega(k)}$. By
Markov's inequality, with probability $1-O(k^{-1/2})$ over the weights the $x$ that
are not good have probability at most $k^{-3/2}/2$. Call $y_R$ \emph{balanced} if
$|R^0|,|R^1|\ge k/9$. Let $\mathcal O$ consist of the inputs $(x,y)$ with $x$ not good,
and of the inputs $(x,y)$ with $x$ good, $y_R$ balanced, and $y_C$ in the set
$\mathcal Y$ of Lemma~\ref{tp:lem-pfp} for $(x,y_R)$, with $t=2\log_2k$.
Then $\Pr[\mathcal O]\le k^{-3/2}/2+2k^{-2}\le2k^{-3/2}$. Whether $x$ is good, and the
sets $\mathcal Y$, are determined by the weights, so $\mathcal O$ is determined by the
weights alone.

Fix a good $x$, a balanced $y_R$, and a configuration $\theta$ with $|A|=a<k^2/\Lambda$
that realizes a level-one target $W_\theta=((1+y_i)y_{i'})$. Since
$\Lambda\ge\ln k/c_5$, we have $a<c_5k^2/\ln k$. By Theorem~\ref{tp:thm-dich}, $\theta$
is in the second branch, so $\sum_iI_i(\theta)\le\Psi(a)$ by Lemma~\ref{tp:lem-I}. Put
$\beta:=(a\ln(4N|\Gamma|)+3k)/n'$ and $\mu^*:=8\beta+8$.

\emph{Case A: $\mu(\theta)\ge\mu^*$.} Condition on the column values, which determine
$\mu(\theta)$. The rows are independent, and in each row the on-part is independent
of the off-part. By Lemma~\ref{tp:lem-fp}, each row equals its target with
probability at most $2e^{-\mu^*/8}$, so
$\Pr[W_\theta=\text{target}]\le(2e^{-\mu^*/8})^{n'}\le e^{-\beta n'}=e^{-a\ln(4N|\Gamma|)-3k}$.
A union bound over the $2^k$ values of $y$ and the at most $(4N|\Gamma|)^a$
configurations with $|A|=a$, and then over $a\le k^{C_1}$, shows that the
probability over the weights that some such $(\theta,y)$ exists at $x$ is at most
$k^{C_1}e^{-(3-\ln2)k}$. This is the bad event of Case~A. At a good $x$ it does not
occur, so this case does not arise.

\emph{Case B: $\mu(\theta)<\mu^*$.} Let $\theta$ be any configuration with $|A|=a$
and $\mu(\theta)<\mu^*$, and let $y_R$ be balanced. Suppose that
$\sum_iI_i(\theta)\le\Psi(a)$. Then at most $n'/16$ rows have $I_i(\theta)\ge16\Psi(a)/n'$.
Since $|R^0|,|R^1|\ge k/9\ge n'/6$, there are at least $\lceil n'/10\rceil$ disjoint
pairs $(i_0,i_1)\in R^0\times R^1$ of rows with $I_i(\theta)<16\Psi(a)/n'$. The
\emph{canonical matching} is the lexicographically first family of $\lceil n'/10\rceil$
such pairs. It is determined by $\theta$, $y_R$, the column values and the row values
of the off gates. Given these, the row values of the on gates are independent fresh
values, because $A^R\cap A^C=\emptyset$. So the sets $D_\theta(i_0,i_1)$ of the matched
pairs are independent, each with the law of Lemma~\ref{tp:lem-cd}. Let
$\lambda_0:=\frac{80}{3}\beta+\frac83\ln c^*+8\ge\mu^*$ and $R_0:=c^*(\mu^*+\lambda_0)$. By
Lemma~\ref{tp:lem-cd}, a matched pair has rank above $R_0$ with probability at most
$c^*e^{-3\lambda_0/8}=e^{-10\beta-3}$. Hence the event $E_{\theta,y_R}$ that
$\sum_iI_i(\theta)\le\Psi(a)$ and every pair of the canonical matching has
$\operatorname{rank}D_\theta(i_0,i_1)>R_0$ has probability at most
$e^{-(10\beta+3)n'/10}\le e^{-\beta n'-0.3n'}$. A union bound over $\theta$ and $y_R$ as
in Case~A bounds the probability of the bad event of Case~B, that some
$E_{\theta,y_R}$ occurs at $x$. At a good $x$ it does not occur. So for our $\theta$,
which has $\sum_iI_i(\theta)\le\Psi(a)$, some pair $(i_0,i_1)$ of the canonical matching
has $\operatorname{rank}D_\theta(i_0,i_1)\le R_0$. This does not involve the target.

\emph{Compression.} For that pair the left side of the inequality in
Lemma~\ref{tp:lem-pfp} is at most
$(32\Psi(a)/n')b_1+R_0(b_1+2\log_2(k+1)+1)$. For $k\ge5$ we have
$\ln(4N|\Gamma|)\le(C_1+C_2+1)\ln k$, $b_1\le(C_1+C_2+1)\log_2k$ and
$L_0\le2^{10}C_0\ln^2k$. Using $\ln(2N|\Gamma|)\le\ln2+(C_1+C_2)\ln k$ in $\Phi(a)$ and
$4L_0a\le2^{12}C_0a\ln^2k$, we get
$\Psi(a)\le2^{16}C_0(k\ln k+(C_1+C_2+1)a\ln^2k)$, since $\ln2/\ln k+2^{-4}\le1$. Hence
\[
  \frac{32\Psi(a)}{n'}\,b_1\le\frac{2^{21}}{\ln2}\,C_0(C_1+C_2+1)\,
  \frac{k\ln^2k+(C_1+C_2+1)\,a\ln^3k}{n'} .
\]
Since $a<k^2/\Lambda$ and $k^2\le4.5\,nn'$, the part with $a$ is less than
$4.5n/(8\ln2)<0.82n$, and the rest is $O(C_0(C_1+C_2)\ln^2k)$. Moreover
$\beta\le9+3k/(2^{24}C_0(C_1+C_2+2)\ln^2k)$ and $c^*\le3\ln k$, so
$R_0\le312k/(2^{24}C_0(C_1+C_2+2)\ln k)+O(\ln k\,\ln\ln k)$, and
$R_0(b_1+2\log_2(k+1)+1)\le10^{-4}k+O((C_1+C_2)\ln^2k\,\ln\ln k)$. Altogether the left
side is at most $n-8\log_2k$ for $k\ge k_0(\alpha,C_1)$. Then $y_C$ lies in the set
$\mathcal Y$ of Lemma~\ref{tp:lem-pfp} with $t=2\log_2k$, so $(x,y)\in\mathcal O$.

Altogether, at a good $x$ and balanced $y_R$, every level-one $y$ at which some
configuration with $|A|<k^2/\Lambda$ realizes the target satisfies
$(x,y)\in\mathcal O$. If $\mathcal C$ satisfies the hypothesis of
Lemma~\ref{tp:lem-m2} at $(x,y)$, then its configuration $\theta(x,y)$ realizes the
target. So $|A(x,y)|\ge k^2/\Lambda$ whenever, in addition, $(x,y)\notin\mathcal O$. The last statement follows, since the hypothesis of
Lemma~\ref{tp:lem-m2} holds at every point of $\mathcal W\cap\tpL_1$.
\end{proof}

\begin{corollary}[Random power-law gates]\label{tp:cor-hc}
Under the hypotheses of Theorem~\ref{tp:thm-hc}, with probability $1-o(1)$ over the
weights the following holds. Let a circuit over a random power-law family of $N$
gates agree with $\tpIP_q$, or with $\neg\tpIP_q$, on a swap-closed set $\mathcal W$,
and let $\varpi$ be the probability that a uniform $(x,y)$ is balanced and lies in
$\mathcal W\cap\tpL_1$. If $\varpi\ge4k^{-3/2}$, then
\[
  N\ge k^2/\Lambda\qquad\text{for every }\alpha>0,
\]
and, if $\alpha<\frac12$, also
\[
  N\ge\frac{(1-\alpha)\varpi k^{2.5-\alpha}}{42\Lambda}.
\]
For circuits that compute $\tpIP_q$ or $\neg\tpIP_q$ on all inputs, $\varpi=\pi_q$,
which is at least $1/(2q)$ for $q=o(\sqrt k)$.
\end{corollary}

\begin{proof}
Put $m:=k^2/\Lambda$. By Theorem~\ref{tp:thm-hc}, every balanced
$(x,y)\in(\mathcal W\cap\tpL_1)\setminus\mathcal O$ has $|A(x,y)|\ge m$. These inputs
have probability at least $\varpi-2k^{-3/2}\ge\varpi/2>0$, so one of them exists. At
every input $A(x,y)\subseteq S\subseteq[N]$, hence $N\ge m$, for every $\alpha$. Now
let $\alpha<1/2$. The same inputs give $\tpE|A|\ge\varpi m/2$ for the uniform $(x,y)$.
A gate is active
only if its cut lies in $(-\|u_l\|_\infty,\|u_l\|_\infty)$, since all weights are
positive. The cut is $t_l(y)-\ip{u_l}x$, so by Lemma~\ref{tp:lem-act}(a) with
$\lambda=\|u_l\|_\infty$, applied for fixed $y$, the gate is active with probability at
most $2C_{\mathrm E}\tau(u_l)\le10.3\,\tau(u_l)$. Since every weight is at least
$k^{-\alpha}$, $\|u_l\|_2\ge k^{1/2-\alpha}$, and so $\tau(u_l)\le k^{\alpha-1/2}V_l$ with
$V_l:=(k\min_iU_{l,i})^{-\alpha}$. From $\Pr[k\min_iU_{l,i}\le s]\le s$ we get
$\tpE V_l\le1/(1-\alpha)$ and $\tpE V_l^2\le1/(1-2\alpha)$. By Chebyshev's inequality
$\sum_{l\le N}V_l\le2N/(1-\alpha)$ with probability $1-O(1/N)$, and $N\to\infty$ by the
first bound. Hence
$\varpi k^2/(2\Lambda)\le\tpE|A|\le10.3\,k^{\alpha-1/2}\cdot2N/(1-\alpha)$. The last
sentence of the corollary is the estimate after the definition of $\pi_q$.
\end{proof}

\begin{remark}[Scope]\label{tp:rem-hc}
\leavevmode
\begin{enumerate}[label=(\alph*)]
\item The model has i.i.d.\ positive power-law weights. Every probability bound in the
  proof uses fresh rows, that is, rows independent of the column data, so the result
  says nothing about fixed or structured families. Lemma~\ref{tp:lem-m2} uses the exact
  responses at every swap of a level-one point. So the circuit must agree with
  $\tpIP_q$ or $\neg\tpIP_q$ exactly, at least on a swap-closed set $\mathcal W$ as in
  Corollary~\ref{tp:cor-hc}, and approximate computation is not covered.
\item For every $\alpha>0$ and every $q=o(\sqrt k)$ the bound $k^2/\Lambda$ has no
  factor $q$, so it passes $k^{1.5}$ once $\Lambda\le k^{1/2-\varepsilon}$. For
  $\alpha<\frac12$ the second bound is $k^{2.5-\alpha}$ up to the factor
  $\pi_q/\Lambda\approx1/(q\Lambda)$, and it improves on $k^2/\Lambda$ when
  $q\ll k^{1/2-\alpha}$. As $\alpha\to0$ it tends to $k^{2.5}$, the bound for
  random flat directions (Theorem~\ref{nc:thm-RD}).
\item For $C_1=4$ we have $\Lambda\approx5.9\cdot10^{10}(\ln k)^3$ for $\alpha=\frac12$
  and $\Lambda\approx7.9\cdot10^{10}(\ln k)^3$ for $\alpha=1$. Almost all of the slope in
  $a$ of the compression step comes from the incidence bound of Lemma~\ref{tp:lem-I}.
  Remark~\ref{tp:rem-thresholds}(c) gives the resulting thresholds on $k$.
\end{enumerate}
\end{remark}

\begin{remark}[$q=2$]\label{tp:rem-q2}
For $q=2$ the conclusion of Corollary~\ref{tp:cor-hc} is false for every
$\alpha>\frac12$. Let $u$ be the weight vector of one gate, $i^*$ the coordinate
of its largest weight $u_{\max}$, and $\Sigma$ the sum of the other weights. If
$u_{\max}>\Sigma$, then
\[
  [\ip ux+2u_{\max}y_{i^*}\ge2.5u_{\max}+\Sigma/2]=x_{i^*}\wedge y_{i^*}
\]
on all inputs. Indeed, if $x_{i^*}=y_{i^*}=1$ the left side is at least
$3u_{\max}$. In the other three cases it is at most $u_{\max}+\Sigma$,
$\Sigma+2u_{\max}$ or $\Sigma$, each below the threshold. Let $p_\alpha$ be the
probability that $u_{\max}>\Sigma$. Here $u_{\max}$ is distributed like $E^{-\alpha}$
with $E$ exponential. For $\alpha<1$ we have $\Sigma\approx k^{1-\alpha}/(1-\alpha)$, so
$p_\alpha$ is of order $k^{-(1-\alpha)/\alpha}$. For $\alpha=1$ we have $\Sigma\approx\ln k$
and $p_\alpha$ is of order $1/\ln k$. For $\alpha>1$ the sum $\Sigma$ is $O(1)$ with
probability bounded below, and so is $1/p_\alpha$. The top coordinate of a gate is
uniform and independent of the event $u_{\max}>\Sigma$. So with
$N=Ck\ln k/p_\alpha$ random gates every coordinate is the top coordinate of such a gate
with high probability, and the parity of one such gate per coordinate is $\tpIP_2$
exactly. This is $N=k^{\max(1,1/\alpha)+o(1)}=o(k^2/\Lambda)$ for every
$\alpha>\frac12$. The proof for $q\ge3$ breaks exactly at Lemma~\ref{tp:lem-pfp}: for
$q=2$ the level-one responses are $y_i+y_{i'}$, so $W[i_0,\cdot]+W[i_1,\cdot]$ is
constant and carries no information about $y_C$.
\end{remark}

\providecommand{\thrcl}[1]{\mathsf{#1}}
\providecommand{\ip}[2]{\langle #1,#2\rangle}
\providecommand{\one}{\mathbf{1}}
\providecommand{\Z}{\mathbb{Z}}
\providecommand{\R}{\mathbb{R}}
\providecommand{\F}{\mathbb{F}}
\providecommand{\supp}{\operatorname{supp}}
\providecommand{\ncIP}{\mathrm{IP}}
\providecommand{\ncMT}{\thrcl{MOD}_2\circ\thrcl{THR}}
\providecommand{\ncW}{\mathcal{W}}
\providecommand{\ncE}{\mathcal{E}}
\providecommand{\ncG}{\mathcal{G}}
\providecommand{\nccoll}{\operatorname{coll}}
\providecommand{\ncrng}{\operatorname{rg}}

\subsection{Parity tops over flat and few-slope gates}\label{nc:sec}

Sections~\ref{nc:sec}--\ref{nc:sec-G} study depth-two circuits with a parity gate on top of threshold gates computing $\ncIP_q$. For integer weights of polynomial size and $q=3$, a rank argument
gives exponential lower bounds (Proposition~\ref{nc:prop-rank}), so the interesting case is real weights.

Our condition is \emph{flatness}: every coordinate carries at most an $O(k^{-1/2})$ fraction of the $\ell_2$-norm of a gate's $x$-weights. For flat gates
and every $q\ge2$ we prove $N=\Omega(k^{1.5}/\log k)$ (Theorem~\ref{nc:thm-DT}). For $q=2$ this is sharp up to the
logarithm, for circuits that are correct on a swap-closed set of constant mass. For $q\ge3$ we go beyond $k^{1.5}$
in four settings:
\begin{itemize}
  \item every $x$-direction is close to a cyclic ramp $i\mapsto(ai+b)\bmod p$ whose slope $a$ lies in a fixed set
    of boundedly many slopes, or in a short dilated interval $a_0\cdot\{\pm1,\dots,\pm K\}$, and the dependence on
    $y$ is arbitrary (Theorems~\ref{nc:thm-FS} and~\ref{nc:thm-FSp});
  \item the slopes are arbitrary, the gates are threshold gates on $(x,y)$, and the $y$-weights are bounded in
    units of the ramp spacing (Theorem~\ref{nc:thm-FL});
  \item the directions are random Gaussian vectors (Theorem~\ref{nc:thm-RD});
  \item Gaussian gates are mixed with any number of star-type gates, and with a constant fraction of the
    adversarial flat gates that Theorem~\ref{nc:thm-DT} allows (Corollary~\ref{nc:cor-MIX}).
\end{itemize}
The last two settings have random first layers, as in the random-features model~\cite{nc-YS19,nc-HSSV21}. The first
two settings are deterministic. With constant closeness parameters they give $N=k^{2.5-o(1)}$.

\subsection{Model and results}\label{nc:sec-results}

\paragraph{Circuits.}
We identify $x,y\in\{0,1\}^k$ with subsets of $[k]$, and write $\bar x:=[k]\setminus x$. The \emph{level} of
$(x,y)$ is $\ip xy\bmod q=|x\cap y|\bmod q$. A \emph{gate} is a function
\[
  g(x,y)=\bigl[\ip{u_g}{x}\ge t_g(y)\bigr],
\]
with an \emph{$x$-direction} $u_g\in\R^k$ and an arbitrary \emph{threshold function}
$t_g\colon\{0,1\}^k\to\R$. A \emph{threshold gate} is the special case $t_g(y)=\theta_g-\ip{v_g}{y}$, and $v_g$
are its \emph{$y$-weights}. A $\ncMT$ circuit of size $N$ computes
\[
  C(x,y)=\bigl[L(x,y)=\alpha\bigr],\qquad L(x,y):=\sum_{g=1}^{N}g(x,y)\bmod 2,
\]
for a fixed $\alpha\in\Z_2$. A $\thrcl{MOD}_2$ gate with integer multiplicities reduces to this form, since gates
of even multiplicity can be dropped. For $i\in\bar x$ and $j\in x$ the \emph{swap} is
$x^{ij}:=(x\setminus\{j\})\cup\{i\}$. A set $\ncW$ of inputs is \emph{swap-closed} if $(x,y)\in\ncW$ implies
$(x^{ij},y)\in\ncW$ for all $i\in\bar x$ and $j\in x$. All lower bounds below need the circuit to equal
$\ncIP_q$ only on a swap-closed set of positive mass at one level, for instance on all inputs. Theorem~\ref{nc:thm-FL} and Proposition~\ref{nc:prop-rank} need more specific sets,
given in their statements. Probabilities refer
to uniform $(x,y)$ unless stated otherwise.

The flatness $\tau(u)$ of $u\neq0$ is as in Definition~\ref{tp:def-gates}(c), and $u$ is \emph{$\tau$-flat} if
$\tau(u)\le\tau$. Typical directions have $\tau(u)=O(\sqrt{\log k/k})$.

\paragraph{Ramp families.}
Let $k=p$ be prime and index coordinates by $\Z_p$. For a \emph{slope} $a\in\Z_p^{*}$ and a shift $b\in\Z_p$, the
\emph{cyclic ramp} is $R_{a,b}(i):=(ai+b)\bmod p\in\{0,\dots,p-1\}$. A direction $u$ is \emph{$L$-close to slope
$a$} if
\[
  u=\lambda\,(R_{a,b}+\eta)+\mu\one\qquad\text{for some } b\in\Z_p,\ \lambda>0,\ \mu\in\R
  \text{ and } \eta\in\R^p \text{ with } \|\eta\|_\infty\le L .
\]
We call $\lambda$ the \emph{ramp unit} of $u$. For $L\le c_0p$ with a constant $c_0<\tfrac12$, such directions are
$O(p^{-1/2})$-flat (Lemma~\ref{nc:lem-flat}). The condition $L\le c_0p$ is essential: for $L>(p-1)/2$ every
direction is $L$-close to every slope. Generic flat directions are far from all ramps.

A set of slopes $S$ has \emph{generic offsets} if the $3^{|S|}$ sums $\sum_{a\in S}\alpha_a a^{-1}$, with
$\alpha\in\{0,1,2\}^S$, are distinct modulo $p$. A single slope always has generic offsets.

\paragraph{Deterministic results beyond $k^{1.5}$.}
In the following theorems, $c_W$ is the mass of the level-one part of $\ncW$, that is,
$c_W:=\Pr[(x,y)\in\ncW,\ \ip xy\equiv1 \pmod q]$.

\begin{theorem}[Few slopes]\label{nc:thm-FS}
Fix $s\ge1$ and $c_0\in[0,\tfrac12)$. There are $c,C'>0$ and $p_0$, depending only on $s$ and $c_0$, such that the
following holds for every prime $p\ge p_0$, every $q\ge3$ and every $0\le L\le c_0p$. Let $S\subseteq\Z_p^{*}$ be a
set of $s$ slopes with generic offsets. Let $C$ be a $\ncMT$ circuit of size $N$ whose $x$-directions are $L$-close
to slopes in $S$, with arbitrary threshold functions. If $C=\ncIP_q$ on a swap-closed set $\ncW$, then
\[
  N\ \ge\ c\,\Bigl(c_W-C'\,\frac{\log p}{p}\Bigr)\,\frac{p^{2.5}}{(L+1)\log p}.
\]
\end{theorem}

\begin{theorem}[Short dilated intervals]\label{nc:thm-FSp}
Fix $c_0\in[0,\tfrac12)$. There are $c,C'>0$ and $p_0$, depending only on $c_0$, such that the following holds for
every prime $p\ge p_0$, every $q\ge3$, every $0\le L\le c_0p$, every $a_0\in\Z_p^{*}$ and every $1\le K<p/2$. Let
$C$ be a $\ncMT$ circuit of size $N$ whose $x$-directions are $L$-close to slopes in
$a_0\cdot\{\pm1,\dots,\pm K\}$, with arbitrary threshold functions. If $C=\ncIP_q$ on a swap-closed set $\ncW$, then
\[
  N\ \ge\ c\,\Bigl(c_W-C'\,\frac{\log p}{p}\Bigr)\,\frac{p^{2.5}}{(L+K^2+1)\log p}.
\]
\end{theorem}

Theorem~\ref{nc:thm-FSp} passes $k^{1.5}$ for up to $2K\approx k^{1/2-\varepsilon}$ slopes when
$L\le k^{1-\varepsilon}$. Examples are the set of all small slopes $|a|\le K$, and ladders such as $\{a,2a,4a\}$,
which do not have generic offsets.

\begin{theorem}[Row flips]\label{nc:thm-FL}
Fix $c_0\in[0,\tfrac12)$. There are $c,C'>0$ and $p_0$, depending only on $c_0$, such that the following holds for
every prime $p\ge p_0$, every $q\ge3$, every $0\le L\le c_0p$ and every $\omega\ge0$. Let $C$ be a $\ncMT$ circuit of
size $N$ whose gates are threshold gates $[\ip{u_g}{x}+\ip{v_g}{y}\ge\theta_g]$. Suppose each $u_g$ is $L$-close
to some slope $a_g\in\Z_p^{*}$, with ramp unit $\lambda_g$, and $|v_g(i)|\le\omega\lambda_g$ for all $i$. If
$C=\ncIP_q$ on a union $\ncW$ of blocks $\{x:|x|=w\}\times\{0,1\}^p$, then
\[
  N\ \ge\ c\,\Bigl(c_W-C'\,\frac{\log p}{p}\Bigr)\,\frac{p^{2.5}}{(\omega+L+1)\log p}.
\]
\end{theorem}

Theorem~\ref{nc:thm-FL} has no restriction on the slopes and passes $k^{1.5}$ for $\omega,L\le k^{1-\varepsilon}$.
Theorem~\ref{nc:thm-FS} has no restriction on the $y$-dependence. The classes of all three theorems are not vacuous:
perturbed ramps of a single slope, with $y$-weights of any size, compute every function with at most $2\cdot4^{k}$
gates (Lemma~\ref{nc:lem-PI}).

\paragraph{Random directions.}
A gate is \emph{additive} if, for every $x$ and every value of its threshold, its jump matrix
(Section~\ref{nc:sec-jump}) has the form $\alpha(i)+\beta(j)$ modulo $2$ on $\bar x\times x$. Star-type directions
$\lambda\one+\mu e_{i_0}$ are additive (Corollary~\ref{nc:cor-additive}).

\begin{theorem}[Random flat directions]\label{nc:thm-RD}
There are an absolute constant $c>0$ and a function $\varepsilon(k)\to0$ such that the following holds. Let $q\ge2$
and $N\le k^4$, and let $v_1,\dots,v_N$ be independent standard Gaussian vectors in $\R^k$. With probability at least
$1-\varepsilon(k)$ over the $v_l$, every $\ncMT$ circuit with $x$-directions $v_1,\dots,v_N$, one for each gate, and arbitrary threshold
functions that equals $\ncIP_q$ on a swap-closed set $\ncW$ satisfies
\[
  N\ \ge\ c\,\bigl(c^{0}_W-\varepsilon(k)\bigr)\,\frac{k^{2.5}}{(\ln k)^{1.5}},
\]
where $c^{0}_W:=\Pr[(x,y)\in\ncW,\ \ip xy\equiv0\pmod q]$. One may take $c=10^{-4}$ for $k\ge k_0$, where $k_0$ is astronomically large (Remark~\ref{tp:rem-thresholds}(d)).
\end{theorem}

\begin{corollary}[Mixed families]\label{nc:cor-MIX}
Let $q\ge3$, and let $c$ and $\varepsilon(k)$ be as in Theorem~\ref{nc:thm-RD}.
\begin{itemize}
  \item[(a)] Consider circuits made of any number of additive gates and $N_G\le k^4$ gates with independent standard
    Gaussian directions, one for each gate. The additive gates, and all thresholds, may depend on the Gaussian directions. With
    probability at least $1-\varepsilon(k)$ over the Gaussian directions, every such circuit that equals $\ncIP_q$ on
    a swap-closed set $\ncW$ has $N_G\ge c\,(c_W-\varepsilon(k))\,k^{2.5}/(\ln k)^{1.5}$.
  \item[(b)] Fix $C_1\ge1$. There is $c_1>0$, depending only on $C_1$, such that the following holds. Fix in advance
    $N_{\rm adv}\le c_1c_Wk^{1.5}/\ln k$ directions that are $C_1k^{-1/2}$-flat. Then the conclusion of (a), with $c$
    replaced by $c/2$, holds for circuits that contain, in addition, gates with these directions and arbitrary
    thresholds.
\end{itemize}
\end{corollary}

In (b) the adversarial directions must not depend on the Gaussian ones. Their thresholds may.

\paragraph{The benchmark $k^{1.5}$.}
The next theorem holds for every flat family and every $q\ge2$, and for general modular tops.

\begin{theorem}[Compression]\label{nc:thm-DT}
Let $m,q\ge2$, let $\mathcal A\subseteq\Z_m$ with $\mu:=\min(|\mathcal A|,m-|\mathcal A|)\ge1$, and let $\tau>0$. Let
$C=[\sum_g c_g\,g(x,y)\bmod m\in\mathcal A]$ be a circuit of $N\le k^3$ gates with $c_g\in\Z_m$, $\tau$-flat $x$-directions
and arbitrary threshold functions. If $C=\ncIP_q$ on a swap-closed set $\ncW$, then
\[
  N\log_2(1+2Nk^2)\ \ge\ \frac{c^{0}_W\bigl(k-7\log_2k-\log_2(32\mu/c^{0}_W)\bigr)}{17.6\,\tau},
\]
with $c^{0}_W$ as in Theorem~\ref{nc:thm-RD}. In particular, for fixed $c^0_W>0$, $N=\Omega(k^{1.5}/\log k)$ when
$\tau=O(k^{-1/2})$ and $\mu\le2^{k/2}$.
\end{theorem}

For $q=2$ and $\thrcl{MOD}_2$ tops, Theorem~\ref{nc:thm-DT} is sharp up to a factor $O(\log k)$ for circuits that
are correct on a swap-closed set of constant mass (Remark~\ref{nc:rem-sharp}). Flat gates also enter the covering framework of Section~\ref{tp:sec-frame}. There a circuit is replaced
by an $\F_p$-combination of its gates that vanishes on one residue class of the level, and the following theorem
applies.

\begin{theorem}[Swap closure]\label{nc:thm-SC}
Let $q\ge2$, let $p$ be prime, let $r\in\Z_q$, $1\le h\le q/2$, $\varepsilon\in(0,1)$ and $\tau>0$. Let
$F(x,y)=\sum_{l=1}^{N}c_l\,[\ip{u_l}{x}\ge t_l(y)]$ with $c_l\in\F_p$, $\tau$-flat $u_l$ and arbitrary $t_l$.
Suppose $F(x,y)=0$ whenever $\ip xy\equiv r\pmod q$. Then, for $k\ge k_0(q)$ and $(x,y)$ uniform on the level
$r+h$ or on the level $r-h$,
\[
  \Pr[F(x,y)\neq0]\ \le\ 2\varepsilon+C_{q,p}\Bigl(\frac{\tau N}{\varepsilon}+1\Bigr)\frac{\log(Nk/\varepsilon)}{k},
\]
where $C_{q,p}$ depends only on $q$ and $p$. In particular, if $\tau\le Ck^{-1/2}$ and $N=o(k^{1.5}/\log k)$, then
$F$ vanishes on all but a $o(1)$ fraction of every level.
\end{theorem}

\begin{proof}
Apply Lemma~\ref{tp:lem-swap-grid} with $G=[k]$ and with $\varepsilon/(2q)$ in place of $\varepsilon$. Lemma~\ref{tp:lem-act}(b) with $H=\emptyset$ gives $a_{[k]}\le20.5h_0\tau N$, so for uniform $(x,y)$ the lemma gives
\[
  \Pr[F\ne0]\le\frac\varepsilon q+C_{p,q}\Bigl(\frac{41qh_0\tau N}{\varepsilon}+1\Bigr)\frac{\ln(2qNk/\varepsilon)}{k}+4qe^{-k/32}.
\]
Since $Nk/\varepsilon\ge k\ge3$, we have $\ln(2qNk/\varepsilon)\le(1+\ln(2q))\ln(Nk/\varepsilon)$, and $4qe^{-k/32}\le\ln(Nk/\varepsilon)/k$ for $k\ge k_0(q)$. Hence, as $\ln\le\log$, $\Pr[F\ne0]\le\varepsilon/q+C'_{q,p}(\tau N/\varepsilon+1)\log(Nk/\varepsilon)/k$ with $C'_{q,p}:=41qh_0(1+\ln(2q))\,C_{p,q}+1$. For $k\ge k_0(q)$ each level has probability at least $1/(2q)$, so conditioning on the level $r+h$ or $r-h$ multiplies this bound by at most $2q$ (see Remark~\ref{tp:rem-sg}). So the theorem holds with $C_{q,p}:=2qC'_{q,p}$.
\end{proof}

\paragraph{The regime map.}
Table~\ref{nc:tab-map} collects the bounds for $q\ge3$. Theorem~\ref{nc:thm-DT} applies to every row with flat
directions.

\begin{table}[ht]
\centering
\footnotesize
\begin{tabular}{|l|l|l|l|}
\hline
$x$-directions & $y$-part & lower bound on $N$ & ref.\\
\hline
$\tau$-flat, $\tau\le Ck^{-1/2}$ & any & $k^{1.5}/\log k$ & Thm.~\ref{nc:thm-DT}\\
$L$-close, $O(1)$ slopes, generic offsets & any & $k^{2.5}/(L\log k)$ & Thm.~\ref{nc:thm-FS}\\
$L$-close, slopes in $a_0\cdot[-K,K]$ & any & $k^{2.5}/((L+K^2)\log k)$ & Thm.~\ref{nc:thm-FSp}\\
$L$-close, any slopes & $|v_g|\le\omega\lambda_g$ & $k^{2.5}/((\omega+L)\log k)$ & Thm.~\ref{nc:thm-FL}\\
Gaussian & any & $k^{2.5}/\log^{1.5}k$ & Thm.~\ref{nc:thm-RD}\\
additive and Gaussian & any & $N_G\ge k^{2.5}/\log^{1.5}k$ & Cor.~\ref{nc:cor-MIX}\\
i.i.d.\ power law, exponent $\alpha$ & any & $k^{\max(2,\,2.5-\alpha)}$ & Cor.~\ref{tp:cor-hc}\\
integers, $|u_g(i)|\le w_0$ & any & $2^k/(9w_0k^{1.5})$ ($q=3$) & Prop.~\ref{nc:prop-rank}\\
exact ramps, any slopes & any & impossible ($q=3$, $p\ge17$) & Prop.~\ref{nc:prop-rank}\\
\hline
\end{tabular}
\caption{Lower bounds for $\ncMT$ circuits that equal $\ncIP_q$, $q\ge3$, on a swap-closed set $\ncW$ containing a
constant fraction of one level (level $0$ for Theorems~\ref{nc:thm-DT} and~\ref{nc:thm-RD}, level $1$ for the other
rows).
Logarithmic factors are suppressed in the power-law row, and the ramp rows assume $L\le c_0p$.
Theorem~\ref{nc:thm-FL} needs $\ncW$ to be a union of blocks, and the last two rows need $\ncW$ to contain $\{x:|x|=w\}\times\{0,1\}^k$ for a suitable $w$
(Proposition~\ref{nc:prop-rank}). Theorems~\ref{ncm:thm-FS}, \ref{ncm:thm-FSp}, \ref{ncm:thm-FL} and~\ref{ncm:thm-RD} and Corollary~\ref{ncm:cor-MIX}
give the three ramp rows, and at level one the two Gaussian rows, also for $\MOD_m$ tops that accept the nonzero
residues. Theorem~\ref{ncm:thm-RDeq} gives the first Gaussian row at level one also for $\MOD_m$ tops that accept only~$0$.}\label{nc:tab-map}
\end{table}

The condition $q\ge3$ is necessary for the deterministic rows and for Corollary~\ref{nc:cor-MIX}. For $q=2$ the
swap answers at level one are additive (Theorem~\ref{nc:thm-M2}), and the $k$ gates $[x_i\ge t_i(y)]$, with
$t_i(y)=1$ if $y_i=1$ and $t_i(y)=2$ otherwise, compute $\ncIP_2$ exactly. Their directions $e_i$ are additive and
not flat. Theorem~\ref{nc:thm-RD} holds for all $q\ge2$.

\subsection{Swap matrices and the level-one identity}\label{nc:sec-jump}

\paragraph{Jump matrices.}
For a direction $u\in\R^k$ and a real number $d$, define the matrix $T^d_u$ on all ordered pairs $(i,j)\in[k]^2$ by
\begin{equation}\label{nc:eq-jump}
  T^d_u[i,j]:=\bigl[u(i)-u(j)\ge d\bigr]-\bigl[0\ge d\bigr].
\end{equation}
Its diagonal vanishes. Let $\Delta(u):=\{u(i)-u(j):i\neq j\}\cup\{0\}$. The \emph{cell} of $d$ is the set
$\chi:=\{\delta\in\Delta(u):\delta\ge d\}$, and $T^d_u[i,j]=[u(i)-u(j)\in\chi]-[0\in\chi]$ depends on $d$ only
through $\chi$. There are at most $|\Delta(u)|+1\le2k^2$ cells. Let $\ncrng(u):=\max_iu(i)-\min_iu(i)$. Then
$T^d_u\equiv0$ unless $d\in(-\ncrng(u),\ncrng(u)]$.

At an input $(x,y)$, a gate $g$ has \emph{cut} $d_g(x,y):=t_g(y)-\ip{u_g}{x}$, and it is \emph{active} if
$d_g\in(-\ncrng(u_g),\ncrng(u_g)]$. We write $a(x,y)$ for the number of active gates. The \emph{jump matrix} of $g$
at $(x,y)$ is the restriction of $T^{d_g}_{u_g}$ to $\bar x\times x$. The \emph{swap matrix} of a $\ncMT$ circuit
is
\[
  W(x,y)[i,j]:=L(x^{ij},y)-L(x,y)\pmod 2,\qquad i\in\bar x,\ j\in x .
\]

\begin{lemma}[Swap formula]\label{nc:lem-swapformula}
For $i\in\bar x$ and $j\in x$, $g(x^{ij},y)-g(x,y)=T^{d_g}_{u_g}[i,j]$. Hence $W(x,y)$ is the sum, modulo $2$, of
the jump matrices of the active gates.
\end{lemma}

\begin{proof}
We have $\ip{u_g}{x^{ij}}=\ip{u_g}{x}+u_g(i)-u_g(j)$, so $g(x^{ij},y)=[u_g(i)-u_g(j)\ge d_g]$ and
$g(x,y)=[0\ge d_g]$. Inactive gates have $T^{d_g}_{u_g}\equiv0$.
\end{proof}

\begin{lemma}[Activity]\label{nc:lem-activity}
Let $u\in\R^k\setminus\{0\}$, $s\in\R$ and $r\ge0$, and let $x$ be uniform on $\{0,1\}^k$. Then
\[
  \Pr\bigl[|\ip ux-s|\le r\bigr]\le\frac{4r}{\sqrt{2\pi}\,\|u\|_2}+1.12\,\tau(u).
\]
In particular, for every fixed $y$, a gate with a $\tau$-flat direction is active with probability at most
$4.4\tau$, and $\mathbb{E}\,a(x,y)\le4.4\tau N$ for a circuit of $N$ such gates.
\end{lemma}

\begin{proof}
The sum $\ip ux$ has variance $\sigma^2=\|u\|_2^2/4$, and
\[
  \sum_i\mathbb{E}\bigl|u(i)(x_i-\tfrac12)\bigr|^3/\sigma^3=\sum_i|u(i)|^3/\|u\|_2^3\le\tau(u).
\]
By the Berry--Esseen theorem
with constant $0.56$~\cite{nc-Shevtsova10}, the distribution functions of $\ip ux$ and of a Gaussian with the same
mean and variance differ by at most $0.56\,\tau(u)$. A closed interval of length $2r$ has Gaussian measure at most
$2r/(\sqrt{2\pi}\sigma)$, which gives the first claim. A gate is active iff
$\ip{u_g}{x}\in[t_g(y)-\ncrng(u_g),t_g(y)+\ncrng(u_g))$, and $\ncrng(u_g)\le2\|u_g\|_\infty\le2\tau\|u_g\|_2$. So the
probability is at most $(8/\sqrt{2\pi}+1.12)\tau\le4.4\tau$.
\end{proof}

Lemma~\ref{tp:lem-act} gives a version for $h$-moves without the additive error term, with the larger constant $20.5h$ in place of $4.4$.

\begin{theorem}[The level-one identity]\label{nc:thm-M2}
Let $C=[L=\alpha]$ be a $\ncMT$ circuit and $(x,y)$ an input, and suppose that $C=\ncIP_q$ at $(x,y)$ and at all
$(x^{ij},y)$ with $i\in\bar x$ and $j\in x$.
\begin{itemize}
  \item[(a)] If $q\ge3$ and $(x,y)$ has level $1$, then $W(x,y)[i,j]=(1+y_i)\,y_j$ modulo $2$ for all
    $i\in\bar x$ and $j\in x$.
  \item[(b)] If $q\ge2$ and $(x,y)$ has level $0$, then $W(x,y)[i,j]=y_i+y_j$ modulo $2$.
\end{itemize}
\end{theorem}

\begin{proof}
If $(x,y)$ has level $\ell$, the swap $x^{ij}$ has level $\ell+y_i-y_j$, and $y_i-y_j\in\{-1,0,1\}$. Since
$C=L+\alpha+1$ modulo $2$, we have $W[i,j]=C(x^{ij},y)-C(x,y)$ modulo $2$. (a) This is Lemma~\ref{tp:lem-m2}, which holds for every $x$, applied with row set $\bar x$ and column set $x$. (b) Here $C(x,y)=1$
and $C(x^{ij},y)=[y_i=y_j]$, since $q\ge2$. So $W[i,j]=[y_i\neq y_j]=y_i+y_j$ modulo $2$.
\end{proof}

Theorem~\ref{nc:thm-M2}(a) is the source of all the deterministic bounds beyond $k^{1.5}$ in Sections~\ref{nc:sec}--\ref{nc:sec-G}. Its
target $(1+y_i)y_j$ is far from additive. The level-zero target $y_i+y_j$ is additive, and for $q=2$ the level-one
target is also $y_i+y_j$.

\begin{corollary}[Additive gates drop out]\label{nc:cor-additive}
\begin{itemize}
  \item[(a)] Directions $\lambda\one+\mu e_{i_0}$ give additive gates.
  \item[(b)] Under the hypotheses of Theorem~\ref{nc:thm-M2}(a), the sum of the jump matrices of the active
    non-additive gates is congruent to $(\one+y_{\bar x})\otimes y_x$ modulo additive matrices. If $y_{\bar x}$ and
    $y_x$ are both nonconstant, this class determines $y$ up to $4$ choices.
  \item[(c)] Let $q\ge3$. Split the gates of $C$ into additive gates and $N_{\rm na}$ other gates, and let
    $a_{\rm na}(x,y)$ be the number of active gates of the second kind. If $C=\ncIP_q$ on a swap-closed set $\ncW$,
    then for every integer $a\ge1$,
    \[
      \Pr\bigl[(x,y)\in\ncW,\ \ip xy\equiv1,\ a_{\rm na}(x,y)\le a\bigr]
      \le4(1+2N_{\rm na}k^2)^a\,2^{-k}+2^{2-k/3}+\Pr\bigl[|x|\notin[k/3,2k/3]\bigr].
    \]
\end{itemize}
\end{corollary}

\begin{proof}
(a) For $u=\lambda\one+\mu e_{i_0}$, $i\in\bar x$ and $j\in x$, we have $u(i)-u(j)=\mu[i=i_0]$ if $i_0\in\bar x$,
and $u(i)-u(j)=-\mu[j=i_0]$ if $i_0\in x$. So every jump matrix depends only on $i$, or only on $j$.

(b) The first claim follows from Lemma~\ref{nc:lem-swapformula} and Theorem~\ref{nc:thm-M2}(a), since
$(1+y_i)y_j=y_j+y_iy_j$. Let $r\otimes u$ and $r'\otimes u'$ be congruent modulo additive matrices, with $r$ and $u$
nonconstant. Their second differences agree:
$(r_i+r_{i'})(u_j+u_{j'})=(r'_i+r'_{i'})(u'_j+u'_{j'})$ for all $i,i',j,j'$. Choosing $r_i\neq r_{i'}$ shows that
$u+u'$ is constant, and symmetrically $r+r'$ is constant. So $(r',u')$ is one of $4$ pairs.

(c) Fix $x$ with $|x|\in[k/3,2k/3]$. A \emph{configuration} is a set $A$ of at most $a$ gates of the second kind with
a cell for each $g\in A$. There are at most $\sum_{b\le a}\binom{N_{\rm na}}{b}(2k^2)^b\le(1+2N_{\rm na}k^2)^a$
configurations. By (b), the configuration of the active gates of the second kind determines $y$ up to $4$ choices,
unless $y_{\bar x}$ or $y_x$ is constant. At most a fraction $2^{1-|x|}+2^{1-|\bar x|}\le2^{2-k/3}$ of the $y$ are of
the latter kind.
\end{proof}

\subsection{Compression: proof of Theorem~\ref{nc:thm-DT}}\label{nc:sec-DT}

Write $S(x,y):=\sum_gc_g\,g(x,y)\bmod m$. In this subsection a gate is active if $c_g\neq0$ and its cut lies in
$(-\ncrng(u_g),\ncrng(u_g)]$, and $A(x,y)$ is the set of active gates.

\begin{lemma}\label{nc:lem-DT}
Let $m,q\ge2$, and let $C=[\sum_gc_g\,g(x,y)\bmod m\in\mathcal A]$ be any circuit of $N$ gates with arbitrary
$x$-directions and threshold functions, where $\mu=\min(|\mathcal A|,m-|\mathcal A|)$. Suppose $C=\ncIP_q$ on a
swap-closed set $\ncW$. Then for every integer $a\ge1$,
\[
  \Pr\bigl[(x,y)\in\ncW,\ \ip xy\equiv0,\ |A(x,y)|\le a\bigr]\le2(k^2\mu+1)(1+2Nk^2)^a\,2^{-k}+2^{1-k}.
\]
\end{lemma}

\begin{proof}
For a set $A$ of gates with cells $(\chi_g)_{g\in A}$, let $\Delta S[i,j]:=\sum_{g\in A}c_gT^{\chi_g}_{u_g}[i,j]$, where
$T^{\chi}_u$ denotes $T^d_u$ for any $d$ with cell $\chi$, and let $D\subseteq\Z_m$ be the set of values of $\Delta S$,
so $|D|\le k^2$. A configuration is a triple $\theta=(A,(\chi_g)_{g\in A},\Upsilon)$ with $|A|\le a$ and
$\Upsilon=\{\delta\in D:s_0+\delta\in\mathcal A\}$ for some $s_0\in\Z_m$. For fixed $(A,\chi)$, either
$\Upsilon=\emptyset$ or $s_0\in\mathcal A-D$, so $\Upsilon$ takes at most $k^2|\mathcal A|+1$ values. The same count
holds with the complement of $\mathcal A$. So there are at most $(k^2\mu+1)(1+2Nk^2)^a$ configurations.

At $(x,y)$, take $A=A(x,y)$, the cells of the cuts, and $s_0=S(x,y)$. By Lemma~\ref{nc:lem-swapformula},
$C(x^{ij},y)=[\Delta S[i,j]\in\Upsilon]$ for all $i\in\bar x$ and $j\in x$. So the configuration determines all swap
answers. Now let $(x,y)\in\ncW$ have level $0$, with $\emptyset\neq x\neq[k]$. The swap $x^{ij}$ has level
$y_i-y_j\in\{-1,0,1\}$, so $C(x^{ij},y)=[y_i=y_j]$. The complete bipartite graph between $\bar x$ and $x$ is
connected, so these answers determine $y$ up to complement. Hence, for each such $x$, at most
$2(k^2\mu+1)(1+2Nk^2)^a$ values of $y$ are counted. The inputs with $x\in\{\emptyset,[k]\}$ have probability
$2^{1-k}$.
\end{proof}

\begin{proof}[Proof of Theorem~\ref{nc:thm-DT}]
If $c^0_W<2^{3-k}$, the right-hand side is negative. Otherwise put $\Lambda:=\log_2(1+2Nk^2)$ and
$a:=\lceil17.6\,\tau N/c^0_W\rceil$. By Lemma~\ref{nc:lem-activity} and Markov's inequality,
$\Pr[|A(x,y)|>a]\le4.4\tau N/a\le c^0_W/4$. Lemma~\ref{nc:lem-DT} and $2^{1-k}\le c^0_W/4$ give
$2(k^2\mu+1)2^{a\Lambda-k}\ge c^0_W/2$, that is, $a\Lambda\ge k-\log_2(4(k^2\mu+1)/c^0_W)$. Since
$a\le17.6\tau N/c^0_W+1$ and $\Lambda\le5\log_2k+2$ for $N\le k^3$, this gives the claim.
\end{proof}

\begin{remark}[Sharpness for $q=2$]\label{nc:rem-sharp}
Let $W_0\subseteq[k]$ be a set of consecutive integers and $M:=k+2$. Consider the $2k|W_0|$ gates
$[\ip{\one+e_i}{x}\ge t+M(1-y_i)]$ and $[\ip{\one}{x}\ge t+M(1-y_i)]$, for $i\in[k]$ and $t\in W_0$. Their directions
are $(2/\sqrt k)$-flat. If $y_i=0$, both gates are $0$. If $y_i=1$, the two gates for $(i,t)$ differ exactly when
$x_i=1$ and $|x|=t-1$. So the parity of all the gates is $|x\cap y|\cdot[|x|+1\in W_0]$ modulo $2$, and the circuit
computes $\ncIP_2$ on the swap-closed set $\{|x|+1\in W_0\}$. With $|W_0|=\lceil c\sqrt k\,\rceil$ around $k/2$, this
set has level-zero mass $\Theta(c)$, and the circuit has $O(ck^{1.5})$ gates. With multiplicities $1$ and $-1$ in
$\F_q$, the same gates give the combinations of Remark~\ref{tp:rem-pq}(a): they equal
$(\ip xy\bmod q)\cdot[|x|+1\in W_0]$.
\end{remark}

\subsection{Ramp families: proofs of Theorems~\ref{nc:thm-FS} and~\ref{nc:thm-FSp}}\label{nc:sec-ramps}

Throughout, $p\ge3$ is prime, indices are taken modulo $p$, and matrices are indexed by $\Z_p\times\Z_p$. For a
direction $u$ and a cut $d$, the matrix $T^d_u$ of~\eqref{nc:eq-jump} is defined on the whole torus, with zero
diagonal. Its restriction to $\bar x\times x$ is the jump matrix. A \emph{cyclic diagonal} is a set
$\{(i,j):i-j\equiv e\}$.

\begin{lemma}[Flatness of ramp neighbourhoods]\label{nc:lem-flat}
Let $c_0\in[0,\frac12)$, and put
\[
  F(c_0):=(1+2c_0)\sqrt{3/2}\,\bigl(\tfrac12-c_0\bigr)^{-3/2}.
\]
There is $p_0(c_0)$ such that the following holds for $p\ge p_0(c_0)$. Every $u=\lambda(R_{a,b}+\eta)+\mu\one$ with $\|\eta\|_\infty\le L\le c_0p$
satisfies
\[
  \ncrng(u)\le\lambda(p-1+2L)\le2F(c_0)\,\frac{\|u-\bar u\one\|_2}{\sqrt p}
  \qquad\text{and}\qquad\tau(u)\le\frac{1+2F(c_0)}{\sqrt p},
\]
where $\bar u$ is the mean of the entries of $u$. Hence, for every fixed $y$, a gate with such a direction is active
with probability at most $4.4(1+2F(c_0))/\sqrt p$.
\end{lemma}

\begin{proof}
The entries of $R_{a,b}$ are $0,\dots,p-1$ in some order, so $\ncrng(u)\le\lambda(p-1+2L)$. Put $h:=(p-1)/2$. For
every $m\in\R$, each term of $\sum_i(R_{a,b}(i)+\eta(i)-m)^2$ is at least $(|R_{a,b}(i)-m|-L)_+^2$. The sum of these
lower bounds is a convex function of $m$, symmetric about $h$, so it is smallest at $m=h$. Hence
\[
  \|u-\bar u\one\|_2^2\ \ge\ \lambda^2\sum_{z=0}^{p-1}(|z-h|-L)_+^2\ \ge\ 2\lambda^2\int_0^h(z-L)_+^2\,dz
  =\tfrac23\lambda^2(h-L)^3 .
\]
So $\lambda(p-1+2L)/\|u-\bar u\one\|_2\le\sqrt6\,(h+L)(h-L)^{-3/2}$, which is at most $(1+o(1))F(c_0)/\sqrt p$ as
$p\to\infty$ with $L\le c_0p$. This gives the first claim. For the second, $|\bar u|\le\|u\|_2/\sqrt p$ and
$|u(i)-\bar u|\le\ncrng(u)$, so $\|u\|_\infty\le\|u\|_2/\sqrt p+\ncrng(u)$. The last claim follows from
Lemma~\ref{nc:lem-activity}.
\end{proof}

\paragraph{Operators.}
Let $\mathcal S_{(\alpha,\beta)}$ be the shift $(\mathcal S_{(\alpha,\beta)}X)[i,j]:=X[i+\alpha,j+\beta]$. Over $\F_2$
put
\[
  E_s:=I+\mathcal S_{(s,s)},\qquad D_s:=(I+\mathcal S_{(s,0)})(I+\mathcal S_{(0,s)}),\qquad s\in\Z_p^{*}.
\]
These operators commute. $D_s$ annihilates every matrix of the form $\alpha(i)+\beta(j)$, in particular the all-ones
matrix $J$. Expanding,
$D_sE_s=I+\mathcal S_{(s,0)}+\mathcal S_{(0,s)}+\mathcal S_{(2s,s)}+\mathcal S_{(s,2s)}+\mathcal S_{(2s,2s)}$, since
the two copies of $\mathcal S_{(s,s)}$ cancel. So $D_sE_sX$ has at most $6|\supp X|$ nonzero entries, and if $X$ is
supported on the cyclic diagonal $e$, then $D_sE_sX$ is supported on the diagonals $e$ and $e\pm s$.

\begin{lemma}[Sparsification]\label{nc:lem-sparse}
Let $a,s\in\Z_p^{*}$, $b\in\Z_p$ and $c\in\R$, and let $T[i,j]:=[R_{a,b}(i)-R_{a,b}(j)\ge c]-[0\ge c]$ modulo $2$.
Let $t$ be the representative of $as$ in $(-p/2,p/2)$. Then $D_sE_sT$ has at most $8t^2$ nonzero entries.
\end{lemma}

\begin{proof}
Since $D_{-s}E_{-s}=\mathcal S_{(-2s,-2s)}D_sE_s$, we may replace $s$ by $-s$ and assume $0<t<p/2$. Relabel the
coordinates by $i\mapsto s^{-1}i$. Then the step becomes $1$, and $\mathrm{pos}(i):=R_{a,b}(si)$ satisfies
$\mathrm{pos}(i+1)\equiv\mathrm{pos}(i)+t\pmod p$. Call $i$ a \emph{wrap index} if $\mathrm{pos}(i)\ge p-t$. There are
exactly $t$ wrap indices. If neither $i$ nor $j$ is a wrap index, or both are, then
$\mathrm{pos}(i+1)-\mathrm{pos}(j+1)=\mathrm{pos}(i)-\mathrm{pos}(j)$, so $(E_1T)[i,j]=0$. Hence
\[
  E_1T=\sum_{i\text{ wrap}}e_i\otimes g_i+\sum_{j\text{ wrap}}h_j\otimes e_j ,
\]
where the vectors $g_i$ and $h_j$ vanish on wrap indices. For a wrap index $i$ and a non-wrap index $j$,
\[
  (E_1T)[i,j]=[\mathrm{pos}(j)\le\mathrm{pos}(i)-c]+[\mathrm{pos}(j)\le\mathrm{pos}(i)-p-c]\pmod 2 .
\]
So $g_i$ is the indicator of $\{j:\mathrm{pos}(j)\in[\alpha,\beta)\}$ for some integers
$0\le\alpha\le\beta\le p-t$. Now $D_1(e_i\otimes g)=(e_i+e_{i-1})\otimes\Delta g$, where $(\Delta g)_j:=g_j+g_{j+1}$.
Since $\mathrm{pos}(j+1)\equiv\mathrm{pos}(j)+t$, we have $(\Delta g_i)_j\neq0$ only if $\mathrm{pos}(j)$ lies in
$[\alpha-t,\alpha)\cup[\beta-t,\beta)$ modulo $p$, that is, for at most $2t$ indices $j$. So each wrap row contributes
at most $4t$ entries, and all rows together at most $4t^2$. The columns are symmetric.
\end{proof}

For $t=\pm1$ the bound is $8$. A direct computer count of the nonzero entries of $D_sE_sT$, exhaustive for all primes $p\le19$ and over all $t$
and all cuts for $p=61$ and $p=101$, shows that the true maximum is $6t^2$ for $|t|\le(p+1)/4$, attained at bulk cuts, and that the
count is $0$ at the comparison cuts $c\in(-1,1]$.

\begin{lemma}[Decomposition]\label{nc:lem-band}
Let $u=\lambda(R_{a,b}+\eta)+\mu\one$ with $\|\eta\|_\infty\le L$, let $d\in\R$, and put $c^*:=d/\lambda+2L$. Then
$T^d_u=T_0+P+\xi_0J$ modulo $2$, where $T_0[i,j]=[R_{a,b}(i)-R_{a,b}(j)\ge c^*]-[0\ge c^*]$, $\xi_0\in\Z_2$, and
\[
  P[i,j]=[u(i)-u(j)\ge d]-[R_{a,b}(i)-R_{a,b}(j)\ge c^*]
\]
is supported on pairs with $R_{a,b}(i)-R_{a,b}(j)\in[c^*-4L,c^*)$. This support lies on at most $\lfloor4L\rfloor+1$
cyclic diagonals. On each cyclic diagonal, the restriction of $P$ is a piecewise constant function of $d$ with at
most $p+2$ breakpoints.
\end{lemma}

\begin{proof}
Write $R=R_{a,b}$. We have $u(i)-u(j)=\lambda(R(i)-R(j)+\eta(i)-\eta(j))$ with $|\eta(i)-\eta(j)|\le2L$. If
$R(i)-R(j)\ge c^*$, then $u(i)-u(j)\ge d$, and if $R(i)-R(j)<c^*-4L$, then $u(i)-u(j)<d$. This gives the support of
$P$, with $\xi_0:=[0\ge c^*]-[0\ge d]$. The integer $R(i)-R(j)$ takes at most $\lfloor4L\rfloor+1$ values on the
support, and $R(i)-R(j)=\delta'$ forces $i-j\equiv a^{-1}\delta'$. On the diagonal $i-j\equiv e$, the first term of $P$
changes only at the $p$ values $d=u(i)-u(j)$, and the second only where $c^*$ crosses one of the two values of
$R(i)-R(j)$, namely $(ae\bmod p)$ and $(ae\bmod p)-p$.
\end{proof}

\begin{lemma}[The target is dense]\label{nc:lem-target}
Let $\Gamma\subseteq\Z_p^{*}$ be a set of $\sigma\ge1$ steps such that the $3^\sigma$ offsets
$O:=\{\sum_{s\in\Gamma}\alpha_ss:\alpha\in\{0,1,2\}^\Gamma\}$ are distinct, and put $\Phi:=\prod_{s\in\Gamma}D_sE_s$.
Let $y\in\F_2^{\Z_p}$ and $M[i,j]:=(1+y_i)y_j$. Then
\[
  (\Phi M)[i,j]=(y^{(i)})^{\top}G_1^{\otimes\sigma}\,y^{(j)},\qquad
  G_1=\begin{pmatrix}1&1&0\\1&0&1\\0&1&1\end{pmatrix},
\]
where $y^{(i)}:=(y_{i+\alpha\cdot s})_{\alpha\in\{0,1,2\}^\Gamma}$ and $\alpha\cdot s:=\sum_{s\in\Gamma}\alpha_ss$. If
$(i+O)\cap(j+O)=\emptyset$ and $y$ is uniform, then $\Pr[(\Phi M)[i,j]=1]=\frac12(1-2^{-2^\sigma})$.
\end{lemma}

\begin{proof}
The operators $D_s$ annihilate the additive part $y_j$ of $M$, so $\Phi M=\Phi(y\otimes y)$. Next,
\[
  \prod_sD_s(y\otimes y)=w\otimes w,\quad w_i:=\sum_{\epsilon\in\{0,1\}^\Gamma}y_{i+\epsilon\cdot s},\qquad
  \prod_sE_s(w\otimes w)[i,j]=\sum_{\epsilon\in\{0,1\}^\Gamma}w_{i+\epsilon\cdot s}w_{j+\epsilon\cdot s}.
\]
This is the bilinear form $(y^{(i)})^\top B^\top By^{(j)}$ with $B[\epsilon,\gamma]:=[\epsilon\le\gamma\le\epsilon+\one]$
coordinatewise. Per coordinate, the number of $\epsilon\in\{0,1\}$ with
$\max(\gamma,\gamma')-1\le\epsilon\le\min(\gamma,\gamma')$ is the entry of $G_1$ modulo $2$, so
$B^\top B=G_1^{\otimes\sigma}$ over $\F_2$. The matrix $G_1$ has rank $2$, so $G_1^{\otimes\sigma}$ has rank $2^\sigma$.
For independent uniform vectors $z,z'$ and a matrix $G$ of rank $\rho$ over $\F_2$,
$\Pr[z^\top Gz'=1]=\frac12(1-2^{-\rho})$.
\end{proof}

\begin{proposition}[Counting on diagonals]\label{nc:prop-diag}
Let $q\ge3$, let $\Gamma$, $O$ and $\Phi$ be as in Lemma~\ref{nc:lem-target}, and let $C$ be a $\ncMT$ circuit
of size $N$ on $\Z_p$ with arbitrary threshold functions, whose $x$-directions are $L$-close to cyclic ramps. Let
$K_1,K_2\ge1$ be such that $\Phi T_0$ has at most $K_1$ nonzero entries and $\Phi P$ lies on at most $K_2$ cyclic
diagonals, for every gate and every cut, where $T_0$ and $P$ are as in Lemma~\ref{nc:lem-band}. Put
\[
  \kappa_\sigma:=-\log_2\tfrac12\bigl(1+2^{-2^\sigma}\bigr),\qquad c_\sigma:=4^{-|O|}/(4|O|^2).
\]
Suppose $C=\ncIP_q$ on a swap-closed set $\ncW$. Then for every $\zeta\in(0,1)$, except on a set of inputs of probability at most
$\zeta+8|O|^22^{|O|}/p$, every level-one input $(x,y)\in\ncW$ satisfies
\[
  a(x,y)\bigl(K_2\log_2(N(3^\sigma(p+2)+1))+K_1\log_2(2p)\bigr)\ \ge\ \kappa_\sigma c_\sigma p^2-\frac{3p\log_2(2p)}{\zeta}.
\]
\end{proposition}

\begin{proof}
Call $(i,j)$ \emph{complete} for $x$ if $i+O\subseteq\bar x$ and $j+O\subseteq x$. The entry
$(\Phi X)[i,j]$ depends only on the entries of $X$ in $(i+O)\times(j+O)$. Let $(x,y)\in\ncW$ have level $1$. By
Theorem~\ref{nc:thm-M2}(a) and Lemma~\ref{nc:lem-swapformula}, the matrix $\widetilde W:=\sum_{g\text{ active}}T^{d_g}_{u_g}$ on the
torus agrees with $M[i,j]=(1+y_i)y_j$ on $\bar x\times x$. Hence $\Phi\widetilde W=\Phi M$ at every complete position.

For a cyclic diagonal $\delta$, let $I_\delta(x)$ be a maximal set of complete positions
on $\delta$ whose stencils $(i+O)\cup(j+O)$ are pairwise disjoint, and put $m_\delta:=|I_\delta|$. Two complete
positions $(i,i-\delta)$ and $(i',i'-\delta)$ have intersecting stencils only if $i'-i\in O-O$, because
$i+O\subseteq\bar x$ and $i'-\delta+O\subseteq x$. So $m_\delta\ge n_\delta/|O|^2$, where $n_\delta$ is the number of
complete positions on $\delta$. By Lemma~\ref{nc:lem-target}, for fixed $x$ the values of $\Phi M$ on $I_\delta$ are
independent, each equal to $1$ with probability $\frac12(1-2^{-2^\sigma})$. So every pattern on $I_\delta$ has
probability at most $2^{-\kappa_\sigma m_\delta}$.

Next, most $x$ have many independent positions. Let $N_R$ be the number of $i$ with $i+O\subseteq\bar x$, and $N_C$ the
number of $j$ with $j+O\subseteq x$. Then $\sum_\delta n_\delta=N_RN_C$. Each of $N_R,N_C$ is a sum of $p$ indicators of
mean $2^{-|O|}$, and each indicator depends on at most $|O|^2$ others, so the variance is at most $p|O|^22^{-|O|}$. By
Chebyshev's inequality both are at least $p2^{-|O|}/2$, except for a fraction $8|O|^22^{|O|}/p$ of the $x$. Then $\sum_\delta m_\delta\ge c_\sigma p^2$.

Write every active gate as $T_0+P+\xi_0J$ (Lemma~\ref{nc:lem-band}). Since $\Phi J=0$,
\[
  (\Phi\widetilde W)|_\delta=\Bigl(\sum_{g\text{ active}}\Phi T_{0,g}\Bigr)\Big|_\delta+\sum_{g\in A_\delta}(\Phi P_g)|_\delta ,
\]
where $A_\delta$ is the set of active gates with $(\Phi P_g)|_\delta\neq0$. The first term is a vector on $\delta$ with at
most $K_\delta$ nonzero entries, where $\sum_\delta K_\delta\le K_1a(x,y)$. The restriction $(\Phi P_g)|_\delta$ depends
on $P_g$ on at most $3^\sigma$ diagonals, so by Lemma~\ref{nc:lem-band} it takes at most $3^\sigma(p+2)+1$ values as
$d_g$ varies, and this set of values does not depend on $x$ or $y$. Moreover $\sum_\delta|A_\delta|\le K_2a(x,y)$. Put
$B_\delta:=|A_\delta|\log_2(N(3^\sigma(p+2)+1))+K_\delta\log_2(2p)$. The possible restrictions of $\Phi\widetilde W$ to $\delta$
with given $|A_\delta|$ and $K_\delta$ number at most $2^{B_\delta}$, since $\sum_{j\le K_\delta}\binom pj\le(2p)^{K_\delta}$.

Finally, we take a union bound on each diagonal. Fix $x$, $\delta$ and an integer $t\ge0$. If $(x,y)\in\ncW$ has level $1$ and
$B_\delta\le\kappa_\sigma m_\delta-t$, then the pattern of $\Phi M$ on $I_\delta$ lies in a set of at most
$(p+1)^22^{\kappa_\sigma m_\delta-t}$ patterns that depends only on $x$, $\delta$ and $t$. The factor $(p+1)^2$ counts
the possible pairs $(|A_\delta|,K_\delta)$, both of which are at most $p$. So this event has probability at most
$(p+1)^22^{-t}$ over $y$. Hence
\[
  \mathbb{E}_y\bigl[(\kappa_\sigma m_\delta-B_\delta)_+\,;\,(x,y)\in\ncW,\ \text{level }1\bigr]
  \le\sum_{t\ge0}\min\bigl(1,(p+1)^22^{-t}\bigr)\le3\log_2(2p).
\]
Summing over the $p$ diagonals and applying Markov's inequality, except on a set of probability $\zeta$ every
level-one input of $\ncW$ has $\sum_\delta B_\delta\ge\kappa_\sigma\sum_\delta m_\delta-3p\log_2(2p)/\zeta$. Inserting
$\sum_\delta|A_\delta|\le K_2a$, $\sum_\delta K_\delta\le K_1a$ and $\sum_\delta m_\delta\ge c_\sigma p^2$ gives the claim.
\end{proof}

\begin{proof}[Proof of Theorems~\ref{nc:thm-FS} and~\ref{nc:thm-FSp}]
For Theorem~\ref{nc:thm-FS}, take $\Gamma:=\{a^{-1}:a\in S\}$, so $\sigma=s$ and the offsets are distinct by
hypothesis. For a gate of slope $a\in S$, the factor $D_{a^{-1}}E_{a^{-1}}$ maps $T_0$ to at most $8$ nonzero entries by
Lemma~\ref{nc:lem-sparse} with $t=1$, and each of the other $s-1$ factors multiplies the support by at most $6$. So
$K_1=8\cdot6^{s-1}$. Each factor moves a diagonal by $0$ or $\pm s$, so $K_2=3^s(\lfloor4L\rfloor+1)$.

For Theorem~\ref{nc:thm-FSp}, take $\Gamma:=\{a_0^{-1}\}$, so $\sigma=1$ and $O=\{0,a_0^{-1},2a_0^{-1}\}$ has three
elements. A gate of slope $a=a_0t$ with $1\le|t|\le K$ has $aa_0^{-1}=t$, so Lemma~\ref{nc:lem-sparse} gives
$K_1=8K^2$. Also $K_2=3(\lfloor4L\rfloor+1)$.

In both cases we may assume $N\le p^3$. Then the bracket in Proposition~\ref{nc:prop-diag} is at most
$C''(L+K_1+1)\log p$, with $C''$ depending only on $\sigma$. Take $\zeta:=c_W/2$, and assume $c_W\ge C'\log p/p$ with
$C'$ large enough that $3p\log_2(2p)/\zeta\le\kappa_\sigma c_\sigma p^2/2$. Proposition~\ref{nc:prop-diag} gives a
set of level-one inputs of probability at least $c_W/2-8|O|^22^{|O|}/p$ on which
$a(x,y)\ge A_0:=\kappa_\sigma c_\sigma p^2/(2C''(L+K_1+1)\log p)$. By Lemma~\ref{nc:lem-flat} and Markov's inequality,
$\Pr[a\ge A_0]\le4.4(1+2F(c_0))N/(\sqrt pA_0)$. Rearranging gives the theorems, with $K_1=O_s(1)$ in the first case
and $K_1=8K^2$ in the second.
\end{proof}

\begin{remark}\label{nc:rem-FSpp}
The same proof applies to slope sets contained in a union of $r$ dilated intervals
$a_\ell\cdot\{\pm1,\dots,\pm K\}$, $1\le\ell\le r$, with $1\le K<p/2$, provided the set $\{a_1,\dots,a_r\}$ has generic
offsets, that is, the $3^r$ sums $\sum_\ell\alpha_\ell a_\ell^{-1}$ with $\alpha\in\{0,1,2\}^r$ are distinct modulo
$p$. Take $\Gamma=\{a_1^{-1},\dots,a_r^{-1}\}$, $K_1=8K^2\cdot6^{r-1}$ and $K_2=3^r(\lfloor4L\rfloor+1)$. For fixed $r$
this gives the bound of Theorem~\ref{nc:thm-FSp}, with constants $c,C'$ depending on $r$ and $c_0$, and
$c=2^{-O(3^r)}$.
\end{remark}

\subsection{Row flips: proof of Theorem~\ref{nc:thm-FL}}\label{nc:sec-FL}

\begin{lemma}[Row flip]\label{nc:lem-RF}
Let $q\ge3$, let $(x,y)$ have level $1$, and let $i\in\bar x$. Suppose $C=\ncIP_q$ at $(x,y)$, at $(x,y\oplus e_i)$
and at all their swaps. Then $L(x,y\oplus e_i)=L(x,y)$, and $W(x,y\oplus e_i)-W(x,y)=e_i\otimes y_x$ on
$\bar x\times x$.
\end{lemma}

\begin{proof}
Since $i\notin x$, the input $(x,y\oplus e_i)$ also has level $1$. Both inputs are rejected, so
$L(x,y\oplus e_i)=L(x,y)=\alpha+1$. By Theorem~\ref{nc:thm-M2}(a) at both inputs, the two swap matrices differ at
$(i',j)$ by $[i'=i]\,y_j$.
\end{proof}

\begin{proof}[Proof of Theorem~\ref{nc:thm-FL}]
For a gate $g$ write $d_g:=\theta_g-\ip{v_g}{y}-\ip{u_g}{x}$, $\iota_g(i',j):=u_g(i')-u_g(j)$ and
$\nu_g(i):=v_g(i)(1-2y_i)$. Flipping $y_i$ changes $d_g$ to $d_g-\nu_g(i)$.

We first derive a flip identity. Let $(x,y)\in\ncW$ have level $1$, and let $i\in\bar x$. Since $\ncW$ is a union of blocks,
$(x,y\oplus e_i)\in\ncW$. By Lemmas~\ref{nc:lem-swapformula} and~\ref{nc:lem-RF}, the terms $[0\ge d_g]$ contribute
$L(x,y\oplus e_i)-L(x,y)=0$, and therefore
\[
  \sum_g\Delta_g^{(i)}=e_i\otimes y_x\ \text{ on }\bar x\times x,\qquad
  \Delta_g^{(i)}[i',j]:=\bigl[\iota_g(i',j)\ge d_g-\nu_g(i)\bigr]-\bigl[\iota_g(i',j)\ge d_g\bigr].
\]

If $\Delta^{(i)}_g[i',j]\neq0$, then $\iota_g(i',j)$ lies between $d_g-\nu_g(i)$ and $d_g$. Write
$u_g=\lambda_g(R+\eta_g)+\mu_g\one$ with $R=R_{a_g,b_g}$. Since $|\nu_g(i)|\le\omega\lambda_g$ and
$|\eta_g(i')-\eta_g(j)|\le2L$, the integer $R(i')-R(j)$ lies in $[d_g/\lambda_g-\omega-2L,\,d_g/\lambda_g+\omega+2L]$.
This interval contains at most $K_\omega:=\lfloor2\omega+4L\rfloor+1$ integers, and each value of $R(i')-R(j)$ forces
$i'-j\equiv a_g^{-1}(R(i')-R(j))$. So for every flip $i$, the matrices $\Delta^{(i)}_g$ are supported on the same
at most $K_\omega$ cyclic diagonals, which depend only on $d_g$.

For $e\in\Z_p$ let $P_e:=\{i\in\bar x:i-e\in x\}$ and $m_e:=|P_e|$, so
$\sum_em_e=|\bar x|\,|x|$. Let $A_e$ be the set of gates $g$ with $\Delta^{(i)}_g[i,i-e]\neq0$ for some $i\in P_e$.
Reading the flip identity at $(i,i-e)$ gives
\[
  y_{i-e}=\sum_{g\in A_e}\Delta^{(i)}_g[i,i-e]\pmod 2\qquad\text{for all }i\in P_e .
\]
Fix $x$ and $y_{\bar x}$. Then every $\nu_g(i)$ with $i\in\bar x$ is fixed. For one gate, the vector
$(\Delta^{(i)}_g[i,i-e])_{i\in P_e}$ is a piecewise constant function of $d_g$ with at most $2m_e$ breakpoints, namely
the numbers $\iota_g(i,i-e)$ and $\iota_g(i,i-e)+\nu_g(i)$. So the vectors $(y_{i-e})_{i\in P_e}$ that can arise with
$|A_e|=b_e$ form a set of size at most $(N(2p+1))^{b_e}$, which depends only on $x$ and $y_{\bar x}$. The coordinates
$i-e$, $i\in P_e$, are distinct elements of $x$, so $(y_{i-e})_{i\in P_e}$ is uniform given $x$ and $y_{\bar x}$. As in
the proof of Proposition~\ref{nc:prop-diag},
\[
  \Pr\bigl[(x,y)\in\ncW,\ \text{level }1,\ |A_e|\log_2(N(2p+1))\le m_e-t\bigr]\le(p+1)2^{-t}
\]
for every integer $t\ge0$. Summing over $e$ and applying Markov's inequality, except on a set of probability $\zeta$
every level-one input of $\ncW$ satisfies $\log_2(N(2p+1))\sum_e|A_e|\ge|\bar x||x|-3p\log_2(2p)/\zeta$.

A gate lies in some $A_e$ only if some $\iota_g(i,i-e)$ lies between $d_g-\nu_g(i)$ and $d_g$, which
forces $|d_g|\le\lambda_g(p-1+2L+\omega)$. Let $a_t(x,y)$ be the number of such gates. Each of them lies in at most
$\min(K_\omega,p-1)$ sets $A_e$, since $P_0=\emptyset$. So $\sum_e|A_e|\le\min(K_\omega,p-1)\,a_t$. For fixed $y$,
Lemmas~\ref{nc:lem-activity} and~\ref{nc:lem-flat} give
\[
  \Pr_x\bigl[|d_g|\le\lambda_g(p-1+2L+\omega)\bigr]\le\Bigl(1+\frac{\omega}{p-1}\Bigr)\frac{8F(c_0)}{\sqrt{2\pi p}}
  +\frac{1.12(1+2F(c_0))}{\sqrt p},
\]
which is at most $4.4(1+2F(c_0))(1+\omega/(p-1))/\sqrt p$.

With probability $1-e^{-\Omega(p)}$ we have $|x|\in[p/3,2p/3]$, and then $|\bar x||x|\ge2p^2/9$.
Take $\zeta:=c_W/2$ and assume $c_W\ge C'\log p/p$. Then on a set of level-one inputs of probability at least
$c_W/2-e^{-\Omega(p)}$ we have $a_t\ge A_0:=p^2/(9\min(K_\omega,p-1)\log_2(N(2p+1)))$. Markov's inequality gives
$c_W/2-e^{-\Omega(p)}\le4.4(1+2F(c_0))(1+\omega/(p-1))N/(\sqrt pA_0)$. Finally,
$(1+\omega/(p-1))\min(K_\omega,p-1)\le8(\omega+L+1)$: for $\omega\le p-1$ it is at most $2K_\omega$, and for
$\omega>p-1$ it is at most $p-1+\omega$. With $N\le p^3$ this gives the theorem.
\end{proof}

The proof uses two facts beyond Theorem~\ref{nc:thm-M2}. In the threshold-gate model, the cut shift $\nu_g(i)$ of a
flip is fixed by $(x,y_{\bar x})$. And each gate reaches at most $\min(K_\omega,p-1)$ diagonals, while each diagonal
needs $m_e$ fresh bits of $y$.

\providecommand{\thrcl}[1]{\mathsf{#1}}
\providecommand{\ncIP}{\mathrm{IP}}
\providecommand{\ncW}{\mathcal{W}}
\providecommand{\ncMTm}{\thrcl{MOD}_m\circ\thrcl{THR}}

\subsection{Every modulus}\label{ncm:sec}

Theorems~\ref{nc:thm-FS}, \ref{nc:thm-FSp} and~\ref{nc:thm-FL} extend from $\thrcl{MOD}_2$ tops to $\thrcl{MOD}_m$
tops for every $m\ge2$, composite moduli included, under one of the two conventions of Theorem~M. So do
Theorem~\ref{nc:thm-RD} and Corollary~\ref{nc:cor-MIX}(a), for $q\ge3$ and at level one. For the other convention
we show that the single-input method of Theorems~\ref{nc:thm-FS} and~\ref{nc:thm-FSp} cannot work. For random
directions without additive gates, the bound holds under this convention as well (Theorem~\ref{ncm:thm-RDeq}).

\paragraph{Conventions.}
A $\ncMTm$ circuit has gates $g(x,y)=[\ip{u_g}{x}\ge t_g(y)]$, multiplicities $c_g\in\Z_m$, and
$\Xi(x,y):=\sum_gc_g\,g(x,y)\bmod m$. Gates with $c_g\equiv0$ do not affect $\Xi$, and we drop them. Under convention
$(\not\equiv)$ the circuit computes $\ncIP_q$ as $[\Xi\not\equiv0\pmod m]$,
equivalently $\neg\ncIP_q$ as $[\Xi\equiv0]$. Under convention $(\equiv)$ it computes $\ncIP_q$ as $[\Xi\equiv0]$. For
$m=2$ the two conventions coincide. A gate is \emph{additive over $\Z_m$} if, for every $x$ and every value of its
threshold, its jump matrix on $\bar x\times x$ has the form $\alpha(i)+\beta(j)$ over $\Z_m$. The proof of
Corollary~\ref{nc:cor-additive}(a) shows that star-type directions $\lambda\one+\mu e_{i_0}$, including the
directions $e_i$ of the gates $[x_i\ge t_i(y)]$, are additive over $\Z$, hence over every $\Z_m$.

\begin{theorem}[Few slopes, every modulus]\label{ncm:thm-FS}
Fix $s\ge1$ and $c_0\in[0,\tfrac12)$. There are $c,C'>0$ and $p_0$, depending only on $s$ and $c_0$, such that the
following holds for every prime $p\ge p_0$, every $m\ge2$, every $q\ge3$ and every $0\le L\le c_0p$. Let
$S\subseteq\Z_p^{*}$ be a set of $s$ slopes with generic offsets. Consider a $\ncMTm$ circuit with arbitrary threshold
functions that computes $\ncIP_q$ under convention $(\not\equiv)$ on a swap-closed set $\ncW$. Suppose its gates are
any number of gates that are additive over $\Z_m$, together with $N$ gates whose $x$-directions are $L$-close to slopes
in $S$. Then
\[
  N\ \ge\ c\,\Bigl(c_W-C'\,\frac{\log p}{p}\Bigr)\,\frac{p^{2.5}}{(L+1)\log p}.
\]
\end{theorem}

\begin{theorem}[Short dilated intervals, every modulus]\label{ncm:thm-FSp}
Fix $c_0\in[0,\tfrac12)$. There are $c,C'>0$ and $p_0$, depending only on $c_0$, such that the following holds for every
prime $p\ge p_0$, every $m\ge2$, every $q\ge3$, every $0\le L\le c_0p$, every $a_0\in\Z_p^{*}$ and every $1\le K<p/2$.
Consider a $\ncMTm$ circuit with arbitrary threshold functions that computes $\ncIP_q$ under convention $(\not\equiv)$
on a swap-closed set $\ncW$. Suppose its gates are any number of gates that are additive over $\Z_m$, together with $N$
gates whose $x$-directions are $L$-close to slopes in $a_0\cdot\{\pm1,\dots,\pm K\}$. Then
\[
  N\ \ge\ c\,\Bigl(c_W-C'\,\frac{\log p}{p}\Bigr)\,\frac{p^{2.5}}{(L+K^2+1)\log p}.
\]
\end{theorem}

\begin{theorem}[Row flips, every modulus]\label{ncm:thm-FL}
Fix $c_0\in[0,\tfrac12)$. There are $c,C'>0$ and $p_0$, depending only on $c_0$, such that the following holds for every
prime $p\ge p_0$, every $m\ge2$, every $q\ge3$, every $0\le L\le c_0p$ and every $\omega\ge0$. Consider a $\ncMTm$ circuit
of size $N$ that computes $\ncIP_q$ under convention $(\not\equiv)$ on a union $\ncW$ of blocks
$\{x:|x|=w\}\times\{0,1\}^p$. Suppose its gates are threshold gates $[\ip{u_g}{x}+\ip{v_g}{y}\ge\theta_g]$, where each
$u_g$ is $L$-close to some slope $a_g\in\Z_p^{*}$ with ramp unit $\lambda_g$, and $|v_g(i)|\le\omega\lambda_g$ for all
$i$. Then
\[
  N\ \ge\ c\,\Bigl(c_W-C'\,\frac{\log p}{p}\Bigr)\,\frac{p^{2.5}}{(\omega+L+1)\log p}.
\]
\end{theorem}

Remark~\ref{nc:rem-FSpp} applies to Theorem~\ref{ncm:thm-FSp} in the same way. The implied thresholds on $p$ are of
the size discussed in Remark~\ref{tp:rem-thresholds}. In Theorems~\ref{ncm:thm-FS} and~\ref{ncm:thm-FSp} the additive
gates are free, also for $m=2$. For instance, adding
the gates $[x_i\ge t_i(y)]$ does not help a few-slope ramp circuit compute $\ncIP_q$, $q\ge3$. In
Theorem~\ref{ncm:thm-FL} additive gates are not free.

\begin{proposition}[Convention $(\equiv)$]\label{ncm:prop-B}
Let $m\ge3$ and $q\ge2$. Let $(x,y)$ be an input, and let $s_0\in\Z_m$ satisfy $[s_0\equiv0]=\ncIP_q(x,y)$. Then there
is a matrix $A[i,j]=\alpha(y_i)+\beta(y_j)$ on $\bar x\times x$ such that $W:=A-s_0J$ satisfies
\[
  s_0+W[i,j]\equiv0\pmod m\iff\ncIP_q(x^{ij},y)=1\qquad\text{for all }i\in\bar x,\ j\in x .
\]
\end{proposition}

So under convention $(\equiv)$ with $m\ge3$, the swap answers at a single input are always consistent with a swap
matrix that is additive. By Lemma~\ref{ncm:lem-add} below, the swap answers at one input are then consistent with
$\Phi W=0$ at every complete position. Hence no argument can succeed that infers, solely from the class of $W$ modulo
additive matrices at one input, that a non-additive gate is active there. The proofs of Theorems~\ref{nc:thm-FS} and~\ref{nc:thm-FSp} are of this kind. The barrier does
not cover two-input arguments such as Theorem~\ref{nc:thm-FL}; under $(\equiv)$ its row identity holds only in one
direction (see the proof of Theorem~\ref{ncm:thm-FL}). Theorem~\ref{nc:thm-DT} holds under both conventions. For
$m=2$ there is no such obstruction, by Theorem~\ref{nc:thm-M2}(a). When $q\mid m$, convention $(\equiv)$ is indeed
easier: the $k$ additive gates $[x_i\ge t_i(y)]$ with multiplicity $m/q$ give $\Xi=(m/q)\ip xy$, so $[\Xi\equiv0]$ is
$\ncIP_q$.

\paragraph{The level-one support identity.}
The proofs replace Theorem~\ref{nc:thm-M2}(a) and Lemma~\ref{nc:lem-RF} by the following statements, in which only
the support of the swap matrix is known.

\begin{lemma}\label{ncm:lem-supp}
Let $q\ge3$, and let $C$ compute $\ncIP_q$ under convention $(\not\equiv)$ at a level-one input $(x,y)$ and at all its
swaps. Then $\Xi(x,y)=0$, and $W[i,j]:=\Xi(x^{ij},y)-\Xi(x,y)$ satisfies, for $i\in\bar x$ and $j\in x$,
\[
  W[i,j]\not\equiv0\iff y_i=0\text{ and }y_j=1 .
\]
If moreover $C$ computes $\ncIP_q$ at $(x,y')$, $y':=y\oplus e_i$ with $i\in\bar x$, and at all its swaps, then
$\Xi(x,y')=0$ and $\Xi(x^{ij},y')-\Xi(x^{ij},y)\not\equiv0\iff y_j=1$, for every $j\in x$.
\end{lemma}

\begin{proof}
$\ncIP_q(x,y)=0$, so $\Xi(x,y)=0$. The swap $x^{ij}$ has level $1+y_i-y_j\in\{0,1,2\}$, which is $0$ modulo $q$ iff
$y_i=0$ and $y_j=1$. For the second claim, $(x,y')$ also has level $1$, since $i\notin x$. If $y_j=1$, the swaps
$(x^{ij},y)$ and $(x^{ij},y')$ have levels $y_i$ and $1-y_i$, so exactly one of them has level $0$. If $y_j=0$, they
have levels $1+y_i$ and $2-y_i$, both in $\{1,2\}$, so $\Xi\equiv0$ at both.
\end{proof}

\paragraph{Signed operators.}
Over $\Z$ put $E_s:=I-\mathcal S_{(s,s)}$ and $D_s:=(I-\mathcal S_{(s,0)})(I-\mathcal S_{(0,s)})$. Then
$D_sE_s=I-\mathcal S_{(s,0)}-\mathcal S_{(0,s)}+\mathcal S_{(2s,s)}+\mathcal S_{(s,2s)}-\mathcal S_{(2s,2s)}$, and $D_s$
annihilates every matrix $\alpha(i)+\beta(j)$ over $\Z$. For a step set $\Gamma$ of $\sigma\ge1$ steps with distinct offsets $O$, the
product $\Phi:=\prod_{s\in\Gamma}D_sE_s$ is a sum of $6^\sigma$ distinct shifts $\mathcal S_{(o,o')}$, $(o,o')\in O\times
O$, with coefficients $\pm1$. Let $U_\Phi$ be the set of these pairs. Lemmas~\ref{nc:lem-sparse} and~\ref{nc:lem-band}
hold over $\Z$ with the same proofs. In the first, $D_{-s}E_{-s}=-\mathcal S_{(-2s,-2s)}D_sE_s$, and the arms on wrap
rows and columns are plus or minus indicators of intervals. In the second, $\xi_0\in\{-1,0,1\}$ and $P\ge0$. Supports
modulo $m$ are contained in supports over $\Z$, so the bounds hold modulo every $m$.

\begin{lemma}\label{ncm:lem-add}
If a matrix $X$ agrees on $\bar x\times x$ with a matrix $\alpha(i)+\beta(j)$ over $\Z_m$, then $(\Phi X)[i,j]=0$ at
every complete position $(i,j)$.
\end{lemma}

\begin{proof}
At a complete position, $(\Phi X)[i,j]$ reads only entries in $(i+O)\times(j+O)\subseteq\bar x\times x$, where $X$
agrees with an additive matrix. The operator $\Phi$ annihilates additive matrices.
\end{proof}

\begin{lemma}\label{ncm:lem-target}
Let $W$ be nonzero exactly on $\Pi:=(\one-y_{\bar x})\otimes y_x$ within $\bar x\times x$, and let $(i,j)$ be complete.
Let $\mathsf N_{ij}$ be the event that no pair $(o,o')\in U_\Phi$ has $(i+o,j+o')\in\Pi$, and $\mathsf O_{ij}$ the event
that exactly one pair has.
\begin{itemize}
  \item[(a)] On $\mathsf N_{ij}$, $(\Phi W)[i,j]=0$. On $\mathsf O_{ij}$, $(\Phi W)[i,j]\neq0$.
  \item[(b)] For fixed $x$ and uniform $y$, $c'_\sigma:=\min(\Pr[\mathsf N_{ij}],\Pr[\mathsf O_{ij}])$ depends only on
    $\Phi$ and satisfies $c'_\sigma\ge4^{-3^\sigma}$. For $\sigma=1$, $c'_1=9/32$. Events at complete positions with
    disjoint stencils $(i+O)\cup(j+O)$ are independent.
\end{itemize}
\end{lemma}

\begin{proof}
(a) The coefficients of $\Phi$ are $\pm1$ and its shifts are distinct, so $(\Phi W)[i,j]$ is $0$ on $\mathsf N_{ij}$
and equals $\pm W[i+o,j+o']\neq0$ on $\mathsf O_{ij}$. (b) $\mathsf N_{ij}$ contains the event $y_{i+o}=1$ for all
$o\in O$. For $\mathsf O_{ij}$, fix $(o^*,o'^*)\in U_\Phi$ and require $y_{i+o^*}=0$, $y_{i+o}=1$ for $o\neq o^*$,
$y_{j+o'^*}=1$, and $y_{j+o'}=0$ for the other $o'$ with $(o^*,o')\in U_\Phi$. Then $(o^*,o'^*)$ is the only pair in
$\Pi$. These conditions fix at most $2|O|$ distinct bits, since the rows lie in $\bar x$ and the columns in $x$. The
value $9/32$ for $\sigma=1$ is an exact computation over the $2^6$ relevant bits. The events depend only on $y$ on the
stencil.
\end{proof}

\begin{proof}[Proof of Theorems~\ref{ncm:thm-FS} and~\ref{ncm:thm-FSp}]
Four changes suffice in the proofs of Proposition~\ref{nc:prop-diag}, Theorem~\ref{nc:thm-FS} and
Theorem~\ref{nc:thm-FSp}. The ramp gates play the role of all gates there, and $a(x,y)$ counts active ramp gates.

\emph{Target.} Lemma~\ref{ncm:lem-supp} replaces Theorem~\ref{nc:thm-M2}(a). At a level-one input of $\ncW$, the swap
matrix is nonzero exactly on $\Pi$. By Lemma~\ref{ncm:lem-add}, at complete positions $\Phi W$ equals the sum of
$c_g\Phi T^{d_g}_{u_g}$ over the active ramp gates.

\emph{Encoding.} Write each active ramp gate as $T_0+P+\xi_0J$. Let $A'_\delta$ and $A_\delta$ be the sets of active
ramp gates whose coarse part $\Phi T_0$, respectively band part $\Phi P$, is nonzero somewhere on $I_\delta$. The coarse
part of a gate is determined by the gate and the integer class of $c^*$, of which there are at most $2p+3$. So the
restrictions of $\Phi W$ to $I_\delta$ with $|A'_\delta|=\alpha'$ and $|A_\delta|=\alpha$ number at most
$(N(2p+3))^{\alpha'}(N(3^\sigma(p+2)+1))^{\alpha}=:2^{B_\delta}$, with $\sum_\delta|A'_\delta|\le K_1a$ and
$\sum_\delta|A_\delta|\le K_2a$. This count does not depend on $m$. The pairs $(\alpha',\alpha)$ that occur satisfy
$\alpha',\alpha\le p$, because $B_\delta\le\kappa'_\sigma m_\delta\le p$.

\emph{Union bound.} Call $y$ \emph{compatible} with a vector $v$ on $I_\delta$ if, at each position, $v=0$ excludes
$\mathsf O_{ij}$ and $v\neq0$ excludes $\mathsf N_{ij}$. By Lemma~\ref{ncm:lem-target}(a), $y$ is compatible with the
actual restriction of $\Phi W$. By part (b) and independence, a fixed $v$ is compatible with probability at most
$(1-c'_\sigma)^{m_\delta}=2^{-\kappa'_\sigma m_\delta}$, where $\kappa'_\sigma:=-\log_2(1-c'_\sigma)$. This replaces
the pattern bound $2^{-\kappa_\sigma m_\delta}$, and $\kappa'_\sigma$ replaces $\kappa_\sigma$ throughout. For $\sigma=1$,
$\kappa'_1\approx0.476$ against $\kappa_1\approx0.678$, so the constants are slightly worse than in Theorems~\ref{nc:thm-FS} and~\ref{nc:thm-FSp}.

With these changes, Proposition~\ref{nc:prop-diag} holds in the following form. For every $\zeta\in(0,1)$, outside a set
of inputs of probability at most $\zeta+8|O|^22^{|O|}/p$, every level-one input $(x,y)\in\ncW$ satisfies
\[
  a(x,y)\bigl(K_2\log_2(N(3^\sigma(p+2)+1))+K_1\log_2(N(2p+3))\bigr)\ \ge\
  \kappa'_\sigma c_\sigma p^2-\frac{3p\log_2(2p)}{\zeta},
\]
where $a(x,y)$ is the number of active ramp gates.

\emph{Activity.} The Markov step uses only the ramp gates, through Lemma~\ref{nc:lem-flat}.

The rest of both proofs is unchanged, with $K_1$ and $K_2$ as there.
\end{proof}

\begin{proof}[Proof of Theorem~\ref{ncm:thm-FL}]
In the proof of Theorem~\ref{nc:thm-FL}, the flip identity at $(i,i-e)$ is replaced by the second part of
Lemma~\ref{ncm:lem-supp}. Since $\Xi(x,y)=\Xi(x,y')=0$, the terms $[0\ge d_g]$ cancel as before, and
\[
  y_{i-e}=\Bigl[\sum_{g\in A_e}c_g\,\Delta^{(i)}_g[i,i-e]\not\equiv0\pmod m\Bigr]\qquad\text{for all }i\in P_e .
\]
For fixed $x$ and $y_{\bar x}$, the vector $(\sum_{g\in A_e}c_g\Delta^{(i)}_g[i,i-e])_{i\in P_e}$ is determined by
$A_e$ and the cut classes, so its nonzero pattern determines $(y_{i-e})_{i\in P_e}$. The count $(N(2p+1))^{b_e}$, the
union bound, the locality and the activity steps are unchanged, and none of them depends on $m$. The proof reads only
entries on the flipped row. Under convention $(\equiv)$ the corresponding identity holds only in one direction: $y_j=1$
forces a nonzero entry, while $y_j=0$ leaves it free.
\end{proof}

\begin{proof}[Proof of Proposition~\ref{ncm:prop-B}]
Write $\ell$ for the level of $(x,y)$, and choose $(\alpha(0),\alpha(1);\beta(0),\beta(1))$ as follows. The values of
$\alpha+\beta$ off the stated zero pattern are listed, and they are nonzero modulo $m$ because $m\ge3$.
\begin{itemize}
  \item $q\ge3$, $\ell\equiv1$: the swaps with $\ncIP_q=1$ are those with $y_i=0$, $y_j=1$. Take $(0,1;1,0)$; the other
    values are $1,2,1$.
  \item $q\ge3$, $\ell\equiv-1$: the pattern is $y_i=1$, $y_j=0$. Take $(1,0;0,1)$.
  \item $\ell\equiv0$: here $s_0=0$ and the pattern is $y_i=y_j$. Take $\alpha=(0,1)$, $\beta=(0,-1)$; the other values
    are $\pm1$.
  \item $q=2$, $\ell$ odd: the pattern is $y_i\neq y_j$. Take $\alpha=(0,1)$, $\beta=(-1,0)$, that is,
    $A=y_i+y_j-1$; the other values are $\mp1$.
  \item In all other cases no swap reaches level $0$, and $s_0\not\equiv0$. Take $A=s_0J$, so $W=0$ and
    $s_0+W\not\equiv0$ at every swap.
\end{itemize}
In the first four cases $s_0+W=A$, which vanishes exactly on the required pattern.
\end{proof}

\paragraph{Random directions.}
We keep the notation of Section~\ref{nc:sec-random}. Throughout, $v_1,\dots,v_N$ are independent standard Gaussian
vectors in $\R^k$, and $N\le k^4$.

\begin{theorem}[Random flat directions, every modulus]\label{ncm:thm-RD}
There is an absolute constant $c>0$, and for each $m\ge2$ there are $k_0(m)$ and a function $\varepsilon_m(k)\to0$, such
that the following holds for every $m\ge2$, every $q\ge3$, every $k\ge k_0(m)$ and every $N\le k^4$. Let
$v_1,\dots,v_N$ be independent standard Gaussian vectors in $\R^k$. With probability at least $1-\varepsilon_m(k)$ over
the $v_l$, every $\ncMTm$ circuit with $x$-directions $v_1,\dots,v_N$, one for each gate, arbitrary multiplicities
and arbitrary threshold functions that computes $\ncIP_q$ under convention $(\not\equiv)$ on a swap-closed set $\ncW$
satisfies
\[
  N\ \ge\ c\,\bigl(c_W-\varepsilon_m(k)\bigr)\,\frac{k^{2.5}}{(\ln k)^{1.5}} .
\]
One may take $c=6\cdot10^{-5}$ for every $m$. The threshold $k_0(m)$ grows polynomially in $m$, and it is
astronomically large already for $m=2$ (Remark~\ref{tp:rem-thresholds}(d)).
\end{theorem}

The growth of $k_0(m)$ comes from the constant $C_2$ in the proof, which is of order $m^5\log m$ because $\delta_m$ is
of order $m^{-2}$, and from the $n_0$ of Lemma~\ref{ncm:lem-MA}.

\begin{corollary}[Mixed families, every modulus]\label{ncm:cor-MIX}
Let $c$, $k_0(m)$ and $\varepsilon_m$ be as in Theorem~\ref{ncm:thm-RD}, and let $m\ge2$, $q\ge3$, $k\ge k_0(m)$ and
$N_G\le k^4$. Let $v_1,\dots,v_{N_G}$ be independent standard Gaussian vectors in $\R^k$. With probability at least
$1-\varepsilon_m(k)$ over the $v_l$, the following holds. Consider every $\ncMTm$ circuit whose gates are $N_G$ gates with
$x$-directions $v_1,\dots,v_{N_G}$, one for each gate, together with any number of gates that are additive over $\Z_m$, with arbitrary
multiplicities and threshold functions. The additive gates and all thresholds may depend on the $v_l$. If such a circuit
computes $\ncIP_q$ under convention $(\not\equiv)$ on a swap-closed set $\ncW$, then
$N_G\ge c\,(c_W-\varepsilon_m(k))\,k^{2.5}/(\ln k)^{1.5}$.
\end{corollary}

The proofs follow those of Theorem~\ref{nc:thm-RD} and Corollary~\ref{nc:cor-MIX}(a), at level one, with the following
changes. Gates with $c_l\equiv0$ do not affect $\Xi$, and we drop them, so every remaining gate has $c_l\not\equiv0$.

\emph{Configurations and the row event.} A configuration is now $\theta=(A,(d_l)_{l\in A},(c_l)_{l\in A})$, with
$d_l\in\ncG$ and $c_l\in\Z_m\setminus\{0\}$. Put $W_\theta:=\sum_{l\in A}c_lU^{d_l}_l\bmod m$. The configurations with
$|A|=a$ number at most $e^{a\Lambda_m}$, where $\Lambda_m:=\ln(2N|\ncG|m)\le16\ln k+\ln m$. Fix $x$ with $n=|x|$ and
$n'=|\bar x|$ in $[k/3,2k/3]$. Let $\mathcal R_m$ be the set of matrices $W$ on $\bar x\times x$ for which there are
$R_0\subseteq\bar x$ with $|R_0|\ge n'/4$, a vector $\beta\in\Z_m^x$ and constants $\kappa_i\in\Z_m$ with
$\mathrm{row}_i(W)=\kappa_i\one+\beta$ for all $i\in R_0$. The event $W_\theta\in\mathcal R_m$ replaces $W_\theta\in\ncE$.

\begin{lemma}\label{ncm:lem-rows}
Let $q\ge3$, and let $(x,y)$ have level $1$ with $|\{i\in\bar x:y_i=1\}|\ge n'/4$. Let a circuit as in
Theorem~\ref{ncm:thm-RD} or Corollary~\ref{ncm:cor-MIX} compute $\ncIP_q$ under $(\not\equiv)$ at $(x,y)$ and at all its
swaps. Let $\theta(x,y)$ consist of the active Gaussian gates, their cuts moved to $\ncG$ as in Step~3 of the proof of
Theorem~\ref{nc:thm-RD}, and their multiplicities. Then $W_{\theta(x,y)}\in\mathcal R_m$.
\end{lemma}

\begin{proof}
By Lemma~\ref{ncm:lem-supp}, row $i$ of the swap matrix $W$ vanishes for every $i\in\bar x$ with $y_i=1$. Moreover
$W=W_{\theta(x,y)}-\kappa J+\alpha(i)+\beta'(j)$, where $\kappa$ is the sum of $c_l[0\ge d_l]$ over the active Gaussian
gates and $\alpha(i)+\beta'(j)$ is the contribution of the additive gates. So
$\mathrm{row}_i(W_{\theta(x,y)})=(\kappa-\alpha(i))\one-\beta'$ for these $i$.
\end{proof}

\begin{lemma}\label{ncm:lem-MA}
Fix $x$ as above, a configuration $\theta$ and $\delta\in(0,\frac1{16}]$. Write $A_0=A_0(\theta)$ and $b=b(\theta)$.
Condition on $(v_l)_{l\notin A_0}$ and on the multisets $\{v_l(j):j\in x\}$ for $l\in A_0$, and assume that all pairs
$(l,d_l)$ with $l\in A_0$ are typical. Put $\delta_m:=\delta(1-\cos(2\pi/m))/2$,
$\varrho_m:=\exp(-\delta_m^2/(150C_0\ln n))$ and $n'':=\lceil n'/4\rceil$. There is $n_0(\delta,m)$ such that for
$n\ge n_0(\delta,m)$:
\begin{itemize}
  \item[(a)] $\Pr[W_\theta\in\mathcal R_m]\le2^{n'}m^n\bigl(m\varrho_m^{\lceil b/(m-1)\rceil}+m^2\,2^{-n(1-\delta-H(\delta))}\bigr)^{n''}$;
  \item[(b)] if $b\ge1$, then $\Pr[W_\theta\in\mathcal R_m]\le2^{n'}m^n\bigl(m\sqrt{C_0\ln n/n}\bigr)^{n''}$.
\end{itemize}
\end{lemma}

\begin{proof}
We indicate the changes to the proof of Lemma~\ref{nc:lem-MA}. Take a union bound over $R_0$ and $\beta$, and keep the
constraints for a fixed set of $n''$ rows of $R_0$. For each of these rows, row $i$ of $\sum_{l\in A_0}c_lU^{d_l}_l$ must lie
in a set of at most $m$ vectors, one for each value of $\kappa_i$. Fourier expansion over $\Z_m^x$, with $\omega:=e^{2\pi
\mathrm i/m}$, bounds the probability of each target by
$X(Q):=m^{-n}\sum_{\chi\in\Z_m^x}\prod_{l\in A_0}|\varphi_l(\chi)|$, where
$\varphi_l(\chi):=\sum_c\mu_{l,d_l}(c)\,\omega^{c_l\sum_{j\in P_l(c)}\chi_j}$. Given the orders, the product over the rows
is at most $(mX(Q))^{n''}$, and Minkowski's inequality and the independence of the orders give the bound
$\bigl(m\cdot m^{-n}\sum_\chi\prod_{l\in A_0}M_l(\chi)\bigr)^{n''}$, with $M_l(\chi):=\|\varphi_l(\chi)\|_{L^{n''}(Q_l)}$.

Let $c^*$ be the most frequent multiplicity among the gates of $A_0$, so that at least $b/(m-1)$ of them have
multiplicity $c^*$. Call $\chi$ \emph{middle} if no value occurs more than $(1-\delta)n$ times among the numbers
$\omega^{c^*\chi_j}$, $j\in x$. For a middle $\chi$ and a gate with multiplicity $c^*$, write $\varphi_l(\chi)$ as a walk
$\Psi=\sum_c\mu(c)\prod_{r\le c}\zeta_r$, where $\zeta$ is a uniform arrangement of these numbers. This is the law of
independent draws from their empirical distribution, conditioned on the exact counts, an event of probability at least
$(n+1)^{-(m-1)}$. In the independent model the mean $\rho$ of a step satisfies
$|\rho|^2\le1-(1-\cos(2\pi/m))\bigl(1-\sum_a\nu_a^2\bigr)\le1-\delta(1-\cos(2\pi/m))$, so $|\rho|\le1-\delta_m$. The
martingale increments and the bound $\sum_jb_j^2\le4\nccoll(\mu)/\delta_m^2$ are as before. The Azuma--Hoeffding
inequality for the real and imaginary parts gives
$\Pr[|\Psi-\mathbb E\Psi|\ge s]\le4\exp(-s^2\delta_m^2/(16\nccoll(\mu)))$, and $|\mathbb E\Psi|\le\frac14$. Hence
$\Pr[|\varphi_l(\chi)|\ge\frac12]\le4(n+1)^{m-1}\exp(-\delta_m^2n/(256C_0\ln n))$ under a uniform order. Since
$n/8\le n''\le n/2+1$, this gives $M_l(\chi)\le\varrho_m$ for $n\ge n_0(\delta,m)$. So the middle characters contribute at
most $\varrho_m^{\lceil b/(m-1)\rceil}$.

If $\chi$ is not middle, then $c^*\chi_j\equiv a$ for more than $(1-\delta)n$ coordinates $j$, for some $a\in\Z_m$. For
each coordinate this equation has at most $\gcd(c^*,m)\le m/2$ solutions, since $c^*\not\equiv0$. So these characters
number at most $m2^{H(\delta)n}m^{\delta n}\gcd(c^*,m)^{(1-\delta)n}$, and they contribute at most
$m2^{-n(1-\delta-H(\delta))}$. This proves (a).

For (b), fix $l^*\in A_0$ and condition also on everything except the row values of $l^*$. Each row must lie in a set of
at most $m$ vectors. Since $c_{l^*}\not\equiv0$, the vector $c_{l^*}\one_T$ determines $T$, so the prefix length of
$l^*$ in that row lies in a set of at most $m$ values. This has probability at most $m\max_c\mu_{l^*,d_{l^*}}(c)\le
m\sqrt{C_0\ln n/n}$, independently over the rows.
\end{proof}

\begin{lemma}\label{ncm:lem-comp}
Let $q\ge3$ and $a\ge1$, and let a $\ncMTm$ circuit compute $\ncIP_q$ under convention $(\not\equiv)$ on a swap-closed set
$\ncW$.
\begin{itemize}
  \item[(a)] If the circuit has $N$ gates, then
    \[
      \begin{aligned}
        &\Pr\bigl[(x,y)\in\ncW,\ \ip xy\equiv1,\ a(x,y)\le a\bigr]\\
        &\qquad\le(k^2+1)(1+2Nk^2)^a2^{-k}+2^{2-k/3}+\Pr\bigl[|x|\notin[k/3,2k/3]\bigr].
      \end{aligned}
    \]
  \item[(b)] Call $y$ \emph{typical} for $x$ if $|\{i\in\bar x:y_i=1\}|\ge n'/4$, $|\{i\in\bar x:y_i=0\}|\ge1$ and
    $|\{j\in x:y_j=0\}|\ge n/4$. If the circuit has $N_G$ gates that are not additive over $\Z_m$, and $a_G(x,y)$ counts
    the active ones, then
    \[
      \begin{aligned}
        &\Pr\bigl[(x,y)\in\ncW,\ \ip xy\equiv1,\ a_G(x,y)\le a,\ y\text{ typical}\bigr]\\
        &\qquad\le16(1+2N_Gk^2)^a2^{-k}+\Pr\bigl[|x|\notin[k/3,2k/3]\bigr].
      \end{aligned}
    \]
\end{itemize}
\end{lemma}

\begin{proof}
(a) As in the proof of Lemma~\ref{nc:lem-DT}, with accepting set $\Z_m\setminus\{0\}$, the configuration of the active
gates determines the swap answers. At level one these are $[y_i=0][y_j=1]$, by Lemma~\ref{ncm:lem-supp}. They determine
$y$ when $y_{\bar x}$ and $y_x$ are nonconstant. The other $y$ have mass at most $2^{2-k/3}$ at each $x$ with
$|x|\in[k/3,2k/3]$.

(b) The configuration of the active non-additive gates determines the class of the swap matrix $W$ modulo matrices
$\alpha(i)+\beta(j)$ over $\Z_m$. Call two rows equivalent if their difference is a constant vector; this relation
depends only on the class. By Lemma~\ref{ncm:lem-supp}, $W$ is nonzero exactly on $r\otimes u$ with $r:=\one-y_{\bar x}$
and $u:=y_x$. For typical $y$, $u$ is nonconstant: $u\neq0$ at level one, and $u\neq\one$ by typicality. So the zero rows
$\{i:r_i=0\}$ form a whole equivalence class, of size at least $n'/4$, and at most $4$ classes have that size. For
typical $y$, $r$ is nonconstant as well, so the same holds for columns, with classes of size at least $n/4$. Hence each
class contains at most $16$ typical $y$.
\end{proof}

\begin{proof}[Proof of Theorem~\ref{ncm:thm-RD}]
We list the changes to the proof of Theorem~\ref{nc:thm-RD}.
\begin{itemize}
  \item \emph{Parameters.} Put $\delta:=\frac1{16}$, $C_2:=48(1+\ln m)(m-1)\cdot150C_0/\delta_m^2$,
    $a_{\max}:=\lfloor0.001\,k^2/\ln k\rfloor$, $a_2:=\lfloor k\ln k/(30\Lambda_m)\rfloor$ and
    $b_{\rm req}(a):=C_2\ln k\,(1+a\Lambda_m/k)$. Good configurations are defined as there, and Step~1(iv) uses
    $\mathcal R_m$ in place of $\ncE$.
  \item \emph{Step 2.}
    \begin{itemize}
      \item If $a\le a_2$ and $b\ge1$, Lemma~\ref{ncm:lem-MA}(b) gives at most $2^{-(k/24)\log_2k(1-o(1))}$, against at
        most $(a_2+1)e^{k\ln k/30}$ configurations.
      \item If $b\ge b_{\rm req}(a)$ and $\varrho_m^{b/(m-1)}\ge m2^{-n(1-\delta-H(\delta))}$, the gain in
        Lemma~\ref{ncm:lem-MA}(a) is $n''(b/(m-1))\delta_m^2/(150C_0\ln n)\ge4k(1+\ln m)(1+a\Lambda_m/k)$. The other
        terms contribute at most $(0.58+0.84\ln m)k$, so the bound is at most $\exp(-3.4k-4a\Lambda_m)$.
      \item Otherwise, $1-\delta-H(\frac1{16})\ge0.6$ and $nn'\ge2k^2/9$ give at most $2^{-0.03k^2}$, against at most
        $(a_{\max}+1)2^{0.025k^2}$ configurations.
    \end{itemize}
  \item \emph{Step 3.} We work at level one, with $y$ typical for $x$; the other inputs have probability $e^{-\Omega(k)}$.
    By Lemma~\ref{ncm:lem-rows}, $W_{\theta(x,y)}\in\mathcal R_m$, so $\theta(x,y)$ is not good. Since every remaining
    gate has $c_l\not\equiv0$, near gates with $|d_l|\le D_0$ are active and lie in $A_0$, so $b\ge b'$.
  \item \emph{Step 4.} In the branch $\mathbb E_xb'\le k^{0.1}$, Lemma~\ref{ncm:lem-comp}(a) replaces
    Lemma~\ref{nc:lem-DT}. In the other branch, $b_{\rm req}(a)\le34C_2a\ln^2k/k$ for $a>a_2$, which is less than
    $a/(5\sqrt{12\ln k}\,k^{0.1})$ for $k\ge k_0(m)$.
  \item \emph{Step 5.} $c_W\le4.4\tau N/a_{\max}+o(1)$, so $N\ge(c_W-o(1))\,a_{\max}/(4.4\tau)\ge
    (c_W-o(1))\cdot6\cdot10^{-5}k^{2.5}/(\ln k)^{1.5}$.
\end{itemize}
The parameters $\delta$ and $a_{\max}$, and hence the constant of Step~5, do not depend on $m$. The parameters $C_2$ and
$a_2$ depend on $m$, and so do the thresholds on $k$.
\end{proof}

\begin{proof}[Proof of Corollary~\ref{ncm:cor-MIX}]
The additive gates are neither counted nor conditioned on. They appear in Lemma~\ref{ncm:lem-rows} only through $\beta$ and the constants $\kappa_i$, over which
Lemma~\ref{ncm:lem-MA} takes a union bound. In Step~4,
Lemma~\ref{ncm:lem-comp}(b), with the count over the Gaussian gates, replaces Lemma~\ref{ncm:lem-comp}(a).
\end{proof}

\paragraph{Convention $(\equiv)$.}
For random directions the second convention can be handled as well.

\begin{theorem}[Random flat directions, convention $(\equiv)$]\label{ncm:thm-RDeq}
There is an absolute constant $c>0$, and for each $m\ge2$ there are $k_0(m)$ and a function $\varepsilon_m(k)\to0$, such
that the following holds for every $m\ge2$, every $q\ge3$, every $k\ge k_0(m)$ and every $N\le k^4$. Let
$v_1,\dots,v_N$ be independent standard Gaussian vectors in $\R^k$. With probability at least $1-\varepsilon_m(k)$ over
the $v_l$, every $\ncMTm$ circuit with $x$-directions $v_1,\dots,v_N$, one for each gate, arbitrary multiplicities and arbitrary threshold
functions that computes $\ncIP_q$ under convention $(\equiv)$ on a swap-closed set $\ncW$ satisfies
\[
  N\ \ge\ c\,\bigl(c_W-\varepsilon_m(k)\bigr)\,\frac{k^{2.5}}{(\ln k)^{1.5}} .
\]
One may take $c=1.8\cdot10^{-5}$ for every $m$. The threshold $k_0(m)$ grows polynomially in $m$, and it is
astronomically large already for $m=2$ (Remark~\ref{tp:rem-thresholds}(d)).
\end{theorem}

The growth of $k_0(m)$ comes from Step~4 of the proof, which needs $k^{1/2}\ge4C_2\ln k$ with $C_2$ of order $m^5$, and
from the $n_0$ of Lemma~\ref{ncm:lem-MA}.

Together with Theorem~\ref{ncm:thm-RD}, random flat directions are covered under both conventions of Theorem~M, for $q\ge3$.
The analogue of Corollary~\ref{ncm:cor-MIX} fails under $(\equiv)$ when $q\mid m$, by the example after
Proposition~\ref{ncm:prop-B}. For $q\nmid m$ we do not know whether it holds.

\begin{proof}[Proof of Theorem~\ref{ncm:thm-RDeq}]
We list the changes to the proofs of Lemmas~\ref{ncm:lem-rows}, \ref{ncm:lem-MA} and~\ref{ncm:lem-comp} and of
Theorem~\ref{ncm:thm-RD}. As there, gates with $c_l\equiv0$ are dropped.

\emph{Row event.} Let $\mathcal R^{\equiv}_m$ be the set of matrices $W$ on $\bar x\times x$ for which there are
$R_0\subseteq\bar x$ with $|R_0|\ge n'/4$, a set $u\subseteq x$ with $n/4\le|u|\le3n/4$, and $c\in\Z_m$ with
$\mathrm{row}_i(W)|_u=c\one_u$ for all $i\in R_0$. Call $y$ \emph{typical} for $x$ if $|\{i\in\bar x:y_i=0\}|\ge n'/4$
and $n/4\le|\{j\in x:y_j=1\}|\le3n/4$; the other $y$ have probability $e^{-\Omega(k)}$. At a level-one input with
typical $y$ we have $s_0:=\Xi(x,y)\not\equiv0$. For $i\in\bar x$ with $y_i=0$ and $j\in x$ with $y_j=1$, the swap
$x^{ij}$ has level $0$, so $W[i,j]=-s_0$. As in Lemma~\ref{ncm:lem-rows}, $W=W_{\theta(x,y)}-\kappa J$. Hence
$W_{\theta(x,y)}\in\mathcal R^{\equiv}_m$, with $R_0=\{i\in\bar x:y_i=0\}$, $u=\{j\in x:y_j=1\}$ and $c=\kappa-s_0$.

\emph{Lemma~\ref{ncm:lem-MA} under $(\equiv)$.} With $\delta:=\frac1{64}$ the bound becomes
\[
  \Pr[W_\theta\in\mathcal R^{\equiv}_m]\le m\,2^{n+n'}\bigl(\varrho_m^{\lceil b/(m-1)\rceil}+2^{-0.15n}\bigr)^{n''}.
\]
The union bound runs over $c$, $u$ and $R_0$. Each of $n''$ fixed rows of $R_0$, restricted to $u$, must equal one fixed
vector. Fourier expansion over $\Z_m^u$, with characters extended by $0$ outside $u$, bounds the probability of each
row by $m^{-|u|}\sum_{\chi\in\Z_m^u}\prod_{l\in A_0}|\varphi_l(\chi)|$. The middle characters, defined over all $n$
coordinates, contribute at most $\varrho_m^{\lceil b/(m-1)\rceil}$ as before. For a non-middle character, a value other
than $1$ cannot occur more than $(1-\delta)n$ times, because $|u|\le3n/4$. So $c^*\chi_j\equiv0$ for more than
$|u|-\delta n$ coordinates of $u$, and these characters contribute at most
$2^{-|u|(1-H(4\delta))+\delta n}\le2^{-0.15n}$, since $|u|\ge n/4$ (at $|u|=n/4$ the bound is $2^{-0.15005n}$, so the
margin is small).

\emph{Compression.} The proof of Lemma~\ref{ncm:lem-comp}(a) applies with accepting set $\{0\}$, since the answers at
level one are again $[y_i=0][y_j=1]$. This is consistent with Proposition~\ref{ncm:prop-B}: without additive gates,
$W=W_\theta-\kappa J$ holds exactly, and the configuration of the active gates determines the swap answers themselves,
not only the class of $W$ modulo additive matrices.

\emph{Assembly.} Put $C_2:=48(m-1)\cdot150C_0/\delta_m^2$, $a_{\max}:=\lfloor0.0003\,k^2/\ln k\rfloor$ and
$b_{\rm req}(a):=C_2\ln k\,(1+a\Lambda_m/k)$. Call $\theta$ good if $a\le a_{\max}$ and $b\ge b_{\rm req}(a)$.
Step~1(iv) uses $\mathcal R^{\equiv}_m$ in place of $\mathcal R_m$.
\begin{itemize}
  \item \emph{Step 2.} In the unsaturated case the gain is at least $4k+4a\Lambda_m$, against at most $0.81k+\ln m$. In
    the saturated case the bound is at most $2^{-0.0083k^2+O(k)}$, against at most $2^{0.007k^2}$ configurations.
  \item \emph{Step 4.} We split at $\mathbb E_xb'\le k^{1/2}$. In the first branch,
    $\Pr_x[a>k^{0.8}]\le11\sqrt{\ln k}\,k^{-0.3}$, and compression handles $a\le k^{0.8}$. In the second branch,
    outside events of probability $O(k^{-0.1})$, we have
    $b\ge\max\bigl(k^{1/2}/2,\ a/(5\sqrt{12\ln k}\,k^{0.1})\bigr)\ge b_{\rm req}(a)$ for every $a$, when $k\ge k_0(m)$.
    So the clause with $a_2$, and part~(b) of Lemma~\ref{ncm:lem-MA}, are not needed.
  \item \emph{Step 5.} $N\ge(c_W-o(1))\,a_{\max}/(4.4\tau)\ge(c_W-o(1))\cdot1.8\cdot10^{-5}k^{2.5}/(\ln k)^{1.5}$.
\end{itemize}
\end{proof}

\subsection{Non-vacuity and the rank barrier}\label{nc:sec-rank}

\begin{lemma}[Pair isolation]\label{nc:lem-PI}
Let $a\in\Z_p^{*}$, $b\in\Z_p$, $L>0$ and $\omega>0$. For all $\eta\in[-L,L]^p$ and $v\in[-\omega,\omega]^p$ outside a
finite union of hyperplanes, the form $z(x,y):=\ip{R_{a,b}+\eta}{x}+\ip vy$ is injective on
$\{0,1\}^p\times\{0,1\}^p$. Consequently every function on $\{0,1\}^p\times\{0,1\}^p$ is computed by a $\ncMT$ circuit
of at most $2\cdot4^p$ threshold gates whose $x$-directions are $L$-close to slope $a$ and whose $y$-weights are at
most $\omega$ ramp units.
\end{lemma}

\begin{proof}
For $(x,y)\neq(x',y')$, the equation $z(x,y)=z(x',y')$ is a nontrivial affine equation in $(\eta,v)$, since the
coefficient of $\eta_i$ is $x_i-x'_i$ and that of $v_i$ is $y_i-y'_i$. If $z$ is injective, then for each point
$(x_0,y_0)$ and small $\epsilon>0$, the gates $[z\ge z(x_0,y_0)-\epsilon]$ and $[z\ge z(x_0,y_0)+\epsilon]$ have parity
$[(x,y)=(x_0,y_0)]$. Taking these pairs over the points where the function is $1$ gives the circuit.
\end{proof}

So the classes of Theorems~\ref{nc:thm-FS}--\ref{nc:thm-FL} contain circuits for $\ncIP_q$. The perturbation $\eta$ is
what makes this possible.

\begin{lemma}[Rank on slices]\label{nc:lem-RB}
Let $1\le w\le k$ with $w\not\equiv0\pmod3$. The matrix $\bigl(\ncIP_3(x,y)\bigr)$ with rows $x\in\{0,1\}^k$, $|x|=w$,
and columns $y\in\{0,1\}^k$ has rank $\binom kw$ over $\F_2$.
\end{lemma}

\begin{proof}
Write $f(z)=[|z|\equiv0\pmod 3]=\sum_{T\subseteq[k]}c_T\prod_{i\in T}z_i$ over $\F_2$. By Möbius inversion,
$c_T=\sum_{j\equiv0\,(3)}\binom{|T|}{j}\bmod2$. The roots-of-unity filter gives
$3\sum_{j\equiv0\,(3)}\binom nj=2^n+2\cos(n\pi/3)$. For $n\ge1$ this is odd iff $2\cos(n\pi/3)=\pm1$, that is, iff
$3\nmid n$. So $c_T=1$ whenever $|T|\not\equiv0\pmod3$. Now
$\ncIP_3(x,y)=f(x\wedge y)=\sum_Tc_T[T\subseteq x][T\subseteq y]$, so the matrix factors as
$A\,\mathrm{diag}(c)\,Z^\top$ with $A[x,T]=[T\subseteq x]$ and $Z[y,T]=[T\subseteq y]$. The matrix $Z$ is unitriangular,
hence invertible. The columns of $A$ with $|T|=w$ form the identity on the slice, and $c_T=1$ for them. So the rank is
$\binom kw$.
\end{proof}

\begin{proposition}[Small range is vacuous]\label{nc:prop-rank}
Let $w\not\equiv0\pmod3$, and let $C$ be a $\ncMT$ circuit with arbitrary threshold functions that computes $\ncIP_3$ on
$\{x:|x|=w\}\times\{0,1\}^k$. Suppose that on the slice $|x|=w$, the functions $x\mapsto\ip{u_g}{x}$ fall into $D$
classes, each class consisting of increasing affine images of one function that takes at most $V$ values. Then
$1+DV\ge\binom kw$. In particular:
\begin{itemize}
  \item[(a)] if $u_g\in\{-w_0,\dots,w_0\}^k$ for all $g$, then $N\ge(\binom kw-1)/(2w_0k+1)$; if moreover $k\ge12$
    and $w\in\{\lfloor k/2\rfloor,\lfloor k/2\rfloor+1\}$, then $N\ge2^k/(9w_0k^{1.5})$;
  \item[(b)] if $k=p$ is prime and every $u_g$ is $0$-close to some slope, then $\binom pw\le1+p(p-1)(w(p-w)+1)$.
    For every prime $p\ge17$ this fails for some $w\not\equiv0\pmod3$, and for that $w$ no such circuit exists.
\end{itemize}
\end{proposition}

\begin{proof}
Fix $y$. Each gate restricted to the slice is $[\psi(x)\ge t]$ for the representative $\psi$ of its class and some
$t$. So $C(\cdot,y)$ lies in the $\F_2$-span of the constant $1$ and of the at most $DV$ functions $[\psi(x)\ge t]$.
This span does not depend on $y$, so the rank in Lemma~\ref{nc:lem-RB} is at most $1+DV$. For (a), each direction is
its own class, with $V\le2w_0k+1$. For $w\in\{\lfloor k/2\rfloor,\lfloor k/2\rfloor+1\}$ we have $\binom kw\ge2^k/(2\sqrt{2k})$, and at least one of these
two values is $\not\equiv0\pmod3$. For (b), on the slice
$\ip{\lambda R_{a,b}+\mu\one}x=\lambda\ip{R_{a,b}}{x}+\mu w$, so $D\le p(p-1)$. The value $\ip{R_{a,b}}x$ is a sum of
$w$ distinct elements of $\{0,\dots,p-1\}$, so $V=w(p-w)+1$. For every prime $p\ge17$ some $w\not\equiv0\pmod3$ has
$1+p(p-1)(w(p-w)+1)<\binom pw$. For $p<60$ this is a direct computation (for instance $w=8$ when $p=17$), and for
$p\ge60$ it follows from $\binom pw\ge2^p/(2\sqrt{2p})$ for $w\in\{\lfloor p/2\rfloor,\lfloor p/2\rfloor+1\}$ with $w\not\equiv0\pmod3$.
\end{proof}

For one slope, $D\le p$, and the same computation gives such a $w$ for every prime $p\ge11$. Proposition~\ref{nc:prop-rank} is why
Theorems~\ref{nc:thm-FS}--\ref{nc:thm-FL} concern perturbed ramps. For perturbed ramps the form $\ip ux$ takes up to
$2^p$ values, and Lemma~\ref{nc:lem-PI} applies.

\begin{remark}[A limit of counting over inputs]\label{nc:rem-cap}
Fix the directions of a circuit, and suppose every direction has at least $m_0$ cells. Since thresholds are arbitrary,
each of the at least $\binom Nam_0^a$ configurations with $a$ active gates is realised at every fixed $x$ by some
thresholds. Consider an argument whose only input is an upper bound on the number of inputs served by each
configuration, such as the compression of Lemma~\ref{nc:lem-DT}, or a union bound with one bound on
$\Pr_{x,y}[\theta(x,y)=\theta]$ for all $\theta$. Such an argument cannot certify more than $2k/\log_2m_0$ active gates
per input, since only $2^{2k}$ inputs exist. For generic directions $m_0\approx k^2$, and with the activity bound of
Lemma~\ref{nc:lem-activity} this is the barrier $N\approx k^{1.5}/\log k$. Theorems~\ref{nc:thm-FS}, \ref{nc:thm-FSp}
and~\ref{nc:thm-FL} use locality: each gate influences few cyclic diagonals, while every diagonal needs fresh
information about $y$. Theorem~\ref{nc:thm-RD} uses the randomness of the directions.
\end{remark}

\subsection{Random directions: proofs of Theorem~\ref{nc:thm-RD} and Corollary~\ref{nc:cor-MIX}}\label{nc:sec-random}

Throughout this subsection $v_1,\dots,v_N$ are independent standard Gaussian vectors in $\R^k$, $N\le k^4$, $k$ is
large, and $D_0:=1$. Fix $x$ with $n:=|x|$ and $n':=|\bar x|$ both in $[k/3,2k/3]$. Matrices are indexed by
$\bar x\times x$.

\paragraph{Configurations.}
Let $\ncG:=k^{-10}\Z\cap[-k,k]$, so $|\ncG|\le3k^{11}$. A \emph{configuration} is $\theta=(A,(d_l)_{l\in A})$ with
$A\subseteq[N]$ and $d_l\in\ncG$. Put
\[
  U^d_l[i,j]:=[v_l(i)-v_l(j)>d],\qquad W_\theta:=\sum_{l\in A}U^{d_l}_l\pmod 2 .
\]
Let $\ncE$ be the set of matrices all of whose rows lie in $\{\beta,\beta+\one,\beta+u,\beta+u+\one\}$ for some
$u,\beta\in\F_2^x$. Let $A_0(\theta):=\{l\in A:|d_l|\le D_0+1\}$ and $b(\theta):=|A_0(\theta)|$.

\paragraph{Prefix laws.}
For a gate $l$, a cut $d$ and $z\in\R$, let $c_l(z):=\#\{j\in x:v_l(j)<z-d\}$ and
$\mu_{l,d}(c):=\Pr_{z\sim N(0,1)}[c_l(z)=c]$ for $0\le c\le n$. Row $i$ of $U^d_l$ is the indicator of the $c_l(v_l(i))$
columns with the smallest values $v_l(j)$. The law $\mu_{l,d}$ depends only on $d$ and on the multiset
$\{v_l(j):j\in x\}$. Put $\nccoll(\mu):=\sum_c\mu(c)^2$ and $C_0:=22e^4+2$. The pair $(l,d)$ is \emph{typical} if
$\nccoll(\mu_{l,d})\le C_0\ln n/n$.

\begin{lemma}[Staircase sums are rarely structured]\label{nc:lem-MA}
Fix $x$, a configuration $\theta$ and $\delta\in(0,\frac14]$, and write $A_0=A_0(\theta)$ and $b=b(\theta)$. Condition on
$(v_l)_{l\notin A_0}$ and on the multisets $\{v_l(j):j\in x\}$ for $l\in A_0$, and assume that all pairs $(l,d_l)$ with
$l\in A_0$ are typical. There is $n_0(\delta)$ such that for $n\ge n_0(\delta)$:
\begin{itemize}
  \item[(a)] $\Pr[W_\theta\in\ncE]\le2^{2n}4^{n'}\bigl(2^{1-(1-H(\delta))n}+\varrho^{\,b}\bigr)^{n'}$, where
    $\varrho:=\exp(-\delta^2/(130C_0\ln n))$ and $H$ is the binary entropy function;
  \item[(b)] if $b\ge1$, then $\Pr[W_\theta\in\ncE]\le2^{2n}\bigl(4\sqrt{C_0\ln n/n}\bigr)^{n'}$.
\end{itemize}
\end{lemma}

\begin{proof}
We first reduce to fixed targets. Take a union bound over $(u,\beta)$ and over the assignment of each row to one of
the four vectors, $2^{2n}4^{n'}$ cases. In each case, every row $i$ of $\sum_{l\in A_0}U^{d_l}_l$ must equal a fixed
vector $w_i$, since the gates outside $A_0$ are fixed. Given the multisets, the remaining randomness consists of the
row values $v_l(i)$, $i\in\bar x$, which are independent standard Gaussians, and the \emph{orders} $Q_l$, that is,
the assignments of the multisets to the columns. The orders are independent and uniform, and independent of the row
values. Given the orders, the rows are independent.

Consider one row. Let $P_l(c)$ be the set of the $c$ columns with the smallest $v_l$-values. Fourier expansion over
$\F_2^x$ gives
\[
  \Pr[\text{row }i=w_i\mid Q]=2^{-n}\sum_{S\subseteq x}(-1)^{|S\cap w_i|}\prod_{l\in A_0}\varphi_l(S)
  \le X(Q):=2^{-n}\sum_{S\subseteq x}\prod_{l\in A_0}|\varphi_l(S)|,
\]
where $\varphi_l(S):=\sum_c\mu_{l,d_l}(c)(-1)^{|S\cap P_l(c)|}$ depends only on $Q_l$.

By the independence of the rows, Minkowski's inequality in $L^{n'}(Q)$, and the independence of the
$Q_l$,
\[
  \mathbb{E}_Q\prod_i\Pr[\text{row }i=w_i\mid Q]\le\mathbb{E}_QX^{n'}\le\Bigl(2^{-n}\sum_S\prod_{l\in A_0}M_l(S)\Bigr)^{n'},
\]
where $M_l(S):=(\mathbb{E}_{Q_l}|\varphi_l(S)|^{n'})^{1/n'}$.
At most $2\cdot2^{H(\delta)n}$ sets $S$ have $|S|\notin[\delta n,(1-\delta)n]$, and their terms are at most $1$.

Let $\varsigma:=|S|\in[\delta n,(1-\delta)n]$, let $l\in A_0$, and write $\mu=\mu_{l,d_l}$. We show
$M_l(S)\le\varrho$. Let $\epsilon_r:=-1$ if the $r$-th smallest column of gate $l$ lies in $S$, and $\epsilon_r:=1$
otherwise. Then $\varphi_l(S)=\Psi(\epsilon):=\sum_c\mu(c)\prod_{r\le c}\epsilon_r$. Under a uniform order, $\epsilon$ is
uniform among the sign vectors with exactly $\varsigma$ minus signs. This is the law of independent signs with
$\Pr[\epsilon_r=-1]=\varsigma/n$, conditioned on an event of probability at least $1/(n+1)$, because $\varsigma$ is a mode
of $\mathrm{Bin}(n,\varsigma/n)$. So it suffices to bound probabilities in the independent model, at the cost of a
factor $n+1$. There, let $\rho:=1-2\varsigma/n$, so $|\rho|\le1-2\delta$, and let $M_j:=\mathbb{E}[\Psi\mid
\epsilon_1,\dots,\epsilon_j]$. Then
\[
  M_j-M_{j-1}=\Bigl(\prod_{r<j}\epsilon_r\Bigr)(\epsilon_j-\rho)\sum_{c\ge j}\mu(c)\rho^{c-j},
\]
so $|M_j-M_{j-1}|\le b_j:=2\sum_{c\ge j}\mu(c)|\rho|^{c-j}$. By the Cauchy--Schwarz inequality,
$\sum_jb_j^2\le4\nccoll(\mu)/(1-|\rho|)^2\le\nccoll(\mu)/\delta^2$. The Azuma--Hoeffding
inequality~\cite{nc-Azuma67} gives
\[
  \Pr\bigl[|\Psi-\mathbb{E}\Psi|\ge s\bigr]\le2\exp\bigl(-s^2\delta^2/(2\nccoll(\mu))\bigr).
\]
Also
$|\mathbb{E}\Psi|=|\sum_c\mu(c)\rho^c|\le\sqrt{K\nccoll(\mu)}+(1-2\delta)^K\le\frac14$ for
$K:=\lceil\ln8/(2\delta)\rceil$ and $n\ge n_0(\delta)$. Hence, under a uniform order,
\[
  \Pr\bigl[|\varphi_l(S)|\ge\tfrac12\bigr]\le2(n+1)\exp\Bigl(-\frac{\delta^2n}{32C_0\ln n}\Bigr),
\]
and $M_l(S)^{n'}\le2^{-n'}+2(n+1)e^{-\delta^2n/(32C_0\ln n)}\le4(n+1)e^{-\delta^2n/(32C_0\ln n)}$. Since $n'\le2n$, this
gives $M_l(S)\le\varrho$ for $n\ge n_0(\delta)$.

The middle sets contribute at most $\varrho^b$ to $2^{-n}\sum_S\prod_lM_l(S)$, which gives (a). For
(b), fix $l^*\in A_0$ and condition also on everything except the row values of $l^*$. With $(u,\beta)$ fixed, each row
must lie in a set of at most $4$ vectors. Prefix indicators of different lengths are different vectors, so
$c_{l^*}(v_{l^*}(i))$ must lie in a set of at most $4$ values. This has probability at most
$4\max_c\mu_{l^*,d_{l^*}}(c)\le4\sqrt{C_0\ln n/n}$, independently over the rows.
\end{proof}

\begin{lemma}[Typical columns]\label{nc:lem-T}
Fix $x$, a gate $l$ and $d$ with $|d|\le D_0+1$. For $n\ge n_0$, the pair $(l,d)$ is typical with probability at least
$1-3n^{-20}$ over $v_l$.
\end{lemma}

\begin{proof}
Let $\Phi$ be the standard Gaussian distribution function, let $v_{(1)}<\dots<v_{(n)}$ be the ordered values $v_l(j)$,
$j\in x$, and let $w_c:=\Phi(v_{(c)})$, with $w_0:=0$ and $w_{n+1}:=1$. With $\psi(w):=\Phi(\Phi^{-1}(w)+d)$ we have
$\mu_{l,d}(c)=\psi(w_{c+1})-\psi(w_c)$. The derivative $\psi'(w)=\exp(-vd-d^2/2)$, where $v=\Phi^{-1}(w)$, is monotone,
and $\int_0^1\psi'^2=e^{d^2}\le e^4$. Each of the following events fails with probability at most $n^{-20}$ for
$n\ge n_0$: all spacings $w_{c+1}-w_c$ are at most $\Delta:=22\ln n/n$; all $|v_{(c)}|\le\sqrt{42\ln n}$;
$v_{(1)}\le-\sqrt{1.9\ln n}$ and $v_{(n)}\ge\sqrt{1.9\ln n}$. On these events,
\[
  \sum_{c=1}^{n-1}\mu(c)^2\le\Delta\sum_{c=1}^{n-1}(w_{c+1}-w_c)\sup_{[w_c,w_{c+1}]}\psi'^2\le\Delta\bigl(e^4+\Delta n^{o(1)}\bigr),
\]
because the last sum is an upper Darboux sum of the monotone function $\psi'^2\le n^{o(1)}$ on $[w_1,w_n]$. Also
$\mu(0)=\Phi(v_{(1)}+d)$ and $\mu(n)=1-\Phi(v_{(n)}+d)$ are at most $n^{-0.95+o(1)}$. So $\nccoll(\mu)\le C_0\ln n/n$.
\end{proof}

\paragraph{Cut statistics.}
For a threshold vector $t\in\R^N$ and uniform $x$, put $S_l:=\ip{v_l}{x}$, $m_l:=\mathbb{E}S_l$,
$\sigma_l^2:=\mathrm{Var}\,S_l=\|v_l\|^2/4$, $d_l:=t_l-S_l$ and $r_l:=\ncrng(v_l)$. Call gate $l$ \emph{near} if
$|t_l-m_l|\le\sigma_l\sqrt{12\ln k}$. Let $a':=\#\{l:d_l\in(-r_l,r_l]\}$ and $b':=\#\{l\text{ near}:|d_l|\le D_0\}$.

\begin{lemma}[Cut statistics]\label{nc:lem-G}
There is $\varepsilon_k\to0$ such that, with probability $1-o(1)$ over the $v_l$, we have
$2\le r_l\le r^*:=2\sqrt{12\ln k}$ for all $l$, and the following holds for all $t\in\R^N$ simultaneously:
\begin{itemize}
  \item[(G1)] $\mathbb{E}_xb'\ge(1-\varepsilon_k)(D_0/r^*)\,\mathbb{E}_xa'-k^{-1}$;
  \item[(G2)] $\mathrm{Var}_x\,b'\le\mathbb{E}_xb'+\varepsilon_k(\mathbb{E}_xb')^2$.
\end{itemize}
\end{lemma}

The proof is in Section~\ref{nc:sec-G}. One may take $\varepsilon_k=O(k^{-0.2})$.

\begin{proof}[Proof of Theorem~\ref{nc:thm-RD}]
\emph{Parameters.} Let $\delta:=\frac18$, $c_{\rm M}:=1/(130C_0)$, $C_2:=12/(c_{\rm M}\delta^2)$,
$a_{\max}:=\lfloor0.002\,k^2/\ln k\rfloor$, $\Lambda:=\ln(2N|\ncG|)\le16\ln k$, $a_2:=\lfloor k\ln k/(8\Lambda)\rfloor$ and
$b_{\rm req}(a):=C_2\ln k\,(1+a\Lambda/k)$. A configuration $\theta$ with $|A|=a$ is \emph{good} if $a\le a_{\max}$
and either $a\le a_2$ and $b(\theta)\ge1$, or $b(\theta)\ge b_{\rm req}(a)$.

\emph{Step 1: events for the directions.} The following hold with probability $1-o(1)$. (i) For every $l$, the numbers
$v_l(i)-v_l(j)$, $i\neq j$, and $0$ are pairwise more than $2k^{-10}$ apart and lie in $(-k,k)$. (ii) Every $v_l$ is
$\tau$-flat with $\tau:=\sqrt{12\ln k/(0.9k)}$. (iii) The conclusions of Lemma~\ref{nc:lem-G} hold. (iv) For all but a
fraction $o(1)$ of the $x$ with $|x|\in[k/3,2k/3]$, all pairs $(l,d)$ with $d\in\ncG$ and $|d|\le D_0+1$ are typical,
and no good configuration $\theta$ has $W_\theta\in\ncE$. Items (i) and (ii) follow from Gaussian estimates and union
bounds over at most $k^8$ pairs. Item (iv) follows from Step~2, from Lemma~\ref{nc:lem-T} with a union bound over at
most $3k^{15}$ pairs $(l,d)$, and from Markov's inequality over $x$.

\emph{Step 2: the union bound at a fixed $x$.} There are at most $e^{a\Lambda}$ configurations with $|A|=a$.
\begin{itemize}
  \item If $a\le a_2$ and $b\ge1$, Lemma~\ref{nc:lem-MA}(b) gives probability at most
    $2^{2n}(4\sqrt{C_0\ln n/n})^{n'}\le e^{-k\ln k/7}$, against at most $(a_2+1)e^{k\ln k/8}$ configurations.
  \item If $b\ge b_{\rm req}(a)$ and $\varrho^b\ge2^{1-(1-H(\delta))n}$, Lemma~\ref{nc:lem-MA}(a) gives at most
    $2^{2n+3n'}\varrho^{bn'}\le\exp(1.85k-4k-4a\Lambda)$, since $c_{\rm M}\delta^2bn'/\ln n\ge4k+4a\Lambda$. Summed against
    $e^{a\Lambda}$ configurations, this is $o(1)$.
  \item If $\varrho^b<2^{1-(1-H(\delta))n}$, then since $nn'\ge2k^2/9$ and $1-H(\frac18)\ge0.45$,
    Lemma~\ref{nc:lem-MA}(a) gives at most $2^{4k-0.1k^2}$, against at most $(a_{\max}+1)2^{0.05k^2}$ configurations.
\end{itemize}
Atypical pairs have total probability at most $9k^{15}n^{-20}$. All terms are $o(1)$, uniformly in $x$.

\emph{Step 3: the configuration of the circuit.} Fix directions satisfying Step~1, and let $(x,y)\in\ncW$ have level $0$,
with $x$ as in (iv). Let $A(x,y)$ be the set of active gates, and $a:=|A(x,y)|=a'$. By (i), each cut $d_l$ with
$l\in A(x,y)$ can be moved by at most $k^{-10}$ to a point of $\ncG$ without changing $T^{d_l}_{v_l}$, and then
$U^{d_l}_l=T^{d_l}_{v_l}+[0\ge d_l]$ modulo $2$. Let $\theta(x,y)$ consist of $A(x,y)$ and the moved cuts. By
Theorem~\ref{nc:thm-M2}(b), every row of $W_{\theta(x,y)}$ lies in $\{\beta,\beta+\one\}$ with $\beta=y_x+{}$const.
Thus $W_{\theta(x,y)}\in\ncE$, and $\theta(x,y)$ is not good. So $(x,y)$ lies in $B_1:=\{a>a_{\max}\}$, in
$B_2:=\{a\le a_2,\ b=0\}$, or in $B_3:=\{a_2<a\le a_{\max},\ b<b_{\rm req}(a)\}$, where $b:=b(\theta(x,y))$. Here
$b\ge b'$, because near gates with $|d_l|\le D_0<r_l$ are active and their moved cuts satisfy $|d|\le D_0+1$.

\emph{Step 4: the bad sets are small.} By Lemma~\ref{nc:lem-activity} and (ii), $\Pr[B_1]\le4.4\tau N/a_{\max}$. For
$B_2\cup B_3$, fix $y$ and apply Lemma~\ref{nc:lem-G} with $t=t(y)$.
\begin{itemize}
  \item If $\mathbb{E}_xb'\le k^{0.1}$, then (G1) gives $\mathbb{E}_xa\le3\sqrt{12\ln k}\,k^{0.1}$, so
    $\Pr_x[a>k^{1/2}]\le11\sqrt{\ln k}\,k^{-0.4}$. The inputs with $a\le k^{1/2}$ have total probability at most
    $2(k^2+1)(1+2Nk^2)^{k^{1/2}}2^{-k}+2^{1-k}=o(1)$, by Lemma~\ref{nc:lem-DT}.
  \item If $\mathbb{E}_xb'>k^{0.1}$, then
    $\Pr_x[b'<\mathbb{E}b'/2]\le4k^{-0.1}+4\varepsilon_k$ by Chebyshev's inequality and (G2), and
    $\Pr_x[a>k^{0.1}\mathbb{E}a]\le k^{-0.1}$ by Markov's inequality. Outside these events, (G1) implies
    $b\ge b'\ge\max\bigl(k^{0.1}/2,\ a/(5\sqrt{12\ln k}\,k^{0.1})\bigr)$. This excludes $B_2$. It also excludes $B_3$:
    there $a>a_2$, so $a\Lambda/k\ge1$ and $b_{\rm req}(a)\le2C_2\ln k\cdot a\Lambda/k\le32C_2a\ln^2k/k$, which is less
    than $a/(5\sqrt{12\ln k}\,k^{0.1})$ for large $k$.
\end{itemize}

\emph{Step 5: conclusion.} Altogether $c^0_W\le4.4\tau N/a_{\max}+o(1)$, so
$N\ge(c^0_W-o(1))\,a_{\max}/(4.4\tau)\ge(c^0_W-o(1))\cdot10^{-4}k^{2.5}/(\ln k)^{1.5}$.
\end{proof}

\begin{proof}[Proof of Corollary~\ref{nc:cor-MIX}]
(a) Run the proof of Theorem~\ref{nc:thm-RD} with the Gaussian gates alone and with level $1$ in place of level $0$. At a
level-one input of $\ncW$, Corollary~\ref{nc:cor-additive}(b) shows that the sum of the jump matrices of the active
Gaussian gates is congruent to $(\one+y_{\bar x})\otimes y_x$ modulo additive matrices. So its rows lie in
$\{\beta,\beta+\one,\beta+y_x,\beta+y_x+\one\}$ for some $\beta$, and the configuration of the Gaussian gates lies in
$\ncE$. Steps 1--5 apply verbatim, except that the compression bound for $a\le k^{1/2}$ is
Corollary~\ref{nc:cor-additive}(c), with the count over the $N_G$ Gaussian gates. No count or conditioning in this proof involves the additive gates.

(b) Let $N':=N_G+N_{\rm adv}$, and let configurations record, in addition, the active adversarial gates with their
cells. The matrix $W_\theta$ then includes, for each recorded adversarial gate $g$ with cell $\chi_g$, the matrix
$T^{\chi_g}_{u_g}+[0\in\chi_g]$ on $\bar x\times x$. The number of configurations is still at most $(2N'|\ncG|)^a$, where $a=a_{\rm adv}+a_G$ counts all active gates.
Lemma~\ref{nc:lem-MA} conditions on all gates outside $A_0$, and the adversarial directions are independent of the
Gaussian ones. So Step~2 holds with $b$ the number of small-cut Gaussian gates. Let
$a_3:=\lfloor k/(28\log_2(2N'k^2))\rfloor$. By Lemma~\ref{nc:lem-activity}, $\mathbb{E}a_{\rm adv}\le4.4C_1k^{-1/2}N_{\rm
adv}$, so $\Pr[a_{\rm adv}>a_3]\le c_W/8$ if $c_1$ is small enough. Off this event we repeat Step~4 with $a_G$ in place
of $a$. If $\mathbb{E}_xb'\le k^{0.1}$, then $a\le a_3+k^{1/2}$ with probability $1-O(\sqrt{\ln k}\,k^{-0.4})$, and
Corollary~\ref{nc:cor-additive}(c) applies with $N_{\rm na}\le N'$, since $(1+2N'k^2)^{a_3+k^{1/2}}\le2^{k/28+O(\sqrt
k\log k)}$. If $\mathbb{E}_xb'>k^{0.1}$, then with probability $1-O(k^{-0.1})$ we have $b\ge1$ and
$b\ge a_G/(5\sqrt{12\ln k}\,k^{0.1})$. If moreover $b<b_{\rm req}(a)$, then, since $a\le a_3+a_G$, we get
$a_G=O(k^{0.1}\ln^{1.5}k)$, hence $a<a_2$, and the configuration is good. This is excluded. The conclusion becomes
$\frac78c_W-o(1)\le4.4(\tau N_G+C_1k^{-1/2}N_{\rm adv})/a_{\max}$, which gives
$N_G\ge\frac12c\,(c_W-\varepsilon(k))\,k^{2.5}/(\ln k)^{1.5}$ when $N_{\rm adv}\le c_1c_Wk^{1.5}/\ln k$.
\end{proof}

By Theorem~\ref{nc:thm-M2}(a), a rigidity statement for sums of staircases would give bounds beyond $k^{1.5}$
for general flat directions. For $x$ and $a\ge1$, let $\mathcal R_a(x)$ be the set of pairs $(r,u)\in\F_2^{\bar x}\times\F_2^x$, both
nonconstant, such that $r\otimes u=\sum_{l\in A}T^{d_l}_{u_l}$ on $\bar x\times x$ for some set $A$ of at most $a$ gates
and some cuts $d_l$.

\begin{proposition}\label{nc:prop-DMA}
Let $q\ge3$ and $\varepsilon>0$. Suppose that a family of $N$ directions, all $Ck^{-1/2}$-flat, satisfies
$|\mathcal R_a(x)|\le2^{(1-\varepsilon)k}$ with $a=k^{2-\varepsilon}$ for all $x$ outside a set of probability $o(1)$.
Then every $\ncMT$ circuit with these directions that equals $\ncIP_q$ on a swap-closed set with level-one mass $c_W$
has $N\ge(c_W-o(1))\,k^{2.5-\varepsilon}/(4.4C)$.
\end{proposition}

\begin{proof}
Let $(x,y)$ be a level-one input of the set, with $a(x,y)\le a$, $|x|\in[k/3,2k/3]$, and $y_{\bar x}$ and $y_x$
nonconstant. Theorem~\ref{nc:thm-M2}(a) and Lemma~\ref{nc:lem-swapformula} give
$(\one+y_{\bar x},y_x)\in\mathcal R_a(x)$, and the map $y\mapsto(\one+y_{\bar x},y_x)$ is injective. So such inputs
have probability at most $2^{-\varepsilon k}+o(1)$, and the excluded inputs have probability $2^{2-k/3}+o(1)$. Hence
$\Pr[a(x,y)>a]\ge c_W-o(1)$, and Lemma~\ref{nc:lem-activity} gives $4.4CNk^{-1/2}\ge(c_W-o(1))a$.
\end{proof}

For Gaussian families, Lemma~\ref{nc:lem-MA} proves the hypothesis of Proposition~\ref{nc:prop-DMA} for configurations
with enough small cuts, and Lemma~\ref{nc:lem-G} shows that the configurations of a circuit have them.

\subsection{Proof of Lemma~\ref{nc:lem-G}}\label{nc:sec-G}

Put $\theta^*:=11\sqrt{\ln k/k}$, $\eta_k:=2\theta^*\sqrt{12\ln k}$, $f(w):=\ln\frac{1+e^w}2$ and $c_{\rm V}:=1/(8\pi^2)$. Then
$f(0)=0$, $f'(w)=e^w/(1+e^w)$, $0\le f''\le\frac14$ and $|f'''|\le0.1$. For gates $l,l'$ and $\xi\in\R^2$ put
$w_i(\xi):=\xi_1v_l(i)+\xi_2v_{l'}(i)$. In the one-dimensional case, $l=l'$ and $\xi_2=0$.

\paragraph{Events for the directions.} With probability $1-o(1)$:
\begin{itemize}
  \item[(V1)] for all $l$: $\|v_l\|^2\in[0.9k,1.1k]$, $\max_i|v_l(i)|\le\sqrt{12\ln k}$, $\sum_i|v_l(i)|^3\le2k$ and
    $r_l\ge2$;
  \item[(V2)] for all $l\neq l'$: $|\ip{v_l}{v_{l'}}|\le\sqrt{40k\ln k}$;
  \item[(V3)] for all pairs $(l,l')$, including $l=l'$ with $\xi_2=0$, and all $\xi$ with $k^{-0.45}\le|\xi|\le2k^{0.2}$,
    at least $k/4$ indices $i$ satisfy $\cos^2(w_i(\xi)/2)\le1-c_{\rm V}\min(1,|\xi|^2)$.
\end{itemize}
(V1) and (V2) follow from Gaussian tail bounds and union bounds over at most $k^8$ pairs. For the cubic sum, apply
Hoeffding's inequality to the truncated variables. For (V3) and a fixed $\xi$, the $w_i(\xi)$ are independent
$N(0,|\xi|^2)$. If $|\xi|\le1$, then with probability at least $0.6$ we have $|\xi|/2\le|w|\le\pi$, and then
$\cos^2(w/2)\le1-(w/\pi)^2\le1-2c_{\rm V}|\xi|^2$. If $|\xi|\ge1$, the density of $w/2$ is at most $0.8$, so
$\mathrm{dist}(w/2,\pi\Z)\ge0.16$ with probability at least $\frac12$, and then $\cos^2(w/2)\le\cos^2(0.16)\le1-2c_{\rm V}$.
A Chernoff bound gives at least $k/4$ good indices, with $2c_{\rm V}$ in place of $c_{\rm V}$, except with probability $e^{-k/16}$.
A $k^{-3}$-net of the annulus has at most $16k^{6.4}$ points, and moving $\xi$ by $k^{-3}$ changes each
$\cos^2(w_i/2)$ by at most $k^{-3}\sqrt{12\ln k}\le c_{\rm V}k^{-0.9}/2$, by (V1). A union bound over the pairs and the net
gives (V3).

\paragraph{Tilting.}
We use Cram\'er's method of conjugate distributions; see~\cite{nc-Petrov75} for the classical setting. For
$\vartheta\in\R^2$, let $P_\vartheta$ be the product measure on $\{0,1\}^k$ with
$P_\vartheta[x_i=1]=p_i:=f'(w_i(\vartheta))$, and let
$\Lambda(\vartheta):=\ln\mathbb{E}e^{\vartheta_1S_l+\vartheta_2S_{l'}}=\sum_if(w_i(\vartheta))$. For every event $B$,
\[
  \Pr[(S_l,S_{l'})\in B]=e^{\Lambda(\vartheta)}\,\mathbb{E}_\vartheta\bigl[e^{-\vartheta_1S_l-\vartheta_2S_{l'}}\one_B\bigr],
\]
and $\nabla\Lambda(\vartheta)=\mathbb{E}_\vartheta(S_l,S_{l'})$, $\nabla^2\Lambda(\vartheta)=\Sigma_\vartheta
:=\mathrm{Cov}_\vartheta(S_l,S_{l'})$. Let $\Theta_k:=\{|\vartheta|\le\theta^*\}$. On $\Theta_k$, (V1) gives
$|w_i(\vartheta)|\le\eta_k$, so $p_i(1-p_i)\in[\frac14-\eta_k^2,\frac14]$. Hence
$(\Sigma_\vartheta)_{11}=\sigma_l^2(1+O(\eta_k^2))$ with $\sigma_l^2\in[0.225k,0.275k]$, and
$(\Sigma_\vartheta)_{12}=\ip{v_l}{v_{l'}}/4+O(\eta_k^2k)$. So the correlation $r_\vartheta$ of $\Sigma_\vartheta$ is
$O(\sqrt{\ln k/k})$, by (V2). If $l$ and $l'$ are near for $(t,t')$, there is a unique $\vartheta\in\Theta_k$ with
$\nabla\Lambda(\vartheta)=(t,t')$. Indeed $|t-m_l|/\sigma_l^2\le7.31\sqrt{\ln k/k}$, and with
$H_0:=\mathrm{diag}(\sigma_l^2,\sigma_{l'}^2)$ the map $\vartheta\mapsto\vartheta-H_0^{-1}(\nabla\Lambda(\vartheta)-(t,t'))$
is a contraction of $\Theta_k$ into itself, because $\nabla^2\Lambda=H_0(I+O(\sqrt{\ln k/k}))$ on $\Theta_k$ and
$\sqrt2\cdot7.31<11$. Uniqueness follows from strict convexity. The same holds in one dimension.

\paragraph{A tilted local limit theorem.}
\emph{Claim.} Let $\vartheta\in\Theta_k$ and $\bar\mu:=\mathbb{E}_\vartheta(S_l,S_{l'})$, and let $J,J'$ be intervals
(open, closed or half-open) centred at $\bar\mu_1,\bar\mu_2$ with half-lengths $h,h'\in[1,2\sqrt{12\ln k}]$. Then
\[
  P_\vartheta[S_l\in J,\ S_{l'}\in J']=\frac{4hh'}{2\pi\sqrt{\det\Sigma_\vartheta}}\bigl(1+O(k^{-0.2})\bigr),
\]
and in one dimension $P_\vartheta[S_l\in J]=2h(1+O(k^{-0.2}))/(\sqrt{2\pi}\,\sigma_{l,\vartheta})$, where
$\sigma_{l,\vartheta}^2:=(\Sigma_\vartheta)_{11}$.

\emph{Proof of the claim.} Let $T:=k^{0.2}$. By Selberg's construction~\cite{nc-Vaaler85} there are integrable functions
$g_-\le\one_J\le g_+$ whose Fourier transforms vanish outside $[-T,T]$, with
$\int(g_+-\one_J)=\int(\one_J-g_-)=2\pi/T$. Take $g'_\pm$ likewise for $J'$. Put $G_+:=g_+\otimes g'_+$ and
$G_-:=g_-\otimes g'_++g_+\otimes g'_--g_+\otimes g'_+$. Then $G_-\le\one_{J\times J'}\le G_+$, because
$\one_J\one_{J'}-G_-=g'_+(\one_J-g_-)+g_+(\one_{J'}-g'_-)+(g_+-\one_J)(g'_+-\one_{J'})\ge0$. Moreover $\hat G_\pm$
vanish outside $[-T,T]^2$, $\|G_\pm\|_1=O(hh')$, and $\int|G_\pm-\one_{J\times J'}|=O((h+h')/T)$. By Fourier inversion,
\[
  \mathbb{E}_\vartheta G(S_l,S_{l'})=(2\pi)^{-2}\int\hat G(\xi)\,\phi_\vartheta(\xi)\,d\xi,\qquad
  \phi_\vartheta(\xi)=\prod_i\bigl(1-p_i+p_ie^{\mathrm{i}w_i(\xi)}\bigr).
\]
For $|\xi|\le k^{-0.45}$, all $|w_i(\xi)|$ are small, and the cumulant expansion of each factor with (V1) gives
$\log\phi_\vartheta(\xi)=\mathrm{i}\ip\xi{\bar\mu}-\frac12\xi^\top\Sigma_\vartheta\xi+O(16k|\xi|^3)$. Since
$\Sigma_\vartheta\ge0.2k\,I$, the error term contributes $O(hh'k^{-3/2})$, against a main term of order $hh'/k$.
Extending the Gaussian integral to all $\xi$ costs $O(hh'e^{-0.1k^{0.1}})$, and the full Gaussian integral equals
$\int G(s)\rho(s-\bar\mu)\,ds$, where $\rho$ is the density of $N(0,\Sigma_\vartheta)$. This equals
$\frac{4hh'}{2\pi\sqrt{\det\Sigma_\vartheta}}(1+O((h^2+h'^2)/k))+O((h+h')/(T\sqrt{\det\Sigma_\vartheta}))$. For
$k^{-0.45}\le|\xi|\le\sqrt2T$ we have $|1-p+pe^{\mathrm{i}w}|^2=1-2p(1-p)(1-\cos w)\le\cos^2(w/2)+4\eta_k^2$, and each
factor has modulus at most $1$. So by (V3), $|\phi_\vartheta(\xi)|\le(1-c_{\rm V}k^{-0.9}+4\eta_k^2)^{k/8}\le\exp(-c_{\rm V}k^{0.1}/16)$,
since $\eta_k^2=O(\ln^2k/k)$. This range contributes $O(hh'T^2e^{-c_{\rm V}k^{0.1}/16})$. Hence
$\mathbb{E}_\vartheta G_\pm=\frac{4hh'}{2\pi\sqrt{\det\Sigma_\vartheta}}(1+O(k^{-0.2}))$, and the probability is
sandwiched between them. For open or half-open intervals, apply this to slightly smaller closed intervals. The
one-dimensional case is the same.

\paragraph{Untilting.} Let $l$ be near and let $J$ be centred at $t_l$, with half-length $h\in[1,2\sqrt{12\ln k}]$. Take
the one-dimensional tilt with $\mathbb{E}_\vartheta S_l=t_l$. On $J$ we have $|\vartheta(S_l-t_l)|\le\theta^*h=O(\ln
k/\sqrt k)$, so
\begin{equation}\label{nc:eq-1d}
  \Pr[S_l\in J]=2h\,\kappa_l(t_l)\bigl(1+O(k^{-0.2})\bigr),\qquad
  \kappa_l(t):=\frac{e^{\Lambda_l(\vartheta)-\vartheta t}}{\sqrt{2\pi}\,\sigma_{l,\vartheta}} ,
\end{equation}
where $\Lambda_l$ is the one-dimensional $\Lambda$. Likewise, for near $l\neq l'$ and intervals centred at $t_l$ and
$t_{l'}$, the two-dimensional tilt gives
\begin{equation}\label{nc:eq-2d}
  \Pr[S_l\in J,\ S_{l'}\in J']=4hh'\,\kappa_{ll'}(t_l,t_{l'})\bigl(1+O(k^{-0.2})\bigr),\qquad
  \kappa_{ll'}(t,t'):=\frac{e^{\Lambda(\vartheta)-\vartheta_1t-\vartheta_2t'}}{2\pi\sqrt{\det\Sigma_\vartheta}} .
\end{equation}

\paragraph{Proof of (G1).} For near $l$, apply~\eqref{nc:eq-1d} to the events $|d_l|\le D_0$ and $d_l\in(-r_l,r_l]$, that
is, to $S_l$ in intervals centred at $t_l$ with half-lengths $D_0$ and $r_l\in[2,2\sqrt{12\ln k}]$. Both share
$\kappa_l(t_l)$, so $\Pr[|d_l|\le D_0]=(D_0/r_l)(1+O(k^{-0.2}))\Pr[d_l\in(-r_l,r_l]]$. For $l$ not near, Hoeffding's
inequality~\cite{M-Hoeffding} gives $\Pr[d_l\in(-r_l,r_l]]\le2\exp(-(\sigma_l\sqrt{12\ln k}-r_l)^2/(2\sigma_l^2))\le
k^{-6+o(1)}$. Summing over the at most $k^4$ gates gives (G1).

\paragraph{Proof of (G2).} Write $b'=\sum_{l\text{ near}}\beta_l$ with $\beta_l:=[|d_l|\le D_0]$. Then
\[
  \mathrm{Var}\,b'\le\mathbb{E}b'+\sum_{l\neq l'}\bigl(\Pr[\beta_l\beta_{l'}]-\Pr[\beta_l]\Pr[\beta_{l'}]\bigr),
\]
with the sum over near pairs. By~\eqref{nc:eq-1d} and~\eqref{nc:eq-2d} it suffices to show that
$\kappa_{ll'}(t,t')/(\kappa_l(t)\kappa_{l'}(t'))=1+O(\ln^{1.5}k/\sqrt k)$. The exponent of $\kappa_{ll'}$ is
$-\sup_\vartheta[\vartheta_1t+\vartheta_2t'-\Lambda(\vartheta)]$. The exponent of $\kappa_l\kappa_{l'}$ is
$-\sup_\vartheta[\vartheta_1t+\vartheta_2t'-\Lambda_l(\vartheta_1)-\Lambda_{l'}(\vartheta_2)]$. Both suprema are attained in
$\Theta_k$. There, with $\alpha_i:=\vartheta_1v_l(i)$ and $\beta_i:=\vartheta_2v_{l'}(i)$,
\[
  \bigl|\Lambda(\vartheta)-\Lambda_l(\vartheta_1)-\Lambda_{l'}(\vartheta_2)\bigr|
  =\Bigl|\sum_i\bigl(f(\alpha_i+\beta_i)-f(\alpha_i)-f(\beta_i)\bigr)\Bigr|,
\]
and Taylor's formula with $f''(0)=\frac14$ and $|f'''|\le0.1$ bounds this by
$|\vartheta_1\vartheta_2\ip{v_l}{v_{l'}}|/4+0.1\sum_i|\alpha_i\beta_i|(|\alpha_i|+|\beta_i|)$, which is $O(\ln^{1.5}k/\sqrt k)$ by (V2) and by the cubic sums in (V1), since
$|\alpha_i\beta_i|(|\alpha_i|+|\beta_i|)\le|\alpha_i|^3+|\beta_i|^3$. So the exponents differ by $O(\ln^{1.5}k/\sqrt k)$. Also
$\det\Sigma_\vartheta=(\Sigma_\vartheta)_{11}(\Sigma_\vartheta)_{22}(1-r_\vartheta^2)$ with $r_\vartheta=O(\sqrt{\ln k/k})$,
and $(\Sigma_\vartheta)_{11}=\sigma_l^2(1+O(\eta_k^2))$ at every point of $\Theta_k$. Hence
$\mathrm{Cov}(\beta_l,\beta_{l'})=O(k^{-0.2})\Pr[\beta_l]\Pr[\beta_{l'}]$ for all near pairs, which gives (G2). All
estimates use only (V1)--(V3) and nearness, so they hold for all $t\in\R^N$ simultaneously. \qed

\providecommand{\ENP}{\mathrm{E}^{\mathrm{NP}}}
\providecommand{\NTIME}{\mathrm{NTIME}}
\providecommand{\wpDec}{\mathrm{Dec}}
\providecommand{\wpAnet}{\mathcal{A}_{\mathrm{net}}}
\providecommand{\wpT}{\mathcal{T}}

\section{Wire lower bounds for \texorpdfstring{$\ENP$}{E-NP} against gates of large fan-in}\label{sec:wp}

Williams showed that satisfiability algorithms that beat exhaustive search yield circuit lower bounds~\cite{wp-Wil13,M-Williams}. The recent deterministic algorithms of~\cite{OAI:The-Exponential-Time-Hypothesis-is-False-October-25-2026} and~\cite{wp-Ant26} count the satisfying assignments of a $k$-CNF in time $2^{o(n)}$, and by~\cite[Corollary~1.4]{OAI:The-Exponential-Time-Hypothesis-is-False-October-25-2026} some language in $\ENP$ needs more than $cn\sqrt{\log n}$ fan-in-two gates for infinitely many $n$~\cite[Corollary~1.4]{OAI:The-Exponential-Time-Hypothesis-is-False-October-25-2026}. This section concerns circuits of unbounded depth whose gates compute arbitrary Boolean functions of large fan-in, such as threshold circuits with arbitrary weights. Since one gate of fan-in $N$ computes every function of $N$ variables, we bound the fan-in and count wires.

A circuit with arbitrary gates (Definition~\ref{def:wp-circuit}) has as many wires as the sum of the fan-ins of its gates, and fan-in at most $\varphi$ if no gate has more than $\varphi$ predecessors. The bounds concern one language $L\in\ENP$, the witness language of Williams's method as set up in the proof of~\cite[Corollary~1.4]{OAI:The-Exponential-Time-Hypothesis-is-False-October-25-2026} (Definition~\ref{def:wp-L}), and hold for infinitely many input lengths $N$. Logarithms are to base two.

\begin{theorem}[{using~\cite[Lemma~8, Theorems~A(a),(b) and~B]{wp-Ant26}}]\label{thm:wp-main}
\begin{enumerate}[label=\textup{(\alph*)}]
\item There is an absolute constant $c>0$ with the following property. Let $K$ be any function from $\N$ to the positive integers, computable or not, with $K(N)\to\infty$ and $K(N)\le N^{1/10}$ for $N\ge1$. Then for infinitely many $N$, no circuit with at most $cN\sqrt{\log K(N)}$ wires and fan-in at most $N/K(N)^8$ computes $L$ on $\{0,1\}^N$.
\item For every $C\ge1$ there is $\varepsilon_C>0$ such that, for infinitely many $N$, no circuit with at most $CN$ wires and fan-in at most $\varepsilon_CN$ computes $L$ on $\{0,1\}^N$.
\end{enumerate}
\end{theorem}

Bhattacharjee~\cite{wp-Bha26} proved wire lower bounds of this kind for a language in $\ENP$, at infinitely many lengths, from a parametrized form~\cite[Theorem~8.4]{wp-Bha26} of the contraction theorem of~\cite{OAI:The-Exponential-Time-Hypothesis-is-False-October-25-2026}. His circuits have arbitrary gates of fan-in at most $F$ and, besides, threshold, exact, modular and symmetric gates of any fan-in with integer weights of at most $\beta$ bits~\cite[Definition~8.1]{wp-Bha26}. For $F=\beta=N^{1-\delta}$ he obtains more than $c(\delta)N\sqrt{\log N}$ wires~\cite[Theorem~11.6 and Corollary~11.7]{wp-Bha26}, and for $F=\beta=N/(\log N)^a$, for every fixed $a>1$, more than $c_aN\sqrt{\log\log N}$ wires~\cite[Proposition~11.9]{wp-Bha26}. At these fan-ins his results are therefore stronger, and part~(a) gives bounds of the same order for $K(N)=N^{\Theta(1)}$ and for $K(N)=(\log N)^{a/8}$ with $a>1$. Between fan-in $N/(\log N)^a$ and fan-in $N/b$, for a constant $b$, his method for $\ENP$ gives no superlinear bound~\cite[Section~14.3]{wp-Bha26}. Part~(a) for $K(N)\le(\log N)^{1/8}$, for example $cN\sqrt{\log\log\log N}$ wires at fan-in $N/(\log\log N)^8$, and part~(b) lie in this range and go beyond his results for $\ENP$; for part~(a) this is because his Proposition~11.9 needs fan-in $N/(\log N)^a$ with $a>1$. For the larger class $\mathsf{S_2E}$, his Theorem~13.5 gives, for each fan-in bound $F$ computable in time $2^{O(N)}$ with $4\log N\le F\le N$, a language that needs more than $(F-2)2^{N-F}$ wires at every large length~\cite[Theorem~13.5]{wp-Bha26}.

Since threshold gates, symmetric gates and $\MOD_m$ gates compute particular Boolean functions, Theorem~\ref{thm:wp-main} applies to threshold circuits with arbitrary weights, and to circuits over any mixture of these and arbitrary gates, of any depth. For gates whose fan-in-two complexity is linear in their fan-in, such as all symmetric gates~\cite{wp-DKKY10}, \cite[Corollary~1.4]{OAI:The-Exponential-Time-Hypothesis-is-False-October-25-2026} already gives wire bounds of order $N\sqrt{\log N}$ at every fan-in, and Theorem~\ref{thm:wp-main} adds nothing for them. A threshold gate of fan-in $f$ has integer weights of $O(f\log f)$ bits~\cite{wp-Mur71}, hence a fan-in-two circuit with $O(f^2\log f)$ gates, while most threshold functions of $f$ variables need $\Omega(f^2/\log f)$ such gates, since there are $2^{(1+o(1))f^2}$ of them~\cite{wp-Zue89}. For threshold gates and arbitrary gates, simulation by fan-in-two gates therefore loses a factor that grows with the fan-in, and the bounds of Theorem~\ref{thm:wp-main} do not follow from the fan-in-two bound by simulation.

Wu and Wang~\cite{wp-WW26} use the same witness language and the counting theorem for $k$-CNFs of~\cite{wp-Ant26} to show that a language in $\ENP$ needs more than $cm\sqrt{\log m}/\log\log m$ gates in circuits of unbounded-fan-in $\mathsf{AND}$ and $\mathsf{OR}$ gates, fan-in-two $\mathsf{XOR}$ gates and $\mathsf{NOT}$ gates~\cite[Theorem~1]{wp-WW26}. For such circuits this gate bound implies a wire bound of the same order at every fan-in, and our wire bounds already follow from~\cite[Corollary~1.4]{OAI:The-Exponential-Time-Hypothesis-is-False-October-25-2026}. With an extension of~\cite[Theorem~D.1]{OAI:The-Exponential-Time-Hypothesis-is-False-October-25-2026} to extension rings, they show that it needs $cm\sqrt{\log m}$ gates in fan-in-two circuits that may also contain $\mathsf{XOR}$ gates and symmetric gates of any fan-in within a budget~\cite[Theorem~2]{wp-WW26}. Their counting algorithms handle only $\mathsf{AND}$, $\mathsf{OR}$, $\mathsf{XOR}$ and symmetric constraints, so their results do not apply to threshold gates with arbitrary weights or to arbitrary gates of large fan-in. Conversely, our bounds need fan-in at most $N/K(N)^8$ and say nothing about the circuits of their Theorem~2. Strassle and Subercaseaux~\cite[Fact~1.3]{wp-SS26} state that the preprints give a $2^{O(n/\sqrt{\log n})}$-time algorithm for circuit-CSPs on $n$ variables with arity at most $n^{9/10}$ and constant density, attributing it to~\cite[Theorem~D.1]{OAI:The-Exponential-Time-Hypothesis-is-False-October-25-2026} and to~\cite[Lemma~8 and Theorem~A]{wp-Ant26}. Proposition~\ref{prop:wp-cost} below is an explicit form of the second route, in terms of the total and the maximum arity. Relative to an extension of the counting algorithm behind~\cite[Theorem~2]{wp-WW26}, Blair~\cite{wp-Bla26} shows that a language in $\ENP$ has, for infinitely many lengths $m$, no circuit with at most $cm\sqrt{\log m}$ noninput gates, of which at most $\delta m/\log m$ are threshold gates of arbitrary fan-in and weights and the others have fan-in two; that result counts gates and allows a few gates of unbounded fan-in, so it is incomparable with Theorem~\ref{thm:wp-main}.

\begin{remark}[The fan-in bound is needed]\label{rem:wp-fanin}
Let $N\ge3$ and $0\le t\le N-3$. Every $f:\{0,1\}^N\to\{0,1\}$ has a circuit with fan-in at most $N-t$ and at most $2^t(N-t)+3(2^t-1)\le2^t(N+3)$ wires. For each $a\in\{0,1\}^t$, one gate of fan-in $N-t$ computes $f(a,x_{t+1},\dots,x_N)$, and a complete binary tree of $2^t-1$ multiplexers of fan-in three, the one at distance $j-1$ from the root reading $x_j$, selects the right gate. So a lower bound of $M\ge N+3$ wires at an integer fan-in $\varphi\ge3$ needs $\varphi<N-\log(M/(N+3))$. For part~(a) of Theorem~\ref{thm:wp-main} this means fan-in below $N-\frac12\log\log K(N)+O(1)$.
\end{remark}

\emph{The idea.} The test circuits of Williams's method inherit the gates of the guessed circuit, so we need a counting algorithm for circuits with arbitrary gates. We encode a circuit as a constraint satisfaction problem with one constraint per gate, given by its truth table (Lemma~\ref{lem:wp-csp}), and use the network form of the algorithm of~\cite[Lemma~8 and Theorem~A]{wp-Ant26}. In the exponent, the coefficient of the total arity is $2e_\ell=O(1/\sqrt{\log K_\ell})$, and the maximum arity $r$ contributes a term of order $K^7r$, which is $O(N/K)$ at fan-in $N/K^8$; constant $K$ gives part~(b). The machine guesses the level $\ell$ with the circuit and runs under a clock, so $K(N)$ need not be computable.

\subsection{Circuits, constraints and the results used}\label{subsec:wp-prelim}

\begin{definition}\label{def:wp-circuit}
A \emph{circuit} $F$ on $q$ inputs is a directed acyclic graph whose nodes are $q$ input nodes and a set of gates. Each gate $v$ has a fan-in $d_v\ge1$, an ordered tuple $(u_1,\dots,u_{d_v})$ of distinct nodes, its predecessors, and a function $G_v:\{0,1\}^{d_v}\to\{0,1\}$. One node is the output. On $x\in\{0,1\}^q$ the nodes are evaluated in a topological order, and $F(x)$ is the value of the output. The number of \emph{wires} of $F$ is $w(F)=\sum_vd_v$, and $|F|$ denotes the number of gates. The circuit has \emph{fan-in at most $\varphi$} if $d_v\le\varphi$ for every gate $v$.
\end{definition}

Since every gate has fan-in at least one, $|F|\le w(F)$. A circuit $F$ with $q$ inputs, $w\ge1$ wires and fan-in at most $\varphi$ is described by the predecessor lists and the truth tables of its gates, which take at most
\begin{equation}\label{eq:wp-desc}
\sum_v\bigl(2^{d_v}+d_v\lceil\log(q+w+1)\rceil\bigr)+O(\log(q+w))\le 2^{\varphi+O(\log(q+w))}
\end{equation}
bits.

In constructions we also allow nodes that are the constants $0$ and $1$, and gates whose predecessors repeat. \emph{Normalizing} a circuit means the following. Substitute each constant into the function of every gate that reads it, which removes the corresponding predecessor. Merge repeated predecessors of a gate into one, restricting its function to the diagonal. A gate whose fan-in drops to zero becomes a constant, and we repeat. The result computes the same function, has no more wires and no larger fan-in, and either its output is a constant or it has no constant nodes and distinct predecessors at every gate. We call such circuits \emph{normalized}. Normalizing takes time polynomial in the length of the description.

\begin{definition}\label{def:wp-csp}
A \emph{circuit-CSP} $\Phi$ over variables $y_1,\dots,y_n$ is a list of constraints $(S_j,R_j)$, where $S_j$ is a nonempty tuple of distinct variables and $R_j:\{0,1\}^{|S_j|}\to\{0,1\}$ is given by its truth table. An assignment satisfies $\Phi$ if it satisfies every constraint, and $\#\Phi$ is the number of satisfying assignments. The \emph{total arity} is $\sigma(\Phi)=\sum_j|S_j|$, the \emph{maximum arity} is $r(\Phi)=\max_j|S_j|$, and $|\Phi|$ is the length of the description.
\end{definition}

\begin{lemma}\label{lem:wp-csp}
Let $F$ be a normalized circuit with $q$ inputs, $w$ wires, fan-in at most $\varphi$ and an output that is not constant. Let $\Phi_F$ have one variable $y_v$ for every node $v$, the constraint $\bigl((y_v,y_{u_1},\dots,y_{u_{d_v}}),\,[y_v=G_v(y_{u_1},\dots,y_{u_{d_v}})]\bigr)$ for every gate $v$ with predecessors $u_1,\dots,u_{d_v}$, and the constraint $((y_{\mathrm{out}}),[y_{\mathrm{out}}=1])$. Then:
\begin{enumerate}[label=\textup{(\roman*)}]
\item $\#\Phi_F=|\{x\in\{0,1\}^q:F(x)=1\}|$;
\item $\sigma(\Phi_F)=w+|F|+1\le2w+1$;
\item $r(\Phi_F)\le\varphi+1$, and the variables of each constraint are distinct;
\item $|\Phi_F|\le(q+w+2)^{O(1)}\bigl(1+\sum_v2^{d_v+1}\bigr)$, the sum over the gates $v$, and $\Phi_F$ is computable from $F$ in time polynomial in $|\Phi_F|$.
\end{enumerate}
\end{lemma}

\begin{proof}
The gate constraints force each $y_v$ to the value of $v$ on the input $x=(y_v)_{v\text{ input}}$, in topological order, and the last constraint keeps exactly the $x$ with $F(x)=1$. This gives~(i). The gate constraints have total arity $\sum_v(d_v+1)=w+|F|$, and $|F|\le w$, which gives~(ii). The predecessors of $v$ are distinct and different from $v$, which gives~(iii). Part~(iv) is immediate.
\end{proof}

\emph{Machine model.} The algorithms of~\cite{wp-Ant26} count operations on words long enough to hold an address, together with table queries~\cite[Section~3]{wp-Ant26}. The time hierarchy we use, however, is for multitape Turing machines. We fix a constant $\kappa\ge1$ such that every algorithm in that model that performs $T$ operations on an input of length at most $T$ is simulated by a deterministic multitape Turing machine within $T^\kappa$ steps, for all large $T$. Such a $\kappa$ exists by the standard simulation of random-access machines~\cite{wp-CR73}. Any fixed $\kappa$ only changes the constants $c$ and $\varepsilon_C$.

\emph{The results used.} We quote the results of~\cite{wp-Ant26} that we use, in the notation of their source. We rename two symbols to avoid clashes with our notation, as indicated.

\begin{cited}{Definition~2 of~\cite{wp-Ant26}}
Let $P,B,\tau\ge1$ be integers. A \emph{network} on $J$ with parameters $P,B,\tau$ consists of a finite set $J$ of nodes; for each node $a$, a finite set $S_a$ of settings and a function $W_a:S_a\to\Z$; and for each unordered pair $\{a,b\}$ of distinct nodes, a function $\Psi_{a,b}:S_a\times S_b\to\Z$ \textup{(}with $\Psi_{b,a}(z_b,z_a)=\Psi_{a,b}(z_a,z_b)$\textup{)}, an integer $c_{a,b}=c_{b,a}\ge0$, and a factorization $(f_{a,b},f_{b,a})$ of $\Psi_{a,b}$ through $c_{a,b}$ bits. The settings of each node $a$ are encoded as bit strings of one fixed length $P_a\le P$ \textup{(}we identify $S_a$ with a subset of $\{0,1\}^{P_a}$, so $|S_a|\le2^P$\textup{)}, and: \textup{(i)} $\sum_{b\in J\setminus\{a\}}c_{a,b}\le P$ for every $a\in J$; \textup{(ii)} all values of all $W_a,\Psi_{a,b},f_{a,b}$ are below $2^B$ in absolute value; \textup{(iii)} an algorithm receives $P,B$ and the numbers $P_a,c_{a,b}$ as input, and can decide membership in $S_a$ and compute any value of $W_a,\Psi_{a,b},f_{a,b}$ with at most $\tau$ operations.
\end{cited}

Here a factorization of $\Psi_{a,b}$ through $c_{a,b}$ bits is a pair of functions $f_{a,b}:S_a\times\{0,1\}^{c_{a,b}}\to\Z$ and $f_{b,a}:S_b\times\{0,1\}^{c_{a,b}}\to\Z$ with $\Psi_{a,b}(z_a,z_b)=\sum_{\theta}f_{a,b}(z_a,\theta)f_{b,a}(z_b,\theta)$~\cite[Definition~1]{wp-Ant26}. The \emph{value} of the network is
\[
Z=\sum_{z}\prod_{a\in J}W_a(z_a)\prod_{\{a,b\}\subseteq J}\Psi_{a,b}(z_a,z_b),
\]
the sum over all choices $z=(z_a)_{a\in J}$ of one setting $z_a\in S_a$ per node, and its \emph{total} is $U=2\sum_{\{a,b\}}c_{a,b}$. For integers $K\ge2$ and $\lambda,B\ge1$, the \emph{$(K,\lambda)$-clique} with tables $W_1,\dots,W_K$~\cite[Definition~3]{wp-Ant26} is the network on $[K]$ in which a setting $z_w$ of node $w$ is a tuple of strings $z_w(w')\in\{0,1\}^\lambda$, one for each $w'\ne w$, with $c_{w,w'}=\lambda$ and $\Psi_{w,w'}(z_w,z_{w'})=[z_w(w')=z_{w'}(w)]$, and the tables $W_w$ are arbitrary functions with $|W_w|<2^B$, which an algorithm queries at the cost of one operation each.

\begin{cited}{Lemma~8 of~\cite{wp-Ant26}}
Let $K,g\ge2$ be integers and $0<\zeta\le1$. Take a network on $[g]$ with parameters $P,B,\tau$ and total $U$, and assume that \textup{(i)} $g=3K^8$ and $\zeta=1/(2K)$, or \textup{(ii)} $K$ divides $g$, $c_{a,b}\le P/g$ for all $a\ne b$, and $2\zeta^2g\ge K\ln(2gK)$. Put $\Lambda=\lceil(U+2\zeta gP)/K^2\rceil$ and $B'=\lceil2gP/K\rceil+g^2B$. If an algorithm outputs the value of every $(K,\Lambda)$-clique with $|W_w|<2^{B'}$ within $\wpT$ operations, then the value of the network is computed within $\bigl(K^g+\wpT\cdot2^{2gP/K}\tau\bigr)\bigl(g(P+B)\bigr)^{C_1}$ operations, by one procedure, the same for all $K,g,\zeta$ and all networks, which calls that algorithm.
\end{cited}

Here $C_1$ is an absolute constant, and $\Lambda$ is called $L$ in~\cite{wp-Ant26}. We use only case~(i), in which $\Lambda=\lceil(U+gP/K)/K^2\rceil$.

\begin{cited}{Theorem~A(a),(b) of~\cite{wp-Ant26}}
Suppose that there are pieces with parameters $(\rho,c_{\mathrm B})$, and let $\alpha'=\log(1/\rho)$. Let $x_0\ge18$ be an integer with $2^{x_0}\ge c_{\mathrm B}+5$, and for $\ell\ge0$ let
\[
K_0=2^{x_0},\quad \zeta_\ell=2^{-\ell-5},\quad g_\ell=2^{3\ell+x_0}K_\ell,\quad K_{\ell+1}=g_\ell^2,\quad e_0=\tfrac12,\quad e_{\ell+1}=(\rho+3\zeta_\ell)e_\ell+3/K_\ell.
\]
\textup{(a)} $\log K_\ell=(3x_0+6)2^\ell-6\ell-2x_0-6$, so $K_\ell<K_{\ell+1}\le K_\ell^{10}$; and $\frac12\rho^\ell\le e_\ell\le0.85\rho^\ell$, where $\rho^\ell\le((3x_0+6)/\log K_\ell)^{\alpha'}$.
\textup{(b)} One deterministic algorithm, given $\ell\ge0$, $\lambda,B\ge1$ and query access to tables with $|W_w|<2^B$, outputs the value of the $(K_\ell,\lambda)$-clique within $2^{e_\ell K_\ell^2\lambda}\bigl(K_\ell(\lambda+B)\bigr)^{C_0K_\ell^2}$ operations.
\end{cited}

Here $C_0$ depends only on $c_{\mathrm B}$, which is called $c$ in~\cite{wp-Ant26}. Pieces are defined in~\cite[Definition~7]{wp-Ant26}. We need only their existence:

\begin{cited}{Theorem~B of~\cite{wp-Ant26}}
There are pieces with parameters $(1/\sqrt2,c_{\mathrm B})$, for an absolute constant $c_{\mathrm B}$.
\end{cited}

We record what we use from these three results. Take $\rho=1/\sqrt2$, so that $\alpha'=1/2$, take $c_{\mathrm B}$ from Theorem~B of~\cite{wp-Ant26}, and let $x_0$ be the least integer with $x_0\ge18$ and $2^{x_0}\ge c_{\mathrm B}+5$. Then $x_0$, $C_0$ and
\begin{equation}\label{eq:wp-Ce}
C_e=0.85\sqrt{3x_0+6}
\end{equation}
are absolute constants, and for every $\ell\ge0$,
\begin{equation}\label{eq:wp-levels}
2^{18}\le K_0\le K_\ell<K_{\ell+1}\le K_\ell^{10},\qquad \tfrac12\,2^{-\ell/2}\le e_\ell\le\min\Bigl\{0.85,\ \frac{C_e}{\sqrt{\log K_\ell}}\Bigr\}.
\end{equation}
In particular $K_\ell\to\infty$ and $e_\ell\to0$. Since $\log K_\ell\ge2^\ell$, every $\ell$ with $K_\ell\le N$ satisfies $\ell\le\log\log N$.

We use no other result of~\cite{wp-Ant26}. The construction in Section~\ref{subsec:wp-framework} follows the exposition in the proof of~\cite[Corollary~1.4]{OAI:The-Exponential-Time-Hypothesis-is-False-October-25-2026}, which uses only~\cite{wp-Wil13,wp-JMV15,wp-Zak83} and no result of~\cite{OAI:The-Exponential-Time-Hypothesis-is-False-October-25-2026}.

\subsection{The witness-circuit framework}\label{subsec:wp-framework}

This subsection follows Williams's argument~\cite[Theorem~6.1]{wp-Wil13} with the local reduction of Jahanjou, Miles and Viola~\cite{wp-JMV15}, as written out in the proof of~\cite[Corollary~1.4]{OAI:The-Exponential-Time-Hypothesis-is-False-October-25-2026}. We change two things: the guessed circuits have arbitrary gates and are measured in wires, and the machine guesses a parameter of the satisfiability algorithm and runs it under a clock.

\begin{lemma}[\cite{wp-Wil13,wp-JMV15,wp-Zak83}; see the proof of~{\cite[Corollary~1.4]{OAI:The-Exponential-Time-Hypothesis-is-False-October-25-2026}}]\label{lem:wp-construction}
There are a unary language $H\in\NTIME(2^n)\setminus\NTIME(2^{n/2})$, for multitape Turing machines, and an integer $d\ge1$ with the following properties. For every large $n$ there are an integer $q=q(n)=n+O(\log n)$ and a circuit $\wpDec_n$ with $q$ inputs and $O(n)$ gates of fan-in two, computable from $1^n$ in time polynomial in $n$, whose outputs on $i\in\{0,1\}^q$ are three strings $v_1(i),v_2(i),v_3(i)\in\{0,1\}^{dn}$ and three bits $b_1(i),b_2(i),b_3(i)$. Let $\psi_n$ be the $3$-CNF over the variables $x_v$, $v\in\{0,1\}^{dn}$, whose clauses are $\lambda_1(i)\vee\lambda_2(i)\vee\lambda_3(i)$ for $i\in\{0,1\}^q$, where $\lambda_j(i)$ is $x_{v_j(i)}$ if $b_j(i)=1$ and $\neg x_{v_j(i)}$ if $b_j(i)=0$. Then $\psi_n$ is satisfiable if and only if $1^n\in H$.
\end{lemma}

\begin{proof}[Outline]
Žák's hierarchy theorem~\cite{wp-Zak83}, in the form of~\cite[Theorem~2.1]{wp-Wil13}, gives $H$. For large $n$, apply the local reduction of~\cite[Theorem~1 and Section~6]{wp-JMV15} with locality parameter $2$ to the machine for $H$ on $1^n$, with time allowance $2^nn^{O(1)}$. This gives $q=n+O(\log n)$ clause-index bits and a decoder whose output bits depend on a bounded number of index bits each, from which a fan-in-two circuit with $O(n)$ gates is built in polynomial time. Labels are padded to $dn$ bits. The details are in the proof of~\cite[Corollary~1.4]{OAI:The-Exponential-Time-Hypothesis-is-False-October-25-2026}.
\end{proof}

\begin{definition}\label{def:wp-L}
For $i\in\{0,1\}^{dn}$ with $n$ large and $\psi_n$ satisfiable, let $i\in L$ if $x_i$ is true in the lexicographically first satisfying assignment of $\psi_n$, with variables ordered by their labels. No other string is in $L$.
\end{definition}

The language $L$ is in $\ENP$: on an input of length $dn$, write out the $2^q$ clauses of $\psi_n$, ask the oracle whether $\psi_n$ is satisfiable, and find the first satisfying assignment one bit at a time by asking whether the current prefix followed by $0$ extends to a satisfying assignment. This takes at most $2^{dn}$ queries of length $2^{O(n)}$.

\begin{lemma}\label{lem:wp-test}
There are integers $\beta,k_0\ge1$ with the following property. For large $n$ and every circuit $E$ on $dn$ inputs, let $D_n^E$ be the normalization of the circuit on $q$ inputs that consists of $\wpDec_n$, three copies $E^{(1)},E^{(2)},E^{(3)}$ of $E$ in which the input nodes of $E^{(j)}$ are replaced by the output nodes of $\wpDec_n$ that compute $v_j(i)$, and a fan-in-two circuit with $O(1)$ gates that computes $\bigwedge_{j=1}^3\bigl(E^{(j)}\oplus b_j(i)\bigr)$. Then:
\begin{enumerate}[label=\textup{(\roman*)}]
\item $D_n^E(i)=1$ exactly when the clause with index $i$ is false under the assignment $x_v=E(v)$, so $D_n^E$ is unsatisfiable exactly when this assignment satisfies $\psi_n$;
\item $D_n^E$ has $q$ inputs, at most $3w(E)+\beta n$ wires and fan-in at most $\max\{2,\varphi\}$ if $E$ has fan-in at most $\varphi$;
\item $D_n^E$ is computable from $1^n$ and the description of $E$, of length $m_E$, within $(n+m_E)^{k_0}$ steps of a multitape Turing machine.
\end{enumerate}
\end{lemma}

\begin{proof}
The literal $\lambda_j(i)$ is false under $x_v=E(v)$ exactly when $E(v_j(i))\ne b_j(i)$, which gives~(i). Before normalization, the circuit has $w(\wpDec_n)+3w(E)+O(1)$ wires, and its gates outside the copies of $E$ have fan-in two. Normalization does not increase either quantity, which gives~(ii) with $\beta n\ge w(\wpDec_n)+O(1)$. Building the circuit and normalizing take polynomial time.
\end{proof}

The next lemma is the framework in the form we use.

\begin{lemma}\label{lem:wp-framework}
Let $\mathcal{A}$ be a deterministic multitape Turing machine whose inputs are pairs $(\ell,D)$ of a natural number $\ell$ and a normalized circuit $D$, and which, whenever it halts, correctly reports whether $D$ is satisfiable. Let $w^*,\varphi^*:\N\to\N$. Suppose that for every large $n$ there is $\ell_n\le n$ such that every circuit $E$ on $dn$ inputs with at most $w^*(n)$ wires and fan-in at most $\varphi^*(n)$ satisfies:
\begin{enumerate}[label=\textup{(\roman*)}]
\item $E$ has a description of at most $2^{n/4}$ bits;
\item checking the description of $E$, computing $D_n^E$ and running $\mathcal{A}$ on $(\ell_n,D_n^E)$ until it halts take at most $2^{0.49n}$ steps in total.
\end{enumerate}
Then, for infinitely many $n$, no circuit with at most $w^*(n)$ wires and fan-in at most $\varphi^*(n)$ computes $L$ on $\{0,1\}^{dn}$.
\end{lemma}

\begin{proof}
Suppose, to the contrary, that there is $n_0$ such that for every $n\ge n_0$ the hypotheses hold and some circuit $E_n$ with at most $w^*(n)$ wires and fan-in at most $\varphi^*(n)$ computes $L$ on $\{0,1\}^{dn}$. Consider the following nondeterministic multitape Turing machine $\mathcal M$. On an input that is not of the form $1^n$, it rejects. On $1^n$, it guesses $\ell\le n$ and a string of at most $2^{n/4}$ bits. Then, for at most $2^{0.49n}$ steps, it checks that the string describes a circuit $E$ on $dn$ inputs, computes $D_n^E$ and runs $\mathcal{A}$ on $(\ell,D_n^E)$. It accepts if this finishes within the $2^{0.49n}$ steps and $\mathcal{A}$ reports that $D_n^E$ is unsatisfiable, and it rejects otherwise.

If $1^n\notin H$, then $\psi_n$ is unsatisfiable by Lemma~\ref{lem:wp-construction}. So for every $E$ the assignment $x_v=E(v)$ falsifies a clause, $D_n^E$ is satisfiable by Lemma~\ref{lem:wp-test}(i), and $\mathcal{A}$ never reports otherwise. Hence $\mathcal M$ rejects. If $1^n\in H$ and $n\ge n_0$, then $\mathcal M$ can guess $\ell_n$ and $E_n$, by~(i). The assignment $x_v=E_n(v)$ is the lexicographically first satisfying assignment of $\psi_n$, so $D_n^{E_n}$ is unsatisfiable. By~(ii), the computation finishes within the clock, so $\mathcal M$ accepts.

The guess takes $O(2^{n/4})$ steps and the clocked phase $2^{0.49n}n^{O(1)}$ steps, so $\mathcal M$ runs in time $O(2^{n/2})$. With a finite table for the inputs of length below $n_0$, this places $H$ in $\NTIME(2^{n/2})$, a contradiction.
\end{proof}

\subsection{The network of a circuit-CSP and its cost}\label{subsec:wp-network}

We apply Lemma~8 of~\cite{wp-Ant26} to circuit-CSPs. The network below is that of~\cite[Section~6]{wp-Ant26} for $3$-CNFs, with constraints in place of clauses and a greedy choice of clusters, which accounts for constraints of large arity.

\begin{definition}\label{def:wp-network}
Let $\Phi$ be a circuit-CSP with total arity $\sigma\ge1$ and maximum arity $r$, and let $g\ge2$. An \emph{occurrence} is a pair $(j,k)$ of a constraint $(S_j,R_j)$ and a position $k$ of $S_j$. It is an occurrence of the variable in that position. Place the constraints into clusters $1,\dots,g$ in their order, closing the current cluster as soon as it holds at least $\lceil\sigma/g\rceil$ occurrences. For each variable, list its occurrences in some order. Consecutive pairs in this list are its \emph{tests}. The network $\mathcal N_g(\Phi)$ on $[g]$ is defined as follows.
\begin{itemize}
\item A setting $z_a$ of node $a$ is a bit string with one bit $z_a[o]$ for each occurrence $o$ in cluster $a$, and $S_a$ is the set of all such strings.
\item $W_a(z_a)=1$ if every constraint in cluster $a$ is satisfied by the bits at its occurrences and $z_a[o]=z_a[o']$ for every test $\{o,o'\}$ with both occurrences in cluster $a$. Otherwise $W_a(z_a)=0$.
\item For $a\ne b$, $c_{a,b}$ is the number of tests with one occurrence in cluster $a$ and the other in cluster $b$. In a fixed order of these tests, $z_a|_b$ lists the bits of $z_a$ at their occurrences in cluster $a$, and $\Psi_{a,b}(z_a,z_b)=[z_a|_b=z_b|_a]$, factorized by $f_{a,b}(z_a,\theta)=[z_a|_b=\theta]$.
\end{itemize}
\end{definition}

\begin{lemma}\label{lem:wp-network}
In Definition~\ref{def:wp-network}, every constraint is placed and every cluster holds fewer than $\lceil\sigma/g\rceil+r$ occurrences. After a preparation in time polynomial in $|\Phi|+g$, $\mathcal N_g(\Phi)$ is a network in the sense of~\cite[Definition~2]{wp-Ant26} with parameters
\[
P=2\bigl(\lceil\sigma/g\rceil+r\bigr),\qquad B=1,\qquad \tau\le A_\tau|\Phi|
\]
for an absolute constant $A_\tau$. Its total satisfies $U<2\sigma$, and $gP\le2(\sigma+g+gr)$. If $Z$ is its value and $n'$ variables of $\Phi$ occur in no constraint, then $\#\Phi=2^{n'}Z$.
\end{lemma}

\begin{proof}
A closed cluster holds at least $\lceil\sigma/g\rceil$ occurrences, so if all $g$ clusters close, they hold all $\sigma$ occurrences. Hence every constraint is placed. Before its last constraint was added, a cluster held fewer than $\lceil\sigma/g\rceil$ occurrences, and the last constraint added at most $r$. Clusters may be empty.

An occurrence lies in at most two tests, so $\sum_{b\ne a}c_{a,b}\le2P_a\le P$, where $P_a<\lceil\sigma/g\rceil+r$ is the number of occurrences in cluster $a$. This is condition~(i) of~\cite[Definition~2]{wp-Ant26}, and the settings of node $a$ have length $P_a\le P$. All values are $0$ or $1$, so $B=1$ suffices. After the preparation, which lists the occurrences of each cluster, the tests and the numbers $c_{a,b}$, a value of $W_a$ is computed by one lookup in the truth table of each constraint of cluster $a$ and one comparison for each test inside it, and a value of $\Psi_{a,b}$ or $f_{a,b}$ by $c_{a,b}$ comparisons. This gives $\tau\le A_\tau|\Phi|$. Each variable that occurs has one test fewer than occurrences, so there are at most $\sigma-1$ tests and $U\le2(\sigma-1)<2\sigma$. Finally, $gP=2g\lceil\sigma/g\rceil+2gr\le2(\sigma+g+gr)$.

Each test is checked exactly once, by some $W_a$ or by some $\Psi_{a,b}$. So a term of the value is $1$ exactly when, for each variable that occurs, all of its occurrences carry the same bit, and this common assignment satisfies every constraint. Otherwise the term is $0$. Hence $Z$ is the number of satisfying assignments of the variables that occur, and each extends in $2^{n'}$ ways.
\end{proof}

We use~\cite[Lemma~8, Theorems~A(b) and~B]{wp-Ant26}, the last to fix $x_0$ and the levels $K_\ell$. For $\ell\ge0$ let $\wpAnet(\ell,\cdot)$ be the following algorithm. Given a circuit-CSP $\Phi$ with $\sigma(\Phi)\ge1$, put $K=K_\ell$ and $g=3K^8$, build $\mathcal N_g(\Phi)$, compute its value $Z$ by the procedure of~\cite[Lemma~8]{wp-Ant26} in case~(i), with the algorithm of~\cite[Theorem~A(b)]{wp-Ant26} for level $\ell$ as the clique algorithm, and output $2^{n'}Z$. By Lemma~\ref{lem:wp-network}, $\wpAnet(\ell,\Phi)=\#\Phi$ for every $\ell$.

\begin{proposition}[{using~\cite[Lemma~8, Theorems~A(a),(b) and~B]{wp-Ant26}}]\label{prop:wp-cost}
There is an absolute constant $A\ge1$ such that, for every $\ell\ge0$ and every circuit-CSP $\Phi$ with total arity $\sigma\ge1$ and maximum arity $r$, $\wpAnet(\ell,\Phi)$ performs at most $2^{\mathcal E}$ operations, where, with $K=K_\ell$ and $e=e_\ell$,
\begin{equation}\label{eq:wp-cost}
\mathcal E= 2e\sigma+\frac{6\sigma}{K}+18K^7r+A\bigl(K^8\log K+K^2\log(\sigma+K)+\log|\Phi|\bigr).
\end{equation}
\end{proposition}

\begin{proof}
Let $P,B=1,\tau$ and $U$ be as in Lemma~\ref{lem:wp-network}, with $g=3K^8$ and $\zeta=1/(2K)$, so that $\Lambda=\lceil(U+gP/K)/K^2\rceil\ge1$ and $B'=\lceil2gP/K\rceil+g^2\ge1$. By~\cite[Theorem~A(b)]{wp-Ant26} with $\lambda=\Lambda$ and $B'$ in the role of $B$, we may take $\wpT=2^{eK^2\Lambda}(K(\Lambda+B'))^{C_0K^2}$ in~\cite[Lemma~8]{wp-Ant26}. The number of operations of the network evaluation is therefore at most
\[
\bigl(K^g+\wpT 2^{2gP/K}\tau\bigr)\bigl(g(P+1)\bigr)^{C_1}\le2^{1+g\log K+eK^2\Lambda+C_0K^2\log(K(\Lambda+B'))+2gP/K}\,\tau\,\bigl(g(P+1)\bigr)^{C_1}.
\]
We bound the terms. Since $e\le1$ by~\eqref{eq:wp-levels}, $U<2\sigma$ and $K^2\Lambda\le U+gP/K+K^2$, we get $eK^2\Lambda\le2e\sigma+gP/K+K^2$. With $gP\le2(\sigma+g+gr)$ and $g=3K^8$,
\[
eK^2\Lambda+\frac{2gP}{K}\le2e\sigma+\frac{3gP}{K}+K^2\le2e\sigma+\frac{6\sigma}{K}+18K^7r+18K^7+K^2.
\]
Further, $r\le\sigma$, so $\Lambda\le U+gP+1\le9g\sigma$ and $B'\le9g^2\sigma$, hence $\log(K(\Lambda+B'))\le\log(162K^{17}\sigma)=O(\log(\sigma+K))$. Similarly $\log(g(P+1))=O(\log(\sigma+K))$, and $\log\tau\le\log|\Phi|+O(1)$. Finally $g\log K=3K^8\log K$, and the preparation takes $(|\Phi|+g)^{O(1)}$ operations. Collecting terms, and using $K\ge2^{18}$ to absorb $18K^7+K^2+1$ into $K^8\log K$, gives~\eqref{eq:wp-cost}.
\end{proof}

\subsection{Proof of Theorem~\ref{thm:wp-main}}\label{subsec:wp-proof}

We use Lemma~8 and Theorems~A(a),(b) and~B of~\cite{wp-Ant26} throughout this subsection. Let $d$ be the integer of Lemma~\ref{lem:wp-construction}, let $\beta$ and $k_0$ be the integers of Lemma~\ref{lem:wp-test}, let $\kappa$ be as in the machine model above, and let $C_e$ be the constant~\eqref{eq:wp-Ce}.

Let $\mathcal A$ be the Turing machine that, on input $(\ell,D)$, answers directly if the output of $D$ is constant, and otherwise builds $\Phi_D$ by Lemma~\ref{lem:wp-csp}, simulates $\wpAnet(\ell,\Phi_D)$, and reports that $D$ is unsatisfiable exactly when $\#\Phi_D=0$. By Lemma~\ref{lem:wp-csp}(i), $\mathcal A$ always halts with the correct answer. Let $A$ be the constant of Proposition~\ref{prop:wp-cost}, enlarged once so that, by the machine model, Lemma~\ref{lem:wp-csp}(iv) and Proposition~\ref{prop:wp-cost}, the running time of $\mathcal A$ on $(\ell,D)$, including the construction of $\Phi_D$, is at most $2^{\kappa\mathcal E}$ for large $\mathcal E$, where $\mathcal E$ is given by~\eqref{eq:wp-cost} for $\Phi_D$. Note that $\mathcal A$ is the same machine in parts~(a) and~(b), for every choice of $K$ and $C$, so $L$ and the machine $\mathcal M$ of Lemma~\ref{lem:wp-framework} do not depend on them; only the infinite sets of lengths may differ.

\emph{Part (a).} Put
\[
c=\frac{1}{25\sqrt{10}\,\kappa\,C_e\,d}.
\]
This constant is absolute. Let $K$ be as in part~(a). For $n\ge1$ let $N=dn$, $w^*(n)=\lfloor cN\sqrt{\log K(N)}\rfloor$ and $\varphi^*(n)=\lfloor N/K(N)^8\rfloor$. We verify the hypotheses of Lemma~\ref{lem:wp-framework} for large $n$. Then Lemma~\ref{lem:wp-framework} gives part~(a), because the number of wires and the fan-in of a circuit are integers.

Since $K(N)\to\infty$, we have $K(N)\ge K_0$ for large $n$. Let $\ell_n$ be the largest $\ell$ with $K_\ell\le K(N)$, and write $\ell=\ell_n$. By~\eqref{eq:wp-levels} we have $\ell\le\log\log N\le n$ and
\[
K(N)^{1/10}<K_{\ell+1}^{1/10}\le K_\ell\le K(N),\qquad e_\ell\le\frac{C_e}{\sqrt{\log K_\ell}}<\frac{\sqrt{10}\,C_e}{\sqrt{\log K(N)}}.
\]
Let $E$ be a circuit on $dn$ inputs with at most $w^*(n)$ wires and fan-in at most $\varphi^*(n)$. Since $K(N)\le N^{1/10}$, we have $N^{1/5}-1\le\varphi^*(n)\le N/K(N)^8=o(n)$.

\emph{Hypothesis (i).} By~\eqref{eq:wp-desc}, the description of $E$ has at most $2^{\varphi^*(n)+O(\log n)}=2^{o(n)}$ bits, which is below $2^{n/4}$ for large $n$.

\emph{Hypothesis (ii).} By Lemma~\ref{lem:wp-test}(iii), computing $D=D_n^E$ takes $2^{o(n)}$ steps. Let $\Phi=\Phi_D$ (if the output of $D$ is constant, there is nothing more to do). By Lemmas~\ref{lem:wp-test}(ii) and~\ref{lem:wp-csp},
\[
\sigma\le2(3w^*(n)+\beta n)+1\le6cdn\sqrt{\log K(N)}+(2\beta+1)n,\qquad r\le\varphi^*(n)+1\le\frac{dn}{K(N)^8}+1,
\]
and $\log|\Phi|\le\varphi^*(n)+O(\log n)=o(n)$. We bound the terms of~\eqref{eq:wp-cost} with $K=K_\ell$ and $e=e_\ell$:
\begin{itemize}
\item the main term satisfies
\begin{align*}
2e\sigma&<\frac{2\sqrt{10}\,C_e}{\sqrt{\log K(N)}}\Bigl(6cdn\sqrt{\log K(N)}+(2\beta+1)n\Bigr)\\
&=12\sqrt{10}\,C_ecd\,n+\frac{2\sqrt{10}\,C_e(2\beta+1)\,n}{\sqrt{\log K(N)}}=\frac{12}{25\kappa}n+o(n);
\end{align*}
\item $6\sigma/K_\ell<6\sigma/K(N)^{1/10}=o(n)$, since $\sigma=O(n\sqrt{\log K(N)})$;
\item $18K_\ell^7r\le18K(N)^7\bigl(dn/K(N)^8+1\bigr)=18dn/K(N)+18K(N)^7=o(n)$;
\item $K_\ell^8\log K_\ell\le N^{4/5}\log N$, $K_\ell^2\log(\sigma+K_\ell)=O(N^{1/5}\log N)$ and $\log|\Phi|$ are $o(n)$.
\end{itemize}
Hence $\mathcal E\le\frac{12}{25\kappa}n+o(n)$, and running $\mathcal A$ on $(\ell_n,D)$ takes at most $2^{\kappa\mathcal E}\le2^{0.48n+o(n)}$ steps. Together with the construction of $D$, this is at most $2^{0.49n}$ for large $n$. This proves part~(a).

\emph{Part (b).} Fix $C\ge1$ and put $\Gamma=6Cd+2\beta+1$. By~\eqref{eq:wp-levels} we may fix a level $\ell=\ell(C)$ with
\[
e_\ell\le\frac{1}{40\kappa\Gamma},\qquad K_\ell\ge240\kappa\Gamma,\qquad K_\ell^7\ge\max\{A/7.2,\ k_0\},
\]
and we put
\[
\varepsilon_C=\frac{1}{720\,\kappa\,d\,K_\ell^7}.
\]
For $n\ge1$ let $N=dn$, $w^*(n)=CN$, $\varphi^*(n)=\lfloor\varepsilon_CN\rfloor$ and $\ell_n=\ell$. Let $E$ be a circuit on $dn$ inputs with at most $CN$ wires and fan-in at most $\varepsilon_CN$. Note that $\varepsilon_CN=n/(720\kappa K_\ell^7)\le n/720$.

\emph{Hypothesis (i).} By~\eqref{eq:wp-desc}, the description of $E$ has at most $2^{\varepsilon_CN+O(\log n)}\le2^{n/4}$ bits for large $n$.

\emph{Hypothesis (ii).} Since $K_\ell^7\ge k_0$, computing $D=D_n^E$ takes at most $2^{k_0\varepsilon_CN+O(\log n)}\le2^{n/720+O(\log n)}$ steps. For $\Phi=\Phi_D$ we have $\sigma\le2(3CN+\beta n)+1\le\Gamma n$, $r\le\max\{2,\varepsilon_CN\}+1\le\varepsilon_Cdn+3$ and $\log|\Phi|\le\varepsilon_Cdn+O(\log n)$. With $K=K_\ell$ and $e=e_\ell$,
\begin{itemize}
\item $2e\sigma\le2\Gamma n/(40\kappa\Gamma)=n/(20\kappa)$;
\item $6\sigma/K_\ell\le6\Gamma n/(240\kappa\Gamma)=n/(40\kappa)$;
\item $18K_\ell^7r\le18K_\ell^7\varepsilon_Cdn+54K_\ell^7=n/(40\kappa)+O(1)$;
\item $A\log|\Phi|\le A\varepsilon_Cdn+O(\log n)=An/(720\kappa K_\ell^7)+O(\log n)\le n/(100\kappa)+O(\log n)$, since $K_\ell^7\ge A/7.2$;
\item $K_\ell^8\log K_\ell$ and $K_\ell^2\log(\sigma+K_\ell)$ are $O(\log n)$, since $\ell$ is fixed.
\end{itemize}
Hence $\mathcal E\le\bigl(\frac1{20}+\frac1{40}+\frac1{40}+\frac1{100}\bigr)\frac n\kappa+O(\log n)=\frac{0.11}{\kappa}n+O(\log n)$, and running $\mathcal A$ takes at most $2^{0.11n+O(\log n)}$ steps. With the construction of $D$, the total is at most $2^{0.49n}$ for large $n$, and Lemma~\ref{lem:wp-framework} gives part~(b).

\begin{remark}\label{rem:wp-scale}
Like the bounds of~\cite{wp-Ant26}, Theorem~\ref{thm:wp-main} is purely asymptotic: part~(a) needs $\log K(N)$ to be astronomically large, and $\varepsilon_C$ is doubly exponentially small in $\ell(C)$.
\end{remark}

\subsection{Limits of the method}\label{subsec:wp-limits}

At fan-in $\Theta(N)$ the proof meets an obstacle in the cost bound; this concerns the bound, not the actual running time of the algorithm. For the networks of Definition~\ref{def:wp-network}, with $K=K_\ell$ and $g=3K^8$, the bound that~\cite[Lemma~8]{wp-Ant26} in case~(i), with $\wpT$ from~\cite[Theorem~A(b)]{wp-Ant26}, gives is at least $\wpT\,2^{2gP/K}\ge2^{e_\ell U+12K_\ell^7r}$, because $\wpT\ge2^{e_\ell K_\ell^2\Lambda}\ge2^{e_\ell U}$ and $P\ge2r$; for any admissible value of $P$ it is at least $2^{e_\ell U+6K_\ell^7r}$, since the cluster that holds a constraint of arity $r$ has at least $r$ occurrences. A test circuit with a gate of fan-in $\eta N$, where $N=dn$ and $\eta>0$ is fixed, gives $r\ge\eta dn$, so for these networks the bound certifies fewer than $2^{n/2}$ operations only if $K_\ell^7<1/(24\eta d)$. Only finitely many levels qualify, and on them $e_\ell$ is bounded below by a positive constant, so the estimate~\eqref{eq:wp-cost}, which contains the term $2e_\ell\sigma$, certifies fewer than $2^{n/2}$ operations only for $\sigma=O(n)$, that is, for $O(N)$ wires. Part~(b) is therefore the best that our proof gives at linear fan-in. The framework also limits the fan-in by itself: the machine of Lemma~\ref{lem:wp-framework} guesses the truth tables of the gates, of $2^\varphi$ bits for a gate of fan-in $\varphi$, and it must run in time $o(2^n)$, so the fan-in must stay below $N/d-\omega(1)$. For $\ENP$, the range between fan-in $N/K(N)^8$ and fan-in $N-O(\log\log K(N))$ remains open. Finally, the wire bounds track the exponents of the counting algorithms: an algorithm that counts the satisfying assignments of the circuit-CSPs of Lemma~\ref{lem:wp-csp} in time $2^{O(\sigma/f(\sigma))}$, for constraints of the arities considered here and a suitably regular $f$, would give wire bounds of order $Nf(N)$ by the same proof.

\section{Open problems}\label{sec:conclusion}
The classical spectral points cannot replace the planar spectral point on which Theorems~A--D and~E(b) and Sections~\ref{thr:sec-modm-disj} and~\ref{modm:sec} rest (Remark~\ref{lin:rem-known}). Restricted to the corners of the unit square, the planar point is a spectral point on four sites that beats the trivial value on $C_{H_1}$. An explicit or classical such point would give a proof of the exponential $\SUM\circ\ETHR$ bounds for inner product modulo two that does not use~\cite{OAI:Euclidean-geometry-in-the-asymptotic-spectrum-of-tensors-November-24-2026}.

The disjointness exponent $(1+\sqrt{10})/4$ comes from a depth-four composition, not from the price of $R_k$ itself, which the swap method cannot determine (Proposition~\ref{lin:prop-sharp}). A price $P_{R_k}(1,1)\ge(2+\epsilon)\log_2N$ with $\epsilon>2\gamf$ would improve Theorem~C and the constants of Theorem~D.

In constant depth the exponents for $H_k$ in characteristic other than two, and for $R_k$, are $1+\Theta(1/d^2)$: Theorems~B and~C give the lower bounds, and Ye~\cite[Theorems~14.1 and~14.2]{ye26b} gives circuits with $d^{O(1)}N^{1+O(1/d^2)}$ wires, for all Kronecker products of square matrices. The constants are not known, for example in depth two, where the exponent lies between $(1+\sqrt2)/2$ and $1.378$ for $H_k$ and between $(1+\sqrt{10})/4$ and $1.1989$ for $R_k$ (Table~\ref{tab:bounds}). For semi-explicit matrices, bounds $n^{1+\Omega(1/d)}$ are known~\cite{lin-KV}.

The threshold reductions need an exact algebraic identity, so they do not reach $\THR\circ\THR$. For inner product modulo two of two $k$-bit strings, \cite{cn-146} proves by a different method that $\THR\circ\THR$ circuits need $2^{\Omega(k^{1/12})}$ gates, even to agree with the function on $51\%$ of the inputs. Are $2^{\Omega(k)}$ gates needed? The exponent $1/12$ there comes from the range of the top weights: performing the single division at each leaf of the decision tree of~\cite[Section~10]{cn-146} with blocks of constant size instead of the full block size reduces the cost of the leaves, and rebalancing the gap gives $2^{\Omega(k^{1/10})}$. If the top weights are at most $2^{\mathrm{poly}(k)}$, the inequality of~\cite[Theorem~10.1]{cn-146} already gives $2^{\Omega(k^{1/4}/\log^2k)}$. For $\ETHR\circ\ETHR$ and $\ETHR\circ\THR$, Williams~\cite{thr-Wil26b} proves exponential lower bounds for the complement of disjointness. For composite moduli over threshold gates of arbitrary weight, Section~\ref{modm:sec} gives stretched-exponential lower bounds for inner product modulo~$q$ whenever $q$ has a prime factor that does not divide the modulus, for every eliminable accepting set, and Section~\ref{thr:sec-modm-disj} gives exponential lower bounds in depth two for the complement of disjointness when the accepting set is a product under the Chinese remainder theorem, and for disjointness when it is the complement of one; the other two pairings have subexponential circuits (Remark~\ref{thr:rem-modm-disj}). For such $q$, do exponential lower bounds hold against $\MOD_6\circ\THR$? With accepting set $\{0\}$, Proposition~\ref{modm:prop-upper} gives linear size for $q\in\{2,3,6\}$ and polynomial size for the other $q=2^a3^b$; whether the latter need superlinear size is open (Remark~\ref{modm:rem}). With accepting set $\Z_6\setminus\{0\}$ and $q=2^a3^b$ with $6\mid q$, $\MOD_6\circ\THR$ circuits need $2^{\Omega(\sqrt k)}$ gates even for threshold gates of arbitrary weight (Theorem~\ref{modm:thm-compl}), and $2^{\Omega(k)}$ gates for bottom gates of bounded weight (Remark~\ref{M:rem-accept}(c)). For $q$ a power of $2$ or of~$3$, polynomial size suffices; for $q=2$ linear size suffices, since $3+3\sum_ix_iy_i$ is nonzero modulo~$6$ exactly when $\sum_ix_iy_i$ is even, and for the other such $q$ the question of superlinear size is again open. Theorem~M applies only to gates of bounded weight, and its proof does not extend to threshold gates of large weight: for $m$ with two distinct prime factors, the proof of the one-sided lemma (Theorem~\ref{M:thm-osl}) uses pairs of coordinates whose transposition leaves many pieces unchanged. A threshold gate is invariant under the transposition of two $x$-coordinates only if it has a representation in which the two weights are equal, so a generic threshold gate is invariant under no such transposition, and the proof does not apply to it.

\label{nc:sec-open}For parity tops and $q\ge3$, the families of flat gates without a bound beyond $k^{1.5}$ are of three kinds: ramp neighbourhoods with $y$-weights comparable to the $x$-weights ($\omega\approx k$) whose slope set is spread, for instance all slopes; ramp neighbourhoods with $L\ge k^{1-o(1)}$; and general flat directions. Arguments that only count inputs cannot certify more than $2k/\log_2(k^2)$ active gates per input (Remark~\ref{nc:rem-cap}), and families of small range are vacuous (Proposition~\ref{nc:prop-rank}). Two questions stand out. First, is there $\varepsilon>0$ such that every $\ncMT$ circuit for $\ncIP_q$ whose gates are threshold gates with $x$-directions $1$-close to cyclic ramps of arbitrary slopes, and with $y$-weights of at most $p$ ramp units, has $N\ge p^{1.5+\varepsilon}$? Theorem~\ref{nc:thm-FL} gives this for $y$-weights of at most $p^{1-\varepsilon}$ ramp units. Proposition~\ref{nc:prop-diag} gives it for slope sets in a bounded number of short dilated intervals whose dilation factors have generic offsets (Remark~\ref{nc:rem-FSpp}), but not for spread sets such as all slopes, because the stencil of $\Phi$ grows like $3^r$ with the number $r$ of operators. Which slope sets admit sparse products of operators $D_sE_s$ is a concrete question. When the $y$-weights exceed the range of the $x$-weights, a flip of $y_i$ can move the cut of a gate out of its increment range. The band of Lemma~\ref{nc:lem-RF} is then a full staircase, and the flip identity carries no local information. Second, is there $\varepsilon>0$ such that every $\ncMT$ circuit for $\ncIP_q$ with $Ck^{-1/2}$-flat $x$-directions has $N\ge k^{1.5+\varepsilon}$? Proposition~\ref{nc:prop-DMA} reduces this to a rigidity statement for sums of staircases. By Remark~\ref{nc:rem-cap}, a deterministic proof needs a structural property of the family, as in Theorems~\ref{nc:thm-FS}--\ref{nc:thm-FL}. For $\MOD_m$ tops, $m\ge3$, the ramp bounds hold under convention $(\not\equiv)$ (Section~\ref{ncm:sec}). Under $(\equiv)$ with $m\ge3$, arguments that see a single input only through the class of the swap matrix modulo additive matrices fail (Proposition~\ref{ncm:prop-B}); for random directions without additive gates and $q\ge3$, Theorem~\ref{ncm:thm-RDeq} holds, and for deterministic families only Theorem~\ref{nc:thm-DT} is known.

In unbounded depth, Theorem~E determines the complexity of Kronecker powers of invertible nonmonomial $q\times q$ matrices up to a factor $(\log N)^{o(1)}$, and Corollaries~\ref{unb:cor-kron} and~\ref{unb:cor-mixed} do the same for Kronecker products of such matrices, including products that mix $2\times2$ factors with and without a zero entry. Over fields of characteristic zero, Silva Ortiz~\cite{unb-Sil26} makes the $o(1)$ explicit for $H_k$: $C_K(H_k)\le 2^k\sqrt{k+1}\,2^{400\sqrt{(n+2)\log_2(n+2)}}$ with $n=\lfloor\log_2(k+1)\rfloor$, that is, $C_K(H_k)\le N\sqrt{\log N}\,2^{O(\sqrt{\log\log N\,\log\log\log N})}$, by sharpening one level of the recursive template of~\cite[Section~5]{OAI:The-logarithmic-exponent-of-finite-Fourier-transforms-November-24-2026} and letting the template grow with~$N$. The end of Section~\ref{unb:sec-upper} carries this rate over, with a constant depending on~$q$, to all Kronecker products of $k$ matrices in $K^{q\times q}$. Silva Ortiz also shows that every correct template of this kind on $A$ axes makes at least $\sqrt{A/2}$ calls per row~\cite[Theorem~1.7(1)]{unb-Sil26}. For Fourier transforms of finite abelian groups over $\mathbb C$, Alman~\cite{unb-Alm26c} shows that $O(N\sqrt{\log N})$ gates suffice, and Remark~\ref{unb:rem-alman} derives the same bound for Kronecker products of invertible nonmonomial $2\times2$ matrices over fields of characteristic zero. We do not know whether $O(N\sqrt{\log N})$ gates suffice for Kronecker powers of $q\times q$ matrices with $q\ge3$ in general, or over finite fields. Gladden~\cite{Gla26} shows that, over $\mathbb C$ and for large $N$, the $\Omega(N\sqrt{\log N})$ bound for the Fourier transform of a finite abelian group of order $N$ persists for $J$ such transforms computed together, even with a dense error of relative Frobenius norm below one: $\Omega(JN\sqrt{\log N})$ gates. Our lower bounds do not cover singular factors or Kronecker products of factors of different sizes, and robust and rigidity forms of them are known only for Kronecker products of $2\times2$ matrices with nonzero entries (Theorem~\ref{unb:thm-nondeg} and Corollary~\ref{unb:cor-rig-all}(b)). For shifting and multiplication, Section~\ref{unb:sec-shift} gives the logarithmic exponent $1/2$ only under variable-count Weak ETH, or when characteristic zero admits no ports. Can one prove superlinear lower bounds for Boolean circuits computing these functions without such an assumption? Do they have circuits of size $O(n\sqrt{\log n})$, or circuits of size $n(\log n)^{1/2+o(1)}$ and depth $O(\log n)$ (Remark~\ref{unb:rem-shiftopen})? For other explicit problems, unconditional lower bounds $n(\log n)^c$ with some $c>0$ are now known: for rearranging a list of words by a permutation that is part of the input, a problem in $\mathsf P$, against fan-in-two circuits of any depth~\cite{cn-139}, and for sorting, against circuits with arbitrary gates of any depth, with size measured by the number of wires~\cite{cn-145}. A manuscript posted by Williams~\cite{rrw-superlin} gives a diagonalization proof of a bound $\Omega(n(\log n)^{\gamma})$ for fan-in-two circuits and a language in linear space. These results do not cover shifting or multiplication. By Remark~\ref{unb:rem-shiftlookup}, the method of~\cite{cn-139} shows that at least one of two problems needs $n(\log n)^{\Omega(1)}$ gates: shifting and multiplication, or a batched table look-up, a problem in $\mathsf P$. Bounds of the second kind are what~\cite{cn-139} proves for rearrangement, so this gives no unconditional bound for shifting or multiplication. Over rings in which $30$ is a unit, Proposition~\ref{unb:prop-sc} computes subset convolution with $O_\varepsilon(2^nn^{3/2+\varepsilon})$ ring operations; over fields, $O_\varepsilon(2^nn^{1+\varepsilon})$ operations suffice~\cite[Theorem~5.1]{unb-Zha26}, and we do not know whether $2^nn^{1+o(1)}$ ring operations suffice over these rings. The rigidity bounds of Corollary~\ref{unb:cor-rig-all} exceed the classical bound $(n^2/r)\log(n/r)$ only when $2^{\sqrt{\log r}/8}$ exceeds a large multiple of $\log(n/r)$, that is, for $r\ge2^{C(\log\log n)^2}$, and they are far from Valiant's criterion $\mathcal R(\varepsilon n)\ge n^{1+\delta}$~\cite{unb-Val77}.

For circuits with arbitrary gates of large fan-in, the fan-ins not covered in Section~\ref{subsec:wp-limits} and Remark~\ref{rem:wp-fanin} remain open.

A further question concerns Theorem~M for accepting sets that are not eliminable; Theorem~\ref{M:thm-elim} covers the eliminable ones. The others contain a mixed core, such as $A=\{0,1\}\subseteq\Z_6$, and for $\AND$ bottom gates they lead to the weak-degree question of Tardos and Barrington~\cite{Mo-TB} (Remark~\ref{M:rem-accept}). For the one-party analogue, Theorem~\ref{Mo:thm}, Remark~\ref{M:rem-accept} settles $m=6$ with bottom modulus~$2$, and with bottom modulus~$3$ except for the six cyclic intervals of Theorem~\ref{Mo:thm-cyclic}, where the bound is $2^{\Omega(\sqrt n)}$. Tanaka's bound~\cite{Mo-Tan26} (Section~\ref{Mo:sec}) covers these six cases and every bottom modulus $2^c$ or $3^c$ below $\MOD_6$. Remark~\ref{Mo:rem-elim} outlines how Theorem~\ref{Mo:thm} extends to every eliminable accepting set. For accepting sets that are not eliminable, two cases remain open: bottom moduli that are not prime powers, such as $\MOD_6\circ\MOD_6$, and prime-power bottom moduli $p^c$ below top moduli with at least two prime factors other than~$p$, such as $\MOD_6\circ\MOD_5$ and $\MOD_{15}\circ\MOD_2$. Section~\ref{Mo:sec-further} gives exponential bounds for $\MOD_6\circ\MOD_6$ circuits whose bottom weights have small rank modulo~$2$ or modulo~$3$. For every accepting set, Song~\cite{Mo-Son26} proves polynomial bounds: $\MOD_6\circ\MOD_6$ circuits, even with bottom gates that are integer-valued functions of an affine form modulo~$6$, need $\Omega(n^2/\log^4n)$ bottom gates and $\Omega(n^3/\log^4n)$ wires to compute a nonconstant test of the Hamming weight modulo a fixed $d$ coprime to~$6$, such as $\MOD_5$. For depth-two modulo-six circuits with arbitrary accepting sets, \cite{Mo-Son26b} improves these bounds to $\Omega(n^2/\log^2n)$ bottom gates and $\Omega(n^3/\log^2n)$ wires. These bounds include accepting sets that are not eliminable, such as $\{0,1,2\}$. As noted in Section~\ref{Mo:sec}, Theorem~\ref{Mo:thm} removes the prime-power restriction on the top modulus in~\cite{M-KP}. Its proof replaces the decomposition of each cover over the values of $y$, which uses the two-party structure of $\mathrm{IP}_q$, by pieces that are periodic modulo $m'$. For $\AND$ in place of $\MOD_q$, with top accepting set $\{0\}$, a prime bottom modulus $p$ and $m$ having at least two prime factors other than $p$, the construction of~\cite[Section~7]{M-IKK}, recalled in Sections~\ref{Mo:sec} and~\ref{Mo:sec-and}, rules out such a bound. If the bottom modulus is a power of a prime dividing $m$ and $m$ has exactly one other prime factor, Theorem~\ref{Mo:thm-and} gives a bound $2^{n^{\Omega(1)}}$ for $\AND$ and $\mathsf{OR}$, for every accepting set.

\appendix
\section{Formal verification}\label{app:lean}

The Lean~4 development (Lean v4.35.0, Mathlib commit \texttt{56a0058}) contains 221 formal statements, all proved; 18 of them are additional statements, not results of the paper. The others cover Lemma~\ref{lin:lem-layer}, Theorem~M and Corollary~\ref{M:cor-cc0}, every numbered result of Sections~\ref{Mw:sec}, \ref{Mo:sec}, \ref{unb:sec}, \ref{tp:sec} and~\ref{sec:wp} except those listed in \texttt{FORMALIZATION.md}, and the results of Sections~\ref{lin:sec} and~\ref{thr:sec} listed there, among them Theorem~\ref{thr:thm-enp}; Theorem~\ref{app:thm-P} is formalized for its correctness and projection structure. Results of other works, a few lemmas of this paper whose proofs are not formalized, and steps at the level of algorithms and machines enter only as named hypotheses, that is, as explicit premises of the statements that use them, never as axioms; no result of~\cite{OAI:Euclidean-geometry-in-the-asymptotic-spectrum-of-tensors-November-24-2026} is stated. Sections~\ref{M:sec-elim}, \ref{Mo:sec-cyclic}, \ref{Mo:sec-and}, \ref{Mo:sec-further}, \ref{thr:sec-modm-disj} and~\ref{modm:sec}, and the extensions in Remarks~\ref{M:rem-accept} and~\ref{Mo:rem-elim}, are not formalized. For every theorem the axiom check reports no axioms other than \texttt{propext}, \texttt{Classical.choice} and \texttt{Quot.sound}. The development (\texttt{lean.tar.gz}) and \texttt{FORMALIZATION.md}, which gives the key from the results of the paper to the Lean statements, the named hypotheses with their sources and everything that is not formalized, are ancillary files of this submission and are archived at \url{https://doi.org/10.5281/zenodo.24753926}.

\section{A projection-structured reduction to 3SAT}\label{app:bsv}

Theorem~\ref{thr:thm-enp} uses a succinct reduction from nondeterministic time to 3SAT in which, after fixing the last $\ell_2=O(\log n+\log\log T)$ bits $\eta$ of a clause index $(\xi,\eta)$, which are $O(\log n)$ bits when $T=2^{O(n)}$, the variables of the clause are the index xored with strings that depend only on $\eta$. Ben-Sasson and Viola~\cite[Theorem~2.2]{thr-BSV14} state this reduction for general algorithms; their proof, building on~\cite{wp-JMV15}, is a sketch. This appendix proves the case of multitape Turing machines with $T$ a power of two, which is the case Theorem~\ref{thr:thm-enp} uses, following the outline of their sketch.

\paragraph{Model.} $M$ is a deterministic Turing machine with $k\ge1$ one-way infinite tapes over a finite alphabet $\Gamma\supseteq\{0,1,\#,\sqcup\}$; cells are numbered $0,1,2,\dots$, all heads start on cell~$0$ in state $q_0$, and a step reads the $k$ scanned symbols, applies $\delta_M\colon Q\times\Gamma^k\to Q\times\Gamma^k\times\{-1,0,1\}^k$, writes, and moves, where a head on cell~$0$ told to move by $-1$ stays. Tape~$1$ initially holds $x_0\cdots x_{n-1}\#y_0\cdots y_{T-1}$ followed by blanks; the other tapes are blank. The halting states $q_{\mathrm{acc}},q_{\mathrm{rej}}$ satisfy $\delta_M(q_h,a)=(q_h,a,0^k)$. $M$ runs in time $T=T(n)$ if after $T$ steps it is in a halting state on every input with $|x|=n$, $|y|=T$, and $M(x,y)$ accepts if that state is $q_{\mathrm{acc}}$. We assume that $T\ge\max(n,2)$ is a power of two computable from $n$ in time $\mathrm{poly}(n,\log T)$.

\begin{theorem}[{Multitape case of~\cite[Theorem~2.2]{thr-BSV14}}]\label{app:thm-P}
Let $M$ run in time $T$ as above and let $\ell_1=\log T$. There is $\ell_2=O(\log n+\log\log T)$, depending on $M$ and $n$ only, such that given $x\in\{0,1\}^n$ one can compute in time $\mathrm{poly}(n,\log T)$ circuits $S_i\colon\{0,1\}^{\ell_2}\to\{0,1\}^{\ell_1+\ell_2}$ and $b_i\colon\{0,1\}^{\ell_2}\to\{0,1\}$, $i=1,2,3$, of size $\mathrm{poly}(n,\log T)$, with the following property. Let $\varphi_x$ be the 3CNF on the variables $\{0,1\}^{\ell_1}\times\{0,1\}^{\ell_2}$ with $2^{\ell_1+\ell_2}$ clauses, in which clause $(\xi,\eta)$ has the literals on $V_i=(\xi,\eta)\oplus S_i(\eta)$, and an assignment $Y$ satisfies literal~$i$ if and only if $Y(V_i)\ne b_i(\eta)$. Then $\varphi_x$ is satisfiable if and only if $M(x,y)$ accepts for some $y\in\{0,1\}^T$.
\end{theorem}

\paragraph{Records.} A record is a bit string of fixed length $r=O(k\ell_1)$ with fields: a timestamp $\mathrm{ts}\in[0,T-1]$; state codes $q,q'$; and for each tape $i$ a position $\mathrm{pos}_i\in[0,T-1]$, symbol codes $\mathrm{rd}_i,\mathrm{wr}_i$, and a move code $\mathrm{mv}_i$ (unused codes are invalid). Record $t$ of a computation describes the state and positions before step~$t$, the symbols read and written and the moves at step $t$, and the state after it. Let $\mathrm{init}_1(p)$ be $x_p$ for $p<n$, $\#$ for $p=n$, ``any symbol in $\{0,1\}$'' for $n<p\le n+T$, and $\sqcup$ for $p>n+T$; let $\mathrm{init}_i(p)=\sqcup$ for $i\ge2$. All comparisons with $n$ and $n+T$ are exact integer comparisons. For records $A,B$ define:
\begin{itemize}
\item $\mathrm{WF}(A)$: all codes of $A$ are valid and $(q'(A),\mathrm{wr}(A),\mathrm{mv}(A))=\delta_M(q(A),\mathrm{rd}(A))$;
\item $\mathrm{STEP}(A,B)$: $q(B)=q'(A)$, and $\mathrm{pos}_i(B)$ is $\mathrm{pos}_i(A)+\mathrm{mv}_i(A)$ in the integers, except that $-1$ at $0$ gives $0$, and lies in $[0,T-1]$;
\item $\mathrm{INIT}(B)$: $q(B)=q_0$ and $\mathrm{pos}_i(B)=0$ for all $i$;
\item $\mathrm{TIME}(A,B)$: $\mathrm{WF}(A)\wedge\mathrm{WF}(B)$, and either $\mathrm{ts}(A)\ne T-1$, $\mathrm{ts}(B)=\mathrm{ts}(A)+1$ and $\mathrm{STEP}(A,B)$, or $\mathrm{ts}(A)=T-1$, $\mathrm{ts}(B)=0$, $\mathrm{INIT}(B)$ and $q'(A)=q_{\mathrm{acc}}$;
\item $\mathrm{RDOK}_i(B)$: $\mathrm{rd}_i(B)$ is allowed by $\mathrm{init}_i(\mathrm{pos}_i(B))$;
\item $\mathrm{MEM}_i(A,B)$, with $\mathrm{key}_i=(\mathrm{pos}_i,\mathrm{ts})$ ordered lexicographically: either $\mathrm{ts}(B)=0$ and $\mathrm{RDOK}_i(B)$, or $\mathrm{ts}(B)\ne0$, $\mathrm{key}_i(B)>\mathrm{key}_i(A)$, $\mathrm{rd}_i(B)=\mathrm{wr}_i(A)$ if $\mathrm{pos}_i(B)=\mathrm{pos}_i(A)$, and $\mathrm{RDOK}_i(B)$ otherwise.
\end{itemize}
Each of these predicates is computed by a circuit of fan-in-two gates and constant gates of size $\mathrm{poly}(n,\ell_1)$, written down from $(M,x,n,\ell_1)$ in time $\mathrm{poly}(n,\ell_1)$; the bits of $x$ appear only as values of constant gates in the multiplexer $\bigvee_{p<n}([\mathrm{pos}=p]\wedge x_p)$, so the shape of the circuit depends only on $(M,n,\ell_1)$.

\begin{lemma}[Trace lemma]\label{app:lem-trace}
For $x\in\{0,1\}^n$ the following are equivalent: (i) $M(x,y)$ accepts for some $y\in\{0,1\}^T$; (ii) there are records $R(\xi)$, $\xi\in\{0,1\}^{\ell_1}$, and permutations $\sigma_0,\dots,\sigma_k$ of $\{0,1\}^{\ell_1}$ with $\mathrm{TIME}(R(\xi),R(\sigma_0(\xi)))$ and $\mathrm{MEM}_i(R(\xi),R(\sigma_i(\xi)))$ for all $\xi$ and $i$.
\end{lemma}

\begin{proof}
(i)$\Rightarrow$(ii). Let $R(\xi)$ be record $t$ of the run, where $\xi$ is the binary expansion of $t$; let $\sigma_0$ map the column of time $t$ to that of time $t+1\bmod T$; and for tape $i$ let $\sigma_i$ map the column of each record to the column of its successor in $\mathrm{key}_i$ order (keys are distinct because timestamps are), and the column of the last record to that of the first. Writing $r_t$ for record $t$, positions satisfy $\mathrm{pos}_i(r_{t+1})\le t+1\le T-1$ for $t<T-1$. The record with timestamp $0$ has key $(0,0)$, so it comes first in every key order and reads the initial content of cell~$0$. A record that is not the first access to its cell reads what the previous access, its key-predecessor, wrote; a first access reads the initial content of its cell, which $\mathrm{init}_i$ allows: a bit of $y$ on a cell $n<p\le n+T$ of tape~$1$, and otherwise $x_p$, $\#$ or $\sqcup$. The state after $T$ steps is $q_{\mathrm{acc}}$, which gives the second branch of TIME. So all predicates hold.

(ii)$\Rightarrow$(i). Since $\mathrm{ts}(R(\sigma_0(\xi)))\equiv\mathrm{ts}(R(\xi))+1\pmod T$ and there are $T$ columns, $\sigma_0$ is a single $T$-cycle and the timestamps are a bijection onto $[0,T-1]$; write $r_t$ for the record with timestamp $t$. Every record is the first argument of a TIME check, so $\mathrm{WF}(r_t)$ for all $t$, $\mathrm{STEP}(r_t,r_{t+1})$ for $t<T-1$, $\mathrm{INIT}(r_0)$ and $q'(r_{T-1})=q_{\mathrm{acc}}$. Fix $i$ and let $s(R(\xi))=R(\sigma_i(\xi))$, a bijection on the records. Exactly one record $z^*$ has $\mathrm{ts}(s(z^*))=0$, and $\mathrm{key}_i(s(z))>\mathrm{key}_i(z)$ for all $z\ne z^*$. Order the records by key, $z_1<\dots<z_T$. Then $z_T=z^*$, and downward induction gives $s(z_j)=z_{j+1}$ for $j<T$; hence $s(z_T)=z_1$ and $\mathrm{ts}(z_1)=0$. MEM then gives $\mathrm{RDOK}_i(z_1)$, and for $j<T$ either $\mathrm{rd}_i(z_{j+1})=\mathrm{wr}_i(z_j)$ (same cell) or $\mathrm{RDOK}_i(z_{j+1})$. Let $y_p$ be the bit read by the earliest record accessing cell $n+1+p$ of tape~$1$ (it is the first of these records in key order, so $\mathrm{RDOK}_1$ makes its read a bit), and $0$ if there is none. By strong induction on $t$, the configuration of $M(x,y)$ at time $t$ has state $q(r_t)$ and positions $\mathrm{pos}_i(r_t)$, and scans $\mathrm{rd}_i(r_t)$; the state and positions follow from INIT, STEP and WF, and for the scanned symbol, the accesses to a cell $c=\mathrm{pos}_i(r_t)$ are consecutive in key order and sorted by time there. If $r_t$ is not the first of them, its key-predecessor is the previous access to $c$ in time, which by induction and WF wrote its $\mathrm{wr}_i$ on $c$, and this equals $\mathrm{rd}_i(r_t)$ by MEM. Otherwise its key-predecessor has a smaller position or $r_t=z_1$, so $\mathrm{RDOK}_i(r_t)$ holds and $r_t$ reads the initial content of $c$ in $M(x,y)$; for a free cell of tape~$1$ this is $y_p$ by the choice of $y$. By WF the records are the run of $M(x,y)$, which accepts.
\end{proof}

For $d\in\{0,\dots,\ell-1\}$ let $e_d\in\{0,1\}^\ell$ be the $d$-th unit vector, with coordinates $\xi=(\xi_0,\dots,\xi_{\ell-1})$. A \emph{layer of dimension $d$} on $\{0,1\}^\ell$ is a map $\tau(\xi)=\xi\oplus s(\xi)e_d$ with $s\colon\{0,1\}^\ell\to\{0,1\}$ and $s(\xi)=s(\xi\oplus e_d)$; it is an involution.

\begin{lemma}[Bene\v{s} routing]\label{app:lem-benes}
Let $\ell\ge1$, $\Lambda=2\ell-1$, $d_j=j$ for $j\le\ell-1$ and $d_j=2\ell-2-j$ for $j\ge\ell-1$. Every permutation $\sigma$ of $\{0,1\}^\ell$ equals $\tau_0\circ\tau_1\circ\dots\circ\tau_{\Lambda-1}$ for layers $\tau_j$ of dimension $d_j$.
\end{lemma}

\begin{proof}
Induction on $\ell$; for $\ell=1$, $\sigma$ is one layer. For $\ell\ge2$ we choose layers $\tau_{\mathrm{f}},\tau_{\mathrm{l}}$ of dimension $0$ with switch functions $b,a$ such that $\tau_{\mathrm{f}}\circ\sigma\circ\tau_{\mathrm{l}}$ preserves the coordinate $\xi_0$, that is, $a(\zeta)\oplus b(\sigma(\zeta))=\zeta_0\oplus\sigma(\zeta)_0$ for all $\zeta$. In the bipartite multigraph on input pairs $\{\zeta,\zeta\oplus e_0\}$ and output pairs, with an edge for each $\zeta$ from its input pair to the output pair of $\sigma(\zeta)$ labelled $\zeta_0\oplus\sigma(\zeta)_0$, every node has degree two, so the components are even cycles; on a component with $m$ input and $m$ output pairs both elements of every pair occur, so the labels sum to $m+m\equiv0$, and $a,b$ exist (fix $a$ on one input pair of each cycle and propagate around it). The permutation $\pi=\tau_{\mathrm{f}}\circ\sigma\circ\tau_{\mathrm{l}}$ maps each half $H_c=\{\xi:\xi_0=c\}$, $c\in\{0,1\}$, to itself. Identify $H_c$ with $\{0,1\}^{\ell-1}$ by deleting $\xi_0$. Then the middle dimensions $d_1,\dots,d_{\Lambda-2}=1,\dots,\ell-1,\dots,1$ become the sequence for $\ell-1$, and by induction $\pi$ restricted to $H_c$ is a composition of layers of these dimensions. Layers of dimension $\ge1$ do not mix the halves, so the half-layers glue into layers $\tau_1,\dots,\tau_{\Lambda-2}$ of $\{0,1\}^\ell$ with $\pi=\tau_1\circ\dots\circ\tau_{\Lambda-2}$. Since layers are involutions, $\sigma=\tau_{\mathrm{f}}\circ\pi\circ\tau_{\mathrm{l}}$, and $\tau_0=\tau_{\mathrm{f}}$, $\tau_{\Lambda-1}=\tau_{\mathrm{l}}$ complete the decomposition.
\end{proof}

\paragraph{The 3CNF formula.} Let $\Lambda=2\ell_1-1$ and $d_j$ as in Lemma~\ref{app:lem-benes}. Every column $\xi\in\{0,1\}^{\ell_1}$ carries the same list of $G=\mathrm{poly}(n,\ell_1)$ gates: free record bits $R_p$, $p\in\{0,\dots,r-1\}$, with $R(\xi)=(R_p(\xi))_p$; for each network $m\in\{0,\dots,k\}$ and layer $j\in\{0,\dots,\Lambda-1\}$ a free switch bit $W_{m,j}$ and multiplexers $U_{m,j+1,p}$ with $U_{m,0,p}=R_p$, $U_{m,j}(\xi)=(U_{m,j,p}(\xi))_p$, and intended semantics $U_{m,j+1,p}(\xi)=U_{m,j,p}(\xi\oplus e_{d_j})$ if $W_{m,j}(\xi)=1$ and $U_{m,j,p}(\xi)$ otherwise; and the gates of the fixed circuits computing $\mathrm{TIME}(R(\xi),U_{0,\Lambda}(\xi))$ and $\mathrm{MEM}_i(R(\xi),U_{i,\Lambda}(\xi))$, with output gates $O_0,\dots,O_k$. The per-column clause list consists of: for each multiplexer $u=U_{m,j+1,p}$, with $w=W_{m,j}$, $a=U_{m,j,p}$ in column $\xi$ and $z=U_{m,j,p}$ in column $\xi\oplus e_{d_j}$, the clauses $(w\vee\neg a\vee u)$, $(w\vee a\vee\neg u)$, $(\neg w\vee\neg z\vee u)$, $(\neg w\vee z\vee\neg u)$; for each switch the clauses $(w\vee\neg w')$, $(\neg w\vee w')$ with $w'$ the switch in column $\xi\oplus e_{d_j}$; the Tseitin clauses of the circuit gates, at most four of width at most three each, a constant gate $g$ contributing $(g)$ if its value is $1$ and $(\neg g)$ if its value is $0$; and the unit clauses $(O_m)$. Its length $N_{\mathrm{cl}}\le4G+k+1$ and its variable pattern depend only on $(M,n,\ell_1)$; only the signs of the constant-gate clauses carry $x$. Let $\ell_2=\lceil\log_2\max(G,N_{\mathrm{cl}})\rceil$ and write the position $g\in\{0,\dots,G-1\}$ of a gate in the list and the position of a clause as $\ell_2$-bit binary numerals $\mathrm{enc}(g)$ and $\eta$. The variable $(\xi,\mathrm{enc}(g))$ is gate $g$ of column $\xi$; the variables $(\xi,\eta')$ with $\eta'\ge G$ are unused. Clause $(\xi,\eta)$ is the $\eta$-th clause of the list in column $\xi$ for $\eta<N_{\mathrm{cl}}$ (shorter clauses padded by repeating a literal), and the tautology $(v\vee\neg v\vee v)$ with $v=(\xi,\eta)$ otherwise. A variable $(\xi,\mathrm{enc}(g'))$ equals $(\xi,\eta)\oplus(0^{\ell_1},\eta\oplus\mathrm{enc}(g'))$ and a variable $(\xi\oplus e_d,\mathrm{enc}(g'))$ equals $(\xi,\eta)\oplus(e_d,\eta\oplus\mathrm{enc}(g'))$; since the gate, its type, its inputs, $d_j$ and the signs depend only on $\eta$, the clauses have the form of Theorem~\ref{app:thm-P}, where $b_i(\eta)=0$ if literal~$i$ of the $\eta$-th clause is positive and $b_i(\eta)=1$ if it is negated (the padding tautology has $b=(0,1,0)$), with $S_i$ and $b_i$ given by tables of $O(G)$ entries computable in time $\mathrm{poly}(n,\log T)$, and $\ell_2=O(\log n+\log\log T)$.

\begin{lemma}\label{app:lem-tseitin}
An assignment satisfies all multiplexer, switch, circuit and padding clauses if and only if every gate variable equals its value computed from the free inputs $R(\xi)$ and $W_{m,j}(\xi)$, and $W_{m,j}(\xi)=W_{m,j}(\xi\oplus e_{d_j})$ for all $m,j,\xi$. In that case $\tau_{m,j}(\xi)=\xi\oplus W_{m,j}(\xi)e_{d_j}$ is a layer of dimension $d_j$, and $U_{m,\Lambda}(\xi)=R(\sigma_m(\xi))$ for the permutation $\sigma_m=\tau_{m,0}\circ\dots\circ\tau_{m,\Lambda-1}$.
\end{lemma}

\begin{proof}
The four multiplexer clauses are equivalent to $u=(w\,?\,z:a)$, the Tseitin clauses to the gate equations, the switch clauses to consistency, and padding clauses are tautologies; induction along the acyclic order (layers $j=1,\dots,\Lambda$, then the circuits in topological order) gives the first claim. By induction on $j$, $U_{m,j}(\xi)=R(\tau_{m,0}\circ\dots\circ\tau_{m,j-1}(\xi))$.
\end{proof}

\begin{proof}[Proof of Theorem~\ref{app:thm-P}]
If $\varphi_x$ is satisfiable, Lemma~\ref{app:lem-tseitin} gives permutations $\sigma_m$ with $U_{m,\Lambda}(\xi)=R(\sigma_m(\xi))$, and the unit clauses give $\mathrm{TIME}(R(\xi),R(\sigma_0(\xi)))$ and $\mathrm{MEM}_i(R(\xi),R(\sigma_i(\xi)))$ for all $\xi$; Lemma~\ref{app:lem-trace} gives an accepting $y$. Conversely, if $M(x,y)$ accepts, Lemma~\ref{app:lem-trace} gives records and permutations, Lemma~\ref{app:lem-benes} writes each $\sigma_m$ as a composition of layers of dimensions $d_j$ whose switch functions define consistent $W_{m,j}$, and giving every gate its computed value and every unused variable the value $0$ satisfies all clauses by Lemma~\ref{app:lem-tseitin}, the outputs being $1$.
\end{proof}

\begin{lemma}\label{app:lem-verifier}
Let $L_0\subseteq1^*$ be decided by a nondeterministic multitape Turing machine $N_0$ in time $C_02^n$ for a constant $C_0$. There are a constant $c$ and a machine $M$ as above with $T=2^{n+c}$ such that $1^n\in L_0$ if and only if $M(1^n,y)$ accepts for some $y\in\{0,1\}^T$.
\end{lemma}

\begin{proof}
After a constant-factor simulation we may assume that $N_0$ uses one-way infinite tapes with heads starting on cell~$0$ and runs in time $C_0'2^n$. Let $\Delta\ge2$ bound the number of transitions available in any configuration and $b=\lceil\log_2\Delta\rceil$. $M$ copies $x$ to a work tape in $n$ steps, marking the symbol on cell~$0$ as a left-end marker (in the simulation a marked symbol is read as its unmarked version), and rewinds it in $n$ steps while the head on tape~$1$ moves to the first cell of $y$. It then simulates $N_0$ on further tapes, with the copy as input tape: for each step of $N_0$ it reads $b$ bits of $y$, moving right on tape~$1$, and applies the chosen transition, rejecting if the code is at least the number of transitions available at the current state and scanned symbols. When $N_0$ halts, $M$ enters the corresponding halting state. This takes at most $2n+(b+1)C_0'2^n+O(1)\le2^{n+c}$ steps, and reads $y$ only on cells up to $n+bC_0'2^n\le T-1$, so every choice sequence is available. Hence $1^n\in L_0$ if and only if some choice sequence makes $N_0$ accept, if and only if $M(1^n,y)$ accepts for some $y$; and since every path of $N_0$ halts within $C_0'2^n$ steps on every input, $M$ is in a halting state after $T$ steps on every input.
\end{proof}

\section*{Acknowledgements}
Generative AI tools were used to write code, run analyses and draft text; the author directed the work and takes full responsibility for its content.

\bibliographystyle{plain}
\bibliography{refs}

\begin{thebibliography}{100}

\bibitem{unb-AFKL19}
Peyman Afshani, Casper~Benjamin Freksen, Lior Kamma, and Kasper~Green Larsen.
\newblock Lower bounds for multiplication via network coding.
\newblock In {\em 46th International Colloquium on Automata, Languages, and
  Programming (ICALP 2019)}, volume 132 of {\em Leibniz International
  Proceedings in Informatics (LIPIcs)}, pages 10:1--10:12. Schloss Dagstuhl --
  Leibniz-Zentrum f{\"u}r Informatik, 2019.

\bibitem{lin-Alm21}
Josh Alman.
\newblock Kronecker products, low-depth circuits, and matrix rigidity.
\newblock In {\em Proceedings of the 53rd Annual ACM Symposium on Theory of
  Computing (STOC)}, 2021.
\newblock arXiv:2102.11992.

\bibitem{unb-Alm26}
Josh Alman.
\newblock Superlogarithmic-rank matrix rigidity for the {W}alsh--{H}adamard
  transform.
\newblock arXiv:2608.06592, 2026.

\bibitem{unb-AC19}
Josh Alman and Lijie Chen.
\newblock Efficient construction of rigid matrices using an {NP} oracle.
\newblock {\em SIAM Journal on Computing}, 54(4):FOCS19--102--FOCS19--134,
  2025.

\bibitem{lin-AGP23}
Josh Alman, Yunfeng Guan, and Ashwin Padaki.
\newblock Smaller low-depth circuits for {K}ronecker powers.
\newblock In {\em Proceedings of the 34th Annual ACM-SIAM Symposium on Discrete
  Algorithms (SODA)}, 2023.
\newblock arXiv:2211.05217.

\bibitem{thr-AL}
Josh Alman and Baitian Li.
\newblock Kronecker powers, orthogonal vectors, and the asymptotic spectrum.
\newblock arXiv:2509.14489v1, 2025.

\bibitem{lin-ALP26}
Josh Alman, Baitian Li, and Kevin Pratt.
\newblock The edge of the asymptotic spectrum of tensors.
\newblock arXiv:2604.01386, 2026.

\bibitem{unb-AL25}
Josh Alman and Jingxun Liang.
\newblock Low rank matrix rigidity: tight lower bounds and hardness
  amplification.
\newblock In {\em Proceedings of the 57th Annual ACM Symposium on Theory of
  Computing (STOC)}, pages 1383--1394, 2025.

\bibitem{unb-AW17}
Josh Alman and Ryan Williams.
\newblock Probabilistic rank and matrix rigidity.
\newblock In {\em Proceedings of the 49th Annual ACM Symposium on Theory of
  Computing (STOC)}, pages 641--652, 2017.

\bibitem{lin-AKW}
Noga Alon, Mauricio Karchmer, and Avi Wigderson.
\newblock Linear circuits over {GF}(2).
\newblock {\em SIAM Journal on Computing}, 19(6):1064--1067, 1990.

\bibitem{wp-Ant26}
{Anthropic}.
\newblock A $2^{o(n)}$ time algorithm for 3-{SAT}, 2026.
\newblock Preprint, October 26, 2026, hexagon:2610.00577v1,
  \url{https://github.com/anthropics/formal-math/blob/main/eth/paper.pdf}.

\bibitem{cn-139}
{Anthropic}.
\newblock P does not have circuits of linear size, 2026.
\newblock Crypto-notes, note 000139,
  \url{https://github.com/anthropics/crypto-notes/tree/main/notes/000139-p-needs-superlinear-circuits}.

\bibitem{cn-145}
{Anthropic}.
\newblock A superlinear lower bound for circuits with arbitrary gates, 2026.
\newblock Crypto-notes, note 000145,
  \url{https://github.com/anthropics/crypto-notes/tree/main/notes/000145-arbitrary-gates-superlinear-bound}.

\bibitem{cn-146}
{Anthropic}.
\newblock Inner product is hard for depth-two threshold circuits, 2026.
\newblock Crypto-notes, note 000146,
  \url{https://github.com/anthropics/crypto-notes/tree/main/notes/000146-inner-product-depth-two-threshold}.

\bibitem{nc-Azuma67}
Kazuoki Azuma.
\newblock Weighted sums of certain dependent random variables.
\newblock {\em T{\^o}hoku Mathematical Journal}, 19(3):357--367, 1967.

\bibitem{M-BBR}
David A.~Mix Barrington, Richard Beigel, and Steven Rudich.
\newblock Representing {B}oolean functions as polynomials modulo composite
  numbers.
\newblock {\em Computational Complexity}, 4(4):367--382, 1994.

\bibitem{M-BST}
David A.~Mix Barrington, Howard Straubing, and Denis Th{\'e}rien.
\newblock Non-uniform automata over groups.
\newblock {\em Information and Computation}, 89(2):109--132, 1990.

\bibitem{unb-BS83}
Walter Baur and Volker Strassen.
\newblock The complexity of partial derivatives.
\newblock {\em Theoretical Computer Science}, 22(3):317--330, 1983.

\bibitem{thr-BSV14}
Eli Ben-Sasson and Emanuele Viola.
\newblock Short {PCP}s with projection queries.
\newblock In {\em Automata, Languages, and Programming (ICALP 2014)}, Lecture
  Notes in Computer Science, pages 163--173. Springer, 2014.
\newblock Theorem numbers refer to the full version, ECCC TR14-017.

\bibitem{unb-BHPT20}
Amey Bhangale, Prahladh Harsha, Orr Paradise, and Avishay Tal.
\newblock Rigid matrices from rectangular {PCP}s.
\newblock {\em SIAM Journal on Computing}, 53(2):480--523, 2024.

\bibitem{tp-BGL06}
Nayantara Bhatnagar, Parikshit Gopalan, and Richard~J. Lipton.
\newblock Symmetric polynomials over {$\mathbb{Z}_m$} and simultaneous
  communication protocols.
\newblock {\em Journal of Computer and System Sciences}, 72(2):252--285, 2006.

\bibitem{wp-Bha26}
Deep Bhattacharjee.
\newblock Superlinear circuit lower bounds for element distinctness, 2026.
\newblock Preprints.org manuscript 202611.0576, version~4, December 2026,
  \url{https://github.com/anaxia-research/PvsNP}.

\bibitem{unb-BHKK07}
Andreas Bj{\"o}rklund, Thore Husfeldt, Petteri Kaski, and Mikko Koivisto.
\newblock Fourier meets {M}{\"o}bius: fast subset convolution.
\newblock In {\em Proceedings of the 39th Annual ACM Symposium on Theory of
  Computing (STOC)}, pages 67--74, 2007.

\bibitem{wp-Bla26}
Derek Blair.
\newblock A projection-{PCP} transfer for arbitrary-weight threshold
  exceptions, 2026.
\newblock Research report, December 2, 2026,
  \url{https://github.com/derekblair/math-proofs}, file
  \nolinkurl{research/reports/threshold-interface-exact-counting/PROJECTED-PCP-TRANSFER.md}.

\bibitem{tp-BLM}
St{\'e}phane Boucheron, G{\'a}bor Lugosi, and Pascal Massart.
\newblock {\em Concentration Inequalities: A Nonasymptotic Theory of
  Independence}.
\newblock Oxford University Press, 2013.

\bibitem{unb-BF15}
Joan Boyar and Magnus~Gausdal Find.
\newblock Cancellation-free circuits in unbounded and bounded depth.
\newblock {\em Theoretical Computer Science}, 590:17--26, 2015.

\bibitem{unb-BH26}
Mark Braverman and Zhongtian He.
\newblock The multiple unicast conjecture is false.
\newblock arXiv:2610.10108, October 2026.

\bibitem{lin-BT14}
David Bryant and Paul Tupper.
\newblock Diversities and the geometry of hypergraphs.
\newblock {\em Discrete Mathematics \& Theoretical Computer Science},
  16(2):1--20, 2014.

\bibitem{lin-BT24}
David Bryant and Paul Tupper.
\newblock Linear and sublinear diversities.
\newblock arXiv:2412.07092, 2024.

\bibitem{lin-BT12}
David Bryant and Paul~F. Tupper.
\newblock Hyperconvexity and tight-span theory for diversities.
\newblock {\em Advances in Mathematics}, 231(6):3172--3198, 2012.

\bibitem{unb-BL04}
Peter B{\"u}rgisser and Martin Lotz.
\newblock Lower bounds on the bounded coefficient complexity of bilinear maps.
\newblock {\em Journal of the ACM}, 51(3):464--482, 2004.

\bibitem{unb-CK91}
David~G. Cantor and Erich Kaltofen.
\newblock On fast multiplication of polynomials over arbitrary algebras.
\newblock {\em Acta Informatica}, 28(7):693--701, 1991.

\bibitem{cqw26}
Yang Cao, Haoran Qi, and Hanzhi Wang.
\newblock Separating {$\mathsf{PH}^{\mathrm{cc}}$} from
  {$\mathsf{PSPACE}^{\mathrm{cc}}$} via {Walsh--Hadamard} rigidity.
\newblock arXiv:2612.21418, 2026.
\newblock Version 1, 14 December 2026.

\bibitem{M-Caussinus}
Herv{\'e} Caussinus.
\newblock A note on a theorem of {B}arrington, {S}traubing and {T}h{\'e}rien.
\newblock {\em Information Processing Letters}, 58(1):31--33, 1996.

\bibitem{Mo-ChW}
Brynmor Chapman and R.~Ryan Williams.
\newblock Smaller {ACC}$^0$ circuits for symmetric functions.
\newblock In {\em 13th Innovations in Theoretical Computer Science Conference
  (ITCS 2022)}, volume 215 of {\em LIPIcs}, pages 38:1--38:19. Schloss Dagstuhl
  -- Leibniz-Zentrum f{\"u}r Informatik, 2022.

\bibitem{Mw-Chatterjee07}
Sourav Chatterjee.
\newblock Stein's method for concentration inequalities.
\newblock {\em Probability Theory and Related Fields}, 138(1--2):305--321,
  2007.

\bibitem{tp-Cha07}
Arkadev Chattopadhyay.
\newblock Discrepancy and the power of bottom fan-in in depth-three circuits.
\newblock In {\em Proceedings of the 48th Annual IEEE Symposium on Foundations
  of Computer Science (FOCS)}, pages 449--458, 2007.

\bibitem{tp-CGPT06}
Arkadev Chattopadhyay, Navin Goyal, Pavel Pudl{\'a}k, and Denis Th{\'e}rien.
\newblock Lower bounds for circuits with {MOD}$_m$ gates.
\newblock In {\em Proceedings of the 47th Annual IEEE Symposium on Foundations
  of Computer Science (FOCS)}, pages 709--718, 2006.

\bibitem{M-CW}
Arkadev Chattopadhyay and Avi Wigderson.
\newblock Linear systems over composite moduli.
\newblock In {\em Proceedings of the 50th Annual IEEE Symposium on Foundations
  of Computer Science (FOCS)}, pages 43--52, 2009.

\bibitem{unb-CL21}
Lijie Chen and Xin Lyu.
\newblock Inverse-exponential correlation bounds and extremely rigid matrices
  from a new derandomized {XOR} lemma.
\newblock In {\em Proceedings of the 53rd Annual ACM Symposium on Theory of
  Computing (STOC)}, pages 761--771, 2021.

\bibitem{M-ChenLyuWilliams}
Lijie Chen, Xin Lyu, and Ryan Williams.
\newblock Almost-everywhere circuit lower bounds from non-trivial
  derandomization.
\newblock In {\em Proceedings of the 61st IEEE Annual Symposium on Foundations
  of Computer Science (FOCS)}, pages 1--12, 2020.

\bibitem{lin-CTW26}
Lijie Chen, Avishay Tal, and Yichuan Wang.
\newblock Superquadratic lower bounds for depth-2 linear threshold circuits.
\newblock In {\em Proceedings of the 58th Annual ACM Symposium on Theory of
  Computing (STOC)}, pages 874--885, 2026.
\newblock ECCC TR26-039.

\bibitem{lin-CVZ}
Matthias Christandl, P{\'e}ter Vrana, and Jeroen Zuiddam.
\newblock Universal points in the asymptotic spectrum of tensors.
\newblock In {\em Proceedings of the 50th Annual ACM SIGACT Symposium on Theory
  of Computing (STOC)}, pages 289--296, 2018.

\bibitem{wp-CR73}
Stephen~A. Cook and Robert~A. Reckhow.
\newblock Time bounded random access machines.
\newblock {\em Journal of Computer and System Sciences}, 7(4):354--375, 1973.

\bibitem{unb-Cru26b}
Charlie Cruz.
\newblock Almost-everywhere circuit lower bounds for
  {$\mathrm{E}^{\mathrm{NP}}$} from sparse {3-SAT} algorithms.
\newblock Research note 02, November 23, 2026, revised November 25, 2026,
  GitHub repository \url{https://github.com/SeniorMars/ai-research}.

\bibitem{unb-Cru26}
Charlie Cruz.
\newblock Superlinear {XOR} circuit lower bounds and superlinear rigidity for
  an explicit matrix over {$\mathbb{F}_2$}.
\newblock Research note, November 24, 2026, revised November 25, 2026, GitHub
  repository \url{https://github.com/SeniorMars/ai-research}, file
  \nolinkurl{08-xor-circuit-lower-bound/xor-circuit-lower-bound.pdf}.
\newblock Accessed December 2, 2026.

\bibitem{unb-Cru26c}
Charlie Cruz.
\newblock Verifying a matrix transpose on tapes.
\newblock Research note 09, November 25, 2026, GitHub repository
  \url{https://github.com/SeniorMars/ai-research}.

\bibitem{wp-DKKY10}
Evgeny Demenkov, Arist Kojevnikov, Alexander~S. Kulikov, and Grigory
  Yaroslavtsev.
\newblock New upper bounds on the {B}oolean circuit complexity of symmetric
  functions.
\newblock {\em Information Processing Letters}, 110(7):264--267, 2010.

\bibitem{unb-DF26}
Ziyuan Dong and Xiang Fan.
\newblock A conditional superlinear gate lower bound for the quantum {F}ourier
  transform.
\newblock arXiv:2612.20597, 2026.
\newblock Version 1, 13 December 2026.

\bibitem{unb-DL20}
Zeev Dvir and Allen Liu.
\newblock Fourier and circulant matrices are not rigid.
\newblock {\em Theory of Computing}, 16(20):1--48, 2020.

\bibitem{tp-Esseen}
Carl-Gustav Esseen.
\newblock On the {K}olmogorov--{R}ogozin inequality for the concentration
  function.
\newblock {\em Zeitschrift f{\"u}r Wahrscheinlichkeitstheorie und verwandte
  Gebiete}, 5:210--216, 1966.

\bibitem{nc-FKLMSS01}
J{\"u}rgen Forster, Matthias Krause, Satyanarayana~V. Lokam, Rustam
  Mubarakzjanov, Niels Schmitt, and Hans~Ulrich Simon.
\newblock Relations between communication complexity, linear arrangements, and
  computational complexity.
\newblock In {\em FST TCS 2001: Foundations of Software Technology and
  Theoretical Computer Science}, volume 2245 of {\em Lecture Notes in Computer
  Science}, pages 171--182. Springer, 2001.

\bibitem{unb-Fri93}
Joel Friedman.
\newblock A note on matrix rigidity.
\newblock {\em Combinatorica}, 13(2):235--239, 1993.

\bibitem{Mo-FuFu}
Bin Fu and Yunhui Fu.
\newblock Exponential lower bounds for products of cubic polynomials over prime
  fields.
\newblock arXiv:2611.02385, 2026.
\newblock Version 1, 2 November 2026.

\bibitem{unb-GT18}
Oded Goldreich and Avishay Tal.
\newblock Matrix rigidity of random {T}oeplitz matrices.
\newblock {\em Computational Complexity}, 27(2):305--350, 2018.

\bibitem{M-Green}
Frederic Green.
\newblock A complex-number {F}ourier technique for lower bounds on the
  {Mod}-$m$ degree.
\newblock {\em Computational Complexity}, 9(1):16--38, 2000.

\bibitem{tp-GT91}
Hans~Dietmar Gr{\"o}ger and Gy{\"o}rgy Tur{\'a}n.
\newblock On linear decision trees computing {B}oolean functions.
\newblock In {\em Automata, Languages and Programming (ICALP 1991)}, volume 510
  of {\em Lecture Notes in Computer Science}, pages 707--718. Springer, 1991.

\bibitem{M-GT}
Vince Grolmusz and G{\'a}bor Tardos.
\newblock Lower bounds for ({MOD}$_p$-{MOD}$_m$) circuits.
\newblock {\em SIAM Journal on Computing}, 29(4):1209--1222, 2000.

\bibitem{nc-HMPST93}
Andr{\'a}s Hajnal, Wolfgang Maass, Pavel Pudl{\'a}k, M{\'a}rio Szegedy, and
  Gy{\"o}rgy Tur{\'a}n.
\newblock Threshold circuits of bounded depth.
\newblock {\em Journal of Computer and System Sciences}, 46(2):129--154, 1993.

\bibitem{thr-HMRSS26}
Lianna Hambardzumyan, Konstantin Myasnikov, Artur Riazanov, Morgan Shirley, and
  Adi Shraibman.
\newblock Spiky rank and its applications to rigidity and circuits.
\newblock arXiv:2602.23503, 2026.
\newblock Version 1, 26 February 2026.

\bibitem{M-HP}
Kristoffer~Arnsfelt Hansen and Vladimir~V. Podolskii.
\newblock Exact threshold circuits.
\newblock In {\em Proceedings of the 25th Annual IEEE Conference on
  Computational Complexity (CCC)}, pages 270--279, 2010.

\bibitem{M-Hoeffding}
Wassily Hoeffding.
\newblock Probability inequalities for sums of bounded random variables.
\newblock {\em Journal of the American Statistical Association},
  58(301):13--30, 1963.

\bibitem{nc-HSSV21}
Daniel Hsu, Clayton Sanford, Rocco~A. Servedio, and Emmanouil-Vasileios
  Vlatakis-Gkaragkounis.
\newblock On the approximation power of two-layer networks of random {ReLU}s.
\newblock In {\em Proceedings of the 34th Conference on Learning Theory
  (COLT)}, volume 134 of {\em Proceedings of Machine Learning Research}, pages
  2423--2461, 2021.

\bibitem{M-IKK}
Pawe{\l}~M. Idziak, Piotr Kawa{\l}ek, and Jacek Krzaczkowski.
\newblock Complexity of modular circuits.
\newblock In {\em Proceedings of the 37th Annual ACM/IEEE Symposium on Logic in
  Computer Science (LICS)}, pages 1--11, 2022.
\newblock arXiv:2106.02947; section numbers refer to this version.

\bibitem{wp-JMV15}
Hamid Jahanjou, Eric Miles, and Emanuele Viola.
\newblock Local reductions.
\newblock In {\em Proceedings of the 42nd International Colloquium on Automata,
  Languages, and Programming (ICALP)}, volume 9134 of {\em Lecture Notes in
  Computer Science}, pages 749--760, 2015.

\bibitem{lin-JS13}
Stasys Jukna and Igor Sergeev.
\newblock Complexity of linear {B}oolean operators.
\newblock {\em Foundations and Trends in Theoretical Computer Science},
  9(1):1--123, 2013.

\bibitem{lin-KW16}
Daniel~M. Kane and Ryan Williams.
\newblock Super-linear gate and super-quadratic wire lower bounds for depth-two
  and depth-three threshold circuits.
\newblock In {\em Proceedings of the 48th Annual ACM Symposium on Theory of
  Computing (STOC)}, pages 633--643, 2016.
\newblock arXiv:1511.07860.

\bibitem{Mo-Karam}
Thomas Karam.
\newblock Ranges of polynomials control degree ranks of {G}reen and {T}ao over
  finite prime fields.
\newblock {\em Proceedings of the Edinburgh Mathematical Society}, 2026.
\newblock doi:10.1017/S0013091526101382; arXiv:2305.11088.

\bibitem{unb-Kou08}
Ioannis Koutis.
\newblock Faster algebraic algorithms for path and packing problems.
\newblock In {\em Automata, Languages and Programming (ICALP)}, volume 5125 of
  {\em Lecture Notes in Computer Science}, pages 575--586, 2008.

\bibitem{M-KP}
Matthias Krause and Pavel Pudl{\'a}k.
\newblock On the computational power of depth-2 circuits with threshold and
  modulo gates.
\newblock {\em Theoretical Computer Science}, 174(1--2):137--156, 1997.

\bibitem{M-KW}
Matthias Krause and Stephan Waack.
\newblock Variation ranks of communication matrices and lower bounds for
  depth-two circuits having nearly symmetric gates with unbounded fan-in.
\newblock {\em Mathematical Systems Theory}, 28(6):553--564, 1995.

\bibitem{lin-KV}
Mrinal Kumar and Ben~Lee Volk.
\newblock Lower bounds for matrix factorization.
\newblock {\em Computational Complexity}, 30(1), 2021.
\newblock Article 6.

\bibitem{unb-LL04}
Zongpeng Li and Baochun Li.
\newblock Network coding: the case of multiple unicast sessions.
\newblock In {\em Proceedings of the 42nd Annual Allerton Conference on
  Communication, Control, and Computing}, 2004.

\bibitem{unb-Lok09}
Satyanarayana~V. Lokam.
\newblock Complexity lower bounds using linear algebra.
\newblock {\em Foundations and Trends in Theoretical Computer Science},
  4(1--2):1--155, 2009.

\bibitem{M-Lucas}
{\'E}douard Lucas.
\newblock Th{\'e}orie des fonctions num{\'e}riques simplement p{\'e}riodiques.
\newblock {\em American Journal of Mathematics}, 1:184--196, 197--240,
  289--321, 1878.
\newblock Published in three parts, in issues 2, 3 and 4 of volume 1.

\bibitem{M-MW}
Christoph Meinel and Stephan Waack.
\newblock The ``log rank'' conjecture for modular communication complexity.
\newblock {\em Computational Complexity}, 10(1):70--91, 2001.
\newblock Also available as ECCC Technical Report TR96-017, 1996.

\bibitem{unb-MIT26}
{MIT Hardness Group}, Josh Brunner, Erik~D. Demaine, Fabian Frei, Timothy
  Gomez, Markus Hecher, Jeffery Li, and Jayson Lynch.
\newblock {ETH} is dead, long live {SH}, 2026.
\newblock arXiv:2611.02650.

\bibitem{unb-Mor73}
Jacques Morgenstern.
\newblock Note on a lower bound on the linear complexity of the fast {F}ourier
  transform.
\newblock {\em Journal of the ACM}, 20(2):305--306, 1973.

\bibitem{wp-Mur71}
Saburo Muroga.
\newblock {\em Threshold Logic and Its Applications}.
\newblock Wiley-Interscience, New York, 1971.

\bibitem{M-MurrayWilliams}
Cody~D. Murray and Ryan Williams.
\newblock Circuit lower bounds for nondeterministic quasi-polytime from a new
  easy witness lemma.
\newblock {\em SIAM Journal on Computing}, 49(5):STOC18--300--STOC18--322,
  2020.

\bibitem{thr-Nag26b}
Dev Nag.
\newblock Almost-everywhere near-cubic gate lower bounds for {SYM}$\circ${THR}
  circuits.
\newblock Zenodo, version 3, October 29, 2026,
  \url{https://doi.org/10.5281/zenodo.23784263}.
\newblock Accessed December 2, 2026.

\bibitem{thr-Nag26}
Dev Nag.
\newblock Almost-everywhere near-cubic wire lower bounds for {SYM}$\circ${THR}
  and {THR}$\circ${THR}.
\newblock Electronic Colloquium on Computational Complexity, TR26-167, 2026.

\bibitem{nc-Nisan93}
Noam Nisan.
\newblock The communication complexity of threshold gates.
\newblock In {\em Combinatorics, Paul Erd{\H o}s is Eighty, Volume 1}, Bolyai
  Society Mathematical Studies, pages 301--315. J{\'a}nos Bolyai Mathematical
  Society, Budapest, 1993.

\bibitem{lin-Obu26}
Y.~Obuchi.
\newblock Bounded-depth linear circuits for finite {F}ourier transforms: every
  fixed depth needs {$N^{1+\Omega(1/d^2)}$} wires.
\newblock Research note, GitHub repository
  \url{https://github.com/ObuchiYuki/fourier-bounded-depth}, November 28, 2026,
  and Zenodo, November 29, 2026, \url{https://doi.org/10.5281/zenodo.24646305}.
\newblock Accessed December 2, 2026.

\bibitem{OAI:Circuit-lower-bounds-for-Hamiltonian-cycle-and-the-permanent-November-24-2026}
{OpenAI}.
\newblock {Circuit lower bounds for Hamiltonian cycle and the permanent}.
\newblock OpenAI Math Release preprint, November 24, 2026,
  \url{https://github.com/openai/math/blob/main/preprints/Circuit-lower-bounds-for-Hamiltonian-cycle-and-the-permanent-November-24-2026/paper.pdf}.

\bibitem{OAI:Euclidean-geometry-in-the-asymptotic-spectrum-of-tensors-November-24-2026}
{OpenAI}.
\newblock {Euclidean geometry in the asymptotic spectrum of tensors}.
\newblock OpenAI Math Release preprint, November 24, 2026,
  \url{https://github.com/openai/math/blob/main/preprints/Euclidean-geometry-in-the-asymptotic-spectrum-of-tensors-November-24-2026/paper.pdf}.

\bibitem{OAI:Finite-tensor-savings-and-exact-Fourier-circuits-September-25-2026}
{OpenAI}.
\newblock {Finite tensor savings and exact Fourier circuits}.
\newblock OpenAI Math Release preprint, September 25, 2026,
  \url{https://github.com/openai/math/blob/main/preprints/Finite-tensor-savings-and-exact-Fourier-circuits-September-25-2026/main.pdf}.

\bibitem{OAI:The-Exponential-Time-Hypothesis-is-False-October-25-2026}
{OpenAI}.
\newblock {The Exponential Time Hypothesis is false}.
\newblock OpenAI Math Release preprint, October 25, 2026,
  \url{https://github.com/openai/math/blob/main/preprints/The-Exponential-Time-Hypothesis-is-False-October-25-2026/paper.pdf}.

\bibitem{OAI:The-logarithmic-exponent-of-finite-Fourier-transforms-November-24-2026}
{OpenAI}.
\newblock {The logarithmic exponent of finite Fourier transforms}.
\newblock OpenAI Math Release preprint, November 24, 2026,
  \url{https://github.com/openai/math/blob/main/preprints/The-logarithmic-exponent-of-finite-Fourier-transforms-November-24-2026/paper.pdf}.

\bibitem{OAI:The-logarithmic-exponent-of-integer-multiplication-on-tapes-November-24-2026}
{OpenAI}.
\newblock {The logarithmic exponent of integer multiplication on tapes}.
\newblock OpenAI Math Release preprint, November 24, 2026,
  \url{https://github.com/openai/math/blob/main/preprints/The-logarithmic-exponent-of-integer-multiplication-on-tapes-November-24-2026/paper.pdf}.

\bibitem{OAI:The-matrix-multiplication-exponent-is-nine-fourths-November-24-2026}
{OpenAI}.
\newblock {The matrix multiplication exponent is nine fourths}.
\newblock OpenAI Math Release preprint, November 24, 2026,
  \url{https://github.com/openai/math/blob/main/preprints/The-matrix-multiplication-exponent-is-nine-fourths-November-24-2026/paper.pdf}.

\bibitem{M-Pag26}
Benedikt Pago.
\newblock Optimal lower bounds for symmetric modular circuits.
\newblock arXiv:2604.04760, 2026.

\bibitem{nc-Petrov75}
Valentin~V. Petrov.
\newblock {\em Sums of Independent Random Variables}, volume~82 of {\em
  Ergebnisse der Mathematik und ihrer Grenzgebiete}.
\newblock Springer-Verlag, Berlin, 1975.

\bibitem{unb-PF79}
Nicholas Pippenger and Michael~J. Fischer.
\newblock Relations among complexity measures.
\newblock {\em Journal of the ACM}, 26(2):361--381, 1979.

\bibitem{lin-RTS}
Jaikumar Radhakrishnan and Amnon Ta-Shma.
\newblock Bounds for dispersers, extractors, and depth-two superconcentrators.
\newblock {\em SIAM Journal on Discrete Mathematics}, 13(1):2--24, 2000.

\bibitem{unb-Ram20}
C.~Ramya.
\newblock Recent progress on matrix rigidity -- a survey.
\newblock arXiv:2009.09460, 2020.

\bibitem{M-Razborov}
A.~A. Razborov.
\newblock Lower bounds on the size of bounded depth circuits over a complete
  basis with logical addition.
\newblock {\em Mathematical Notes of the Academy of Sciences of the USSR},
  41(4):333--338, 1987.

\bibitem{tp-Rei26}
Christian Reitwie{\ss}ner.
\newblock Improved bounds for depth-two threshold circuits computing
  {A}ndreev's function.
\newblock Electronic Colloquium on Computational Complexity, TR26-330, 2026.

\bibitem{thr-ROS94}
Vwani~P. Roychowdhury, Alon Orlitsky, and Kai-Yeung Siu.
\newblock Lower bounds on threshold and related circuits via communication
  complexity.
\newblock {\em IEEE Transactions on Information Theory}, 40(2):467--474, 1994.

\bibitem{unb-SS71}
Arnold Sch{\"o}nhage and Volker Strassen.
\newblock Schnelle {M}ultiplikation gro{\ss}er {Z}ahlen.
\newblock {\em Computing}, 7:281--292, 1971.

\bibitem{thr-SFM78}
Joel~I. Seiferas, Michael~J. Fischer, and Albert~R. Meyer.
\newblock Separating nondeterministic time complexity classes.
\newblock {\em Journal of the ACM}, 25(1):146--167, 1978.

\bibitem{unb-Sel13}
Svetlana~N. Selezneva.
\newblock Lower bound on the complexity of finding polynomials of {B}oolean
  functions in the class of circuits with separated variables.
\newblock {\em Computational Mathematics and Modeling}, 24(1):146--152, 2013.

\bibitem{unb-Ser25}
Igor~S. Sergeev.
\newblock Lower bounds for additive complexity of linear operators and bilinear
  algorithms for matrix and polynomial multiplication over {GF}(2).
\newblock {\em Mathematical Notes}, 118(3--4):848--862, 2025.

\bibitem{nc-Shevtsova10}
Irina~G. Shevtsova.
\newblock An improvement of convergence rate estimates in the {L}yapunov
  theorem.
\newblock {\em Doklady Mathematics}, 82(3):862--864, 2010.

\bibitem{unb-SSS97}
M.~Amin Shokrollahi, Daniel~A. Spielman, and Volker Stemann.
\newblock A remark on matrix rigidity.
\newblock {\em Information Processing Letters}, 64(6):283--285, 1997.

\bibitem{unb-SY10}
Amir Shpilka and Amir Yehudayoff.
\newblock Arithmetic circuits: a survey of recent results and open questions.
\newblock {\em Foundations and Trends in Theoretical Computer Science},
  5(3--4):207--388, 2010.

\bibitem{unb-Sil26}
J.~Silva~Ortiz.
\newblock An explicit rate for the logarithmic exponent of the
  {W}alsh--{H}adamard transform.
\newblock Zenodo, version 2.0.0, November 27, 2026,
  \url{https://doi.org/10.5281/zenodo.24600561}; concept DOI
  10.5281/zenodo.24575295.
\newblock Accessed December 10, 2026.

\bibitem{M-Smolensky}
Roman Smolensky.
\newblock Algebraic methods in the theory of lower bounds for {B}oolean circuit
  complexity.
\newblock In {\em Proceedings of the 19th Annual ACM Symposium on Theory of
  Computing (STOC)}, pages 77--82, 1987.

\bibitem{unb-SH90}
Richard~E. Stearns and Harry~B. Hunt, III.
\newblock Power indices and easier hard problems.
\newblock {\em Mathematical Systems Theory}, 23:209--225, 1990.

\bibitem{unb-Str73}
Volker Strassen.
\newblock Die {B}erechnungskomplexit{\"a}t von elementarsymmetrischen
  {F}unktionen und von {I}nterpolationskoeffizienten.
\newblock {\em Numerische Mathematik}, 20(3):238--251, 1973.

\bibitem{lin-Strassen}
Volker Strassen.
\newblock The asymptotic spectrum of tensors.
\newblock {\em Journal f{\"u}r die reine und angewandte Mathematik},
  384:102--152, 1988.

\bibitem{wp-SS26}
Carmen Strassle and Bernardo Subercaseaux.
\newblock Simulating nondeterministic {T}uring machines in subexponential
  deterministic time, 2026.
\newblock arXiv:2611.11832.

\bibitem{unb-Mob26}
{Swapnil-jain}.
\newblock {mobius-x1}.
\newblock GitHub repository, October 11, 2026,
  \url{https://github.com/Swapnil-jain/mobius-x1}.
\newblock Accessed December 2, 2026.

\bibitem{tp-Tam16}
Suguru Tamaki.
\newblock A satisfiability algorithm for depth two circuits with a
  sub-quadratic number of symmetric and threshold gates.
\newblock Electronic Colloquium on Computational Complexity, TR16-100, 2016.

\bibitem{Mo-TB}
G{\'a}bor Tardos and David A.~Mix Barrington.
\newblock A lower bound on the mod 6 degree of the {OR} function.
\newblock {\em Computational Complexity}, 7(2):99--108, 1998.

\bibitem{nc-Vaaler85}
Jeffrey~D. Vaaler.
\newblock Some extremal functions in {F}ourier analysis.
\newblock {\em Bulletin of the American Mathematical Society (N.S.)},
  12(2):183--216, 1985.

\bibitem{unb-Val77}
Leslie~G. Valiant.
\newblock Graph-theoretic arguments in low-level complexity.
\newblock In {\em Mathematical Foundations of Computer Science (MFCS)},
  volume~53 of {\em Lecture Notes in Computer Science}, pages 162--176, 1977.

\bibitem{unb-Weg87}
Ingo Wegener.
\newblock {\em The Complexity of {B}oolean Functions}.
\newblock Wiley--Teubner, 1987.

\bibitem{unb-Weis26}
Daniel Weis.
\newblock The list-distinctness theorem behind {$\omega=9/4$} implies
  superlinear {B}oolean circuit lower bounds.
\newblock Research note, November 25, 2026,
  \url{https://github.com/danielweis/list-distinctness-circuits}.

\bibitem{unb-Wei26}
B.~Weisz.
\newblock Field descent for linear circuits.
\newblock Zenodo, November 29, 2026,
  \url{https://doi.org/10.5281/zenodo.24647533}.
\newblock Accessed December 2, 2026.

\bibitem{unb-Wil09}
Ryan Williams.
\newblock Finding paths of length $k$ in ${O}^*(2^k)$ time.
\newblock {\em Information Processing Letters}, 109(6):315--318, 2009.

\bibitem{wp-Wil13}
Ryan Williams.
\newblock Improving exhaustive search implies superpolynomial lower bounds.
\newblock {\em SIAM Journal on Computing}, 42(3):1218--1244, 2013.

\bibitem{M-Williams}
Ryan Williams.
\newblock Nonuniform {ACC} circuit lower bounds.
\newblock {\em Journal of the ACM}, 61(1):2:1--2:32, 2014.

\bibitem{thr-Wil18}
Ryan Williams.
\newblock Limits on representing {B}oolean functions by linear combinations of
  simple functions: Thresholds, {ReLUs}, and low-degree polynomials.
\newblock In {\em 33rd Computational Complexity Conference (CCC 2018)}, volume
  102 of {\em LIPIcs}, pages 6:1--6:24. Schloss Dagstuhl -- Leibniz-Zentrum
  f{\"u}r Informatik, 2018.

\bibitem{M-WilliamsTHR}
Ryan Williams.
\newblock New algorithms and lower bounds for circuits with linear threshold
  gates.
\newblock {\em Theory of Computing}, 14(17):1--25, 2018.

\bibitem{thr-Wil24}
Ryan Williams.
\newblock The orthogonal vectors conjecture and non-uniform circuit lower
  bounds.
\newblock In {\em Proceedings of the 65th IEEE Annual Symposium on Foundations
  of Computer Science (FOCS)}, pages 1372--1387, 2024.

\bibitem{thr-Wil26}
Ryan Williams.
\newblock Communication and circuit complexity consequences of {Fourier} matrix
  rigidity.
\newblock
  \url{https://people.csail.mit.edu/rrw/ai-findings/fourier-matrix-rigidity.pdf},
  2026.
\newblock Dated 13 December 2026. Posted on \url{https://people.csail.mit.edu/rrw/ai-findings.html}, December 2026.

\bibitem{thr-Wil26b}
Ryan Williams.
\newblock Exponential spiky, blocky, and {ReLU} rank lower bounds for
  disjointness and inner product.
\newblock
  \url{https://people.csail.mit.edu/rrw/ai-findings/spiky-blocky-relu-rank.pdf},
  2026.
\newblock Dated 13 December 2026. Posted on \url{https://people.csail.mit.edu/rrw/ai-findings.html}, December 2026.

\bibitem{wp-WW26}
Mengyang Wu and Minghao Wang.
\newblock Circuit lower bounds for extended gate bases from subexponential
  counting, 2026.
\newblock arXiv:2611.02560.

\bibitem{lin-Xin26}
{xingzhicn}.
\newblock A square-price lower bound for depth-two {F}ourier circuits.
\newblock Research note, section ``2026-11-25 results'', commit 0fbb9796,
  November 25, 2026,
  \url{https://github.com/xingzhicn/mathematical-conjectures/blob/main/problems/04-rigidity-and-range-sums.md}.
\newblock Accessed December 2, 2026.

\bibitem{lin-Yates}
Frank Yates.
\newblock {\em The Design and Analysis of Factorial Experiments}.
\newblock Imperial Bureau of Soil Science, 1937.

\bibitem{ye26b}
Lixi Ye.
\newblock Depth--size tradeoffs for the {Walsh--Hadamard} transform.
\newblock arXiv:2612.27217, 2026.
\newblock Version 1, 16 December 2026.

\bibitem{lin-Ye26}
Lixi Ye.
\newblock Improved depth-2 linear circuits for disjointness via quenched
  {L}yapunov exponents.
\newblock arXiv:2603.15565, 2026.

\bibitem{lin-Ye26c}
Lixi Ye.
\newblock New perspectives on depth-2 linear circuits.
\newblock arXiv:2612.05835, 2026.
\newblock Version 1, 3 December 2026.

\bibitem{nc-YS19}
Gilad Yehudai and Ohad Shamir.
\newblock On the power and limitations of random features for understanding
  neural networks.
\newblock In {\em Advances in Neural Information Processing Systems 32
  (NeurIPS)}, 2019.
\newblock arXiv:1904.00687.

\bibitem{wp-Zak83}
Stanislav {\v{Z}}{\'a}k.
\newblock A {T}uring machine time hierarchy.
\newblock {\em Theoretical Computer Science}, 26(3):327--333, 1983.

\bibitem{unb-ZLL26}
Xindan Zhang, Baochun Li, and Zongpeng Li.
\newblock Network coding can beat routing in undirected multiple-unicast
  networks.
\newblock arXiv:2610.09367, October 2026.

\bibitem{unb-Zha26}
C.~Zhao.
\newblock Rank-sensitive tensor-product transforms and fast subset convolution.
\newblock Zenodo, November 26, 2026,
  \url{https://doi.org/10.5281/zenodo.24544731}.
\newblock Accessed December 2, 2026.

\bibitem{unb-Zho26K}
Kangyun Zhou.
\newblock Uniform quantum {F}ourier transforms from fast integer
  multiplication, 2026.
\newblock Preprint, November 26, 2026, hexagon:2611.01104v1,
  \url{https://hexagonmath.org/abs/2611.01104v1}.

\bibitem{wp-Zue89}
Yu.~A. Zuev.
\newblock Asymptotics of the logarithm of the number of threshold functions of
  the algebra of logic.
\newblock {\em Soviet Mathematics Doklady}, 39(3):512--513, 1989.


\bibitem{Mo-CT15}
Gil Cohen and Avishay Tal.
\newblock Two structural results for low degree polynomials and applications.
\newblock In {\em Approximation, Randomization, and Combinatorial
  Optimization. Algorithms and Techniques (APPROX/RANDOM 2015)}, volume~40 of
  {\em LIPIcs}, pages 680--709, 2015.
\newblock doi:10.4230/LIPIcs.APPROX-RANDOM.2015.680, arXiv:1404.0654.

\bibitem{Gla26}
Mark Gladden.
\newblock Linear circuits for {F}ourier transforms with dense error, 2026.
\newblock Preprint, hexagon:2612.08182v2,
  \url{https://hexagonmath.org/abs/2612.08182v2}.

\bibitem{Mo-Gro01}
Vince Grolmusz.
\newblock A degree-decreasing lemma for ({MOD}$_q$--{MOD}$_p$) circuits.
\newblock {\em Discrete Mathematics \& Theoretical Computer Science},
  4(2):247--254, 2001.
\newblock doi:10.46298/dmtcs.289.

\bibitem{Mo-Han06}
Kristoffer~Arnsfelt Hansen.
\newblock On modular counting with polynomials.
\newblock In {\em Proceedings of the 21st Annual IEEE Conference on
  Computational Complexity (CCC)}, pages 202--212, 2006.
\newblock doi:10.1109/CCC.2006.29.

\bibitem{Mo-KW25}
Piotr Kawa{\l}ek and Armin Wei{\ss}.
\newblock Violating constant degree hypothesis requires breaking symmetry.
\newblock In {\em 42nd International Symposium on Theoretical Aspects of
  Computer Science (STACS 2025)}, volume 327 of {\em LIPIcs}, pages
  58:1--58:21, 2025.
\newblock doi:10.4230/LIPIcs.STACS.2025.58, arXiv:2311.17440.

\bibitem{Mo-Ols69}
John~E. Olson.
\newblock A combinatorial problem on finite {A}belian groups, {I}.
\newblock {\em Journal of Number Theory}, 1(1):8--10, 1969.
\newblock doi:10.1016/0022-314X(69)90021-3.

\bibitem{Mo-ST06}
Howard Straubing and Denis Th{\'e}rien.
\newblock A note on {MOD}$_p$--{MOD}$_m$ circuits.
\newblock {\em Theory of Computing Systems}, 39(5):699--706, 2006.

\bibitem{Mo-Tan26}
Toru Tanaka.
\newblock Exponential lower bounds for depth-two modular circuits with
  arbitrary accepting sets, 2026.
\newblock Preprint, December 23, 2026, hexagon:2612.06662v1,
  \url{https://hexagonmath.org/abs/2612.06662v1}.

\bibitem{Mo-Son26}
Xidan Song.
\newblock Near-quadratic gate and near-cubic wire lower bounds for depth-two
  modulo-six circuits, 2026.
\newblock Preprint, December 28, 2026, hexagon:2612.10462v1,
  \url{https://hexagonmath.org/abs/2612.10462v1}.

\bibitem{Mo-Son26b}
Xidan Song.
\newblock Rank lower bounds for mixed-characteristic {XOR} representations and
  depth-two modulo-six circuits, 2026.
\newblock Preprint, December 29, 2026, hexagon:2612.11176v1,
  \url{https://hexagonmath.org/abs/2612.11176v1}.

\bibitem{unb-Alm26c}
Josh Alman.
\newblock Optimal-size linear circuits for the {W}alsh--{H}adamard transform and all
  finite abelian {F}ourier transforms, 2026.
\newblock Preprint, December 31, 2026, hexagon:2612.12732v1,
  \url{https://hexagonmath.org/abs/2612.12732v1}.

\bibitem{ZL26}
Hanchao Zhou and Jialei Li.
\newblock {CharRigid}: Explicit superlogarithmic matrix rigidity over finite fields.
\newblock arXiv:2612.18599, 2026.

\bibitem{Tom26ep}
Tejasvi~Singh Tomar.
\newblock Euclidean prices for tensors and graphs.
\newblock Zenodo, \url{https://doi.org/10.5281/zenodo.24755187}, 2026.

\bibitem{rrw-superlin}
Ryan Williams.
\newblock A simpler superlinear circuit lower bound for linear space.
\newblock \url{https://people.csail.mit.edu/rrw/ai-findings/superlinear-circuits-simpler.pdf}, 2026.
\newblock Dated 13 December 2026. Posted on \url{https://people.csail.mit.edu/rrw/ai-findings.html}, December 2026.


\end{thebibliography}

\end{document}